\documentclass[11pt,a4paper]{article}
\usepackage[T1]{fontenc}
\usepackage{lmodern}
\usepackage[margin=28mm,headheight=15pt,headsep=7mm]{geometry}
\usepackage{amsmath,amssymb,amsthm,mathtools,microtype}
\usepackage{booktabs,array,enumitem,fancyhdr,xcolor}
\usepackage{graphicx,pgfplots}
\pgfplotsset{compat=1.18}
\definecolor{navy}{RGB}{27,55,80}
\usepackage[colorlinks=true,linkcolor=navy,citecolor=navy,urlcolor=navy,linktoc=all]{hyperref}
\hypersetup{bookmarksnumbered,bookmarksdepth=2,pdfauthor={Shiwang Ma},
 pdftitle={Sharp multiplicity thresholds and classification of positive solutions to a nearly critical Choquard equation}}
\makeatletter
\renewcommand\section{\@startsection{section}{1}{\z@}%
 {-3.4ex \@plus -1ex \@minus -.2ex}{2.05ex \@plus .2ex}%
 {\centering\normalfont\large\bfseries}}
\renewcommand\subsection{\@startsection{subsection}{2}{\z@}%
 {-2.9ex \@plus -1ex \@minus -.2ex}{1.4ex \@plus .2ex}%
 {\normalfont\normalsize\bfseries}}
\newcommand*\runinheading[1]{#1.}
\renewcommand\subsubsection{\@startsection{subsubsection}{3}{\z@}%
 {-2.4ex \@plus -.8ex \@minus -.2ex}{-.65em}%
 {\normalfont\normalsize\itshape\runinheading}}
\renewcommand*\l@section[2]{%
  \addpenalty{-\@highpenalty}\addvspace{.32em plus .06em}%
  \begingroup\bfseries\@dottedtocline{1}{0em}{1.9em}{#1}{#2}\endgroup
  \penalty\@highpenalty}
\renewcommand*\l@subsection{\@dottedtocline{2}{1.9em}{2.85em}}
\makeatother
\setlist[enumerate]{leftmargin=2em,itemsep=3pt,topsep=5pt}
\allowdisplaybreaks[2]
\newcommand{\figalt}[1]{%
  \ifdefined\XeTeXversion
  \else\ifdefined\pdfliteral\pdfliteral direct{/Figure << /Alt (#1) >> BDC}\fi\fi}
\newcommand{\finishfigalt}{%
  \ifdefined\XeTeXversion%
  \else\ifdefined\pdfliteral\pdfliteral direct{EMC}\fi\fi}
\numberwithin{equation}{section}
\newtheorem{theorem}{Theorem}[section]
\newtheorem{lemma}[theorem]{Lemma}
\newtheorem{proposition}[theorem]{Proposition}
\newtheorem{corollary}[theorem]{Corollary}
\theoremstyle{remark}\newtheorem{remark}{Remark}[section]
\newcommand{\R}{\mathbb R}
\newcommand{\pc}{p_*}
\newcommand{\dd}{\,\mathrm d}
\newcommand{\rad}{\mathrm{rad}}
\newcommand{\Span}{\operatorname{span}}
\newcommand{\ip}[2]{\langle #1,#2\rangle}
\newcommand{\norm}[1]{\left\|#1\right\|}
\newcommand{\N}{\mathcal N}
\newcommand{\Hh}{\mathcal H}
\newcommand{\D}{\mathcal D}
\newcommand{\ind}{\operatorname{ind}}
\newcommand{\cA}{\mathcal A}
\newcommand{\cB}{\mathcal B}
\newcommand{\cC}{\mathcal C}

\newcommand{\cR}{\mathcal R}
\newcommand{\loc}{\mathrm{loc}}
\newcommand{\tc}{t_{\mathrm c}}
\newcommand{\tf}{t_{\mathrm f}}
\newcommand{\pf}{p_f}
\newcommand{\wapp}{w^{\mathrm a}}
\newcommand{\Eul}{D_k}
\newcommand{\Poh}{Poho\v zaev}

\title{\bfseries\Large Sharp multiplicity thresholds and classification of\\[3pt]
positive solutions to a nearly critical Choquard equation%
\thanks{This work is supported by the National Natural Science Foundation of China (Grant No.~12671198).}}
\author{Shiwang Ma\\[5pt]
\small School of Mathematical Sciences and LPMC, Nankai University\\
\small Tianjin 300071, China\\
\small\href{mailto:shiwangm@nankai.edu.cn}{\texttt{shiwangm@nankai.edu.cn}}}
\date{}
\begin{document}
\maketitle
\begin{abstract}
We classify, up to translation, all positive solutions of the Choquard equation
\[
 -\Delta u+u=(I_\alpha*u^p)u^{p-1}+\lambda u^{q-1},
 \qquad u\in H^1(\R^3),
\]
where $I_\alpha$ is the Riesz potential of order $0<\alpha<3$,
$2<q<4$ and $3\le p\le\pc\coloneqq 3+\alpha$.
For each sufficiently large $\lambda>0$, we determine a unique
multiplicity threshold $p_f(\lambda)$. There is one
solution for $p<p_f$, two at $p_f$, three for $p_f<p<\pc$ and
two at $\pc$. At $p_f$ the two concentrating branches meet
quadratically.

The classification requires no a priori bound on the action or Morse
index. We exclude concentration at a second scale in a single solution
and identify every concentrating solution by its scale or its maximum.
For $2<q<3$, prescribing the maximum leads to a nonlinear problem
on the half-line. The initial slope of its solution determines
the leading coefficient of $\pc-p_f$. For $3<q<4$ the critical
bubble determines this coefficient. At $q=3$ an intermediate annulus
contributes a logarithmic factor. We compute the next term in each
case. Its sign determines the count on the curve obtained by keeping
only the leading term of $\pc-p_f$. There are three solutions on
this curve for $q\ne3$ and one for $q=3$.
We also determine the action ordering, Morse indices and linearized
kernels, and identify the mountain-pass solution throughout the
three-solution region.
\end{abstract}

\medskip
{\small\noindent\textbf{Keywords.} Choquard equation, classification of positive solutions,
multiplicity threshold, concentration, Morse index.

\par}

\bigskip
\phantomsection\pdfbookmark[1]{Contents}{papercontents}
\begingroup
\small
\tableofcontents
\endgroup
\addtolength{\abovedisplayskip}{-0.5pt}
\addtolength{\belowdisplayskip}{-0.5pt}
\section{Introduction and main results}\label{sec:intro}
\subsection{Background}

We consider the nonlinear Schr\"odinger equation with a Hartree interaction
and a local power nonlinearity,
\begin{equation}\label{eq:evolution}
 \mathrm i\,\partial_t\psi
 =-\Delta\psi-(I_\alpha*|\psi|^p)|\psi|^{p-2}\psi
              -\lambda|\psi|^{q-2}\psi,
 \qquad (t,x)\in\R\times\R^3,
\end{equation}
where $I_\alpha$ is the Riesz potential of order $0<\alpha<3$, the exponents
satisfy $p,q>1$, and $\lambda>0$. Combined power nonlinearities have been
studied mainly in the local problem; see Tao, Visan and Zhang
\cite{TaoVisanZhang} and the references therein. Cazenave and Lions
\cite{CazenaveLions} related orbital stability to constrained minimization.
For local equations with combined powers, Coles and Gustafson
\cite{ColesGustafson} studied solitary waves, scattering and blow-up,
while Akahori, Ibrahim, Kikuchi and Nawa \cite{AIKN} analyzed the dynamics
slightly above the ground-state energy at low frequencies.

A standing wave of unit frequency has the form $\psi(t,x)=e^{\mathrm i t}u(x)$,
leading to the stationary Choquard equation
\begin{equation*}\tag{$P_\lambda$}\label{eq:problem}
 -\Delta u+u=(I_\alpha*|u|^p)|u|^{p-2}u
                +\lambda |u|^{q-2}u,
 \qquad u\in H^1(\R^3),\quad u>0.
\end{equation*}
We fix $0<\alpha<3$ and $2<q<4$. Our question is how many positive
solutions \eqref{eq:problem} has, up to translation, for each
sufficiently large $\lambda$ as $p$ increases from $3$ to
$\pc=3+\alpha$. Write $\eta=\pc-p$. We use the normalization
\begin{equation}\label{eq:riesz}
 I_\alpha(x)=\frac{A_\alpha(3)}{|x|^{3-\alpha}},
 \qquad
 A_\alpha(3)=\frac{\Gamma((3-\alpha)/2)}
 {2^\alpha\pi^{3/2}\Gamma(\alpha/2)},
\end{equation}
where $\Gamma$ denotes the gamma function.

For the variational theory of the Choquard equation and its
relation to standing waves, see Moroz and Van Schaftingen~\cite{Guide}. The Hardy--Littlewood--Sobolev
(HLS) inequality (see Moroz and Van Schaftingen~\cite[(1.3)]{MVSground})
and the Sobolev inequality (see Talenti~\cite[\S0, Theorem]{Talenti})
give $D_p(u)\le C\norm u_{6p/(3+\alpha)}^{2p}$, where
$D_p(u)=\int_{\R^3}(I_\alpha*|u|^p)|u|^p$. The exponent
$6p/(3+\alpha)$ reaches six at $p=\pc$. The Hartree energy is then
invariant under the dilation that preserves the Dirichlet integral.
The local term supports a small solution, while the near-critical
Hartree interaction permits concentration.

At $p=\pc$, Ma \cite[Theorem~1.1]{Ma} obtained at least two positive
solutions for $2<q<4$ and large $\lambda$. We prove that there are
exactly two up to translation, one small and one concentrating. For
$p$ just below $\pc$ a second concentrating solution appears. As $p$
decreases, the two concentrating solutions coalesce at a unique
exponent, while the small solution persists down to $p=3$.

To exclude further solutions we start with an arbitrary family of
positive solutions as $\lambda\to\infty$, without any bound on
their action or Morse index. If the maxima tend to infinity,
rescaling about the maximum gives a critical bubble on bounded
sets. The Hartree potential at the maximum, however, depends on
the solution at all radii. In fact, for a centered radial solution $U$,
\[
 (I_\alpha*U^p)(0)
 =4\pi A_\alpha(3)\int_0^\infty r^{\alpha-1}U(r)^p\dd r .
\]
Thus the local profile alone does not rule out a second scale.
For related localized Poho\v zaev identities on bounded domains,
see Squassina, Yang and Zhao~\cite[Lemma~2.1]{SYZ}. In $\R^3$, localization to
$B_R$ produces an interaction between the ball and its exterior.
Its sign follows from
\[
 I_\alpha(x-y)\frac{|y|^2-|x|^2}{|x-y|^2}>0
 \qquad (|x|<R<|y|).
\]
We use this sign to exclude a second concentration scale and to control
the exterior profile of every large peak. For $2<q<3$ this profile enters the
leading term of the threshold itself.

\paragraph{Notation.}
Unless another domain is indicated, $L^r=L^r(\R^3)$,
$H^s=H^s(\R^3)$, $D^{1,2}=D^{1,2}(\R^3)$, and
$\norm u_r=\norm{u}_{L^r(\R^3)}$; the subscript $\rad$ denotes the
radial subspace. Generic positive constants are denoted by $C,c$
and may change between estimates. Unless otherwise stated, the implicit
constants in the asymptotic estimates may depend on the fixed parameters
$\alpha$ and $q$. For nonnegative quantities $f$ and $g$ we
write $f\lesssim g$ (equivalently $g\gtrsim f$) if $f\le Cg$ with $C$
independent of the parameter under consideration, $f\sim g$ if both
$f\lesssim g$ and $g\lesssim f$ hold, and $f\simeq g$ if $f/g\to1$ in
the indicated limit.

The action and mass are
\begin{equation}\label{eq:energy}
 E_{p,\lambda}(u)=\frac12\norm{u}_{H^1}^2
       -\frac1{2p}D_p(u)-\frac\lambda q\norm u_q^q,\qquad M(u)=\int_{\R^3}|u|^2.
\end{equation}
We write $E=E_{p,\lambda}$ when $p$ and $\lambda$ are understood.

For a positive solution $U$ we use the following spectral notation.
After centering $U$ at the origin, put $V_U=I_\alpha*U^p$ and define the
self-adjoint real linearized operator
\begin{equation}\label{eq:linearization-intro}
 L_U h=-\Delta h+h-\bigl((p-1)V_UU^{p-2}+\lambda(q-1)U^{q-2}\bigr)h
       -pU^{p-1}\bigl(I_\alpha*(U^{p-1}h)\bigr).
\end{equation}
Let $\ind(U)$ and $\ind_{\rad}(U)$ be the numbers of negative
eigenvalues of $L_U$ on $L^2(\R^3)$ and $L^2_{\rad}(\R^3)$, and set
$\nu_{\rad}(U)=\dim\ker(L_U|_{L^2_{\rad}})$. We call $U$
\emph{nondegenerate modulo translations} when
$\ker L_U=\Span\{\partial_1U,\partial_2U,\partial_3U\}$.
For fixed $\lambda$, let $F(t,p)=0$ be a $C^2$ reduced equation
with local branch parameter $t$. We call $(\bar t,\bar p)$ a
\emph{quadratic turning point} if
\[
 F(\bar t,\bar p)=F_t(\bar t,\bar p)=0,\qquad
 F_{tt}(\bar t,\bar p)F_p(\bar t,\bar p)\ne0.
\]
The implicit function theorem gives a local parametrization of the zero set
by $p=p(t)$, where $p'(\bar t)=0$ and
$p''(\bar t)=-F_{tt}(\bar t,\bar p)/F_p(\bar t,\bar p)\ne0$.

\subsection{Main results}

In \eqref{eq:problem} we fix the order $0<\alpha<3$ of the Riesz potential
and the exponent $2<q<4$ of the local term $\lambda u^{q-1}$.
For each sufficiently large $\lambda>0$, we vary the Hartree exponent
$p$ in $[3,\pc]$, where $\pc=3+\alpha$, and write $\eta=\pc-p$.
We denote by $\mathcal T_{\lambda,p}$ the set of positive $H^1(\R^3)$
solutions up to translation. We represent each class by the solution
whose maximum is attained at the origin.

\begingroup
\setlength{\abovedisplayskip}{5pt plus 1pt minus 1pt}
\setlength{\belowdisplayskip}{5pt plus 1pt minus 1pt}
\setlength{\belowdisplayshortskip}{4pt plus 1pt minus 1pt}

For the constants in the threshold law, set
\begin{equation}\label{eq:constants}
 b=\left(\frac{3\,2^\alpha\Gamma((3+\alpha)/2)}
                    {\Gamma((3-\alpha)/2)}\right)^{1/(4+2\alpha)},
 \qquad c_*=\frac{3\pi^2b^2(\pc-1)}{8\pc}.
\end{equation}
Here $b=B_1(0)=\norm{B_1}_{L^\infty}$ is the peak value of the
standard critical bubble $B_1(x)=b(1+|x|^2)^{-1/2}$, and $c_*$ is
its massless critical action.
Put $D_*=3\pi^2b^2/4$ and $s_*=3\pi/(16\pc)$.

For $2<q<3$, both coefficients $C_{\alpha,q}$ and $D_{\alpha,q}$
are determined by a half-line problem. For $t\ge0$, consider
\begin{equation}\label{eq:outer}
 -y''+y=tR^{2-q}y^{q-1},\quad R>0,\qquad
 y(0)=b^2,\quad y>0,\quad y(\infty)=0,\quad y'(0)\le0 .
\end{equation}
We show that there exists $\tc>0$ such that \eqref{eq:outer} has a
solution precisely for $0\le t\le\tc$. The solution $y_t$ is unique,
with $y_t'(0)<0$ for $t<\tc$ and $y_{\tc}'(0)=0$.
We set
\begin{equation}\label{eq:defe}
 e_0(t)=-\frac{y_t'(0)}{s_*},\qquad
 C_{\alpha,q}=\max_{0\le t\le\tc}t^{2/(q-2)}e_0(t).
\end{equation}
For $2<q<3$ the maximum in \eqref{eq:defe} is positive and is
attained at a unique point $\tf\in(0,\tc)$. In this range set
\[
 D_{\alpha,q}
 =\frac{8\pc(6-q)b^4\,\Gamma((q-1)/2)}
        {3\sqrt\pi\,q(3-q)\Gamma(q/2)}\,
   \tf^{(6-q)/(q-2)} .
\]
\par\endgroup

For $3<q<4$, we define $C_{\alpha,q}$ and $D_{\alpha,q}$ by
\begin{align}
 C_{\alpha,q}
 &=\frac{16(3+\alpha)(4-q)}{3\pi(6-q)}
   \left[\frac{8q\,\Gamma(q/2)}
   {(6-q)^2\sqrt\pi\,\Gamma((q-3)/2)}\right]^{2/(4-q)}
   \notag\\
 &\qquad\times
   \left[\frac{\Gamma((3-\alpha)/2)}
   {3\,2^\alpha\Gamma((3+\alpha)/2)}\right]^%
   {\frac{q-2}{(\alpha+2)(4-q)}},
                 \label{eq:main-threshold-C}\\
 D_{\alpha,q}
 &=\frac{4q^{q-2}\Gamma(4-q)\Gamma(q/2)}
   {(6-q)(4-q)\sqrt\pi\,\Gamma((q-1)/2)}
   \left[\frac{3\pi(6-q)}{16(3+\alpha)(4-q)}\right]^{q-3}
   C_{\alpha,q}^{q-2}.
                 \label{eq:main-threshold-D}
\end{align}

For $q=3$ and $\lambda>1$, set
\[
 \ell_\lambda=\log\lambda,\qquad \mathcal L_\lambda=\log\ell_\lambda,\qquad
 \mathcal A_\alpha=\log(6b^2)-\gamma_E-\frac53,
\]
where $\gamma_E$ is Euler's constant.

The following theorem gives the exact number of positive solutions up to
translation for $3\le p\le\pc$. We denote by $p_f(\lambda)$ the unique
exponent at which the two concentrating branches meet and by
$\eta_f=\pc-p_f(\lambda)$ its distance from the critical exponent.
Part~\textup{(iii)} gives the asymptotic expansion of $\eta_f$.
In the three-solution range we write $G,B,T$ for the centered
solutions $G_{\lambda,p},B_{\lambda,p},T_{\lambda,p}$ in this subsection.

\begin{theorem}
\label{thm:exact-count-main}
Fix $0<\alpha<3$ and $2<q<4$.
Then there is $\Lambda=\Lambda(\alpha,q)>0$ such that, for every
$\lambda\ge\Lambda$, the following hold.
\begin{enumerate}[label=(\roman*)]
\item If $p=\pc$, then \eqref{eq:problem} has exactly two positive
solutions $G^c_\lambda,S^c_\lambda$ up to translation. Their Morse
indices are one and two, respectively. Both are nondegenerate modulo
translations.

\item There is a unique threshold $p_f(\lambda)\in(3,\pc)$ such that
\begin{equation}\label{eq:count}
 \#\mathcal T_{\lambda,p}=
 \begin{cases}
 1,&3\le p<p_f(\lambda),\\
 2,&p=p_f(\lambda),\\
 3,&p_f(\lambda)<p<\pc.
 \end{cases}
\end{equation}
If $3\le p<p_f(\lambda)$, then the unique class has full Morse index one.
If $p_f(\lambda)<p<\pc$, then
\[
 E(G)<E(B)<E(T),\qquad
 \bigl(\ind(G),\ind(B),\ind(T)\bigr)=(1,1,2).
\]
In both ranges all solutions are nondegenerate modulo translations.
At $p=p_f(\lambda)$, the two concentrating branches meet at a
quadratic turning point. This state has full Morse index one, a
one-dimensional radial kernel and the three translation zero modes.
The small state has index one and is nondegenerate modulo translations.

\item As $\lambda\to\infty$, the distance $\eta_f=\pc-p_f(\lambda)$
satisfies
\begin{alignat}{2}
 \hspace{-0.85em}\eta_f&=C_{\alpha,q}\lambda^{-2/(q-2)}
 +D_{\alpha,q}\lambda^{-2(4-q)/(q-2)}
 +o\big(\lambda^{-2(4-q)/(q-2)}\big),
       &&\enspace 2<q<3,\hspace{0.85em}\label{eq:pf}\\
 \hspace{-0.85em}\eta_f&=\frac{1}{27b^2s_*\lambda^2\ell_\lambda^2}
 \Bigl(1-\frac{2\mathcal L_\lambda+\mathcal A_\alpha}{\ell_\lambda}
 +\frac{(3\mathcal L_\lambda+3\mathcal A_\alpha-2)\mathcal L_\lambda}{\ell_\lambda^2}
 +O(\ell_\lambda^{-2})\Bigr),
       &&\enspace q=3,\hspace{0.85em}\label{eq:cubic-intro}\\
 \hspace{-0.85em}\eta_f&=C_{\alpha,q}\lambda^{-2/(4-q)}
 +D_{\alpha,q}\lambda^{-2(q-2)/(4-q)}
 +o\big(\lambda^{-2(q-2)/(4-q)}\big),
       &&\enspace 3<q<4.\hspace{0.85em}\label{eq:threshold-asymp}
\end{alignat}
\end{enumerate}
\end{theorem}

For each fixed $3\le p<\pc$, the small solution is the only positive
solution up to translation once $\lambda$ is sufficiently large.
For each fixed large $\lambda$, however, there are three solutions
when $p$ is sufficiently close to $\pc$ from below. The interval
of three solutions has width $\eta_f$, which tends to zero as
$\lambda\to\infty$.

We emphasize that Theorem~\ref{thm:exact-count-main} requires no
a priori upper bound on the action $E_{p,\lambda}(u)$. The classification
covers all positive solutions of \eqref{eq:problem}, regardless of their
Morse index.

The identity $p-p_f(\lambda)=\eta_f-\eta$ explains the role of the
second term. If $\eta$ equals the leading term of $\eta_f$, the
first terms cancel. The sign of the correction then determines the
count in the following corollary.

\begin{corollary}\label{cor:leading-order-count}
Fix $0<\alpha<3$ and $2<q<4$. Then, for all sufficiently large $\lambda$,
\[
 \#\mathcal T_{\lambda,p}=
 \begin{cases}
  3,& 2<q<3,\quad p=\pc-C_{\alpha,q}\lambda^{-2/(q-2)},\\[4pt]
  1,& q=3,\quad
     \displaystyle p=\pc-\frac{1}{27b^2s_*\lambda^2\ell_\lambda^2},\\[6pt]
  3,& 3<q<4,\quad p=\pc-C_{\alpha,q}\lambda^{-2/(4-q)}.
 \end{cases}
\]
\end{corollary}
\begin{proof}
For $q\ne3$, subtracting the leading term in \eqref{eq:pf} or
\eqref{eq:threshold-asymp} gives
\[
 p-p_f(\lambda)=\eta_f-(\pc-p)
 =(D_{\alpha,q}+o(1))
 \begin{cases}
 \lambda^{-2(4-q)/(q-2)},&2<q<3,\\
 \lambda^{-2(q-2)/(4-q)},&3<q<4.
 \end{cases}
\]
Since $D_{\alpha,q}>0$, we have $p_f(\lambda)<p<\pc$ for large $\lambda$.
For $q=3$, since $\mathcal L_\lambda\to\infty$, \eqref{eq:cubic-intro} gives
$27b^2s_*\lambda^2\ell_\lambda^2\eta_f
=1-(2\mathcal L_\lambda+O(1))/\ell_\lambda<1$.
Thus $\pc-p>\eta_f$ and $3<p<p_f(\lambda)$.
The result follows from \eqref{eq:count}.
\end{proof}

\begin{figure}[!htb]
\centering
\figalt{The relative correction to the leading term is positive for q below and above three and negative at three. The leading term gives three, one and three solutions respectively for sufficiently large lambda.}
\begin{tikzpicture}[
  font=\small,
  ticktext/.style={font=\footnotesize,inner sep=1pt},
  gridline/.style={black!16,line width=.35pt},
  base/.style={black!80,dash pattern=on 3.2pt off 2pt,line width=.75pt},
  correction/.style={line width=1.15pt,line cap=round,line join=round},
  poscurve/.style={correction,draw=teal!73!black},
  negcurve/.style={correction,draw=orange!65!black}]
\newcommand{\panelaxes}[2]{%
  \node at (1.98,3.30) {#1};
  \foreach \xx in {3,7,11,15}{
    \draw[black!60] ({.33*(\xx-3)},0) -- ++(0,-.065)
      node[below=1.5pt,ticktext] {$\xx$};}
  \draw[black!65,line width=.45pt] (0,2.90) -- (0,0) -- (3.96,0);
  \node[ticktext] at (4.18,0) {$\ell_\lambda$};
  \node at (1.98,-.81) {#2};}
\newcommand{\ordinate}[2]{%
  \draw[gridline] (0,#1) -- (3.96,#1);
  \node[left=1.5pt,ticktext] at (0,#1) {$#2$};}
\newcommand{\poweraxes}{%
  \ordinate{.46}{0}
  \ordinate{1.42}{0.1}
  \ordinate{2.38}{0.2}
  \draw[base] (0,.46) -- (3.96,.46);}
\begin{scope}
  \panelaxes{(a) $2<q<3$}{$3$ solutions, indices $(1,1,2)$}
  \poweraxes
  \draw[poscurve] plot[domain=3:15,samples=101,variable=\t]
    ({.33*(\t-3)},{.46+9.6*exp(-2*\t/3)});
  \node[text=teal!60!black] at (2.34,1.92) {$e^{-2\ell_\lambda/3}$};
  \node at (2.34,1.08) {$q=11/4$};
\end{scope}
\begin{scope}[xshift=5.22cm]
  \panelaxes{(b) $q=3$}{$1$ solution, index $1$}
  \ordinate{2.65}{0}
  \ordinate{1.45}{-0.4}
  \ordinate{.25}{-0.8}
  \draw[base] (0,2.65) -- (3.96,2.65);
  \draw[negcurve] plot[domain=3:15,samples=101,variable=\t]
    ({.33*(\t-3)},{2.65-6*ln(\t)/\t});
  \node[text=orange!58!black] at (1.98,2.03) {$-2\mathcal L_\lambda/\ell_\lambda$};
\end{scope}
\begin{scope}[xshift=10.44cm]
  \panelaxes{(c) $3<q<4$}{$3$ solutions, indices $(1,1,2)$}
  \poweraxes
  \draw[poscurve] plot[domain=3:15,samples=101,variable=\t]
    ({.33*(\t-3)},{.46+9.6*exp(-\t/2)});
  \node[text=teal!60!black] at (2.34,1.92) {$e^{-\ell_\lambda/2}$};
  \node at (2.34,1.06) {$q=16/5$};
\end{scope}
\end{tikzpicture}\finishfigalt
\caption{Two-term approximations to $\eta_f$ (solid) and the leading
term $\eta_0$ (dashed) as functions of $\ell_\lambda=\log\lambda$, with $\mathcal L_\lambda=\log\ell_\lambda$. The ordinate is
$(C_{\alpha,q}/D_{\alpha,q})(\eta/\eta_0-1)$ in (a) and (c), and
$\eta/\eta_0-1$ in (b). The solution counts up to translation and the
Morse indices below each panel apply at $\eta=\eta_0$ for sufficiently
large $\lambda$. At the exact threshold $\eta=\eta_f$, both solutions
have index one and the concentrating solution has a one-dimensional radial kernel.}
\label{fig:parameter-windows}
\end{figure}
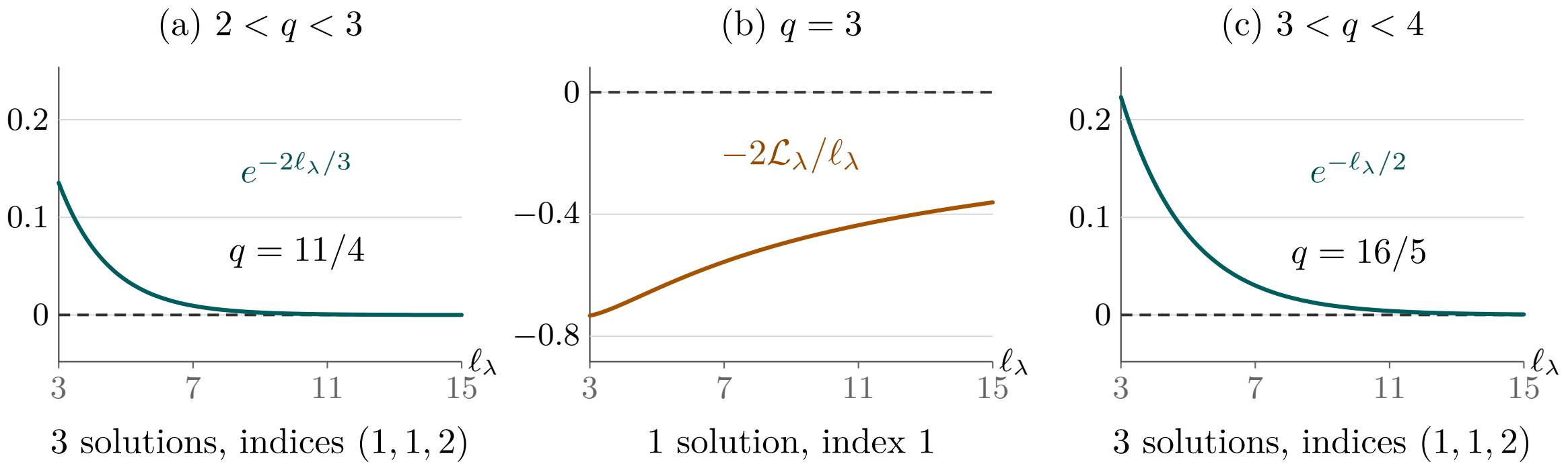

Figure~\ref{fig:parameter-windows} compares the first relative
corrections to the leading terms in \eqref{eq:pf}--\eqref{eq:threshold-asymp}.
They decay as powers of $\lambda^{-1}$ for $q\ne3$ and only
logarithmically for $q=3$.

For $q=3$ the first relative correction $-2\mathcal L_\lambda/\ell_\lambda$ is independent
of $\alpha$. On the curve obtained by including this correction,
the sign of $\mathcal A_\alpha$ determines the count unless
$\mathcal A_\alpha=0$. At that order of the Riesz potential the
term $3\mathcal L_\lambda^2/\ell_\lambda^2$ decides the count.

\begin{corollary}\label{cor:cubic-corrected-count}
Let $q=3$. There is a unique $\alpha_c\in(2,3)$ such that
$\mathcal A_{\alpha_c}=0$. For each fixed $0<\alpha<3$, if $\lambda$
is sufficiently large and
\[
 p=\pc-\frac{1}{27b^2s_*\lambda^2\ell_\lambda^2}
              \left(1-\frac{2\mathcal L_\lambda}{\ell_\lambda}\right),
\]
then the number of positive solutions up to translation is
\[
 \#\mathcal T_{\lambda,p}=
 \begin{cases}
  1,&0<\alpha<\alpha_c,\\
  3,&\alpha_c\le\alpha<3 .
 \end{cases}
\]
\end{corollary}

\begin{proof}
We first determine the sign of $\mathcal A_\alpha$. By \eqref{eq:constants},
\begin{align*}
 (2+\alpha)\mathcal A_\alpha
 &=(2+\alpha)\left(\log6-\gamma_E-\tfrac53\right)
     +\log3+\alpha\log2\\
 &\quad+\log\Gamma\left(\tfrac{3+\alpha}{2}\right)
          -\log\Gamma\left(\tfrac{3-\alpha}{2}\right).
\end{align*}
For $x>0$, the Euler product for the gamma function gives
$(\log\Gamma)''(x)=\sum_{n=0}^\infty(n+x)^{-2}$, with locally
uniform convergence. Hence, for $0<\alpha<3$,
\[
 4\frac{\dd^2}{\dd\alpha^2}\big((2+\alpha)\mathcal A_\alpha\big)
 =\sum_{n=0}^\infty\left[
 \frac{1}{(n+(3+\alpha)/2)^2}-\frac{1}{(n+(3-\alpha)/2)^2}\right]<0 .
\]
At $\alpha=0$ by continuity and at $\alpha=2$ we have $b^2=\sqrt3$.
At both points $\mathcal A_\alpha=\log(6\sqrt3)-\gamma_E-5/3>0$.
In fact, the sequence $\sum_{j=1}^n j^{-1}-\log n$ decreases to
$\gamma_E$, and
\[
 \gamma_E+\tfrac53+\log10
 <\sum_{j=1}^{10}\frac1j+\tfrac53<\frac{23}{5}
 <\log(60\sqrt3).
\]
For the last inequality, write $60\sqrt3=2^6(15\sqrt3/16)$.
Using $\log((1+x)/(1-x))=2\sum_{j\ge0}x^{2j+1}/(2j+1)$ for
$0<x<1$ gives $\log2>2(1/3+1/81)$ and
$\log(15\sqrt3/16)>\log(8/5)>6/13$. Thus
$\log(60\sqrt3)>12(1/3+1/81)+6/13>23/5$.
By strict concavity, $(2+\alpha)\mathcal A_\alpha>0$ on $[0,2]$.
Since $\Gamma((3-\alpha)/2)\to\infty$ as $\alpha\uparrow3$,
$(2+\alpha)\mathcal A_\alpha\to-\infty$. Hence there is a zero
$\alpha_c\in(2,3)$. For $\alpha_c<\alpha<3$, concavity gives
\[
 \frac{(2+\alpha)\mathcal A_\alpha}{\alpha-\alpha_c}
 \le \frac{-4\mathcal A_2}{\alpha_c-2}<0 .
\]
Thus $\alpha_c$ is unique. For $p$ as in the statement, $p-p_f(\lambda)=\eta_f-(\pc-p)$.
By \eqref{eq:cubic-intro},
\[
 27b^2s_*\lambda^2\ell_\lambda^2\bigl(p-p_f(\lambda)\bigr)
 =-\frac{\mathcal A_\alpha}{\ell_\lambda}
   +\frac{(3\mathcal L_\lambda+3\mathcal A_\alpha-2)\mathcal L_\lambda}{\ell_\lambda^2}+O(\ell_\lambda^{-2}).
\]
For fixed $\alpha\ne\alpha_c$, the first term dominates. At $\alpha_c$
the right-hand side is $(3+o(1))\mathcal L_\lambda^2/\ell_\lambda^2$.
Hence, for large $\lambda$,
\[
 3<p<p_f(\lambda)\quad(0<\alpha<\alpha_c),\qquad
 p_f(\lambda)<p<\pc\quad(\alpha_c\le\alpha<3).
\]
Now apply \eqref{eq:count}.
\end{proof}

To distinguish the two index-one solutions in Theorem~\ref{thm:exact-count-main},
we introduce the radial Nehari manifold of the full action $E_{p,\lambda}$,
\[
 \mathcal N_{\rad}
 =\bigl\{u\in H^1_{\rad}\setminus\{0\}:E'(u)u=0\bigr\}.
\]
Every nonzero radial solution $U$ of \eqref{eq:problem} lies on
$\mathcal N_{\rad}$. Testing the equation against $U$ gives
\[
 E'(U)U
 =\norm{U}_{H^1}^2-D_p(U)-\lambda\norm U_q^q=0 .
\]
A \emph{ground state} is a positive solution of least action among all
nonzero solutions. For $3\le p\le\pc$ and all sufficiently large
$\lambda$, we show that the ground-state action is
$m_{p,\lambda}=\min_{\N_{\rad}} E$. For $u_+=\max\{u,0\}$ we also use
the positive-part action and its radial Nehari manifold
\[
 E^+(u)=\frac12\norm u_{H^1}^2-\frac{D_p(u_+)}{2p}
          -\frac{\lambda}{q}\norm{u_+}_q^q,\qquad
 \N^+=\{u\in H^1_{\rad}\setminus\{0\}:(E^+)'(u)u=0\}.
\]

\begin{remark}\label{rem:characterization}
Let $0<\alpha<3$ and $2<q<4$. If $\lambda$ is sufficiently large and
$p_f(\lambda)<p<\pc$, then $G$ and $B$ are strict local minima on
$\N_{\rad}$ and $T$ realizes the mountain-pass level between them.
In particular,
\begin{equation}\label{eq:minimax-intro}
 E(G)=\min_{\N_{\rad}} E,\qquad
 E(T)=\inf_{\gamma\in\Gamma(G,B)}\max_{0\le r\le1}E(\gamma(r)),
\end{equation}
where $\Gamma(G,B)$ consists of the continuous paths in $\N_{\rad}$
from $G$ to $B$. The same conclusions hold for the positive-part
action on $\N^+$. At $p=p_f(\lambda)$ the concentrating solution
is neither a local minimum nor a local maximum for either constrained
action.
\end{remark}

We first construct the three solutions by variational methods,
independently of the classification, under the sufficient condition
\begin{equation}\label{eq:window}
 \lambda\ge\Lambda,\qquad
 0<\pc-p\le c_{\alpha,q}
 \begin{cases}
  \lambda^{-2/(q-2)},             & 2<q<3,\\
  \lambda^{-2}\ell_\lambda^{-2}, & q=3,\\
  \lambda^{-2/(4-q)},             & 3<q<4,
 \end{cases}
\end{equation}
where $c_{\alpha,q}>0$ is sufficiently small.
To describe the neighborhood in which the concentrating minimum is
unique, let $P_\tau\in H^1$ be the Yukawa projection of the bubble
$B_\tau$, i.e.,
\[
 B_\tau(x)=\frac{b\sqrt\tau}{\sqrt{\tau^2+|x|^2}},\qquad
 (-\Delta+1)P_\tau=-\Delta B_\tau .
\]
Under \eqref{eq:window}, $B$ is the only positive solution among the
projections onto $\N^+$ along the rays through $P_\tau+v$ with
\[
 \tfrac12s_*\eta<\tau<2s_*\eta,\qquad
 v\in H^1_{\rad},\quad \norm v_{H^1}<\sqrt\eta,\quad
 v\perp_{H^1}\{P_\tau,\tau\partial_\tau P_\tau\}.
\]
The solution count and the spectral properties of the three branches
then extend \eqref{eq:minimax-intro} to the entire three-solution interval.

\begin{remark}\label{rem:main-exponent}
Set
\begin{equation}\label{eq:sigma0}
 \sigma_0(q)=\frac{2}{\min\{q-2,4-q\}},\qquad 2<q<4.
\end{equation}
For $q\ne3$, the upper bound on $\pc-p$ in \eqref{eq:window} is
$c_{\alpha,q}\lambda^{-\sigma_0(q)}$. At $q=3$, $\sigma_0(3)=2$ and
this bound acquires the additional factor $\ell_\lambda^{-2}$.
Thus, for every fixed $\sigma>\sigma_0(q)$, the range
$0<\pc-p\le\lambda^{-\sigma}$ is contained in \eqref{eq:window}
for all sufficiently large $\lambda$.
\end{remark}

For $2<q<3$, fix $0<c_0<C_{\alpha,q}$. If $\lambda$ is sufficiently
large and $0<\pc-p\le c_0\lambda^{-2/(q-2)}$, then
\[
 c\lambda^{-2/(q-2)}\le E(T)-E(B)\le C\lambda^{-2/(q-2)}.
\]
In particular, if $0<\pc-p=o(\lambda^{-2/(q-2)})$, we obtain
\[
 \lim_{\lambda\to\infty}\lambda^{2/(q-2)}\big(E(T)-E(B)\big)
 =\frac{D_*}{\pc(q-2)}
   \int_0^{\tc}t^{(4-q)/(q-2)}e_0(t)\dd t>0.
\]

As $p$ approaches $p_f(\lambda)$ from the three-solution side, the
two concentrating solutions coalesce. For each $2<q<4$ their action
gap vanishes like the three-halves power of the rescaled distance to
the threshold. We compute the leading coefficient in the joint limit
as $\lambda\to\infty$ and this distance tends to zero.
On the leading curves of Corollary~\ref{cor:leading-order-count},
the second term in the threshold expansion determines the action gap
for $q\ne3$, whereas for $q=3$ only the small solution exists.

\subsection{Relation to earlier work}
For the local double-power equation
$-\Delta u+u=\lambda u^{q-1}+u^5$ in $\R^3$, Wei and Wu
\cite[Theorem~1.2]{WeiWuMixed} obtained at least two positive radial
solutions for $2<q<4$ and all sufficiently large $\lambda$.
In the equivalent formulation
$-\Delta u+\omega u=u^{q-1}+u^5$, where $\lambda=\omega^{(q-6)/4}$,
Akahori, Ibrahim, Kikuchi, Shibata and Wei \cite[Theorem~2.1]{AIKSW}
proved that for $2<q<4$ and all sufficiently small $\omega>0$
there are exactly two positive $H^1$ solutions up to translation.
The small solution has Morse index one, and the concentrating solution
is radially nondegenerate \cite[Theorems~2.3(ii) and~2.5(ii)]{AIKSW}.
For $10/3<q<4$ the latter has Morse index two
\cite[Theorem~2.5(iii)]{AIKSW}. For $4<q<6$, Ma and Moroz
\cite{MaMorozLocal} derived sharp concentration rates for ground
states as $\lambda\downarrow0$ by Nehari--Poho\v zaev minimization.

By finite-dimensional reduction and a degree argument, D\'avila, del Pino
and Guerra~\cite[Theorem~1.1]{DDG} proved that the local equation
$-\Delta u+u=\lambda u^{q-1}+u^{5-\varepsilon}$ in $\R^3$ has at least
three positive radial solutions for $2<q<4$, each fixed sufficiently
large $\lambda$ and all sufficiently small $\varepsilon>0$.
In the joint limit $\lambda\to\infty$, $\varepsilon\downarrow0$,
D\'avila, del Pino and Guerra~\cite[Theorem~1.3]{DDG} constructed two
concentrating solutions for each fixed $0<\bar\lambda<\lambda_0$ under the scaling
\[
 \lambda=\bar\lambda
 \begin{cases}
  \varepsilon^{-1/2}|\log\varepsilon|^{-1}, & q=3,\\
  \varepsilon^{-(4-q)/2}, & 3<q<4.
 \end{cases}
\]
For the same subcritical equation, uniqueness up to translation holds
for every $\lambda>0$ if $2<q<6-\varepsilon<6$ and
$6-\varepsilon-q\le1$, by rescaling and applying
Song and Zou~\cite[Theorem~1.1(3)]{SongZou}. For $2<q<4$ this requires
$\varepsilon\ge5-q>1$, which excludes the near-critical regime.

Setting $\lambda=0$ in \eqref{eq:problem} gives the pure Choquard
equation $(P_0)$. For the Newton kernel $\alpha=2$ and $p=2$,
Lieb \cite{Lieb77} proved existence and uniqueness of the
minimizer, while Ma and Zhao \cite{MaZhao} classified all positive
solutions up to translation. Lenzmann \cite[Theorem 4]{Lenzmann}
proved that the kernel of the real linearized operator at the
Newton ground state consists of the translation modes. For general
Riesz kernels, Moroz and Van Schaftingen \cite[Theorems~1, 3 and~4]{MVSground} established
ground-state existence throughout the admissible subcritical range,
together with symmetry and decay. Seok \cite[Theorem~1.5]{Seok} obtained
uniqueness and nondegeneracy of ground states as the Riesz order
approaches either endpoint, under the corresponding restrictions
on the power.
For $(P_0)$ in $\R^3$, Fan, Li and Zhang
\cite[Theorems~1.2 and~1.3]{FanLiZhang} proved that for
$0<\alpha<3$ and $2\le p<3+\alpha$ the positive solution is unique
up to translation, has Morse index one and is nondegenerate modulo
translations. Xia, Zhang and Zhang \cite[Theorem~1.2]{XiaZhangZhang}
obtained the same conclusions for $2<\alpha<3$ and $2\le p<3+\alpha$,
and for the full range $5/3<p<5$ when $\alpha=2$.

For $\lambda>0$, Li, Ma and Zhang
\cite{LiMaZhang} obtained existence and qualitative properties of
solutions, including a ground state under their hypotheses.
Ma and Moroz \cite{MaMorozProfiles} determined the asymptotic
profiles of positive ground states as the frequency varies. When
the local power is Sobolev critical and the Hartree power is
subcritical, the large-frequency ground state converges after
rescaling to a local critical bubble \cite{MaMorozLocallyCritical}.
At the critical Hartree exponent $p=\pc$, Ma and Moroz
\cite{MaMorozThresholds} studied the threshold for ground-state
existence and reviewed earlier results on ground-state profiles.

For $2<q<4$ and sufficiently large $\lambda$,
Ma~\cite[Theorem~1.1]{Ma} proved the existence of at least two positive
solutions of \eqref{eq:problem} at $p=\pc$. For $3\le p<\pc$ and
$2<q<4$, we are unaware of any previous result establishing the
existence of three positive solutions of \eqref{eq:problem},
distinct up to translation, for the same values of $\alpha,q,p$
and $\lambda$.
Theorem~\ref{thm:exact-count-main} gives the exact count throughout
$3\le p\le\pc$ and identifies the unique threshold $p_f(\lambda)$
at which the two concentrating solutions coalesce. The small
solution persists on both sides. For $3\le q<4$, the leading orders
of $\pc-p_f(\lambda)$ in \eqref{eq:cubic-intro} and
\eqref{eq:threshold-asymp} agree with those of $\varepsilon$ in
the local problem of D\'avila, del Pino and Guerra
\cite[Theorem~1.3]{DDG}. For $2<q<3$ the gap is of order
$\lambda^{-2/(q-2)}$. The classification allows $\lambda\to\infty$
and $p\uparrow\pc$ at arbitrary relative rates. It covers both
the separation of scales as $(\pc-p)/\eta_f\to0$ from above and
the coalescence of the two concentrating solutions as
$(\pc-p)/\eta_f\uparrow1$. The higher-order terms determine the
count on the leading curves of Corollary~\ref{cor:leading-order-count}.

For concentration compactness, see Lions~\cite[Lemma~I.1]{Lions}.
For the splitting of local and nonlocal terms, see Brezis and Lieb~\cite[Theorem~1]{BL}
and Moroz and Van Schaftingen~\cite[Lemma~2.4]{MVSground}, \cite[Lemma~9]{MVSLower}.

The influence of lower-order terms on critical problems goes back
to Brezis and Nirenberg \cite{BN}. Gao and Yang \cite{GaoYangBN}
studied the upper-critical Choquard analogue on bounded domains.
On bounded domains, Chen and Wang \cite{ChenWang} located blow-up
points under a gradient constraint, and Gao \cite{GaoAsymptotic}
obtained refined estimates for minimizing families. Cingolani, Yang
and Zhao \cite{CYZLeast} studied the concentration of least-energy
solutions, Cannone, Cingolani, Yang and Zhao \cite{CCYZ} analyzed
the spectrum of single-bubble solutions, and Squassina, Yang and
Zhao \cite{SYZ} proved local uniqueness by localized Poho\v zaev
identities. In $\R^3$ translation invariance allows us to fix the
center. The difficulty is to determine all admissible scales,
including those of solutions for which no energy bound is given.

Prescribing the mass leads to a different multiplicity question,
since the frequency is then a Lagrange multiplier. For local
equations with a Sobolev-critical power, Soave \cite{Soave} studied
normalized ground states and their stability. Wei and Wu
\cite{WeiWuNormalized} obtained mountain-pass solutions and sharp
asymptotic information. At the upper
critical Hartree exponent and for $2<q<2+4/N$ in dimension $N\ge3$,
Li \cite{LiNormalized} obtained a ground state and a second positive
normalized solution under a smallness condition on the mass and the
local coefficient. For the lower critical Hartree exponent in the
mass-supercritical setting, see Mo and Ma \cite{MoMaLowerCritical}.
Jeanjean, Zhang and Zhong \cite{JeanjeanZhangZhong} developed a
global continuation approach to prescribed mass. Here we first fix
the frequency. In Section~\ref{subsec:sq-scaling} we allow it to vary
and classify the real local minimizers at prescribed mass for unit
local coefficient. If $2<q<10/3$, then for all sufficiently small
masses the local minimizer is unique up to sign and translation.
The mass bound is independent of $p\in[3,\pc]$. If $10/3\le q<4$,
there is no local minimizer at any positive mass.

\subsection{Outline of the proof}\label{subsec:strategy}
\paragraph{The variational construction.}
For fixed $3\le p<\pc$ and $\lambda>0$, radial compactness and the HLS
inequality yield the Palais--Smale condition in Lemma~\ref{lem:PS}.
For the classification of positive solutions
of the conformally invariant scalar integral equation by the
method of moving planes, see Chen, Li and Ou~\cite{CLO}. For the critical Hartree
problem, Du and Yang \cite[Theorem~1.3]{DuYang} identify the
massless profiles. Giacomoni, Wei and Yang \cite{GWY} prove
nondegeneracy for $\alpha$ sufficiently close to three.
We use the result of Li, Liu, Tang and Xu
\cite[Theorem~1.4]{LLTX}, valid for every $0<\alpha<3$, to identify the full
linearized kernel as the translation and dilation modes. Thus,
once the center is fixed, dilation is the only kernel direction.
Lieb's sharp HLS inequality~\cite{Lieb} and the Bianchi--Egnell
estimate~\cite[Theorem]{BE} also give a quantitative bound on the distance to
the bubble family and a spectral gap transverse to it.

In dimension three the critical bubble decays like $|x|^{-1}$.
It has infinite mass and its $q$-th power fails to be integrable
for $q\le3$. For the finite-dimensional reduction
(cf.~D\'avila, del Pino and Guerra~\cite{DDG}), we work with the projection $P_\tau\in H^1$.
An estimate of $E_{p,\lambda}'(P_\tau)$ and the critical spectral
gap give a unique transverse correction, and
minimization in the scale variable produces a second local minimum on the
Nehari manifold. We obtain the third solution by a mountain-pass
argument on this manifold.
The local term in the reduced action is bounded in $C^2$ by
$C\eta\lambda A_q(\eta)$, where, in the notation of \eqref{eq:sigma0},
\[
 A_q(\eta)=
 \begin{cases}
  \eta^{1/\sigma_0(q)},&q\ne3,\\
  \sqrt\eta(1+|\log\eta|),&q=3 .
 \end{cases}
\]
Since the curvature of the unperturbed reduced action is of order
$\eta$, a sufficiently small fixed upper
bound on $\lambda A_q(\eta)$ preserves the minimum. This gives
\eqref{eq:window}, including the logarithmic factor at $q=3$.

We determine the action ordering and establish radial nondegeneracy
and index one for both minima. The minimax construction gives an
index bound for the third solution. For $3<q<4$ and $\lambda$
sufficiently large, a second critical scale of order
$\lambda^{-2/(4-q)}$ gives a solution of index two when $\eta$ is
sufficiently small. We also show that every positive solution is
radial after translation and that its negative eigenspace consists
of radial functions. The only nonradial zero modes are translations.

\paragraph{From three solutions to all positive solutions.}
In Sections~\ref{sec:mass-uniqueness} and~\ref{sec:profiles} we consider
arbitrary positive solutions $U_n$ with $\lambda_n\to\infty$ and
$3\le p_n\le\pc$, allowing $p_n\to\pc$ at any rate. We first center $U_n$ at
the origin. If the maxima remain bounded, the solutions eventually
lie on the small branch. For sequences outside this branch, we prove
that $p_n\to\pc$ and $H_n=U_n(0)\to\infty$. In the normalization
\[
 k_n=H_n^{-2(p_n-1)/(2+\alpha)},\qquad
 z_n(r)=H_n^{-1}U_n(k_n r),\qquad
 W(r)=\frac{b^2}{\sqrt{b^4+r^2}},
\]
we have $z_n\to W$ in $C^1_{\loc}(\R^3)$. Two distinct solutions
may concentrate at different scales. To exclude a second scale
within a single solution, we prove for all $2<q<4$ that
\[
 \lim_{L\to\infty}\limsup_{n\to\infty}
 \sup_{r\ge L} r^{a_{p_n}}z_n(r)=0,\qquad
 a_p=\frac{2+\alpha}{2(p-1)}.
\]

For $3\le q<4$, combining the Nehari and Poho\v zaev identities
(see Li, Ma and Zhang~\cite[Proposition~3.1]{LiMaZhang}) gives
\[
 \norm u_2^2=\frac{\pc-p}{2p}D_p(u)
             +\frac{6-q}{2q}\lambda\norm u_q^q.
\]
If the limiting local coefficient in the exterior equation is positive,
the mass identity gives an $L^q$ bound for the exterior limit.
Since $\int_0^1 r^{2-q}\dd r=\infty$ for $q\ge3$, this bound rules
out a $1/r$ singularity. Removability and the sign of the interaction
in the localized Poho\v zaev identity give the preceding decay estimate.
Control of the total source then yields $\norm{U_n-P_{b^2k_n}}_{H^1}\to0$.
Since the neighborhood in which we construct the correction shrinks
with the parameters, convergence in $H^1$ alone does not place $U_n$
in that neighborhood. We therefore fix the scale of $U_n$ and subtract
the amplitude and transverse equations for $U_n$ and the constructed
profile. The difference of their amplitude and transverse components
lies in the kernel of the averaged Hessian in these variables.
The averaged Hessian is uniformly invertible, so the profiles coincide.
Since we invert only in the amplitude and transverse variables, the
argument also applies at a double root of the scale equation.

\paragraph{Counting the scales for $3\le q<4$.}
For $3<q<4$, $W$ is bounded and $rW(r)\to b^2$, so $W^q$ is
integrable in $\R^3$ and its integral enters the leading scale equation.
The difference between the tails of the
critical bubble and its Yukawa projection determines the second
coefficient $D_{\alpha,q}$ in \eqref{eq:threshold-asymp}.
To count roots near the maximum we also need derivative estimates.
We estimate the third scale derivative of the corrected action
and the derivative of the scale equation with respect to the
rescaled exponent gap. The reduced equation is
therefore strictly concave in the scale near the transition, and
its maximum decreases strictly with the gap. The maximum vanishes
at exactly one parameter. The curvature at this point gives the
square-root separation of the scales and the $3/2$-power law for
the action difference.

At $q=3$ we split the integral of $z_n^3$ at a fixed $R>1$ and
at $1/k_n$, as in Ma~\cite[Lemma~3.9]{Ma}. Only $R<r<1/k_n$
contributes to the logarithmic term. With $\tau_n=b^2 k_n$ and
$\eta_n=\pc-p_n$, we obtain
\[
 1=s_*\frac{\eta_n}{\tau_n}
   + b\lambda_n\sqrt{\tau_n}\log(1/\tau_n)+o(1).
\]
We use a polynomial cubic term to differentiate the action three
times and recover positivity at the critical points. At the reference scale
$d_\lambda=(4b^2\lambda^2\ell_\lambda^2)^{-1}$, the logarithmic
coefficient in the scale equation is
\[
 b\lambda\sqrt{d_\lambda}\log(1/d_\lambda)
 =1+\frac{\mathcal L_\lambda+\log(2b)}{\ell_\lambda}.
\]
For $\chi>0$, $(t-\chi t^{3/2})'=1-\tfrac32\chi\sqrt t$ changes sign
at $t=4/(9\chi^2)$. Thus the maximum is $4/(27\chi^2)$.
Taking $\chi=b\lambda\sqrt{d_\lambda}\log(1/d_\lambda)$ gives
$\chi^{-2}=1-2\mathcal L_\lambda/\ell_\lambda+O(\ell_\lambda^{-1})$
in \eqref{eq:cubic-intro}. To decide the count in
Corollary~\ref{cor:cubic-corrected-count}, we also compute the constant
following the logarithm in the cubic integral and estimate the change
in the maximum caused by the remaining $t$-dependent term.

\paragraph{Prescribing the maximum for $2<q<3$.}
For $2<q<3$, both $1<r<1/k_n$ and $r>1/k_n$ contribute at order
$k_n^{q-3}$ to $\norm{z_n}_q^q$.
To compute the coefficient, we set
\[
 t_n=\lambda_n(k_nH_n)^{q-2},\qquad
 y_n(R)=\frac{R U_n(R)}{k_nH_n}=\frac{R}{k_n}z_n(R/k_n).
\]
Although $y_n(0)=0$, along a subsequence with $t_n\to t$ we obtain
\[
 \lim_{R\downarrow0}\lim_{n\to\infty}y_n(R)
 =\lim_{r\to\infty}rW(r)=b^2.
\]
The Green representation thus identifies the boundary value of
the exterior solution $y_t$ of \eqref{eq:outer}. The decay estimates
allow us to pass to the limit in the rescaled integral,
\[
 k_n^{3-q}\norm{z_n}_q^q
 \longrightarrow 4\pi\int_0^\infty R^{2-q}y_t(R)^q\dd R .
\]
Thus the exterior profile enters the leading coefficient.

Prescribing the maximum fixes $z(0)=1$. A variation of $z$ then
vanishes at the origin, whereas the radial dilation mode
$Z_W=W/2+rW'$ satisfies $Z_W(0)=1/2$. This removes the radial
kernel of the inner problem. In the exterior problem the boundary
value $b^2$ is fixed, so variations satisfy a homogeneous Dirichlet
condition. The invertibility of these two linearized problems gives
a uniform inverse as the scales separate. This proves uniqueness
of the correction at prescribed height and places every large peak
in the resulting family.

Along the same subsequence, the rescaled mass identity and the
equation for $y_t$ give
\[
 \frac{D_*}{2\pc}\frac{\eta_n}{k_n}
 =4\pi\int_0^\infty
 \left(y_t^2-\frac{6-q}{2q}tR^{2-q}y_t^q\right)\dd R+o(1)
 =-2\pi b^2 y_t'(0)+o(1).
\]
Since $s_*=D_*/(4\pi\pc b^2)$, we obtain
$\eta_n/k_n=e_0(t_n)+o(1)$, using the smooth extension of
\eqref{eq:defe} past $\tc$. The limiting graph for
$\lambda^{2/(q-2)}\eta$ is therefore $t^{2/(q-2)}e_0(t)$.
For $t>0$, the derivative of this graph has the sign of
$2e_0(t)/(q-2)+te_0'(t)$. This expression is positive at $0$,
negative at $\tc$, and has derivative
$qe_0'(t)/(q-2)+te_0''(t)<0$. Hence the graph has a unique maximum
in $(0,\tc)$.
For the exact curve $\lambda^{2/(q-2)}\eta=\theta_\lambda(t)$
we prove, for some $T>\tc$ sufficiently close to $\tc$, that
\[
 \max_{0\le j\le2}\sup_{0<t\le T}
 \left|(t\partial_t)^j\big(t^{-2/(q-2)}\theta_\lambda(t)-e_0(t)\big)\right|
 \longrightarrow0 .
\]
This controls the curve even as $t\downarrow0$. For each sufficiently
large $\lambda$, it increases from zero to a single maximum and then
decreases through zero. At $p=\pc$ only the zero on the decreasing
part represents a solution, since $t=\lambda(kH)^{q-2}>0$.

To find the second coefficient, we compare $rW(r)$ with its limit
$b^2$ at infinity. The integral
\[
 \int_0^\infty r^{2-q}\big[b^{2q}-(rW(r))^q\big]\dd r
\]
is finite and positive. Its negative is the coefficient of $k^{3-q}$
in the expansion of the normalized radial $q$-th moment. Since this
moment is subtracted from the mass term, the resulting correction
to $\eta_f$ in \eqref{eq:pf} is positive.

\paragraph{The variational characterization.}
For sufficiently large $\lambda$ and $p_f(\lambda)<p<\pc$,
radial nondegeneracy and Morse index one imply that $G$ and $B$
are strict local minima of $E_{p,\lambda}$ on $\N_{\rad}$.
The solution $T$ of Morse index two realizes the mountain-pass level
between them. For $2<q<3$ under \eqref{eq:window}, we obtain
\[
 c\eta\le E(T)-E(B)\le C\lambda^{-2/(q-2)}.
\]
The lower bound follows by estimating the energy on the boundary
of the concentrating neighborhood. A path on the Nehari manifold
gives the upper bound. To determine the leading term, we keep $p$
and $\lambda$ fixed and integrate the action derivative along the
family of profiles parametrized by their maximum between the two
solutions. Away from the turning point the limiting function
$t^{2/(q-2)}e_0(t)$ determines the rescaled gap. When the roots
coalesce, we retain the curve $\theta_\lambda$ in the integral
and estimate the error relative to the area between this curve
and the level $\lambda^{2/(q-2)}(\pc-p)$ with respect to $\dd t/t$.

\paragraph{A decay estimate in arbitrary dimension.}
One step in passing from local convergence to global estimates can
be formulated independently of the critical bubble.
In the appendix we consider normalized positive radial decreasing
solutions of $-\Delta z_n+k_n^2z_n=f_n+g_n$ in $\R^N$, $N\ge3$,
with $k_n\to0$. Under suitable tail and source hypotheses, we prove
\[
 z_n(r)\le C(1+r)^{2-N}\quad(r\ge0),\qquad
 z_n(r)\ge c r^{2-N}\quad(1\le r\le k_n^{-1}).
\]
Moreover, $g_n\to0$ in $L^1$ and local $L^1$ convergence of $f_n$
implies convergence in $L^1(\R^N)$. In dimension three it is this
control of the total source that yields the mass limit
$k_n\norm{z_n}_2^2\to2\pi b^4$
for $3\le q<4$. The proof uses Newton's formula and allows either
a pointwise bound on $f_n$ or a bound in terms of a Riesz potential.
The latter includes the range $1<p\le2$ specified in the proposition.

\paragraph{Organization.}
Section~\ref{sec:variational} gives the variational framework.
Section~\ref{sec:concentration} establishes the reduction near a
projected bubble, including the estimates needed when $\lambda$ varies.
Section~\ref{sec:multiplicity} constructs the three solutions in
\eqref{eq:window} and studies their spectra.
Section~\ref{sec:mass-uniqueness} establishes compactness and
identifies the small branch. Section~\ref{sec:profiles} determines
the possible concentration scales from the exterior behavior of
the solutions. In Section~\ref{sec:reductions} we prescribe either
the scale or the height of a concentrating solution.
Section~\ref{sec:classification} proves Theorem~\ref{thm:exact-count-main},
starting with the critical equation and then locating the unique
turning point of the subcritical branches.
Section~\ref{sec:identification} gives the asymptotics of the
action gap, proves the variational characterization in
Remark~\ref{rem:characterization} and treats the prescribed-mass problem.
Appendix~\ref{sec:optimal-decay} gives the decay estimate in arbitrary
dimension.

\section{Variational framework}\label{sec:variational}

We use the notation of Section~\ref{sec:intro} and write
$W^{k,r}=W^{k,r}(\R^3)$ unless another domain is specified.
Let $\Hh=H^1_{\rad}(\R^3)$, with inner product
$\ip{u}{v}_{\Hh}=\int(\nabla u\cdot\nabla v+uv)$.
In this section we take $3\le p<\pc$ unless the endpoint is
explicitly included. Thus $2<6p/(3+\alpha)<6$. In the bubble
construction in Sections~\ref{sec:concentration} and~\ref{sec:multiplicity}
we take $p$ sufficiently close to $\pc$ from below.
In Sections~\ref{sec:variational}--\ref{sec:multiplicity} we write
$E=E_{p,\lambda}$ for the positive-part truncation of \eqref{eq:energy}
and $\N$ for its radial Nehari manifold. Whenever both functionals
occur together we distinguish the truncation by a superscript $+$.
\begin{equation}\label{eq:plus-functional}
 E_{p,\lambda}(u)=\frac12\norm{u}_{\Hh}^2
  -\frac1{2p}D_p(u_+)-\frac\lambda q\int u_+^q,
 \qquad u_+=\max(u,0).
\end{equation}
The two actions agree on nonnegative functions and have the same
first and second derivatives at every positive function.

By the HLS and Sobolev inequalities, $E_{p,\lambda}\in C^2(H^1,\R)$.
We claim that on bounded subsets of $H^1$ the Hessian is uniformly
continuous in $u$, with a common modulus for $3\le p\le\pc$ and bounded $\lambda$.
To prove this, fix $M>0$ and suppose that
$\norm u_{H^1},\norm v_{H^1},|\lambda|\le M$.
For the local term, subadditivity when $2<q\le3$ and the mean value
theorem when $3<q<4$ give
\[
 |u_+^{q-2}-v_+^{q-2}|\le
 \begin{cases}
 |u-v|^{q-2},&2<q\le3,\\
 (q-2)(|u|+|v|)^{q-3}|u-v|,&3<q<4.
 \end{cases}
\]
Hence, by the H\"older and Sobolev inequalities,
\[
 \left|\lambda(q-1)\int (u_+^{q-2}-v_+^{q-2})hk\right|
 \le C_M\norm{u-v}_{H^1}^{\min\{1,q-2\}}\norm h_{H^1}\norm k_{H^1}.
\]
For the nonlocal term, let $r_\alpha=6/(3+\alpha)$ and $t_p=pr_\alpha$.
Since $2<t_p\le6$, interpolation gives
$\norm u_{t_p}\le C\norm u_{H^1}$ uniformly in $p$.
Lieb's bilinear HLS inequality gives
\begin{equation}\label{eq:HLS-bilinear}
 \left|\int(I_\alpha*f)g\right|
 \le C\norm f_{r_\alpha}\norm g_{r_\alpha}.
\end{equation}
Here $C$ depends only on $\alpha$. By H\"older's inequality,
\begin{equation}\label{eq:power-products}
 \norm{u_+^p}_{r_\alpha}=\norm{u_+}_{t_p}^p,\quad \norm{u_+^{p-1}h}_{r_\alpha} \le\norm
 u_{t_p}^{p-1}\norm h_{t_p}, \quad \norm{u_+^{p-2}hk}_{r_\alpha} \le\norm u_{t_p}^{p-2}\norm
 h_{t_p}\norm k_{t_p}.
\end{equation}
Consequently,
\[
 \left.\frac{\mathrm d}{\mathrm ds}\frac{D_p((u+sh)_+)}{2p}\right|_{s=0}
 =\int(I_\alpha*u_+^p)u_+^{p-1}h,
\]
and
\begin{equation}\label{eq:nonlocal-bilinear}
 \begin{aligned}
 \left.\frac{\partial^2}{\partial s\,\partial t}
       \frac{D_p((u+sh+tk)_+)}{2p}\right|_{s=t=0}
 &=(p-1)\int(I_\alpha*u_+^p)u_+^{p-2}hk\\
 &\quad+p\int(I_\alpha*(u_+^{p-1}h))u_+^{p-1}k.
 \end{aligned}
\end{equation}
Both terms are bounded by
$C\norm u_{H^1}^{2p-2}\norm h_{H^1}\norm k_{H^1}$.
Denote the bilinear form in \eqref{eq:nonlocal-bilinear} by $H_p(u)$.
For $r=p,p-1,p-2$ we have $r\ge1$ and
\[
 \norm{u_+^r-v_+^r}_{t_p/r}
 \le r(\norm u_{t_p}+\norm v_{t_p})^{r-1}\norm{u-v}_{t_p},
\]
with the factor of exponent zero interpreted as one. In fact, for $r>1$
we apply H\"older's inequality to
$r(|u|+|v|)^{r-1}|u-v|$, and for $r=1$ we use $|u_+-v_+|\le|u-v|$.
Taking differences one factor at a time in \eqref{eq:nonlocal-bilinear}
and applying \eqref{eq:HLS-bilinear}--\eqref{eq:power-products}, we obtain
\[
 \norm{H_p(u)-H_p(v)}_{\mathrm{op}}
 \le C(\norm u_{t_p}+\norm v_{t_p})^{2p-3}\norm{u-v}_{t_p}
 \le C_M\norm{u-v}_{H^1}.
\]
Since the quadratic term in \eqref{eq:plus-functional} has constant Hessian,
the two estimates yield
\[
 \norm{E_{p,\lambda}''(u)-E_{p,\lambda}''(v)}_{\mathrm{op}}
 \le C_M\bigl(\norm{u-v}_{H^1}+\norm{u-v}_{H^1}^{\min\{1,q-2\}}\bigr).
\]
This proves the claim. Here $\norm{\cdot}_{\mathrm{op}}$ denotes the
supremum over $\norm h_{H^1},\norm k_{H^1}\le1$.
The same formulas apply to sign-changing competitors.

Define
\begin{equation}\label{eq:Nehari}
 \N=\{u\in\Hh\setminus\{0\}:E_{p,\lambda}'(u)u=0\},
 \qquad N(u)=E_{p,\lambda}'(u)u.
\end{equation}
For $u\in\N$,
\begin{equation}\label{eq:Nidentity}
 \begin{gathered}
 \norm{u}_{\Hh}^2=D_p(u_+)+\lambda\norm{u_+}_q^q,\quad N'(u)u=-(2p-2)D_p(u_+)-\lambda(q-2)\norm{u_+}_q^q<0,\\
 E_{p,\lambda}(u)=\frac{p-1}{2p}D_p(u_+) +\frac{\lambda(q-2)}{2q}\norm{u_+}_q^q.
\end{gathered}
\end{equation}
Since $N(u)=\norm u_{\Hh}^2-D_p(u_+)-\lambda\norm{u_+}_q^q$ is $C^2$
and $N'(u)u<0$ by \eqref{eq:Nidentity}, the implicit function theorem
makes $\N$ a $C^2$ hypersurface. Moreover, testing
$E_{p,\lambda}'(u)=\mu N'(u)$ with $u\in\N$ gives
$0=\mu N'(u)u$, so $\mu=0$. Thus $\N$ is a natural constraint.
By \eqref{eq:Nidentity} and the HLS and Sobolev inequalities,
\[
 1=\frac{D_p(u_+)+\lambda\norm{u_+}_q^q}{\norm u_\Hh^2}
 \le C\big(\norm u_{\Hh}^{2p-2}+\lambda\norm u_{\Hh}^{q-2}\big)
 \qquad(u\in\N).
\]
Since $p,q>2$, $\inf_{\N}\norm u_\Hh>0$. Hence $\N$ is closed
by continuity of $N$ and thus complete.

We define the \emph{ground-state level} by
\begin{equation}\label{eq:ground-level}
 m_{p,\lambda}=\inf_{u\in\N}E_{p,\lambda}(u),
\end{equation}
also for $p=\pc$. To compare $m_{p,\lambda}$ with the action of any
nonzero solution, we rearrange and then project onto $\N$ along a ray.
The next lemma gives this projection.

\begin{lemma}\label{lem:fiber}
Let $3\le p\le\pc$ and $z\in\Hh$ with $z_+\ne0$. Then there is a unique $t(z)>0$
such that $t(z)z\in\N$, the map $z\mapsto t(z)$ is $C^1$, and
\[
 E(t(z)z)>E(tz)
 \qquad(t>0,\ t\ne t(z)).
\]
\end{lemma}
\begin{proof}
For $z\in\Hh$ with $z_+\ne0$ and $t>0$, homogeneity gives
\begin{align*}
 E(tz)&=\frac{t^2}{2}\norm z_\Hh^2-\frac{t^{2p}}{2p}D_p(z_+)
              -\frac{\lambda t^q}{q}\norm{z_+}_q^q,\\
 H(t;z):=\frac1t\frac{\dd}{\dd t}E(tz)
 &=\norm z_\Hh^2-t^{2p-2}D_p(z_+)-\lambda t^{q-2}\norm{z_+}_q^q .
\end{align*}
Since $p,q>2$ and $z_+\ne0$,
\[
 \partial_tH(t;z)=-(2p-2)t^{2p-3}D_p(z_+)
                   -\lambda(q-2)t^{q-3}\norm{z_+}_q^q<0.
\]
Since $H(0+;z)=\norm z_\Hh^2>0$ and $\lim_{t\to\infty}H(t;z)=-\infty$, there is
a unique zero $t(z)$. Hence
\[
 N(t(z)z)=t(z)^2H(t(z);z)=0,\qquad
 (t-t(z))\frac{\dd}{\dd t}E(tz)=(t-t(z))tH(t;z)<0\quad(t\ne t(z)).
\]
Thus $t(z)z\in\N$ and $t(z)$ is the unique maximizer.
By \eqref{eq:power-products}, $(t,z)\mapsto H(t;z)$ is $C^1$ on
$(0,\infty)\times\{z\in\Hh:z_+\ne0\}$. Since $\partial_tH(t(z);z)<0$,
the implicit function theorem gives $t\in C^1$. For $c>0$ we have
\[
 H(t;cz)=c^2 H(ct;z),\qquad t(cz)=t(z)/c,\qquad t(u)=1\quad(u\in\N).
\]
Thus $z\mapsto t(z)z$ is a $C^1$ parametrization of $\N$ on
$\mathbb S_+=\{z\in\Hh:\norm z_\Hh=1,\ z_+\ne0\}$, with inverse
$u\mapsto u/\norm u_\Hh$.
\end{proof}

\begin{remark}\label{rem:nehari-comparison}
For $3\le p\le\pc$, write $E_0$ and $E_+$ for \eqref{eq:energy}
and \eqref{eq:plus-functional}, respectively. The continuous maps
\[
 \N_{\rad}\ni u\longmapsto |u|\in\N,\qquad
 \N\ni v\longmapsto t(|v|)|v|\in\N_{\rad}
\]
fix nonnegative functions on either manifold. Since
$\norm{|u|}_\Hh=\norm u_\Hh$, Lemma~\ref{lem:fiber} gives
\[
 E_+(|u|)=E_0(u),\qquad
 E_0(t(|v|)|v|)=\max_{r>0}E_0(rv)
     \le\max_{r>0}E_+(rv)=E_+(v).
\]
Since both maps are continuous and fix the endpoints, each sends
admissible paths to admissible paths without increasing the maximum
action. Taking the infimum in each direction gives equality of the
two mountain-pass levels.
A strictly positive continuous local minimizer $B$ on $\N$ is also
a local minimizer on $\N_{\rad}$, with strictness preserved.
In fact, strict minimality gives $|u|=B$ in the case of equality near $B$.
Since $u/B\in H^1_{\rm loc}$ and $(u/B)^2=1$, we get $\nabla(u/B)=0$ a.e.
Thus $u=\pm B$, and $\norm{u-B}_\Hh<2\norm B_\Hh$ gives $u=B$.
\end{remark}

The following lemma establishes the radial Palais--Smale condition needed
for the variational construction.

\begin{lemma}\label{lem:PS}
Fix $3\le p<\pc$ and $\lambda>0$. Then $E|_\N$ satisfies the Palais--Smale condition at every
finite level. Every constrained critical point is a positive
solution of \eqref{eq:problem}.
\end{lemma}
\begin{proof}
We have seen that $\delta_{p,\lambda}:=\inf_{u\in\N}\norm u_\Hh>0$.
Since $2p>q>2$, we have
$\frac{p-1}{2p}>\frac{q-2}{2q}>0$ and $2p-2>q-2$.
Thus \eqref{eq:Nidentity} gives, with $c=(q-2)/(2q)$,
\begin{equation}\label{eq:Nquantitative}
 E_{p,\lambda}(u)\ge c\norm u_\Hh^2,
 \qquad -N'(u)u\ge c\norm u_\Hh^2.
\end{equation}
Thus for any Palais--Smale sequence $(u_n)$ at a finite level,
$0<\delta_{p,\lambda}\le\norm{u_n}_\Hh\le(E_{p,\lambda}(u_n)/c)^{1/2}=O(1)$.
Projecting $E_{p,\lambda}'(u_n)$ onto the normal line of $\N$ gives
$E_{p,\lambda}'(u_n)=\mu_nN'(u_n)+e_n$ with $e_n\to0$ in $\Hh^*$.
Since $0=E_{p,\lambda}'(u_n)u_n=\mu_nN'(u_n)u_n+e_n(u_n)$,
\eqref{eq:Nquantitative} gives
\[
 |\mu_n|=\frac{|e_n(u_n)|}{-N'(u_n)u_n}
 \le\frac{\norm{e_n}_{\Hh^*}}{c\norm{u_n}_\Hh}
 \le\frac{\norm{e_n}_{\Hh^*}}{c\delta_{p,\lambda}}
 \longrightarrow0,
\]
and \eqref{eq:power-products} gives $\norm{N'(u_n)}_{\Hh^*}\le C$.
Hence $\norm{E_{p,\lambda}'(u_n)}_{\Hh^*}\le C|\mu_n|+\norm{e_n}_{\Hh^*}\to0$.

Passing to a subsequence, we have $u_n\rightharpoonup u$ in $\Hh$.
By local compactness and Strauss's radial lemma,
$H^1_{\rad}$ embeds compactly into $L^s$ for $2<s<6$. Hence
$u_n\to u$ in $L^{t_p}$ and $L^q$. The power inequality gives
\[
 \norm{(u_n)_+^p-u_+^p}_{r_\alpha}
 \le C(\norm{u_n}_{t_p}+\norm u_{t_p})^{p-1}
                      \norm{u_n-u}_{t_p}\longrightarrow0,
\]
and $(u_n)_+^{p-1}\to u_+^{p-1}$ in $L^{t_p/(p-1)}$. For $\norm h_{H^1}\le1$,
the HLS and H\"older inequalities give
\begin{align*}
 &\left|\int\big[(I_\alpha*(u_n)_+^p)(u_n)_+^{p-1}-(I_\alpha*u_+^p)u_+^{p-1}\big]h\right|\\
 &\quad\le C\big(\norm{(u_n)_+^p-u_+^p}_{r_\alpha}\norm{(u_n)_+^{p-1}h}_{r_\alpha}
        +\norm{u_+^p}_{r_\alpha}\norm{((u_n)_+^{p-1}-u_+^{p-1})h}_{r_\alpha}\big)\\
 &\quad\le C\big(\norm{(u_n)_+^p-u_+^p}_{r_\alpha}
       +\norm{(u_n)_+^{p-1}-u_+^{p-1}}_{t_p/(p-1)}\big)\norm h_{t_p}=o(1).
\end{align*}
Likewise,
\[
 \left|\int((u_n)_+^{q-1}-u_+^{q-1})h\right|
 \le C(\norm{u_n}_q+\norm u_q)^{q-2}\norm{u_n-u}_q\norm h_q=o(1).
\]
Since both estimates are uniform for $\norm h_{H^1}\le1$, the
nonlinear terms converge in $\Hh^*$. As $(-\Delta+1)^{-1}:\Hh^*\to\Hh$
is continuous and
\[
 u_n=(-\Delta+1)^{-1}\bigl((I_\alpha*(u_n)_+^p)(u_n)_+^{p-1}
                         +\lambda (u_n)_+^{q-1}+o_{\Hh^*}(1)\bigr),
\]
we obtain
$u_n\to u$ in $\Hh$. Since $\N$ is closed in $\Hh$ and
bounded away from zero, $u\in\N$ and $u\ne0$.

As $\N$ is a natural constraint, every constrained critical point
satisfies $E_{p,\lambda}'(u)=0$ on $\Hh$. Since $u$ is radial and
the action is rotation invariant, averaging over $SO(3)$ with its
normalized Haar measure gives
\[
 \bar\varphi(x)=\int_{SO(3)}\varphi(Rx)\dd R\in\Hh,\qquad
 E_{p,\lambda}'(u)\varphi=E_{p,\lambda}'(u)\bar\varphi=0
 \quad(\varphi\in H^1).
\]
Taking $\varphi=-u_-$, where $u_-=\max\{-u,0\}$, we obtain
$0=E_{p,\lambda}'(u)(-u_-)=\norm{u_-}_{H^1}^2$.
Thus $u\ge0$ and $u\not\equiv0$. Choose $R>0$ so that
$h=\mathbf1_{B_R}\min\{1,\lambda u^{q-1}\}$ is nonzero. Then
\[
 w(x)=\int_{B_R}\frac{e^{-|x-y|}}{4\pi|x-y|}h(y)\dd y>0,\qquad
 (-\Delta+1)(u-w)\ge0 .
\]
Since $h\in L^2$, we have $w\in H^2$. Testing the inequality
with $(w-u)_+$ gives $\norm{(w-u)_+}_{H^1}^2\le0$. Hence $u\ge w>0$
almost everywhere.
\end{proof}

The following lemma supplies the regularity and positivity needed for
the integral identities and comparison arguments.

\begin{lemma}\label{lem:regularity}
Let $u$ be a nonzero nonnegative weak solution of \eqref{eq:problem}
in the present subcritical range. Then
\[
 u\in C(\R^3)\cap L^\infty,\qquad u>0,\qquad
 \lim_{|x|\to\infty}u(x)=0,
\]
and $u(x)\le Ce^{-c|x|}$ for $|x|\ge R$, with some $C,c,R>0$.
\end{lemma}
\begin{proof}
Write the equation in the form
\[
 (-\Delta+1)u=Vu,\qquad
 V=(I_\alpha*u^p)u^{p-2}+\lambda u^{q-2}=:V_1+V_2\ge0 .
\]
By the HLS and H\"older inequalities,
\[
 \norm{V_1}_{r_1}\le C\norm u_{t_p}^p\norm u_6^{p-2},\quad
 \norm{V_2}_{r_2}=\lambda\norm u_6^{q-2},\qquad
 r_1=\frac6{p+1-\alpha}>\frac32,\quad r_2=\frac6{q-2}>\frac32.
\]
For $M>0$ put $V_{\le M}=\sum_{i=1}^2\min\{V_i,M\}$ and
$V_{>M}=V-V_{\le M}$. Then
\[
 \norm{V_{\le M}}_\infty\le2M,\qquad
 \norm{V_{>M}}_{3/2}
 \le\sum_{i=1}^2\left(M^{3/2-r_i}\norm{V_i}_{r_i}^{r_i}\right)^{2/3}
 \longrightarrow0\quad(M\to\infty).
\]
Following the iteration of Brezis and Kato~\cite[proof of Theorem~2.3(b)]{BK}, we
fix $\beta\ge1$ with $u\in L^{2\beta}$. Test with
$u\min\{u,L\}^{2\beta-2}$ and put $v_L=u\min\{u,L\}^{\beta-1}$.
The Sobolev inequality gives
\[
 \norm{v_L}_6^2\le C\beta^2\bigl(2M\norm{v_L}_2^2+
 \norm{V_{>M}}_{3/2}\norm{v_L}_6^2\bigr).
\]
Choose $M=M(\beta)$ so that $C\beta^2\norm{V_{>M}}_{3/2}\le1/2$.
Absorbing the last term and letting $L\to\infty$ gives
$\norm u_{6\beta}\le C_\beta\norm u_{2\beta}$.
Iteration and interpolation yield $u\in L^r$ for $2\le r<\infty$.

Take $m>3/\alpha$ and $m'=m/(m-1)$. Since $(3-\alpha)m'<3$,
\begin{align*}
 \norm{I_\alpha*u^p}_\infty
 &\le \norm{I_\alpha}_{L^{m'}(B_1)}\norm u_{pm}^p
       +\norm{I_\alpha}_{L^\infty(\R^3\setminus B_1)}\norm u_p^p<\infty,\\
 \norm u_{H^2}
 &\le C\norm{Vu}_2
 \le C\big(\norm{I_\alpha*u^p}_\infty\norm u_{2(p-1)}^{p-1}
               +\lambda\norm u_{2(q-1)}^{q-1}\big)<\infty .
\end{align*}
By the Sobolev embedding, $u$ is uniformly continuous. Since $u\in L^2$,
we get $u(x)\to0$ as $|x|\to\infty$. Since $Vu\ge0$ and $Vu\not\equiv0$,
$u=G_1*(Vu)>0$, where $G_1(x)=e^{-|x|}/(4\pi|x|)$.
Since $V(x)\to0$ as $|x|\to\infty$, choose $R\ge1$ so that
$V\le1/2$ on $\Omega=\R^3\setminus\overline{B_R}$. For $r=|x|$ set
\[
 \Psi(r)=\frac Rr e^{-(r-R)/\sqrt2}\max_{|y|=R}u(y).
\]
Then $(-\Delta+\tfrac12)\Psi=0$ on $\Omega$ and $u\le\Psi$ on
$\partial\Omega$. Testing with $w=(u-\Psi)^+\in H^1_0(\Omega)$ yields
\[
 \int_\Omega\left(|\nabla w|^2+\tfrac12w^2\right)
 =\int_\Omega(V-\tfrac12)uw\le0,\qquad
 u(x)\le\Psi(|x|)\le Ce^{-|x|/\sqrt2}\quad(x\in\Omega).
\]
The exponential bound on $\Omega$ and local boundedness imply
$u\in L^r$ for $1\le r<2$. Local elliptic regularity supplies the
differentiability needed for the integral identities.
\end{proof}

The next lemma constructs a ground state whose action tends to zero as
$\lambda\to\infty$.

\begin{lemma}\label{lem:ground}
Let $3\le p<\pc$ and $\lambda>0$, or let $p=\pc$ and $\lambda$ be
sufficiently large. Then $m_{p,\lambda}$ is attained by a positive
radial ground state, and
\begin{equation}\label{eq:ground-bound}
 0<m_{p,\lambda}\le C\lambda^{-2/(q-2)}.
\end{equation}
Here $C=C(\alpha,q)$ is independent of $p$. For some $\Lambda=\Lambda(\alpha,q)$,
$\lambda\ge\Lambda$ implies $m_{p,\lambda}<c_*/4$ for every $3\le p\le\pc$.
\end{lemma}
\begin{proof}[Proof for $p<\pc$ and comparison for $3\le p\le\pc$]
We first treat the subcritical case and prove the comparison up to
$p=\pc$. We give the \hyperlink{endpoint-attainment}{proof of attainment at the endpoint}
separately, using the rescaling of the small ground state.
By \eqref{eq:Nidentity}, $E(u)\ge
\min\{(p-1)/(2p),(q-2)/(2q)\}\norm u_\Hh^2$ on $\N$.
Since $\inf_\N\norm u_\Hh>0$, we have $m_{p,\lambda}>0$ even at $p=\pc$.
For $p<\pc$, since $\N$ is complete, Ekeland's variational principle
gives $u_n\in\N$ with
\[
 m_{p,\lambda}\le E_{p,\lambda}(u_n)\le m_{p,\lambda}+n^{-1},
 \qquad \norm{(E_{p,\lambda}|_{\N})'(u_n)}_{(T_{u_n}\N)^*}\le n^{-1}.
\]
In particular $c\norm{u_n}_\Hh^2\le m_{p,\lambda}+n^{-1}$.
By Lemma~\ref{lem:PS}, after extraction,
\[
 u_n\to u\ \text{in }\Hh,\qquad u\in\N,\qquad
 E_{p,\lambda}'(u)=0,\qquad E_{p,\lambda}(u)=m_{p,\lambda}.
\]
Lemma~\ref{lem:regularity} gives positivity, continuity and decay.

For the upper bound fix a radial $\psi\in C_c^\infty(\R^3)$, $\psi\ge0$,
$\psi\ne0$. Discarding the negative nonlocal term gives
\[
 m_{p,\lambda}\le\max_{t>0}E(t\psi)
 \le\max_{t>0}\left\{\frac{t^2}{2}\norm\psi_{H^1}^2
              -\frac{\lambda t^q}{q}\norm\psi_q^q\right\}
 =C_\psi\lambda^{-2/(q-2)}.
\]
The last maximum is attained at
$t=(\norm\psi_{H^1}^2/(\lambda\norm\psi_q^q))^{1/(q-2)}$, whence
\[
 C_\psi=\left(\frac12-\frac1q\right)
            \left(\frac{\norm\psi_{H^1}}{\norm\psi_q}\right)^{2q/(q-2)}.
\]
Choose $\Lambda$ so that $C_\psi\Lambda^{-2/(q-2)}<c_*/4$.
Then for $\lambda\ge\Lambda$ and $3\le p\le\pc$,
\[
 0<m_{p,\lambda}\le C_\psi\lambda^{-2/(q-2)}
 \le C_\psi\Lambda^{-2/(q-2)}<c_*/4,
\]
as claimed in \eqref{eq:ground-bound}.

For the comparison let $3\le p\le\pc$. Write $E_0$ for \eqref{eq:energy}
and $E_+$ for \eqref{eq:plus-functional} on $H^1$. For $F=E_0$ or $E_+$ set
\[
 \N_{\mathrm{full}}(F)=\{v\in H^1\setminus\{0\}:F'(v)v=0\}.
\]
If $v\in\N_{\mathrm{full}}(F)$ and $v^*$ is the symmetric decreasing
rearrangement of $|v|$, the P\'olya--Szeg\H{o} and Riesz rearrangement inequalities give
\[
 \norm{\nabla v^*}_2\le\norm{\nabla v}_2,\qquad
 \norm{v^*}_r=\norm v_r\quad(r=2,q),\qquad D_p(v^*)\ge D_p(v)\ge D_p(v_+).
\]
Thus $E_+(tv^*)\le E_0(tv)\le E_+(tv)$ for $t>0$.
Since $F'(v)v=0$ and $t^{-1}\frac{\dd}{\dd t}F(tv)$ is strictly decreasing
as in Lemma~\ref{lem:fiber}, $F(tv)$ attains its maximum at $t=1$.
Applying the lemma to $v^*$ gives
\[
 m_{p,\lambda}\le\max_{t>0}E_+(tv^*)\le\max_{t>0}F(tv)=F(v).
\]
Every nonzero solution belongs to $\N_{\mathrm{full}}(E_0)$.
A positive radial minimizer on $\N$ attains equality for both choices
of $F$ and is therefore a ground state.
\end{proof}

\section{Local analysis near the critical bubble}\label{sec:concentration}
The residual estimate and the spectral gap control the correction to
the projected bubble. The reduced energy then determines its scale.

\subsection{The projected bubble and its energy expansion}\label{sec:projection}

Set
\begin{equation}\label{eq:bubble}
 B_\tau(x)=\frac{b\sqrt\tau}{\sqrt{\tau^2+|x|^2}},
 \qquad B=B_1,\quad \tau>0.
\end{equation}
The sharp HLS identity (see Gao and Yang~\cite[Proposition~1.1]{GaoYangBN}) gives
$I_\alpha*(1+|x|^2)^{-(3+\alpha)/2}
=3b^{2-2\pc}(1+|x|^2)^{-(3-\alpha)/2}$.
Thus
\begin{equation}\label{eq:critical-equation}
 -\Delta B_\tau=(I_\alpha*B_\tau^{\pc})B_\tau^{\pc-1}
 =:f_\tau
 =\frac{3b\tau^{5/2}}{(\tau^2+|x|^2)^{5/2}}.
\end{equation}
In particular,
\begin{equation}\label{eq:bubble-integrals}
 \int |\nabla B_\tau|^2=D_{\pc}(B_\tau)=D_*=
 \frac{3\pi^2b^2}{4},\qquad \int f_\tau=4\pi b\sqrt\tau.
\end{equation}

The bubble is not in $L^2(\R^3)$. We therefore define its
\emph{massive projection} by
\begin{equation}\label{eq:projected}
 P_\tau=(-\Delta+1)^{-1}f_\tau=G_1*f_\tau,
 \qquad G_1(x)=\frac{e^{-|x|}}{4\pi|x|},
 \qquad R_\tau=B_\tau-P_\tau.
\end{equation}

The following lemma quantifies the projection error and
separates the inner bubble profile from the outer tail, whose
bound contains both exponential and algebraic terms.

\begin{lemma}\label{lem:projection}
Let $0<\tau<1$. Then $P_\tau\in H^1_{\rad}$ and
\begin{equation}\label{eq:Rbound}
 0<P_\tau\le B_\tau,\qquad
 0\le R_\tau\le\min(B_\tau,b\sqrt\tau),\qquad
 \norm{R_\tau}_6+\norm{\nabla R_\tau}_2=O(\sqrt\tau).
\end{equation}
For $r\ge1$,
\begin{equation}\label{eq:Ptail}
 P_\tau(r)\le C\sqrt\tau\frac{e^{-r/2}}r
                      +C\tau^{5/2}r^{-5}.
\end{equation}
Moreover,
\begin{align}\label{eq:mass-projection}
 \norm{P_\tau}_{H^1}^2&=D_*-4\pi b^2\tau+o(\tau),\\
 M(P_\tau)&=2\pi b^2\tau+o(\tau).\label{eq:mass-leading}
\end{align}

With $Z_\tau=\tau\partial_\tau P_\tau$,
\[
 \sup_{0<\tau<1}\max_{1\le j\le4}
       \norm{(\tau\partial_\tau)^jP_\tau}_{H^1}<\infty,
\]
and, as $\tau\downarrow0$,
\begin{equation}\label{eq:projected-scaled}
 \sqrt\tau P_\tau(\tau\cdot)\to B,\qquad
 \sqrt\tau Z_\tau(\tau\cdot)\to Z:=-\tfrac12B-y\cdot\nabla B
 \quad\text{in }D^{1,2}.
\end{equation}
\end{lemma}
\begin{proof}
Let $G_0(x)=(4\pi|x|)^{-1}$ be the Newton kernel.
Since $f_\tau\in L^{6/5}$, the Sobolev inequality gives
$|\int f_\tau h|\le C\norm{f_\tau}_{6/5}\norm{\nabla h}_2$
for $h\in D^{1,2}$. Thus $-\Delta u=f_\tau$ has a unique weak
solution in $D^{1,2}$ by the Lax--Milgram theorem.
Its Newton potential $G_0*f_\tau$ coincides with $B_\tau$ by
\eqref{eq:critical-equation} and \eqref{eq:bubble-integrals}.
Likewise, $G_1*f_\tau$ is the unique $H^1$ solution of
$(-\Delta+1)u=f_\tau$. Both factors are radial, so their convolution is radial.
Since $0<1-e^{-r}\le r$ for $r>0$,
the difference $H=G_0-G_1$, extended by $H(0)=1/(4\pi)$,
satisfies $0\le H\le1/(4\pi)$. Positivity of $G_1$ and $f_\tau$
and the second identity in \eqref{eq:bubble-integrals} give
\[
 0\le R_\tau=H*f_\tau\le\frac1{4\pi}\int f_\tau=b\sqrt\tau,
 \qquad 0<P_\tau\le B_\tau .
\]
For $r=|x|\ge1$, the inequality $|y|\le r/2$ implies
$|x-y|\ge r/2$. On the complementary region we use
$f_\tau(y)\le C\tau^{5/2}r^{-5}$ from \eqref{eq:critical-equation}.
Splitting the convolution accordingly gives
\[
 \begin{aligned}
 \int_{|y|\le r/2}G_1(x-y)f_\tau(y)\dd y
 &\le C\frac{e^{-r/2}}r\int f_\tau
 \le C\sqrt\tau\,\frac{e^{-r/2}}r,\\
 \int_{|y|> r/2}G_1(x-y)f_\tau(y)\dd y
 &\le C\tau^{5/2}r^{-5}\int G_1=C\tau^{5/2}r^{-5}.
 \end{aligned}
\]
Adding these estimates proves \eqref{eq:Ptail}. Both terms are
square integrable for $r\ge1$, while $P_\tau\le B_\tau$ gives
square integrability on the unit ball for each fixed $\tau>0$.

The scaling $f_\tau(\tau z)=\tau^{-5/2}f_1(z)$ gives
\begin{equation}\label{eq:R-inner-kernel}
 \frac{R_\tau(\tau y)}{\sqrt\tau}
   =\int H(\tau(y-z))f_1(z)\dd z
   \longrightarrow \frac1{4\pi}\int f_1=b
\end{equation}
by the dominated convergence theorem, as $f_1\in L^1$, $H$ is bounded and the
quotient is at most $b$. The same change of variables yields
\begin{equation}\label{eq:cross-leading}
 \frac1\tau\int f_\tau R_\tau
 =\int f_1(y)\frac{R_\tau(\tau y)}{\sqrt\tau}\dd y
 \longrightarrow b\int f_1=4\pi b^2,
\end{equation}
and testing $(-\Delta+1)P_\tau=f_\tau$ with $P_\tau$ gives
\[
 \norm{P_\tau}_{H^1}^2
 =\int f_\tau(B_\tau-R_\tau)
 =D_*-4\pi b^2\tau+o(\tau),
\]
which is \eqref{eq:mass-projection}.

For the mass we use that the rescaled source is an approximate identity.
With
\[
 \phi=\frac{f_1}{4\pi b},\qquad
 \phi_\tau(x)=\tau^{-3}\phi(x/\tau),\qquad \int\phi=1,
\]
one has $\tau^{-1/2}P_\tau=4\pi b(G_1*\phi_\tau)$, and since
$G_1\in L^2(\R^3)$, translation continuity and Minkowski's inequality give
\[
 \norm{G_1*\phi_\tau-G_1}_2
 \le\int\phi(z)\norm{G_1(\cdot-\tau z)-G_1}_2\dd z
 \longrightarrow0,
\]
the integrand being dominated by $2\norm{G_1}_2\phi(z)$. Hence
$\tau^{-1/2}P_\tau\to be^{-r}/r$ in $L^2$ and
\[
 \frac{M(P_\tau)}\tau\longrightarrow
 4\pi b^2\int_0^\infty e^{-2r}\dd r=2\pi b^2 .
\]

Testing both equations with $P_\tau\in H^1\subset D^{1,2}$ gives
$\int\nabla B_\tau\cdot\nabla P_\tau=\int f_\tau P_\tau
=\norm{P_\tau}_{H^1}^2$. Expanding the square and using
\eqref{eq:mass-projection} and \eqref{eq:mass-leading}, we obtain
\[
 \norm{\nabla R_\tau}_2^2
 =D_*-2\int\nabla B_\tau\cdot\nabla P_\tau+\norm{\nabla P_\tau}_2^2
 =D_*-\norm{P_\tau}_{H^1}^2-M(P_\tau)
 =2\pi b^2\tau+o(\tau).
\]
The Sobolev inequality now yields
$\norm{R_\tau}_6\le C\norm{\nabla R_\tau}_2=O(\sqrt\tau)$.

Set $D_\tau=\tau\partial_\tau$ and $w=\tau^2/(\tau^2+r^2)$, where
$r=|x|$. By \eqref{eq:critical-equation},
\[
 f_\tau(x)=\tau^{-5/2}f_1(x/\tau)
 =\frac{3b\tau^{5/2}}{(\tau^2+r^2)^{5/2}},\qquad
 \frac{D_\tau f_\tau}{f_\tau}=\frac52-5w,\qquad D_\tau w=2w(1-w).
\]
If $D_\tau^jf_\tau=p_j(w)f_\tau$, the product rule gives
\[
 p_0=1,\qquad p_{j+1}(w)=2w(1-w)p_j'(w)+p_1(w)p_j(w),
 \qquad p_1(w)=\tfrac52-5w.
\]
For example, $p_2=p_1^2-10w(1-w)$ and
$p_3=p_1^3-30w(1-w)p_1-20w(1-w)(1-2w)$.
By induction each $p_j$ is a polynomial, so both $p_j$ and its
derivative are bounded on $[0,1]$. Since $0\le w\le1$,
we have $|D_\tau^jf_\tau|\le C_j f_\tau$ for $0\le j\le4$,
with $C_j$ independent of $x$ and $\tau$.
For $\tau/2\le\sigma\le2\tau$ the explicit formula gives
$f_\sigma\le C f_\tau$. The preceding bounds therefore justify
differentiation under each convolution by the dominated convergence theorem.
In particular, for $g=D_\tau^jf_\tau$,
\[
 D_\tau^j B_\tau=G_0*g,\qquad D_\tau^j P_\tau=G_1*g,\qquad
 D_\tau^j R_\tau=H*g.
\]
The three kernels are nonnegative. For instance,
$|G_1*g|\le G_1*|g|\le C_jG_1*f_\tau=C_jP_\tau$.
Applying this argument to each kernel yields
\[
 |D_\tau^j B_\tau|\le C_jB_\tau,\qquad
 |D_\tau^j P_\tau|\le C_jP_\tau,\qquad
 |D_\tau^j R_\tau|\le C_jR_\tau .
\]
By \eqref{eq:mass-leading} we obtain
\[
 \norm{D_\tau^jP_\tau}_2^2
 \le C_j^2 M(P_\tau)=2\pi b^2 C_j^2\tau+o(\tau).
\]
For the full interval $0<\tau<1$, Young's inequality and
\eqref{eq:bubble-integrals} give
\[
 \norm{D_\tau^jP_\tau}_1+\norm{D_\tau^jP_\tau}_2
 \le C_j(\norm{G_1}_1+\norm{G_1}_2)\norm{f_\tau}_1
 \le C_j'\sqrt\tau .
\]

Subtracting the two equations gives $-\Delta D_\tau^j R_\tau=D_\tau^jP_\tau$.
By scaling, $\norm g_{6/5}\le C_j\norm{f_1}_{6/5}$. Thus
$G_0*g\in D^{1,2}$ and $G_1*g\in H^1$ by Sobolev duality.
Testing the two equations and adding yields
\begin{align*}
 \norm{\nabla D_\tau^j B_\tau}_2^2+\norm{D_\tau^jP_\tau}_{H^1}^2
 &=\int g(D_\tau^j B_\tau+D_\tau^jP_\tau)\\
 &\le C\norm g_{6/5}
 \big(\norm{\nabla D_\tau^j B_\tau}_2+\norm{D_\tau^jP_\tau}_{H^1}\big).
\end{align*}
Hence both norms are bounded by $C\norm g_{6/5}\le C_j'$.
Thus $D_\tau^jR_\tau\in D^{1,2}$ and
$\norm{D_\tau^jP_\tau}_{6/5}\le
\norm{D_\tau^jP_\tau}_1^{2/3}\norm{D_\tau^jP_\tau}_2^{1/3}$.
By density we may use the indicated test function. From the relative
bounds above and $\norm{R_\tau}_\infty\le b\sqrt\tau$ we obtain
\begin{equation}\label{eq:projection-basic-bounds}
 \norm{\nabla D_\tau^jR_\tau}_2^2
 =\int D_\tau^jP_\tau\,D_\tau^jR_\tau
 \le C_j\norm{P_\tau}_1\norm{R_\tau}_\infty\le C_j\tau .
\end{equation}

We can also deduce \eqref{eq:projection-basic-bounds} from
\eqref{eq:cross-leading}. With the unitary Fourier transform, for $\xi\ne0$,
\[
 \widehat{H*g}(\xi)=m(\xi)\widehat g(\xi),\qquad
 m(\xi)=\frac1{|\xi|^2}-\frac1{1+|\xi|^2}
       =\frac1{|\xi|^2(1+|\xi|^2)} .
\]
Since $|\xi|^2m(\xi)=1/(1+|\xi|^2)\le1$, we have
$|\xi|^2m(\xi)^2\le m(\xi)$. Since $g\in L^1\cap L^2$, we have
$\widehat g\in L^\infty\cap L^2$. Using $m(\xi)\le|\xi|^{-2}$ on $B_1$
and $m\le1$ outside $B_1$, we get $m|\widehat g|^2\in L^1(\R^3)$.
Parseval's identity gives
\[
 \norm{\nabla D_\tau^jR_\tau}_2^2
 =\int |\xi|^2 m(\xi)^2|\widehat g(\xi)|^2\dd\xi
 \le\int m(\xi)|\widehat g(\xi)|^2\dd\xi
 =\int g(H*g).
\]
For the last equality one may first restrict the multiplier to
$\varepsilon<|\xi|<\varepsilon^{-1}$. By the integrable bound above,
the resulting potentials converge to $H*g$ in $D^{1,2}$ and hence
in $L^6$. As $g\in L^{6/5}$, the pairings converge as well.
Finally, $H\ge0$, $|g|\le C_jf_\tau$ and \eqref{eq:cross-leading} give
\[
 \int g(H*g)\le\int |g|(H*|g|)
 \le C_j^2\int f_\tau R_\tau
 =4\pi b^2 C_j^2\tau+o(\tau).
\]

To pass to the rescaled profiles, observe that
\[
 \sqrt\tau B_\tau(\tau y)=B(y),\qquad
 \sqrt\tau(D_\tau B_\tau)(\tau y)
       =-\tfrac12B(y)-y\cdot\nabla B(y)=Z(y),
\]
where the scale derivative is taken before evaluation at $\tau y$.
By the change of variables $x=\tau y$ and
\eqref{eq:projection-basic-bounds}, for $j=0,1$ we have
\[
 \int\left|\nabla_y\!\left(\sqrt\tau(D_\tau^j R_\tau)(\tau y)\right)\right|^2\dd y
 =\int\tau^3|(\nabla D_\tau^j R_\tau)(\tau y)|^2\dd y
 =\norm{\nabla D_\tau^jR_\tau}_2^2\le C_j\tau .
\]
Since $P_\tau=B_\tau-R_\tau$ and $Z_\tau=D_\tau P_\tau$,
the cases $j=0$ and $j=1$ give the two limits in
\eqref{eq:projected-scaled}, respectively. The limits are uniform
for $\tau=\eta s$ with $s$ in a fixed compact subset of $(0,\infty)$,
since the largest such $\tau$ tends to zero with $\eta$.
\end{proof}

\begin{remark}
The algebraic tail of $f_\tau$ produces the second term in
\eqref{eq:Ptail}, which must be retained when estimating small
powers of $P_\tau$. Positive solutions of \eqref{eq:problem}
have exponential decay by Lemma \ref{lem:regularity}.
\end{remark}

The following lemma estimates the contribution of the local power to the
energy, residual and Hessian.

\begin{lemma}\label{lem:local-estimates}
Let $2<q<4$. Then, as $\tau\downarrow0$,
\begin{equation}\label{eq:local-energy-small}
 \int P_\tau^q=o(\tau),
 \qquad \norm{P_\tau^{q-1}}_{6/5}=o(\sqrt\tau).
\end{equation}
For every $h\in H^1$,
\begin{equation}\label{eq:local-Hessian-small}
 \int P_\tau^{q-2}h^2\le C\tau^{(q-2)/2}\norm h_{H^1}^2.
\end{equation}
\end{lemma}
\begin{proof}
On $r<1$, the bound $P_\tau\le B_\tau$ and
$(\tau+r)^2\le2(\tau^2+r^2)$ give $P_\tau\le C\sqrt\tau/(\tau+r)$.
For $3/5<t<6$, polar coordinates and the substitution $r=\tau s$ yield
\[
 \int_{|x|<1}P_\tau^t \le C_t\tau^{t/2}\int_0^1\frac{r^2}{(\tau+r)^t}\dd r =C_t\tau^{3-t/2}\int_0^{1/\tau}\frac{s^2}{(1+s)^t}\dd s.
\]
For $0<\tau<1$ the last integral satisfies
\[
 \int_0^{1/\tau}\frac{s^2}{(1+s)^t}\dd s
 \le \frac13+\int_1^{1/\tau}s^{2-t}\dd s
 \le C_t
 \begin{cases}
  \tau^{t-3},&t<3,\\
  1+|\log\tau|,&t=3,\\
  1,&t>3.
 \end{cases}
\]
On the exterior region we use \eqref{eq:Ptail} and
$(a+b)^t\le\max\{1,2^{t-1}\}(a^t+b^t)$ for $a,b\ge0$ to obtain
\[
 \int_{|x|\ge1}P_\tau^t
 \le C_t\tau^{t/2}\int_1^\infty e^{-tr/2}r^{2-t}\dd r
 +C_t\tau^{5t/2}\int_1^\infty r^{2-5t}\dd r.
\]
Since $t>3/5$, $\int_1^\infty r^{2-5t}\dd r=1/(5t-3)$.
Thus both contributions are $O(\tau^{t/2})$, and we obtain
\begin{equation}\label{eq:power-bound}
 \int P_\tau^t\le C_t
 \begin{cases}
 \tau^{t/2},&3/5<t<3,\\
 \tau^{3/2}(1+|\log\tau|),&t=3,\\
 \tau^{3-t/2},&3<t<6.
 \end{cases}
\end{equation}
In particular,
\[
 \frac1\tau\int P_\tau^q\le C
 \begin{cases}
  \tau^{(q-2)/2},&2<q<3,\\
  \sqrt\tau(1+|\log\tau|),&q=3,\\
  \tau^{(4-q)/2},&3<q<4
 \end{cases}
 \longrightarrow0 .
\]
For the residual we use
\[
 \norm{P_\tau^{q-1}}_{6/5}=\left(\int P_\tau^{6(q-1)/5}\right)^{5/6},
 \qquad \frac{6(q-1)}5-3=\frac65\left(q-\frac72\right).
\]
The exponent in the last case of \eqref{eq:power-bound} becomes
$\tfrac56(3-3(q-1)/5)=(6-q)/2$ after taking the power $5/6$.
Applying \eqref{eq:power-bound} once more gives
\begin{equation}\label{eq:local-residual-rate}
 \norm{P_\tau^{q-1}}_{6/5}\le C
 \begin{cases}
 \tau^{(q-1)/2},&2<q<7/2,\\
 \tau^{5/4}(1+|\log\tau|)^{5/6},&q=7/2,\\
 \tau^{(6-q)/2},&7/2<q<4.
 \end{cases}
\end{equation}
Every exponent in \eqref{eq:local-residual-rate} is strictly
larger than $1/2$. Since $\tau^{3/4}(1+|\log\tau|)^{5/6}\to0$,
the logarithm at $q=7/2$ also allows the second limit in
\eqref{eq:local-energy-small}.

For the quadratic form we have $0<3(q-2)/2<3$. On the unit ball
the pointwise bound $P_\tau(r)\le b\sqrt\tau/r$ gives
\[
 \int_{|x|<1}P_\tau^{3(q-2)/2}
 \le C\tau^{3(q-2)/4}\int_0^1 r^{2-3(q-2)/2}\dd r
 \le C\tau^{3(q-2)/4}.
\]
This argument also applies when $3(q-2)/2\le3/5$. Raising the estimate
to the power $2/3$ gives
$\norm{P_\tau^{q-2}}_{L^{3/2}(|x|<1)}\le C\tau^{(q-2)/2}$.
On $|x|\ge1$, \eqref{eq:Ptail} gives
$P_\tau\le C(\sqrt\tau+\tau^{5/2})\le C'\sqrt\tau$.
By H\"older's inequality on the ball and the pointwise bound outside,
\[
 \int P_\tau^{q-2}h^2
 \le \norm{P_\tau^{q-2}}_{L^{3/2}(|x|<1)}\norm h_6^2
 +\norm{P_\tau^{q-2}}_{L^\infty(|x|\ge1)}\norm h_2^2
 \le C\tau^{(q-2)/2}(\norm{\nabla h}_2^2+\norm h_2^2),
\]
where the last step uses the Sobolev inequality.
This proves \eqref{eq:local-Hessian-small}.
\end{proof}

For $0<\eta<1$ set
\begin{equation}\label{eq:window-control}
 A_q(\eta)=
 \begin{cases}
  \eta^{(q-2)/2},&2<q<3,\\
  \eta^{1/2}(1+|\log\eta|),&q=3,\\
  \eta^{(4-q)/2},&3<q<4.
 \end{cases}
\end{equation}
For $q\ne3$ this is $\eta^{1/\sigma_0(q)}$ by \eqref{eq:sigma0}.
The next lemma estimates the local term in terms of $A_q$.
\begin{lemma}\label{lem:projection-window}
If $2<q<4$, then
\[
 \int_{\R^3}P_\tau^q\sim \tau A_q(\tau)\qquad(\tau\downarrow0).
\]
\end{lemma}
\begin{proof}
The upper bounds follow from the power estimate
\eqref{eq:power-bound} with $t=q$. It remains to prove the matching
lower bounds. First assume $3<q<4$. By \eqref{eq:Rbound},
\[
 0\le B(y)-\sqrt\tau P_\tau(\tau y)
 =\sqrt\tau R_\tau(\tau y)\le\min\{B(y),b\tau\}.
\]
Since $q>3$, $\int B^q\le C(1+\int_1^\infty r^{2-q}\dd r)<\infty$.
Thus the dominated convergence theorem gives
$\norm{B-\sqrt\tau P_\tau(\tau\cdot)}_q\to0$. Hence
\[
 \int P_\tau^q
 =\tau^{(6-q)/2}\int\bigl(\sqrt\tau P_\tau(\tau y)\bigr)^q\dd y
 =\tau^{(6-q)/2}\bigl(\norm{B}_q^q+o(1)\bigr).
\]

Now let $2<q\le3$. Recall
$P_\tau=G_1*f_\tau$, $\int f_\tau=4\pi b\sqrt\tau$, and
$f_\tau(y)=\tau^{-5/2}f_1(y/\tau)$. Choose $R_0>1$ so that
$\int_{|z|\le R_0}f_1(z)\dd z>0$. For $\tau\le r\le r_0<1$ and
$|y|\le R_0\tau$ one has $|x-y|\le(1+R_0)r\le(1+R_0)r_0$ for $r=|x|$, so
$G_1(x-y)\ge c/r$ with $c=e^{-(1+R_0)r_0}/(4\pi(1+R_0))>0$.
The mass of $f_\tau$ on this ball is
\[
 \int_{|y|\le R_0\tau}f_\tau(y)\dd y
 =\sqrt\tau\int_{|z|\le R_0}f_1(z)\dd z .
\]
The last integral is a fixed positive number. Thus, after adjusting $c$,
\[
 P_\tau(x)\ge\int_{|y|\le R_0\tau}G_1(x-y)f_\tau(y)\dd y
 \ge c\sqrt\tau\,r^{-1},
 \qquad \tau\le |x|\le r_0.
\]
If $2<q<3$, integration over $\tau\le r\le r_0$ gives
\[
 \int P_\tau^q
 \ge c\tau^{q/2}\int_\tau^{r_0}r^{2-q}\dd r
 \ge c'\tau^{q/2},
\]
since $\int_\tau^{r_0}r^{2-q}\dd r\to r_0^{3-q}/(3-q)>0$.
If $q=3$, the same calculation gives
\[
 \int P_\tau^3\ge c\tau^{3/2}\int_\tau^{r_0}\frac{\dd r}{r}
 =c\tau^{3/2}\log(1/\tau)+O(\tau^{3/2}).
\]
Together with \eqref{eq:power-bound}, this proves the lemma.
For $q=3$ only $\tau\le r\le r_0$ contributes to the logarithm,
since $r^2P_\tau(r)^3\sim\tau^{3/2}/r$ there. Indeed,
$P_\tau\le B_\tau$ and \eqref{eq:Ptail} give
\[
 \int_{|x|<\tau}P_\tau^3+\int_{|x|>r_0}P_\tau^3
 \le C\tau^{-3/2}\tau^3+C\sqrt\tau\,\norm{P_\tau}_2^2
 \le C\tau^{3/2}.
\]
\end{proof}

Write
$\mathcal F_p(v)=(I_\alpha*v^p)v^{p-1}$ for $v\ge0$.
For the reduction with $\lambda$ in a fixed compact set we assume
\begin{equation}\label{eq:scale-annulus}
 p=\pc-\eta,\qquad \tau=\eta s,\qquad
 s\in[s_-,s_+]\Subset(0,\infty),\qquad \lambda\in K,
\end{equation}
where the compact sets are fixed before $\eta\downarrow0$.
The following lemma bounds the residual uniformly on these sets.
At the end of Section~\ref{sec:reduction} we allow $\lambda$ to vary
with $\eta$.

\begin{lemma}\label{lem:residual}
Assume \eqref{eq:scale-annulus}. Then, uniformly in this range,
\begin{equation}\label{eq:residual}
 \norm{E'(P_\tau)}_{H^{-1}}
 \le C\{\tau+\eta(1+|\log\tau|)
                    +\lambda\norm{P_\tau^{q-1}}_{6/5}\}
 =o(\sqrt\eta).
\end{equation}
In particular, $\norm{E'(P_\tau)}_{H^{-1}}^2=o(\eta)$.
\end{lemma}
\begin{proof}
Since
$(-\Delta+1)P_\tau=\mathcal F_{\pc}(B_\tau)$, we have
\[
 \begin{aligned}
 E_{p,\lambda}'(P_\tau)
 &=(-\Delta+1)P_\tau-\mathcal F_p(P_\tau)-\lambda P_\tau^{q-1}
   =\mathcal F_{\pc}(B_\tau)-\mathcal F_p(P_\tau)-\lambda P_\tau^{q-1}\\
 &=\bigl(\mathcal F_{\pc}(B_\tau)-\mathcal F_p(B_\tau)\bigr)
   +\bigl(\mathcal F_p(B_\tau)-\mathcal F_p(P_\tau)\bigr)
   -\lambda P_\tau^{q-1}.
 \end{aligned}
\]
Choose once and for all
$0<\eta_0<\min(\alpha/2,1/2)$ and take $0\le\eta\le\eta_0$.
For $W_p=\mathcal F_p(B)$, splitting its convolution at
$|y|=|x|/2$ and $|x-y|=|x|/2$ gives
\begin{equation}\label{eq:Wdecay}
 |W_p(x)|+|\partial_p W_p(x)|
 \le C(1+|x|)^{-5+\eta_0}(1+\log(2+|x|)).
\end{equation}
To prove \eqref{eq:Wdecay} uniformly in $p$, let $R=|x|\ge2$
and split the integration into
\[
 \{|y|\le R/2\},\quad
 \{|y|>R/2,\ |x-y|\le R/2\},\quad
 \{|y|>R/2,\ |x-y|>R/2\}.
\]
On the first region the kernel is at most $CR^{\alpha-3}$,
and $\int B^p$ is uniformly bounded because
$p\ge3+\alpha/2>3$. On the second, $B(y)^p\le CR^{-p}$
and the integral of the kernel over a ball of radius $R/2$
is $CR^\alpha$. On the third, the kernel is at most
$CR^{\alpha-3}$ and the tail integral of $B^p$ is
$O(R^{3-p})$. Thus
\[
 I_\alpha*B^p\le C(R^{\alpha-3}+R^{\alpha-p})
                  \le CR^{\alpha-3}.
\]
Replacing $B^p$ by $B^p|\log B|$ gives the same bound
with at most one factor $1+\log R$; its full $L^1$ norm
also stays bounded. Differentiate
$W_p=(I_\alpha*B^p)B^{p-1}$ explicitly:
\[
 \partial_pW_p=(I_\alpha*(B^p\log B))B^{p-1}
                    +(I_\alpha*B^p)B^{p-1}\log B.
\]
Multiplication by $B^{p-1}\le C(1+R)^{-(p-1)}$
proves \eqref{eq:Wdecay}; on bounded sets the kernel
singularity is integrable and the same estimates apply.
Since $\eta_0<1/2$, the right side of \eqref{eq:Wdecay}
belongs to $L^1\cap L^{6/5}$.
The exact scaling
\[
 \mathcal F_p(B_\tau)(\tau y)=\tau^{-5/2+\eta}W_p(y)
\]
therefore gives
\begin{equation}\label{eq:p-residual}
 \norm{\mathcal F_p(B_\tau)-\mathcal F_{\pc}(B_\tau)}_{6/5}
 \le C\eta(1+|\log\tau|)
\end{equation}
when $\eta|\log\tau|\to0$. In fact,
\[
 \norm{\tau^{-5/2}h(\cdot/\tau)}_{6/5}=\norm h_{6/5},
\]
and hence
\[
 \norm{\mathcal F_p(B_\tau)-\mathcal F_{\pc}(B_\tau)}_{6/5}
 =\norm{\tau^\eta W_p-W_{\pc}}_{6/5}.
\]
By the mean value theorem and \eqref{eq:Wdecay},
$\norm{W_p-W_{\pc}}_{6/5}\le C\eta$. For $0<\tau<1$,
$1-\tau^\eta\le\eta|\log\tau|$ by $1-e^{-u}\le u$ for $u\ge0$.
It follows that
\[
 \norm{\tau^\eta W_p-W_{\pc}}_{6/5}
 \le \tau^\eta\norm{W_p-W_{\pc}}_{6/5}
   +(1-\tau^\eta)\norm{W_{\pc}}_{6/5}
 \le C\eta(1+|\log\tau|).
\]
On the fixed annulus these bounds are uniform because
$\log\tau=\log\eta+O(1)$.

It remains to replace $B_\tau$ by $P_\tau$. In rescaled variables,
put $r_\tau(y)=\sqrt\tau R_\tau(\tau y)$, so
$0\le r_\tau\le\min(B,b\tau)$. Subtracting the two products gives
\[
 \begin{aligned}
 \mathcal F_p(B)-\mathcal F_p(B-r_\tau)
 &=(I_\alpha*B^p)\bigl(B^{p-1}-(B-r_\tau)^{p-1}\bigr)\\
 &\quad+\bigl(I_\alpha*(B^p-(B-r_\tau)^p)\bigr)(B-r_\tau)^{p-1}.
 \end{aligned}
\]
For $a=p-1,p$, the mean value theorem gives
$0\le B^a-(B-r_\tau)^a\le a B^{a-1}r_\tau$ since $a>1$.
Using positivity of $I_\alpha$ and $(B-r_\tau)^{p-1}\le B^{p-1}$
we obtain
\[
 0\le\mathcal F_p(B)-\mathcal F_p(B-r_\tau) \le C\{(I_\alpha*B^p)B^{p-2}r_\tau +(I_\alpha*(B^{p-1}r_\tau))B^{p-1}\}.
\]
For the first term, the potential estimate above and
$B(y)\le C/(1+|y|)$ yield
\[
 (I_\alpha*B^p)B^{p-2}\le C(1+|y|)^{-4+\eta_0}.
\]
Since $(4-\eta_0)6/5>3$, the right-hand side belongs to $L^{6/5}$.
The bound $r_\tau\le b\tau$ therefore gives
\[
 \norm{(I_\alpha*B^p)B^{p-2}r_\tau}_{6/5}
 \le b\tau\norm{(I_\alpha*B^p)B^{p-2}}_{6/5}\le C\tau.
\]
For the second term, the identities
\[
 \frac{3-\alpha}{6}+\frac{2+\alpha}{6}=\frac56,\qquad
 \frac{3+\alpha}{6}-\frac{\alpha}{3}=\frac{3-\alpha}{6}
\]
give the exponents in H\"older's inequality and the HLS inequality,
respectively. Applying them in that order gives
\[
 \begin{aligned}
 \norm{(I_\alpha*(B^{p-1}r_\tau))B^{p-1}}_{6/5}
 &\le \norm{I_\alpha*(B^{p-1}r_\tau)}_{6/(3-\alpha)}
       \norm{B^{p-1}}_{6/(2+\alpha)}\\
 &\le C\norm{B^{p-1}r_\tau}_{6/(3+\alpha)}
       \norm{B^{p-1}}_{6/(2+\alpha)} .
 \end{aligned}
\]
In fact, $I_\alpha$ maps $L^{6/(3+\alpha)}$ into $L^{6/(3-\alpha)}$.
Moreover,
\[
 \norm{B^{p-1}r_\tau}_{6/(3+\alpha)}
 \le b\tau\norm{B^{p-1}}_{6/(3+\alpha)}.
\]
For $t=6/(3+\alpha)$ or $6/(2+\alpha)$ we have
$t(p-1)\ge 6(2+\alpha-\eta_0)/(3+\alpha)>3$.
Thus $\int B^{t(p-1)}\le C(1+\int_1^\infty r^{2-t(p-1)}\dd r)$
is bounded uniformly in $p$. This proves the $O(\tau)$ estimate
for the second term as well. Restoring the scale, we find
\[
 \norm{\mathcal F_p(B_\tau)-\mathcal F_p(P_\tau)}_{6/5}
 =\tau^\eta\norm{\mathcal F_p(B)-\mathcal F_p(B-r_\tau)}_{6/5}
 \le C\tau^{1+\eta}\le C\tau .
\]
For $h\in H^1$ and $g\in L^{6/5}$, the Sobolev inequality gives
$|\int gh|\le\norm g_{6/5}\norm h_6\le C\norm g_{6/5}\norm h_{H^1}$.
Applying this bound to the three terms of the residual and using
\eqref{eq:p-residual} yields
\[
 \norm{E_{p,\lambda}'(P_\tau)}_{H^{-1}}
 \le C\bigl(\eta(1+|\log\tau|)+\tau+\lambda\norm{P_\tau^{q-1}}_{6/5}\bigr).
\]
Since $\tau=\eta s$ and $s_-\le s\le s_+$,
$\eta(1+|\log\tau|)+\tau=O(\eta(1+|\log\eta|))=o(\sqrt\eta)$.
By \eqref{eq:local-residual-rate}, $\lambda\norm{P_\tau^{q-1}}_{6/5}
=o(\sqrt\eta)$ uniformly for $\lambda\in K$. This proves \eqref{eq:residual}.
Let $\rho_\eta$ be the supremum of the residual norm over the
intervals in \eqref{eq:scale-annulus}. Squaring the estimate,
using $(a+b+c)^2\le3(a^2+b^2+c^2)$ and dividing by $\eta$ give
\[
 \frac{\rho_\eta^2}{\eta}\le C_K\left(
 \eta(1+|\log\eta|)^2+
 \sup_{s_-\le s\le s_+}\frac{\norm{P_{\eta s}^{q-1}}_{6/5}^2}{\eta}
 \right).
\]
Each factor $\tau^\beta$ in \eqref{eq:local-residual-rate}
contributes at most $C\eta^{2\beta-1}$ to the last term since
$s$ is bounded. At $q=7/2$ the squared logarithmic factor is
bounded by $C(1+|\log\eta|)^{5/3}$. Substitution gives
\begin{equation}\label{eq:residual-squared-rate}
 \frac{\rho_\eta^2}{\eta}\le C_K\left\{
 \eta(1+|\log\eta|)^2+
 \begin{cases}
 \eta^{q-2},&2<q<7/2,\\
 \eta^{3/2}(1+|\log\eta|)^{5/3},&q=7/2,\\
 \eta^{5-q},&7/2<q<4.
 \end{cases}\right\}\longrightarrow0.
\end{equation}
\end{proof}

Recall that $s_*=3\pi/(16\pc)$ is the limiting rescaled concentration scale.
The next lemma expands the trial action uniformly on the fixed scale interval.

\begin{lemma}\label{lem:energy-expansion}
Let
\begin{equation}\label{eq:Aeta}
 A_\eta=\frac{D_*}{2}-\frac{D_p(B)}{2p}=c_*+O(\eta).
\end{equation}
Then, uniformly in \eqref{eq:scale-annulus},
\begin{equation}\label{eq:Eexp}
 E(P_{\eta s})
 =A_\eta+2\pi b^2\eta\{s-s_*\log(\eta s)\}+o(\eta).
\end{equation}
\end{lemma}
\begin{proof}
In the double integral defining $D_p(B_\tau)$, rescale both variables
by $\tau$. The two volume elements give $\tau^6$, the kernel gives
$\tau^{\alpha-3}$ and the two powers give $\tau^{-p}$.
Their product is $\tau^{3+\alpha-p}=\tau^\eta$. Thus
\begin{equation}\label{eq:Dhomogeneity}
 D_p(B_\tau)=\tau^\eta D_p(B).
\end{equation}
For $|p-\pc|\le\eta_0$ the explicit formula for $B$ gives
\[
 |B^p|+|B^p\log B|\le C(1+|y|)^{-\pc+\eta_0}(1+\log(2+|y|)).
\]
The right-hand side is in $L^{6/(3+\alpha)}$ since
$6(\pc-\eta_0)/(3+\alpha)>3$. The mean value theorem bounds
the difference quotients of $B^p$ by the same majorant.
The dominated convergence theorem therefore gives continuous differentiability
of $p\mapsto B^p$ in this space near $\pc$. By the HLS inequality
the bilinear form $(u,v)\mapsto\int (I_\alpha*u)v$ is continuous
on two copies of this space. Hence
\[
 \frac{\dd}{\dd p}D_p(B)=2\int(I_\alpha*B^p)B^p\log B,\qquad
 D_p(B)=D_*+O(\eta).
\]
Since $1/p=1/\pc+O(\eta)$ and $c_*=D_*/2-D_*/(2\pc)$,
this also proves \eqref{eq:Aeta}.

We next prove the expansion
\begin{equation}\label{eq:Dprojection}
 D_p(P_\tau)=D_p(B_\tau)-2p\int\mathcal F_p(B_\tau)R_\tau
                                   +O(\tau^{2+\eta}).
\end{equation}
Put $r_\tau(y)=\sqrt\tau R_\tau(\tau y)$. By \eqref{eq:Rbound},
\[
 0\le r_\tau(y)\le\min\{\sqrt\tau B_\tau(\tau y),b\tau\}
 =\min\{B(y),b\tau\},\qquad
 \sqrt\tau P_\tau(\tau y)=B(y)-r_\tau(y).
\]
Using the same change of variables as in \eqref{eq:Dhomogeneity}
and $\mathcal F_p(B_\tau)(\tau y)=\tau^{-5/2+\eta}\mathcal F_p(B)(y)$,
we obtain
\[
 D_p(P_\tau)=\tau^\eta D_p(B-r_\tau),\qquad
 \int\mathcal F_p(B_\tau)R_\tau
 =\tau^\eta\int\mathcal F_p(B)r_\tau .
\]
It therefore suffices to bound the remainder at scale one by $C\tau^2$.
For $0\le r\le B$ and $p>2$, Taylor's formula with integral remainder gives
\[
 (B-r)^p-B^p+pB^{p-1}r
 =p(p-1)r^2\int_0^1(1-t)(B-tr)^{p-2}\dd t
 \le \tfrac12 p(p-1)B^{p-2}r^2 .
\]
The integral is nonnegative and the constant is uniform in $p$.
Set $h_\tau=B^p-(B-r_\tau)^p$. Monotonicity of the power and
the preceding formula give
\[
 0\le h_\tau\le pB^{p-1}r_\tau,\qquad
 0\le pB^{p-1}r_\tau-h_\tau\le C B^{p-2}r_\tau^2 .
\]
Substitute $(B-r_\tau)^p=B^p-h_\tau$ into both factors of $D_p$.
Since $I_\alpha(x-y)=I_\alpha(y-x)$, the two cross terms are equal.
Consequently,
\[
 D_p(B-r_\tau)-D_p(B)+2p\int\mathcal F_p(B)r_\tau
 =2\int(I_\alpha*B^p)(pB^{p-1}r_\tau-h_\tau)
 +\int(I_\alpha*h_\tau)h_\tau .
\]
Both terms are nonnegative. By positivity of the kernel, the two
pointwise bounds for $h_\tau$ yield
\[
 \begin{aligned}
 &\left|D_p(B-r_\tau)-D_p(B)
               +2p\int\mathcal F_p(B)r_\tau\right|\\
 &\quad\le C\int(I_\alpha*B^p)B^{p-2}r_\tau^2
       +C\int(I_\alpha*(B^{p-1}r_\tau))B^{p-1}r_\tau.
 \end{aligned}
\]
For the first integral we use the potential bound proved in
Lemma~\ref{lem:residual}. With $r=|y|$ and
$0\le\eta\le\eta_0<\min\{\alpha/2,1/2\}$, we have
\[
 (I_\alpha*B^p)B^{p-2}
 \le C(1+r)^{\alpha-3}(1+r)^{-(p-2)}
 =C(1+r)^{-4+\eta}\le C(1+r)^{-4+\eta_0}.
\]
The weight is bounded on the unit ball. Since $\eta_0<1$, its
integral outside the ball is at most $C\int_1^\infty r^{-2+\eta_0}\dd r<\infty$.
Using $r_\tau\le b\tau$ we thus obtain
\[
 \int(I_\alpha*B^p)B^{p-2}r_\tau^2
 \le b^2\tau^2\int(I_\alpha*B^p)B^{p-2}\le C\tau^2 .
\]

For the second integral, $B(r)\le C/(1+r)$ gives
\[
 B^{p-1}\in L^{6/(3+\alpha)}\cap L^{6/(2+\alpha)}
 \quad\text{uniformly in }p.
\]
In fact, both powers of $B$ in the corresponding integrals exceed
three by a fixed amount, since
\[
 \frac{6(p-1)}{2+\alpha}>\frac{6(p-1)}{3+\alpha}
 \ge 3+\frac{3(1+\alpha-2\eta_0)}{3+\alpha}>3 .
\]
It follows from $r_\tau\le b\tau$ that
\[
 \norm{B^{p-1}r_\tau}_{6/(3+\alpha)}
 \le b\tau\norm{B^{p-1}}_{6/(3+\alpha)}\le C\tau .
\]
By H\"older's inequality and the HLS inequality,
\[
 \begin{aligned}
 \int(I_\alpha*(B^{p-1}r_\tau))B^{p-1}r_\tau
 &\le \norm{I_\alpha*(B^{p-1}r_\tau)}_{6/(3-\alpha)}
       \norm{B^{p-1}r_\tau}_{6/(3+\alpha)}\\
 &\le C\norm{B^{p-1}r_\tau}_{6/(3+\alpha)}^2\le C\tau^2 .
 \end{aligned}
\]
Combining the two estimates and restoring the factor $\tau^\eta$
proves \eqref{eq:Dprojection}.
The pointwise bound $r_\tau\le b\tau$ is essential at this step.
In fact, using only $\norm{r_\tau}_6=O(\sqrt\tau)$ in H\"older's
inequality gives
\[
 \norm{B^{p-1}r_\tau}_{6/(3+\alpha)}
 \le \norm{B^{p-1}}_{6/(2+\alpha)}\norm{r_\tau}_6
 =O(\sqrt\tau).
\]
Squaring this bound and restoring the factor $\tau^\eta$ would
give only $O(\tau^{1+\eta})$. On the prescribed scale $\tau=\eta s$,
we have $\tau^\eta=\exp(\eta\log\eta+\eta\log s)\to1$ uniformly in $s$.
This estimate allows a contribution of order $\eta$ to the action,
so it does not determine the coefficient of $\eta s$ in \eqref{eq:Eexp}.
The sharper bound suffices since $\tau^{2+\eta}/\eta=\eta s^2\tau^\eta\to0$ uniformly.

The linear term satisfies
\[
 \tau^{-1-\eta}\int\mathcal F_p(B_\tau)R_\tau
 =\int W_p(y)\frac{r_\tau(y)}\tau\dd y
 \longrightarrow b\int f_1=4\pi b^2.
\]
In fact,
\[
 \left|\int W_p\frac{r_\tau}\tau-b\int f_1\right|
 \le b\norm{W_p-f_1}_1
 +\int f_1\left|\frac{r_\tau}\tau-b\right|.
\]
For the first term, $W_{\pc}=f_1$ and the mean value theorem give
\[
 \norm{W_p-f_1}_1\le\eta\int
 \sup_{\pc-\eta_0\le a\le\pc}|\partial_a W_a(y)|\dd y\le C\eta
\]
by \eqref{eq:Wdecay}. For the second term, write
$H(x)=(4\pi)^{-1}\int_0^1 e^{-t|x|}\dd t$.
Since $H$ is radially nonincreasing and $f_1\ge0$,
\eqref{eq:R-inner-kernel} implies
\[
 0\le b-\frac{r_{\eta s}(y)}{\eta s}
 \le b-\frac{r_{\eta s_+}(y)}{\eta s_+}\le b
 \qquad (s_-\le s\le s_+).
\]
Since $r_{\eta s_+}(y)/(\eta s_+)\to b$ for each $y$ and $bf_1\in L^1$,
the dominated convergence theorem gives the limit uniformly in $s$. Hence
\[
 2p\int \mathcal F_p(B_\tau)R_\tau
 =2p\tau^{1+\eta}(4\pi b^2+o(1))=8\pi\pc b^2\tau+o(\tau),
\]
since $p\to\pc$ and $\tau^\eta\to1$ uniformly on the annulus.
Inserting this into \eqref{eq:Dprojection} and using
$\tau^{2+\eta}=o(\tau)$ gives
\begin{equation}\label{eq:Dprojection-leading}
 D_p(P_\tau)=\tau^\eta D_p(B)-8\pi\pc b^2\tau+o(\tau)
\end{equation}
uniformly on the annulus.

Substitute \eqref{eq:mass-projection} and
\eqref{eq:Dprojection-leading} into \eqref{eq:plus-functional}.
The local term is $o(\eta)$ by \eqref{eq:local-energy-small}.
Since $\tau=\eta s$ and $\pc/p=1+O(\eta)$, we obtain
\[
 \begin{aligned}
 E_{p,\lambda}(P_\tau)
 &=\frac{D_*}{2}-2\pi b^2\tau
   -\frac{\tau^\eta D_p(B)}{2p}
   +\frac{4\pi\pc b^2}{p}\tau+o(\eta)\\
 &=A_\eta+2\pi b^2\tau
   -\frac{D_p(B)}{2p}(\tau^\eta-1)+o(\eta).
 \end{aligned}
\]
By \eqref{eq:bubble-integrals},
$D_{\pc}(B)/(2\pc)=3\pi^2 b^2/(8\pc)=2\pi b^2s_*$.
Taylor's formula and the differentiability of $p\mapsto D_p(B)$ now give
\[
 \tau^\eta=1+\eta\log\tau+O(\eta^2|\log\tau|^2),
 \qquad \frac{D_p(B)}{2p}=2\pi b^2s_*+O(\eta).
\]
As $|\log\tau|\le|\log\eta|+C$, the sum of the two errors in
the product is $O(\eta^2(1+|\log\eta|^2))=o(\eta)$. Thus
\[
 E_{p,\lambda}(P_{\eta s})-A_\eta
 =2\pi b^2\eta s-2\pi b^2s_*\eta\log(\eta s)+o(\eta)
\]
uniformly for $s$ and $\lambda$ in their fixed compact sets.
This proves \eqref{eq:Eexp}.
\end{proof}

\subsection{The transverse spectral gap}\label{sec:spectrum}

In $\D=D^{1,2}_{\rad}(\R^3)$ use
$\ip{h}{v}_{\D}=\int\nabla h\cdot\nabla v$ and set
\begin{equation}\label{eq:critical-form}
 Q_*(h)=\norm h_{\D}^2 -(\pc-1)\int(I_\alpha*B^{\pc})B^{\pc-2}h^2 -\pc\int(I_\alpha*(B^{\pc-1}h))B^{\pc-1}h.
\end{equation}
The critical bubble attains equality in the sharp Sobolev inequality
(see Talenti~\cite[\S0, Theorem]{Talenti}) and in the sharp HLS inequality
(see Gao and Yang~\cite[Proposition~1.1]{GaoYangBN}).
Put $E_*(v)=\norm v_\D^2/2-D_{\pc}(v)/(2\pc)$ and let $t_*(v)$
maximize $E_*(tv)$ over $t>0$ for $v\ne0$. The sharp inequalities give
$E_*(t_*(v)v)\ge E_*(B)$, so $B$ minimizes $E_*$ on its massless
Nehari manifold. Since the derivative of the Nehari
constraint at $B$ is $h\mapsto(2-2\pc)\ip Bh_\D$, the tangent space
is $\{h:\ip hB_\D=0\}$. For any $h\perp_\D B$, the curve
$t_*(B+sh)(B+sh)$ lies on that constraint, passes through
$B$, and has derivative $h$ at zero. Its second energy
derivative is $Q_*(h)\ge0$.
Also polarization and the bubble equation give
\[
 Q_*(B,h)=-(2\pc-2)\ip Bh_\D.
\]
Thus $B$ is an eigenvector of the Riesz-represented linearization.
In particular,
\begin{equation}\label{eq:amplitude-critical}
 Q_*(B)=-(2\pc-2)D_*<0.
\end{equation}

The following lemma establishes coercivity of the critical radial Hessian
after removing the amplitude and dilation directions.

\begin{lemma}\label{lem:critical-gap}
Let $h\in\D$ satisfy $\ip hB_\D=\ip hZ_\D=0$. Then
\begin{equation}\label{eq:critical-gap}
 Q_*(h)\ge c_0\norm h_\D^2,
\end{equation}
where $c_0>0$ is independent of $h$.
\end{lemma}
\begin{proof}
The nondegeneracy theorem of Li--Liu--Tang--Xu
\cite[Theorem~1.4]{LLTX} implies that the full kernel of
the critical linearization among bounded functions vanishing
at infinity consists of the three translation modes and the
dilation mode. Multiplying their normalized bubble by the
constant $b$ gives exactly our normalization. The radial
kernel is therefore $\Span\{Z\}$.
To apply the same theorem in $\D$, let $h$ solve the linearized
equation and put $V_*=3(1+r^2)^{-2}=(I_\alpha*B^{\pc})B^{\pc-2}$
and $W=B^{\pc-1}$. By the HLS and H\"older inequalities,
\begin{align*}
 \norm{V_*h}_2&\le\norm{V_*}_3\norm h_6,\\
 \norm{W(I_\alpha*(Wh))}_2
 &\le\norm W_{6/\alpha}\norm{I_\alpha*(Wh)}_{6/(3-\alpha)}
 \le C\norm W_{6/\alpha}\norm W_{6/(2+\alpha)}\norm h_6 .
\end{align*}
Thus $\Delta h\in L^2$. The homogeneous elliptic estimate and
the Sobolev inequality give
\[
 \norm{\nabla h}_6\le C\norm{\nabla^2h}_2\le C\norm{\Delta h}_2,
 \qquad h\in W^{1,6}\hookrightarrow C^{0,1/2}.
\]
Uniform continuity and $h\in L^6$ imply $h(x)\to0$ at infinity.

We claim that both perturbations of the $\D$ inner product in
\eqref{eq:critical-form} define compact operators on $\D$.
Let $h_n\rightharpoonup0$ in $\D$. By local compactness, $h_n\to0$ in
$L^2(B_R)$ for each $R>0$. Since $V_*\in L^{3/2}\cap L^\infty$,
\[
 \int_{|x|>R}V_*h_n^2
 \le\norm{V_*\mathbf1_{|x|>R}}_{3/2}\norm{h_n}_6^2.
\]
Since $V_*$ is bounded, the integral over $B_R$ tends to zero.
Letting $n\to\infty$ and then $R\to\infty$ gives $\int V_*h_n^2\to0$.
By the Cauchy--Schwarz and Sobolev inequalities,
\[
 \sup_{\norm v_\D\le1}\left|\int V_*h_nv\right|
 \le \norm{V_*}_{3/2}^{1/2}\sup_{\norm v_\D\le1}\norm v_6
      \left(\int V_*h_n^2\right)^{1/2}\to0 .
\]
For $r_\alpha=6/(3+\alpha)$,
\begin{align*}
 \norm{Wh_n}_{r_\alpha}
 &\le\norm W_\infty\norm{h_n}_{L^{r_\alpha}(B_R)}
   +\norm W_{L^{6/(2+\alpha)}(\R^3\setminus B_R)}\norm{h_n}_6,\\
 \sup_{\norm v_\D\le1}\left|\int(I_\alpha*(Wh_n))Wv\right|
 &\le C\norm{Wh_n}_{r_\alpha}\norm W_{6/(2+\alpha)}.
\end{align*}
Since $r_\alpha<2$, local compactness makes the first term in
the first line tend to zero for fixed $R$. The second tends to zero
uniformly in $n$ as $R\to\infty$. Thus $\norm{Wh_n}_{r_\alpha}\to0$,
and the second line proves compactness of the integral operator. This proves the claim.

The amplitude $B$ is an eigenvector of the Riesz-represented
linearization, with eigenvalue $-(2\pc-2)$. On its orthogonal
complement the form is nonnegative, as observed above, and
its only radial null vector is $Z$. A compact perturbation
of the identity has a positive spectral gap on the orthogonal
complement of its negative and zero eigenspaces. This proves
\eqref{eq:critical-gap}.
\end{proof}

In $\Hh$ put
\begin{equation}\label{eq:Espace}
 X_\tau=\{h\in\Hh:\ip h{P_\tau}_\Hh=
                              \ip h{Z_\tau}_\Hh=0\}.
\end{equation}
The vectors $P_\tau,Z_\tau$ are linearly independent for small
$\tau$: their Gram matrix converges to that of $B,Z$ in
$\D$, and $\ip BZ_\D=0$ with both norms positive.

The next lemma shows that this coercivity persists on $X_\tau$ for the
projected bubble.

\begin{lemma}\label{lem:massive-gap}
Assume \eqref{eq:scale-annulus}. Then there is $c_1>0$ such that,
for all sufficiently small $\eta$,
\begin{equation}\label{eq:massive-gap}
 E_{p,\lambda}''(P_\tau)[h,h]\ge c_1\norm h_\Hh^2,
 \qquad h\in X_\tau.
\end{equation}
The bound is uniform for $\lambda\in K$.
\end{lemma}
\begin{proof}
Let $\mathcal K_*(h)=\norm h_\D^2-Q_*(h)$.
For $\widehat h(y)=\sqrt\tau h(\tau y)$, the critical
nonlocal Hessian at $B_\tau$ is exactly
$\mathcal K_*(\widehat h)$.
We first verify the operator-norm comparison
\begin{equation}\label{eq:operator-comparison}
 E_{p,\lambda}''(P_\tau)[h,h]
 =\norm h_\Hh^2-\mathcal K_*(\widehat h)
                                  +o(1)\norm h_\Hh^2.
\end{equation}
For the bare bubble, rescaling the nonlocal Hessian gives
$\tau^\eta\mathcal K_p(\widehat h)$, where $\mathcal K_p$
uses the fixed profile $B$ with exponent $p$.
Put $V_p=(I_\alpha*B^p)B^{p-2}$. For $\norm h_\D\le1$,
the Sobolev and HLS inequalities give
\[
 \left|\int(V_p-V_{\pc})h^2\right|
 \le C\norm{V_p-V_{\pc}}_{3/2},
\]
and
\[
 \begin{aligned}
 &\left|\int(I_\alpha*(B^{p-1}h))B^{p-1}h
       -\int(I_\alpha*(B^{\pc-1}h))B^{\pc-1}h\right|\\
 &\quad\le C\norm{B^{p-1}-B^{\pc-1}}_{6/(2+\alpha)}
 \bigl(\norm{B^{p-1}}_{6/(2+\alpha)}
       +\norm{B^{\pc-1}}_{6/(2+\alpha)}\bigr).
 \end{aligned}
\]
By the power bounds of Section~\ref{sec:projection},
$V_p\le C(1+r)^{-4+\eta_0}$. The dominated convergence theorem gives
$V_p\to V_{\pc}$ in $L^{3/2}$ and $B^{p-1}\to B^{\pc-1}$ in $L^{6/(2+\alpha)}$.
Since $p\to\pc$, the two estimates yield
$\mathcal K_p\to\mathcal K_*$ in operator norm on $\D$.
Finally $\tau^\eta=\exp(\eta\log\tau)\to1$ uniformly on
the scale annulus.
Replacing $B$ by
$\widehat P_\tau=\sqrt\tau P_\tau(\tau\cdot)$ does not change
this limit. In fact, $0\le\widehat P_\tau\le B$ and
$\widehat P_\tau\to B$ pointwise. The powers with exponents
$p$, $p-1$ and $p-2$ converge to the corresponding powers
of $B$ in, respectively,
$L^{6/(3+\alpha)}$, $L^{6/(2+\alpha)}$ and
$L^{6/(1+\alpha)}$. For instance, split at radius one;
outside, each varying power is dominated by the smallest
exponent in its interval, and inside it is uniformly bounded.
All three dominating powers are integrable in the displayed
spaces. By the HLS inequality, convolution with $I_\alpha$
maps the first space into $L^{6/(3-\alpha)}$.
H\"older's inequality then places its product with the third
factor in $L^{3/2}$, since
$(3-\alpha)/6+(1+\alpha)/6=2/3$.
The middle power controls the integral quadratic form by
the same estimate as in the previous paragraph. This proves operator-norm convergence of the
nonlocal Hessians. The local-power Hessian tends to zero by
\eqref{eq:local-Hessian-small}. Formula
\eqref{eq:operator-comparison} follows.

Take any sequence $\eta_n\downarrow0$, $\tau_n=\eta_n s_n$ in
\eqref{eq:scale-annulus}, $\lambda_n\in K$ and $h_n\in X_{\tau_n}$
with $\norm{h_n}_\Hh=1$. The rescaling gives
\[
 \norm{\widehat h_n}_\D^2
 =\int_{\R^3}\tau_n^3|\nabla h_n(\tau_n y)|^2\dd y
 =\norm{\nabla h_n}_2^2=1-\norm{h_n}_2^2\le1 .
\]
Pass to a subsequence realizing the lower limit of the Hessian
values and such that $\widehat h_n\rightharpoonup h$ in $\D$.
To pass the orthogonality conditions to the limit, set
$\widehat P_n=\sqrt{\tau_n}P_{\tau_n}(\tau_n\cdot)$
and similarly define $\widehat Z_n$. Then
\[
 \ip{\widehat h_n}{\widehat P_n}_\D
   =-\int h_nP_{\tau_n}=O(\sqrt{\tau_n}),
 \qquad
 \ip{\widehat h_n}{\widehat Z_n}_\D
   =-\int h_nZ_{\tau_n}=O(\sqrt{\tau_n}).
\]
Here $\norm{h_n}_2\le1$ and both projected $L^2$ norms are $O(\sqrt{\tau_n})$.
By \eqref{eq:projected-scaled} and weak convergence in $\D$,
\[
 \ip hB_\D=\lim_n\ip{\widehat h_n}{\widehat P_n}_\D=0,\qquad
 \ip hZ_\D=\lim_n\ip{\widehat h_n}{\widehat Z_n}_\D=0 .
\]
By weak lower semicontinuity, $\norm h_\D\le1$. Choose $c_0\le1$
in \eqref{eq:critical-gap}. By compactness in Lemma~\ref{lem:critical-gap}
and \eqref{eq:operator-comparison}, with $p_n=\pc-\eta_n$,
\[
 \liminf_{n\to\infty}E_{p_n,\lambda_n}''(P_{\tau_n})[h_n,h_n] =1-\mathcal K_*(h)=1-\norm h_\D^2+Q_*(h)
 \ge 1-(1-c_0)\norm h_\D^2\ge c_0 .
\]
If \eqref{eq:massive-gap} failed for $c_1=c_0/2$, we could choose
unit vectors $h_n\in X_{\tau_n}$ with
\[
 c_0\le\liminf_n E_{p_n,\lambda_n}''(P_{\tau_n})[h_n,h_n]\le c_0/2,
\]
a contradiction. Homogeneity gives \eqref{eq:massive-gap} for all $h\in X_\tau$.
\end{proof}

\subsection{Transverse minimization and uniform reduction}\label{sec:reduction}

The following lemma combines the residual estimate with transverse
coercivity to determine the transverse minimizer and the reduced energy.
Fix an annulus as in \eqref{eq:scale-annulus}. For $w\in X_\tau$
near zero, put
\begin{equation}\label{eq:chart}
 U(\tau,w)=t(P_\tau+w)(P_\tau+w),\qquad
 F_\tau(w)=E_{p,\lambda}(U(\tau,w)).
\end{equation}
In a sufficiently small ball, $(P_\tau+w)_+\ne0$. Otherwise
$w\le-P_\tau$ a.e., so $0<c\le\norm{P_\tau}_6\le\norm w_6\le C\norm w_\Hh<c$,
a contradiction. Thus Lemma~\ref{lem:fiber} applies.

\begin{lemma}\label{lem:transverse}
Assume \eqref{eq:scale-annulus}. Then there are $r_0,c_2>0$,
independent of sufficiently small $\eta$ and of $s,\lambda$ in
their compact sets, such that:
\begin{enumerate}
\item $F_\tau$ is $C^2$ and
\begin{equation}\label{eq:convexity}
 F_\tau''(w)[h,h]\ge c_2\norm h_\Hh^2
 \quad(w,h\in X_\tau,\ \norm w_\Hh\le r_0).
\end{equation}
\item The unique minimizer $w_\tau$ in this ball lies in its interior and satisfies
\begin{equation}\label{eq:correction}
 \norm{w_\tau}_\Hh+|t(P_\tau+w_\tau)-1|
 \le C\sup_{\sigma\in[\eta s_-,\eta s_+]}\norm{E'(P_\sigma)}_{H^{-1}}
 =o(\sqrt\eta).
\end{equation}
It depends continuously on $\tau$.
\item If $j_\eta(\tau)=F_\tau(w_\tau)$, then
\begin{align}\label{eq:reduced-values}
 j_\eta(\eta s)
 &=A_\eta+2\pi b^2\eta\{s-s_*\log(\eta s)\}+o(\eta),\\
 F_\tau(w)&\ge j_\eta(\tau)
             +\frac{c_2}{2}\norm{w-w_\tau}_\Hh^2.
 \label{eq:transverse-barrier}
\end{align}
\end{enumerate}
\end{lemma}
\begin{proof}
Set $\rho_\eta=\sup_{\tau\in[\eta s_-,\eta s_+]}\norm{E'(P_\tau)}_{H^{-1}}$.
The Nehari equation, the norm bounds for $P_\tau$, and
Lemma \ref{lem:residual} imply
\[
 t(P_\tau)=1+O(\rho_\eta),\qquad
 |t(P_\tau+w)-1|\le C(\rho_\eta+\norm w_\Hh).
\]
To obtain these amplitude estimates, define
\[
 H_z(t)=\norm z_\Hh^2-t^{2p-2}D_p(z_+)
                         -\lambda t^{q-2}\norm{z_+}_q^q.
\]
At $z=P_\tau$ and $t=1$, $H_z(1)=E_{p,\lambda}'(P_\tau)P_\tau
=O(\rho_\eta)$, whereas
$-\partial_tH_z(1)\to(2\pc-2)D_*>0$ uniformly.
Since $D_p(P_\tau)\to D_*>0$ uniformly and
$|D_p(z_+)-D_p(P_\tau)|\le C\norm w_\Hh$ for $z=P_\tau+w$,
we have $-\partial_tH_z(t)\ge c>0$ on $[1/2,3/2]$ for small $r_0$.
Since $|H_z(1)|\le C(\rho_\eta+\norm w_\Hh)<c/2$ for small $r_0,\eta$,
\[
 H_z(1/2)>0>H_z(3/2),\qquad
 |t(z)-1|\le c^{-1}|H_z(1)|\le C(\rho_\eta+\norm w_\Hh)
\]
by the mean value theorem. Taking $w=0$ gives the first estimate.
For fixed $\tau$, write $z=P_\tau+w$, $t=t(z)$ and $u=tz$.
Since $E_{p,\lambda}'(u)z=0$, the term containing $t'(z)h$
vanishes when we differentiate $F_\tau(w)=E_{p,\lambda}(tz)$ once.
We obtain
\begin{equation}\label{eq:Schur}
 F_\tau'(w)h =tE_{p,\lambda}'(u)h, \quad F_\tau''(w)[h,h] =t^2E_{p,\lambda}''(u)[h,h]
 -\frac{\{tE_{p,\lambda}''(u)[z,h]+E_{p,\lambda}'(u)h\}^2}{E_{p,\lambda}''(u)[z,z]} .
\end{equation}
In fact, differentiating $E_{p,\lambda}'(tz)z=0$ in the direction $h$ gives
\[
 t'(z)h=-\frac{tE_{p,\lambda}''(u)[z,h]+E_{p,\lambda}'(u)h}
                      {E_{p,\lambda}''(u)[z,z]}.
\]
Substituting this expression into the derivative of $tE_{p,\lambda}'(u)h$
in the direction $h$ yields the second identity in \eqref{eq:Schur}.
Since $t\in C^1$ and $E_{p,\lambda}\in C^2$, the first identity
gives $F_\tau'\in C^1$, hence $F_\tau\in C^2$.

Since $u=tz\in\N$, \eqref{eq:Nidentity} gives
\[
 E_{p,\lambda}''(u)[z,z]
 =t^{-2}\{-(2p-2)D_p(u_+)
                      -\lambda(q-2)\norm{u_+}_q^q\}.
\]
Since $p,q>2$ and $\norm{P_\tau}_\Hh$ stays away from zero, the Nehari
identity gives $-E_{p,\lambda}''(u)[z,z]\ge\min\{2p-2,q-2\}\norm z_\Hh^2\ge c>0$
for small $r_0$. As the numerator in \eqref{eq:Schur} is a square,
$F_\tau''(w)[h,h]\ge t^2E_{p,\lambda}''(u)[h,h]$.
By the amplitude estimate, $\norm{u-P_\tau}_\Hh\le C(\rho_\eta+r_0)$.
Hence the uniform continuity of the Hessian on bounded $H^1$ sets
and Lemma~\ref{lem:massive-gap} give
$E_{p,\lambda}''(u)[h,h]\ge(c_1/2)\norm h_\Hh^2$ on $X_\tau$
for small $r_0$ and $\eta$. Since $t$ is bounded away from zero,
this proves \eqref{eq:convexity}.

At $w=0$, the first identity in \eqref{eq:Schur} and
$t(P_\tau)=1+O(\rho_\eta)$ give $\norm{F_\tau'(0)}\le C\rho_\eta$.
Since $F_\tau$ is continuous and strongly convex, it is weakly
lower semicontinuous and attains its minimum on the weakly compact
closed ball. For $\norm w_\Hh=r_0$, \eqref{eq:convexity} gives
\[
 F_\tau'(w)w=F_\tau'(0)w+\int_0^1 F_\tau''(sw)[w,w]\dd s
 \ge c_2r_0^2-C\rho_\eta r_0>0.
\]
At a boundary minimum we would have
$0\le F_\tau'(w)(-w)=-F_\tau'(w)w<0$, a contradiction.
Thus the minimizer is interior and $F_\tau'(w_\tau)=0$.
Strong convexity gives
\[
 c_2\norm{w_\tau}_\Hh^2
 \le (F_\tau'(w_\tau)-F_\tau'(0))w_\tau
 \le C\rho_\eta\norm{w_\tau}_\Hh,
\]
so $\norm{w_\tau}_\Hh\le C\rho_\eta/c_2$.
Strict convexity makes the minimizer unique. Substituting its norm
bound into the amplitude estimate gives \eqref{eq:correction}.
To prove continuity in $\tau$, identify nearby spaces $X_\tau$
by orthogonal projection. Since \eqref{eq:convexity} makes
$F_\tau''(w_\tau)$ uniformly invertible on $X_\tau$, the implicit
function theorem applied to $F_\tau'(w)=0$ gives the required continuity.

By Taylor's formula and the uniform Hessian bound on the transverse ball,
\[
 |F_\tau(w_\tau)-F_\tau(0)|
 \le\norm{F_\tau'(0)}\norm{w_\tau}+C\norm{w_\tau}^2
 =O(\rho_\eta^2).
\]
Along the amplitude segment, Taylor's formula gives
\[
 |F_\tau(0)-E(P_\tau)| =|E(t(P_\tau)P_\tau)-E(P_\tau)| \le
 |t(P_\tau)-1|\,|E'(P_\tau)P_\tau|+C|t(P_\tau)-1|^2 =O(\rho_\eta^2).
\]
Hence
\[
 F_\tau(w_\tau)=F_\tau(0)+O(\rho_\eta^2)
              =E_{p,\lambda}(P_\tau)+O(\rho_\eta^2).
\]
By \eqref{eq:residual-squared-rate}, $\rho_\eta^2=o(\eta)$ uniformly.
Lemma \ref{lem:energy-expansion} therefore gives
\eqref{eq:reduced-values}. Integrating
\eqref{eq:convexity} along the segment from $w_\tau$ to $w$
proves \eqref{eq:transverse-barrier}.
\end{proof}

The following lemma shows that \eqref{eq:chart} parametrizes
an open subset of $\N$.

\begin{lemma}\label{lem:tube}
Let $0<s_-<s_+<\infty$ and fix $r_0>0$ sufficiently small.
Then the map \eqref{eq:chart}, with
$\tau\in(s_-\eta,s_+\eta)$ and $w\in X_\tau$,
$\norm w_\Hh<r_0$, is a local coordinate map onto an open
subset of $\N$, which we call the \emph{concentrating tube} of the
family $P_\tau$. On a slightly enlarged closed scale interval
it is one-to-one after decreasing $r_0$, uniformly for small
$\eta$. The boundary of this tube is contained
in its two scale faces and its transverse norm face.
\end{lemma}
\begin{proof}
Write $\ell=\log(\tau/\eta)$, so that $\tau=\eta e^\ell$ and
$\partial_\ell P_\tau=Z_\tau$. For $u\in\Hh$ we seek $t>0$ and $\ell$
such that
\[
 \Phi_1(t,\ell;u)=\ip{u/t-P_\tau}{P_\tau}_\Hh=0,\qquad
 \Phi_2(t,\ell;u)=\ip{u/t-P_\tau}{Z_\tau}_\Hh=0 .
\]
These equations mean that $u=t(P_\tau+w)$ with $w\in X_\tau$.
Differentiating at fixed $u$ and then using
$\ip w{P_\tau}_\Hh=\ip w{Z_\tau}_\Hh=0$, we obtain
\[
 D_{(t,\ell)}\Phi=
 \begin{pmatrix}
 -t^{-1}\norm{P_\tau}_\Hh^2 & -\ip{Z_\tau}{P_\tau}_\Hh\\[2pt]
 -t^{-1}\ip{P_\tau}{Z_\tau}_\Hh &
 -\norm{Z_\tau}_\Hh^2+\ip w{\partial_\ell Z_\tau}_\Hh
 \end{pmatrix}.
\]
At $w=0$ the determinant is $t^{-1}\det\mathsf G$, where
$\mathsf G=(\ip{e_i}{e_j}_\Hh)_{i,j=1}^2$ with $e_1=P_\tau$ and
$e_2=Z_\tau$. The critical dilation satisfies
\[
 \ip{\sqrt\tau\,u(\tau\,\cdot)}{\sqrt\tau\,v(\tau\,\cdot)}_\D
 =\tau^3\int_{\R^3}\nabla u(\tau x)\cdot\nabla v(\tau x)\dd x
 =\ip uv_\D .
\]
By the proof of Lemma~\ref{lem:projection},
$\norm{P_\tau}_2+\norm{Z_\tau}_2=O(\sqrt\tau)$, so the $L^2$ contribution
to each entry of $\mathsf G$ is $O(\tau)$. Thus \eqref{eq:projected-scaled}
gives
\[
 \norm{P_\tau}_\Hh^2\to D_*,\quad
 \norm{Z_\tau}_\Hh^2\to\norm Z_\D^2,\quad
 \ip{P_\tau}{Z_\tau}_\Hh\to\ip BZ_\D
 =\tfrac12\,\partial_\tau\norm{B_\tau}_\D^2\big|_{\tau=1}=0 .
\]
Hence $\det\mathsf G\to D_*\norm Z_\D^2>0$ uniformly for
$e^\ell\in[s_-/2,2s_+]$. The central Jacobian determinant is bounded
away from zero for $t\in[1/2,2]$. Lemma~\ref{lem:projection} bounds the
first three logarithmic derivatives of $P_\tau$, so the derivatives of
$(\Phi_1,\Phi_2)$ in $(t,\ell)$ are equicontinuous on a fixed neighborhood
of the central parameters, and the quantitative implicit function theorem
yields a unique local inverse $(t,\ell)=\Xi(u)$ with
\[
 |t-t_0|+|\ell-\ell_0|\le C\norm{u-t_0P_{\tau_0}}_\Hh .
\]
For $w\ne0$ only the lower right entry changes. Since
$|\ip w{\partial_\ell Z_\tau}_\Hh|\le C\norm w_\Hh$, decreasing $r_0$
keeps the determinant above half its central value throughout the tube.
The transverse spaces vary smoothly with $\tau$: with $\mathsf G$ as above,
\[
 \Pi_\tau h=h-\sum_{i,j=1}^2 e_i\,(\mathsf G^{-1})_{ij}\,\ip h{e_j}_\Hh,
 \qquad
 \mathsf G^{-1}=\frac1{\det\mathsf G}
 \begin{pmatrix}\norm{Z_\tau}_\Hh^2&-\ip{P_\tau}{Z_\tau}_\Hh\\
 -\ip{Z_\tau}{P_\tau}_\Hh&\norm{P_\tau}_\Hh^2\end{pmatrix}
\]
projects onto $X_\tau$, and together with the derivative bounds it gives
trivializations $\Pi_\tau:X_{\tau_0}\to X_\tau$ with
$c\norm h_\Hh\le\norm{\Pi_\tau h}_\Hh\le C\norm h_\Hh$. Hence the inverse
is defined on a neighborhood in $\Hh$ and \eqref{eq:chart} is a local
coordinate map.

To exclude distant overlaps rescale by the common factor $\sqrt\eta$.
Uniformly on $(t,s)\in[1/2,2]\times[s_-/2,2s_+]$,
\[
 \sqrt\eta\,tP_{\eta s}(\eta\cdot)\longrightarrow t\,B_s
 \quad\text{in }D^{1,2},\quad
 \text{since}\quad
 \norm{\sqrt\eta\,R_{\eta s}(\eta\cdot)}_\D=\norm{R_{\eta s}}_\D
 =O(\sqrt\eta)
\]
by \eqref{eq:Rbound}. The limit $(t,s)\mapsto tB_s$ is injective, because
$tB_s(0)=tb/\sqrt s$ and $\lim_{|y|\to\infty}|y|tB_s(y)=tb\sqrt s$ determine
$t$ and $s$: their product is $t^2b^2$ and their ratio is $1/s$. Setting
\[
 d_0:=\min\bigl\{\norm{tB_s-t'B_{s'}}_\D:
 \ (t,s),(t',s')\in[1/2,2]\times[s_-/2,2s_+],\ |t-t'|+|s-s'|\ge\delta\bigr\}>0
\]
with $\delta$ smaller than the chart size, we have $d_0>0$ by compactness
and injectivity. Suppose $t(P_\tau+w)=t'(P_{\tau'}+w')$ with
$t,t'\in[1/2,2]$ and $\norm w_\Hh,\norm{w'}_\Hh\le r_0$.
If $|t-t'|+|s-s'|\ge\delta$, uniform convergence and $r_0<d_0/(4C)$ give
\[
 d_0/2\le\norm{\sqrt\eta\,(tP_{\eta s}-t'P_{\eta s'})(\eta\cdot)}_\D
 =\norm{t'w'-tw}_\D\le Cr_0<d_0/4,
\]
a contradiction. Thus both pairs lie in one chart, where uniqueness
of the inverse proves injectivity uniformly in $\eta$.

Let $z=P_\tau+w$ with $\norm w_\Hh<r_0$ and $z_+\ne0$. Lemma~\ref{lem:fiber}
gives a unique $t=t(z)>0$ with $tz\in\N$, the root of
$H_z(t)=\norm z_\Hh^2-t^{2p-2}D_p(z_+)-\lambda t^{q-2}\norm{z_+}_q^q$, and
the amplitude estimate $|t(P_\tau+w)-1|\le C(\rho_\eta+\norm w_\Hh)$ of
Lemma~\ref{lem:transverse} keeps $t\in[1/2,2]$ once $r_0$ is small. Hence
the intersection of the full chart with $\N$ is exactly the map
\eqref{eq:chart}, and its image under $s\in(s_-,s_+)$,
$\norm w_\Hh<r_0$ is relatively open in $\N$.

Finally, let $u_n=U(\tau_n,w_n)\to u$ in $\N$, with $u_n$ in
the open tube and $u$ on its relative boundary. For fixed $\eta$,
compactness gives, after extraction,
\[
 \tau_n\to\tau\in[\eta s_-,\eta s_+],\qquad
 t_n=t(P_{\tau_n}+w_n)\to t\in[1/2,2].
\]
Hence $w_n=u_n/t_n-P_{\tau_n}\to u/t-P_\tau=:w$ in $\Hh$.
Passing to the limit in both orthogonality equations gives
$w\in X_\tau$ and $\norm w_\Hh\le r_0$. By uniqueness on the fiber,
$u=U(\tau,w)$. If both inequalities on the scale and the norm were
strict, the local inverse would place $u$ in the open tube.
Thus $\tau\in\{\eta s_-,\eta s_+\}$ or $\norm w_\Hh=r_0$.
\end{proof}

\subsubsection{Two scale derivatives of the reduced energy}
\label{subsec:C2-reduction}
After eliminating the amplitude and transverse variables, the second scale
derivative determines the remaining radial index and kernel. The next lemma estimates the differentiated
residual and trial energy.
Throughout the fixed-parameter reduction, $K$ is fixed as in
\eqref{eq:scale-annulus}, and the fixed scale interval satisfies
$0<s_-<s_*<s_+$. Put $D_\tau=\tau\partial_\tau$ and
\[
 \widehat\rho_\eta=C_K\sup_{s\in[s_-,s_+]}
 \{\eta s+\eta(1+|\log(\eta s)|)
                   +\norm{P_{\eta s}^{q-1}}_{6/5}\}.
\]
By \eqref{eq:local-residual-rate},
$\widehat\rho_\eta^2=o(\eta)$.

\begin{lemma}
\label{lem:differentiated-residual}
Keep $p,\lambda$ fixed when differentiating in $\tau$. Then
\begin{equation}\label{eq:differentiated-residual}
 \max_{0\le j\le2}\sup_s
 \norm{D_\tau^jE'(P_\tau)}_{H^{-1}}
 \le\widehat\rho_\eta,\qquad \tau=\eta s.
\end{equation}
Moreover,
\begin{equation}\label{eq:C2-trial-energy}
 \bigl\|E(P_{\eta s})-A_\eta
 -2\pi b^2\eta\{s-s_*\log(\eta s)\}\bigr\|_{C^2([s_-,s_+])}
 =o(\eta).
\end{equation}
\end{lemma}
\begin{proof}
Throughout the proof $p$ and $\lambda$ are frozen, $\tau=\eta s$ and
$D_\tau=\tau\partial_\tau$.
The positive convolution formulas and $|D_\tau^jf_\tau|\le C_jf_\tau$ give,
pointwise in $x$ and for $j\le3$,
\begin{equation}\label{eq:profile-relative-derivatives}
 |D_\tau^jP_\tau|\le C_jP_\tau,\quad
 |D_\tau^jR_\tau|\le C_jR_\tau,\quad
 |D_\tau^jB_\tau|\le C_jB_\tau,
\end{equation}
whose $H^1$ counterparts for $P_\tau$ are in Lemma~\ref{lem:projection}.
Let $b=a-r$ with $0\le r\le a$, where $a$, $b$ and $r$ obey
\eqref{eq:profile-relative-derivatives}, and let $v>2$ range over a compact
interval. Since $a^v-b^v=a^v\{1-(1-r/a)^v\}$ and $1-(1-t)^v\le vt$ on
$[0,1]$, each Euler derivative of $(1-r/a)^v$ is bounded by $C(r/a)$ when
$r\le a/2$, while for $r>a/2$ the mean-value formula and $a<2r$ give
$|D_\tau^j(a^v-b^v)|\le C(a^v+b^v)\le Ca^{v-1}r$. Hence
$|D_\tau^j(a^v-b^v)|\le Ca^{v-1}r$ whenever $0\le r\le a$ and $j\le2$.
Applying this with $v=p$ and $v=p-1$, the product rule in the two factors of
$\mathcal F_p=(I_\alpha*(\cdot)^p)(\cdot)^{p-1}$ gives, for $j\le2$,
\begin{equation}\label{eq:F-increment}
 |D_\tau^j\{\mathcal F_p(B_\tau)-\mathcal F_p(P_\tau)\}|
 \le C\{(I_\alpha*B_\tau^p)B_\tau^{p-2}R_\tau
       +(I_\alpha*(B_\tau^{p-1}R_\tau))B_\tau^{p-1}\},
\end{equation}
whose $L^{6/5}$ norm is bounded by $C\tau^{1+\eta}$, by the rescaling and the
two weighted HLS estimates in the proof of Lemma~\ref{lem:residual}.
Since $B_\tau(x)=\tau^{-1/2}B(x/\tau)$ and
$\alpha-p+1/2=-5/2+\eta$ for $p=\pc-\eta$, we have
\[
 \mathcal F_p(B_\tau)(\tau y)
 =\tau^{\alpha-(2p-1)/2}W_p(y)=\tau^{-5/2+\eta}W_p(y),
 \qquad W_p=\mathcal F_p(B).
\]
A logarithmic derivative at fixed
$x=\tau y$ therefore acts on the right-hand side as
$-5/2+\eta-y\cdot\nabla_y$, and \eqref{eq:Wdecay} survives at most two Euler
derivatives $y\cdot\nabla_y$, also after one $\partial_p$. For the
convolution terms we use the dilation identity
$y\cdot\nabla(I_\alpha*f)=I_\alpha*(y\cdot\nabla f)+\alpha(I_\alpha*f)$,
obtained by differentiating
$I_\alpha*(f(\lambda\cdot))=\lambda^{-\alpha}(I_\alpha*f)(\lambda\cdot)$ at
$\lambda=1$: Euler derivatives of $B$ are bounded by $CB$, while a $p$
derivative adds at most $C(1+\log(2+|y|))$. The three-region estimates
behind \eqref{eq:Wdecay} therefore give uniform $L^{6/5}$ bounds
for $(y\cdot\nabla)^j W_\xi$ and $(y\cdot\nabla)^j\partial_\xi W_\xi$,
$0\le j\le2$, $p\le\xi\le\pc$. Put
$\mathcal D_\xi=-5/2+\pc-\xi-y\cdot\nabla_y$.
Changing variables after differentiation and using the fundamental
theorem of calculus in $\xi$, we obtain
\begin{equation}\label{eq:exponent-error}
 \begin{aligned}
 &\bigl\|D_\tau^j\{\mathcal F_p(B_\tau)-\mathcal F_{\pc}(B_\tau)\}
       \bigr\|_{6/5}\\
 &\quad\le\int_p^{\pc}
    \bigl\|\partial_\xi\{\tau^{\pc-\xi}\mathcal D_\xi^j W_\xi\}\bigr\|_{6/5}
          \dd\xi
 \le C\eta(1+|\log\tau|),\qquad 0\le j\le2 .
 \end{aligned}
\end{equation}
Since $|D_\tau^j(P_\tau^{q-1})|\le CP_\tau^{q-1}$ by
\eqref{eq:profile-relative-derivatives}, differentiating the exact residual
identity of Lemma~\ref{lem:residual} and inserting
\eqref{eq:F-increment} and \eqref{eq:exponent-error} proves
\eqref{eq:differentiated-residual}.

Let $H(r)=(1-e^{-r})/(4\pi r)$ with $H(0)=1/(4\pi)$ and
$J(\tau)=\iint f_1(y)H(\tau|y-z|)f_1(z)\dd y\dd z$, so that
$\int f_\tau R_\tau=\tau J(\tau)$. For $d=|y-z|$ the functions $rH'(r)$ and
$r^2H''(r)$ are bounded at the origin and decay like $r^{-1}$, while
$|H(r)-H(0)|\le C\min\{r,1\}$; hence
$|\tau d\,H'(\tau d)|+|\tau^2d^2H''(\tau d)|\le C\min\{\tau d,1\}$. On
$\{d\le\tau^{-1}\}$ this makes the kernel error $O(\tau d)$, on the complement
it is $O(1)$ and
$\iint_{\{d>\tau^{-1}\}}f_1f_1\le C\tau\iint f_1f_1d<\infty$.
Since $\int f_1=4\pi b$ by \eqref{eq:cross-leading}, the dominated convergence theorem gives
\[
 J(\tau)=\frac1{4\pi}\Bigl(\int f_1\Bigr)^{2}+O(\tau)=4\pi b^2+O(\tau),\qquad
 D_\tau J(\tau)=O(\tau),\qquad D_\tau^2J(\tau)=O(\tau).
\]
Thus $\norm{P_\tau}_{H^1}^2=D_*-\tau J(\tau)$, and the remainder after
subtracting $D_*-4\pi b^2\tau$ is $O(\tau^2)$ through two Euler
derivatives.
For the nonlocal term put $r_\tau(y)=\sqrt\tau R_\tau(\tau y)$.
By \eqref{eq:R-inner-kernel}, for each fixed $y$,
\[
 \frac{r_\tau(y)}{\tau}
 =\int H(\tau|y-z|)f_1(z)\dd z
 \longrightarrow \frac1{4\pi}\int f_1=b .
\]
For $j=1,2$ the functions $(r\partial_r)^jH(r)$ are bounded and tend
to zero as $r\downarrow0$. The dominated convergence theorem therefore gives
\[
 D_\tau^j\!\left(\frac{r_\tau(y)}{\tau}\right)
 =\int\big[(r\partial_r)^jH\big](\tau|y-z|)f_1(z)\dd z
 \longrightarrow0,\qquad j=1,2 .
\]
The first two Euler derivatives of $\tau H(\tau d)=(1-e^{-\tau d})/(4\pi d)$
are bounded in absolute value by $C\tau H(\tau d)$. Thus, by \eqref{eq:Rbound},
\[
 |D_\tau^j r_\tau|\le Cr_\tau\le C\min\{B,\tau\},\qquad
 \tau^{-1}D_\tau^j r_\tau=(1+D_\tau)^j(r_\tau/\tau)\longrightarrow b
 \quad(0\le j\le2).
\]
Differentiating at fixed $p$ and using $W_{\pc}=f_1$ and \eqref{eq:Wdecay},
we obtain, uniformly for $\tau=\eta s$, $s\in[s_-,s_+]$, as $p\uparrow\pc$,
\[
 D_\tau^j\int W_p(y)r_\tau(y)\dd y
 =\tau\left(b\int f_1+o(1)\right)=\tau(4\pi b^2+o(1)),\qquad 0\le j\le2 .
\]

The remainder in \eqref{eq:Dprojection} likewise retains its
$O(\tau^{2+\eta})$ bound: the scalar remainder
$T=(B-r)^p-B^p+pB^{p-1}r$ satisfies $|D_\tau^jT|\le CB^{p-2}r^2$, its $j=2$
terms being
$p[B^{p-1}-(B-r)^{p-1}]D_\tau^2r+p(p-1)(B-r)^{p-2}(D_\tau r)^2$, and every
differentiated quadratic term in the expansion of the two factors of $D_p$ is
bounded by the two weighted integrals already used in \eqref{eq:Dprojection}.
Finally, by \eqref{eq:profile-relative-derivatives} and
\eqref{eq:power-bound},
\[
 \Bigl|D_\tau^j\int P_\tau^q\Bigr|
 \le C\int P_\tau^q=o(\tau),\qquad j\le2,
\]
since all three powers in \eqref{eq:power-bound} exceed one.
On $\tau=\eta s$ we have
\[
 \tau^\eta=1+\eta\log\tau
       +O_{C^2([s_-,s_+])}\bigl(\eta^2(1+|\log\eta|)^2\bigr).
\]
Using \eqref{eq:Dhomogeneity}, \eqref{eq:Aeta} and
$D_p(B)/(2p)=2\pi b^2s_*+O(\eta)$, we find
\begin{align*}
 E_{p,\lambda}(P_{\eta s})-A_\eta
 &=-2\pi b^2\tau+\frac{4\pi\pc b^2}{p}\tau
      -\frac{D_p(B)}{2p}(\tau^\eta-1)+o_{C^2}(\eta)\\
 &=2\pi b^2\eta\{s-s_*\log(\eta s)\}+o_{C^2}(\eta).
\end{align*}
Here the estimates for the first two Euler derivatives give the
$C^2$ remainder since $\partial_s=s^{-1}D_\tau$ and
$\partial_s^2=s^{-2}(D_\tau^2-D_\tau)$ on $[s_-,s_+]$, with $s_->0$.
\end{proof}

The following lemma controls the correction energy through two scale derivatives.

\begin{lemma}
\label{lem:C2-correction}
Let $j_\eta$ be the reduced energy in Lemma \ref{lem:transverse}.
Then $j_\eta$ is $C^2$ in $s$, and
\begin{equation}\label{eq:C2-correction}
 \norm{j_\eta(\eta s)-E(P_{\eta s})}_{C^2([s_-,s_+])}
       \le C_K\widehat\rho_\eta^2=o(\eta).
\end{equation}
\end{lemma}
\begin{proof}
Use the uniformly bounded smooth identifications of the
fibers $X_\tau$ described in Lemma \ref{lem:tube}. Locally
write them as $T_s:X\to X_{\eta s}$; differentiating the finite-rank
orthogonal projections and using that the Gram matrix is uniformly
invertible gives
\begin{equation}\label{eq:chart-map-bounds}
 \norm{T_s}+\norm{T_s^{-1}}+\norm{T_s'}+\norm{T_s''}\le C,
 \qquad
 \norm{D_\tau^jP_\tau}_{H^1}\le C\norm{P_\tau}_{H^1},\quad j\le3,
\end{equation}
where the second bound follows from the $H^1$ derivative estimates
in Lemma~\ref{lem:projection} and $\norm{P_\tau}_{H^1}^2\to D_*>0$
in \eqref{eq:mass-projection}. A finite cover of $[s_-,s_+]$ makes the
constants independent of $\eta$.

For $y=(a,w)\in\R\times X$ put
\[
 \Phi(s,y)=(1+a)P_{\eta s}+T_sw,
 \qquad H(s,y)=E_{p,\lambda}(\Phi(s,y)),\qquad e(s)=H(s,0).
\]
The equations $H_y=0$ are equivalent to the Nehari equation and
transverse stationarity. In fact, writing $P=P_{\eta s}$ and
$v=T_sw/(1+a)$, we have $\Phi=(1+a)(P+v)$, and
\[
 E_{p,\lambda}'(\Phi)[\Phi]=(1+a)H_a+H_w[w].
\]
If $H_y=0$, then $1+a=t(P+v)$ and $F_{\eta s}'(v)=0$.
Conversely, on the Nehari manifold the derivative of the fiber
factor contributes zero to $F_{\eta s}'$. Thus $F_{\eta s}'(v)=0$
gives $H_w=0$ and then $H_a=0$. Lemma \ref{lem:transverse} yields
the unique small solution with $\norm{y(s)}\le C\widehat\rho_\eta$.

At $y=y(s)$ split
\begin{equation}\label{eq:chart-hessian-blocks}
 H_{yy}=\begin{pmatrix} H_{aa}&H_{aw}\\ H_{wa}&H_{ww}\end{pmatrix},
\end{equation}
with $-C\le H_{aa}\le-c_0$ and $H_{ww}[w,w]\ge c_1\norm w_{H^1}^2$
for $w\in X$. In fact, $E_{p,\lambda}''(P_{\eta s})[P_{\eta s},P_{\eta s}]
\to-(2\pc-2)D_*<0$ uniformly. The transverse estimate follows from
Lemma \ref{lem:massive-gap}, the bounds on $T_s^{-1}$ and the uniform
continuity of the Hessian. Since $H_{aa}^{-1}<0$, completing the square gives
\[
 H_{yy}\cong H_{aa}\oplus\bigl(H_{ww}-H_{wa}H_{aa}^{-1}H_{aw}\bigr),
 \qquad
 H_{ww}-H_{wa}H_{aa}^{-1}H_{aw}\ge H_{ww}\ge c_1.
\]
Since the mixed block is bounded, $\norm{H_{yy}^{-1}(s,y(s))}\le C$.
The splitting also gives index one. As $H\in C^2$, the implicit
function theorem gives $y\in C^1$.

The following weighted estimates apply for every $2<q<4$.
Put $d(s)=H_y(s,0)=\bigl(\ip{E'_{p,\lambda}(P_{\eta s})}{P_{\eta s}},
\ip{E'_{p,\lambda}(P_{\eta s})}{T_s\cdot}\bigr)$,
the residual paired with the amplitude and transverse directions.
Lemma \ref{lem:differentiated-residual}, applied to the residual identity of
Lemma \ref{lem:residual} and to \eqref{eq:chart-map-bounds}, gives
\begin{equation}\label{eq:chart-derivative-estimates}
 \norm{d}_{C^2}\le C\widehat\rho_\eta,\qquad
 \norm{H_{sy}(s,y)-H_{sy}(s,0)}\le C\norm y,
\end{equation}
and
\begin{equation}\label{eq:chart-second-taylor}
 |H_{ss}(s,y)-e''(s)-d''(s)[y]|\le C\norm y^2 .
\end{equation}
In fact, let $v>2$, $a>0$ and $|b_1|+|b_2|\le C_0a$. Then for $h\in\R$,
\begin{align}\label{eq:weighted-power-taylor}
 |[(a+h)_+^{v-2}-a^{v-2}]b_1|
     &\le C(a+|h|)^{v-2}|h|,\notag\\
 |[(a+h)_+^{v-2}-a^{v-2}-(v-2)a^{v-3}h]b_1^2|
     &\le C(a+|h|)^{v-2}h^2,\\
 |[(a+h)_+^{v-1}-a^{v-1}-(v-1)a^{v-2}h]b_2|
     &\le C(a+|h|)^{v-2}h^2.\notag
\end{align}
For $|h|\le a/2$, the three brackets are bounded respectively by
$Ca^{v-3}|h|$, $Ca^{v-4}h^2$ and $Ca^{v-3}h^2$ by Taylor's formula
on $[a/2,3a/2]$. Multiplication by $|b_1|$, $b_1^2$ and $|b_2|$
gives the stated bounds. For $|h|>a/2$ use $a\le2|h|$ and
$(a+h)_+\le3|h|$ in each weighted term.
For the local term apply \eqref{eq:weighted-power-taylor}
with $a=P_{\eta s}$, $b_1=\partial_sP_{\eta s}$,
$b_2=\partial_s^2P_{\eta s}$ and $v=q$. H\"older's inequality with the pair
$(q/(q-2),q/2)$ gives
\[
 \int\bigl|[(P+h)_+^{q-2}-P^{q-2}]\partial_sPh\bigr|\dd x
 \le C\bigl(\norm{P}_q^{q-2}+\norm{h}_q^{q-2}\bigr)\norm{h}_q^2
 \le C\norm{h}_{H^1}^2
\]
on a bounded ball, and the same bound covers the remaining two lines.

For the nonlocal term apply \eqref{eq:weighted-power-taylor} with $v=p$ to
the four factors $u_+^p$, $u_+^{p-1}b_2$, $u_+^{p-2}b_1^2$ and
$u_+^{p-1}b_1$ occurring in its first two scale derivatives. The bilinear
form of the HLS inequality,
\begin{equation}\label{eq:bilinear-HLS}
 \iint F(x)I_\alpha(x-y)G(y)\dd x\dd y
 \le C\norm{F}_{6/(3+\alpha)}\norm{G}_{6/(3+\alpha)} ,
\end{equation}
reduces both factors to $L^{6/(3+\alpha)}$. Since $t_p=6p/(3+\alpha)$
satisfies $p/t_p=(3+\alpha)/6$, H\"older's inequality gives
\[
 \norm{u_+^{p-2}b_1^2}_{6/(3+\alpha)}\le\norm u_{t_p}^{p-2}\norm{b_1}_{t_p}^2,
 \qquad
 \norm{u_+^{p-1}b_1}_{6/(3+\alpha)}\le\norm u_{t_p}^{p-1}\norm{b_1}_{t_p}.
\]
Hence the quadratic remainder in each factor has norm at most
$C(\norm P_{t_p}+\norm h_{t_p})^{p-2}\norm h_{t_p}^2$, and products of two
linear remainders obey the same order bound. Terms containing $a\partial_sP+T_s'w$ or
$a\partial_s^2P+T_s''w$ are bounded by $C\norm y$ in $H^1$; their cross terms
are controlled by the first inequality in
\eqref{eq:weighted-power-taylor}, and their quadratic terms by boundedness
of the Hessian. This proves
\eqref{eq:chart-derivative-estimates}--\eqref{eq:chart-second-taylor} for
the entire chart.

Differentiating $H_y=0$ now gives
\[
 y'=-H_{yy}^{-1}H_{ys},\qquad
 \norm{y'}\le C\norm{H_{ys}(s,y(s))}\le C\widehat\rho_\eta,
\]
since $H_{ys}(s,0)=d'(s)=O(\widehat\rho_\eta)$ and
\eqref{eq:chart-derivative-estimates} applies at $y(s)$. Writing
$j(s)=H(s,y(s))$, stationarity $H_y(s,y(s))=0$ gives the exact formulas
\begin{equation}\label{eq:corrected-second-derivative}
 j'=H_s(s,y(s)),\qquad
 j''=H_{ss}(s,y(s))-H_{sy}H_{yy}^{-1}H_{ys}.
\end{equation}
The last expression is continuous, so $j\in C^2$. Since
$H_y(s,y)=0$, Taylor's formula from $y=y(s)$ to zero gives
\[
 |j-e|\le\int_0^1 t\,|H_{yy}(s,ty)[y,y]|\dd t\le C\norm y^2.
\]
For the first derivative we obtain
\[
 |j'-e'|\le\int_0^1|H_{sy}(s,ty)[y]|\dd t
 \le C\bigl(\widehat\rho_\eta+\norm y\bigr)\norm y\le C\widehat\rho_\eta^2,
\]
and, by \eqref{eq:chart-second-taylor} with $H_{ss}(s,0)=e''$,
\[
 |j''-e''|
 \le|H_{ss}(s,y)-H_{ss}(s,0)|+|H_{sy}H_{yy}^{-1}H_{ys}|
 \le C\widehat\rho_\eta\norm y+C\norm y^2+C\widehat\rho_\eta^2
 \le C\widehat\rho_\eta^2 .
\]
Since $\norm y\le C\widehat\rho_\eta$, these are \eqref{eq:C2-correction}.
\end{proof}

The following theorem combines the trial expansion with the correction
estimate to obtain the $C^2$ expansion of the reduced energy.

\begin{theorem}
\label{thm:C2-reduction}
As $\eta\downarrow0$, uniformly for $\lambda\in K$,
\begin{equation}\label{eq:C2-reduction}
 j_\eta(\eta s)=A_\eta+2\pi b^2\eta\{s-s_*\log(\eta s)\}+o(\eta)
 \quad\text{in } C^2([s_-,s_+]).
\end{equation}
For sufficiently small $\eta$,
$s\mapsto j_\eta(\eta s)$ has exactly one critical point in $(s_-,s_+)$, and
\begin{equation}\label{eq:positive-scale-curvature}
 \frac{\mathrm d^2}{\mathrm ds^2}j_\eta(\eta s)
       \ge\frac{\pi b^2s_*\eta}{s_+^2}>0.
\end{equation}
\end{theorem}
\begin{proof}
Put $J=[s_-,s_+]$, where $0<s_-<s_*<s_+$.
By Lemmas \ref{lem:differentiated-residual} and \ref{lem:C2-correction},
\begin{align*}
 &\norm{j_\eta(\eta s)-A_\eta-2\pi b^2\eta\{s-s_*\log(\eta s)\}}_{C^2(J)}
 \le \norm{j_\eta(\eta s)-E_{p,\lambda}(P_{\eta s})}_{C^2(J)}\\
 &\qquad +\norm{E_{p,\lambda}(P_{\eta s})-A_\eta
       -2\pi b^2\eta\{s-s_*\log(\eta s)\}}_{C^2(J)}=o(\eta)
\end{align*}
uniformly for $\lambda\in K$. This proves \eqref{eq:C2-reduction}.
Write the remainder as $\eta R_\eta(s)$,
so that $\norm{R_\eta}_{C^2(J)}\to0$ uniformly for $\lambda\in K$.
Since $\norm{R_\eta''}_{L^\infty(J)}\to0$, differentiating in $s$ at fixed $\eta$ gives
\[
 \frac{\dd}{\dd s}j_\eta(\eta s) =\eta\left[2\pi b^2\left(1-\frac{s_*}{s}\right)+R_\eta'(s)\right],
 \quad \frac{\dd^2}{\dd s^2}j_\eta(\eta s) =\eta\left[\frac{2\pi b^2s_*}{s^2}+R_\eta''(s)\right]
 \ge\frac{\pi b^2s_*\eta}{s_+^2}>0
\]
for small $\eta$.
Set $J_\eta(s)=j_\eta(\eta s)$. Since $s_-<s_*<s_+$,
\[
 \eta^{-1}J_\eta'(s_\pm)\to2\pi b^2(1-s_*/s_\pm),\qquad
 J_\eta'(s_-)<0<J_\eta'(s_+).
\]
Hence $J_\eta''>0$ gives a unique zero $s_\eta$ of $J_\eta'$, with
\[
 |s_\eta-s_*|=\frac{s_\eta}{2\pi b^2}|R_\eta'(s_\eta)|
 \le\frac{s_+}{2\pi b^2}\norm{R_\eta'}_{L^\infty(J)}\to0 .
\]
The lower bound for $J_\eta''$ above is \eqref{eq:positive-scale-curvature}.
\end{proof}

\subsubsection{Uniform reduction for variable coefficients}
We now allow $\lambda$ to vary with $\eta$. The function $A_q$
in \eqref{eq:window-control} measures the contribution of the local
term to the reduced action relative to $\eta$.

The function
\begin{equation}\label{eq:scalar}
 f(s)=2\pi b^2(s-s_*\log s)
\end{equation}
satisfies $f'(s)=2\pi b^2(s-s_*)/s$. Hence $s_*$ is its unique
minimizer. For $s_-=s_*/2$ and $s_+=2s_*$,
\begin{equation}\label{eq:endpoint-gaps}
 f(s_*/2)-f(s_*)=2\pi b^2s_*(\log2-1/2)>0, \quad f(2s_*)-f(s_*)=2\pi b^2s_*(1-\log2)>0.
\end{equation}

For $r>0$ small, let
\begin{equation}\label{eq:joint-tube}
 \Omega_\eta(r)=\bigl\{U(\eta s,v):s_-<s<s_+,\quad
            v\in X_{\eta s},\quad \norm v_\Hh<r\bigr\},
\end{equation}
where $U$ is given by \eqref{eq:chart}. For variable $\lambda$ the
choice $r=\sqrt\eta$ gives uniform control of the local term on
the entire tube.

\begin{proposition}\label{prop:joint-reduction}
Fix $0<\alpha<3$ and $2<q<4$. There are $\varepsilon,d_0>0$ and
$\Lambda>e$ such that if
\begin{equation}\label{eq:uniform-smallness}
 \lambda\ge\Lambda,\qquad 0<\eta=\pc-p\le\varepsilon,\qquad
 \lambda A_q(\eta)\le\varepsilon,
\end{equation}
then the action on $\N$ has exactly one critical point $b_\eta$
in $\Omega_\eta(\sqrt\eta)$. It is a strict local minimum and
a positive solution of \eqref{eq:problem}. Moreover,
\begin{equation}\label{eq:uniform-barrier}
 \inf_{\partial_\N\Omega_\eta(\sqrt\eta)} E\ge E(b_\eta)+d_0\eta .
\end{equation}
The transverse Hessian is uniformly positive on the tube. Let
$J=[s_-,s_+]$ and $J_\eta(s)=j_\eta(\eta s)$ for $s\in J$. Then
\begin{equation}\label{eq:reduced-signs}
 J_\eta'(s_-)<0<J_\eta'(s_+),\qquad
 J_\eta''(s)\ge\frac{\pi b^2s_*\eta}{s_+^2}>0\quad(s\in J).
\end{equation}

If, in addition,
\begin{equation}\label{eq:joint-smallness}
 \eta\to0,\qquad \lambda\ge\Lambda,\qquad \lambda A_q(\eta)\to0,
\end{equation}
then
\begin{equation}\label{eq:reduced-model}
 J_\eta(s)=A_\eta+2\pi b^2\eta\{s-s_*\log(\eta s)\}+o_{C^2(J)}(\eta).
\end{equation}
Let $s_\eta\in(s_-,s_+)$ be the unique critical point of $J_\eta$
given by \eqref{eq:reduced-signs}. Then $s_\eta\to s_*$ and
\begin{equation}\label{eq:joint-bubble}
 \begin{aligned}
 \norm{b_\eta-P_{\eta s_\eta}}_\Hh
 &\le C\big[\eta(1+|\log\eta|)+\sqrt\eta\,\lambda A_q(\eta)\big]
 =o(\sqrt\eta),\\
 E_{p,\lambda}(b_\eta)&=c_*+2\pi b^2s_*\eta\log(1/\eta)+O(\eta).
 \end{aligned}
\end{equation}
\end{proposition}
\begin{proof}
Fix $\Lambda>e$. We first work along an arbitrary sequence
satisfying \eqref{eq:joint-smallness}.
Write $E=E_{p,\lambda}$, $\tau=\eta s$ and $P=P_\tau$ for $s\in J$. We keep $p$ and $\lambda$ fixed
when differentiating in $s$. By Lemma \ref{lem:projection-window}
and \eqref{eq:profile-relative-derivatives},
\begin{equation}\label{eq:local-term-small}
 \left\|\frac{\lambda}{q}\int P_{\eta s}^q\right\|_{C^2(J)}
 \le C\lambda\eta A_q(\eta)=o(\eta).
\end{equation}
In fact, $s\partial_s=D_\tau$ and $s^2\partial_s^2=D_\tau^2-D_\tau$.
Since $\eta^{(q-2)/2}\le A_q(\eta)$, the Cauchy--Schwarz
inequality and \eqref{eq:local-Hessian-small} give, for $0\le j\le2$,
\[
 \left|\int \partial_s^j(P^{q-1})h\right|
 \le C\left(\int P^q\right)^{1/2}
       \left(\int P^{q-2}h^2\right)^{1/2}
 \le C\sqrt\eta\, A_q(\eta)\norm h_\Hh .
\]
For the remaining terms we use \eqref{eq:F-increment} and
\eqref{eq:exponent-error}, which are independent of $\lambda$. Thus
\begin{equation}\label{eq:remainder-sizes}
 \norm{E'(P_{\eta s})}_{C^2(J;H^{-1})}\le C\rho,\qquad
 \rho=\eta(1+|\log\eta|)+\sqrt\eta\,\lambda A_q(\eta)=o(\sqrt\eta).
\end{equation}

Use the coordinates of Lemma \ref{lem:C2-correction} and put
\[
 y=(a,w)\in\R\times X,\qquad
 L_sy=aP+T_sw,\qquad H(s,y)=E(P+L_sy).
\]
For any fixed $R>0$ and $\norm h_\Hh\le R\sqrt\eta$,
\eqref{eq:local-Hessian-small} and the Sobolev inequality yield
\begin{equation}\label{eq:tube-hessian}
 \lambda\int(P+|h|)^{q-2}\zeta^2
 \le C_R\lambda\eta^{(q-2)/2}\norm\zeta_\Hh^2
 =o(1)\norm\zeta_\Hh^2 .
\end{equation}
The nonlocal Hessian is uniformly continuous on this ball by
\eqref{eq:nonlocal-bilinear}. Applying Lemma \ref{lem:massive-gap}
at one fixed coefficient and using \eqref{eq:tube-hessian} to
change that coefficient to $\lambda$, we obtain
\[
 E''(P+h)[\zeta,\zeta]\ge c\norm\zeta_\Hh^2
 \quad(\zeta\in X_\tau),\qquad
 E''(P+h)[P,P]=-(2\pc-2)D_*+o(1).
\]
Consequently $A=H_{yy}(s,0)$ has index one and a uniformly bounded
inverse by completion of the square. Moreover,
\[
 \sup_{\norm y\le R\sqrt\eta}\norm{H_{yy}(s,y)-A}=o(1),
 \qquad \norm{H_y(s,0)}\le C\rho .
\]
The map $y\mapsto y-A^{-1}H_y(s,y)$ is a contraction of this ball
into itself. Its fixed point $y(s)$ is $C^1$ and satisfies
$\norm{y(s)}\le C\rho$. Local choices of $T_s$ give the same
corrected profile by uniqueness.

Write $d(s)=H_y(s,0)$ and $e(s)=H(s,0)$. By
\eqref{eq:remainder-sizes} and \eqref{eq:chart-map-bounds},
$\norm d_{C^2(J)}\le C\rho$ in the local coordinates.
For the local power the weighted bounds \eqref{eq:weighted-power-taylor}
involve integrals bounded by
\[
 \lambda\int(P+|h|)^{q-2}|\xi\zeta|
 \le C_R\lambda\eta^{(q-2)/2}\norm\xi_\Hh\norm\zeta_\Hh
\]
by \eqref{eq:tube-hessian}. Taking $h=L_sy$ and using the
nonlocal estimates of Lemma \ref{lem:C2-correction} gives
\[
 \norm{H_{sy}(s,y)-d'(s)}\le C\norm y,\qquad
 |H_{ss}(s,y)-e''(s)-d''(s)[y]|\le C\norm y^2 .
\]
Write $y(s)=(a(s),w(s))$ and put $v_s=T_sw(s)/(1+a(s))$.
As in Lemma~\ref{lem:C2-correction}, $H_y(s,y(s))=0$ gives
$F_{\eta s}'(v_s)=0$ and
$J_\eta(s)=F_{\eta s}(v_s)=H(s,y(s))$. Thus
\begin{equation}\label{eq:schur-complement}
 J_\eta'=H_s,\qquad
 J_\eta''=H_{ss}-H_{sy}H_{yy}^{-1}H_{ys},\qquad
 \norm{J_\eta-e}_{C^2(J)}\le C\rho^2=o(\eta).
\end{equation}
Here the derivatives of $H$ are evaluated at $(s,y(s))$.
In fact, stationarity bounds $|J_\eta-e|$ by $C\norm y^2$,
and integration of $H_{sy}$ bounds $|J_\eta'-e'|$ by
$C(\rho+\norm y)\norm y$. The last displayed estimates give the
same order for $|J_\eta''-e''|$.
Combining \eqref{eq:schur-complement} with the trial expansion
\eqref{eq:C2-trial-energy} at a fixed coefficient and the estimate
\eqref{eq:local-term-small} for the change in the local term gives
\eqref{eq:reduced-model}. Differentiating in $s$, we obtain, uniformly on $J$,
\[
 \frac{J_\eta'(s)}{\eta}=2\pi b^2\left(1-\frac{s_*}{s}\right)+o(1),
 \qquad
 \frac{J_\eta''(s)}{\eta}=\frac{2\pi b^2s_*}{s^2}+o(1).
\]
Since $s_-=s_*/2$ and $s_+=2s_*$, we get
$J_\eta'(s_-)/\eta\to-2\pi b^2$ and $J_\eta'(s_+)/\eta\to\pi b^2$.
Moreover, $J_\eta''/\eta\ge\pi b^2s_*/s_+^2>0$ for small $\eta$.
This proves \eqref{eq:reduced-signs}. Hence $J_\eta'$ has a unique zero
$s_\eta$, and $1-s_*/s_\eta=o(1)$ gives $s_\eta\to s_*$.

By Lemma \ref{lem:tube} the profile $b_\eta=U(\eta s_\eta,v_{s_\eta})$
is critical on $\N$, hence a positive solution by
Lemmas~\ref{lem:PS} and~\ref{lem:regularity}. The amplitude and
transverse block has index one and trivial kernel. Its Schur
complement is $J_\eta''(s_\eta)>0$. Since
$b_\eta=P_{\eta s_\eta}+L_{s_\eta}y(s_\eta)$, the uniform bound on
$L_s$ and $\norm{y(s_\eta)}\le C\rho$ give the first estimate in
\eqref{eq:joint-bubble}. For the second, use $E(b_\eta)=J_\eta(s_\eta)$
in \eqref{eq:reduced-model} and note that $A_\eta=c_*+O(\eta)$ and
$s_\eta-s_*\log s_\eta$ is bounded.

For $v\in X_\tau$ with $\norm v_\Hh\le\sqrt\eta$, the fiber
equation gives $t(P+v)=1+O(\rho+\norm v_\Hh)$. In fact, its residual
at one is $O(\rho+\norm v_\Hh)$ and its slope near one is bounded
away from zero by $D_p((P+v)_+)\to D_*>0$. Thus
\eqref{eq:tube-hessian} applies also to $U(\tau,v)-P$ with a larger
fixed radius. The denominator in \eqref{eq:Schur} is negative, so
$F_\tau''(v)\ge 2cI$ for some $c>0$. Consequently
\begin{equation}\label{eq:transverse-coercivity}
 F_{\eta s}(v)\ge J_\eta(s)+c\norm{v-v_s}_\Hh^2,
 \qquad \sup_{s\in J}\norm{v_s}_\Hh=o(\sqrt\eta).
\end{equation}
For small $\eta$, the points $v_s$ lie in the interior of the
transverse balls. Strict convexity forces every critical point in
$\Omega_\eta(\sqrt\eta)$ to lie on this graph. By \eqref{eq:reduced-signs},
$b_\eta$ is therefore the unique critical point in $\Omega_\eta(\sqrt\eta)$
and a strict local minimum on $\N$. Lemma~\ref{lem:tube} and
\eqref{eq:endpoint-gaps} now yield \eqref{eq:uniform-barrier}.
In fact, on the two scale faces \eqref{eq:reduced-model} and
\eqref{eq:transverse-coercivity} give
\[
 F_{\eta s}(v)-E(b_\eta)
 \ge\eta\bigl(\min_{s\in\partial J}f(s)-f(s_*)\bigr)+o(\eta).
\]
On the face $\norm v_\Hh=\sqrt\eta$, the lower bound is
$c(\sqrt\eta-o(\sqrt\eta))^2$ by \eqref{eq:transverse-coercivity}.
Here the assertion about the boundary in Lemma~\ref{lem:tube}
also applies to the shrinking tube. For fixed parameters a convergent
sequence in the tube admits a subsequence along which the scale and
amplitude converge. Since the amplitude stays away from zero, the
transverse coordinates converge strongly. An interior limit lies
in the open tube by the local coordinate property.

Choose $d_0$ strictly between zero and
$\frac12\min\{c,f(s_-)-f(s_*),f(s_+)-f(s_*)\}$.
The preceding argument gives this same $d_0$, the positive
transverse lower bound and \eqref{eq:reduced-signs} eventually
along every sequence satisfying \eqref{eq:joint-smallness}.
If no $\varepsilon>0$ gave the asserted conclusions under
\eqref{eq:uniform-smallness}, we could choose exceptional pairs with
\[
 \lambda_n\ge\Lambda,\qquad 0<\eta_n\le1/n,\qquad
 \lambda_n A_q(\eta_n)\le1/n .
\]
These pairs satisfy \eqref{eq:joint-smallness}, so the same $d_0$,
transverse bound and signs hold for all large $n$, contrary to the
choice of the exceptional pairs.
\end{proof}

The next consequence specifies the rates for which the asymptotic
expansion holds.
\begin{corollary}\label{thm:power-window}
Let $2<q<4$ and $\lambda\to\infty$. If
\[
 0<\eta=\pc-p=
 \begin{cases}
  o(\lambda^{-\sigma_0(q)}),&q\ne3,\\
  o(\lambda^{-2}\ell_\lambda^{-2}),&q=3,
 \end{cases}
\]
then \eqref{eq:reduced-model} and \eqref{eq:joint-bubble} hold with
$s_\eta\to s_*$. In particular, these conclusions hold uniformly
for $0<\eta\le\lambda^{-\sigma}$ whenever $\sigma>\sigma_0(q)$.
\end{corollary}
\begin{proof}
For $q\ne3$, $\lambda A_q(\eta)=(\lambda^{\sigma_0(q)}\eta)^{1/\sigma_0(q)}
\to0$. For $q=3$, fix $a>0$ and put $h=a\lambda^{-2}\ell_\lambda^{-2}$.
Eventually $\eta\le h<e^{-1}$. Since
$A_3'(r)=(\log(1/r)-1)/(2\sqrt r)>0$ on $(0,e^{-1})$,
\begin{equation}\label{eq:variable-cubic-smallness}
 \lambda A_3(\eta)\le\lambda A_3(h)=
 \sqrt a\,\frac{1-\log a+2\ell_\lambda+2\mathcal L_\lambda}{\ell_\lambda}
 \longrightarrow 2\sqrt a .
\end{equation}
Letting $a\downarrow0$ proves \eqref{eq:joint-smallness}.
In particular, monotonicity near zero gives
\begin{equation}\label{eq:window-sup-power}
 \sup_{0<\eta\le\lambda^{-\sigma}}\lambda A_q(\eta)
 =
 \begin{cases}
  \lambda^{1-\sigma/\sigma_0(q)},&q\ne3,\\
  \lambda^{1-\sigma/2}(1+\sigma\ell_\lambda),&q=3
 \end{cases}
 \longrightarrow0
\end{equation}
for $\sigma>\sigma_0(q)$. Proposition~\ref{prop:joint-reduction}
gives the claimed expansions.
\end{proof}

\begin{remark}\label{rem:log-window}
Suppose $\zeta>0$ for $q\ne3$ and $\zeta>2$ for $q=3$.
Then $0<\eta\le\lambda^{-\sigma_0(q)}(1+\log\lambda)^{-\zeta}$
implies the hypotheses of Corollary~\ref{thm:power-window}.
Hence the same conclusion holds uniformly in this range.
\end{remark}

\section{Multiplicity and spectral properties}\label{sec:multiplicity}
The reduced minimum and the ground-state bound provide two
distinct Nehari minima. A mountain pass between them gives a third state.
We first take $\lambda$ in a fixed compact interval and then use
Proposition~\ref{prop:joint-reduction} to treat the joint limit.
Below we abbreviate the ground state,
the second radial minimum and the mountain-pass state by
$g_\eta,b_\eta,t$, respectively.

\begin{theorem}\label{thm:fixed-coefficient}
There is $\Lambda>0$ such that, for every compact interval
$K\subset[\Lambda,\infty)$, one can choose $\eta_K>0$ with the following property.
If $\lambda\in K$, $0<\eta<\eta_K$ and $p=\pc-\eta$, then:
\begin{enumerate}
\item Equation \eqref{eq:problem} has positive radial solutions
$g_\eta,b_\eta,t$ with
\begin{equation}\label{eq:ordered}
 E(g_\eta)<c_*/4<c_*<E(b_\eta)<E(t).
\end{equation}
The state $g_\eta$ is a least-action ground state.
\item There is a scale $\tau_\eta\simeq s_*\eta$ such that
\begin{equation}\label{eq:concentration-main}
 \sqrt{\tau_\eta}\,b_\eta(\tau_\eta\,\cdot)
 \longrightarrow B_1
 \quad\text{in }D^{1,2}(\R^3)\text{ and }L^6(\R^3).
\end{equation}
Furthermore, uniformly for $\lambda\in K$,
\begin{equation}\label{eq:main-asymptotic}
 \begin{split}
 E(b_\eta)&=c_*+\frac{c_*}{\pc-1}\eta\log(1/\eta)+O(\eta),\\
 M(b_\eta)&=\frac{c_*}{\pc-1}\eta+o(\eta),\qquad
 \norm{b_\eta}_\infty\ge c\eta^{-1/2}.
 \end{split}
\end{equation}
\item The solutions can be chosen so that their full and radial
Morse indices coincide and
\[
 \ind(g_\eta)=\ind(b_\eta)=1,\qquad
 1\le\ind(t)\le2,\qquad
 \nu_{\rad}(g_\eta)=\nu_{\rad}(b_\eta)=0.
\]
The state $g_\eta$ is the unique ground state modulo translations,
and $b_\eta$ is unique within its concentrating tube.
For each positive solution the full
kernel consists of its radial kernel and the three translation
modes.
\end{enumerate}
\end{theorem}

The proof occupies Sections~\ref{sec:three}--\ref{sec:radial-nondegeneracy},
with the nonradial spectrum treated in Section~\ref{sec:angular}.

\subsection{Variational construction and Morse index bounds}\label{sec:three}
Let $s_-=s_*/2$ and $s_+=2s_*$. The endpoint gaps in
\eqref{eq:endpoint-gaps} give a strict local Nehari minimum
near the projected bubble.

\begin{proposition}\label{prop:high}
Fix a compact $K\Subset(0,\infty)$. Then, for $\lambda\in K$ and all
sufficiently small $\eta>0$, there is a positive radial solution $b_\eta$
which is a local minimum of $E|_\N$. It satisfies
\eqref{eq:concentration-main} and \eqref{eq:main-asymptotic}.
For some $r_0,d>0$ the neighborhood $\Omega_\eta(r_0)$ defined
in \eqref{eq:joint-tube} satisfies
\begin{equation}\label{eq:barrier}
 \inf_{\partial_\N\Omega_\eta(r_0)}E\ge E(b_\eta)+d\eta.
\end{equation}
\end{proposition}
\begin{proof}
By \eqref{eq:reduced-values}, uniformly for $s\in[s_-,s_+]$ and $\lambda\in K$,
\[
 j_\eta(\eta s)=A_\eta+2\pi b^2s_*\eta\log(1/\eta)+\eta f(s)+o(\eta).
\]
Choose $d>0$ so small that
\[
 4d\le\min\{f(s_-)-f(s_*),f(s_+)-f(s_*)\}.
\]
For small $\eta$ the remainder is bounded by $d\eta$. Thus
\[
 j_\eta(\eta s_\pm)-j_\eta(\eta s_*)
 \ge\eta\big(f(s_\pm)-f(s_*)-2d\big)\ge2d\eta .
\]
Hence every minimizer $s_\eta$ is interior. By minimality,
\[
 0\le f(s_\eta)-f(s_*)=
 \frac{j_\eta(\eta s_\eta)-j_\eta(\eta s_*)}{\eta}+o(1)\le o(1).
\]
Since $f$ has a unique minimum on $[s_-,s_+]$, compactness gives
$s_\eta\to s_*$ uniformly in $\lambda\in K$ and in the choice of minimizer. Set
\[
 \tau_\eta=\eta s_\eta,\qquad
 b_\eta=U(\tau_\eta,w_{\tau_\eta}).
\]
Let $\Omega_\eta(r_0)$ be the tube of Lemma \ref{lem:tube}
with scales in $(s_-\eta,s_+\eta)$ and transverse radius
$r_0$. On each scale fiber the unique minimum is
$w_\tau$, and its energy is $j_\eta(\tau)$. Thus $b_\eta$
is a minimum over this open subset of $\N$.
If $h\in T_{b_\eta}\N$, choose a $C^1$ curve in the tube
through $b_\eta$ with derivative $h$, using the coordinates
of Lemma \ref{lem:tube}. Minimality along both signs of
the curve parameter gives $E_{p,\lambda}'(b_\eta)h=0$.
Hence $b_\eta$ is a constrained critical point.
The natural-constraint argument of Lemma \ref{lem:PS}
then gives the full weak equation, and Lemma
\ref{lem:regularity} gives strict positivity.

On a scale face, transverse minimality and the previous
endpoint estimate give
\[
 F_{\eta s_\pm}(w)\ge j_\eta(\eta s_\pm)
 \ge j_\eta(\eta s_*)+2d\eta
 \ge E_{p,\lambda}(b_\eta)+2d\eta.
\]
On the norm face, $\norm w=r_0$ and
$\norm{w_\tau}\le r_0/2$ for small $\eta$. Since
$j_\eta(\tau)\ge E_{p,\lambda}(b_\eta)$ for every scale,
\eqref{eq:transverse-barrier} gives
\[
 F_\tau(w)\ge E_{p,\lambda}(b_\eta)
                   +\frac{c_2}2(r_0-r_0/2)^2
 =E_{p,\lambda}(b_\eta)+c_2r_0^2/8.
\]
For sufficiently small $\eta$ we also have $d\eta\le c_2r_0^2/8$.
The boundary description in Lemma \ref{lem:tube}
proves \eqref{eq:barrier} on every boundary component.

The correction estimates imply
\begin{equation}\label{eq:high-H1}
 \norm{b_\eta-P_{\tau_\eta}}_{H^1}=o(\sqrt\eta).
\end{equation}
Rescaling, using invariance of the gradient and $L^6$ norms,
proves \eqref{eq:concentration-main}. The energy expansion
gives
\[
 E_{p,\lambda}(b_\eta)=A_\eta+2\pi b^2s_*\eta\log(1/\eta)
                         +\eta f(s_*)+o(\eta).
\]
Since $A_\eta=c_*+O(\eta)$ and $2\pi b^2s_*>0$, this lies strictly
above $c_*$ for small $\eta$.
Combining \eqref{eq:high-H1},
$\norm{P_{\tau_\eta}}_2=O(\sqrt\eta)$ and
\eqref{eq:mass-leading}, we obtain
\[
 |M(b_\eta)-M(P_{\tau_\eta})|
 \le 2\norm{P_{\tau_\eta}}_2\norm{b_\eta-P_{\tau_\eta}}_2
          +\norm{b_\eta-P_{\tau_\eta}}_2^2=o(\eta).
\]
Thus $M(b_\eta)=2\pi b^2s_*\eta+o(\eta)$. For concentration, use
\[
 \norm{\sqrt{\tau_\eta}(b_\eta-P_{\tau_\eta})(\tau_\eta\,\cdot)}_\D
 =\norm{b_\eta-P_{\tau_\eta}}_\D=o(\sqrt\eta).
\]
The same equality holds in $L^6$, giving both convergences in
\eqref{eq:concentration-main} by \eqref{eq:projected-scaled}.
In particular, the $L^6$ convergence gives
$0<c\le\norm{\sqrt{\tau_\eta}\,b_\eta(\tau_\eta\cdot)}_{L^6(B_1)}
\le |B_1|^{1/6}\sqrt{\tau_\eta}\norm{b_\eta}_\infty$.
Since $\tau_\eta/\eta\to s_*>0$, we get $\norm{b_\eta}_\infty\ge c\eta^{-1/2}$.
\end{proof}

\begin{proof}[Proof of Theorem \ref{thm:fixed-coefficient} (existence and separation)]
Choose $\Lambda$ as in Lemma~\ref{lem:ground} and fix a compact interval
$K\subset[\Lambda,\infty)$. For $\lambda\in K$, let $g_\eta$ be the
ground state given by that lemma and let $b_\eta,\Omega_\eta(r_0)$ be as in
Proposition~\ref{prop:high}. Since $b_\eta$ minimizes the action in the tube and
$\inf_{\partial_\N\Omega_\eta(r_0)}E_{p,\lambda}\ge E_{p,\lambda}(b_\eta)+d\eta$,
for small $\eta$ we have
\[
 m_{p,\lambda}=E_{p,\lambda}(g_\eta)<c_*/4<c_*<E_{p,\lambda}(b_\eta)
 =\inf_{\overline\Omega_\eta(r_0)}E_{p,\lambda}.
\]
Hence $g_\eta\notin\overline\Omega_\eta(r_0)$.

Put $z(s)=(1-s)b_\eta+sg_\eta$ for $0\le s\le1$. Since $z(s)>0$
and $t(u)=1$ on $\N$, Lemma~\ref{lem:fiber} gives
\[
 \gamma(s)=t(z(s))z(s),\qquad
 \gamma\in C([0,1],\N),\quad \gamma(0)=b_\eta,\quad\gamma(1)=g_\eta .
\]
Set
\begin{equation}\label{eq:mountain-level}
 c_{\rm mp}=\inf_{\gamma\in\Gamma}\max_{s\in[0,1]}
 E_{p,\lambda}(\gamma(s)),\qquad
 \Gamma=\{\gamma\in C([0,1],\N):\gamma(0)=b_\eta,
 \ \gamma(1)=g_\eta\}.
\end{equation}
Since $\gamma([0,1])$ is compact, $c_{\rm mp}\le\max_s E_{p,\lambda}(\gamma(s))<\infty$.
Every $\gamma\in\Gamma$ starts at $b_\eta\in\Omega_\eta(r_0)$ and ends at
$g_\eta\notin\overline\Omega_\eta(r_0)$, so by continuity there is $s_0$ with
$\gamma(s_0)\in\partial_\N\Omega_\eta(r_0)$, and \eqref{eq:barrier} gives
$E_{p,\lambda}(\gamma(s_0))\ge E_{p,\lambda}(b_\eta)+d\eta$. Taking the
infimum over $\Gamma$,
\begin{equation}\label{eq:mp-gap}
 c_{\rm mp}\ge E_{p,\lambda}(b_\eta)+d\eta
              >\max\{E_{p,\lambda}(b_\eta),E_{p,\lambda}(g_\eta)\},
\end{equation}
the last inequality because
$E_{p,\lambda}(b_\eta)-E_{p,\lambda}(g_\eta)\ge c_*-c_*/4=3c_*/4>d\eta$ for
small $\eta$.
We use a deformation on $\N$ at this level, with
$\nabla_\N E_{p,\lambda}$ the constrained gradient. If there were no
Palais--Smale sequence at $c_{\rm mp}$, there would be $\delta,\sigma>0$ with
\begin{equation}\label{eq:mp-noncritical-band}
 |E_{p,\lambda}(u)-c_{\rm mp}|\le2\delta
 \quad\Longrightarrow\quad
 \norm{\nabla_\N E_{p,\lambda}(u)}_{\Hh}\ge\sigma .
\end{equation}
Choose $2\delta<d\eta$. Let $\varphi\in C^\infty(\R,[0,1])$ equal one on
$|r-c_{\rm mp}|\le\delta$ and vanish for $|r-c_{\rm mp}|\ge2\delta$.
On $\N$ with the metric induced by $\Hh$ consider the vector field
\[
 V(u)=-\varphi(E_{p,\lambda}(u))\,
       \frac{\nabla_\N E_{p,\lambda}(u)}
            {\norm{\nabla_\N E_{p,\lambda}(u)}_{\Hh}},
\]
extended by zero off the band. Since $\N$ and the action are $C^2$,
the constrained gradient is $C^1$. By \eqref{eq:mp-noncritical-band},
$V$ is locally Lipschitz and $\norm{V(u)}_{\Hh}\le1$. Its flow $\Phi_t$
exists for all $t\ge0$. In fact, the speed bound makes each trajectory
Cauchy as $t$ approaches a finite maximal time. Since $\N$ is closed,
the limit lies in $\N$, so the local flow extends the trajectory
beyond that time, contradicting its maximality.
The energy is nonincreasing along the flow, and on the central band
\[
 \frac{\dd}{\dd t}E_{p,\lambda}(\Phi_t(u))
 =-\norm{\nabla_\N E_{p,\lambda}(\Phi_t(u))}_{\Hh}\le-\sigma .
\]
Both endpoints are fixed by the flow, since
$E_{p,\lambda}(b_\eta),E_{p,\lambda}(g_\eta)\le c_{\rm mp}-d\eta
<c_{\rm mp}-2\delta$ by \eqref{eq:mp-gap}. Take now $\gamma\in\Gamma$ with
$\max_sE_{p,\lambda}(\gamma(s))\le c_{\rm mp}+\delta$ and set
$\gamma_T=\Phi_T\circ\gamma$, again a path in $\Gamma$. For
$T=2\delta/\sigma$, each point either reaches energy at most
$c_{\rm mp}-\delta$ by time $T$ or loses at least $\sigma T$ in energy.
Since $\gamma_T\in\Gamma$, we get
\[
 c_{\rm mp}\le\max_{s\in[0,1]}E_{p,\lambda}(\gamma_T(s))
 \le c_{\rm mp}+\delta-\sigma T=c_{\rm mp}-\delta<c_{\rm mp},
\]
a contradiction.
We thus obtain $v_n\in\N$ with
$E_{p,\lambda}(v_n)\to c_{\rm mp}$ and
$\norm{\nabla_\N E_{p,\lambda}(v_n)}_{\Hh}\to0$. Lemma \ref{lem:PS}
supplies a subsequence $v_n\to t$ in $\Hh$ together with a constrained
critical point $t\in\N$, $\nabla_\N E_{p,\lambda}(t)=0$, of action
$E_{p,\lambda}(t)=c_{\rm mp}$. The same lemma and Lemma \ref{lem:regularity}
make it positive and radial. The second inequality in \eqref{eq:mp-gap} now gives
$E_{p,\lambda}(b_\eta)<E_{p,\lambda}(t)$, which completes the chain
\eqref{eq:ordered}.

Since the action is translation invariant, the strict inequalities in
\eqref{eq:ordered} distinguish three translation classes. Concentration and
mass follow from Proposition \ref{prop:high}; the index assertions are proved
next.
\end{proof}

For a positive solution $v$ of \eqref{eq:problem}, the
real Hessian is
\begin{align}\label{eq:Hessian}
 Q_v(h)=\int(|\nabla h|^2+h^2)
 &-(p-1)\int(I_\alpha*v^p)v^{p-2}h^2\notag\\
 &-p\int(I_\alpha*(v^{p-1}h))v^{p-1}h
 -\lambda(q-1)\int v^{q-2}h^2.
\end{align}
We denote by $Q_v(h,k)$ the associated symmetric bilinear form,
so that $Q_v(h)=Q_v(h,h)$.
The full real Morse index is the maximal dimension of a
subspace of $H^1$ on which $Q_v$ is negative definite;
the radial index is defined on $H^1_{\rad}$.
The index at prescribed mass is defined by restriction to
$\{h:\int vh=0\}$.

The following proposition gives the index bounds supplied by the
variational construction for the three states.

\begin{proposition}\label{prop:indices}
Let $g_\eta,b_\eta,t$ be the solutions in Theorem \ref{thm:fixed-coefficient}. Then
\begin{equation}\label{eq:indices}
 \ind(g_\eta)=\ind_{\rad}(g_\eta)=\ind_{\rad}(b_\eta)=1.
\end{equation}
The mountain-pass state $t$ can be chosen with $1\le\ind_{\rad}(t)\le2$.
All three solutions have full Morse index at least one.
\end{proposition}
\begin{proof}
Testing \eqref{eq:Hessian} with $h=v$ and using the equation
gives
\begin{equation}\label{eq:negative-direction}
 Q_v(v)=-(2p-2)D_p(v)-\lambda(q-2)\norm v_q^q<0.
\end{equation}
Since $N(u)=E_{p,\lambda}'(u)u$ and $E_{p,\lambda}'(v)=0$,
differentiating $N$ at $v$ gives
\[
 T_v\N=\{h:N'(v)h=0\}=\{h:Q_v(v,h)=0\}.
\]
For each $h\in\Hh$, set
\[
 a_h=\frac{Q_v(v,h)}{Q_v(v,v)},\qquad h_0=h-a_hv.
\]
Then $h_0\in T_v\N$ and
$Q_v(h,h)=Q_v(h_0,h_0)+a_h^2Q_v(v,v)$.
Since $Q_v(v,v)<0$, the line $\Span\{v\}$ intersects $T_v\N$ only
at zero and contributes one negative direction. Additivity of the
index under this $Q_v$-orthogonal splitting gives
\begin{equation}\label{eq:index-split}
 \ind_{\rad}(v)=1+\ind(Q_v|_{T_v\N}).
\end{equation}
Since $g_\eta$ and $b_\eta$ are local minima on $\N$, their
constrained indices vanish. Thus \eqref{eq:index-split} gives
radial index one for both solutions.
To justify nonnegativity on the tangent space using only
$C^1$ regularity of $\N$, fix $h\in T_v\N$ and let $\tau(s)$ be the
fiber parameter defined by $\tau(s)(v+sh)\in\N$ with $\tau(0)=1$.
Set $u(s)=\tau(s)(v+sh)$. Differentiating the constraint gives
\[
 0=N'(v)u'(0)=\tau'(0)Q_v(v,v)+Q_v(v,h)=\tau'(0)Q_v(v,v).
\]
By \eqref{eq:negative-direction}, $\tau'(0)=0$, so
$u(s)=v+sh+o_{H^1}(s)$. Taylor expansion at the critical point gives
\[
 E_{p,\lambda}(u(s))
 =E_{p,\lambda}(v)+\tfrac12 s^2 Q_v(u'(0),u'(0))+o(s^2)
 =E_{p,\lambda}(v)+\tfrac12 Q_v(h)s^2+o(s^2).
\]
As $u(s)\in\N$ and $v$ is a local minimum on $\N$, the coefficient of
$s^2$ is nonnegative: $Q_v(h)\ge0$ for every $h\in T_v\N$.
For the full-space index of $g_\eta$ take
$\mathcal M=\N_{\mathrm{full}}(E_+)$ as in the proof of
Lemma~\ref{lem:ground}. By the rearrangement comparison there,
\[
 E_+(g_\eta)=m_{p,\lambda}\le E_+(v)\quad(v\in\mathcal M),\qquad
 T_{g_\eta}\mathcal M=\{h\in H^1:Q_{g_\eta}(g_\eta,h)=0\}.
\]
For any such $h$ the curve $\tau(s)(g_\eta+sh)$ in $\mathcal M$ with
$\tau(0)=1$ satisfies
$\tau'(0)Q_{g_\eta}(g_\eta,g_\eta)+Q_{g_\eta}(g_\eta,h)=0$. Thus $\tau'(0)=0$ and
\[
 0\le E_+(\tau(s)(g_\eta+sh))-E_+(g_\eta)=\tfrac12s^2 Q_{g_\eta}(h)+o(s^2).
\]
Dividing by $s^2$ and letting $s\to0$ gives $Q_{g_\eta}(h)\ge0$.
Since $H^1=\R g_\eta\oplus T_{g_\eta}\mathcal M$ is a
$Q_{g_\eta}$-orthogonal splitting, \eqref{eq:negative-direction} gives
\[
 \ind(g_\eta)=1+\ind(Q_{g_\eta}|_{T_{g_\eta}\mathcal M})=1 .
\]

We use the deformation argument of Ghoussoub~\cite{Ghoussoub} to estimate the
mountain-pass index, allowing for degenerate critical points.
Put $F=E_{p,\lambda}|_\N$, $c=c_{\rm mp}$ and
\[
 \mathcal O=\{u\in\N:F(u)<c\},\qquad
 K=\{u\in\N:F(u)=c,\ \nabla_\N F(u)=0\}.
\]
The existence argument above gives $K\ne\varnothing$, and
Lemma~\ref{lem:PS} gives compactness of $K$. By \eqref{eq:mp-gap},
$b_\eta,g_\eta\in\mathcal O$. If a path in $\mathcal O$ joined them,
its maximum would be strictly below $c$, contrary to \eqref{eq:mountain-level}.
Thus they lie in distinct path components of $\mathcal O$.
At $z\in K$ the free derivative vanishes, so the Hessian of $F$ is
$Q_z|_{T_z\N}$. The compact radial embeddings into $L^q$ and
$L^{6p/(3+\alpha)}$, together with the HLS inequality, make this form
a compact perturbation of the identity on $T_z\N$.

Suppose that $\ind(Q_z|_{T_z\N})\ge2$ at every $z\in K$. Choose a
two-dimensional negative subspace of $T_z\N$ and a closed complement
$Y$. In a $C^2$ chart $\Psi$ centered at $z$ with these tangent
coordinates, put $f(x,y)=F(\Psi(x,y))$, $x\in\R^2$, $y\in Y$.
Since $Df(0,0)=0$ and $D^2_{xx}f(0,0)$ is negative definite, there
exist $a,r,s>0$ such that
\[
 D^2_{xx}f(x,y)\le-aI\quad (|x|\le r,\ \norm y<s),\qquad
 \sup_{|x|=r,\,\norm y<s}f(x,y)<c .
\]
In fact, the first bound gives $f(x,0)\le c-a r^2/2$ on $|x|=r$.
Compactness of this circle gives the second bound upon decreasing $s$.
Let $U_z$ be the image of the open cylinder. If $f(x,y)<c$ in the
cylinder, choose a unit vector $e\in\R^2$ with $D_x f(x,y)e\le0$.
Until the ray meets $|x+te|=r$ we have
\[
 f(x+te,y)\le f(x,y)+tD_x f(x,y)e-at^2/2<c .
\]
The side $\{|x|=r,\ \norm y<s\}$ is path connected and lies below
$c$. Hence $U_z\cap\mathcal O$ lies in a single path component $C_z$
of $\mathcal O$, and $z\in\overline{C_z}$ by taking $y=0$.
If $w\in K\cap U_z$, points of $U_w\cap\mathcal O$ arbitrarily close
to $w$ also belong to $U_z$, so $C_w=C_z$.
The assignment $z\mapsto C_z$ is locally constant on the compact set
$K$. It has finitely many values, with disjoint compact fibers
$K_C=\{z\in K:C_z=C\}$. Choose pairwise disjoint open neighborhoods
$U_C$ of $K_C$ contained in $\bigcup_{z\in K_C}U_z$. Then
$U_C\cap\mathcal O\subset C$. Put $U=\bigcup_C U_C$. Since the path
components of the open set $\mathcal O$ are open, adjoining $U_C$
to its respective component leaves a disjoint open partition of
$\mathcal O\cup U$. Thus no path in this union joins the two endpoints.

For $r>0$ write $V_r=\{u\in\N:\operatorname{dist}_{\Hh}(u,K)<r\}$
and choose $\varepsilon>0$ with $V_{3\varepsilon}\subset U$.
Lemma~\ref{lem:PS} gives $\delta,\sigma>0$ such that
\[
 |F(u)-c|\le2\delta,\quad u\notin V_\varepsilon
 \quad\Longrightarrow\quad \norm{\nabla_\N F(u)}_{\Hh}\ge\sigma .
\]
Otherwise Lemma~\ref{lem:PS} would give a subsequence $u_n\to u\in K$
with $0<\varepsilon\le\operatorname{dist}_{\Hh}(u_n,K)\le\norm{u_n-u}_\Hh\to0$,
a contradiction.
Decrease $\delta$ so that $2\delta<d\eta$ and $T=2\delta/\sigma<\varepsilon$.
Take $\varphi$ as in the proof of Theorem~\ref{thm:fixed-coefficient}
for this $\delta$ and put
\[
 \chi(u)=\min\{1,\max\{0,\operatorname{dist}_{\Hh}(u,K)/\varepsilon-1\}\}.
\]
On $\N$ use the field
\[
 V(u)=
 \begin{cases}
 -\varphi(F(u))\chi(u)\dfrac{\nabla_\N F(u)}{\norm{\nabla_\N F(u)}_{\Hh}},
   & |F(u)-c|<2\delta,\ u\notin V_\varepsilon,\\[4pt]
 0,&\text{otherwise}.
 \end{cases}
\]
The gradient bound and the vanishing of the cutoffs at the boundary
make $V$ locally Lipschitz. Its flow fixes both endpoints and has
speed at most one. If a trajectory $u(t)$ ends outside $U$, then
$\operatorname{dist}_{\Hh}(u(T),K)\ge3\varepsilon$. Thus, for $0\le t\le T$,
\[
 \operatorname{dist}_{\Hh}(u(t),K)\ge3\varepsilon-(T-t)>2\varepsilon,
 \qquad \chi(u(t))=1 .
\]
If $F(u(0))\le c+\delta$ and $F(u(T))>c-\delta$, then
$|F(u(t))-c|\le\delta$ throughout. Hence
$F(u(T))\le c+\delta-\sigma T=c-\delta$, a contradiction.
By the definition of $c$, some path in $\Gamma$ has maximum at most
$c+\delta$. Its deformation therefore lies in $\mathcal O\cup U$
and joins distinct members of the disjoint open partition above, a contradiction.
Consequently some $t\in K$ satisfies $\ind(Q_t|_{T_t\N})\le1$, and
\eqref{eq:index-split} gives $\ind_{\rad}(t)\le2$. The amplitude
direction in \eqref{eq:negative-direction} gives the lower bound one
for the radial and full indices of each of the three solutions.
\end{proof}

\subsection{Angular spectrum and rigidity}\label{sec:angular}
Let $U$ be any positive solution of \eqref{eq:problem} in the
subcritical range considered above. All kernels and indices are taken over the real field.

\subsubsection{Symmetry of every positive solution}
We use the method of moving planes, as in Xia, Zhang and Zhang~\cite[\S3]{XiaZhangZhang},
to prove radial symmetry and strict decrease.

\begin{proposition}
\label{prop:all-positive-radial}
Let $p>3$ and $p<3+\alpha$, and let $U$ be a positive $H^1$
solution of \eqref{eq:problem}. Then $U$ is radially symmetric
about some point and strictly decreasing in the distance from it.
\end{proposition}
\begin{proof}
Write $V=I_\alpha*U^p$. By Lemma~\ref{lem:regularity} and its proof,
$U\in H^2$, $U,V\in L^\infty$ and $U$ decays exponentially.
Local elliptic regularity gives $U\in C^1$.
The reflection argument below applies for $2<p\le\pc$ under these hypotheses.

For a plane $x_1=a$, put $x^a=(2a-x_1,x_2,x_3)$,
$\Sigma_a=\{x_1<a\}$, $U_a(x)=U(x^a)$, and similarly $V_a$. For
distinct $x,y\in\Sigma_a$ we have $|x-y|<|x^a-y|$. Thus
\begin{equation}\label{eq:kernel-reflection}
 I_\alpha(x-y)-I_\alpha(x^a-y)
 =A_\alpha(3)\bigl(|x-y|^{\alpha-3}-|x^a-y|^{\alpha-3}\bigr)>0
\end{equation}
for interior points, the kernel being decreasing. Since $y\mapsto y^a$ maps
$\Sigma_a$ isometrically onto its complement and $|\cdot|^{\alpha-3}$ is
symmetric, this gives, for $x\in\Sigma_a$,
\begin{equation}\label{eq:reflection-potential}
 V(x)-V_a(x)=\int_{\Sigma_a}
 [I_\alpha(x-y)-I_\alpha(x^a-y)]
 [U(y)^p-U_a(y)^p]\dd y .
\end{equation}
Let $E_a=\{x\in\Sigma_a:U(x)>U_a(x)\}$ and extend
$w=(U-U_a)_+$ by zero outside $\Sigma_a$; then $w\in H^1$. By the mean-value
formula $U^p-U_a^p=p\xi^{p-1}(U-U_a)$ with $\xi$ between $U_a$ and $U$,
and on $E_a$ one has $\xi\le U$ and $U-U_a=w$, while $U-U_a\le0$ off
$E_a$. Inserting this into \eqref{eq:reflection-potential} and using
\eqref{eq:kernel-reflection},
\begin{equation}\label{eq:reflection-w}
 (V-V_a)_+\le p\,I_\alpha*\bigl(\mathbf1_{E_a}U^{p-1}w\bigr)
 \qquad\text{on }\Sigma_a .
\end{equation}
On $E_a$ we have the identity and inequality
\[
 VU^{p-1}-V_aU_a^{p-1} =V(U^{p-1}-U_a^{p-1})+(V-V_a)U_a^{p-1} \le(p-1)VU^{p-2}w+(V-V_a)_+U^{p-1}.
\]
Also $U^{q-1}-U_a^{q-1}\le(q-1)U^{q-2}w$ there. Subtracting
the equations and testing with $w$ now gives
\begin{align}\label{eq:moving-plane-estimate}
 \int(|\nabla w|^2+w^2)
 &=\int_{E_a}\bigl[(VU^{p-1}-V_aU_a^{p-1})
   +\lambda(U^{q-1}-U_a^{q-1})\bigr]w\notag\\
 &\le\int_{E_a}A_Uw^2
 +p\int_{E_a}U^{p-1}w\,\bigl(I_\alpha*(\mathbf1_{E_a}U^{p-1}w)\bigr),\notag\\
 A_U&=(p-1)VU^{p-2}+\lambda(q-1)U^{q-2},
\end{align}
where \eqref{eq:reflection-w} bounds the contribution of the
potential difference. One can first test with cutoffs and then pass
to the limit by the following estimates.
Boundedness and exponential decay give $A_U\in L^{3/2}$. Put
\begin{equation}\label{eq:moving-plane-exponent}
 t=\frac{6(p-1)}{2+\alpha},\qquad
 \frac{p-1}{t}+\frac16=\frac{3+\alpha}{6},\qquad
 g=\mathbf1_{E_a}U^{p-1}w .
\end{equation}
Since $2<p\le\pc$, we have $1<t\le6$ and $U\in L^t$.
By H\"older's inequality and the bilinear HLS inequality
\eqref{eq:HLS-bilinear},
\begin{equation}\label{eq:reflection-form}
 \int(I_\alpha*g)g
 \le C_\alpha\norm g_{6/(3+\alpha)}^2
 \le C_\alpha\norm{\mathbf1_{E_a}U}_t^{2p-2}\norm w_6^2.
\end{equation}
Thus \eqref{eq:moving-plane-estimate} and the Sobolev inequality yield
\begin{align}\label{eq:moving-plane-smallness}
 \norm w_{H^1}^2
 &\le \bigl(\norm{\mathbf1_{E_a}A_U}_{3/2}
       +pC_\alpha\norm{\mathbf1_{E_a}U}_t^{2p-2}\bigr)\norm w_6^2\notag\\
 &\le C\bigl(\norm{\mathbf1_{E_a}A_U}_{3/2}
          +\norm{\mathbf1_{E_a}U}_t^{2p-2}\bigr)\norm{\nabla w}_2^2 .
\end{align}
Since $E_a\subset\Sigma_a$, the coefficient of $\norm{\nabla w}_2^2$
tends to zero as $a\to-\infty$. Thus $w=0$ for all sufficiently negative $a$.

Let $a_0$ be the supremum of those $a$ for which $U\le U_b$ on
$\Sigma_b$ for every $b\le a$. If $a_0=\infty$, then for $s>x_1$
we can take $b=(s+x_1)/2$ and obtain $0<U(x_1,x')\le U(s,x')\to0$
as $s\to\infty$, a contradiction. By continuity, $U\le U_{a_0}$ in
$\Sigma_{a_0}$. Since the kernel difference in \eqref{eq:kernel-reflection}
is positive, \eqref{eq:reflection-potential} gives $V-V_{a_0}\le0$.
Subtracting the equations yields
\begin{equation}\label{eq:moving-plane-supersolution}
 (-\Delta+1)(U_{a_0}-U)
 =\bigl(V_{a_0}U_{a_0}^{p-1}-VU^{p-1}\bigr)
 +\lambda\bigl(U_{a_0}^{q-1}-U^{q-1}\bigr)\ge0
 \quad\text{in }\Sigma_{a_0},
\end{equation}
the right-hand side being a sum of nonnegative terms. The strong maximum
principle therefore gives either $U=U_{a_0}$, or $U<U_{a_0}$ in the interior
of $\Sigma_{a_0}$.
In the second case choose $R$ so large that
\begin{equation}\label{eq:moving-plane-tail}
 \norm{\mathbf1_{\R^3\setminus B_R}A_U}_{3/2}
 +\norm{\mathbf1_{\R^3\setminus B_R}U}_t^{2p-2}<\epsilon .
\end{equation}
Next choose $\delta>0$ so that the same sum over
$B_R\cap\{|x_1-a_0|<2\delta\}$ is less than $\epsilon$, by absolute
continuity of the integrals. On the compact set
$K=\overline B_R\cap\{x_1\le a_0-\delta\}$ the difference $U_{a_0}-U$
has a positive minimum. Hence $U_a>U$ on $K$ for
$a_0\le a\le a_0+\sigma$ with some $0<\sigma<\delta$.
For such $a$, $E_a$ lies in the union of the tail and the strip.
Taking $\epsilon$ small in \eqref{eq:moving-plane-smallness} gives
$w=0$ for all $a\in[a_0,a_0+\sigma]$. Thus $a_0+\sigma\le a_0$,
a contradiction. Hence $U=U_{a_0}$.

If $U=U_a$ for some $a<a_0$, composing the reflections gives
$0<U(x_1,x')=U(x_1+2n(a_0-a),x')\to0$ as $n\to\infty$, a contradiction.
Since $U_a-U\ge0$ and satisfies \eqref{eq:moving-plane-supersolution}
with $a$ in place of $a_0$, the strong maximum principle gives
$U_a-U>0$ in $\Sigma_a$. The Hopf lemma then gives
\[
 \partial_1(U_a-U)=-2\partial_1U<0\quad\text{on }\{x_1=a\}.
\]
Consequently $U$ increases strictly up to the symmetry plane and
decreases strictly on the other side. The same argument applies in
every direction. Since $U$ attains its maximum, every symmetry plane
contains any chosen maximum point $x_*$. Reflection invariance then
gives radial symmetry about $x_*$ and $U'(r)<0$ for $r>0$.
\end{proof}

\subsubsection{The real linearized operator}
Center $U$ at the origin and set $g_U=U^{p-1}$. The operator is
\begin{equation}\label{eq:full-linearization}
 L_U h=-\Delta h+h-A_Uh
             -p g_U\bigl(I_\alpha*(g_Uh)\bigr).
\end{equation}
We claim that the integral operator with kernel
$g_U(x)I_\alpha(x-y)g_U(y)$ is compact on $L^2$.
Since $g_U$ is bounded, the Schur norm of the part with $|x-y|<d$
is at most $C\int_0^d r^{\alpha-1}\dd r=O(d^\alpha)$.
For fixed $d>0$, the kernel on $|x-y|\ge d$ is bounded by
$C_d g_U(x)g_U(y)$. Since $g_U\in L^2$ by exponential decay,
this part is Hilbert--Schmidt. Letting $d\downarrow0$ gives compactness. This proves the claim.

Since $A_U$ is bounded, $L_U$ is self-adjoint on $L^2$ with domain
$H^2$ and form domain $H^1$. Since $A_U$ vanishes at infinity, local
Rellich compactness makes multiplication by $A_U$ relatively compact
with respect to $-\Delta+1$. Thus Weyl's theorem gives
\begin{equation}\label{eq:essential-spectrum}
 \sigma_{\rm ess}(L_U)=[1,\infty).
\end{equation}
In particular the negative index and the dimension of the
kernel are finite. Differentiating the equation gives
$L_U\partial_iU=0$ for $i=1,2,3$. These derivatives belong
to $H^2$: first they belong to $H^1$, and the differentiated
equation has an $L^2$ right side by the boundedness just proved.

\subsubsection{Comparison of all angular Riesz kernels}
We decompose the linearized operator into spherical
harmonics.
Let $Y_{\ell m}$ be an orthonormal real spherical-harmonic
basis on $\mathbb S^2$, with eigenvalue $\ell(\ell+1)$,
$m=1,\ldots,2\ell+1$, and write $\dd\mu(r)=r^2\dd r$.
Let $\mathfrak c_\alpha$ denote the coefficient of
$|x|^{\alpha-3}$ in \eqref{eq:riesz}. The Funk--Hecke
formula gives the angular kernel
\begin{equation}\label{eq:angular-kernel}
 K_\ell(r,s)=2\pi\mathfrak c_\alpha\int_{-1}^1
 (r^2+s^2-2rsx)^{-(3-\alpha)/2}P_\ell(x)\dd x,
\end{equation}
so convolution sends $f(r)Y_{\ell m}$ to
$Y_{\ell m}\int K_\ell(r,s)f(s)\dd\mu(s)$.

We prove the following angular kernel comparison directly in dimension
three. See also Fan, Li and Zhang~\cite[\S4.3, (4.31)--(4.32)]{FanLiZhang}.

\begin{lemma}\label{lem:angular-kernels}
Let $0<\alpha<3$. Then, for all integers $\ell\ge0$ and almost every $r,s>0$,
\begin{equation}\label{eq:kernel-monotonicity}
 0<K_{\ell+1}(r,s)<K_\ell(r,s).
\end{equation}
\end{lemma}

\begin{proof}
Put $\beta=(3-\alpha)/2$ and, for $t>0$,
$h_\ell(t)=\int_{-1}^1 e^{tx}P_\ell(x)\dd x$.
Rodrigues' formula, integrated by parts $\ell$ times, gives
\begin{equation}\label{eq:legendre-positive}
 h_\ell(t)=\frac{t^\ell}{2^\ell\ell!}
       \int_{-1}^1 e^{tx}(1-x^2)^\ell\dd x>0.
\end{equation}
One more integration by parts gives
\[
 \frac{h_{\ell+1}(t)}{h_\ell(t)}
 =\frac{\int_{-1}^1 x e^{tx}(1-x^2)^\ell\dd x}
        {\int_{-1}^1 e^{tx}(1-x^2)^\ell\dd x}\in(0,1).
\]
The numerator is positive by pairing $x$ and $-x$; the
strict upper bound follows from $x<1$ almost everywhere.
For $r\ne s$, the Laplace representation of a negative power,
\[
 |x-y|^{\alpha-3}=\frac{1}{\Gamma(\beta)}
   \int_0^\infty z^{\beta-1}e^{-z|x-y|^2}\dd z,
 \qquad \beta=\frac{3-\alpha}{2}>0,
\]
gives the following. Write $x=(r,\omega)$, $y=(s,\omega')$ with
$\omega,\omega'\in S^2$. Then
$|x-y|^2=r^2+s^2-2rs\,\omega\cdot\omega'$, so the exponential
factors as $e^{-z(r^2+s^2)}e^{2zrs\,\omega\cdot\omega'}$.
For a spherical harmonic $Y_{\ell m}$, the Funk--Hecke formula gives
\[
 \int_{S^2}e^{2zrs\,\omega\cdot\omega'}Y_{\ell m}(\omega')\,\dd\omega'
 =2\pi h_\ell(2zrs)Y_{\ell m}(\omega).
\]
Substitution yields the absolutely convergent integral
\begin{equation}\label{eq:angular-laplace}
 K_\ell(r,s)=\frac{2\pi\mathfrak c_\alpha}{\Gamma(\beta)}
 \int_0^\infty z^{\beta-1}e^{-z(r^2+s^2)}
                    h_\ell(2zrs)\dd z.
\end{equation}
Since $h_\ell(2zrs)>0$ by \eqref{eq:legendre-positive} and all
remaining factors are nonnegative, the integrand is positive.
The two inequalities now follow under this positive integral.
For $\alpha\le1$ the angular integral at $r=s$ can diverge.
This measure-zero diagonal is not assigned a finite value
in the assertion. All form formulas follow by truncating
the Laplace integral and then passing to the limit;
\eqref{eq:HLS-bilinear} controls the resulting bilinear forms.
\end{proof}

The sector form, independent of $m$, is
\begin{align}\label{eq:sector-form}
 Q_\ell[f]&=\int_0^\infty\left\{|f'|^2+
   \left(\frac{\ell(\ell+1)}{r^2}+1-A_U(r)\right)f^2\right\}\dd\mu(r)
   \notag\\
 &\quad-p\int_0^\infty\!\int_0^\infty
 K_\ell(r,s)g_U(r)g_U(s)f(r)f(s)\dd\mu(r)\dd\mu(s).
\end{align}
The domain is the Friedrichs form domain of the corresponding
angular sector of $H^1$. Smooth functions supported away from
zero and infinity form a core; this also follows by the usual
radial cutoffs and the three-dimensional Hardy inequality.

The following theorem uses the kernel comparison to reduce the full index
and kernel to the radial sector and translation modes.

\begin{theorem}
\label{thm:angular-spectrum}
Let $U$ be a centered positive solution as in Proposition
\ref{prop:all-positive-radial}. Then
\begin{equation}\label{eq:full-radial-spectrum}
 \begin{gathered}
 \ind(U)=\ind_{\rad}(U),\qquad \dim\ker L_U=\nu_{\rad}(U)+3,\\
 \ker L_U=\ker(L_U|_{L^2_{\rad}})\oplus\Span\{\partial_i U:1\le i\le3\}.
\end{gathered}
\end{equation}
The degree-one sector is nonnegative and its radial
coefficient kernel is $\Span\{U'\}$. Every sector of degree
$\ell\ge2$ is strictly positive. Let
\[
 \mathcal X_U=
 \left(L^2_{\rad}(\R^3)\oplus\Span\{\partial_iU:1\le i\le3\}\right)^{\perp_{L^2}} .
\]
Then there exists $c_U>0$ such that
$Q_U(h)\ge c_U\norm h_{H^1}^2$ for all $h\in\mathcal X_U\cap H^1$.
\end{theorem}
\begin{proof}
Let $w=-U'>0$. The differentiated equation says $L_1w=0$.
For a smooth compactly supported coefficient $f$ away
from zero, multiply this identity by $f^2/w$ and integrate
by parts in $\dd\mu$. Subtracting from \eqref{eq:sector-form}
and symmetrizing the integral term gives the identity
\begin{align}\label{eq:nonlocal-ground-transform}
 Q_1[f]&=\int_0^\infty w^2\left|\left(\frac f w\right)'\right|^2\dd\mu
 +\frac p2\iint K_1(r,s)g_U(r)g_U(s)w(r)w(s)\notag\\
 &\hspace{37mm}\times
 \left(\frac{f(r)}{w(r)}-\frac{f(s)}{w(s)}\right)^2
                                  \dd\mu(r)\dd\mu(s)\ge0.
\end{align}
There are no boundary terms for these tests. Positivity
extends to the form domain by core approximation.

The zero eigenvalue in this sector is simple. Otherwise
choose a real zero eigenfunction $f$ orthogonal to $w$.
The derivative term is unchanged by replacing $f$ by
$|f|$, and the kernel is positive, whence
$0\le Q_1[|f|]\le Q_1[f]=0$. Equality forces
\[
 \iint K_1g_U(r)g_U(s)
       (|f(r)f(s)|-f(r)f(s))\dd\mu(r)\dd\mu(s)=0.
\]
Since $K_1,g_U>0$, we get $f(r)f(s)\ge0$ for a.e. $(r,s)$.
Thus $f$ has a fixed sign. Since $w>0$ and $f\ne0$,
$0=\big|\int fw\,\dd\mu\big|=\int |f|w\,\dd\mu>0$, a contradiction.

For $\ell\ge2$, Lemma \ref{lem:angular-kernels} gives
\begin{equation}\label{eq:higher-angular-positive}
 Q_\ell[f]\ge Q_\ell[|f|] \ge Q_1[|f|]+[\ell(\ell+1)-2]\int_0^\infty f(r)^2\dd r>0 \qquad(f\ne0).
\end{equation}
In fact, $|(|f|)'|=|f'|$ almost everywhere. With
$\dd\nu=g_U(r)g_U(s)\dd\mu(r)\dd\mu(s)$, the two differences in
\eqref{eq:sector-form} are
\begin{align*}
 Q_\ell[f]-Q_\ell[|f|]
 &=p\iint K_\ell(r,s)\big(|f(r)f(s)|-f(r)f(s)\big)\dd\nu\ge0,\\
 Q_\ell[|f|]-Q_1[|f|]
 &=[\ell(\ell+1)-2]\int_0^\infty f^2\dd r
 +p\iint(K_1-K_\ell)(r,s)|f(r)f(s)|\dd\nu .
\end{align*}
The last integral is nonnegative by \eqref{eq:kernel-monotonicity}.
Thus negative eigenfunctions are radial, and the nonradial kernel
is spanned by $U'(r)x_i/r=\partial_iU$, $1\le i\le3$.
The orthogonal harmonic decomposition gives \eqref{eq:full-radial-spectrum}.

The subspace $\mathcal X_U$ consists of the sectors of degree
$\ell\ge2$ and the part of the degree-one sector orthogonal to the
translations. Since $\mathcal X_U$ is closed and invariant under $L_U$,
the preceding argument and \eqref{eq:essential-spectrum} give
$\inf\sigma(L_U|_{\mathcal X_U})>0$. Hence $Q_U(h)\ge c\norm h_2^2$
on $\mathcal X_U$.
Boundedness of the two potential operators gives
$\norm{\nabla h}_2^2\le Q_U(h)+C\norm h_2^2$. Consequently
\[
 \norm h_{H^1}^2\le Q_U(h)+(1+C)\norm h_2^2
 \le \left(1+\frac{1+C}{c}\right)Q_U(h)
 \qquad(h\in\mathcal X_U\cap H^1).
\]
\end{proof}

Applying \eqref{eq:full-radial-spectrum} to the three states in
Proposition~\ref{prop:indices} gives
\[
 \ind(g_\eta)=\ind(b_\eta)=1,\qquad
 1\le\ind(t)=\ind_{\rad}(t)\le2
\]
for the mountain-pass state selected there.

\subsubsection{Absence of local symmetry breaking}
The spectral gap in the nonradial directions gives local rigidity modulo
translations.

\begin{corollary}
\label{cor:no-nonradial-branch}
Fix a positive solution $U$ and its parameters $(\lambda,p)$
in the above range, keeping $\alpha,q$ fixed. Every solution
at nearby parameters that is sufficiently close to $U$ in
$H^2$, after a small translation, is radial. In particular
no genuine local nonradial branch bifurcates from $U$, even
when $\nu_{\rad}(U)>0$. This is a local assertion about
all nearby solutions; globally, Proposition
\ref{prop:all-positive-radial} excludes nonradial positive
solutions modulo translations throughout the stated range.
\end{corollary}
\begin{proof}
Use the signed equation map
\[
 \mathcal F_{\lambda,p}(u)=-\Delta u+u
 -(I_\alpha*|u|^p)|u|^{p-2}u-\lambda|u|^{q-2}u.
\]
For $g\in L^1\cap L^\infty$, splitting at radius one gives
\[
 \norm{I_\alpha*g}_\infty\le
 \norm{I_\alpha}_{L^1(B_1)}\norm g_\infty
 +\norm{I_\alpha}_{L^\infty(\R^3\setminus B_1)}\norm g_1 .
\]
Choose $\varepsilon>0$ so that $p-\varepsilon>2$ throughout a
neighborhood of the given exponent. For $r=p,p-1$,
\[
 t^r|\log t|\le C_\varepsilon(t^{r-\varepsilon}+t^{r+\varepsilon})
 \quad(t>0).
\]
Since $H^2\hookrightarrow L^2\cap L^\infty$, these bounds and the
power inequalities give $C^1$ dependence of $|u|^p$ in
$L^1\cap L^\infty$ and of $|u|^{p-2}u$ in $L^2$ on $(p,u)$.
The local term is $C^1$ for $q>2$. Thus $\mathcal F$ is $C^1$
from this neighborhood in $\R^2\times H^2$ to $L^2$.
Let $P_{\mathcal X}$ be the $L^2$ projection onto
$\mathcal X_U$ of Theorem \ref{thm:angular-spectrum}.
For radial $z$ near $U$ and $w\in\mathcal X_U\cap H^2$,
consider $P_{\mathcal X}\mathcal F_{\lambda',p'}(z+w)=0$.
For $\mathcal G(z,w)=P_{\mathcal X}\mathcal F_{\lambda',p'}(z+w)$
we have, at $(\lambda',p')=(\lambda,p)$,
\[
 D_w\mathcal G(U,0)=L_U|_{\mathcal X_U\cap H^2},\qquad
 \norm w_{H^2}\le C(\norm{L_Uw}_2+\norm w_2)\le C'\norm{L_Uw}_2.
\]
The spectral gap gives surjectivity onto $\mathcal X_U$ and the
last inequality, while elliptic regularity gives the first.
For nearby parameters, radiality gives $\mathcal G(z,0)=0$.
By the implicit function theorem, $\mathcal G(z,w)=0$ implies
$w=0$ locally.

For $u$ close to $U$, set
$\Psi_i(a,u)=\ip{u(\cdot+a)-U}{\partial_iU}_{L^2}$.
By radiality,
\[
 \partial_{a_j}\Psi_i(0,U)=\int\partial_jU\,\partial_iU
 =\frac{\delta_{ij}}3\norm{\nabla U}_2^2.
\]
Hence $\Psi(a,u)=0$ determines a unique small translation $a$.
Writing $v=u(\cdot+a)$, let $z$ be its radial average. Then
\[
 w=v-z\in\mathcal X_U,\qquad
 \mathcal F_{\lambda',p'}(u)=0\ \Longrightarrow\
 \mathcal G(z,w)=0\ \Longrightarrow\ v=z .
\]
Thus every such solution is radial about its translated center.
\end{proof}

\subsection{Radial nondegeneracy and uniform multiplicity estimates}\label{sec:radial-nondegeneracy}
The angular comparison reduces nondegeneracy modulo translations
to the radial kernel. We consider both minima for $2<q<4$ and
a second concentration scale for $3<q<4$.

\subsubsection{The small ground state}
We recall the classical properties of the pure-power ground state.
For uniqueness and strict radial decrease, see Kwong~\cite[\S5, pp.~265--266]{Kwong}
and Gidas, Ni and Nirenberg~\cite[Theorem~2]{GNN}, respectively. For radial nondegeneracy and invertibility
see Seok~\cite[proof of Lemma~5.3]{Seok}. The index is the pure-power case
of \eqref{eq:index-split} at a Nehari minimum.

\begin{lemma}\label{lem:local-limit-kernel}
Let $2<q<4$. Then the equation $-\Delta Q+Q=Q^{q-1}$ in $\R^3$
has a unique positive radial solution $Q\in H^1(\R^3)$.
Moreover, $Q'(r)<0$ for $r>0$ and $\ind_{\rad}(Q)=1$.
The linearized operator
\[
 L_Q=-\Delta+1-(q-1)Q^{q-2}
\]
satisfies $\ker L_Q\cap L^2_{\rad}=\{0\}$ and is an isomorphism
from $H^1_{\rad}$ onto $H^{-1}_{\rad}$.
\end{lemma}

The following theorem gives uniqueness and radial nondegeneracy of the
small ground state by perturbing the local profile.

\begin{theorem}
\label{thm:small-ground-nondegenerate}
There exist $\eta_0\in(0,\alpha)$ and $\Lambda>0$ such that, if
$p\in[\pc-\eta_0,\pc)$ and $\lambda\ge\Lambda$, then the positive
radial minimizer $G=G_{\lambda,p}$ of Lemma~\ref{lem:ground}
is the unique ground state up to translation and satisfies
\begin{equation}\label{eq:ground-full-nondegeneracy}
 \ind(G)=1,\qquad \nu_{\rad}(G)=0,
 \qquad\ker L_G=\Span\{\partial_iG:1\le i\le3\}.
\end{equation}
\end{theorem}
\begin{proof}
Here $G=g_\eta$ in the notation of Theorem~\ref{thm:fixed-coefficient}.
Let $u$ be any positive ground state of \eqref{eq:problem} and write
$u=\lambda^{-1/(q-2)}z$. Then $z$ solves
\begin{equation}\label{eq:small-ground-equation}
 -\Delta z+z=z^{q-1}+\delta(I_\alpha*z^p)z^{p-1},
 \qquad \delta=\lambda^{-2(p-1)/(q-2)}.
\end{equation}
In this proof $E_0$ denotes the untruncated action \eqref{eq:energy}.
For every real-valued $v\in H^1$ we have
\[
 E_0(\lambda^{-1/(q-2)}v)
 =\lambda^{-2/(q-2)}\mathcal J_{\delta,p}(v),\qquad
 \mathcal J_{\delta,p}(v)=\tfrac12\norm v_{H^1}^2
                  -\tfrac1q\norm v_q^q-\tfrac\delta{2p}D_p(v).
\]
The scaling is a bijection between the solution sets and preserves
the ordering of their actions. By the comparison in the proof of
Lemma~\ref{lem:ground}, $z$ minimizes $\mathcal J_{\delta,p}$ on its
full Nehari manifold. Since $\eta_0<\alpha$, we have $p>3$ and
$2p>q$ throughout $[\pc-\eta_0,\pc)$. On this manifold, uniformly in $p$,
\begin{equation}\label{eq:small-ground-bound}
 \mathcal J_{\delta,p}(z)
 =\frac{q-2}{2q}\norm z_{H^1}^2
 +\delta\frac{2p-q}{2pq}D_p(z)
 \ge\frac{q-2}{2q}\norm z_{H^1}^2.
\end{equation}
Comparison with the point on the same manifold lying on the ray through $Q$ gives
\[
 \frac{q-2}{2q}\norm z_{H^1}^2\le\mathcal J_{\delta,p}(z)
 \le\max_{t>0}\mathcal J_{\delta,p}(tQ)
 \le\max_{t>0}\mathcal J_{0,p}(tQ)=\mathcal J_{0,p}(Q).
\]
Conversely, by the Nehari identity and the Sobolev and HLS inequalities,
\[
 1=\frac{\norm z_q^q+\delta D_p(z)}{\norm z_{H^1}^2}
 \le C\big(\norm z_{H^1}^{q-2}+\delta\norm z_{H^1}^{2p-2}\big).
\]
Thus $0<c\le\norm z_{H^1}\le C$ uniformly for $0\le\delta\le1$.

Take any sequence $\delta_n\to0$, with $p_n$ in this
interval, and center its positive ground states $z_n$
using Proposition \ref{prop:all-positive-radial}.
Since $\delta_n>0$ only multiplies nonnegative terms in the
comparison estimate, the same proposition applies.
Radial compactness gives $z_n\rightharpoonup z$ in $H^1$
and $z_n\to z$ in $L^q$. Moreover
$\delta_n D_{p_n}(z_n)\to0$ and
$\delta_n (I_\alpha*z_n^{p_n})z_n^{p_n-1}\to0$ in $H^{-1}$
by the uniform estimates in Section \ref{sec:variational}.
The norm lower bound and the Nehari equality imply
$\norm z_q>0$. The limit solves the local equation, is
nonnegative and nonzero, and hence equals $Q$ by positivity
and Lemma \ref{lem:local-limit-kernel}. The same Nehari
identity now gives $\norm{z_n}_{H^1}^2\to\norm Q_q^q
=\norm Q_{H^1}^2$, proving strong convergence in $H^1$.
This sequential argument proves uniform closeness of
all centered ground states to $Q$ as $\delta\downarrow0$.

The radial linearization at $z$ is an operator-norm
perturbation of $L_Q:H^1_{\rad}\to H^{-1}_{\rad}$:
\begin{equation}\label{eq:ground-operator-convergence}
 \norm{L_{\delta,p,z}-L_Q}_{H^1\to H^{-1}}\longrightarrow0.
\end{equation}
In fact, on a fixed bounded set in $H^1$ the estimates of
Section~\ref{sec:variational} give
\[
 \norm{L_{\delta,p,z}-L_Q}_{H^1\to H^{-1}}
 \le C\big(\norm{z-Q}_{H^1}^{\min\{1,q-2\}}+\delta\big).
\]
The radial inverse of $L_Q$ in Lemma~\ref{lem:local-limit-kernel}
and the Neumann series yield radial invertibility for small $\delta$.
If $z_1,z_2$ are centered ground states at the same $(\delta,p)$,
put $h=z_1-z_2$ and $z_\theta=z_2+\theta h$. Subtraction gives
\[
 L_Q h=\int_0^1(L_Q-L_{\delta,p,z_\theta})h\dd\theta,\qquad
 \norm h_{H^1}\le C\sup_{0\le\theta\le1}
 \norm{L_Q-L_{\delta,p,z_\theta}}_{H^1\to H^{-1}}\norm h_{H^1}.
\]
Since $\sup_\theta\norm{z_\theta-Q}_{H^1}=o(1)$, we have $h=0$.

Finally, write $G=\lambda^{-1/(q-2)}z$. Differentiating the action
identity twice gives
\[
 E_0''(G)[h,h]=\mathcal J_{\delta,p}''(z)[h,h]
 \qquad(h\in H^1).
\]
At $G>0$ the Hessian of \eqref{eq:plus-functional} agrees with
$E_0''(G)$. Hence all three Hessians have the same index and kernel. In particular,
$G$ has radial index one by the Nehari splitting \eqref{eq:index-split}
and radial nullity zero by \eqref{eq:ground-operator-convergence}.
Since $\delta=\lambda^{-2(p-1)/(q-2)}\to0$ uniformly
for $p$ in the chosen interval, the conclusion is uniform
for all sufficiently large $\lambda$. The angular theorem
then gives \eqref{eq:ground-full-nondegeneracy}.
\end{proof}

The same rescaling gives compactness of a minimizing sequence at the
critical exponent when $\lambda$ is large.

\hypertarget{endpoint-attainment}{}
\begin{proof}[Proof of Lemma~\ref{lem:ground} at $p=\pc$]
Fix $p=\pc$ and let $\delta=\lambda^{-2(p-1)/(q-2)}$. On $\Hh$ put
\[
 J(z)=\mathcal J_{\delta,p}^+(z)
 =\frac12\norm z_{\Hh}^2-\frac1q\norm{z_+}_q^q
                   -\frac{\delta}{2p}D_p(z_+),\qquad N_\delta(z)=J'(z)z .
\]
The substitution $u=\lambda^{-1/(q-2)}z$ gives
\[
 \N_\delta=\{z\in\Hh\setminus\{0\}:N_\delta(z)=0\},\qquad
 m_\delta:=\inf_{\N_\delta}J=\lambda^{2/(q-2)}m_{p,\lambda}.
\]
Testing on the ray through $Q$ yields
$m_\delta\le\max_{t>0}J(tQ)\le\mathcal J_{0,p}(Q)$. On $\N_\delta$,
the Nehari identity and the calculation in \eqref{eq:small-ground-bound}
give, for $0<\delta\le1$,
\[
 1 \le C\big(\norm z_{\Hh}^{q-2}+\delta\norm z_{\Hh}^{2p-2}\big), \qquad J(z) \ge\frac{q-2}{2q}\norm
 z_{\Hh}^2,\qquad -N_\delta'(z)z\ge(q-2)\norm z_{\Hh}^2 .
\]
Thus $\N_\delta$ is closed and every minimizing sequence satisfies
$0<c\le\norm{z_n}_{\Hh}\le M$ for large $n$, with $c,M$ independent
of $\delta$. In particular $m_\delta>0$. By Ekeland's variational
principle we may choose such a
sequence with $(J|_{\N_\delta})'(z_n)\to0$. Orthogonal projection onto
the normal line gives
\[
 J(z_n)\to m_\delta,\qquad
 J'(z_n)=\mu_n N_\delta'(z_n)+o_{\Hh^*}(1).
\]
Testing with $z_n$ gives $\mu_n\to0$. Since $N_\delta'(z_n)$ is
bounded by \eqref{eq:HLS-bilinear}--\eqref{eq:power-products},
$J'(z_n)\to0$ in $\Hh^*$.
Passing to a subsequence, $z_n\rightharpoonup z$ in $\Hh$ and
$z_n\to z$ in $L^q$ by radial compactness. Set $h_n=z_n-z$ and
$F_p^+=(D_p((\cdot)_+)/(2p))'$. By \eqref{eq:nonlocal-bilinear},
\[
 \big|\ip{F_p^+(z_n)-F_p^+(z)}{h_n}\big|
 =\left|\int_0^1 H_p(z+t h_n)[h_n,h_n]\dd t\right|
 \le C_M\norm{h_n}_{\Hh}^2 ,
\]
where $C_M$ is independent of $\delta$. Since $J'(z)h_n\to0$ and
$\int((z_n)_+^{q-1}-z_+^{q-1})h_n=o(1)$, subtraction gives
\[
 \norm{h_n}_{\Hh}^2
 =\delta\ip{F_p^+(z_n)-F_p^+(z)}{h_n}+o(1)
 \le\delta C_M\norm{h_n}_{\Hh}^2+o(1).
\]
For $\lambda$ sufficiently large, $\delta C_M<1/2$. Hence $z_n\to z$
in $\Hh$, $z\in\N_\delta$, $J(z)=m_\delta$ and $J'(z)=0$.

Averaging test functions over rotations and testing with $-z_-$ as
in Lemma~\ref{lem:PS} gives the full weak equation and $z\ge0$.
Thus $u=\lambda^{-1/(q-2)}z$ is a nonzero nonnegative solution of
\eqref{eq:problem}. At $p=\pc$, the first potential in the proof of
Lemma~\ref{lem:regularity} has the endpoint exponent $r_1=3/2$.
In fact, the HLS and H\"older inequalities give
\[
 V_1=(I_\alpha*u^{\pc})u^{\pc-2},\qquad
 \norm{V_1}_{3/2}\le
 \norm{I_\alpha*u^{\pc}}_{6/(3-\alpha)}
 \norm{u^{\pc-2}}_{6/(1+\alpha)}\le C\norm u_6^{2\pc-2}.
\]
For this fixed $u$ we have
$\norm{(V_1-M)_+}_{3/2}^{3/2}
 \le\int_{\{V_1>M\}} V_1^{3/2}\to0$ as $M\to\infty$.
The second potential still belongs to $L^{6/(q-2)}$ with
$6/(q-2)>3/2$. Thus for each $\beta\ge1$ the same absorption
argument gives $\norm u_{6\beta}\le C_\beta\norm u_{2\beta}$
whenever $u\in L^{2\beta}$. Iteration and the kernel splitting
in that proof yield $u\in H^2$. Since the right-hand side is
nonnegative and nonzero, convolution with $G_1$ gives $u>0$.
The rearrangement comparison in Section~\ref{sec:variational}
now shows that $u$ is a ground state. The upper bound on $m_\delta$
gives \eqref{eq:ground-bound}.
\end{proof}

\subsubsection{The concentrating and minimax states}
The following proposition uses the positive second scale derivative to
establish radial nondegeneracy of the concentrating minimum.

\begin{proposition}
\label{prop:bubble-nullity}
Let $U=b_\eta$ be the concentrating minimum of
Theorem~\ref{thm:fixed-coefficient} or Proposition~\ref{prop:joint-reduction}.
Then
\begin{equation}\label{eq:bubble-index-nullity}
 \ind(U)=\ind_{\rad}(U)=1,\qquad \nu_{\rad}(U)=0,\qquad
 \ker L_U=\Span\{\partial_i U:1\le i\le3\}.
\end{equation}
The centered state is locally unique and is the only centered
solution in its concentrating tube.
\end{proposition}
\begin{proof}
For any radial kernel vector $h$ of $L_U$,
we have $Q_U(U,h)=0$, hence $h\in T_U\N$. Smoothly identify the transverse
fibers and write the constrained energy as $F(s,w)$.
It is $C^2$ in these coordinates: the amplitude
derivative cancels from its first derivative by the
Nehari equation, as in \eqref{eq:Schur}.
The transverse block $A=F_{ww}$ at the critical point is coercive
by Lemma~\ref{lem:transverse} for $\lambda$ in a compact interval
and by the transverse Hessian estimate in the proof of
Proposition~\ref{prop:joint-reduction} in the uniform regime.
For a tangent vector with coordinates $(\xi,z)$,
completing the square gives the exact identity
\[
 F''[(\xi,z),(\xi,z)]
  =\langle A(z+A^{-1}F_{ws}\xi),
                  z+A^{-1}F_{ws}\xi\rangle+\sigma\xi^2,
\]
where
\begin{equation}\label{eq:scale-schur-complement}
 \sigma=F_{ss}-F_{sw}A^{-1}F_{ws}
       =\frac{\mathrm d^2}{\mathrm ds^2}j_\eta(\eta s)
       \ge\frac{\pi b^2s_*\eta}{s_+^2}>0.
\end{equation}
In fact, differentiating $F_w(s,w(s))=0$ along the transverse branch gives
\[
 Aw'(s)=-F_{ws},\qquad
 \frac{\mathrm d^2}{\mathrm ds^2}F(s,w(s))
 =F_{ss}+F_{sw}w'(s)=F_{ss}-F_{sw}A^{-1}F_{ws}.
\]
The lower bound follows from \eqref{eq:positive-scale-curvature}
for fixed coefficients and from \eqref{eq:reduced-signs} in the
uniform case. For each fixed parameter pair the change
$(\xi,z)\mapsto(\xi,z+A^{-1}F_{ws}\xi)$ has a bounded inverse.
Thus the constrained Hessian is coercive and its kernel is trivial.
The $Q_U$-orthogonal decomposition
$H^1_{\rad}=\Span\{U\}\oplus T_U\N$ from
\eqref{eq:index-split} has a strictly negative first
block and a positive invertible second block. Thus the
radial Hessian has exactly one negative direction and
no kernel. The angular theorem gives full index one
and precisely the three translation zero modes.
Invertibility of the radial Hessian also
gives local uniqueness by the implicit function theorem.

At each fixed scale, strict convexity gives at most one solution
of the transverse equation. Since \eqref{eq:scale-schur-complement}
makes $s\mapsto j_\eta(\eta s)$ strictly convex, only one scale can
give a critical point.
\end{proof}

For the minimax state, the index bound
$1\le\ind(T_{\lambda,p})=\ind_{\rad}(T_{\lambda,p})\le2$ is
Proposition \ref{prop:indices} together with
Theorem \ref{thm:angular-spectrum}.

\subsubsection{A uniform sufficient condition for three solutions}
The estimates of Proposition~\ref{prop:joint-reduction} allow us
to construct the three solutions throughout \eqref{eq:window}.
The minimax argument gives an index bound for the third state.
Its exact index and kernel follow once we identify it with the
index-two solution of Theorem~\ref{thm:exact-count-main}. In the next theorem
and its corollary we write $G,B,T$ for $G_{\lambda,p},B_{\lambda,p},T_{\lambda,p}$.

\begin{theorem}\label{thm:main}
Let $0<\alpha<3$ and $2<q<4$. There are $\varepsilon>0$ and
$\Lambda>e$ such that if \eqref{eq:uniform-smallness} holds, then
\eqref{eq:problem} has at least three positive solutions up to
translation. In particular, this holds under \eqref{eq:window}
for sufficiently small $c_{\alpha,q}>0$.
The centered solutions satisfy
\begin{equation}\label{eq:main-order}
 E(G)<E(B)<E(T).
\end{equation}
Here $G$ is the unique ground state up to translation, $B$ is a strict
local minimum on $\mathcal N_{\rad}$ and $T$ is a mountain-pass
solution on $\mathcal N_{\rad}$. Moreover,
\[
 \ind(G)=\ind(B)=1,\qquad 1\le\ind(T)\le2,\qquad
 \nu_{\rad}(G)=\nu_{\rad}(B)=0.
\]
The state $B$ is the only positive solution in the concentrating
tube $\Omega_\eta(\sqrt\eta)$ of \eqref{eq:joint-tube}.
Every positive solution $U$ is radial after translation and satisfies
\[
 \ind(U)=\ind_{\rad}(U),\qquad
 \ker L_U=\ker(L_U|_{L^2_{\rad}})
             \oplus\Span\{\partial_iU:1\le i\le3\},
\]
where $L_U$ is the operator defined in \eqref{eq:linearization-intro}.
No genuine local nonradial branch bifurcates from a positive state.
\end{theorem}

\begin{proof}
Choose $\Lambda$ sufficiently large and reduce $\varepsilon$ so that
$p>3$ and the following results apply. Let $b_\eta$ be the concentrating
minimum given by Proposition~\ref{prop:joint-reduction}. By
Lemma~\ref{lem:ground} and Theorem~\ref{thm:small-ground-nondegenerate},
the centered ground state $g_\eta$ is unique, has index one and radial
nullity zero, and satisfies $E_{p,\lambda}(g_\eta)<c_*/4$.

On the closed tube of radius $\sqrt\eta$, the estimates in
Lemma~\ref{lem:projection-window} and \eqref{eq:uniform-smallness}
give $\lambda\norm{P_{\eta s}+v}_q^q\le C\varepsilon\eta$.
In fact, $\lambda\int P_{\eta s}^q\le C\eta\lambda A_q(\eta)$ and
$\lambda\norm v_q^q\le C\eta\lambda\eta^{(q-2)/2}$.
Uniformly on this tube,
\[
 \norm{P_{\eta s}+v}_\Hh^2=D_*+o(1),\qquad
 D_p((P_{\eta s}+v)_+)=D_*+o(1)
\]
by the projection estimates, the HLS inequality and $\eta^\eta\to1$.
The fiber equation gives $t(P_{\eta s}+v)=1+o(1)$, whence the
action is $c_*+o(1)$. Thus $g_\eta$ is outside the closed tube.
By Lemma~\ref{lem:fiber}, $\Gamma$ in \eqref{eq:mountain-level}
is nonempty. Since every path crosses the boundary, \eqref{eq:uniform-barrier} gives
\[
 c_{\rm mp}\ge\inf_{\partial_\N\Omega_\eta(\sqrt\eta)}E_{p,\lambda}
 \ge E_{p,\lambda}(b_\eta)+d_0\eta.
\]
Fix $(p,\lambda)$ in the stated range. In the deformation used to
prove Theorem~\ref{thm:fixed-coefficient} and Proposition~\ref{prop:indices},
the gap $d_0\eta$ replaces $d\eta$ in \eqref{eq:mp-gap}. The flow time
and the local charts may depend on this pair. Lemma~\ref{lem:PS} and
the same deformation therefore give a positive state $t$ at
$c_{\rm mp}$ with constrained index at most one. By \eqref{eq:index-split},
$1\le\ind_{\rad}(t)\le2$.
Proposition~\ref{prop:bubble-nullity} gives the index, radial
nondegeneracy and local uniqueness of $b_\eta$.
Setting $G_{\lambda,p}=g_\eta$, $B_{\lambda,p}=b_\eta$ and
$T_{\lambda,p}=t$ yields \eqref{eq:main-order}.
Remark~\ref{rem:nehari-comparison} transfers the strict local
minimum and the mountain-pass level from $\N$ to $\N_{\rad}$.
Proposition~\ref{prop:all-positive-radial} gives radial symmetry up
to translation. Theorem~\ref{thm:angular-spectrum} and
Corollary~\ref{cor:no-nonradial-branch} give the kernel decomposition,
the equality of the two indices and the assertion on bifurcation.

It remains to verify \eqref{eq:uniform-smallness} under
\eqref{eq:window}. For $q\ne3$,
\[
 \lambda A_q(\eta)=\lambda\eta^{1/\sigma_0(q)}
       \le c_{\alpha,q}^{1/\sigma_0(q)}.
\]
We choose $c_{\alpha,q}>0$ so that the last quantity is less than
$\varepsilon$.
For $q=3$, choose $2\sqrt{c_{\alpha,3}}<\varepsilon$ and use
\eqref{eq:variable-cubic-smallness} with $a=c_{\alpha,3}$.
Increasing $\Lambda$ if necessary gives both
$\eta\le\varepsilon$ and $\lambda A_q(\eta)\le\varepsilon$.
\end{proof}

Along a pure power path one obtains the following asymptotics.
\begin{corollary}\label{cor:lambda-asymptotics}
Fix $\sigma>\sigma_0(q)$ and put $p(\lambda)=\pc-\lambda^{-\sigma}$. Then,
as $\lambda\to\infty$,
\begin{equation}\label{eq:window-power-asymptotics}
 \begin{gathered}
 E(B)=c_*+2\pi b^2s_*\sigma\lambda^{-\sigma}\log\lambda
    +O(\lambda^{-\sigma}),\\
 M(B)\simeq 2\pi b^2s_*\lambda^{-\sigma},\qquad
 \norm B_\infty\ge c\lambda^{\sigma/2},\qquad
 E(G)\le C\lambda^{-2/(q-2)}.
 \end{gathered}
\end{equation}
In particular the concentrating state has vanishing mass and unbounded
maximum in the variables of \eqref{eq:problem}.
\end{corollary}
\begin{proof}
Put $\eta=\lambda^{-\sigma}$ and $\tau_\eta=\eta s_\eta$,
where $s_\eta\to s_*$ is given by Proposition \ref{prop:joint-reduction}.
By \eqref{eq:joint-bubble},
\[
 B_{\lambda,p}=P_{\tau_\eta}+o_{H^1}(\sqrt\eta),\qquad
 E_{p,\lambda}(B_{\lambda,p})
 =c_*+2\pi b^2s_*\eta\log(1/\eta)+O(\eta).
\]
Since $\norm{P_{\tau_\eta}}_2=O(\sqrt\eta)$, \eqref{eq:mass-leading} gives
\[
 M(B_{\lambda,p})=M(P_{\tau_\eta})+o(\eta)
                 =2\pi b^2s_*\eta+o(\eta).
\]
By \eqref{eq:projected-scaled} and the Sobolev inequality,
$\sqrt{\tau_\eta}\,B_{\lambda,p}(\tau_\eta\,\cdot)\to B_1$ in $L^6$.
In particular,
\[
 \tfrac{4\pi}{3}\,\tau_\eta^3\norm{B_{\lambda,p}}_\infty^6
 \ge\int_{|x|\le\tau_\eta}|B_{\lambda,p}(x)|^6\dd x
 \longrightarrow\int_{|y|\le1}B_1(y)^6\dd y>0 .
\]
Thus $\norm{B_{\lambda,p}}_\infty\ge c\eta^{-1/2}$.
Substituting $\eta=\lambda^{-\sigma}$ and applying
\eqref{eq:ground-bound} to $G_{\lambda,p}$ proves the corollary.
\end{proof}

\subsubsection{A nondegenerate third state when $3<q<4$}
\label{subsec:second-scale}
For $3<q<4$ set
\begin{equation}\label{eq:second-scale-definition}
 d_q=\frac1q\int_{\R^3}B^q>0,\quad
 \delta_\lambda=
       \left(\frac{4\pi b^2}{(6-q)d_q\lambda}\right)^{2/(4-q)}.
\end{equation}
Here $B(x)=b(1+|x|^2)^{-1/2}$ belongs to $L^q$ since $q>3$.
In all differentiations below, $p$ and $\lambda$ are fixed.
The following theorem gives the second concentrating state $s_{\eta,\lambda}$
at scale $\delta_\lambda$ and determines its Morse index and kernel.

\begin{theorem}
\label{thm:second-scale-state}
Let $3<q<4$. Then there is $\Lambda_1$ such that for every
$\lambda\ge\Lambda_1$ and every
$0<\eta\le\delta_\lambda^2$, equation \eqref{eq:problem}
has a positive radial solution $S=s_{\eta,\lambda}$ with
\begin{equation}\label{eq:second-scale-conclusions}
 \begin{gathered}
 S=P_\tau+o_{H^1}(1),\qquad \tau\simeq\delta_\lambda,\qquad E(S)=c_*+2\pi b^2\frac{4-q}{6-q}\delta_\lambda+o(\delta_\lambda),\\
 \ind_{\rad}(S)=\ind(S)=2,\qquad \nu_{\rad}(S)=0.
\end{gathered}
\end{equation}
The errors are uniform for $0<\eta\le\delta_\lambda^2$
as $\lambda\to\infty$. The full kernel consists exactly
of the three translations. For every sufficiently large
fixed $\lambda$, decreasing its upper bound on $\eta$
if necessary gives three different solutions
$g_\eta,b_\eta,S$, all radially nondegenerate, with
\[
 E(g_\eta)<E(b_\eta)<E(S),\qquad
 \bigl(\ind(g_\eta),\ind(b_\eta),\ind(S)\bigr)=(1,1,2).
\]
\end{theorem}
\begin{proof}
Fix a small $d\in(0,1/2)$ and put $\tau=\delta_\lambda t$ with
$1-d\le t\le1+d$. In rescaled variables,
\[
 \int P_\tau^q=\tau^{(6-q)/2}\int(B-r_\tau)^q,\qquad
 r_\tau(y)=\sqrt\tau R_\tau(\tau y),
\]
where $0\le r_\tau\le B$, $r_\tau\to0$ pointwise and
$|D_\tau^jr_\tau|\le Cr_\tau$ for $j\le2$ by Lemma
\ref{lem:differentiated-residual}. The integrands of the first two
derivatives of $\int(B-r_\tau)^q$ are bounded by $CB^q$, and
$(B-r_\tau)^{q-2}(D_\tau r_\tau)^2\le CB^q$ bounds the mixed term, so
the dominated convergence theorem gives
\[
 \int P_\tau^q=qd_q\tau^{(6-q)/2}+o_{D_\tau^2}(\tau^{(6-q)/2}),
\]
the error and its first two logarithmic derivatives being little-oh of
$\tau^{(6-q)/2}$. The massive and nonlocal computations of Lemma
\ref{lem:differentiated-residual} apply unchanged, since
$\eta|\log\tau|\to0$, the exponent error
$O(\eta(1+|\log\delta_\lambda|))=o(\delta_\lambda)$ through two $t$
derivatives and uniformly for $\eta\le\delta_\lambda^2$, and
$\lambda d_q\delta_\lambda^{(4-q)/2}=4\pi b^2/(6-q)$. Hence
\[
 E_{p,\lambda}(P_{\delta_\lambda t})
 =c_*+2\pi b^2\delta_\lambda\Bigl(t-\frac{2t^{(6-q)/2}}{6-q}\Bigr)
       +o_{C^2([1-d,1+d])}(\delta_\lambda).
\]

The local term in Lemma \ref{lem:differentiated-residual} is linear in
$\lambda$, so substituting $\lambda=C\delta_\lambda^{-(4-q)/2}$ in
\eqref{eq:local-residual-rate} gives
\[
 \max_{j\le2}\norm{D_\tau^jE_{p,\lambda}'(P_\tau)}_{H^{-1}}
 \le C\varrho_\lambda,\quad
 \varrho_\lambda=
 \begin{cases}
  \delta_\lambda^{q-5/2},&3<q<7/2,\\
  \delta_\lambda(1+|\log\delta_\lambda|)^{5/6},&q=7/2,\\
  \delta_\lambda,&7/2<q<4,
 \end{cases}
\]
the remaining terms being $O(\varrho_\lambda)$, and
$\varrho_\lambda^2=o(\delta_\lambda)$ in every case. For
$\norm h_{H^1}\le C_0\varrho_\lambda$, H\"older's inequality and the Sobolev
embedding give
\begin{align}\label{eq:second-Hessian-smallness}
 &\lambda\int (P_\tau+|h|)^{q-2}\zeta^2
       \le \omega_\lambda\norm\zeta_{H^1}^2,
       \qquad \omega_\lambda\longrightarrow0,\notag\\
 &\omega_\lambda\le C\{
       \lambda\norm{P_\tau}_q^{q-2}
                    +\lambda\varrho_\lambda^{q-2}\},
 \qquad
 \lambda\norm{P_\tau}_q^{q-2}
       =O(\delta_\lambda^{2(q-3)/q}),
\end{align}
and the second contribution vanishes with power $(q-1)(q-3)>0$ for
$3<q<7/2$, $5/4$ with a logarithmic factor for $q=7/2$, and
$(3q-8)/2>0$ for $7/2<q<4$.

To prove the uniform transverse gap, suppose that along a sequence
of unit transverse vectors the Hessian values are below $c_0/2$,
where $0<c_0\le1$ is as in \eqref{eq:critical-gap}. Rescale by $\tau$
as in Lemma~\ref{lem:massive-gap}. Since $\tau^\eta\to1$, $p\to\pc$
and the rescaled profiles converge to $B$ in $D^{1,2}$ and $L^6$,
the weighted tail estimates there give convergence of the nonlocal forms.
The Gram limits give $\ip hB_\D=\ip hZ_\D=0$ for the rescaled weak limit
$h$, and the local form tends to zero by \eqref{eq:second-Hessian-smallness}.
Passing to the lower limit as in Lemma~\ref{lem:massive-gap}, we get
$c_0\le1-\norm h_\D^2+Q_*(h)\le c_0/2$, a contradiction.
To extend the estimate from the center to the ball, keep $p$ fixed.
The bound following \eqref{eq:nonlocal-bilinear} and
\eqref{eq:mass-projection} give, uniformly in $p$ near $\pc$,
\[
 \sup_{\norm h_{H^1}\le C_0\varrho_\lambda}
 \norm{H_p(P_\tau+h)-H_p(P_\tau)}_{\mathrm{op}}
 \le C C_0\varrho_\lambda=o(1).
\]
Together with \eqref{eq:second-Hessian-smallness} for the local term,
this preserves the gap throughout the ball. The amplitude entry
converges uniformly to $-(2\pc-2)D_*<0$.

Use the affine chart of Lemma \ref{lem:C2-correction} with $s$ replaced by
$t$ and $\eta s$ by $\delta_\lambda t$; its Gram matrices, projections and
first two derivatives obey the same uniform bounds, and at $y=0$ the
amplitude--transverse derivative $H_{yy}$ has a bounded inverse with
bounded norm, its amplitude entry being negative and its transverse Schur
complement coercive. Write $A=H_{yy}(t,0)$ and
$\mathcal T(y)=y-A^{-1}H_y(t,y)$. The estimates above give
\[
 \norm{\mathcal T(0)} \le C\varrho_\lambda, \qquad \sup_{\norm y\le C_0\varrho_\lambda}\norm{D\mathcal
 T(y)} \le\norm{A^{-1}}\sup_{\norm y\le C_0\varrho_\lambda} \norm{H_{yy}(t,y)-A}=o(1).
\]
Choose $C_0>2C$ and then $\lambda$ large enough that the last
supremum of $\norm{D\mathcal T}$ is at most $1/2$. Then
$\norm{\mathcal T(y)}\le C\varrho_\lambda+\norm y/2\le C_0\varrho_\lambda$
on this ball. The unique fixed point satisfies $H_y(t,y(t))=0$,
$\norm{y(t)}\le2C\varrho_\lambda$ and depends $C^1$ on $t$ by
invertibility of $H_{yy}(t,y(t))$.
The weighted Taylor argument of Lemma \ref{lem:C2-correction} gives a
uniform constant, and for the chart increment $h$ of $y$, $\norm h_{H^1}\le
C\norm y$ and
\[
 \frac\lambda q\left|\int\bigl((P_\tau+h)_+^q-P_\tau^q -qP_\tau^{q-1}h\bigr)\right|
 \le C\lambda\{\norm{P_\tau}_q^{q-2} +\varrho_\lambda^{q-2}\}\norm y^2,
\]
with coefficient tending to zero by \eqref{eq:second-Hessian-smallness};
the nonlocal constants are uniform on bounded $H^1$ sets. The reduced
energy $\mathfrak j(t)=H(t,y(t))$ on the transverse critical family
therefore satisfies
\begin{equation}\label{eq:second-actual-reduction}
 \mathfrak j(t)=c_*+2\pi b^2\delta_\lambda
       \left(t-\frac{2t^{(6-q)/2}}{6-q}\right)
             +o_{C^2}(\delta_\lambda).
\end{equation}
By \eqref{eq:second-actual-reduction}, uniformly on $[1-d,1+d]$,
\[
 \frac{\mathfrak j'(t)}{2\pi b^2\delta_\lambda}=1-t^{(4-q)/2}+o(1),\qquad
 \frac{\mathfrak j''(t)}{2\pi b^2\delta_\lambda}
 =-\frac{4-q}{2}t^{-(q-2)/2}+o(1).
\]
Since $q<4$, $\mathfrak j'(1-d)>0>\mathfrak j'(1+d)$ and
$\mathfrak j''<0$. Thus $\mathfrak j'$ has a unique zero
$t_{\eta,\lambda}=1+o(1)$, with
\begin{equation}\label{eq:negative-second-scale}
 \mathfrak j''(t_{\eta,\lambda})
       =-\pi b^2(4-q)\delta_\lambda+o(\delta_\lambda)<0.
\end{equation}
At this point all amplitude, transverse and scale derivatives vanish, and
the coordinate inverse argument of Lemma \ref{lem:tube} with reference
scale $\delta_\lambda$ and the Gram bounds above shows that these
derivatives span the radial space; rotational invariance gives a full weak
critical point, and testing its equation with its negative part and using
Lemma \ref{lem:regularity} gives positivity and regularity.
At this critical point the coordinate Hessian is congruent to the
physical radial Hessian. With $A_*=H_{yy}(t,y(t))$ one has
\[
 D^2H[(\xi,z),(\xi,z)]
 =\langle A_*(z+A_*^{-1}H_{yt}\xi),z+A_*^{-1}H_{yt}\xi\rangle
    +\mathfrak j''(t)\xi^2 .
\]
Since $A_*$ is invertible of index one and
$\mathfrak j''(t_{\eta,\lambda})<0$, the radial index is $1+1=2$
and the radial kernel is trivial. Theorem~\ref{thm:angular-spectrum}
supplies the full index and the translation kernel. With
$\tau=\delta_\lambda t_{\eta,\lambda}$, substituting
$t_{\eta,\lambda}\to1$ in \eqref{eq:second-actual-reduction} gives the
action expansion in \eqref{eq:second-scale-conclusions}.

For a sufficiently large fixed $\lambda$ the construction holds for all
sufficiently small positive $\eta$, with action at least
$c_*+c\delta_\lambda$ for a fixed $c>0$. By Theorem
\ref{thm:fixed-coefficient}, $E(b_\eta)\to c_*$ as $\eta\to0$, whereas
$E(g_\eta)<c_*/4$; decreasing the fixed-$\lambda$ bound on $\eta$ so that
$E(b_\eta)<c_*+c\delta_\lambda$ and the conclusions of that theorem hold,
the three actions are strictly ordered. Their radial nondegeneracy follows
from Theorem \ref{thm:small-ground-nondegenerate}, Proposition
\ref{prop:bubble-nullity} and the index computation above, respectively.
\end{proof}

The three constructions apply simultaneously in the following explicit window.

\begin{corollary}
\label{cor:nondegenerate-triple}
Let $3<q<4$ and fix $\sigma>4/(4-q)$. For all sufficiently
large $\lambda$ and every $0<\pc-p\le\lambda^{-\sigma}$,
equation \eqref{eq:problem} has three positive solutions
$G_{\lambda,p},B_{\lambda,p},S_{\lambda,p}$ with strictly increasing
actions and Morse indices $1,1,2$, respectively. All three are
nondegenerate modulo translations.
Each state is locally unique among centered radial solutions
at those fixed parameters.
\end{corollary}
\begin{proof}
Put $\eta=\pc-p$. By \eqref{eq:second-scale-definition},
\[
 \frac{\eta}{\delta_\lambda^2}
 \le C\lambda^{4/(4-q)-\sigma}\longrightarrow0,\qquad
 \lambda\eta^{(4-q)/2}\le\lambda^{1-\sigma(4-q)/2}\longrightarrow0.
\]
The first bound permits us to take $S_{\lambda,p}=s_{\eta,\lambda}$
in Theorem~\ref{thm:second-scale-state}. By the second bound,
Theorem~\ref{thm:main} gives $G_{\lambda,p}$ and $B_{\lambda,p}$,
and Proposition~\ref{prop:joint-reduction} gives \eqref{eq:joint-bubble}.
In particular,
\[
 E_{p,\lambda}(G_{\lambda,p})<c_*/4,\qquad
 E_{p,\lambda}(B_{\lambda,p})=c_*+O(\eta\log(1/\eta))
                            =c_*+o(\delta_\lambda),
\]
where we used $\eta\le\delta_\lambda^2$ and the monotonicity of
$r\log(1/r)$ near zero. By \eqref{eq:second-scale-conclusions},
\[
 \frac{E_{p,\lambda}(S_{\lambda,p})-E_{p,\lambda}(B_{\lambda,p})}
      {\delta_\lambda}
 \longrightarrow 2\pi b^2\frac{4-q}{6-q}>0 .
\]
The same results give the radial indices and trivial radial kernels.
Theorem \ref{thm:angular-spectrum} gives the full indices and kernels.
For each fixed parameter pair the radial Hessian, viewed on $\Hh$
by the Riesz isomorphism, is a compact perturbation of the identity
as in Proposition \ref{prop:indices}. It is therefore invertible at
each of the three states. The implicit function theorem gives local
uniqueness in $\Hh$.
\end{proof}

\section{Compactness and the small solution}\label{sec:mass-uniqueness}
Fix $0<\alpha<3$ and $2<q<4$. We consider $3\le p\le\pc$ unless
a different range is specified.
From now on $E_{p,\lambda}$ denotes the action \eqref{eq:energy}
and $E^+$ its positive-part truncation \eqref{eq:plus-functional},
with radial Nehari manifolds $\N_{\rad}$ and $\N^+$, respectively.
We write $S_\lambda^c$ for the concentrating solution at $p=\pc$.
In the range of Corollary~\ref{cor:nondegenerate-triple}, the larger-scale
solution $S_{\lambda,p}$ has index two. The identification of this
solution with $T_{\lambda,p}$ will follow from the uniqueness of the
index-two class in Theorem~\ref{thm:exact-count-main}.

As $\lambda\to\infty$, bounded peaks characterize the small solution.
For all other solutions we identify the rescaled limit without an
upper bound on the action.

\subsection{The critical bubble and symmetry of positive solutions}
\label{subsec:HLS-uniqueness}

We use $b,c_*$ from \eqref{eq:constants} and $B_\tau,f_\tau,P_\tau$
from \eqref{eq:bubble}--\eqref{eq:projected}. By Lemma~\ref{lem:projection},
$0<P_\tau\le B_\tau$ and
\[
 \norm{\sqrt\tau P_\tau(\tau\,\cdot)-B}_\infty\le b\tau.
\]
We shall also use the bounds for the first four scale derivatives
in the proof of \eqref{eq:projection-basic-bounds}.

Let $\mathsf H_\alpha$ be the sharp constant in
\[
 D_{\pc}(v)\le\mathsf H_\alpha\norm v_6^{2\pc},
\]
and let $\mathsf S=\inf_{v\ne0}\norm{\nabla v}_2^2/
\norm v_6^2$ be the sharp Sobolev constant. Write
 \[
 \mathsf S_\alpha=\mathsf S\mathsf H_\alpha^{-1/\pc},
 \qquad
 \mathcal M=\{c B_\tau(\cdot-y):c\in\R,\ \tau>0,\ y\in\R^3\},
 \]
where $B_1=B$ is the normalized critical bubble of
\eqref{eq:bubble} and $B_\tau$ is its $\tau$-dilate.
The same bubble family attains equality in the two sharp
inequalities, so $\mathsf S_\alpha$ is the sharp constant
in the critical Sobolev--HLS inequality.

Lieb's sharp HLS inequality
and the stability estimate of Bianchi and Egnell~\cite[Theorem]{BE} give the following
bound on the distance to the bubble family. For quantitative HLS stability
by duality, see Carlen~\cite[Theorem~1.5]{Carlen}.

\begin{proposition}
\label{prop:SHLS-rigidity}
Let $v\in D^{1,2}(\R^3)$ be real-valued. Then
\begin{equation}\label{eq:SHLS-rigidity}
 \operatorname{Def}_\alpha(v):=\norm{\nabla v}_2^2
       -\mathsf S_\alpha D_{\pc}(v)^{1/\pc}
 \ge c_{\rm BE}\inf_{W\in\mathcal M}
                    \norm{\nabla(v-W)}_2^2.
\end{equation}
Here $c_{\rm BE}>0$ is independent of $v$.
\end{proposition}
\begin{proof}
For $v\in D^{1,2}(\R^3)$ write
\[
 A(v)=\norm{\nabla v}_2^2,\qquad
 C(v)=\norm v_6^2,\qquad
 \mathbb D(v)=D_{\pc}(v).
\]
The sharp Sobolev and HLS inequalities give
\[
 A(v)\ge\mathsf S\,C(v),\qquad
 \mathbb D(v)\le\mathsf H_\alpha\,C(v)^{\pc},
\]
with $\mathsf S=\inf_{u\ne0}A(u)/C(u)$ and $\mathsf H_\alpha$ the sharp HLS
constant. Since $t\mapsto t^{1/\pc}$ is increasing,
\[
 \mathsf S_\alpha\mathbb D(v)^{1/\pc}
 \le\mathsf S\mathsf H_\alpha^{-1/\pc}\cdot\mathsf H_\alpha^{1/\pc}C(v)
 =\mathsf S C(v)\le A(v),
\]
so $\operatorname{Def}_\alpha(v)\ge0$. More precisely,
\[
 \operatorname{Def}_\alpha(v)
 =\{A(v)-\mathsf S C(v)\}
  +\mathsf S\bigl\{C(v)-\mathsf H_\alpha^{-1/\pc}\mathbb D(v)^{1/\pc}\bigr\},
\]
where $C(v)\ge\mathsf H_\alpha^{-1/\pc}\mathbb D(v)^{1/\pc}$.
Hence the Bianchi--Egnell stability theorem gives
\[
 \operatorname{Def}_\alpha(v)\ge A(v)-\mathsf S C(v)
 \ge c_{\rm BE}\inf_{W\in\mathcal M_S}\norm{\nabla(v-W)}_2^2,
\]
where $\mathcal M_S$ is the family of real Sobolev extremals.
These are precisely the nonzero real multiples of the translates
and dilates of $B$. Taking the closure adds only the zero function,
so the infimum is the same over $\mathcal M$. This proves
\eqref{eq:SHLS-rigidity}. For $v\in D^{1,2}$, H\"older's inequality,
the HLS inequality and the Sobolev inequality give
\[
 D_{\pc}(v)\le
 \norm{I_\alpha*|v|^{\pc}}_{6/(3-\alpha)}
 \norm{|v|^{\pc}}_{6/(3+\alpha)}
 \le C\norm v_6^{2\pc}\le C\norm{\nabla v}_2^{2\pc}<\infty .
\]
\end{proof}

The next proposition obtains transverse coercivity from the second
variation of this deficit. In $D^{1,2}$ we use
$\ip hv_{D^{1,2}}=\int\nabla h\cdot\nabla v$ and define the critical
Hessian
\begin{equation}\label{eq:critical-Hessian-p1}
 Q_*(h)=\norm{\nabla h}_2^2
  -(\pc-1)\int(I_\alpha*B^{\pc})B^{\pc-2}h^2
  -\pc\int(I_\alpha*(B^{\pc-1}h))B^{\pc-1}h .
\end{equation}

\begin{proposition}
\label{prop:HLS-gap}
Let $B=B_1$ and $Z=\partial_\tau B_\tau|_{\tau=1}$. If $h\in D^{1,2}$
is orthogonal in $D^{1,2}$ to
\[
 T_B\mathcal M=\Span\{B,Z,\partial_i B:1\le i\le3\},
\]
then the critical Hessian in \eqref{eq:critical-Hessian-p1} satisfies
\begin{equation}\label{eq:HLS-gap}
 Q_*(h)\ge c_{\rm BE}\norm{\nabla h}_2^2.
\end{equation}
The critical Hessian has one negative amplitude direction
and precisely the four translation and dilation zero modes.
\end{proposition}
\begin{proof}
Write $F(\zeta)=aB_\tau(\cdot-y)$ with $\zeta=(a,\log\tau,y)$
and let $\zeta_0=(1,0,0)$. The five derivatives of $F$ at $\zeta_0$
are $B,Z,-\partial_1B,-\partial_2B,-\partial_3B$. They are linearly
independent by parity and the distinct radial profiles of $B$ and $Z$.
For $v$ close to $B$ in $D^{1,2}$ consider the normal equations
\[
 \ip{v-F(\zeta)}{\partial_{\zeta_i}F(\zeta)}_{D^{1,2}}=0,
 \qquad 1\le i\le5 .
\]
Since the five derivatives are linearly independent, their Gram matrix
is positive definite. Its negative is the Jacobian at $(B,\zeta_0)$.
Thus the implicit function theorem gives a unique nearby solution $\zeta(v)$.
By positivity of the parameter Hessian, this is a strict local minimum
of the squared distance.

We claim that $\zeta(v)$ is the unique global minimizer for $v$ near $B$.
Suppose $F(\zeta_j)\to B$ in $D^{1,2}$, hence in $L^6$. The norms and positivity imply
$a_j\to1$. If $\tau_j\to\infty$, then
$\norm{B_{\tau_j}}_\infty=b/\sqrt{\tau_j}\to0$. If $\tau_j\to0$,
then for each fixed $R>0$,
\[
 \int_{B_R} B_{\tau_j}(x-y_j)^2\dd x
 \le b^2\tau_j\int_{B_R}|x-y_j|^{-2}\dd x\le C R\tau_j .
\]
The last bound follows by splitting at $|x-y_j|=2R$.
In either case $0<\norm B_{L^2(B_R)}=\lim_j\norm{F(\zeta_j)}_{L^2(B_R)}=0$,
a contradiction. Thus $\tau_j$ stays bounded above and away from zero.
If $|y_j|\to\infty$, then $\sup_{B_R}|F(\zeta_j)|\le C/(|y_j|-R)\to0$,
again contradicting local $L^2$ convergence to $B$.
Hence the parameters are bounded. Since $F(\zeta)=B$ only at $\zeta_0$,
every convergent subsequence has limit $\zeta_0$, so $\zeta_j\to\zeta_0$.
Choose a bounded open neighborhood $N$ of $\zeta_0$ whose closure
lies in the implicit function neighborhood. The preceding argument
gives $\inf_{\zeta\notin N}\norm{\nabla(F(\zeta)-B)}_2>0$.
For $v$ close to $B$, the triangle inequality gives
$\inf_{\zeta\notin N}\norm{\nabla(F(\zeta)-v)}_2>\norm{\nabla(B-v)}_2$.
Thus the minimum on the compact set $\overline N$ is interior and global.
Since every minimizer satisfies the normal equations in $N$, it equals
$\zeta(v)$. This proves the claim.

If $h\perp_{D^{1,2}}T_B\mathcal M$, differentiation of the normal
equations at $v=B+th$, $t=0$, gives $\zeta'(0)=0$. Hence
\[
 \operatorname{dist}_{D^{1,2}}(B+th,\mathcal M)^2
   =t^2\norm{\nabla h}_2^2+o(t^2).
\]
Since $\pc>3$ and $D^{1,2}\hookrightarrow L^6$, we have $D_{\pc}\in C^2$.
As $D_{\pc}(B)>0$, the map $r\mapsto r^{1/\pc}$ is smooth near this value.
Thus $\operatorname{Def}_\alpha$ is $C^2$ near $B$.
Differentiating $D_{\pc}(B+th)$ and using
$-\Delta B=(I_\alpha*B^{\pc})B^{\pc-1}$ gives
$D_{\pc}'(B)[h]=2\pc\int(I_\alpha*B^{\pc})B^{\pc-1}h=2\pc\ip{B}{h}_{D^{1,2}}$,
and one further differentiation gives
\[
 D_{\pc}''(B)[h,h]
 =2\pc^2\int(I_\alpha*(B^{\pc-1}h))B^{\pc-1}h
 +2\pc(\pc-1)\int(I_\alpha*B^{\pc})B^{\pc-2}h^2 .
\]
Since $D_{\pc}(B)=\norm{\nabla B}_2^2=D_*$ and
$\mathsf S_\alpha D_*^{1/\pc}=D_*$, collecting the terms produced by
$r^{1/\pc}$ yields
\[
 \operatorname{Def}_\alpha''(B)[h,h]
   =2Q_*(h)+\frac{4(\pc-1)}{D_*}\ip{B}{h}_{D^{1,2}}^2,
\]
whose last term vanishes for $h\perp_{D^{1,2}}T_B\mathcal M$. Taylor's formula at
$B$, where $\operatorname{Def}_\alpha(B)=\operatorname{Def}_\alpha'(B)=0$,
together with the distance expansion gives
\[
 \tfrac12\operatorname{Def}_\alpha''(B)[h,h]t^2+o(t^2)
 =\operatorname{Def}_\alpha(B+th)
 \ge c_{\rm BE}t^2\norm{\nabla h}_2^2+o(t^2),
\]
so $\operatorname{Def}_\alpha''(B)[h,h]\ge2c_{\rm BE}\norm{\nabla h}_2^2$;
as the Hessian term equals $2Q_*(h)$, relabelling the constant proves
\eqref{eq:HLS-gap}.

Differentiation in scale and center gives
$Q_*(Z,\cdot)=Q_*(\partial_iB,\cdot)=0$. Put
$\mathcal Z=\Span\{Z,\partial_1B,\partial_2B,\partial_3B\}$.
Since $Q_*(B,h)=-(2\pc-2)\ip{B}{h}_{D^{1,2}}$, we have
$B\perp_{D^{1,2}}\mathcal Z$. In the orthogonal decomposition
$h=aB+z+h^\perp$ with $z\in\mathcal Z$ and
$h^\perp\perp_{D^{1,2}}T_B\mathcal M$,
\[
 Q_*(h)=-(2\pc-2)D_*a^2+Q_*(h^\perp),\qquad
 Q_*(h^\perp)\ge c_{\rm BE}\norm{\nabla h^\perp}_2^2 .
\]
If $h$ belongs to the kernel, testing against $B$ gives $a=0$
and testing against $h^\perp$ gives $h^\perp=0$. Thus the index
is one, the kernel is $\mathcal Z$, and its radial part is $\Span\{Z\}$.
\end{proof}

Restricting this estimate to radial functions gives the spectral
gap of Lemma~\ref{lem:critical-gap}.

The following lemma justifies regularity, decay and centering at the
critical endpoint.

\begin{lemma}
\label{lem:critical-regular-centering}
Let $2<q<4$ and let $U$ be a positive $H^1$ solution at $p=\pc$.
Then $U$ belongs to $H^2\cap L^\infty$, is regular, has individual exponential
decay, and is radial and strictly decreasing after translation.
In particular, the centered solution has the regularity needed to localize the
Poho\v zaev identity on every ball.
The symmetry and strict decrease also hold
for bounded exponentially decaying positive solutions with $2<p<\pc$.
\end{lemma}
\begin{proof}
Put $V=I_\alpha*U^{\pc}$. By Sobolev $U^{\pc}\in L^{6/(3+\alpha)}$, so the
HLS inequality and H\"older's inequality give, since
$U^{\pc-2}\in L^{6/(1+\alpha)}$ and $(3-\alpha)/6+(1+\alpha)/6=2/3$,
\[
 \norm{V}_{6/(3-\alpha)}\le C_\alpha\norm{U}_6^{\pc},\qquad
 \norm{VU^{\pc-2}}_{3/2}
 \le\norm{V}_{6/(3-\alpha)}\norm{U^{\pc-2}}_{6/(1+\alpha)}<\infty .
\]
Splitting $\lambda U^{q-2}$ at $U=1$ gives $\lambda U^{q-2}\le\lambda+\lambda U^4$
with $\norm{U^4}_{3/2}=\norm{U}_6^4$, so the equation reads
$(-\Delta+1)U=(A+B)U$ with
\[
 A=VU^{\pc-2}+\lambda U^{q-2}\mathbf1_{\{U>1\}}\in L^{3/2},
 \qquad
 B=\lambda U^{q-2}\mathbf1_{\{U\le1\}}\in L^\infty .
\]
Since $\norm{A\mathbf1_{\{A>T\}}}_{3/2}\to0$ as $T\to\infty$,
the iteration in the proof of Lemma~\ref{lem:regularity}
applies with bounded part
$B+A\mathbf1_{\{A\le T\}}$. Thus $U\in L^s$ for every finite $s\ge2$.
In particular $U^{\pc}\in L^1\cap L^t$ for $t>3/\alpha$.
The same splitting of the Riesz kernel at radius one gives
$V\in L^\infty$. Hence $f:=VU^{\pc-1}+\lambda U^{q-1}\in L^2$ and
$\norm{U}_{H^2}\le C\norm{f}_2$; so $U\in H^2\subset L^\infty$ is uniformly
continuous, and with $U\in L^2$ this forces $U(x)\to0$. Since
$VU^{\pc-2}+\lambda U^{q-2}\le\frac12$ for $|x|\ge R$ by boundedness of $V$,
\[
 -\Delta U+\tfrac12U\le0\quad(|x|\ge R),
 \qquad\text{whence}\qquad
 U(x)\le Ce^{-|x|/\sqrt2}
\]
by comparison with the exterior barrier. Local elliptic regularity
and differentiation of the convolution on $U^p$ now justify the
localized identities.

For $2<p\le\pc$ the boundedness and exponential decay of a positive
solution give $V=I_\alpha*U^p\in L^\infty$ by splitting the convolution
at radius one. In the reflection argument of
Proposition~\ref{prop:all-positive-radial} the exponent in
\eqref{eq:moving-plane-exponent} satisfies $1<t\le6$, with $t=6$
at criticality. Both coefficient norms in
\eqref{eq:moving-plane-smallness} are absolutely continuous on
measurable sets. Thus the proof from \eqref{eq:kernel-reflection}
through \eqref{eq:moving-plane-tail} applies to this solution,
including the strict derivative conclusion at every plane before the
limiting position.
\end{proof}

\subsection{Normalization at the maximum and local compactness}
\label{subsec:peak-normalization}

For a centered positive solution $U$ of \eqref{eq:problem}, set
$H=U(0)$, $a_p=(\alpha+2)/(2(p-1))$ and
\begin{equation}\label{eq:nonlocal-peak-normalization}
 k=H^{-1/a_p},\qquad
 z(y)=H^{-1}U(ky),\qquad \beta=\lambda H^{q-2}k^2.
\end{equation}
The rescaled equation is
\begin{equation}\label{eq:nonlocal-normalized-equation}
 -\Delta z+k^2z=Vz^{p-1}+\beta z^{q-1},\qquad
 V=I_\alpha*z^p,\qquad z(0)=1.
\end{equation}

For solutions of \eqref{eq:nonlocal-normalized-equation}, combining
the Nehari identity with the Poho\v zaev identity
(cf.~Li, Ma and Zhang~\cite[Proposition~3.1]{LiMaZhang} for the subcritical case) gives
\begin{equation}\label{eq:nonlocal-normalized-balance}
 k^2\norm z_2^2=\frac{\eta}{2p}D_p(z)
                  +\frac{6-q}{2q}\beta\norm z_q^q,
 \qquad \eta=\pc-p.
\end{equation}
To obtain exponential decay on the scale $1/k$, we use the radial energy
\begin{equation}\label{eq:nonlocal-mechanical-energy}
 \mathcal E_z(r)=\tfrac12z'^2-\tfrac12k^2z^2
                    +\frac1pVz^p+\frac\beta qz^q.
\end{equation}
Then
\[
 \mathcal E_z'=-\frac2r z'^2+\frac1pV'z^p\le0,
 \qquad \mathcal E_z(r)\ge0.
\]
In fact, the convolution of nonnegative radially nonincreasing functions
is radially nonincreasing by the layer-cake representation and monotonicity
of intersections of balls. Individual exponential decay gives
$\mathcal E_z(\infty)=0$.

For two nonnegative profiles $v_1,v_2$ write
$F_p(v)=(I_\alpha*v^p)v^{p-1}$. Their nonlocal difference is
\[
 F_p(v_1)-F_p(v_2) =\int_0^1\big\{(p-1)(I_\alpha*v_\theta^p) v_\theta^{p-2}w +p v_\theta^{p-1} [I_\alpha*(v_\theta^{p-1}w)]\big\}\dd\theta,
\]
where $w=v_1-v_2$ and $v_\theta=v_2+\theta w$. Both terms contribute to the limiting critical linearization.
Once convergence in the required spaces is established, we
apply the nondegeneracy theorem of Li, Liu, Tang and
Xu~\cite[Theorem~1.4]{LLTX} or Proposition~\ref{prop:HLS-gap}.

For local compactness we first need a preliminary decay estimate.

\begin{lemma}
\label{lem:preliminary-nonlocal-decay}
Fix $2<p_0<\pc$ and $2<q<4$.
Then there are $c,C>0$ such that every positive decreasing radial
$H^1$ solution of \eqref{eq:nonlocal-normalized-equation},
with $p\in[p_0,\pc]$, $0<k\le1$, $\beta\ge0$, satisfies
\begin{equation}\label{eq:preliminary-nonlocal-decay}
 z(r)\le C(1+r)^{-a_p}e^{-ckr},\qquad
 a_p\ge\tfrac12.
\end{equation}
In particular $\norm V_\infty\le C$.
\end{lemma}
\begin{proof}
The effective potential
$N(r)=V(r)z(r)^{p-2}+\beta z(r)^{q-2}$ is nonincreasing.
For $R>0$, on $B_R$ one has
$-\Delta z\ge(N(R)-k^2)z$. Test against the positive first
Dirichlet eigenfunction $\varphi_R$. Green's identity and
$\partial_\nu\varphi_R<0$ give
\[
 (N(R)-k^2)\int_{B_R}z\varphi_R
 \le\int_{B_R}(-\Delta z)\varphi_R
 =\frac{\pi^2}{R^2}\int_{B_R}z\varphi_R
      +\int_{\partial B_R}z\partial_\nu\varphi_R.
\]
Therefore
\begin{equation}\label{eq:effective-potential-radius-bound}
 N(R)\le k^2+\frac{\pi^2}{R^2}.
\end{equation}
For $|x|=R$ and $|y|\le R$, $|x-y|\le2R$ and $z(y)\ge z(R)$. Hence
\[
 V(R)\ge A_\alpha(3)(2R)^{\alpha-3}|B_R|z(R)^p,\qquad
 c_\alpha R^\alpha z(R)^{2p-2}\le N(R)\le k^2+\pi^2/R^2.
\]
For $1\le R\le k^{-1}$, $k^2\le R^{-2}$, so
$z(R)\le CR^{-(2+\alpha)/(2p-2)}=CR^{-a_p}$. For $R<1$ use $z\le1$.

Put $m_0=\min\{p_0,q\}>2$ and choose
$1<c_0<m_0/2$. By
\eqref{eq:effective-potential-radius-bound}, there is a fixed
$C_1\ge1$ such that $N(r)\le c_0k^2$ for $r\ge C_1/k$.
Nonnegativity of \eqref{eq:nonlocal-mechanical-energy} gives
\[
 z'^2\ge k^2z^2-\frac2pVz^p-\frac{2\beta}qz^q
      \ge\left(1-\frac{2c_0}{m_0}\right)k^2z^2.
\]
At $C_1/k$ the value is at most $Ck^{a_p}$, by monotonicity
and the preceding estimate at $1/k$. Integrating the last
inequality gives $z(r)\le Ck^{a_p}e^{-c_2kr}$ beyond
$C_1/k$. The intermediate interval is handled by monotonicity.
Decreasing the exponential constant yields
\eqref{eq:preliminary-nonlocal-decay} everywhere, since
$a_p$ ranges in a fixed compact interval.

Finally
$a_pp\ge(3+\alpha)/2>\alpha$. Hence
$z^p\le C(1+r)^{-(3+\alpha)/2}$, which gives a uniform
bound for its Riesz potential by splitting the kernel at
unit distance and using the integrable far-field power.
\end{proof}

The preliminary decay estimate gives local compactness after maximum
normalization.

\begin{corollary}
\label{cor:peak-normalized-local-compactness}
Let $2<q<4$, $p_n\le\pc$, $p_n\to\pc$, $k_n\to0$ and $\beta_n\ge0$.
Let $z_n$ be a positive radially decreasing $H^1$ solution of
\eqref{eq:nonlocal-normalized-equation} with $(p,k,\beta)=(p_n,k_n,\beta_n)$.
Then $\beta_n\to0$. After extraction, $z_n$
converge locally in $C^1$ to a positive radial function $Z$
with $Z(0)=1$ satisfying
\[
 -\Delta Z=(I_\alpha*Z^{\pc})Z^{\pc-1},\qquad
 Z(r)\le C(1+r)^{-1/2}.
\]
The potentials converge locally uniformly.
\end{corollary}
\begin{proof}
Lemma \ref{lem:preliminary-nonlocal-decay} gives
$\norm{V_n}_\infty\le C$. Suppose, after passing to a subsequence,
that $\beta_n\to\infty$. Put
$v_n(x)=z_n(x/\sqrt{\beta_n})$. Its equation is
\[
 -\Delta v_n+\frac{k_n^2}{\beta_n}v_n
 =\frac{V_n(x/\sqrt{\beta_n})}{\beta_n}v_n^{p_n-1}
       +v_n^{q-1},\qquad v_n(0)=1,\quad 0<v_n\le1.
\]
Local elliptic compactness gives a positive radial
nonincreasing entire solution of $-\Delta v=v^{q-1}$.
More generally, if $-\Delta v\ge c_0v^{q-1}$ with $c_0>0$,
radial monotonicity gives
\[
 -r^2v'(r)\ge c_0\int_0^r s^2v(s)^{q-1}\dd s
          \ge \tfrac{c_0}3r^3v(r)^{q-1}.
\]
Consequently
\[
 v(r)^{2-q}-v(0)^{2-q}
 =(q-2)\int_0^r\frac{-v'(s)}{v(s)^{q-1}}\dd s
 \ge\frac{c_0(q-2)}6r^2 .
\]
In particular, $v(\infty)=0$. For $r\ge1$, we retain the flux through
the unit ball in the first inequality. Since $q<4$, we get
\[
 0<c_0\int_0^1s^2v(s)^{q-1}\dd s
 \le r\int_r^\infty(-v'(t))\dd t=rv(r)\le Cr^{1-2/(q-2)}\to0,
\]
a contradiction. Thus $\beta_n$ is bounded.
The equation and $0<z_n\le1$ now give uniform local
elliptic estimates and a $C^1_{\rm loc}$ limit with value
one at zero. To pass to the limit in the convolution, use the
preliminary bound $z_n^{p_n}\le C(1+r)^{-(3+\alpha)/2}$. Since
$(3+\alpha)/2>\alpha$, for $L>2R$ we have
\[
 \sup_{|x|\le R}\int_{|y|>L}
 I_\alpha(x-y)z_n(y)^{p_n}\dd y
       \le C L^{(\alpha-3)/2}.
\]
For the integral on $B_L$ we have, with $Z$ the local limit,
\[
 \sup_{|x|\le R}\left|\int_{B_L} I_\alpha(x-y)
       \big(z_n(y)^{p_n}-Z(y)^{\pc}\big)\dd y\right|
 \le C(L+R)^\alpha\norm{z_n^{p_n}-Z^{\pc}}_{L^\infty(B_L)}\to0.
\]
The tail bound also holds for $Z^{\pc}$. Thus
\[
 \limsup_{n\to\infty}\norm{V_n-I_\alpha*Z^{\pc}}_{L^\infty(B_R)}
 \le C L^{(\alpha-3)/2}\longrightarrow0\qquad(L\to\infty).
\]
If a subsequential limit $\beta_*$ were positive, $Z$ would satisfy
$-\Delta Z\ge\beta_*Z^{q-1}$, be positive, radial and
nonincreasing, and tend to zero by the preliminary decay.
Since $q<4$, the same flux estimates give
$0<c\le rZ(r)\le Cr^{1-2/(q-2)}\to0$, a contradiction.
Consequently $\beta_*=0$ for every subsequence, and the
limiting equation follows. Since $a_{p_n}\to1/2$, the
displayed decay follows by taking limits at each fixed
radius.
\end{proof}

The next corollary identifies the local limit.

\begin{corollary}
\label{cor:unconditional-local-bubble}
For $2<q<4$, under the hypotheses of Corollary
\ref{cor:peak-normalized-local-compactness}, the full sequence
$z_n$ converges locally in $C^1$ to the unique centered
critical Choquard bubble $W$ with $W(0)=1$.
\end{corollary}
\begin{proof}
Let $Z$ be any subsequential limit in Corollary
\ref{cor:peak-normalized-local-compactness}, put $V=I_\alpha*Z^{\pc}$ and
$f=VZ^{\pc-1}$, so that $f\ge0$ and $Z,V$ are locally bounded. Since
$Z(\infty)=0$, integration of the radial equation followed by Tonelli's
theorem gives
\begin{align*}
 Z(r)&=\int_r^\infty t^{-2}\int_0^t s^2f(s)\dd s\dd t
 =\frac1r\int_0^r s^2f(s)\dd s+\int_r^\infty sf(s)\dd s\\
 &=(G_0*f)(x),\qquad |x|=r>0,
\end{align*}
with $G_0(x)=1/(4\pi|x|)$; at the origin the formula follows from the
monotone convergence theorem and continuity. Thus $(Z,V)$ satisfies the
whole-space integral system, with no additional harmonic term.
Local boundedness gives $Z\in L^6_{\rm loc}$ and
$V\in L^{6/(3-\alpha)}_{\rm loc}$, as required by the classification
of positive pairs due to Du and Yang~\cite[Theorem~1.3]{DuYang}.
Write $\sigma_1,\sigma_2>0$ for the coefficients
of the Newton and Riesz kernels, respectively. Under
$Z=a_1\tilde Z$, $V=a_2\tilde V$ the two coefficients become one if
\[
 \sigma_1a_2a_1^{\pc-2}=1,\quad a_2=\sigma_2a_1^{\pc},
 \qquad\text{that is,}\qquad
 a_1=(\sigma_1\sigma_2)^{-1/(2\pc-2)},\quad a_2=\sigma_2a_1^{\pc} .
\]
Their classification gives the shape of $\tilde Z$ up to a constant.
Returning to the original equation, if $Z=cB_\tau(\cdot-x_0)$, then
\eqref{eq:critical-equation} gives $c=c^{2\pc-1}$, so $c=1$. Thus
\[
 Z(x)=\frac{b\sqrt\tau}{\sqrt{\tau^2+|x-x_0|^2}},\qquad \tau>0,\quad x_0\in\R^3 .
\]
Radial symmetry forces $x_0=0$, and $Z(0)=1$ forces $b/\sqrt\tau=1$,
hence $Z=W$ with $W(x)=b^2/\sqrt{b^4+|x|^2}$. Every subsequence has the
same limit, which proves convergence of the full sequence.
\end{proof}

\subsection{The small branch and the action of large peaks}
\label{subsec:small-branch}

For bounded peaks, the following exterior estimate gives compactness
after rescaling.

\begin{lemma}
\label{lem:universal-original-tail}
Fix $2<p_0<\pc$ and $2<q<4$. Then there are $R_0,C,c>0$,
depending only on $\alpha,q,p_0$, such that every bounded, positive,
radially decreasing $H^1$ solution $U$ of \eqref{eq:problem}, for
$p\in[p_0,\pc]$ and $\lambda>0$, satisfies
\begin{equation}\label{eq:universal-original-tail}
 U(r)\le C r^{-(\alpha+2)/(2(p-1))}\quad(0<r\le1),
 \qquad U(r)\le C e^{-cr}\quad(r\ge R_0).
\end{equation}
\end{lemma}
\begin{proof}
Put $V=I_\alpha*U^p$ and
$N=VU^{p-2}+\lambda U^{q-2}$. Both $V$ and $N$ are radial
nonincreasing. The Dirichlet-eigenfunction calculation in
\eqref{eq:effective-potential-radius-bound}, now with mass
coefficient one, gives
\begin{equation}\label{eq:original-effective-bound}
 N(R)\le1+\pi^2/R^2\qquad(R>0).
\end{equation}
For $|x|=R$ and $y\in B_R$, $|x-y|\le2R$ and $U(y)\ge U(R)$.
Thus for $0<R\le1$,
\[
 c_\alpha R^\alpha U(R)^{2p-2}\le V(R)U(R)^{p-2}
 \le N(R)\le(1+\pi^2)R^{-2}.
\]
Hence $U(R)\le CR^{-(\alpha+2)/(2(p-1))}$ uniformly for $p\in[p_0,\pc]$.

For each individual solution, the mechanical identity
\eqref{eq:nonlocal-mechanical-energy} gives
\[
 \tfrac12U'^2-\tfrac12U^2+\tfrac1pVU^p
                         +\tfrac\lambda qU^q\ge0.
\]
In fact, its derivative is $-2U'^2/r+V'U^p/p\le0$, and
its limit at infinity is zero. Here $U^p\in L^1\cap L^\infty$
gives $V\in L^\infty$. As $U(r)\to0$, exterior comparison with the
decaying solution of $-\Delta w+w/2=0$ and local elliptic estimates
give individual exponential decay of $U$ and its gradient.
The identity follows by radial differentiation, using local
regularity of $U$ and differentiation of the convolution on $U^p$.
Choose $1<c_0<\min\{p_0,q\}/2$ and then $R_0\ge1$ so that
$1+\pi^2/R_0^2\le c_0$. For $r\ge R_0$,
\[
 U'^2\ge U^2-\tfrac2pVU^p-\tfrac{2\lambda}qU^q
 \ge\left(1-\frac{2N(r)}{\min\{p_0,q\}}\right)U^2
 \ge\left(1-\frac{2c_0}{\min\{p_0,q\}}\right)U^2 .
\]
Since $U'\le0$, we get $U'/U\le-c<0$. Hence
$U(r)\le U(R_0)e^{-c(r-R_0)}\le U(1)e^{-c(r-R_0)}\le Ce^{-cr}$
uniformly in $U(0)$ and $\lambda$.
\end{proof}

The following proposition uses the exterior estimate to identify every
bounded-peak family with the small branch as $\lambda\to\infty$.

\begin{proposition}
\label{prop:all-bounded-peaks-small}
Fix $2<q<4$ and $2<p_0<\pc$. Let $Q$ be the unique positive radial
solution of $-\Delta Q+Q=Q^{q-1}$ in $H^1$.
For $\lambda$ sufficiently large and $p\in[p_0,\pc]$ there is a
positive radial solution $G=G_{\lambda,p}$ of Morse index one,
nondegenerate modulo translations, such that
\[
 \norm{\lambda^{1/(q-2)}G-Q}_{H^2}\le C\lambda^{-(2p-2)/(q-2)}
 \qquad\text{uniformly in }p.
\]
If $\lambda_n\to\infty$, $p_n\in[p_0,\pc]$ and $U_n$ are positive
radially decreasing solutions with bounded maxima, then
\begin{equation}\label{eq:all-bounded-peaks-small}
 \lambda_n^{1/(q-2)}U_n\longrightarrow Q
       \quad\hbox{strongly in }H^2,\qquad
 U_n=G_{\lambda_n,p_n}\quad\hbox{for all large }n.
\end{equation}
\end{proposition}
\begin{proof}
Write $H_n=U_n(0)$ and $T_n=\lambda_n H_n^{q-2}$.
The preceding exterior estimate and the bound on $H_n$
give $\norm{V_n}_\infty\le C$, where
$V_n=I_\alpha*U_n^{p_n}$. Suppose first, along a
subsequence, that $T_n\to\infty$. Set
$v_n(y)=H_n^{-1}U_n(y/\sqrt{T_n})$. Then
\[
 -\Delta v_n+T_n^{-1}v_n
 =\frac{H_n^{p_n-2}}{T_n}
    V_n(y/\sqrt{T_n})v_n^{p_n-1}+v_n^{q-1},
 \quad v_n(0)=1,\quad 0<v_n\le1.
\]
Since $H_n$ is bounded and $p_n\in[p_0,\pc]$ with $p_0>2$,
$H_n^{p_n-2}\norm{V_n}_\infty/T_n\le C/T_n\to0$.
Thus local elliptic estimates yield a positive radial nonincreasing entire limit satisfying
$-\Delta v=v^{q-1}$ and $v(0)=1$.
Since $q<4$, by the flux estimates in the proof of
Corollary~\ref{cor:peak-normalized-local-compactness}, we get
\[
 0<\int_0^1s^2v(s)^{q-1}\dd s\le r v(r)
     \le Cr^{1-2/(q-2)}\longrightarrow0,
\]
a contradiction. Thus $T_n$ is bounded.

Put $W_n=\lambda_n^{1/(q-2)}U_n$. Its maximum is
$T_n^{1/(q-2)}$, hence bounded, and
\begin{equation}\label{eq:bounded-peaks-small-equation}
 -\Delta W_n+W_n
 =\mu_n(I_\alpha*W_n^{p_n})W_n^{p_n-1}+W_n^{q-1},
 \qquad
 \mu_n=\lambda_n^{-(2p_n-2)/(q-2)}\longrightarrow0.
\end{equation}
For this equation the effective potential is
$\mu_n(I_\alpha*W_n^{p_n})W_n^{p_n-2}+W_n^{q-2}$.
It is nonincreasing and satisfies
\eqref{eq:original-effective-bound}. By the proof of
Lemma~\ref{lem:universal-original-tail},
\[
 W_n(r)\le W_n(R_0)e^{-c(r-R_0)}
 \le T_n^{1/(q-2)}e^{-c(r-R_0)}\le Ce^{-cr}\qquad(r\ge R_0).
\]
Thus $\norm{I_\alpha*W_n^{p_n}}_\infty
\le C(\norm{W_n^{p_n}}_\infty+\norm{W_n^{p_n}}_1)\le C$
by splitting the kernel at radius one. At the maximum,
\[
 1\le\mu_n(I_\alpha*W_n^{p_n})(0)W_n(0)^{p_n-2}
                                      +W_n(0)^{q-2},
\]
so $W_n(0)^{q-2}\ge1-C\mu_n$. By local elliptic compactness we may
assume $W_n\to W$ locally uniformly. Hence $W(0)\ge1$.
The common exponential bound
and the dominated convergence theorem give
\begin{align*}
 \norm{W_n^{q-1}-W^{q-1}}_2&\to0,\\
 \mu_n\norm{(I_\alpha*W_n^{p_n})W_n^{p_n-1}}_2
 &\le \mu_n\norm{I_\alpha*W_n^{p_n}}_\infty
       \norm{W_n}_{2(p_n-1)}^{p_n-1}\le C\mu_n\to0 .
\end{align*}
Applying the resolvent to \eqref{eq:bounded-peaks-small-equation} yields
\[
 \norm{W_n-(-\Delta+1)^{-1}W^{q-1}}_{H^2}
 \le C\big(\norm{W_n^{q-1}-W^{q-1}}_2+\mu_n\big)\to0.
\]
Thus $W=(-\Delta+1)^{-1}W^{q-1}>0$ and $W_n\to W$ in $H^2$.
By Kwong's uniqueness theorem \cite[\S5, pp.~265--266]{Kwong}, $W=Q$.
Since every subsequence has a further subsequence converging to $Q$ in
$H^2$, the whole sequence converges to $Q$ in $H^2$.

For the construction and local uniqueness, put $W_+=\max\{W,0\}$ and use
\[
 \mathcal F(\mu,p,W)=-\Delta W+W-W_+^{q-1}
         -\mu(I_\alpha*W_+^p)W_+^{p-1}.
\]
As a map into $L^2_{\rad}$ with $W\in H^2_{\rad}$, it is $C^1$
near $\{0\}\times[p_0,\pc]\times\{Q\}$. In fact,
$H^2\hookrightarrow L^2\cap L^\infty$ and splitting the kernel
at radius one gives $I_\alpha*:L^1\cap L^\infty\to L^\infty$.
Since $p_0>2$, slightly smaller and larger powers absorb the
logarithms arising from differentiation in $p$.
At $\mu=0$ the derivative in $W$ is $L_Q$ at $Q$ for every $p$.
Following the argument of Seok~\cite[proof of Lemma~5.3]{Seok}, we obtain
local uniqueness by the implicit function theorem. Here
$L_Q:H^2_{\rad}\to L^2_{\rad}$ is an isomorphism by
Lemma~\ref{lem:local-limit-kernel} and elliptic regularity.
Since this inverse is independent of $p$ and $[p_0,\pc]$ is compact,
the neighborhood of $Q$ can be chosen uniformly in $p$, and the
unique branch satisfies $W(\mu,p)=Q+O_{H^2}(\mu)$.
For $\mu\ge0$ the right-hand side of the equation for
$(-\Delta+1)W$ is nonnegative and nonzero, so $W>0$.
Set $G_{\lambda,p}=\lambda^{-1/(q-2)}W(\lambda^{-(2p-2)/(q-2)},p)$.
The convergence proved above places $W_n$ in the uniqueness
neighborhood and proves \eqref{eq:all-bounded-peaks-small}.

In the first spherical harmonic sector $-Q'(r)>0$ is a zero
eigenfunction, hence the lowest eigenfunction of the radial
Sturm--Liouville problem in that sector. Higher sectors have the
additional positive potential $(\ell(\ell+1)-2)/r^2$. Thus the
only zero modes are the three translations, and the full index is one.
The linearization at $G_{\lambda,p}$ is the linearization of the
rescaled equation at $W(\mu,p)$. It converges to $L_Q$ in
$\mathcal L(H^2,L^2)$ uniformly in $p$. In fact, the local potential
converges uniformly, and the nonlocal terms are $O(\mu)$ even as
operators on $L^2$. Since $I_\alpha*W^p$ and $W^{p-2}$ are bounded, the HLS inequality gives
\[
 \norm{W^{p-1}(I_\alpha*(W^{p-1}h))}_2
 \le C\norm{W^{p-1}}_{6/\alpha}^2\norm h_2\le C\norm h_2 .
\]
Here $6(p-1)/\alpha>2$ and $W$ is bounded in $H^2$.
The isolated negative eigenvalue and the three-dimensional spectral
subspace at zero therefore persist. Translation invariance supplies
three independent zero modes, proving the spectral assertions.
\end{proof}

We next exclude additional solutions for $p$ bounded away from
$\pc$. We derive a localized \Poh{} identity (cf.~Squassina, Yang and Zhao~\cite[Lemma~2.1]{SYZ})
for the combined powers on $\R^3$ and use the sign of the interaction
across a sphere.

\begin{lemma}
\label{lem:localized-positive-interaction}
Fix $2<q<4$. Let $U$ be a centered radial positive regular $H^1$ solution of
\eqref{eq:problem}, allowing $p=\pc$ when $U\in H^2$.
Write $V=I_\alpha*U^p$ and define
\begin{align*}
 \mathcal P_U(R)
 &=R^3\left\{\frac{U'(R)^2}{2}-\frac{U(R)^2}{2}
          +\frac{V(R)U(R)^p}{p}+\frac\lambda q U(R)^q\right\}
   +\frac{R^2}{2}U(R)U'(R),\\
 \mathcal C_U(R)
 &=\int_{|x|<R}\int_{|y|>R}
 I_\alpha(x-y)\frac{|y|^2-|x|^2}{|x-y|^2}
                         U(x)^pU(y)^p\dd y\dd x\ \ge0.
\end{align*}
Then, for every $R>0$,
\begin{equation}\label{eq:localized-positive-pohozaev}
 4\pi\mathcal P_U(R)
 =\frac{\eta}{2p}\int_{B_R}VU^p
   +\frac{6-q}{2q}\lambda\int_{B_R}U^q
   -\int_{B_R}U^2+\frac{3-\alpha}{2p}\mathcal C_U(R).
\end{equation}
Moreover, for $0<s\le R$,
\begin{equation}\label{eq:radial-yukawa-inner-control}
 U(s)\le e^{R-s}\frac R s U(R),\qquad
 \mathcal P_U(R)\ge-e^{2R}R^3U(R)^2.
\end{equation}
\end{lemma}
\begin{proof}
The radial equation gives
\[
 \mathcal P_U'(r)=r^2\left\{
   -U^2+\frac{6-q}{2q}\lambda U^q
   +\frac1p\left(rV'+\frac{6-p}{2}V\right)U^p\right\}.
\]
Since $6-p=3-\alpha+\eta$, integrate from zero to $R$.
We symmetrize the part with both integration variables in $B_R$.
By homogeneity of the Riesz kernel,
\begin{align*}
 &\int_{B_R} U(x)^p\left(x\cdot\nabla V(x)+\frac{3-\alpha}{2}V(x)\right)\dd x\\
 &\qquad=\frac{3-\alpha}{2}\int_{B_R}\int_{\R^3\setminus B_R}
 I_\alpha(x-y)\frac{|y|^2-|x|^2}{|x-y|^2}U(x)^pU(y)^p\dd y\dd x.
\end{align*}
In fact, the two interior terms cancel under $x\leftrightarrow y$,
whereas
$|x-y|^2-2x\cdot(x-y)=|y|^2-|x|^2$ on the remaining
region. These operations are valid also for $\alpha\le1$:
first use the smooth kernel
$c_\alpha(|x-y|^2+\delta^2)^{(\alpha-3)/2}$ and then let
$\delta\downarrow0$. Its interior error has the factor
$\delta^2/(|x-y|^2+\delta^2)$ and tends to zero by local
integrability. Across the sphere, $|y|^2-|x|^2=O(|x-y|)$
near the diagonal; the set of $x$ crossing the sphere
under a displacement $h=y-x$ has volume $O(|h|)$.
Thus the apparent differentiated singularity is integrable
for every $\alpha>0$. Individual decay controls infinity.
This proves \eqref{eq:localized-positive-pohozaev} and its sign.

On the exterior of $B_s$, comparison with
$sU(s)e^{s-r}/r$ is legitimate since
$(-\Delta+1)U\ge0$ and both functions vanish at infinity.
It gives the first inequality in
\eqref{eq:radial-yukawa-inner-control}. Consequently
\[
 \int_0^R s^2U(s)^2\dd s
       \le e^{2R}R^3U(R)^2.
\]
Drop the nonnegative terms in
\eqref{eq:localized-positive-pohozaev} to obtain the second
inequality.
\end{proof}

The following lemma establishes uniform uniqueness on exponent intervals
separated from $\pc$.

\begin{lemma}
\label{lem:fixed-gap-uniqueness}
Let $2<q<4$ and let $J\Subset(2,\pc)$ be a compact interval.
For all sufficiently large $\lambda$, uniformly for $p\in J$,
$G_{\lambda,p}$ is the only positive solution up to translation.
\end{lemma}
\begin{proof}
Every positive $H^1$ solution at $p\in J$ is bounded and exponentially
decaying. Since $U\in L^2\cap L^6$ and $p>2$, one has
$U^p\in L^1\cap L^{6/p}$, and the potential is estimated according to the
position of $p$ relative to $2\alpha$. If $p<2\alpha$, then $6/p>3/\alpha$, and
splitting the Riesz kernel at $|x-y|=1$ gives
\[
 \sup_x(I_\alpha*U^p)
  \le C\bigl\{\norm{U^p}_1+\norm{U^p}_{6/p}\bigr\}<\infty ,
\]
so $V=I_\alpha*U^p$ is bounded and $VU^{p-2}\in L^{6/(p-2)}$.
If $p>2\alpha$, HLS applied to $U^p\in L^{6/p}$
gives $I_\alpha*U^p\in L^{6/(p-2\alpha)}$ and hence
\[
 \norm{(I_\alpha*U^p)U^{p-2}}_{3/(p-\alpha-1)}
 \le C\norm{U^p}_{6/p}\norm U_6^{p-2},\quad
 \frac{3}{p-\alpha-1}>\frac32\iff p<3+\alpha=\pc ,
\]
so the coefficient has integrability strictly above $3/2$.
At $p=2\alpha$ one has $U^p\in L^s$ for $1\le s\le3/\alpha$.
Taking $s<3/\alpha$ close to $3/\alpha$ in the HLS inequality gives
$I_\alpha*U^p\in L^{3s/(3-\alpha s)}$ with an arbitrarily large
finite exponent. Since $U^{p-2}\in L^{6/(p-2)}$ and $6/(p-2)>3/2$,
the product again has integrability above $3/2$, as in the
bounded-potential case. Splitting at height one gives a coefficient
in $L^{3/2}+L^\infty$. The truncated-power argument in
Lemma \ref{lem:critical-regular-centering} gives boundedness and
exponential decay for each solution. The reflection estimate
\eqref{eq:moving-plane-smallness} applies for every $p\in J$, so each solution
is strictly radially decreasing after translation.
The effective-potential and mechanical calculations of Lemma
\ref{lem:universal-original-tail} require only $p$ in a compact subset of
$(2,\infty)$; they give common original-scale tails on $J$, independently of
$\lambda$ and of the maximum. Under \eqref{eq:nonlocal-peak-normalization} the
preliminary bound reads
\[
 z_n(r)\le C(1+r)^{-a_{p_n}}e^{-ck_nr},\quad
 a_{p_n}p_n=\frac{(\alpha+2)p_n}{2(p_n-1)}\ge\frac{3+\alpha}{2}>\alpha ,
\]
uniformly on $J$, so the normalized potentials are uniformly bounded and
converge locally by the same tail argument.

Suppose maxima are unbounded along $\lambda_n\to\infty$ with $p_n\in J$.
Extract $p_n\to\bar p\in J$ and apply maximum normalization. If
$\beta_n\to\infty$ or $\beta_n\to\beta_*>0$ along a subsequence,
rescale as in the proof of Corollary~\ref{cor:peak-normalized-local-compactness}.
Since $q<4$, we get $0<c\le rv(r)\le Cr^{1-2/(q-2)}\to0$
for the limiting profile $v$, a contradiction.
Hence $\beta_n\to0$ and the limit satisfies
\[
 -\Delta Z=(I_\alpha*Z^{\bar p})Z^{\bar p-1},\quad Z(0)=1,\quad
 Z(r)\le C(1+r)^{-\bar a},\;
 \bar a=\frac{\alpha+2}{2(\bar p-1)}>\tfrac12 .
\]
With $\bar a\bar p>\alpha$ and $r\ge2$, splitting the convolution into the
usual three regions gives
\[
 (I_\alpha*Z^{\bar p})(r)\le
 \begin{cases}
 Cr^{\alpha-\bar a\bar p}, & \bar a\bar p<3,\\
 Cr^{\alpha-3}\log(2+r), & \bar a\bar p=3,\\
 Cr^{\alpha-3}, & \bar a\bar p>3 .
 \end{cases}
\]
Since $2+\alpha-2\bar a\bar p=-2\bar a$, we get
\[
 r^2 Z^{\bar p}(I_\alpha*Z^{\bar p})\le C
 \begin{cases}
 r^{-2\bar a},&\bar a\bar p<3,\\
 r^{\alpha-4}\log(2+r),&\bar a\bar p=3,\\
 r^{\alpha-1-\bar a\bar p},&\bar a\bar p>3 .
 \end{cases}
\]
Since $2\bar a>1$, $\alpha<3$ and $\bar a\bar p>\alpha$, all three
bounds are integrable at infinity. Hence $D_{\bar p}(Z)<\infty$.
Let $\chi_R(x)=\chi(x/R)$, where $\chi\in C_c^\infty(\R^3)$,
$0\le\chi\le1$, $\chi=1$ on $B_1$ and $\chi=0$ outside $B_2$.
Testing with $\chi_R^2Z$ and using Young's inequality gives
\[
 \tfrac12\int\chi_R^2|\nabla Z|^2
 \le D_{\bar p}(Z)+2\int Z^2|\nabla\chi_R|^2
 \le D_{\bar p}(Z)+CR^{1-2\bar a}.
\]
Since $2\bar a>1$, we have $\nabla Z\in L^2$ and
$\big|\int\chi_R Z\nabla Z\cdot\nabla\chi_R\big|
\le\norm{\nabla Z}_2\norm{Z\nabla\chi_R}_2\to0$.
Passing to the limit in the test identity and using the cutoff Poho\v zaev
identity gives
\[
 \norm{\nabla Z}_2^2=D_{\bar p}(Z),\qquad
 \tfrac12\norm{\nabla Z}_2^2=\frac{3+\alpha}{2\bar p}D_{\bar p}(Z).
\]
For the second identity we follow the argument of
Moroz and Van Schaftingen~\cite[proof of Proposition~3.1]{MVSground}
with $X_R(x)=x\chi_R(x)$. Since $\nabla Z\in L^2$, the gradient terms involving
$\nabla\chi(x/R)$ tend to zero. In the nonlocal term, symmetrization as in
Lemma~\ref{lem:localized-positive-interaction} gives the factor
\[
 \operatorname{div} X_R(x)+\operatorname{div} X_R(y)
 +(\alpha-3)\frac{(X_R(x)-X_R(y))\cdot(x-y)}{|x-y|^2}.
\]
It is uniformly bounded by the Lipschitz bound on $X_R$ and tends to
$3+\alpha$ for $x\ne y$. Thus $D_{\bar p}(Z)<\infty$ gives the limit
by the dominated convergence theorem.
Since $D_{\bar p}(Z)>0$, the two identities give
$\tfrac12=(3+\alpha)/(2\bar p)$, hence
$\pc=\bar p\le\max J<\pc$, a contradiction. Thus the maxima are uniformly
bounded. Proposition~\ref{prop:all-bounded-peaks-small} with $p_0=\min J$
gives existence and identifies every centered solution with $G_{\lambda,p}$
for all sufficiently large $\lambda$.
\end{proof}

\begin{remark}\label{rem:angular-comparison}
For a centered positive solution $U$ with $3\le p\le\pc$ and
$2<q<4$, we have
\[
 \ind(U)=\ind_{\rad}(U),\qquad
 \ker L_U=\ker(L_U|_{L^2_{\rad}})
       \oplus\Span\{\partial_iU:1\le i\le3\}.
\]
We verify that the proof of Theorem~\ref{thm:angular-spectrum}
also applies at the endpoints $p=3,\pc$. Lemma~\ref{lem:critical-regular-centering}
at criticality and the regularity argument in
Lemma~\ref{lem:fixed-gap-uniqueness} below criticality give a regular
centered solution with exponential decay and $-U'(r)>0$ for $r>0$.
The HLS estimate \eqref{eq:HLS-bilinear} applies also when
$6p/(3+\alpha)=6$. Thus the sector forms are continuous on $H^1$
in each angular sector. The kernel inequality
\eqref{eq:kernel-monotonicity} is independent of $p$. Translation
invariance gives $L_1(-U')=0$, and \eqref{eq:nonlocal-ground-transform}
holds first for compactly supported coefficients away from zero.
The same cutoff approximation and Fatou argument give the simple
degree-one kernel. Inequality \eqref{eq:higher-angular-positive}
excludes zero and negative modes in every higher sector.
\end{remark}

Lemma~\ref{lem:fixed-gap-uniqueness} and
Proposition~\ref{prop:all-bounded-peaks-small} apply over the whole
range $2<q<4$. For the powers for which $B\notin L^q$, we shall
also use the following criterion for convergence in $H^1$.

\begin{theorem}\label{thm:small-q-main}
Let $2<q\le3$. For each $0<\varepsilon<\alpha$ there exists $\Lambda_\varepsilon$
such that, if $\lambda\ge\Lambda_\varepsilon$ and
$3\le p\le\pc-\varepsilon$, then \eqref{eq:problem} has exactly one
positive solution up to translation. It has Morse index one and is
nondegenerate modulo translations.

If $\lambda_n\to\infty$, $3\le p_n\le\pc$ and $U_n$ is a positive
solution distinct up to translation from $G_{\lambda_n,p_n}$, then
\[
 p_n\to\pc,\qquad \norm{U_n}_\infty\to\infty,\qquad
 \liminf_{n\to\infty}E_{p_n,\lambda_n}(U_n)\ge c_* .
\]
After centering $U_n$, let $k_n$ be given by
\eqref{eq:nonlocal-peak-normalization}. Then
\begin{equation}\label{eq:small-q-action-rigidity}
 E_{p_n,\lambda_n}(U_n)\to c_*
 \quad\Longleftrightarrow\quad
 \norm{U_n-P_{b^2 k_n}}_{H^1}\to0 .
\end{equation}
In either case $(\pc-p_n)|\log k_n|\to0$ and
$\lambda_n\norm{U_n}_q^q\to0$. In particular, for $0<\varepsilon<c_*$
and all sufficiently large $\lambda$, uniformly for $3\le p\le\pc$,
the only positive solution with action at most $c_*-\varepsilon$
is $G_{\lambda,p}$ up to translation.
\end{theorem}

\begin{proof}
For $J=[3,\pc-\varepsilon]$, Lemma \ref{lem:fixed-gap-uniqueness}
and Proposition \ref{prop:all-bounded-peaks-small} give, uniformly
for $p\in J$ and large $\lambda$,
\[
 \#\mathcal T_{\lambda,p}=1,\qquad \ind(G_{\lambda,p})=1,\qquad
 \ker L_{G_{\lambda,p}}=\Span\{\partial_iG_{\lambda,p}:1\le i\le3\}.
\]
Thus every sequence of additional solutions satisfies
$0\le\eta_n<\varepsilon$ eventually for each $\varepsilon>0$,
so $p_n\to\pc$. Center $U_n$ by Lemmas
\ref{lem:fixed-gap-uniqueness} and \ref{lem:critical-regular-centering}.
Since $U_n\ne G_{\lambda_n,p_n}$, \eqref{eq:all-bounded-peaks-small}
rules out any subsequence with bounded maxima. Thus $U_n(0)\to\infty$.
By \eqref{eq:nonlocal-peak-normalization},
$z_n(x)=k_n^{a_{p_n}}U_n(k_n x)$. Since $p_n\to\pc$ and $k_n\to0$,
Corollary~\ref{cor:unconditional-local-bubble} gives
$z_n\to W=B_{b^2}$ in $C^1_{\rm loc}$. By scaling and Fatou's
lemma in the double integral,
\[
 \begin{gathered}
 D_{p_n}(U_n)=k_n^{1-2a_{p_n}}D_{p_n}(z_n),\qquad
 k_n^{1-2a_{p_n}}\ge1\ \text{for large }n,\\
 \liminf_n D_{p_n}(z_n)\ge D_{\pc}(W)=D_* .
 \end{gathered}
\]
Thus the Nehari identity gives
\[
 E_{p_n,\lambda_n}(U_n)
 =\frac{p_n-1}{2p_n}D_{p_n}(U_n)
 +\frac{q-2}{2q}\lambda_n\norm{U_n}_q^q,\qquad
 \liminf_n E_{p_n,\lambda_n}(U_n)\ge\frac{\pc-1}{2\pc}D_*.
\]
Suppose that $E_{p_n,\lambda_n}(U_n)\to c_*$. Since the local
term is nonnegative,
\[
 D_*\le\liminf_n D_{p_n}(z_n)\le\limsup_n D_{p_n}(U_n)
 \le\frac{2\pc}{\pc-1}c_*=D_* .
\]
Since $D_{p_n}(z_n)\le D_{p_n}(U_n)$, both quantities tend to $D_*$.
By the action identity,
$\tfrac{q-2}{2q}\lambda_n\norm{U_n}_q^q
=E_{p_n,\lambda_n}(U_n)-\tfrac{p_n-1}{2p_n}D_{p_n}(U_n)\to c_*-c_*=0$.
Taking logarithms in the scaling identity gives
\[
 \frac{\eta_n}{p_n-1}|\log k_n|
 =\log\frac{D_{p_n}(U_n)}{D_{p_n}(z_n)}\to0 .
\]
By the \Poh{} and Nehari identities,
\begin{align*}
 \norm{U_n}_2^2
 &=\frac{\eta_n}{2p_n}D_{p_n}(U_n)
   +\frac{6-q}{2q}\lambda_n\norm{U_n}_q^q\to0,\\
 \norm{\nabla z_n}_2^2
 &=k_n^{2a_{p_n}-1}\big(D_{p_n}(U_n)+\lambda_n\norm{U_n}_q^q
       -\norm{U_n}_2^2\big)\to D_*=\norm{\nabla W}_2^2.
\end{align*}
Local convergence identifies the weak gradient limit, so $z_n\to W$
in $D^{1,2}$. Using $W=B_{b^2}$ and \eqref{eq:projection-basic-bounds},
\begin{align*}
 \norm{\nabla(U_n-P_{b^2 k_n})}_2
 &\le\norm{\nabla(k_n^{1/2-a_{p_n}}z_n-W)}_2
       +\norm{\nabla(B_{b^2k_n}-P_{b^2k_n})}_2=o(1),\\
 \norm{U_n-P_{b^2k_n}}_2&\le\norm{U_n}_2+O(\sqrt{k_n})=o(1).
\end{align*}
This proves the forward implication in \eqref{eq:small-q-action-rigidity}.

Conversely, $H^1$ convergence to the projected bubble and the Nehari
identity give
$D_*\le\liminf_n D_{p_n}(U_n)\le\limsup_n D_{p_n}(U_n)
\le\lim_n\norm{U_n}_{H^1}^2=D_*$.
Thus $\lambda_n\norm{U_n}_q^q=\norm{U_n}_{H^1}^2-D_{p_n}(U_n)\to0$,
so the action identity gives $E_{p_n,\lambda_n}(U_n)\to c_*$.
Finally, $E_{p,\lambda}(G_{\lambda,p})\to0$ uniformly by
Proposition~\ref{prop:all-bounded-peaks-small}. Any additional sequence
with action at most $c_*-\varepsilon$ would satisfy
$c_*\le\liminf_n E_{p_n,\lambda_n}(U_n)\le c_*-\varepsilon$, a contradiction.
\end{proof}

\subsection{Decay and strong convergence of rescaled solutions}
\label{subsec:q-above-three-outer}

We specialize the optimal decay estimates of Appendix~\ref{sec:optimal-decay}
to the three-dimensional Choquard equation.

\begin{corollary}\label{cor:choquard-decay}
Let $2<q<2^*=6$ and let $U_n$ be positive radially decreasing solutions
of \eqref{eq:problem} with $\lambda_n>0$, $p_n\le\pc$, $p_n\to\pc$ and
$U_n(0)\to\infty$. With the normalization \eqref{eq:nonlocal-peak-normalization}, if
\begin{equation}\label{eq:choquard-decay-conditions}
 \lim_{R\to\infty}\limsup_{n\to\infty}\sup_{r\ge R}r^{a_{p_n}}z_n(r)=0,
 \qquad \lambda_n\int_0^1 s U_n(s)^{q-2}\dd s\to0,
\end{equation}
then there exist $c,C>0$ independent of $n$ such that, for all large $n$,
\[
 z_n(r)\le\frac{C}{1+r}\quad(r\ge0),\qquad
 z_n(r)\ge\frac{c}{r}\quad(1\le r\le k_n^{-1}).
\]
Moreover, for $f_n=(I_\alpha*z_n^{p_n})z_n^{p_n-1}$ and
$g_n=\beta_nz_n^{q-1}$, we have
\[
 \norm{g_n}_1\to0,\qquad
 f_n\to f\ \text{in }L^1_{\loc}\quad\Longrightarrow\quad
 f_n\to f\ \text{in }L^1 .
\]

If $(\lambda_n)$ is bounded, the first condition implies the second.
For $2<q<4$, the second condition is equivalent to
\begin{equation}\label{eq:decay-at-one}
 \lambda_n U_n(1)^{q-2}\to0.
\end{equation}
\end{corollary}
\begin{proof}
Since $p_n\to3+\alpha$ and $a_{p_n}\to1/2$, the exponent conditions in
Proposition~\ref{prop:algebraic-decay}\textup{\ref{alt:decay-riesz}}
hold for $N=3$. By \eqref{eq:nonlocal-peak-normalization},
\[
 \beta_n=\lambda_n k_n^{2-a_{p_n}(q-2)},\qquad
 \beta_n\int_0^{1/k_n}r z_n(r)^{q-2}\dd r
 =\lambda_n\int_0^1 s U_n(s)^{q-2}\dd s.
\]
Thus both limits required in the proposition hold. Since
$a_{p_n}(q-2)\to(q-2)/2<2$, for bounded $(\lambda_n)$ the first limit
in \eqref{eq:choquard-decay-conditions} implies the second.
For $2<q<4$, the pointwise criterion in the same proposition applies with
\[
 \beta_n k_n^{-2}z_n(k_n^{-1})^{q-2}=\lambda_n U_n(1)^{q-2},
\]
which proves the equivalence with \eqref{eq:decay-at-one}.
\end{proof}

The next lemma strengthens the algebraic decay estimate at large distances.

\begin{lemma}
\label{lem:nonlocal-screening-from-bound}
Fix $3\le q<4$ and $p_0$ with $\max\{3,1+\alpha\}<p_0<\pc$.
Let $p\in[p_0,\pc]$, $k>0$ and $\beta\ge0$, and let $z$ be a positive
decreasing radial $H^1$ solution of
\eqref{eq:nonlocal-normalized-equation}. If
$z(r)\le C_0/(1+r)$ for every $r\ge0$,
then there exist $k_0,c,C>0$, depending only on $\alpha,q,p_0,C_0$,
such that for $0<k<k_0$,
\begin{equation}\label{eq:nonlocal-screened-tail}
 V(r)\le C(1+r)^{\alpha-3},\qquad
 z(r)\le\frac{C}{1+r}e^{-ckr},\qquad
 k\norm z_2^2\le C.
\end{equation}
\end{lemma}
\begin{proof}
Since $p_0\le p\le\pc$, we have $z(x)^p\le C(1+|x|)^{-p_0}$.
Applying the estimate of Moroz and Van Schaftingen~\cite[Lemma~6.2]{MVSground} to the fixed majorant
$(1+|x|)^{-p_0}$, with $p_0>3$, we obtain
\[
 V(x)\le C\bigl(I_\alpha*(1+|\cdot|)^{-p_0}\bigr)(x)
       \le C(1+|x|)^{\alpha-3}
\]
uniformly in $p$. For $|x|\le1$ the last bound follows from local
integrability of $I_\alpha$ and integrability of the majorant.
Using the assumed decay of $z$ and $p\ge p_0$, we obtain
\[
 V(r)z(r)^{p-2}\le C(1+r)^{\alpha-3}\Bigl(\frac{C_0}{1+r}\Bigr)^{p-2}
 =C(1+r)^{\alpha-p-1}\le C(1+r)^{-(p_0+1-\alpha)},
\]
whose exponent exceeds $2$, so this weight absorbs the nonlocal source into
the massive term below.

Let $R_0$ be the first radius at which
$(q+2)\beta z^{q-2}\le 2qk^2$, taking $R_0=0$ if this holds at the origin. For
$r<R_0$ the radial form of \eqref{eq:nonlocal-normalized-equation} is
$-(r^2z')'=r^2(Vz^{p-1}+\beta z^{q-1}-k^2z)$, and monotonicity of $z$ with
$V\ge0$ yields
\[
 -r^2z'(r)\ge\frac{q-2}{2q}\beta\int_0^r s^2z(s)^{q-1}\dd s
 \ge\frac{q-2}{6q}\beta r^3z(r)^{q-1},
\]
whence $z(r)^{-(q-2)}\ge1+\frac{(q-2)^2}{12q}\beta r^2$ after dividing by
$z^{q-1}$ and integrating. If $R_0>0$, continuity gives
$z(R_0)^{-(q-2)}=(q+2)\beta/(2qk^2)$, whence
$kR_0\le\sqrt{6(q+2)}/(q-2)$. The bound is immediate if $R_0=0$.
For $r\ge\max\{R_0,k^{-1}\}$ the defining inequality gives
$(q+2)\beta z^{q-2}\le 2qk^2$, so that
$\frac{\beta}{q}z^q\le\frac{2}{q+2}k^2z^2$ and, by the source bound at
$r\ge k^{-1}$, $\frac1pVz^p\le Ck^{p_0+1-\alpha}z^2$.
Since $p_0+1-\alpha>2$, nonnegativity of
\eqref{eq:nonlocal-mechanical-energy} gives
\[
 z'^2\ge\Bigl\{\frac{q-2}{q+2}k^2-Ck^{p_0+1-\alpha}\Bigr\}z^2
 \ge c_1k^2z^2
\]
for small $k$. Choosing $R_1=C_q/k$ larger than both
$R_0$ and $k^{-1}$, and using $z'<0$ together with
$z(R_1)\le C_0/(1+R_1)\le Ck$, integration gives
$z(r)\le z(R_1)e^{-c_2k(r-R_1)}\le Ck\,e^{-c_2kr}$ for $r\ge R_1$; decreasing
the exponential constant turns this into $C(1+r)^{-1}e^{-ckr}$ there, while
on $r\le R_1$ the assumed algebraic bound suffices since
$e^{-ckR_1}\ge e^{-cC_q}$. Finally, in radial coordinates,
\[
 \norm z_2^2=4\pi\int_0^\infty z(r)^2r^2\dd r
 \le C\int_0^\infty\frac{r^2}{(1+r)^2}e^{-2ckr}\dd r
 \le C\int_0^\infty e^{-ckr}\dd r=\frac{C}{ck},
\]
that is, $k\norm z_2^2\le C$, and \eqref{eq:nonlocal-screened-tail} follows.
\end{proof}

Under the same algebraic bound, screening gives global compactness of the
normalized profiles.

\begin{corollary}
\label{cor:nonlocal-conditional-compactness}
Let $3<q<4$, $p_n\le\pc$, $p_n\to\pc$ and $k_n>0$ with $k_n\to0$.
Suppose $z_n$ are positive radially decreasing $H^1$ solutions of
\eqref{eq:nonlocal-normalized-equation} with $\beta_n\ge0$ and $z_n(0)=1$.
Assume that $z_n(r)\le C/(1+r)$ for all $r\ge0$ and all $n$.
Then $\beta_n\to0$ and $z_n$ converge in $D^{1,2}$ and
$L^s$ for every $s>3$ to the centered critical bubble
normalized to have maximum one. Moreover
\[
 c\le k_n\norm{z_n}_2^2\le C,\qquad
 \frac{\eta_n+\beta_n}{k_n}\le C.
\]
\end{corollary}
\begin{proof}
By Corollaries~\ref{cor:peak-normalized-local-compactness}
and~\ref{cor:unconditional-local-bubble},
$\beta_n\to0$ and $z_n\to Z=W$ in $C^1_{\rm loc}$.
The algebraic bound also gives, for $L>2R$ and
$\max\{3,1+\alpha\}<p_0<\pc$,
\[
 \sup_{|x|\le R}\int_{|y|>L}
       I_\alpha(x-y)z_n(y)^{p_n}\dd y
       \le C L^{\alpha-p_0}\longrightarrow0.
\]
The screening estimate and $p_n\ge p_0$ for all large $n$ give
\[
 0\le V_nz_n^{p_n}\le C(1+|x|)^{\alpha-3-p_0}\in L^1,\qquad
 D_{p_n}(z_n)\longrightarrow D_{\pc}(Z)
\]
by the dominated convergence theorem. Using \eqref{eq:nonlocal-normalized-balance}
and the screened mass bound, we obtain
\[
 0\le\frac{6-q}{2q}\beta_n\norm{z_n}_q^q
 \le k_n^2\norm{z_n}_2^2\le C k_n .
\]
Thus, by the Nehari identity and the limiting equation,
\[
 \norm{\nabla z_n}_2^2
 =D_{p_n}(z_n)+\beta_n\norm{z_n}_q^q-k_n^2\norm{z_n}_2^2
 \longrightarrow D_{\pc}(Z)=\norm{\nabla Z}_2^2.
\]
Local convergence identifies the weak limit of the gradients, so the
convergence in $D^{1,2}$ is strong. For $s>3$, the bound
$|z_n-Z|^s\le C_s(1+|x|)^{-s}\in L^1$ gives convergence in $L^s$.

To obtain the lower bound, compare $z_n$ on $r\ge1$ with
\[
 w_n(r)=z_n(1)\frac{e^{-k_n(r-1)}}r,\qquad
 (-\Delta+k_n^2)w_n=0,\qquad w_n(1)=z_n(1).
\]
The right-hand side of the equation for $z_n$ is nonnegative.
Testing the difference with $(w_n-z_n)_+$ on the exterior domain
gives $z_n\ge w_n$. Since $z_n(1)\to Z(1)>0$, we have
$z_n(r)\ge e^{-1}z_n(1)/r\ge c/r$ for $1\le r\le1/k_n$. Hence
\[
 k_n\norm{z_n}_2^2\ge4\pi c^2 k_n\int_1^{1/k_n}\dd r\ge c'>0
\]
for large $n$. The upper bound follows from
Lemma~\ref{lem:nonlocal-screening-from-bound}. Since $q>3$, strong $L^q$ convergence
also gives $\norm{z_n}_q^q\to\norm Z_q^q>0$.
Since $D_{p_n}(z_n)\to D_{\pc}(Z)>0$, \eqref{eq:nonlocal-normalized-balance} gives
\[
 c\frac{\eta_n+\beta_n}{k_n}\le
 \frac{D_{p_n}(z_n)}{2p_n}\frac{\eta_n}{k_n}
 +\frac{6-q}{2q}\norm{z_n}_q^q\frac{\beta_n}{k_n}
 =k_n\norm{z_n}_2^2\le C .
\]
\end{proof}

For $3<q<4$ the local coefficient in the scale equation is
\begin{equation}\label{eq:dq-formula}
 d_q=\frac1q\int_{\R^3}B^q
 =\frac{b^q\pi^{3/2}}{q}\frac{\Gamma((q-3)/2)}{\Gamma(q/2)} .
\end{equation}
The scale $\delta_\lambda$ in \eqref{eq:second-scale-definition} satisfies
\begin{equation}\label{eq:delta-classification}
 \lambda(6-q)d_q\delta_\lambda^{(4-q)/2}=4\pi b^2 .
\end{equation}

For $q>3$, the critical bubble belongs to $L^q(\R^3)$.
The following proposition shows that the local source vanishes in the
outer limit and gives the mass balance that determines the possible
concentration scales.

\begin{proposition}
\label{prop:q-above-three-outer}
Let $3<q<4$. Under the hypotheses of
Corollary~\ref{cor:nonlocal-conditional-compactness}, we have
\begin{equation}\label{eq:q-above-three-outer-limit}
 k_n^{-1}z_n(\,\cdot/k_n)\longrightarrow 4\pi b^2 G_1
       \quad\text{in }L^2(\R^3),\qquad
 k_n\norm{z_n}_2^2\longrightarrow 2\pi b^4,
\end{equation}
where $G_1(x)=e^{-|x|}/(4\pi|x|)$. Moreover,
\begin{equation}\label{eq:q-above-three-sharp-balance}
 1=\frac{s_*\eta_n}{b^2k_n}
    +\frac{(6-q)d_q}{4\pi b^{q-2}}\frac{\beta_n}{k_n}+o(1).
\end{equation}
In particular, $\beta_n k_n^{q-4}=O(k_n^{q-3})\to0$.
\end{proposition}
\begin{proof}
Let $W=B_{b^2}$ be the limiting bubble with $W(0)=1$ and set
$f_*=(I_\alpha*W^{\pc})W^{\pc-1}=-\Delta W$. Since
$W(r)=b^2/\sqrt{b^4+r^2}$, radial integration gives
\[
 \int_{\R^3} f_*=-4\pi\lim_{r\to\infty}r^2W'(r)=4\pi b^2.
\]
By critical scaling and the change of variables $x=b^2y$ in
\eqref{eq:bubble}, we have
\[
 \frac{D_{\pc}(W)}{2\pc}=\frac{D_*}{2\pc}=2\pi b^2s_*,
 \qquad \int W^q=b^{6-q}\int B^q=q b^{6-q}d_q,
\]
where the last equality follows from \eqref{eq:dq-formula}.
Corollary~\ref{cor:nonlocal-conditional-compactness} gives
$\beta_n/k_n\le C$, hence the last assertion. Put
$f_n=V_nz_n^{p_n-1}$ and $g_n=\beta_nz_n^{q-1}$.
Fix $\max\{3,1+\alpha\}<p_0<\pc$. For all large $n$, $p_n\ge p_0$.
The bounds in Lemma~\ref{lem:nonlocal-screening-from-bound} give
\[
 0\le f_n(x)\le C(1+|x|)^{-(p_0+2-\alpha)}.
\]
Since $p_0>1+\alpha$, this majorant is integrable. Local
convergence and the dominated convergence theorem imply
$f_n\to f_*$ in $L^1(\R^3)$. The screened estimate gives
\[
 \norm{g_n}_1 \le C\beta_n\int_0^\infty r^{3-q}e^{-c(q-1)k_nr}\dd r = C\beta_n k_n^{q-4}\int_0^\infty
 R^{3-q}e^{-c(q-1)R}\dd R \le C' k_n^{q-3}\to0 .
\]
Here $q<4$ gives integrability at zero, and $q>3$ gives the last limit.

The following estimate for the Yukawa kernel also applies when
$\lambda_n$ is bounded. If $k_n\to0$, $F_n\to f_*$ in
$L^1$ and $z_n=G_{k_n}*F_n$, then $G_{k_n}(x)=k_nG_1(k_nx)$ gives
\[
 k_n^{-1}z_n(x/k_n)=\int G_1(x-k_n y)F_n(y)\dd y .
\]
Since $\int f_*=4\pi b^2$, Minkowski's inequality yields
\begin{align*}
 &\norm{k_n^{-1}z_n(\cdot/k_n)-4\pi b^2G_1}_2\\
 &\qquad\le \norm{G_1}_2\norm{F_n-f_*}_1
 +\int f_*(y)\norm{G_1(\cdot-k_n y)-G_1}_2\dd y\longrightarrow0 .
\end{align*}
In fact, translations are continuous in $L^2$ and the integrand is bounded
by $2\norm{G_1}_2 f_*(y)$. In the present case $F_n=f_n+g_n\to f_*$
in $L^1$. Since $\norm{G_1}_2^2=1/(8\pi)$ and
$\norm{k_n^{-1}z_n(\cdot/k_n)}_2^2=k_n\norm{z_n}_2^2$, we obtain
\eqref{eq:q-above-three-outer-limit}.
Finally divide the exact balance
\eqref{eq:nonlocal-normalized-balance} by $k_n$.
Both $\eta_n/k_n$ and $\beta_n/k_n$ are bounded, while
$D_{p_n}(z_n)\to D_{\pc}(W)$ and
$\norm{z_n}_q^q\to\norm W_q^q$. In fact, $z_n^q\le C(1+|x|)^{-q}$
by Lemma~\ref{lem:nonlocal-screening-from-bound}. Since $q>3$, this
majorant is integrable, so local convergence implies convergence of
the integrals. Substituting these limits gives
\[
 2\pi b^4=2\pi b^2s_*\frac{\eta_n}{k_n}
       +\frac{6-q}{2}b^{6-q}d_q\frac{\beta_n}{k_n}+o(1).
\]
Dividing by $2\pi b^4$ gives
\eqref{eq:q-above-three-sharp-balance}.
\end{proof}

The following corollary separates the two possible concentration scales.

\begin{corollary}
\label{cor:conditional-two-peak-rates}
Fix $3<q<4$. Let $\lambda_n\to\infty$ and
$0<\eta_n=o(\lambda_n^{-2/(4-q)})$,
and let $U_n$ be centered positive solutions of
\eqref{eq:problem} with $H_n=U_n(0)\to\infty$.
Let $k_n,z_n$ be as in \eqref{eq:nonlocal-peak-normalization} and
$\delta_\lambda$ as in \eqref{eq:second-scale-definition}.
Assume that $z_n(r)\le C/(1+r)$ for all $r\ge0$ and all $n$.
Then, along a subsequence, exactly one of the following alternatives holds.
\begin{alignat}{2}
 b^2 k_n&\simeq s_*\eta_n,
 &\qquad H_n&\simeq\frac{b}{\sqrt{s_*\eta_n}},
       \label{eq:conditional-eta-scale}\\
 b^2 k_n&\simeq\delta_{\lambda_n},
 &\qquad H_n&\simeq\frac{b}{\sqrt{\delta_{\lambda_n}}}.
       \label{eq:conditional-lambda-scale}
\end{alignat}
\end{corollary}
\begin{proof}
By Corollary~\ref{cor:nonlocal-conditional-compactness},
$\eta_n/k_n$ is bounded. Hence $\eta_n|\log k_n|\to0$.
From \eqref{eq:nonlocal-peak-normalization} we obtain
\[
 H_n\sqrt{k_n}=\exp\left(-\frac{\eta_n\log k_n}{2(p_n-1)}\right)\to1,
 \qquad
 \frac{\beta_n}{k_n}=\lambda_n k_n^{(4-q)/2}(H_n\sqrt{k_n})^{q-2}.
\]
By \eqref{eq:delta-classification},
\[
 \frac{(6-q)d_q}{4\pi b^{q-2}}\lambda_n k_n^{(4-q)/2}
 =\left(\frac{b^2k_n}{\delta_{\lambda_n}}\right)^{(4-q)/2}.
\]
Since $\beta_n/k_n$ is bounded, \eqref{eq:q-above-three-sharp-balance} becomes
\[
 1=\frac{s_*\eta_n}{b^2k_n}
   +\left(\frac{b^2k_n}{\delta_{\lambda_n}}\right)^{(4-q)/2}+o(1).
\]
Pass to a subsequence on which the first term tends to $t\in[0,1]$.
If $t>0$, then $\eta_n=o(\delta_{\lambda_n})$ gives
\[
 \frac{b^2k_n}{\delta_{\lambda_n}}
 =\frac{b^2k_n}{s_*\eta_n}\,\frac{s_*\eta_n}{\delta_{\lambda_n}}\to0.
\]
Thus $t=1$ and $b^2k_n\simeq s_*\eta_n$. If $t=0$, then
$(b^2k_n/\delta_{\lambda_n})^{(4-q)/2}\to1$, so $b^2k_n\simeq\delta_{\lambda_n}$.
Since $\eta_n/\delta_{\lambda_n}\to0$, these alternatives are disjoint.
In either case $H_n\simeq k_n^{-1/2}=b/\sqrt{b^2k_n}$.
\end{proof}

For $\lambda_n$ in a compact subset of $(0,\infty)$, it remains to
verify the first condition of Corollary~\ref{cor:choquard-decay}.

\begin{theorem}
\label{thm:fixed-coefficient-AB}
Fix $3<q<4$ and a compact $K\Subset(0,\infty)$. Suppose
$\lambda_n\in K$ and $p_n\to\pc$ with $p_n\le\pc$, and let $U_n$ be
centered radial positive regular solutions with
$H_n=U_n(0)\to\infty$. At the critical exponent assume
$U_n\in H^2$. Let $k_n,z_n$ be as in \eqref{eq:nonlocal-peak-normalization}.
Then there exist $c,C>0$ independent of $n$ such that
\begin{equation}\label{eq:fixed-coefficient-AB}
 z_n(r)\le\frac C{1+r}e^{-ck_nr}\qquad(r\ge0).
\end{equation}
In particular $z_n\to W=B_{b^2}$ strongly in $D^{1,2}$
and in $L^s$ for every $s>3$.
\end{theorem}
\begin{proof}
Use $\beta_n$ from \eqref{eq:nonlocal-peak-normalization}.
By Corollary~\ref{cor:unconditional-local-bubble}, $z_n\to W$ in
$C^1_{\rm loc}$. Since $a_{p_n}\to1/2$, we may assume that
$\tfrac12\le a_{p_n}\le a_0<1$ and $2-a_{p_n}(q-2)\ge 2-a_0(q-2)>0$.
By Lemma \ref{lem:universal-original-tail}, after increasing a common
constant,
\[
 U_n(r)\le Cr^{-a_{p_n}}\ (r>0),\qquad
 V_n(r):=(I_\alpha*U_n^{p_n})(r)\le Cr^{\alpha-a_{p_n}p_n}\ (r>0),
\]
the second estimate following by comparison of the convolution with that of
$|y|^{-a_{p_n}p_n}$ and the rescaling $y=r\zeta$, the exponent lying in a
compact subinterval of $(\alpha,3)$. Hence, with $Y_n(r)=r^{a_{p_n}}U_n(r)$,
\begin{equation}\label{eq:fixed-AB-coefficient-control}
 r^2V_n(r)U_n(r)^{p_n-2}\le C Y_n(r)^{p_n-2},\quad
 \lambda_n r^2U_n(r)^{q-2}
       =\lambda_n r^{2-a_{p_n}(q-2)}Y_n(r)^{q-2}.
\end{equation}
If $Y_n'(r)=0$, then $rU_n'(r)=-a_{p_n}U_n(r)$; evaluating
\eqref{eq:radial-yukawa-inner-control} at that radius and dividing by
$rU_n(r)^2$ gives
\begin{equation}\label{eq:Fowler-turning-lower-bound}
 \frac{r^2V_nU_n^{p_n-2}}{p_n}
       +\frac{\lambda_n r^2U_n^{q-2}}q
 \ge\frac{a_{p_n}(1-a_{p_n})}2+\frac{r^2}2-e^{2r}r^2.
\end{equation}
Since $a_{p_n}\to1/2$, the right side is at least $c>0$ for
$0<r\le r_0$ and $r_0$ small. Since $\lambda_n\in K$ and $2-a_0(q-2)>0$,
combining \eqref{eq:fixed-AB-coefficient-control} and
\eqref{eq:Fowler-turning-lower-bound} at a stationary point
with $Y_n(r)\le\delta<1$ gives
\[
 c\le C\bigl(\delta^{p_n-2}+r_0^{2-a_0(q-2)}\delta^{q-2}\bigr)<c
\]
for $\delta,r_0$ sufficiently small, a contradiction.
For large fixed $R$ and then large $n$, local $C^1$ convergence gives
$Y_n(Rk_n)=R^{a_{p_n}}z_n(R)<\delta$ and
$a_{p_n}z_n(R)+Rz_n'(R)<0$, hence $Y_n'(Rk_n)<0$.
At a first subsequent zero $r\le r_0$ of $Y_n'$ we would have
$\delta<Y_n(r)\le Y_n(Rk_n)<\delta$, a contradiction.
Thus $Y_n'<0$ on $[Rk_n,r_0]$. Since
$\sup_{Rk_n\le r\le r_0}Y_n(r)=Y_n(Rk_n)\to R^{1/2}W(R)$ for fixed $R$
and $R^{1/2}W(R)\to0$ as $R\to\infty$, we get
\[
 \lim_{R\to\infty}\limsup_{n\to\infty}
       \sup_{Rk_n\le r\le r_0}Y_n(r)=0,
 \qquad U_n(r_0)\longrightarrow0.
\]
For $r\ge r_0$, monotonicity up to the fixed radius in
Lemma \ref{lem:universal-original-tail} followed by the mechanical
exponential estimate starting at that radius gives
$\sup_{r\ge r_0}Y_n(r)\le C_{r_0}U_n(r_0)\to0$.
Since $r^{a_{p_n}}z_n(r)=Y_n(k_nr)$, combining the two intervals gives
\begin{equation}\label{eq:fixed-coefficient-no-neck}
 \lim_{R\to\infty}\limsup_{n\to\infty}
            \sup_{r\ge R}r^{a_{p_n}}z_n(r)=0.
\end{equation}
Since $(\lambda_n)$ is bounded, Corollary~\ref{cor:choquard-decay}
gives $z_n(r)\le C/(1+r)$ uniformly in $n$.
Lemma~\ref{lem:nonlocal-screening-from-bound} then gives
\eqref{eq:fixed-coefficient-AB}, and Corollary~\ref{cor:nonlocal-conditional-compactness}
yields the strong convergence.
\end{proof}

\section{Concentration scales and exterior profiles}\label{sec:profiles}
Let $2<q<4$, $\lambda_n\to\infty$ and $3\le p_n\le\pc$.
Consider positive solutions $U_n$ distinct from $G_{\lambda_n,p_n}$
up to translation. By
Lemma~\ref{lem:fixed-gap-uniqueness},
Proposition~\ref{prop:all-bounded-peaks-small} and
Corollary~\ref{cor:unconditional-local-bubble}, after centering we have
\[
 p_n\to\pc,\qquad k_n\to0,\qquad z_n\to W
 \quad\text{in }C^1_{\mathrm{loc}}(\R^3).
\]
To evaluate the integrals in \eqref{eq:nonlocal-normalized-balance},
we match the inner and exterior profiles. Since $B(r)\simeq b/r$,
\[
 \int_1^R r^2B(r)^q\dd r\sim\int_1^R r^{2-q}\dd r\sim
 \begin{cases}
  1,&3<q<4,\\
  \log R,&q=3,\\
  R^{3-q},&2<q<3
 \end{cases}
 \qquad(R\to\infty).
\]

\subsection{Exclusion of a second concentration scale}
\label{subsec:no-neck}

We treat the exterior estimates for $3\le q<4$ simultaneously
at $p=\pc$ and as $p\to\pc$ from below. At $p=\pc$ the mass identity is
\begin{equation}\label{eq:critical-mixed-mass-balance}
 \norm U_2^2=c_q\lambda\norm U_q^q,
 \qquad c_q=\frac{6-q}{2q}>0.
\end{equation}
For $p\le\pc$ the inequality $\norm U_2^2\ge c_q\lambda\norm U_q^q$
still holds. For $q\ge3$ this excludes a $1/r$ singularity in the
exterior limit whenever its local coefficient has a positive limit.
In fact, the Nehari and critical Poho\v zaev identities read
\[
 \norm{\nabla U}_2^2+\norm U_2^2 =D_{\pc}(U)+\lambda\norm U_q^q, \qquad \tfrac12\norm{\nabla
 U}_2^2+\tfrac32\norm U_2^2 =\tfrac12D_{\pc}(U)+\tfrac3q\lambda\norm U_q^q .
\]
Subtracting half the first identity from the second gives
\eqref{eq:critical-mixed-mass-balance}.

The following lemma uses the mass bound to exclude a singularity in the
limiting local equation.

\begin{lemma}
\label{lem:critical-exterior-removability}
Let $3\le q<4$ and $t>0$. Suppose a positive radial decreasing
function $v$ solves
\[
 -\Delta v+v=t v^{q-1}\quad\hbox{in }\R^3\setminus\{0\},
\]
has exponential decay at infinity, satisfies $v(r)\le C/r$
near zero, and belongs to $L^q$. Then $v$ extends to a
bounded $H^2$ solution on $\R^3$. In particular
$r^{1/2}v(r)$ cannot be nonincreasing on an interval
$(0,\rho)$.
\end{lemma}
\begin{proof}
Set $F(r)=-r^2v'(r)\ge0$. Since $v(r)\le C/r$ near zero,
\[
 F'(r)=r^2(tv^{q-1}-v),\qquad |F'(r)|\le C(r^{3-q}+r)
              \quad(0<r<1).
\]
Since $q<4$, $F'$ is integrable at zero and $F(0+)$ exists.
Substituting $s=rt$ and applying the dominated convergence theorem, we obtain
\[
 rv(r)=rv(1)+r\int_r^1\frac{F(s)}{s^2}\dd s
 =rv(1)+\int_1^{1/r}\frac{F(rt)}{t^2}\dd t\longrightarrow F(0+).
\]
If $F(0+)>0$, then $rv(r)\ge F(0+)/2$ for $0<r<\delta$.
Since $q\ge3$ and $v\in L^q$, we get
$\infty=(F(0+)/2)^q\int_0^\delta r^{2-q}\dd r\le\int_0^\delta r^2v^q\dd r<\infty$,
a contradiction. Thus $F(0+)=0$. For $\varphi\in C_c^\infty(\R^3)$,
Green's identity on $\R^3\setminus B_\varepsilon$ gives
\[
 \left|\int_{|x|>\varepsilon}
   \big(v(-\Delta\varphi+\varphi)-t v^{q-1}\varphi\big)\right|
 \le C_\varphi\big(F(\varepsilon)+\varepsilon^2v(\varepsilon)\big)\to0 .
\]
The equation therefore holds across zero. Since $4(q-1)/3\le q$,
local $L^q$ integrability and exponential decay give
\[
 v,v^{q-1}\in L^{4/3}\quad\Longrightarrow\quad
 v\in W^{2,4/3}\hookrightarrow L^{12}.
\]
Since $q\le2(q-1)<12$, interpolation gives $v^{q-1}\in L^2$,
hence $v\in H^2\hookrightarrow L^\infty$. If $\sqrt r\,v(r)$ were
nonincreasing on $(0,\rho)$, then for $0<r<s<\rho$ we would have
$0<\sqrt s\,v(s)\le\sqrt r\,v(r)\to0$ as $r\downarrow0$, a contradiction.
\end{proof}

We next exclude a second turning point of the rescaled profile.

\begin{proposition}\label{prop:critical-no-neck}
Fix $3\le q<4$. Let $\lambda_n\to\infty$, $p_n\le\pc$, $p_n\to\pc$
and let $U_n$ be centered, radially decreasing positive solutions
with $U_n(0)\to\infty$. With the normalization
\eqref{eq:nonlocal-peak-normalization}, we have
\begin{equation}\label{eq:critical-no-neck}
 \lim_{R\to\infty}\limsup_{n\to\infty}
     \sup_{r\ge R}r^{a_{p_n}}z_n(r)=0 .
\end{equation}
Moreover, there exist $R_n\to\infty$ with $R_nk_n\to0$ such that
$\frac{\dd}{\dd r}(r^{a_{p_n}}U_n(r))<0$ for $r\ge R_nk_n$ and all large $n$.
\end{proposition}
\begin{proof}
Put $H_n=U_n(0)$, $Y_n(r)=r^{a_{p_n}}U_n(r)$ and
$V_n=I_\alpha*U_n^{p_n}$.
Corollaries~\ref{cor:peak-normalized-local-compactness} and
\ref{cor:unconditional-local-bubble} give $\beta_n\to0$ and
$z_n\to W=B_{b^2}$ in $C^1_{\rm loc}$. As $a_{p_n}\to1/2$, a diagonal
choice gives $R_n\to\infty$, $R_nk_n\to0$ and
\[
 \sup_{1\le r\le R_n}|r^{a_{p_n}}z_n(r)-r^{1/2}W(r)|\to0,\qquad
 a_{p_n}z_n(R_n)+R_nz_n'(R_n)<0 .
\]
In fact, $\tfrac12 W(R)+RW'(R)<0$ for each fixed $R>b^2$.
Hence $Y_n(R_nk_n)=R_n^{a_{p_n}}z_n(R_n)\to0$ and $Y_n'(R_nk_n)<0$.
Suppose along a subsequence that $\rho_n>R_nk_n$ is the first
subsequent zero of $Y_n'$. Then $Y_n(\rho_n)\to0$ and
$\rho_nU_n'(\rho_n)/U_n(\rho_n)=-a_{p_n}\to-1/2$.
The uniform mechanical estimate gives
$-U_n'\ge cU_n$ beyond a fixed radius; hence
$Y_n'<0$ beyond a larger fixed radius $R_1$.
Thus $\rho_n\le R_1$.
By Lemma \ref{lem:universal-original-tail} and convolution of
the power bound, uniformly for large $n$,
\begin{equation}\label{eq:critical-homogeneous-potential}
 U_n(r)\le Cr^{-a_{p_n}},\qquad V_n(r)\le Cr^{\alpha-a_{p_n}p_n}.
\end{equation}
In fact, $a_{p_n}p_n\to(3+\alpha)/2\in(\alpha,3)$, and
$2+\alpha=2a_{p_n}(p_n-1)$. In particular, for every $s>0$,
\begin{equation}\label{eq:annular-potential-control}
 s^2U_n(s)^{p_n-2}V_n(sx)
 \le C|x|^{\alpha-a_{p_n}p_n}Y_n(s)^{p_n-2}\qquad(x\ne0).
\end{equation}

\emph{Case 1: $\rho_n\to0$.}
By \eqref{eq:annular-potential-control} at $s=\rho_n$ and $|x|=1$,
$\rho_n^2V_n(\rho_n)U_n(\rho_n)^{p_n-2}=o(1)$.
At this stationary point \eqref{eq:radial-yukawa-inner-control}
gives \eqref{eq:Fowler-turning-lower-bound} for each $n$, independently
of the size of $\lambda_n$. Since $a_{p_n}\to1/2$, we obtain
\[
 T_n:=\lambda_n\rho_n^2U_n(\rho_n)^{q-2}\ge q/8+o(1).
\]
The first-eigenfunction estimate also gives
$T_n\le\pi^2+\rho_n^2$. Normalize
$v_n(r)=U_n(\rho_nr)/U_n(\rho_n)$.
Inner Yukawa comparison bounds $v_n(r)$ by $e^{\rho_n}/r$
for $r\le1$; monotonicity bounds it by one for $r\ge1$.
The coefficient of $v_n^{p_n-1}$ is
$\rho_n^2U_n(\rho_n)^{p_n-2}V_n(\rho_n x)$.
It tends uniformly to zero on compact annuli by
\eqref{eq:annular-potential-control}. Local elliptic estimates give
a subsequential $C^1$ limit there, positive by the strong maximum
principle and nonincreasing, with
\[
 -\Delta v=T v^{q-1}\quad(r>0),\qquad
 T>0,\quad v(1)=1,\quad v'(1)=-1/2.
\]
Since $-v'(1)=1/2$ and $-r^2v'(r)$ is increasing, integration gives
$rv(r)\ge1/2$ for $r\ge1$. Integrating the flux equation over
$[r/2,r]$ gives $-v'(r)\ge crv(r)^{q-1}$, hence $v(r)\le Cr^{-2/(q-2)}$.
Since $q<4$, we get $0<1/2\le rv(r)\le Cr^{1-2/(q-2)}\to0$, a contradiction.

\emph{Case 2: $\rho_n\to\rho_0>0$.}
Put $A_n=U_n(\rho_n)\to0$ and $v_n=U_n/A_n$ in the
original spatial variables. Inner comparison, monotonicity,
and the uniform exterior exponential estimate give
\[
 v_n(r)\le C/r\quad(0<r\le R_1),\qquad
 v_n(r)\le Ce^{-cr}\quad(r\ge R_1),\qquad
 \norm{v_n}_2\le C.
\]
Also $t_n=\lambda_n A_n^{q-2}$ is bounded by the effective
potential estimate at $\rho_n$. On compact annuli the
nonlocal coefficient $A_n^{p_n-2}V_n$ tends uniformly to zero.
Extract a positive limit satisfying
\[
 -\Delta v+v=t v^{q-1},\qquad
 v(\rho_0)=1,\quad v'(\rho_0)=-1/(2\rho_0).
\]
If $t=0$, the radial equation and decay give $v=Ce^{-r}/r$, so
$-1/2=\rho_0v'(\rho_0)/v(\rho_0)=-1-\rho_0<-1$, a contradiction.
Hence $t>0$.
Divide the mass identity by $A_n^2$ to get
\[
 \norm{v_n}_2^2=\frac{\pc-p_n}{2p_n A_n^2}D_{p_n}(U_n)
        +c_qt_n\norm{v_n}_q^q\ge c_qt_n\norm{v_n}_q^q .
\]
Fatou's lemma gives $v\in L^q$. By Lemma
\ref{lem:critical-exterior-removability}, $v$ is bounded at zero.
Since $r^{a_{p_n}}v_n$ decreases on $(R_nk_n,\rho_n)$, passing to
the limit gives $0<\sqrt{\rho_0}=\sqrt{\rho_0}\,v(\rho_0)\le\sqrt r\,v(r)\to0$
as $r\downarrow0$, a contradiction.

Thus no such first zero exists. For $r\ge R_n$,
$r^{a_{p_n}}z_n(r)\le R_n^{a_{p_n}}z_n(R_n)\to0$. On $[R,R_n]$ the
diagonal choice and $\sup_{r\ge R}r^{1/2}W(r)\to0$ give
\eqref{eq:critical-no-neck} in the stated order of limits.
\end{proof}

In the next proposition we use Hardy's inequality to
convert the pointwise decay into a bound on the local quadratic form.

\begin{proposition}
\label{prop:critical-local-form-small}
Let $3\le q<4$ and let $(U_n)$ be as in Proposition \ref{prop:critical-no-neck}. Then
\begin{equation}\label{eq:critical-local-weight-small}
 \epsilon_n:=\sup_{r>0}\frac{r^2}{1+r^2}
                 \lambda_n U_n(r)^{q-2}\longrightarrow0.
\end{equation}
Consequently, for all $h\in H^1$,
\begin{equation}\label{eq:critical-local-form-small}
 \lambda_n\int U_n^{q-2}h^2\le4\epsilon_n\norm h_{H^1}^2.
\end{equation}
\end{proposition}
\begin{proof}
Assume the contrary: there are $r_n>0$ and $\delta>0$ with
\begin{equation}\label{eq:local-weight-lower}
 \delta \le\frac{r_n^2}{1+r_n^2}\lambda_nU_n(r_n)^{q-2} \le\lambda_nr_n^2U_n(r_n)^{q-2}
 =\beta_ns_n^2z_n(s_n)^{q-2}\le\beta_ns_n^2, \quad s_n:=r_n/k_n,
\end{equation}
since $U_n(r)=k_n^{-a_{p_n}}z_n(r/k_n)$ and
$\beta_n=\lambda_n k_n^{2-a_{p_n}(q-2)}$.

\emph{Case 1: $r_n\to\infty$.}
The effective potential bound at the fixed radius $R_1$ gives
$\lambda_nU_n(R_1)^{q-2}\le C$, and the uniform exponential decay
beyond $R_1$ gives $U_n(r)\le CU_n(R_1)e^{-c(r-R_1)}$ for $r\ge R_1$.
By \eqref{eq:local-weight-lower}, we get
\[
 0<\delta\le\frac{r_n^2}{1+r_n^2}\lambda_nU_n(r_n)^{q-2}
 \le C\lambda_nU_n(R_1)^{q-2}e^{-c(q-2)(r_n-R_1)}
 \le Ce^{-c(q-2)(r_n-R_1)}\to0,
\]
a contradiction.

\emph{Case 2: $r_n\to0$ with $s_n$ bounded.}
Since $\beta_n\to0$ by Corollary~\ref{cor:peak-normalized-local-compactness}
and $s_n$ is bounded, \eqref{eq:local-weight-lower} gives
$0<\delta\le\beta_n s_n^2\to0$, a contradiction.

\emph{Case 3: $r_n\to0$ with $s_n\to\infty$.}
By \eqref{eq:critical-no-neck},
$Y_n(r_n)=s_n^{a_{p_n}}z_n(s_n)\to0$.
Let $A_n=U_n(r_n)$, $v_n(x)=U_n(r_nx)/A_n$ and
$T_n=\lambda_n r_n^2 A_n^{q-2}$. The first-eigenfunction
estimate and \eqref{eq:local-weight-lower} give
$\delta\le T_n\le\pi^2+r_n^2$. The exact rescaled equation is
\[
 -\Delta v_n+r_n^2v_n
   =r_n^2 A_n^{p_n-2} V_n(r_nx)v_n^{p_n-1}+T_nv_n^{q-1}.
\]
By \eqref{eq:annular-potential-control} the nonlocal coefficient
tends uniformly to zero on each compact annulus. The inner bound
\eqref{eq:radial-yukawa-inner-control} gives $v_n(r)\le e^{r_n}/r$
for $r\le1$, and $v_n\le1$ for $r\ge1$. Local elliptic estimates
therefore give, after extraction, a positive nonincreasing limit
with $v(1)=1$ and $-\Delta v=Tv^{q-1}$ on $\R^3\setminus\{0\}$,
where $T\ge\delta$.
Set $F(r)=-r^2v'(r)$. Since $F\ge0$ and
$F'(r)=Tr^2v(r)^{q-1}>0$, for $r\ge2$ we have
\[
 v(r)\ge\int_r^\infty\frac{F(2)}{s^2}\dd s=\frac{F(2)}r.
\]
Also $F(r)\ge T\int_{r/2}^r s^2v(s)^{q-1}\dd s\ge cr^3v(r)^{q-1}$. Hence
\[
 v(r)^{2-q}-v(2)^{2-q}
 =(q-2)\int_2^r\frac{F(s)}{s^2v(s)^{q-1}}\dd s
 \ge c(q-2)(r^2-4)/2 .
\]
Since $q<4$, we get
$0<F(2)\le rv(r)\le Cr^{1-2/(q-2)}\to0$, a contradiction.

\emph{Case 4: $r_n\to r_*>0$.}
Put $A_n=U_n(r_n)\to0$. Then \eqref{eq:local-weight-lower} and the
effective potential estimate at $r_n$ give
\[
 \frac{\delta}{r_n^2}\le t_n:=\lambda_nA_n^{q-2}\le C
 \qquad(n\ \text{large}),
\]
so $t_n$ stays in a compact subinterval of $(0,\infty)$. For
$v_n=U_n/A_n$ the equation reads
\[
 -\Delta v_n+v_n=A_n^{p_n-2}V_nv_n^{p_n-1}+t_nv_n^{q-1},
\]
and $A_n^{p_n-2}V_n\to0$ on compact annuli. As in Case 2 of
Proposition \ref{prop:critical-no-neck} we have
\[
 v_n(r)\le\frac Cr\ (0<r\le R_1),\qquad
 v_n(r)\le Ce^{-cr}\ (r\ge R_1),\qquad
 \norm{v_n}_2\le C,
\]
so a subsequence converges on compact annuli to a positive solution of
$-\Delta v+v=tv^{q-1}$ in $\R^3\setminus\{0\}$ with $v(r_*)=1$ and
$t\in(0,\infty)$.
The mass identity divided by $A_n^2$ gives
$\norm{v_n}_2^2\ge c_qt_n\norm{v_n}_q^q$, hence
$\norm{v_n}_q^q\le C$ and $v\in L^q$. Lemma
\ref{lem:critical-exterior-removability} then extends $v$ to a bounded
$H^2$ solution across the origin. By Proposition~\ref{prop:critical-no-neck},
$Y_n'<0$ on $(R_nk_n,\infty)$, so $r^{a_{p_n}}v_n$ decreases on
$(R_nk_n,r_n)$. Passing to the limit, we get
$0<\sqrt{r_*}=\sqrt{r_*}\,v(r_*)\le\sqrt r\,v(r)\to0$
as $r\downarrow0$, a contradiction.

This proves \eqref{eq:critical-local-weight-small}. Since
$\lambda_nU_n^{q-2}\le\epsilon_n(1+r^{-2})$, Hardy's inequality gives
\[
 \lambda_n\int U_n^{q-2}h^2
 \le\epsilon_n\int (1+r^{-2})h^2
 \le\epsilon_n\norm h_2^2+4\epsilon_n\norm{\nabla h}_2^2
 \le4\epsilon_n\norm h_{H^1}^2 .
\]
\end{proof}

\subsubsection{Approximation by a single projected bubble}

We first fix the amplitude and scale of a radial function close to a
projected bubble. The following lemma is independent of $p$, $q$ and
$\lambda$. With $\ip uv_{H^1}=\int(\nabla u\cdot\nabla v+uv)$, put
\[
 Z_\tau=\tau\partial_\tau P_\tau,\qquad
 X_\tau=\{w\in H^1_{\rad}:
    \ip w{P_\tau}_{H^1}=\ip w{Z_\tau}_{H^1}=0\}.
\]

\begin{lemma}\label{lem:uniform-modulation}
There exist $\varepsilon,r,C>0$ such that, if $0<\tau<\varepsilon$,
$1/2\le c\le2$ and $U\in H^1_{\rad}$ satisfies
$\norm{U-cP_\tau}_{H^1}<\varepsilon$, then there is a unique pair
$(\widehat c,\widehat\tau)$ satisfying
\[
 U-\widehat cP_{\widehat\tau}\in X_{\widehat\tau},\qquad
 |\widehat c-c|+|\log(\widehat\tau/\tau)|<r.
\]
Moreover,
\[
 |\widehat c-c|+|\log(\widehat\tau/\tau)|
 +\norm{U-\widehat cP_{\widehat\tau}}_{H^1}
 \le C\norm{U-cP_\tau}_{H^1}.
\]
If a sequence admits two representations of the form
$U_n=c_nP_{\tau_n}+w_n$ with $c_n\to1$, $\tau_n\to0$,
$w_n\in X_{\tau_n}$ and $\norm{w_n}_{H^1}\to0$, they coincide for all
sufficiently large $n$.
\end{lemma}

\begin{proof}
Write $D_\tau=\tau\partial_\tau$. By \eqref{eq:critical-equation},
$|D_\tau^j f_\tau|\le C_j f_\tau$. For $0\le j\le3$, Sobolev duality
and Young's inequality give
\[
 \norm{D_\tau^jP_\tau}_{H^1}\lesssim\norm{f_\tau}_{6/5}\lesssim1,\qquad
 \norm{D_\tau^jP_\tau}_2\lesssim\norm{G_1}_2\norm{f_\tau}_1
 \lesssim\sqrt\tau .
\]
By \eqref{eq:projection-basic-bounds} with $j=0,1$ and invariance
of the Dirichlet norm under critical scaling,
$\sqrt\tau(P_\tau,Z_\tau)(\tau\,\cdot)\to(B,Z)$ in
$D^{1,2}\times D^{1,2}$, where $Z=\partial_\tau B_\tau|_{\tau=1}$.
Thus the $H^1$ Gram matrix $\mathcal G_\tau$ of $(P_\tau,Z_\tau)$
converges to the positive definite Dirichlet Gram matrix of $(B,Z)$.
For $x=(u,v)$ put $\sigma=\tau e^v$, $W=U-(c+u)P_\sigma$ and
\[
 F_U(x)=\bigl(\ip W{P_\sigma}_{H^1},\ip W{Z_\sigma}_{H^1}\bigr),
 \qquad A=D F_{cP_\tau}(0)=-\mathcal G_\tau\operatorname{diag}(1,c).
\]
With $d=\norm{U-cP_\tau}_{H^1}$ and $|x|=|u|+|v|\le1$, we have
\[
 \norm{A^{-1}}\le C,\qquad |F_U(0)|\le Cd,\qquad
 \norm{D F_U(x)-A}\le C(d+|x|).
\]
Choose $r<1/4$ and then $\varepsilon$ so that
$x\mapsto x-A^{-1}F_U(x)$ has Lipschitz constant at most $1/2$
on $|x|\le r$ and $|A^{-1}F_U(0)|<r/2$.
Its unique fixed point satisfies $|x|\le2|A^{-1}F_U(0)|\le Cd$.
Taking $\widehat c=c+u$, $\widehat\tau=\tau e^v$ and integrating
the bound on $Z_\sigma$ gives the stated estimate.

Finally, suppose $U_n=c_{i,n}P_{\tau_{i,n}}+w_{i,n}$, $i=1,2$,
are two such representations. Since $\norm{\nabla(P_\tau-B_\tau)}_2\to0$
by the projection estimate, rescaling by $\tau_{1,n}$ gives
\[
 \norm{\nabla(B-B_{\tau_{2,n}/\tau_{1,n}})}_2\longrightarrow0.
\]
By the parameter convergence in the proof of Proposition
\ref{prop:HLS-gap}, $\tau_{2,n}/\tau_{1,n}\to1$.
Both pairs therefore lie in the uniqueness neighborhood of
$(c_{1,n},\tau_{1,n})$ for large $n$.
\end{proof}

We now use the critical deficit to estimate the distance from a
solution to the family of projected bubbles.

\begin{lemma}
\label{lem:critical-stability-bridge}
Suppose $k_n\to0$ and the $z_n$ are centered radial $H^1$ functions with
$0<z_n\le1$ and $z_n\to W=B_{b^2}$ locally, and
\[
 -\Delta z_n+k_n^2z_n=f_n+g_n,\quad
 f_n=(I_\alpha*z_n^{\pc})z_n^{\pc-1},\quad g_n\ge0.
\]
Assume $f_n\to f_*=-\Delta W$ in $L^1$, $\norm{g_n}_1\to0$ and
$k_n^2\norm{z_n}_2^2\to0$. Then $z_n\to W$ strongly in $D^{1,2}$ and
\begin{equation}\label{eq:critical-PDE-deficit}
 \begin{aligned}
 0\le\operatorname{dist}_{D^{1,2}}(z_n,\mathcal M)^2
 &\lesssim \operatorname{Def}_\alpha(z_n)\\
 &\lesssim \norm{f_n-f_*}_1+\int f_*|z_n-W|
               +\norm{g_n}_1+k_n^2\norm{z_n}_2^2=o(1).
 \end{aligned}
\end{equation}
Put
$U_n(x)=k_n^{-1/2}z_n(x/k_n)$. There are centered parameters
$t_n\to1$, $\tau_n/k_n\to b^2$ such that
\begin{equation}\label{eq:critical-massive-stability}
 \norm{U_n-t_nP_{\tau_n}}_{H^1}^2
 \le C\{\operatorname{Def}_\alpha(U_n)+\norm{U_n}_2^2+k_n\}.
\end{equation}
For the second derivative of $D_{\pc}$ we have
\begin{equation}\label{eq:stability-nonlocal-Hessian}
 \norm{D_{\pc}''(U_n)-D_{\pc}''(t_nP_{\tau_n})}
       _{\mathcal L(D^{1,2},(D^{1,2})')}
 \le C\{\operatorname{Def}_\alpha(U_n)^{1/2}+\sqrt{k_n}\}.
\end{equation}
The parameters in \eqref{eq:critical-massive-stability} may also
be chosen to satisfy
\begin{equation}\label{eq:modulation-orthogonality-p1}
 U_n-t_nP_{\tau_n}\in X_{\tau_n},
\end{equation}
with the same order of error. For those adjusted parameters the right
side of \eqref{eq:stability-nonlocal-Hessian} additionally contains
$C\norm{U_n}_2$.
\end{lemma}
\begin{proof}
Since $f_*=-\Delta W=(I_\alpha*W^{\pc})W^{\pc-1}$, set
\[
 e_n=\norm{f_n-f_*}_1+\int f_*|z_n-W|+\norm{g_n}_1+k_n^2\norm{z_n}_2^2 .
\]
Since $0\le f_*|z_n-W|\le 2f_*\in L^1$ and $z_n\to W$ locally,
the dominated convergence theorem gives $\int f_*|z_n-W|\to0$, hence $e_n\to0$.
Since $D_{\pc}(z_n)=\int f_nz_n$ and $0<z_n\le1$, we have
\[
 |D_{\pc}(z_n)-D_*| =\Bigl|\int(f_n-f_*)z_n+\int f_*(z_n-W)\Bigr| \le\norm{f_n-f_*}_1+\int f_*|z_n-W|.
\]
Testing the equation with $z_n$ gives
\[
 \norm{\nabla z_n}_2^2=D_{\pc}(z_n)+\int g_nz_n-k_n^2\norm{z_n}_2^2 .
\]
Consequently,
\begin{align*}
 \big|\norm{\nabla z_n}_2^2-D_*\big|+|D_{\pc}(z_n)-D_*|
 &\le 2\norm{f_n-f_*}_1+2\int f_*|z_n-W|\\
 &\quad+\norm{g_n}_1+k_n^2\norm{z_n}_2^2\le Ce_n .
\end{align*}
Since $\mathsf S_\alpha D_*^{1/\pc}=D_*$ and $x\mapsto x^{1/\pc}$
has bounded derivative near $D_*>0$,
\begin{align*}
 \operatorname{Def}_\alpha(z_n)
 &=\bigl(\norm{\nabla z_n}_2^2-D_*\bigr)
   -\mathsf S_\alpha\bigl(D_{\pc}(z_n)^{1/\pc}-D_*^{1/\pc}\bigr)\\
 &\le C\bigl(\big|\norm{\nabla z_n}_2^2-D_*\big|+|D_{\pc}(z_n)-D_*|\bigr)
 \le Ce_n .
\end{align*}
Nonnegativity is \eqref{eq:SHLS-rigidity}, and the distance bound
$\operatorname{dist}_{D^{1,2}}(z_n,\mathcal M)^2\le c_{\rm BE}^{-1}
\operatorname{Def}_\alpha(z_n)\le Ce_n$ follows from it; this is
\eqref{eq:critical-PDE-deficit}.

Since $(z_n)$ is bounded in $D^{1,2}$ and $z_n\to W$ locally,
every weakly convergent subsequence has limit $W$. Thus $z_n\rightharpoonup W$ in $D^{1,2}$ and
\[
 \norm{\nabla(z_n-W)}_2^2
 =\norm{\nabla z_n}_2^2-2\int\nabla z_n\cdot\nabla W+\norm{\nabla W}_2^2
 \longrightarrow D_*-2D_*+D_*=0 .
\]
Apply the nearest-point argument in the proof of Proposition
\ref{prop:HLS-gap} at $W=B_{b^2}$, using invariance of the
Dirichlet norm under the critical dilation. If the nearest bubble has
center $x_n$, then every rotation of $x_n$ is also a center since $z_n$
is radial. By uniqueness, $x_n=0$. Thus for some $t_n\to1$ and $\ell_n\to b^2$,
\[
 \norm{\nabla(z_n-t_nB_{\ell_n})}_2^2
 =\operatorname{dist}_{D^{1,2}}(z_n,\mathcal M)^2
 \le c_{\rm BE}^{-1}\operatorname{Def}_\alpha(z_n).
\]
Critical scaling preserves both quantities: with $U_n(x)=k_n^{-1/2}z_n(x/k_n)$
and $\tau_n=k_n\ell_n$ one has $k_n^{-1/2}B_{\ell_n}(x/k_n)=B_{\tau_n}(x)$ and
hence
\[
 \operatorname{Def}_\alpha(U_n)=\operatorname{Def}_\alpha(z_n),\qquad
 \norm{\nabla(U_n-t_nB_{\tau_n})}_2^2
 =\norm{\nabla(z_n-t_nB_{\ell_n})}_2^2,
\]
while $\norm{U_n}_2^2=k_n^2\norm{z_n}_2^2\to0$ by hypothesis.
The bounds $\norm{\nabla(B_\tau-P_\tau)}_2^2+\norm{P_\tau}_2^2\le C\tau$
proved at \eqref{eq:projection-basic-bounds} and $\tau_n\le Ck_n$ give
\[
 \norm{\nabla(U_n-t_nP_{\tau_n})}_2^2\le C\operatorname{Def}_\alpha(U_n)+C\tau_n,
 \qquad
 \norm{U_n-t_nP_{\tau_n}}_2^2\le2\norm{U_n}_2^2+Ck_n ,
\]
and adding the two gives \eqref{eq:critical-massive-stability}.
Applying Lemma \ref{lem:uniform-modulation} at $(t_n,\tau_n)$
gives the orthogonality conditions \eqref{eq:modulation-orthogonality-p1}
after a change in amplitude and logarithmic scale of size at most
\[
 C\norm{U_n-t_nP_{\tau_n}}_{H^1}
 \lesssim \operatorname{Def}_\alpha(U_n)^{1/2}+\sqrt{k_n}+\norm{U_n}_2 .
\]
The adjusted parameters still satisfy $t_n\to1$, $\tau_n/k_n\to b^2$
and \eqref{eq:critical-massive-stability}.

Write $\mathcal B_u=D_{\pc}''(u)/(2\pc)$. For a positive profile $u$ the nonlocal part of the linearized quadratic form
is $\mathcal B_u[h,l]=(\pc-1)\int(I_\alpha*u^{\pc})u^{\pc-2}hl
+\pc\int(I_\alpha*(u^{\pc-1}h))u^{\pc-1}l$, hence
\[
\begin{aligned}
 (\mathcal B_u-\mathcal B_v)[h,l]
 ={}&(\pc-1)\int\bigl[(I_\alpha*u^{\pc})u^{\pc-2}
                    -(I_\alpha*v^{\pc})v^{\pc-2}\bigr]hl\\
   &+\pc\int\bigl[(I_\alpha*(u^{\pc-1}h))u^{\pc-1}
                 -(I_\alpha*(v^{\pc-1}h))v^{\pc-1}\bigr]l .
\end{aligned}
\]
Inserting the intermediate profiles,
\[
 (I_\alpha*u^{\pc})u^{\pc-2}-(I_\alpha*v^{\pc})v^{\pc-2}
 =(I_\alpha*(u^{\pc}-v^{\pc}))u^{\pc-2}
 +(I_\alpha*v^{\pc})\bigl(u^{\pc-2}-v^{\pc-2}\bigr),
\]
\[
\begin{aligned}
 (I_\alpha*(u^{\pc-1}h))u^{\pc-1}-(I_\alpha*(v^{\pc-1}h))v^{\pc-1}
 &=(I_\alpha*((u^{\pc-1}-v^{\pc-1})h))u^{\pc-1}\\
 &\quad+(I_\alpha*(v^{\pc-1}h))\bigl(u^{\pc-1}-v^{\pc-1}\bigr),
 \end{aligned}
\]
and using $|a^r-b^r|\le C_r(a+b)^{r-1}|a-b|$ for $r\ge1$, $a,b\ge0$,
we estimate each factor in the bilinear HLS inequality in
$L^{6/(3+\alpha)}$. The powers in each factor, counting
$h,l$ and $u-v$ with exponent one, add up to $\pc=3+\alpha$.
H\"older's inequality and $D^{1,2}\hookrightarrow L^6$ give, on
bounded subsets of $D^{1,2}$,
\[
 |(\mathcal B_u-\mathcal B_v)[h,l]|\le C\norm{\nabla(u-v)}_2
 \norm{\nabla h}_2\norm{\nabla l}_2 .
\]
Applying this first with $(u,v)=(U_n,t_nB_{\tau_n})$ and then with
$(t_nB_{\tau_n},t_nP_{\tau_n})$ gives
\[
 \norm{\mathcal B_{U_n}-\mathcal B_{t_nP_{\tau_n}}}
 \le C\norm{\nabla(U_n-t_nB_{\tau_n})}_2
  +Ct_n\norm{\nabla(B_{\tau_n}-P_{\tau_n})}_2 ,
\]
and multiplying by $2\pc$ gives \eqref{eq:stability-nonlocal-Hessian} in view of
\[
 \norm{\nabla(U_n-t_nB_{\tau_n})}_2\le C\operatorname{Def}_\alpha(U_n)^{1/2},\qquad
 \norm{\nabla(B_{\tau_n}-P_{\tau_n})}_2\le C\sqrt{k_n}.
\]
For the adjusted parameters use the modulation bound above,
which adds at most $C\norm{U_n}_2$ to the right-hand side.
\end{proof}

We now prove global convergence to a single bubble for $3\le q<4$.

\begin{theorem}\label{thm:critical-global-bubble}
Let $3\le q<4$ and let $(U_n)$ be as in Proposition
\ref{prop:critical-no-neck}. Then
\begin{equation}\label{eq:critical-global-AB}
 z_n(r)\le\frac C{1+r}e^{-ck_nr},\qquad
 z_n\to W=B_{b^2}\quad\text{in }D^{1,2}\cap L^s\quad(3<s<\infty).
\end{equation}
Moreover,
\begin{equation}\label{eq:common-outer-mass}
 k_n\norm{z_n}_2^2\to2\pi b^4,\qquad
 \frac{\eta_n+\beta_n}{k_n}\le C,\qquad
 \norm{U_n-P_{b^2k_n}}_{H^1}\to0 .
\end{equation}
If $p_n=\pc$ and $3<q<4$, then
\begin{equation}\label{eq:critical-scale-selection}
 \lambda_n k_n^{(4-q)/2}\longrightarrow\frac{4\pi b^{q-2}}{(6-q)d_q},
 \qquad b^2k_n/\delta_{\lambda_n}\to1 .
\end{equation}
\end{theorem}
\begin{proof}
Set
\[
 f_n=(I_\alpha*z_n^{p_n})z_n^{p_n-1},\qquad
 g_n=\beta_nz_n^{q-1},\qquad f_*=(I_\alpha*W^{\pc})W^{\pc-1}.
\]
The first condition of Corollary~\ref{cor:choquard-decay} is
\eqref{eq:critical-no-neck}. For $0<r\le1$,
\eqref{eq:radial-yukawa-inner-control} gives
$U_n(r)\le e U_n(1)/r$. Hence, by \eqref{eq:critical-local-weight-small},
\[
 \beta_n\int_0^{1/k_n}r z_n(r)^{q-2}\dd r
 =\lambda_n\int_0^1 r U_n(r)^{q-2}\dd r
 \le \frac{e^{q-2}}{4-q}\lambda_n U_n(1)^{q-2}
 \le\frac{2e^{q-2}}{4-q}\epsilon_n\longrightarrow0 .
\]
Thus both conditions in \eqref{eq:choquard-decay-conditions} hold,
and Corollary~\ref{cor:choquard-decay} gives $z_n(r)\le C/(1+r)$
and $\norm{g_n}_1\to0$.
In particular this argument uses only $q<4$ in the integral above
and covers $q=3$ without assuming $W\in L^3$.
Corollaries~\ref{cor:peak-normalized-local-compactness}
and~\ref{cor:unconditional-local-bubble} give local uniform convergence
of $f_n$ to $f_*$. Hence Corollary~\ref{cor:choquard-decay} gives $\norm{f_n-f_*}_1\to0$.
Taking $\max\{3,1+\alpha\}<p_0<\pc$ and $n$ large enough that $p_n\ge p_0$,
Lemma~\ref{lem:nonlocal-screening-from-bound} yields the exponential
bound in \eqref{eq:critical-global-AB}.

We have $z_n=G_{k_n}*(f_n+g_n)$ and $f_n+g_n\to f_*$ in $L^1$.
The Yukawa kernel estimate in the proof of
Proposition~\ref{prop:q-above-three-outer} uses only this convergence
and $k_n\to0$, so it applies also at $q=3$. By \eqref{eq:bubble-integrals},
\[
 k_n^{-1}z_n(\cdot/k_n)\to 4\pi b^2G_1\quad\text{in }L^2,\qquad
 k_n\norm{z_n}_2^2\to(4\pi b^2)^2\norm{G_1}_2^2=2\pi b^4 .
\]
Also,
\[
 \big|D_{p_n}(z_n)-D_*\big|
 \le\norm{f_n-f_*}_1+\int f_*|z_n-W|\longrightarrow0 .
\]
Here $0<z_n,W\le1$ and $z_n\to W$ locally. As $\int_{B_1}z_n^q$
is bounded away from zero, \eqref{eq:nonlocal-normalized-balance} gives
\[
 c(\eta_n+\beta_n)
 \le \frac{\eta_n}{2p_n}D_{p_n}(z_n)+c_q\beta_n\norm{z_n}_q^q
 = k_n^2\norm{z_n}_2^2=O(k_n).
\]
Testing the equation with $z_n$ gives
\[
 \norm{\nabla z_n}_2^2
 =\int(f_n+g_n)z_n-k_n^2\norm{z_n}_2^2
 \longrightarrow\int f_*W=\norm{\nabla W}_2^2 .
\]
Local convergence identifies the weak limit, so we have strong
convergence in $D^{1,2}$. For $s>3$, $(1+r)^{-s}$ is integrable
on $\R^3$, so the bound $z_n(r)\le C/(1+r)$ and the dominated
convergence theorem give $z_n\to W$ in $L^s$.
Since $a_{p_n}-1/2=\eta_n/(2(p_n-1))$ and $\eta_n=O(k_n)$, we have
$|(a_{p_n}-1/2)\log k_n|\lesssim k_n|\log k_n|\to0$ and
$k_n^{1/2-a_{p_n}}\to1$. Rescaling and \eqref{eq:projection-basic-bounds} give
\[
 \norm{\nabla(U_n-B_{b^2k_n})}_2
 =\norm{\nabla(k_n^{1/2-a_{p_n}}z_n-W)}_2\to0,\qquad
 \norm{\nabla(B_{b^2k_n}-P_{b^2k_n})}_2=O(\sqrt{k_n}).
\]
Also $\norm{U_n}_2^2=k_n^{3-2a_{p_n}}\norm{z_n}_2^2=O(k_n)$ and
$\norm{P_{b^2k_n}}_2^2=O(k_n)$, which proves \eqref{eq:common-outer-mass}.

When $p_n=\pc$, the source and mass estimates above also verify
the hypotheses of Lemma \ref{lem:critical-stability-bridge}, giving
\eqref{eq:critical-PDE-deficit} and \eqref{eq:critical-massive-stability}.
If in addition $q>3$, then $\int z_n^q\to\int W^q=b^{6-q}qd_q$.
Dividing \eqref{eq:nonlocal-normalized-balance} by $k_n$ gives
\[
 \lambda_n k_n^{(4-q)/2}
 =\frac{\beta_n}{k_n}
 =\frac{k_n\norm{z_n}_2^2}{c_q\norm{z_n}_q^q}
 \longrightarrow\frac{4\pi b^{q-2}}{(6-q)d_q}.
\]
By \eqref{eq:delta-classification},
\[
 \left(\frac{b^2k_n}{\delta_{\lambda_n}}\right)^{(4-q)/2}
 =\frac{(6-q)d_q}{4\pi b^{q-2}}\,\lambda_n k_n^{(4-q)/2}\to1 .
\]
Since $q<4$, $b^2k_n\simeq\delta_{\lambda_n}$.
\end{proof}

\subsection{The mass identity and the concentration scale}
\label{sec:small-q}
For $3\le q<4$, the coefficient of $\eta_n/\tau_n$ in the scale equation is
\begin{equation}\label{eq:sstar-p1}
 s_*=\frac{3\pi}{16\pc}.
\end{equation}

The next lemma establishes global control when $\lambda\to\infty$ and
$p\uparrow\pc$ simultaneously.

\begin{lemma}
\label{lem:joint-no-neck}
Let $3<q<4$, $\lambda_n\to\infty$, $p_n<\pc$, $p_n\to\pc$, and let $U_n$
be centered positive solutions with $U_n(0)\to\infty$.
With the normalization \eqref{eq:nonlocal-peak-normalization}, we have
\begin{gather}
 \lim_{R\to\infty}\limsup_n\sup_{r\ge R}r^{a_{p_n}}z_n(r)=0,
 \qquad
 \sup_{r>0}\frac{r^2}{1+r^2}\lambda_nU_n(r)^{q-2}\to0,
                           \label{eq:joint-no-neck-form}\\
 z_n(r)\le\frac C{1+r}e^{-ck_nr},\qquad
 z_n\to W\quad\hbox{in }D^{1,2}\cap L^q,\qquad
 (\eta_n+\beta_n)/k_n\le C.
                           \label{eq:joint-global-bubble}
\end{gather}
For $\tau_n=b^2k_n$, one has
\begin{equation}\label{eq:joint-transition-balance}
 1=s_*\frac{\eta_n}{\tau_n}
              +\left(\frac{\tau_n}{\delta_{\lambda_n}}\right)^{(4-q)/2}
              +o(1),\qquad
 \norm{U_n-P_{\tau_n}}_{H^1}\to0.
\end{equation}
\end{lemma}
\begin{proof}
Propositions~\ref{prop:critical-no-neck} and
\ref{prop:critical-local-form-small} give \eqref{eq:joint-no-neck-form}.
Theorem \ref{thm:critical-global-bubble} gives
\eqref{eq:joint-global-bubble} and the $H^1$ approximation.
In particular $\eta_n|\log k_n|\to0$. By the normalized mass identity,
\[
 2\pi b^4
 =\frac{D_*}{2\pc}\frac{\eta_n}{k_n}
   +\frac{6-q}{2}b^{6-q}d_q\frac{\beta_n}{k_n}+o(1).
\]
In fact, the $L^1$ convergence of the Hartree sources and
$0<z_n\le1$ give $D_{p_n}(z_n)\to D_*$. Moreover,
\[
 \int z_n^q\to\int B_{b^2}^q=b^{6-q}qd_q,\qquad
 \frac{\beta_n}{k_n}
 =\lambda_n k_n^{(4-q)/2}
   \exp\left(\frac{(q-2)\eta_n|\log k_n|}{2(p_n-1)}\right).
\]
The exponential tends to one. Since $\eta_n/k_n+\beta_n/k_n$ is
bounded, division by $2\pi b^4$ and $\tau_n=b^2k_n$ yield
\[
 1 =\frac{D_*}{4\pi\pc b^2}\frac{\eta_n}{\tau_n} +\frac{\lambda_n(6-q)d_q}{4\pi
 b^2}\tau_n^{(4-q)/2}+o(1) =s_*\frac{\eta_n}{\tau_n}
 +\left(\frac{\tau_n}{\delta_{\lambda_n}}\right)^{(4-q)/2}+o(1)
\]
by \eqref{eq:delta-classification}. This proves \eqref{eq:joint-transition-balance}.
\end{proof}

We first compute the local term for the projected bubble used in
the variational construction.

\begin{lemma}\label{lem:sq-projected-tail}
Let $2<q\le3$. As $\tau\downarrow0$,
\begin{equation}\label{eq:sq-projected-tail}
 \norm{P_\tau}_q^q=
 \begin{cases}
  4\pi b^q q^{q-3}\Gamma(3-q)\tau^{q/2}+o(\tau^{q/2}),&2<q<3,\\
  4\pi b^3\tau^{3/2}\log(1/\tau)+O(\tau^{3/2}),&q=3.
 \end{cases}
\end{equation}
For $q=3$ the remainder is $O(\tau^{3/2})$ also after applying
$(\tau\partial_\tau)^j$, $1\le j\le3$.
\end{lemma}
\begin{proof}
Write $D_\tau=\tau\partial_\tau$. By \eqref{eq:bubble-integrals} and \eqref{eq:projected},
\[
 \tau^{-1/2}P_\tau(x)=\int G_1(x-\tau y)f_1(y)\dd y,\qquad
 \int f_1=4\pi b .
\]
If $2<q<3$, then $G_1\in L^q$. Minkowski's inequality and
continuity of translations in $L^q$ give
\[
 \norm{\tau^{-1/2}P_\tau-4\pi bG_1}_q
 \le\int f_1(y)\norm{G_1(\cdot-\tau y)-G_1}_q\dd y\to0
\]
by the dominated convergence theorem. Hence
\[
 \lim_{\tau\downarrow0}\tau^{-q/2}\norm{P_\tau}_q^q
 =4\pi b^q\int_0^\infty r^{2-q}e^{-qr}\dd r
 =4\pi b^q q^{q-3}\Gamma(3-q).
\]

Let $q=3$. For $0\le j\le3$, the relative derivative estimates
in the proof of Lemma~\ref{lem:projection} and $0\le B_\tau-P_\tau\le b\sqrt\tau$
give
\begin{align*}
 \int_{|x|<1}|D_\tau^j(B_\tau^3-P_\tau^3)|
 &\lesssim\sqrt\tau\int_{|x|<1}B_\tau^2
   \lesssim\tau^{3/2}\int_0^1\frac{r^2}{\tau^2+r^2}\dd r
   \le\tau^{3/2},\\
 \int_{|x|\ge1}|D_\tau^jP_\tau^3|
 &\lesssim\sqrt\tau M(P_\tau)
   \le\sqrt\tau\norm{G_1}_2^2\norm{f_\tau}_1^2\lesssim\tau^{3/2}.
\end{align*}
Here $P_\tau\le B_\tau\le b\sqrt\tau$ for $|x|\ge1$.
On compact $\tau$-intervals in $(0,1)$ the same relative bounds
give an integrable majorant. Finally,
\[
 \frac{1}{4\pi b^3\tau^{3/2}}\int_{|x|<1}B_\tau^3
  =\int_0^{1/\tau}\frac{s^2\dd s}{(1+s^2)^{3/2}}
  =\log\frac1\tau+\log(1+\sqrt{1+\tau^2})-\frac1{\sqrt{1+\tau^2}} .
\]
Since the last two terms are smooth at zero, for $0\le j\le3$ we have
\[
 D_\tau^j\left(\int_{|x|<1}B_\tau^3-4\pi b^3\tau^{3/2}\log(1/\tau)\right)
 =O(\tau^{3/2}).
\]
The two preceding error bounds give the same estimate for $\int P_\tau^3$.
\end{proof}

For $2<q<3$, \eqref{eq:sq-projected-tail} gives
$\lambda\norm{P_\tau}_q^q\sim\tau$ when $\lambda\tau^{(q-2)/2}\sim1$.
If $\lambda\tau^{(q-2)/2}\to L\in(0,\infty)$, then for
$0\ne h\in C_c^\infty(\R^3)$,
\[
 \lambda\int P_\tau^{q-2}h^2\longrightarrow L\int (4\pi bG_1)^{q-2}h^2>0 .
\]
In fact, $0<q-2<1$, so by H\"older's inequality,
\[
 \left|\int\big[(\tau^{-1/2}P_\tau)^{q-2}-(4\pi bG_1)^{q-2}\big]h^2\right|
 \le\norm{\tau^{-1/2}P_\tau-4\pi bG_1}_q^{q-2}\norm h_q^2\to0 .
\]
Multiplying by $\lambda\tau^{(q-2)/2}\to L$ gives the limit.
Thus the local Hessian term persists at this scale. For $\tau=\eta\xi$ with
$\xi$ in a compact subinterval of $(0,\infty)$,
$\lambda\norm{P_{\eta\xi}}_q^q/\eta\sim\lambda\eta^{(q-2)/2}$.
When $\eta=a\lambda^{-2/(q-2)}$ and $a>0$ is small,
Proposition~\ref{prop:joint-reduction} gives a concentrating minimum.
For fixed $a>0$, the term $\sqrt\eta\,\lambda A_q(\eta)$ in
\eqref{eq:remainder-sizes} equals $a^{(q-2)/2}\sqrt\eta$.
Its square has the same order as the variation of the action in the
scale variable.

For $q=3$ we determine the leading coefficient of the logarithmic
term for every concentrating solution.

\begin{proposition}\label{prop:cubic-scale-bound}
Let $q=3$ and $d_\lambda=(4b^2\lambda^2\ell_\lambda^2)^{-1}$ for $\lambda>1$.
Let $\lambda_n\to\infty$, $3\le p_n\le\pc$ and let $U_n$ be positive
solutions distinct from $G_{\lambda_n,p_n}$ up to translation. Set
$\eta_n=\pc-p_n$ and $\tau_n=b^2 k_n$, with $k_n$ as in
\eqref{eq:nonlocal-peak-normalization}. Then
\begin{equation}\label{eq:cubic-necessary-balance}
 1=s_*\frac{\eta_n}{\tau_n}
    +b\lambda_n\sqrt{\tau_n}\log(1/\tau_n)+o(1).
\end{equation}
In particular, $\tau_n\lesssim d_{\lambda_n}$, and
$\tau_n\simeq d_{\lambda_n}$ if $\eta_n=0$.
For every fixed $\varepsilon>0$ and all sufficiently large $\lambda$,
\begin{equation}\label{eq:cubic-uniqueness-side}
 3\le p\le\pc-\left(\frac{4}{27s_*}+\varepsilon\right)d_\lambda
 \quad\Longrightarrow\quad
 \#\mathcal T_{\lambda,p}=1.
\end{equation}
\end{proposition}
\begin{proof}
By Theorem \ref{thm:small-q-main}, $\eta_n\to0$ and
$U_n(0)=\norm{U_n}_\infty\to\infty$ after centering.
For the normalized profiles $z_n$, Theorem \ref{thm:critical-global-bubble}
and its proof give
\[
 \begin{aligned}
 f_n&=(I_\alpha*z_n^{p_n})z_n^{p_n-1}\to
        f_*=(I_\alpha*W^{\pc})W^{\pc-1}\quad\text{in }L^1,\\
 \norm{\beta_n z_n^2}_1&\to0,\qquad \int f_*=4\pi b^2,\qquad
 D_{p_n}(z_n)=\int f_n z_n\to\int f_*W=D_* .
 \end{aligned}
\]
The last limit uses $0<z_n\le1$ and $z_n\to W$ locally.
Fix $R>1$. Following Ma~\cite[Lemma~3.9, (3.28)]{Ma}, we split
the integral at $R$ and $1/k_n$. By \eqref{eq:critical-global-AB}, we have
\[
 \frac{\norm{z_n}_3^3}{4\pi}
 =\int_R^{1/k_n}(r z_n(r))^3\,\frac{\dd r}{r}+O_R(1).
\]
To determine the coefficient, we use comparison with
$Rz_n(R)e^{-k_n(r-R)}/r$ and Newton's formula
on this annulus. They give
\[
 Rz_n(R)e^{-k_n(r-R)}\le r z_n(r)
 \le\frac{\norm{f_n+\beta_n z_n^2}_1}{4\pi}=b^2+o(1).
\]
The exponential changes the logarithmic integral by a bounded amount,
since
\[
 0\le\int_R^{1/k_n}\left(1-e^{-3k_n(r-R)}\right)\frac{\dd r}{r}
 \le 3k_n\int_R^{1/k_n}\frac{r-R}{r}\dd r\le3.
\]
Cubing the bounds, integrating and using $z_n(R)\to W(R)$, we obtain
\[
 4\pi(RW(R))^3\le
 \liminf_n\frac{\norm{z_n}_3^3}{\log(1/k_n)}
 \le\limsup_n\frac{\norm{z_n}_3^3}{\log(1/k_n)}
 \le4\pi b^6 .
\]
Letting $R\to\infty$ gives $\norm{z_n}_3^3\simeq4\pi b^6\log(1/k_n)$,
since $RW(R)\to b^2$.

Divide \eqref{eq:nonlocal-normalized-balance} by $k_n$ and use
\eqref{eq:common-outer-mass}. Then
\[
 \begin{aligned}
  2\pi b^4+o(1)
  &=k_n M(z_n)
    =\frac{\eta_n}{2p_n k_n}D_{p_n}(z_n)
       +\frac{\beta_n}{2k_n}\norm{z_n}_3^3\\
  &=\frac{\eta_n}{k_n}\left(\frac{D_*}{2\pc}+o(1)\right)
     +\frac{\beta_n}{k_n}\log(1/k_n)\bigl(2\pi b^6+o(1)\bigr).
 \end{aligned}
\]
Both terms are nonnegative. In particular
$\eta_n\lesssim k_n$ and $(\beta_n/k_n)\log(1/k_n)\lesssim1$.
By \eqref{eq:nonlocal-peak-normalization},
\[
 \frac{\beta_n}{k_n}
 =\lambda_n\sqrt{k_n}\exp\left(\frac{\eta_n\log(1/k_n)}{2(p_n-1)}\right)
 \simeq\lambda_n\sqrt{k_n}.
\]
Substitute $\tau_n=b^2 k_n$ and $D_*/(4\pi\pc b^2)=s_*$ to obtain
\eqref{eq:cubic-necessary-balance}.

Put $f_\lambda(x)=b\lambda\sqrt{x}\log(1/x)$. For fixed $C>1$,
\[
 f_\lambda'(x)=\frac{b\lambda}{2\sqrt x}\big(\log(1/x)-2\big)>0
 \quad(0<x<e^{-2}),\qquad
 f_\lambda(Cd_\lambda)\to\sqrt C .
\]
By \eqref{eq:cubic-necessary-balance},
$f_{\lambda_n}(\tau_n)\le1+o(1)<f_{\lambda_n}(C d_{\lambda_n})$.
Thus $t_n:=\tau_n/d_{\lambda_n}<C$ eventually. Moreover
\[
 b\lambda_n\sqrt{\tau_n}\log(1/\tau_n)
 =\sqrt{t_n}\left(1+\frac{\mathcal L_{\lambda_n}+\log(2b)}{\ell_{\lambda_n}}\right)
   -\frac{\sqrt{t_n}\log t_n}{2\ell_{\lambda_n}}
 =\sqrt{t_n}+o(1),
\]
since $\sup_{0<t<C}\sqrt t\,|\log t|<\infty$. Hence $t_n\to1$ if
$\eta_n=0$, and in general
\[
 s_*\frac{\eta_n}{d_{\lambda_n}}
 =t_n(1-\sqrt{t_n})+o(1)
 \le\max_{t>0}(t-t^{3/2})+o(1)=\frac4{27}+o(1).
\]
Under \eqref{eq:cubic-uniqueness-side}, an additional solution would give
$4/27+s_*\varepsilon\le s_*\eta_n/d_{\lambda_n}\le4/27+o(1)$,
a contradiction. Thus $G_{\lambda,p}$ from
Proposition~\ref{prop:all-bounded-peaks-small} is unique up to translation.
\end{proof}

\subsection{Matching the inner and exterior estimates}
\label{subsec:large-peaks}

Throughout this subsection and Section~\ref{sec:outer}, let $2<q<3$.
Since $\int_0^1 r^{2-q}\dd r=1/(3-q)$, the exterior limit may have
a $1/r$ singularity. The bubble normalized at its maximum satisfies
\begin{equation}\label{eq:W}
 W=B_{b^2},\quad W(r)=\frac{b^2}{\sqrt{b^4+r^2}},\quad
 W(0)=1,\quad -\Delta W=F_{\pc}(W).
\end{equation}
By \eqref{eq:bubble-integrals}, $D_{\pc}(W)=D_*$ and
$\int F_{\pc}(W)=4\pi b^2$. Since $rW(r)\to b^2$, we have
\[
 \lim_{L\to\infty}L^{q-3}\int_{|x|<L}W^q\dd x
 =4\pi\lim_{L\to\infty}\frac{\int_0^L r^{2-q}(rW(r))^q\dd r}{L^{3-q}}
 =\frac{4\pi b^{2q}}{3-q}.
\]

With the notation of \eqref{eq:nonlocal-peak-normalization}, put
\begin{equation}\label{eq:scales}
 h=kH=k^{1-a_p},\qquad t=\frac{\beta}{k^{4-q}}=\lambda h^{q-2} .
\end{equation}
Then $z(0)=1$ and, with $V=I_\alpha*z^p$, equation
\eqref{eq:nonlocal-normalized-equation} becomes
\begin{equation}\label{eq:scaled}
 -\Delta z+k^2 z=Vz^{p-1}+\beta z^{q-1}=F_p(z)+t k^{4-q} z^{q-1}.
\end{equation}
Following Ma~\cite[Lemmas~3.6 and 3.9, (3.25)--(3.29)]{Ma}, we split
the radial integrals at $1$ and $k^{-1}$. We shall prove that
\begin{equation}\label{eq:orders}
 \norm z_2^2\sim k^{-1},\qquad \norm z_q^q\sim k^{q-3},
 \qquad \eta\le Ck\le C'\lambda^{-2/(q-2)}.
\end{equation}

Let $\lambda_n\to\infty$, $3\le p_n\le\pc$, and let $U_n$ be centered
positive solutions distinct from $G_{\lambda_n,p_n}$. By
Theorem~\ref{thm:small-q-main} and Corollary~\ref{cor:unconditional-local-bubble},
$p_n\to\pc$, $k_n=U_n(0)^{-1/a_{p_n}}\to0$ and
\begin{equation}\label{eq:input}
 z_n\longrightarrow W\quad\text{in }C^1_{\loc}(\R^3).
\end{equation}
We omit the index $n$. For some fixed $p_0$ and all large $n$,
\[
 \max(3,1+\alpha)<p_0\le p,\qquad \tfrac12\le a_p<1,\qquad \alpha<pa_p<3
\]
with $a_p,pa_p$ bounded away from the strict endpoints. Put $V_U=I_\alpha*U^p$.
We first compare $U(1)$ with $h=kU(0)$ and derive two-sided bounds for $z$.

\begin{lemma}\label{lem:match}
Under the above assumptions, $c h\le U(1)\le C h$. For every $0<\gamma<1$
there are constants $c,C_\gamma>0$ such that
\begin{equation}\label{eq:sharp}
 \frac{c e^{-kr}}{1+r}\le z(r)\le
 \frac{C_\gamma e^{-\gamma kr}}{1+r}\qquad (r\ge0).
\end{equation}
\end{lemma}

\begin{proof}
\textit{Step 1. We estimate the original solution in terms of $U(1)$.}
By \eqref{eq:original-effective-bound} and \eqref{eq:radial-yukawa-inner-control},
\begin{equation}\label{eq:N}
 V_U(r)U(r)^{p-2}+\lambda U(r)^{q-2}\le1+\pi^2/r^2,\qquad
 U(r)\le e^{R-r}(R/r)U(R)\quad(0<r\le R).
\end{equation}
In particular $\lambda U(1)^{q-2}\le C$, $U(1)\to0$ and
$U(1)\ge e^{k-1}kU(k)=e^{k-1}h z(1)\ge c h$.
The radial energy
\[
 \tfrac12(U')^2-\tfrac12 U^2+\tfrac1p V_U U^p+\tfrac{\lambda}{q}U^q
\]
is nonincreasing and tends to zero. Since $p>3>q$, for $r\ge R_0$
we have by \eqref{eq:N}
\[
 \frac{(U')^2}{U^2}
 \ge 1-\frac2p V_UU^{p-2}-\frac{2\lambda}q U^{q-2}
 \ge 1-\frac2q\left(1+\frac{\pi^2}{R_0^2}\right)=:c_0^2>0
\]
for large $R_0$. Since $U'\le0$, we get $U'/U\le-c_0$, hence
$U(r)\le U(1)e^{-c_0(r-R_0)}$ for $r\ge R_0$.
Using monotonicity on $[1,R_0]$ and \eqref{eq:N} on $(0,1]$ gives,
with $0<c<c_0$,
\begin{equation}\label{eq:rough}
 rU(r)\le C U(1) e^{-cr},\qquad U(r)\le Cr^{-a_p},\qquad
 V_U(r)\le C r^{\alpha-pa_p}.
\end{equation}
For the second bound at $r\le1$, radial monotonicity yields
$V_U(r)\ge c r^\alpha U(r)^p$. Hence
$r^{2+\alpha}U(r)^{2p-2}\le C$ by \eqref{eq:N}.
For the last bound take $x=r\omega$ with $|\omega|=1$ and put $y=r\xi$.
Then
\[
 V_U(r)\le Cr^{\alpha-pa_p}
     \int_{\R^3}|\omega-\xi|^{\alpha-3}|\xi|^{-pa_p}\dd\xi
 \le C' r^{\alpha-pa_p},
\]
since $\alpha<pa_p<3$ uniformly away from both endpoints.

\textit{Step 2. We exclude a second maximum of $r^{a_p} U(r)$ near the origin.}
Set $Y(r)=r^{a_p} U(r)$. At any point with $Y'(r)=0$ the localized
\Poh{} inequality \eqref{eq:radial-yukawa-inner-control} gives
\begin{equation}\label{eq:turn}
 \frac{r^2}{p}V_U U^{p-2}+\frac{\lambda r^2}{q}U^{q-2}
 \ge \frac{a_p(1-a_p)}2+\frac{r^2}2-e^{2r}r^2 .
\end{equation}
In fact, the boundary expression in that inequality is
$r^3((U')^2/2-U^2/2+V_U U^p/p+\lambda U^q/q)+r^2UU'/2$.
Substitution of $rU'=-a_p U$ yields \eqref{eq:turn}.
By \eqref{eq:rough} and $2a_p(p-1)=2+\alpha$,
\begin{equation}\label{eq:power}
 r^2 V_U U^{p-2}\le C Y(r)^{p-2},\qquad
 \lambda r^2 U^{q-2}\le C r^{4-q}.
\end{equation}
For $\delta\in(0,1)$ small, \eqref{eq:turn}--\eqref{eq:power} give
$0<c\le CY(r)^{p-2}+C\delta^{4-q}$ at each stationary point in
$(0,\delta]$. Taking $C\delta^{4-q}<c/2$ gives $Y(r)\ge c_1>0$.
For fixed sufficiently large $L$, \eqref{eq:input} gives
\[
 Y(kL)\longrightarrow L^{1/2}W(L)<c_1/2,\qquad
 kY'(kL)\longrightarrow (r^{1/2}W(r))'\big|_{r=L}<0 .
\]
At the first subsequent stationary point $r\le\delta$, we would have
$c_1\le Y(r)\le Y(kL)<c_1$, a contradiction. Thus $Y'<0$ on $[kL,\delta]$.
Since $\sqrt L\,W(L)\to0$ and \eqref{eq:rough} gives
$\sup_{r\ge\delta}Y(r)\le C_\delta U(1)\to0$, we obtain
\begin{equation}\label{eq:neck}
 \lim_{L\to\infty}\limsup_{n\to\infty}
       \sup_{r\ge k_n L}r^{a_{p_n}}U_n(r)=0.
\end{equation}

\textit{Step 3. We estimate the total Hartree source.} Let $F=F_p(U)$ and
$\varepsilon=\sup_{r\ge kL}Y(r)$. By \eqref{eq:power} and
\eqref{eq:rough},
\begin{align}
 \int_{kL}^\infty r^2 F(r)\dd r
 &\le C\int_0^\infty r^{-a_p}
             \min\{\varepsilon,CU(1)/r^{1-a_p}\}^{p-1}\dd r
 \le C U(1)\,\varepsilon^{p-2}.\label{eq:tailF}
\end{align}
In fact, substituting $x=r^{1-a_p}$ and splitting at $CU(1)/\varepsilon$, we obtain
\begin{align*}
 &\int_0^\infty r^{-a_p}\min\{\varepsilon,CU(1)r^{a_p-1}\}^{p-1}\dd r\\
 &\quad=\frac1{1-a_p}\left(\int_0^{CU(1)/\varepsilon}\varepsilon^{p-1}\dd x
       +(CU(1))^{p-1}\int_{CU(1)/\varepsilon}^\infty x^{1-p}\dd x\right)\\
 &\quad=\frac{p-1}{(1-a_p)(p-2)}CU(1)\varepsilon^{p-2}.
\end{align*}
The coefficient is uniformly bounded since $a_p\to1/2$ and $p\to\pc$.
On the inner ball,
\begin{equation}\label{eq:coreF}
 \int_0^{kL} r^2 F(r)\dd r
 =h\int_0^L r^2 F_p(z)(r)\dd r\le C_L h .
\end{equation}
Here $z\le\min(1,Cr^{-a_p})$ and $pa_p>\alpha$ give a uniform local
bound for the convolution. They also imply local convergence of
$F_p(z)$ to $F_{\pc}(W)$ by splitting the convolution at a large radius.

\textit{Step 4. We prove the upper bound for $U(1)$.}
Suppose along a subsequence that $h/U(1)\to0$. For fixed $L$,
\eqref{eq:tailF}--\eqref{eq:coreF} give
\[
 0\le\frac1{U(1)}\int_0^\infty r^2F(r)\dd r
 \le C_L\frac{h}{U(1)}+C\left(\sup_{r\ge kL}r^{a_p}U(r)\right)^{p-2}.
\]
Taking the upper limit in $n$ and then letting $L\to\infty$ in
\eqref{eq:neck} gives $\int_0^\infty r^2F(r)\dd r=o(U(1))$.
The Green kernel of $-\partial_r^2+1$ with zero boundary value at
zero and decay at infinity is
\begin{equation}\label{eq:G}
 \mathcal G(r,l)=\sinh(\min(r,l))e^{-\max(r,l)}\le\min(r,l).
\end{equation}
The equation for $rU$ gives
\begin{align*}
 \frac{rU(r)}{U(1)}
 &=\frac1{U(1)}\int_0^\infty \mathcal G(r,l)\,l
                  \big(F(l)+\lambda U(l)^{q-1}\big)\dd l\\
 &\le o(1)+C r\lambda U(1)^{q-2}\int_0^\infty l^{2-q}e^{-c(q-1)l}\dd l
 \le o(1)+C' r .
\end{align*}
The integral is finite since $2-q>-1$. For each fixed $0<r<\delta$,
Step~2 gives $r^{a_p}U(r)\ge\delta^{a_p}U(\delta)\ge\delta^{a_p} U(1)$ for large $n$.
Consequently
\[
 \sqrt{\delta/r}\le\liminf_n\frac{U_n(r)}{U_n(1)}
 \le\limsup_n\frac{U_n(r)}{U_n(1)}\le C' .
\]
Thus $0<\delta\le (C')^2r\to0$ as $r\downarrow0$, a contradiction.

\textit{Step 5. We prove the two-sided bounds in \eqref{eq:sharp}.}
As in Ma~\cite[Lemma~3.3, (3.5)]{Ma}, comparison for $-\Delta+k^2$ gives
$rz(r)\ge z(1)e^{-k(r-1)}$ for $r\ge1$. Since $z(1)\to W(1)>0$ and
$z$ is decreasing, the lower bound follows on $[0,\infty)$.
For the upper bound, \eqref{eq:rough}, $U(1)\sim h$ and
$\lambda U(1)^{q-2}\le C$ give
$V_U U^{p-2}+\lambda U^{q-2}\le1-\gamma^2$ for $r\ge R_\gamma$,
with $R_\gamma$ independent of $n$. Applying the comparison argument
of Ma~\cite[Lemma~3.5]{Ma} to $-\Delta U+\gamma^2 U\le0$, we obtain
\[
 rU(r)\le R_\gamma U(R_\gamma)e^{-\gamma(r-R_\gamma)}
 \le C_\gamma h e^{-\gamma r}\qquad(r\ge R_\gamma).
\]
Now use \eqref{eq:rough} on $[k,R_\gamma]$ and $U\le k^{-a_p}$ on
$[0,k]$, and rescale.
\end{proof}

The two-sided bounds in Lemma~\ref{lem:match} yield the following
estimates for the normalized profiles.

\begin{proposition}\label{prop:window}
Let $U_n$ be a sequence of solutions as in
Section~\ref{subsec:large-peaks}. Then, for each fixed $2\le m<3$,
\begin{equation}\label{eq:m}
 \norm z_m^m\sim k^{m-3},\qquad
 D_p(z)\longrightarrow D_*,\qquad 0<t\le C.
\end{equation}
Moreover, \eqref{eq:orders} holds and
\[
 \norm{\nabla(z-W)}_2\to0,\quad
 \lambda\norm U_q^q\to0,\quad
 E(U)\to c_* .
\]
\end{proposition}
\begin{proof}
Following the argument of Ma~\cite[pp.~26--27, (3.35)--(3.37)]{Ma},
we split the radial integral at $1$ and $1/k$ and obtain from
\eqref{eq:sharp}
\[
 \norm z_m^m\sim k^{m-3}\qquad(2\le m<3)
\]
for each fixed $m$. The same comparison applies at $m=2$, since
$\int_1^{1/k}\dd r=k^{-1}-1$ and the tail is $O(k^{-1})$ by the
change of variables $s=kr$. In particular,
$k\norm z_2^2\sim1$ and $k^{3-q}\norm z_q^q\sim1$.
Since $p\ge p_0>3$, \eqref{eq:sharp} gives $z^p\le C(1+r)^{-p_0}$.
Splitting the Riesz kernel at radius one bounds $I_\alpha*z^p$
uniformly. By \eqref{eq:input} and the dominated convergence theorem, first in
the convolution and then in $\int (I_\alpha*z^p)z^p$, we obtain
$D_p(z)\to D_*$.
Since $\eta,t\ge0$, dividing \eqref{eq:nonlocal-normalized-balance} by $k$
with $\beta=t k^{4-q}$ and $c_q$ as in \eqref{eq:critical-mixed-mass-balance} gives
\begin{equation}\label{eq:balance}
 c\left(\frac{\eta}{k}+t\right)
 \le\frac{\eta}{2pk}D_p(z)+c_q t\, k^{3-q}\norm z_q^q
 = k\norm z_2^2\le C .
\end{equation}
Since $a_p\ge1/2$ and $k<1$, we have
$\lambda k^{(q-2)/2}\le\lambda k^{(q-2)(1-a_p)}=t\le C$.
This proves \eqref{eq:m} and \eqref{eq:orders}. Since
\eqref{eq:balance} gives $\eta=O(k)$, we have $\eta|\log k|\to0$.
Hence $k^{1-2a_p}=\exp(\eta|\log k|/(p-1))\to1$.
By the Nehari identity,
\[
 \norm{\nabla z}_2^2=D_p(z)+t k^{4-q}\norm z_q^q-k^2\norm z_2^2
 \to D_*,\qquad \lambda\norm U_q^q=k^{1-2a_p}t k^{4-q}\norm z_q^q=O(k).
\]
The preceding norm bound and the local convergence in \eqref{eq:input}
give $\nabla z\rightharpoonup\nabla W$ in $L^2$.
Since $\norm{\nabla z}_2^2\to D_*=\norm{\nabla W}_2^2$, this convergence
is strong. Finally,
\[
 E_{p,\lambda}(U)=\frac{p-1}{2p}k^{1-2a_p}D_p(z)
        +\frac{q-2}{2q}\lambda\norm U_q^q
 \longrightarrow\frac{\pc-1}{2\pc}D_*=c_* .\qedhere
\]
\end{proof}

For large $C,\lambda$ and $3\le p\le\pc-C\lambda^{-2/(q-2)}$,
$G_{\lambda,p}$ is the only positive solution up to translation.
Otherwise an exceptional sequence with $\lambda_n\to\infty$ would give
$n\le\eta_n\lambda_n^{2/(q-2)}\le C'$ by \eqref{eq:orders}, a contradiction.

\subsection{The exterior profile and the half-line problem}\label{sec:outer}

For the local double-power equation, Akahori, Ibrahim, Kikuchi, Shibata
and Wei \cite[Lemmas~5.21--5.23]{AIKSW} obtained an exterior profile
with a Neumann condition at zero. In \eqref{eq:outer} the slope at zero also accounts for
the term involving $\eta$ in \eqref{eq:balance}. Along solutions with
$\lambda_n\to\infty$, $k_n\to0$ and $t_n\to t$, we shall prove that
\begin{equation}\label{eq:twolimits}
 k_n^{3-q}\norm{z_n}_q^q\longrightarrow
 4\pi\int_0^\infty R^{2-q}y_t^q\dd R,\qquad
 \frac{\eta_n}{k_n}\longrightarrow e_0(t).
\end{equation}
Set $R=k_nr$ and $y_n(R)=R U_n(R)/h_n=r z_n(r)$. Although $y_n(0)=0$,
the limit on $R>0$ has boundary value $b^2$.

\begin{lemma}\label{lem:limit}
After passing to a subsequence, let $t_n\to t$ and $\eta_n/k_n\to e$.
Then a further subsequence satisfies $y_n\to y$ locally uniformly
on $(0,\infty)$, where $y$ solves \eqref{eq:outer} and
\begin{equation}\label{eq:limitcoeff}
 \lim_{n\to\infty} k_n^{3-m}\norm{z_n}_m^m
  =4\pi\int_0^\infty R^{2-m}y^m\dd R\quad(2\le m<3),
 \qquad e=-\frac{y'(0)}{s_*}.
\end{equation}
\end{lemma}

\begin{proof}
By \eqref{eq:sharp}, $y_n(R)\le C_\gamma e^{-\gamma R}$.
The Green representation of \eqref{eq:scaled} is
\begin{equation}\label{eq:greenouter}
 y_n(R)=\int_0^\infty\frac{\mathcal G(R,k_n l)}{k_n}\,l F_{p_n}(z_n)(l)\dd l
       +t_n\int_0^\infty \mathcal G(R,S)S^{2-q}y_n(S)^{q-1}\dd S .
\end{equation}
For $R$ in compact subintervals of $(0,\infty)$,
$\mathcal G(R,k_n l)/k_n\to l e^{-R}$ uniformly for bounded $l$.
This quotient is bounded by $l$ and
\begin{equation}\label{eq:source}
 F_p(z)(l)\le C(1+l)^{-(p_0+2-\alpha)}.
\end{equation}
In fact, if $l=|x|\ge2$ and $|x-y|<l/2$, then $|y|\ge l/2$.
On the complement the kernel is at most $Cl^{\alpha-3}$. Thus
\[
 (I_\alpha*z^p)(x)
 \le Cl^{-p_0}\int_{|w|<l/2}|w|^{\alpha-3}\dd w
     +Cl^{\alpha-3}\norm{z^p}_1
 \le C'l^{\alpha-3}.
\]
This gives \eqref{eq:source} by \eqref{eq:sharp}. Since
$p_0>1+\alpha$, the majorant $Cl^2(1+l)^{-(p_0+2-\alpha)}$
is integrable. The first term of \eqref{eq:greenouter} therefore
converges locally uniformly to
\[
 e^{-R}\int_0^\infty l^2F_{\pc}(W)(l)\dd l
 =e^{-R}\lim_{l\to\infty}(-l^2 W'(l))=b^2e^{-R}.
\]
Since $q<3$ and $|\partial_R\mathcal G|\le1$ off the diagonal,
\[
 \left|t_n\int_0^\infty\partial_R\mathcal G(R,S)S^{2-q}y_n(S)^{q-1}\dd S\right|
 \le C\int_0^\infty S^{2-q}e^{-(q-1)\gamma S}\dd S<\infty .
\]
Thus the second terms are equicontinuous. Passing to a locally
uniformly convergent subsequence and using the dominated convergence theorem, we get
\begin{equation}\label{eq:Ygreen}
 y(R)=b^2e^{-R}+t\int_0^\infty \mathcal G(R,S)S^{2-q}y(S)^{q-1}\dd S .
\end{equation}
In particular, $y(0+)=b^2$, $y$ extends to a $C^1$ function at zero
and $y'(0)=-b^2+t\int_0^\infty e^{-S}S^{2-q}y(S)^{q-1}\dd S$.

We return to the three integrals in Proposition~\ref{prop:window}.
For $2\le m<3$, the part on $0<r<1$ is $O(k_n^{3-m})$ after
multiplication by $k_n^{3-m}$. In the other two integrals put $R=k_nr$.
Then
\[
 \frac{k_n^{3-m}}{4\pi}\norm{z_n}_m^m
 =O(k_n^{3-m})+
 \left(\int_{k_n}^1+\int_1^\infty\right)R^{2-m}y_n(R)^m\dd R .
\]
By \eqref{eq:sharp}, $R^{2-m}y_n(R)^m\le C R^{2-m}e^{-m\gamma R}$.
This majorant is integrable at both ends. The dominated convergence theorem
on $(0,1)$ and $(1,\infty)$ gives the first limit in \eqref{eq:limitcoeff}.

Testing the differential equation with $y$ and $Ry'$ gives
\begin{align*}
 b^2 y'(0)+\int_0^\infty\big((y')^2+y^2\big)\dd R
 &=t\int_0^\infty R^{2-q}y^q\dd R,\\
 \int_0^\infty\big((y')^2-y^2\big)\dd R
 &=-\frac{2(3-q)}q t\int_0^\infty R^{2-q}y^q\dd R .
\end{align*}
Subtracting the second identity from the first, we obtain
\begin{equation}\label{eq:slopemass}
 \int_0^\infty \big(y^2-c_q t R^{2-q}y^q\big)\dd R=-\frac{b^2}2 y'(0).
\end{equation}
In the second test the boundary terms vanish since $R^{3-q}y^q$,
$R(y')^2$ and $Ry^2$ tend to zero at both ends. Applying
\eqref{eq:limitcoeff} for $m=2,q$ to the identity in \eqref{eq:balance} gives
\[
 \frac{eD_*}{2\pc} =\lim_n\big(k_n\norm{z_n}_2^2-c_qt_n k_n^{3-q}\norm{z_n}_q^q\big)
 =4\pi\int_0^\infty\big(y^2-c_q tR^{2-q}y^q\big)\dd R=-2\pi b^2 y'(0).
\]
Since $4\pi\pc b^2/D_*=1/s_*$, this proves
\eqref{eq:limitcoeff}, and $e\ge0$ gives $y'(0)\le0$.
\end{proof}

\begin{remark}
For $t=0$ the coefficient of $k^{q-3}$ is
$4\pi b^{2q} q^{q-3}\Gamma(3-q)$. This agrees, after the change of
bubble scale, with the projected bubble in Lemma~\ref{lem:sq-projected-tail}.
For $t>0$, \eqref{eq:Ygreen} gives $y(R)>b^2e^{-R}$ for $R>0$.
The linear projection therefore gives a strictly smaller coefficient.
At $q=3$ the weight $R^{2-q}$ ceases to be integrable at zero.
\end{remark}

To determine the dependence of the exterior profile on $t$, we first
study the linearization of \eqref{eq:outer} at a solution $y$. Let
\[
 L_t=-\partial_R^2+1-(q-1)tR^{2-q}y^{q-2}
 \quad\text{with Dirichlet condition at }R=0 .
\]

\begin{lemma}\label{lem:pos}
Let $t\ge0$. Then every solution of \eqref{eq:outer} satisfies
$y'(R)<0$ for $R>0$.
The quadratic form of $L_t$ is coercive on $H^1_0(0,\infty)$ and
$L_t^{-1}$ preserves positivity. In particular, \eqref{eq:outer}
has at most one solution for each such $t$.
\end{lemma}
\begin{proof}
A decaying positive solution is $O(e^{-\gamma R})$ for every
$\gamma<1$ by exterior comparison, and its derivative decays by
the equation. For $t>0$,
\[
 \left(\frac{(y')^2}2-\frac{y^2}2+\frac{t}{q}R^{2-q}y^q\right)'
 =-\frac{(q-2)t}q R^{1-q}y^q<0 .
\]
The expression in parentheses decreases to zero. Since $y'(0)\le0$
and $y''<0$ near zero, $y'<0$ there. At a first zero $R$ of $y'$,
positivity of the expression gives $tR^{2-q}y^{q-2}>q/2$. Thus
\[
 0\le y''(R)=y(R)\big(1-tR^{2-q}y(R)^{q-2}\big)
 <(1-q/2)y(R)<0,
\]
a contradiction. For $t=0$, $y(R)=b^2e^{-R}$.

Set $\psi=-y'>0$. If $t>0$, then
$L_t\psi= (q-2)t R^{1-q}y^{q-1}>0$. For $v\in C_c^\infty(0,\infty)$,
\[
 \langle L_t v,v\rangle
 =\int_0^\infty \psi^2|(v/\psi)'|^2\dd R+
    \int_0^\infty\frac{L_t\psi}{\psi}v^2\dd R .
\]
For $t>0$ the second integral is strictly positive for $v\ne0$.
By density and Fatou's lemma, the same lower bound holds for
$v\in H^1_0$.
Put $V=(q-1)tR^{2-q}y^{q-2}$. If $v_j\rightharpoonup v$ in $H^1_0$,
local uniform convergence and decay of $V$ at infinity give
\[
 \int_0^\infty V|v_j-v|^2
 \le\norm V_{L^1(0,L)}\norm{v_j-v}_{L^\infty(0,L)}^2
   +\sup_{R\ge L}V(R)\norm{v_j-v}_2^2\longrightarrow0
\]
by taking $j\to\infty$ and then $L\to\infty$. If coercivity failed,
take $\norm{v_j}_{H^1}=1$ and $\langle L_t v_j,v_j\rangle\to0$.
After weak extraction,
\[
 \int_0^\infty Vv^2=\lim_j\int_0^\infty Vv_j^2=1,\qquad
 \langle L_t v,v\rangle=\norm v_{H^1}^2-1\le0 ,
\]
so $v\ne0$ and $0<\langle L_t v,v\rangle\le0$ by strict positivity,
a contradiction. For $L_t v=f\ge0$ and
$v_-=\max\{-v,0\}$,
\[
 c\norm{v_-}_{H^1}^2\le\langle L_t v_-,v_-\rangle
 =-\langle f,v_-\rangle\le0 .
\]
Hence $v\ge0$. At $t=0$ coercivity follows directly from
$\langle L_0v,v\rangle=\norm v_{H^1}^2$ and the same test applies.

For two solutions $y,\widetilde y$, convexity gives
\[
 L_t(\widetilde y-y)
 =tR^{2-q}\big(\widetilde y^{q-1}-y^{q-1}
                 -(q-1)y^{q-2}(\widetilde y-y)\big)\ge0 .
\]
Since $y(0)=\widetilde y(0)=b^2$, we have $\widetilde y-y\in H^1_0(0,\infty)$.
Thus positivity of $L_t^{-1}$ gives $\widetilde y\ge y$.
Interchanging the solutions gives equality.
\end{proof}

\begin{proposition}\label{prop:outer}
There exists $\tc>0$ such that, for $t\ge0$, problem \eqref{eq:outer}
has a solution if and only if $0\le t\le\tc$. The unique solutions satisfy
$y_{\tc}'(0)=0$ and $y_t'(0)<0$ for $0\le t<\tc$.
The function $e_0$ in \eqref{eq:defe} extends smoothly to a
neighborhood of $[0,\tc]$ and there satisfies
\begin{equation}\label{eq:strict}
 e_0'(t)<0,\qquad e_0''(t)<0.
\end{equation}
\end{proposition}
\begin{proof}
\textit{Step 1. Minimize $\int_0^\infty (|u'|^2+u^2)\dd R$ over
$H^1(0,\infty)$ subject to $\int_0^\infty R^{2-q}|u|^q\dd R=1$.}
On bounded intervals, compactness follows from uniform convergence
along a subsequence and $2-q>-1$. Since $q>2$, on bounded $H^1$ sets
$\int_L^\infty R^{2-q}|u|^q\dd R\le L^{2-q}\norm u_\infty^{q-2}\norm u_2^2\to0$
uniformly as $L\to\infty$. Thus the embedding is compact, and the direct method yields a
nonnegative minimizer satisfying $-u''+u=\nu R^{2-q}u^{q-1}$
with $\nu>0$ and the natural condition $u'(0)=0$.
By the strong maximum principle, $u>0$ in the interior.
If $u(0)=0$, then $u'(0)=0$ and, for small $R>0$,
\[
 \sup_{[0,R]}|u|\le \sup_{[0,R]}|u|
 \int_0^R(R-S)(1+\nu S^{2-q}\norm u_\infty^{q-2})\dd S .
\]
Since $q<3$, the integral tends to zero. Thus $u=0$ near zero and,
by uniqueness away from zero, $u\equiv0$, contrary to the constraint.
Rescaling to height $b^2$ gives a solution $y_{\tc}$ with
$\tc=\nu (u(0)/b^2)^{q-2}$ and derivative zero at the origin.

For $0\le t<\tc$ define $u_0(R)=b^2e^{-R}$ and
\[
 u_{j+1}(R)=b^2e^{-R}+t\int_0^\infty
       \mathcal G(R,S)S^{2-q}u_j(S)^{q-1}\dd S .
\]
Positivity of $\mathcal G$ and \eqref{eq:Ygreen} give
$u_0\le u_j\le u_{j+1}\le y_{\tc}$ by induction.
Monotone convergence gives a solution $y_t$ and
\[
 y_t'(0)\le -b^2+t\int_0^\infty e^{-S}S^{2-q}y_{\tc}^{q-1}\dd S
 =-b^2(1-t/\tc)<0 .
\]
If $t>\tc$ admitted a solution, then by convexity
\[
 L_{\tc}(y_t-y_{\tc})\ge(t-\tc)R^{2-q}y_t^{q-1}>0 .
\]
Lemma~\ref{lem:pos} gives $y_t\ge y_{\tc}$. Thus \eqref{eq:outer}
and the slope formula give $0\ge y_t'(0)\ge b^2(t/\tc-1)>0$, a contradiction.

\textit{Step 2. Let $X=C([0,\infty])$ be the space of continuous functions
with a finite limit at infinity, equipped with the uniform norm.}
Set $v_t(R)=e^R y_t(R)$ and
\begin{equation}\label{eq:Phi}
 \Phi(R,S)=e^{R-S}\mathcal G(R,S)
 =\tfrac12(1-e^{-2\min(R,S)})e^{-2(S-R)_+}.
\end{equation}
Using exterior decay with $(q-1)\gamma>1$ in \eqref{eq:Ygreen}
shows that $v_t\in X$, $v_t\ge b^2$ and
\begin{equation}\label{eq:B}
 v_t=b^2+t\cB(v_t),\qquad
 \cB(f)(R)=\int_0^\infty\Phi(R,S)S^{2-q}e^{-(q-2)S}f(S)^{q-1}\dd S .
\end{equation}
If $\inf f>0$, the power map $f\mapsto f^{q-1}$ is smooth near $f$ in $X$.
By \eqref{eq:Phi}, $0\le\Phi\le1$ and $\Phi(R,S)$ is continuous in $R$
up to $R=\infty$. Since $2<q<3$, the weight $S^{2-q}e^{-(q-2)S}$ is
integrable. Thus the dominated convergence theorem gives continuity in
$R$ in the weighted $L^1$ norm. Hence the integral operator maps bounded
sets into bounded equicontinuous sets on $[0,\infty]$. By the
Arzel\`a--Ascoli theorem, $\cB$ and $\cB'(f)$ are compact.
If $v=t\cB'(v_t)v$, then the Green formula gives
$e^{-R}v\in H^1_0$ and $L_t(e^{-R}v)=0$. By Lemma~\ref{lem:pos}, $v=0$.
Thus $I-t\cB'(v_t)$ is invertible by the Fredholm alternative,
and the implicit function theorem gives a smooth local branch.
If $t_j\to t$ in $[0,\tc]$, then $b^2\le v_{t_j}\le v_{\tc}$.
By compactness and \eqref{eq:B}, a subsequence converges in $X$ to a
solution of \eqref{eq:B} at $t$. By \eqref{eq:Ygreen}, the limiting
slope is nonpositive. Hence Lemma~\ref{lem:pos} identifies every such
limit with $v_t$, so $v_{t_j}\to v_t$ in $X$.
The implicit function theorem at $0$ and $\tc$ extends the branch
of \eqref{eq:B} to a neighborhood of $[0,\tc]$. We shall use it on
$J=[0,T]$ with $T>\tc$ sufficiently close to $\tc$, retaining a
positive lower bound and invertibility of $I-t\cB'(v_t)$.
On $(\tc,T]$ only the slope constraint is relaxed.

\textit{Step 3. With dots denoting $t$ derivatives, differentiation gives}
\[
 L_t\dot y_t=R^{2-q}y_t^{q-1},\qquad
 L_t\ddot y_t=(q-1)R^{2-q}
 \big(2y_t^{q-2}\dot y_t+(q-2)t y_t^{q-3}\dot y_t^2\big).
\]
Both derivatives have zero boundary data and are strictly positive
in the interior by Lemma~\ref{lem:pos} and the Green formula.
Differentiating the slope identity in \eqref{eq:Ygreen}, we obtain
\begin{align*}
 -s_* e_0'(t)
 &=\int_0^\infty e^{-R}R^{2-q}
       \big(y_t^{q-1}+(q-1)t y_t^{q-2}\dot y_t\big)\dd R>0,\\
 -s_* e_0''(t)
 &=(q-1)\int_0^\infty e^{-R}R^{2-q}
 \big(2y_t^{q-2}\dot y_t+(q-2)t y_t^{q-3}\dot y_t^2+t y_t^{q-2}\ddot y_t\big)\dd R>0 .
\end{align*}
In fact, $e^R y_t$ is bounded away from zero and has bounded first
and second parameter derivatives in $X$, while $R^{2-q}$ is integrable
at zero. The strict signs persist on a slightly larger interval by
continuity. We decrease $T$ accordingly.
\end{proof}

It follows from Lemma~\ref{lem:limit} and Proposition~\ref{prop:outer}
that all subsequences with $t_n\to t$ have the same limit, proving
\eqref{eq:twolimits}. In particular all limiting parameters belong
to $[0,\tc]$. For later use note that
\begin{equation}\label{eq:Bder}
 v_t'(R)=t e^{2R}\int_R^\infty S^{2-q}e^{-qS}v_t(S)^{q-1}\dd S,
 \qquad v_t''=2v_t'-tR^{2-q}e^{-(q-2)R}v_t^{q-1}.
\end{equation}
Since $v_t$ and its first two $t$ derivatives are uniformly bounded in $X$,
\eqref{eq:Bder} gives, for $i=0,1$,
\[
 |\partial_t^i v_t'(R)|\le C
 \begin{cases}1,&0<R\le1,\\ R^{2-q}e^{-(q-2)R},&R\ge1.\end{cases}
\]
Using $(R\partial_R)^2v_t=Rv_t'+R^2v_t''$ and \eqref{eq:Bder} again,
we get uniform bounds for $(R\partial_R)^j\partial_t^i v_t$ on $J$
for $i+j\le2$. For $j\ge1$ these terms vanish at both endpoints in $R$.

\section{Reduction to scalar equations}\label{sec:reductions}
Under \eqref{eq:critical-local-form-small}, the local term is small
in the transverse Hessian, so we reduce the action at fixed scale $\tau$.
When the local term persists in the exterior equation, we fix $U(0)$
and recover $\pc-p$ from the slope at zero.

\subsection{The reduced action at prescribed scale}
\label{subsec:exponent-transition}
In this subsection and Section~\ref{sec:second-order-transition}
let $3<q<4$.
Recall $s_*=3\pi/(16\pc)$ from \eqref{eq:sstar-p1} and
$d_q=q^{-1}\int B^q$. The threshold constants are
\begin{equation}\label{eq:transition-constants}
 t_f=\Bigl(\frac{2}{6-q}\Bigr)^{2/(4-q)},\qquad
 \Theta_*=\frac{(4-q)t_f}{(6-q)s_*}.
\end{equation}
Define
\begin{equation}\label{eq:transition-leading-gap}
 H_\lambda=\Theta_*\delta_\lambda
   =C_{\alpha,q}\lambda^{-2/(4-q)},\qquad
 C_{\alpha,q}:=\Theta_*
       \left(\frac{4\pi b^2}{(6-q)d_q}\right)^{2/(4-q)}.
\end{equation}

We first estimate $E_{p,\lambda}(P_\tau)$ for
$\tau=\delta_\lambda t$ and $\eta=\theta\delta_\lambda$,
where $t$ ranges in a compact subinterval of $(0,\infty)$ and
$\theta$ in a bounded subinterval of $[0,\infty)$. We use the
action \eqref{eq:energy} on real functions. Scale derivatives
keep $p$ and $\lambda$ fixed.

\emph{The local-power error.}
Let $D_\tau=\tau\partial_\tau$, $R_\tau=B_\tau-P_\tau$ and
$r_\tau(y)=\sqrt\tau R_\tau(\tau y)$. For the kernel
$H=G_0-G_1$ and $f_1(y)=3b(1+|y|^2)^{-5/2}$,
\[
 r_\tau(y)=\tau\int H(\tau|y-z|)f_1(z)\dd z,\qquad
 H(r)=\frac{1-e^{-r}}{4\pi r}.
\]
Since $|(r\partial_r)^jH|\le C_jH$ for $1\le j\le3$,
\[
 0\le r_\tau\le\min\{B,b\tau\},\qquad
 |D_\tau^jr_\tau|\le C_j r_\tau\quad(1\le j\le3).
\]
Since $\sqrt\tau P_\tau(\tau y)=B(y)-r_\tau(y)$, the change of variables
$x=\tau y$ gives
\[
 \int P_\tau^q-q d_q\tau^{(6-q)/2}
 =\tau^{(6-q)/2}\int\bigl[(B-r_\tau)^q-B^q\bigr]\dd y .
\]
For $j=0$ the mean value theorem bounds the integrand in absolute
value by $qB^{q-1}r_\tau$. For $1\le j\le3$, we differentiate at fixed
$y$. By the chain rule, each term in $D_\tau^j(B-r_\tau)^q$ is a
constant multiple of
\[
 (B-r_\tau)^{q-m}\prod_{i=1}^m D_\tau^{j_i}r_\tau,\qquad
 j_i\ge1,\quad j_1+\cdots+j_m=j .
\]
Since $m\le j\le3<q$ and $0\le r_\tau\le B$, its absolute value is at
most $CB^{q-m}r_\tau^m\le CB^{q-1}r_\tau$. Thus for $0\le j\le3$,
\[
 \left|D_\tau^j\bigl[(B-r_\tau)^q-B^q\bigr]\right|
 \le C B^{q-1}\min\{B,\tau\}\le C B^q .
\]
As $B^q\in L^1$, we may differentiate under the integral sign.
Splitting the resulting integral at $|y|=\tau^{-1}$ and using
$B(y)\le C/(1+|y|)$, we obtain
\begin{align*}
 \left|D_\tau^j\int\bigl[(B-r_\tau)^q-B^q\bigr]\dd y\right|
 &\le C\tau\int_{|y|\le\tau^{-1}} B^{q-1}\dd y
       +C\int_{|y|>\tau^{-1}}B^q\dd y\\
 &\le C\tau\left(1+\int_1^{1/\tau}r^{3-q}\dd r\right)
       +C\int_{1/\tau}^\infty r^{2-q}\dd r
 \le C\tau^{q-3}.
\end{align*}
Since $D_\tau\tau^{(6-q)/2}=\tfrac{6-q}{2}\tau^{(6-q)/2}$, the product
rule bounds each term in the $j$th derivative of the difference by
$C\tau^{(6-q)/2}\tau^{q-3}=C\tau^{q/2}$. Hence
\begin{equation}\label{eq:local-integral-quantified}
 D_\tau^j\int P_\tau^q
 =q d_q\left(\frac{6-q}{2}\right)^j\tau^{(6-q)/2}
   +O(\tau^{q/2}),\qquad 0\le j\le3 .
\end{equation}
For $\tau=\delta_\lambda t$, $D_\tau=t\partial_t$. Since
$t^2\partial_t^2=D_\tau^2-D_\tau$ and
$t^3\partial_t^3=D_\tau^3-3D_\tau^2+2D_\tau$, on each compact
subinterval of $(0,\infty)$ the energy error is
$O_{C^3(t)}(\lambda\delta_\lambda^{q/2})=O_{C^3(t)}(\delta_\lambda^{q-2})$.

\emph{The massive and nonlocal errors.}
Direct differentiation of the preceding kernel gives
\[
 |H(r)-H(0)|+\sum_{j=1}^3 |(r\partial_r)^j H(r)|
                                      \le C\min\{r,1\}.
\]
Since $H(0)=1/(4\pi)$ and $\int f_1=4\pi b$, scaling gives
\[
 \int f_\tau R_\tau-4\pi b^2\tau
 =\tau\iint f_1(y)f_1(z)\big[H(\tau|y-z|)-H(0)\big]\dd y\dd z .
\]
For $0\le j\le3$, the kernel bound and $\int |y|f_1(y)\dd y<\infty$ give
\[
 \left|D_\tau^j\left(\int f_\tau R_\tau-4\pi b^2\tau\right)\right|
 \le C\tau^2\iint (|y|+|z|) f_1(y)f_1(z)\dd y\dd z\le C\tau^2 .
\]
Since $\norm{P_\tau}_{H^1}^2=\int f_\tau(B_\tau-R_\tau)=D_*-\int f_\tau R_\tau$,
\[
 \left|D_\tau^j\left(\norm{P_\tau}_{H^1}^2-D_*+4\pi b^2\tau\right)\right|
 \le C\tau^2\qquad(0\le j\le3).
\]
Similarly, integrating against $f_1(z)$ alone gives
\[
 \left|r_\tau(y)/\tau-b\right|
 +\sum_{j=1}^3\left|D_\tau^j(r_\tau(y)/\tau)\right|
                                      \le C\tau(1+|y|).
\]
Put $W_p=(I_\alpha*B^p)B^{p-1}$ and $c(p)=b\int W_p$.
We claim that for $p$ in a sufficiently small left neighborhood of $\pc$,
\begin{equation}\label{eq:projection-uniform-mixed}
 D_p(P_\tau)=\tau^\eta\{D_p(B)-2p\tau c(p)+R(\tau,p)\},\qquad
 \max_{\substack{0\le j\le3\\0\le i\le1}}
 |D_\tau^j\partial_p^i R(\tau,p)|\le C\tau^2 .
\end{equation}
Choose $\sigma>0$ with $p-\sigma>\max\{3,2+\alpha,\pc/2+1\}$
throughout that neighborhood. For $m=p-\sigma$, splitting the
convolution as in Lemma \ref{lem:nonlocal-screening-from-bound} gives
$I_\alpha*B^m\le C(1+|y|)^{\alpha-3}$. Since
$B^p(1+|\log B|)\le C B^m$, we obtain
\[
 \int (1+|y|)(|W_p|+|\partial_p W_p|)\dd y\le C,\qquad
 c(\pc)=4\pi b^2 .
\]
Since $c(p)=b\int W_p$, for $0\le j\le3$ and $0\le i\le1$,
\[
 \left|D_\tau^j\partial_p^i\left(\int W_p r_\tau-\tau c(p)\right)\right|
 \le C\tau^2\int (1+|y|)|\partial_p^iW_p(y)|\dd y\le C\tau^2 .
\]

To control the quadratic remainder, set
$g=(B-r_\tau)^p-B^p$ and $k=g+p B^{p-1}r_\tau$. For $j,i$ as in
\eqref{eq:projection-uniform-mixed},
\[
 |D_\tau^j\partial_p^i g|\le C B^{m-1} r_\tau,\qquad
 |D_\tau^j\partial_p^i k|\le C B^{m-2} r_\tau^2 .
\]
In fact, in $z=r_\tau/B$ we have $|D_\tau^j z|\le C_jz$ for
$j=1,2,3$. The functions $(1-z)^p-1$ and $(1-z)^p-1+pz$
vanish to orders one and two at zero. They and their $p$ derivatives
have bounded derivatives through order three on $[0,1]$ since
$p$ stays above three. The factor $\log B$ is absorbed into $B^{-\sigma}$.
Expanding the nonlocal term gives the identity
\[
 D_p(B-r_\tau)-D_p(B)+2p\int W_p r_\tau
       =2\int(I_\alpha*B^p)k+\int(I_\alpha*g)g.
\]
The absolute value of each differentiated right-hand side is bounded by
\[
 C\tau^2\left\{\int(I_\alpha*B^m)B^{m-2}
                  +\norm{B^{m-1}}_{6/(3+\alpha)}^2\right\}\le C\tau^2 .
\]
The first integral converges since $m>2+\alpha$, and the second
bound follows from HLS and $m-1>\pc/2$. This proves
\eqref{eq:projection-uniform-mixed} by the homogeneity
$D_p(P_\tau)=\tau^\eta D_p(B-r_\tau)$. This proves the claim. In particular $c(p)=4\pi b^2+O(\eta)$.

We now solve the amplitude and transverse equations and identify
the concentrating solutions with the resulting family.

\begin{lemma}
\label{lem:transition-reduction}
Let $\eta=\theta\delta_\lambda$, with $\theta$ in a fixed
bounded interval of $[0,\infty)$, and $\tau=\delta_\lambda t$
with $t$ in a compact subinterval of $(0,\infty)$.
For all sufficiently large $\lambda$, the amplitude and transverse
equations have a unique correction in the ball of radius
$C\delta_\lambda^{\min\{q-5/2,1\}}(1+|\log\delta_\lambda|)$.
The reduced energy satisfies
\begin{equation}\label{eq:transition-reduced-energy}
 j_{\lambda,p}(\delta_\lambda t)
 =C_{\lambda,p}
   +2\pi b^2\delta_\lambda\left(t-\frac{2t^{(6-q)/2}}{6-q}
                                  -s_*\theta\log t\right)
   +o_{C^2(t)}(\delta_\lambda),
\end{equation}
uniformly on those sets, where $C_{\lambda,p}$ is independent
of $t$. If a high-peak family in Lemma \ref{lem:joint-no-neck}
satisfies $b^2k_n\sim\delta_{\lambda_n}$, then it coincides with the
corrected family at a scale $\tau_n\simeq b^2k_n$ on a suitable
compact interval of $t$-values. The same conclusion holds at
$\eta=0$ under the critical estimates of Theorem
\ref{thm:critical-global-bubble}. Distinct critical scales in a fixed
compact $t$-interval give distinct positive solutions up to translation.
The identification also holds at a multiple root.
\end{lemma}
\begin{proof}
Put $C_{\lambda,p}=\tfrac12D_*-D_p(B)\delta_\lambda^\eta/(2p)$.
By \eqref{eq:local-integral-quantified}, \eqref{eq:projection-uniform-mixed}
and the norm expansion preceding the latter,
\[
 E_{p,\lambda}(P_\tau)-C_{\lambda,p}
 =-2\pi b^2\tau+c(p)\tau^{1+\eta}
 -\frac{\delta_\lambda^\eta D_p(B)}{2p}(t^\eta-1)
 -\lambda d_q\tau^{(6-q)/2}
 +O_{C^3(t)}(\delta_\lambda^2+\delta_\lambda^{q-2}).
\]
Since $t^\eta=1+\eta\log t+O_{C^3(t)}(\eta^2)$,
$D_*/(2\pc)=2\pi b^2s_*$ and $c(p)=4\pi b^2+O(\eta)$, the first
three terms equal
\[
 2\pi b^2\delta_\lambda(t-s_*\theta\log t)
 +O_{C^3(t)}\bigl(\delta_\lambda^2(1+|\log\delta_\lambda|)^2\bigr).
\]
Using $\lambda(6-q)d_q\delta_\lambda^{(4-q)/2}=4\pi b^2$ yields
\[
 E_{p,\lambda}(P_{\delta_\lambda t})=C_{\lambda,p}
 +2\pi b^2\delta_\lambda\Bigl(t-\frac{2t^{(6-q)/2}}{6-q}-s_*\theta\log t\Bigr)
 +o_{C^2(t)}(\delta_\lambda).
\]

\emph{Uniform inversion.}
Put $s=\log t$, $\tau=\delta_\lambda e^s$ and
$\rho_\lambda=\delta_\lambda^{\min\{q-5/2,1\}}(1+|\log\delta_\lambda|)$.
With $Z_\tau,X_\tau$ as in Lemma \ref{lem:uniform-modulation},
we use the following coordinates locally in $s$
\[
 \Phi(s,y)=P_\tau+L_s y,\qquad
 L_s(a,w)=aP_\tau+T_s w,\qquad H(s,y)=E_{p,\lambda}(\Phi(s,y)),
\]
where $y=(a,w)\in\R\times X_{\tau_0}$ and $T_s$ is the orthogonal
projection onto $X_\tau$ restricted to $X_{\tau_0}$, with
$\tau_0=\delta_\lambda e^{s_0}$. The Gram matrix in the proof of
Lemma \ref{lem:uniform-modulation} is uniformly invertible.
By \eqref{eq:projection-basic-bounds} and its proof,
$\norm{D_\tau^jP_\tau}_{H^1}\le C_j$ for $0\le j\le4$.
Writing $\Pi_\tau$ for the orthogonal projection onto $X_\tau$,
we thus have $\norm{\Pi_\tau-\Pi_{\tau_0}}\le C|s-s_0|<1/2$
on a fixed interval about $s_0$. Hence $\norm{T_sw}\ge\norm w/2$
and $\norm{T_s^*v}\ge\norm v/2$ for $w\in X_{\tau_0}$ and $v\in X_\tau$.
Thus $\operatorname{ran}T_s$ is closed and
$(\operatorname{ran}T_s)^\perp=\ker T_s^*=\{0\}$, so $\norm{T_s^{-1}}\le2$.
The derivatives of $L_s$ through order three are uniformly bounded,
and
\[
 D_{(s,y)}\Phi(s,0)[r,(a,w)]=rZ_\tau+aP_\tau+T_s w .
\]
The Gram matrix bound gives a uniform inverse for this map.
The derivative at $y$ differs by $O(\norm y)$, so the coordinates
remain invertible on a fixed neighborhood of $y=0$.
Finitely many such intervals cover the prescribed range of $s$.

We claim that $H_{yy}(s,0)$ is uniformly positive on the transverse
space and uniformly negative in the amplitude direction.
For the transverse estimate, write
$\widetilde h(x)=\sqrt\tau h(\tau x)$ and
$A_\tau(x)=\sqrt\tau P_\tau(\tau x)$. We have
$A_\tau\to B$ and $\sqrt\tau Z_\tau(\tau\,\cdot)\to Z$ in $D^{1,2}$
by \eqref{eq:projection-basic-bounds} with $j=0,1$.
For $j=0,1,2$,
\[
 A_\tau^{p-j}\longrightarrow B^{\pc-j}
      \quad\text{in } L^{6/(\pc-j)} .
\]
In fact, $A_\tau\le B$, $A_\tau\to B$ pointwise since
$0\le B-A_\tau\le b\tau$, and $6(p-j)/(\pc-j)>3$ uniformly near $\pc$.
In the rescaled Hessian, each factor paired by the bilinear HLS
inequality has the form $A_\tau^{p-j}\widetilde h^{\,j}$.
H\"older's inequality with $(\pc-j)/6+j/6=\pc/6$ and
$\norm{\widetilde h}_6\lesssim\norm{\nabla h}_2$ gives convergence of
these factors in $L^{6/(3+\alpha)}$ to the corresponding expressions
with $B,\pc$, uniformly for $\norm h_{H^1}\le1$. Since $\tau^\eta\to1$,
\[
 \frac1{2p}D_p''(P_\tau)[h,h]
   =\frac1{2\pc}D_{\pc}''(B)[\widetilde h,\widetilde h]+o(1).
\]
Since $\norm{P_\tau}_2+\norm{Z_\tau}_2=O(\sqrt\tau)$, for $h\in X_\tau$
the Dirichlet pairings of $\widetilde h$ with $B,Z$ are $o(1)$.
The translation pairings vanish by radial symmetry. Thus the projection
of $\widetilde h$ onto the amplitude and kernel directions is $o(1)$
in $D^{1,2}$. Since $\lambda\norm{P_\tau}_q^{q-2}
=O(\delta_\lambda^{2(q-3)/q})=o(1)$, Proposition~\ref{prop:HLS-gap}
gives, for $h\in X_\tau$ with $\norm h_{H^1}=1$,
\[
 E_{p,\lambda}''(P_\tau)[h,h]
 =\norm h_2^2+Q_*(\widetilde h)+o(1)
 \ge \norm h_2^2+c\norm{\nabla h}_2^2+o(1).
\]
Since $\norm{T_s w}\ge\norm w/2$, we get $H_{ww}\ge cI$ after decreasing $c$.
Also $H_{aa}(s,0)\to-(2\pc-2)D_*<0$. Hence
$H_{aa}-H_{aw}H_{ww}^{-1}H_{wa}\le H_{aa}\le-c'<0$ at $y=0$.
Thus $H_{yy}(s,0)$ is uniformly invertible with index one. This proves the claim.

\emph{Size and derivatives of the correction.}
Let $e(s)=H(s,0)$ and $d(s)=H_y(s,0)$. For fixed $p,\lambda$,
\[
 d(s)[y]=\int\bigl(f_\tau-F_p(P_\tau)-\lambda P_\tau^{q-1}\bigr)L_sy,
 \qquad F_p(u)=(I_\alpha*u^p)u^{p-1}\quad(u>0).
\]
Since $f_\tau=F_{\pc}(B_\tau)$, it suffices to compare the profiles
and then the exponents.
We give the estimates at fixed physical $x$ before rescaling.
For $A=B_\tau$, $B_0=P_\tau$ and $R_\tau=A-B_0$,
\eqref{eq:profile-relative-derivatives} bounds $D_\tau^j A$,
$D_\tau^j B_0$ and $D_\tau^jR_\tau$ in absolute value by constant
multiples of the respective profiles. Consequently
\[
 |D_\tau^j(A^v-B_0^v)|\le C A^{v-1} R_\tau,\qquad
 v=p,p-1,\quad 0\le j\le3 .
\]
On $R_\tau\le A/2$ differentiate the power difference on
$[A/2,A]$, and elsewhere bound the two powers separately.
After rescaling, the differentiated
projection error satisfies
\[
 \norm{D_\tau^j(F_p(B_\tau)-F_p(P_\tau))}_{6/5}
 \le C\tau^{1+\eta}
 \left(\norm{(I_\alpha*B^p)B^{p-2}}_{6/5}
 +\norm{(I_\alpha*B^{p-1})B^{p-1}}_{6/5}\right).
\]
Here $r_\tau\le b\tau$ gives the extra power of $\tau$.
The first weight decays as $O((1+|y|)^{-4+\eta})$.
For the second, use HLS with $B^{p-1}$ in $L^{6/(3+\alpha)}$
inside the convolution and in $L^{6/(2+\alpha)}$ outside it.

To compare the exponents, write
$F_p(B_\tau)(x)=\tau^{-5/2+\eta}W_p(x/\tau)$.
For $\mathcal D=y\cdot\nabla_y$ we have
$\mathcal D(I_\alpha*g)=I_\alpha*(\alpha g+\mathcal Dg)$
by dilation. Since $|\mathcal D^j B|\le C_j B$,
the estimates used in \eqref{eq:projection-uniform-mixed} give
\[
 \max_{0\le j\le3}
 \bigl(\norm{\mathcal D^j W_p}_{6/5}
       +\norm{\partial_p\mathcal D^j W_p}_{6/5}\bigr)\le C .
\]
Differentiation at fixed $x$ amounts to applying
$-5/2+\eta-\mathcal D$ to the profile. The mean value theorem
and $|1-\tau^\eta|\le\eta|\log\tau|$ therefore give an
$O(\eta(1+|\log\tau|))$ error in $L^{6/5}$ at each order.

Finally $|D_\tau^j(P_\tau^{q-1})|\le C_jP_\tau^{q-1}$ for $j\le3$
by the relative derivative estimates. Since $6(q-1)/5>2$, on
$|x|<1$ we use $P_\tau\le B_\tau$ and split
the integral at $|x|=\tau$. Outside the unit ball we have
\[
 \int_{|x|\ge1}P_\tau^{6(q-1)/5}
 \le (b\sqrt\tau)^{6(q-1)/5-2}\norm{P_\tau}_2^2\lesssim\tau^{3(q-1)/5}.
\]
Thus the bounds for $\norm{P_\tau^{q-1}}_{6/5}$ are
$\tau^{(q-1)/2}$ for $q<7/2$, $\tau^{5/4}(1+|\log\tau|)^{5/6}$
for $q=7/2$, and $\tau^{(6-q)/2}$ for $q>7/2$, up to constants.
By Sobolev duality and the bounds for $L_s$ we conclude that
\[
 \max_{0\le j\le3}\norm{\partial_s^j d(s)}
 \le C\bigl\{\eta(1+|\log\tau|)+\tau+
 \lambda\norm{P_\tau^{q-1}}_{6/5}\bigr\}
 \le C\rho_\lambda .
\]
This estimate also holds at $\eta=0$. Moreover
$\min\{q-5/2,1\}>(6-q)/(2q)$ for $3<q<4$. In fact, for $q\le7/2$
the difference is $(q-3)(q+1)/q$. Hence
\[
 \rho_\lambda=o(\delta_\lambda^{(6-q)/(2q)}),\qquad
 \lambda(\norm{P_\tau}_q+C_0\rho_\lambda)^{q-2}
       =O(\delta_\lambda^{2(q-3)/q})=o(1)
\]
for every fixed $C_0$, by \eqref{eq:local-integral-quantified}.
On $\norm y\le C_0\rho_\lambda$ the nonlocal Hessian changes by
$O(\rho_\lambda)$ by the HLS inequality and $p>3$. The local Hessian is
$o(1)$ by the last estimate. Thus for
$\mathcal K(y)=y-H_{yy}(s,0)^{-1}H_y(s,y)$ we have
\[
 \norm{\mathcal K(0)}\le C\norm{d(s)}\le C\rho_\lambda,\quad
 \norm{\mathcal K'(y)}
 \le C\norm{H_{yy}(s,y)-H_{yy}(s,0)}=o(1).
\]
Choose $C_0>2C$ and then $\lambda$ large so that $\norm{\mathcal K'}\le1/2$
on the ball. Since $\norm{\mathcal K(y)}\le C\rho_\lambda+\norm y/2
\le C_0\rho_\lambda$, the contraction mapping theorem gives a unique
fixed point $y(s)$ with $\norm{y(s)}=O(\rho_\lambda)$.
The charts agree on overlaps by uniqueness in the same affine space,
enlarging the fixed ball constant if necessary.

For $v>3$, $A>0$ and $j=0,1,2$, let
$P_{v,j}(x)=|x|^{v-j}(\operatorname{sgn}x)^j$ with $P_{v,j}(0)=0$.
Then
\[
 A^j\left|P_{v,j}(A+h)-A^{v-j}-(v-j)A^{v-j-1}h\right|
       \le C(A+|h|)^{v-2}|h|^2.
\]
Use Taylor's formula for $|h|\le A/2$ and $A\le2|h|$ otherwise.
Since $|\partial_s^jP_\tau|\le C_jP_\tau$ and
$\norm{\partial_s^j(L_sy)}_{H^1}\le C\norm y$ for $j\le2$,
the product rule gives, with $y$ held fixed,
\[
 \partial_s^j H(s,y)=e^{(j)}(s)+d^{(j)}(s)[y]+O(\norm y^2),
 \qquad j=0,1,2 .
\]
For the local term the quadratic error is bounded by
$C\lambda(\norm{P_\tau}_q+C_0\rho_\lambda)^{q-2}\norm y^2$.
For the nonlocal term apply the scalar bound in each factor and use
bilinear HLS with $H^1\hookrightarrow L^{6p/(3+\alpha)}$.
To bound $H_{syy}$ put $u=\Phi(s,y)$. Its local contribution,
up to a fixed constant, is bounded by
\[
 \lambda\bigl(\norm u_q^{q-3}\norm{\partial_s u}_q+\norm u_q^{q-2}\bigr)
 \lesssim\lambda(\norm{P_\tau}_q+C_0\rho_\lambda)^{q-2}=o(1).
\]
The remaining terms are bounded by the chart estimates and the HLS
inequality. In particular $\norm{H_{syy}}\le C$.
Since $H_{sy}(s,0)=d'(s)$ and $\norm{d'}\le C\rho_\lambda$,
\[
 \norm{H_{sy}(s,y(s))}\le\norm{d'(s)}+C\norm{y(s)}\le C'\rho_\lambda,
 \qquad y_s=-H_{yy}^{-1}H_{ys}=O(\rho_\lambda).
\]
For $J(s)=H(s,y(s))$, stationarity removes the term $H_y[y_s]$.
Thus
\begin{align*}
 J_s-e'&=H_s-e'=d'[y]+O(\norm y^2)=O(\rho_\lambda^2),\\
 J_{ss}-e''&=H_{ss}-e''+H_{sy}[y_s]
     =d''[y]+O(\norm y^2)+H_{sy}[y_s]=O(\rho_\lambda^2).
\end{align*}
Since $\norm d+\norm y=O(\rho_\lambda)$, Taylor's formula gives
$J-e=d[y]+O(\norm y^2)=O(\rho_\lambda^2)$. Using
$\partial_t=t^{-1}\partial_s$ and $\partial_t^2=t^{-2}(\partial_s^2-\partial_s)$
on the fixed compact interval in $(0,\infty)$, we obtain
\[
 \norm{j_{\lambda,p}(\delta_\lambda t)-E_{p,\lambda}(P_{\delta_\lambda t})}_{C^2(t)}
 \le C\rho_\lambda^2=o(\delta_\lambda),\qquad j_{\lambda,p}(\delta_\lambda t)=J(\log t).
\]
This proves \eqref{eq:transition-reduced-energy}.

At a critical scale the coordinate inverse gives a radial weak solution, and
rotational invariance makes it a full weak solution. If its negative part is
$u^-$ and $u=P_\tau+L_sy$, then $\ip{P_\tau}{u^-}_{H^1}=\int f_\tau u^-\ge0$
and $\norm{u^-}_{H^1}^2=-\ip u{u^-}_{H^1}$, so
$\norm{u^-}_{H^1}=O(\rho_\lambda)$; testing the equation with $u^-$ gives
\[
 \norm{u^-}_{H^1}^2\le
 C\bigl\{\norm{u^-}_{H^1}^{p-2}+\lambda\norm{u^-}_{H^1}^{q-2}\bigr\}
 \norm{u^-}_{H^1}^2,
\]
by the HLS inequality and the uniform $H^1$ bound on $u$.
Since $\rho_\lambda^{p-2}+\lambda\rho_\lambda^{q-2}=o(1)$,
$\norm{u^-}_{H^1}^2\le\tfrac12\norm{u^-}_{H^1}^2$ for large $\lambda$.
Thus $u^-=0$, and the positive resolvent gives $u>0$.

\emph{Identification of arbitrary concentrating solutions.}
For a high-peak sequence with $b^2k_n\sim\delta_{\lambda_n}$,
\eqref{eq:common-outer-mass} and Lemma \ref{lem:uniform-modulation} give
\[
 U_n=c_nP_{\tau_n}+w_n,\qquad w_n\in X_{\tau_n},\qquad
 |c_n-1|+|\log(\tau_n/(b^2k_n))|+\norm{w_n}_{H^1}=o(1).
\]
Choose a compact interval containing $\tau_n/\delta_{\lambda_n}$
in its interior for large $n$. In a chart at $\tau=\tau_n$, write
$U_1=U_n=P_\tau+L_sy_1$ with $y_1=(c_n-1,T_s^{-1}w_n)=o(1)$.
At this scale let $U_0=P_\tau+L_sy_0$ be the corrected profile with
$\norm{y_0}=O(\rho_\lambda)$. Both satisfy $H_y(s,y_i)=0$.
Along $y_\sigma=(1-\sigma)y_0+\sigma y_1$ the nonlocal Hessian
differs from that at $P_\tau$ by $o(1)$ in operator norm, uniformly
in $0\le\sigma\le1$, by the HLS inequality and $p>3$.
The local Hessian is small at $U_0$ by the ball estimate and at
$U_1$ by \eqref{eq:critical-local-form-small}. In fact, for $h\in H^1$,
\[
 \lambda_n\int |\Phi(s,y_\sigma)|^{q-2}h^2
 \le C\lambda_n\int (|U_0|^{q-2}+|U_1|^{q-2})h^2
 \le C\bigl(\delta_{\lambda_n}^{2(q-3)/q}+\epsilon_n\bigr)
 \norm h_{H^1}^2 .
\]
Since the chart is affine in $y$, the two endpoint estimates control
the local Hessian uniformly along the segment. Combining this bound
with the nonlocal estimate and using $\norm{y_1}=o(1)$, we obtain
\[
 \mathcal A_n=\int_0^1H_{yy}(s,y_\sigma)\dd\sigma
          =H_{yy}(s,0)+o(1)
\]
in operator norm. Since $\norm{H_{yy}(s,0)^{-1}}\le C$, we get
$\norm{\mathcal A_n^{-1}}\le2C$ for large $n$. Thus
$\norm{y_1-y_0}\le2C\norm{H_y(s,y_1)-H_y(s,y_0)}=0$,
so $J_s(s)=H_s(s,y_1)=0$. Only the $y$ variables enter the
inversion, so this argument also applies at zero scale curvature.

Each corrected profile has amplitude $1+o(1)$ and transverse
component $o_{H^1}(1)$. Lemma \ref{lem:uniform-modulation} therefore
excludes two distinct scales for the same centered solution, even
when the roots coalesce. A nonzero decaying radial solution has a
unique center, which gives injectivity up to translation.

At a simple limiting root the $C^2$ expansion gives
\[
 \partial_t^2j_{\lambda,p}(\delta_\lambda t)
 =2\pi b^2\delta_\lambda\Bigl(-\frac{4-q}2 t^{-(q-2)/2}
   +\frac{s_*\theta}{t^2}\Bigr)+o(\delta_\lambda).
\]
At a limiting root, $s_*\theta=t-t^{(6-q)/2}$, so
\[
 -\frac{4-q}2t^{-(q-2)/2}+\frac{s_*\theta}{t^2}
 =\frac1t\left(1-\frac{6-q}2t^{(4-q)/2}\right).
\]
At a simple root this is nonzero. Hence on a small fixed interval
about it the second derivative has constant sign and the first
derivative changes sign. Thus there is exactly one nearby critical scale.
\end{proof}

The next lemma quantifies the remainder in the reduced energy.
The derivative estimates will also be used in the second-order
expansion of Section~\ref{sec:second-order-transition}.

\begin{lemma}
\label{lem:transition-error-rate}
Let the parameters be as in Lemma \ref{lem:transition-reduction}.
Then the corrected energy satisfies
\begin{equation}\label{eq:transition-error-rate}
 \left\|j_{\lambda,p}(\delta_\lambda t)-C_{\lambda,p}
 -2\pi b^2\delta_\lambda\left(t-\frac{2t^{(6-q)/2}}{6-q}
                          -s_*\theta\log t\right)\right\|_{C^2(t)}
 \le C\delta_\lambda^{q-2}.
\end{equation}
The constant is uniform for $t$ in a fixed compact positive
interval and for $\theta$ in a fixed bounded nonnegative interval.
\end{lemma}
\begin{proof}
Put $L=1+|\log\delta_\lambda|$ and
$r_q=\min\{q-5/2,1\}$. Let $R$ denote the expression inside the
norm in \eqref{eq:transition-error-rate}. Separating the correction
from the trial energy as in Lemma~\ref{lem:transition-reduction}, we get
\begin{align*}
 \norm R_{C^2(t)}
 &\le\norm{j_{\lambda,p}(\delta_\lambda t)-E_{p,\lambda}(P_{\delta_\lambda t})}_{C^2(t)}
       +C\big(\delta_\lambda^{q-2}+\delta_\lambda^2L^2\big)\\
 &\le C\big(\rho_\lambda^2+\delta_\lambda^{q-2}+\delta_\lambda^2L^2\big),
       \qquad \rho_\lambda\le C\delta_\lambda^{r_q}L .
\end{align*}
Here $\delta_\lambda^{q-2}$ comes from the local term. Since
$2r_q-(q-2)=\min\{q-3,4-q\}>0$,
\[
 \frac{\rho_\lambda^2+\delta_\lambda^2L^2}{\delta_\lambda^{q-2}}
 \le C\big(\delta_\lambda^{\min\{q-3,4-q\}}+\delta_\lambda^{4-q}\big)L^2\to0.
\]
This proves \eqref{eq:transition-error-rate}.
\end{proof}

\subsection{The second-order expansion and its derivatives}
\label{sec:second-order-transition}

By Lemmas~\ref{lem:joint-no-neck} and~\ref{lem:transition-reduction},
every concentrating solution near the transition is represented by a
root of the reduced scalar equation. Define
\begin{align}
 \mathcal T_q&=4\pi b^q q^{q-3}\Gamma(3-q)<0,
       &\kappa_q&=-\frac{\mathcal T_q}{(6-q)d_q}>0,
                  \label{eq:second-order-constants}\\
 K_{\alpha,q}&=\frac{\kappa_q t_f^{q/2}}{s_*}>0,
       &\widehat H_\lambda&=H_\lambda+
                         K_{\alpha,q}\delta_\lambda^{q-2}.
                  \label{eq:corrected-transition-gap}
\end{align}
Although its definition uses $b$ and $d_q$, the constant $\kappa_q$
depends only on $q$: the powers $b^q$ cancel. The Gamma function in
\eqref{eq:second-order-constants} is evaluated at $3-q\in(-1,0)$,
where it is negative.

The following lemma computes the signed second tail term together with
its first two scale derivatives.

\begin{lemma}
\label{lem:second-local-tail}
For $3<q<4$ the projection in \eqref{eq:projected} satisfies, as $\tau\downarrow0$,
\begin{equation}\label{eq:second-local-tail}
 \int_{\R^3}P_\tau^q
   =q d_q\tau^{(6-q)/2}+\mathcal T_q\tau^{q/2}
                                      +o(\tau^{q/2}).
\end{equation}
The remainder is still $o(\tau^{q/2})$ after applying
$(\tau\partial_\tau)^j$ for $j=1,2$.
\end{lemma}

\begin{proof}
Write $D_\tau=\tau\partial_\tau$. In the original spatial variable $x$, set
\[
 a_\tau(x)=\tau^{-1/2}B_\tau(x)
       =\frac b{\sqrt{\tau^2+|x|^2}},\quad
 v_\tau(x)=\tau^{-1/2}P_\tau(x),\quad
 h_\tau=a_\tau-v_\tau.
\]
The source after division by $\sqrt\tau$ is
\[
 F_\tau(x)=\tau^{-1/2}f_\tau(x)
 =\tau^{-3}f_1(x/\tau),\qquad
 f_1(y)=3b(1+|y|^2)^{-5/2},\qquad
 \int f_1=4\pi b.
\]
With $H=G_0-G_1$ as in the proof of Lemma~\ref{lem:projection},
$h_\tau=H*F_\tau$. In particular
\begin{equation}\label{eq:outer-normalized-pointwise}
 0<v_\tau\le a_\tau,\qquad 0\le h_\tau\le b.
\end{equation}
Let $\mathcal A=-3-y\cdot\nabla$. For $j=0,1,2$,
\[
 D_\tau^jF_\tau(x)=\tau^{-3}(\mathcal A^jf_1)(x/\tau),
 \qquad |\mathcal A^jf_1|\le C_jf_1.
\]
Since the densities decay like $|y|^{-5}$, integration by parts
gives $\int\mathcal A^jf_1=0$ for $j=1,2$. Using
$\norm{D_\tau^jF_\tau}_1\le C_j$ and $H\in L^\infty$, we get
\begin{equation}\label{eq:outer-difference-derivatives}
 |D_\tau^jh_\tau(x)|\le C_j\qquad(j=0,1,2).
\end{equation}
Positivity of the resolvent kernel and the displayed source bounds
also give
\begin{equation}\label{eq:outer-profile-derivatives}
 |D_\tau^jv_\tau|\le C_jv_\tau\le C_ja_\tau,
 \qquad |D_\tau^ja_\tau|\le C_ja_\tau
 \qquad(j=0,1,2).
\end{equation}
Since $H$ is bounded and continuous and $\mathcal A^jf_1\in L^1$,
the dominated convergence theorem gives, for fixed $x\ne0$,
\[
 D_\tau^jh_\tau(x)
  =\int H(x-\tau y)\mathcal A^jf_1(y)\dd y
  \longrightarrow
  \begin{cases}4\pi bH(x),&j=0,\\0,&j=1,2.\end{cases}
\]
Since $a_\tau(x)\to b/|x|$ and its positive-order scale
derivatives tend to zero, we obtain
\begin{equation}\label{eq:outer-profile-limits}
 v_\tau(x)\longrightarrow b\frac{e^{-|x|}}{|x|},\qquad
 D_\tau^jv_\tau(x)\longrightarrow0\quad(j=1,2).
\end{equation}

Define the absolutely convergent difference integral
\[
 T(\tau)=\int_{\R^3}(v_\tau^q-a_\tau^q)\dd x.
\]
Although the separate limiting powers are not integrable at zero,
their difference is. More precisely, for $j=0,1,2$, the chain rule,
\eqref{eq:outer-difference-derivatives}, and
\eqref{eq:outer-profile-derivatives} give
\begin{equation}\label{eq:outer-difference-majorant}
 |D_\tau^j(v_\tau^q-a_\tau^q)(x)|\le C
 \begin{cases}
 |x|^{1-q},&0<|x|\le1,\\
 |x|^{-q},&|x|\ge1.
 \end{cases}
\end{equation}
For example, in the second derivative write
$D_\tau v_\tau=D_\tau a_\tau-D_\tau h_\tau$, and use
$|v_\tau^{q-2}-a_\tau^{q-2}|
 \le C a_\tau^{q-3}h_\tau$.
Each term is at most $Ca_\tau^{q-1}$ near zero.
Away from zero the simpler bound $Ca_\tau^q$ suffices.
Since $3<q<4$, we have
$\int_0^1 r^{3-q}\dd r+\int_1^\infty r^{2-q}\dd r<\infty$.
Thus \eqref{eq:outer-difference-majorant} allows us to differentiate $T$
twice and pass to the limit by the dominated convergence theorem. We get
\[
 T(\tau)\longrightarrow
 4\pi b^q\int_0^\infty r^{2-q}(e^{-qr}-1)\dd r
 =\mathcal T_q,\qquad
 D_\tau T(\tau)\longrightarrow0,\qquad
 D_\tau^2T(\tau)\longrightarrow0.
\]
For the constant, integration by parts yields
\[
 \int_0^\infty r^{2-q}(e^{-qr}-1)\dd r
   =\frac{q}{3-q}\int_0^\infty r^{3-q}e^{-qr}\dd r
   =q^{q-3}\Gamma(3-q).
\]
Both boundary terms vanish. Finally,
\[
 \int P_\tau^q-\int B_\tau^q=\tau^{q/2}T(\tau),
 \qquad \int B_\tau^q=q d_q\tau^{(6-q)/2}.
\]
Applying the product rule through two logarithmic derivatives
proves \eqref{eq:second-local-tail}.
\end{proof}

The second term of the reduced energy comes from the preceding tail
coefficient. The next proposition estimates the other contributions
through two scale derivatives.

\begin{proposition}
\label{prop:second-order-energy}
Let $\eta=\theta\delta_\lambda$ and $\tau=\delta_\lambda t$,
with $t$ in a fixed compact subinterval of $(0,\infty)$ and
$\theta$ in a fixed bounded nonnegative interval. Then
\begin{equation}\label{eq:second-order-energy}
 \begin{aligned}
 j_{\lambda,p}(\delta_\lambda t)
 &=C_{\lambda,p}+2\pi b^2\delta_\lambda
      \left(t-\frac{2t^{(6-q)/2}}{6-q}-s_*\theta\log t\right)\\
 &\quad+\frac{4\pi b^2\kappa_q}{q}\delta_\lambda^{q-2}t^{q/2}
       +o_{C^2(t)}(\delta_\lambda^{q-2}),
 \end{aligned}
\end{equation}
uniformly on those sets. Consequently,
\begin{align}
 \mathcal F_\lambda(t,\theta)
  &:=\frac{t}{2\pi b^2\delta_\lambda}
        \frac{\mathrm d}{\mathrm dt}j_{\lambda,p}(\delta_\lambda t)
       =t-t^{(6-q)/2}-s_*\theta+
             \kappa_q\delta_\lambda^{q-3}t^{q/2}
              +r_\lambda(t,\theta),
                    \label{eq:second-order-scale-equation}\\
 \sup_\theta\norm{r_\lambda(\cdot,\theta)}_{C^1(t)}
   &=o(\delta_\lambda^{q-3}).
                    \label{eq:second-order-scale-remainder}
\end{align}
\end{proposition}

\begin{proof}
The local part of the trial energy is $-\lambda\int P_\tau^q/q$.
Lemma \ref{lem:second-local-tail} and
$\lambda(6-q)d_q\delta_\lambda^{(4-q)/2}=4\pi b^2$
give its second term as
\[
 -\frac{\lambda}{q}\mathcal T_q(\delta_\lambda t)^{q/2}
  =-\frac{4\pi b^2\mathcal T_q}{q(6-q)d_q}
            \delta_\lambda^{q-2}t^{q/2}
  =\frac{4\pi b^2\kappa_q}{q}\delta_\lambda^{q-2}t^{q/2}.
\]
Since $D_\tau=t\partial_t$ on the given interval, the remainder
estimate holds uniformly through two $t$ derivatives.

For the massive and exponent remainders, the trial expansion in
the proof of Lemma~\ref{lem:transition-reduction} gives
\[
 \left\|E_{p,\lambda}(P_{\delta_\lambda t}) +\frac\lambda q\int P_{\delta_\lambda t}^q-C_{\lambda,p} -2\pi b^2\delta_\lambda(t-s_*\theta\log t)\right\|_{C^2(t)}
 \le C\delta_\lambda^2(1+|\log\delta_\lambda|)^2 =o(\delta_\lambda^{q-2}).
\]
Eliminating amplitude and transverse variables gives
\[
 \norm{j_{\lambda,p}(\delta_\lambda t)-E_{p,\lambda}(P_{\delta_\lambda t})}_{C^2(t)}
 \le C\rho_\lambda^2,
 \qquad
 \rho_\lambda\le C\delta_\lambda^{r_q}(1+|\log\delta_\lambda|),
\]
where $r_q=\min\{q-5/2,1\}$.
Since
\[
 2r_q-(q-2)=
 \begin{cases}q-3,&3<q\le7/2,\\4-q,&7/2\le q<4,\end{cases}
 \qquad
 \frac{\rho_\lambda^2}{\delta_\lambda^{q-2}}
 \le C\delta_\lambda^{2r_q-(q-2)}(1+|\log\delta_\lambda|)^2\to0,
\]
both $C^2$ errors are $o(\delta_\lambda^{q-2})$. This proves
\eqref{eq:second-order-energy}.
Differentiation and multiplication by $t$ give
\eqref{eq:second-order-scale-equation}--
\eqref{eq:second-order-scale-remainder}.
\end{proof}

The first correction in \eqref{eq:second-order-scale-equation} is
positive at $t_f$.

\subsubsection{Derivatives with respect to scale and exponent}

The following two lemmas give strict concavity in the scale and
strict monotonicity in the normalized exponent gap.
Fix compact intervals $I\Subset(0,\infty)$ and
$J\Subset(0,\infty)$ about $t_f$ and $\Theta_*$, respectively.
They will be reduced below. In this subsection write
$\ell=1+|\log\delta_\lambda|$ and
\[
 r=\min\{q-5/2,1\},\qquad \rho=C\delta_\lambda^r\ell.
\]
The constant $C$ is chosen large enough to bound the residual
and the correction on $I\times J$. All constants may depend on
these intervals and on the fixed $\alpha,q$. The relevant bounds are
\begin{equation}\label{eq:fold-error-budget}
 \frac{\rho^2}{\delta_\lambda}=O(\delta_\lambda^{2r-1}\ell^2)=o(1),\qquad
 \frac{\rho^2}{\delta_\lambda^{q-2}}
 =O(\delta_\lambda^{\min\{q-3,4-q\}}\ell^2)=o(1),\qquad
 \delta_\lambda\ell=O(\rho).
\end{equation}
The next lemma estimates the third scale derivative.

\begin{lemma}
\label{lem:third-scale-correction}
Let $\theta\in J$. Then the reduced energy satisfies, uniformly in $\theta$,
\begin{equation}\label{eq:third-scale-correction}
 \left\|j_{\lambda,p}(\delta_\lambda t)-E(P_{\delta_\lambda t})
                  \right\|_{C^3(I)}\le C\rho^2,
 \qquad p=\pc-\delta_\lambda\theta.
\end{equation}
Consequently,
\begin{equation}\label{eq:actual-strict-concavity-limit}
 \partial_t^2\mathcal F_\lambda(t,\theta)
       =-\frac{(6-q)(4-q)}{4}\,t^{-(q-2)/2}+o(1)
\end{equation}
uniformly on $I\times J$.
\end{lemma}

\begin{proof}
\emph{Uniform charts and residuals.}
Set $s=\log t$. We use the affine coordinates of Lemma
\ref{lem:transition-reduction}, displaying the dependence on $\theta$,
\[
 \Phi(s,y)=P_{\delta_\lambda e^s}+L_s y,
 \quad L_s(a,w)=aP_{\delta_\lambda e^s}+T_s w,\qquad
 H(s,\theta,y)=E_{\pc-\delta_\lambda\theta,\lambda}(\Phi(s,y)).
\]
The charts are independent of $\theta$. Their derivatives through
order three are uniformly bounded. In fact, the estimates at
\eqref{eq:projection-basic-bounds} control $D_\tau^jP_\tau$ in
$H^1$ for $0\le j\le4$. Since the Gram matrices of $P_\tau,D_\tau P_\tau$
are uniformly invertible, we can differentiate the orthogonal
projections onto $X_\tau$ three times.
A finite cover of $\log I$ gives the asserted charts and bounds.

Let $e(s,\theta)=H(s,\theta,0)$ and $d(s,\theta)=H_y(s,\theta,0)$.
The residual estimates extend to
\begin{equation}\label{eq:third-chart-residual}
 \max_{0\le j\le3}\|\partial_s^j d(s,\theta)\|\le C\rho.
\end{equation}
These are the bounds for $d$ in the proof of
Lemma~\ref{lem:transition-reduction}, now restricted to $I\times J$.
There the derivatives of the residual were taken at fixed physical
$x$ before rescaling, with $p,\lambda$ fixed.

\emph{Weighted estimates at the corrected profile.}
Since $y$ contains only the amplitude and transverse variables,
Lemma~\ref{lem:transition-reduction} gives $\norm{H_{yy}^{-1}}\le C$
and index one even at a double root. The correction satisfies
$H_y(s,\theta,y)=0$ and $\norm y\le C\rho$. Since $p,q>3$, $H$ is $C^3$
in $(s,y)$, so the implicit function theorem gives $C^2$ dependence
of $y$ on $s$ for fixed $\lambda,\theta$.
On this ball, the third derivative satisfies
\begin{equation}\label{eq:third-derivative-size}
 \|H_{yyy}\|\le C M_\lambda,
 \qquad M_\lambda=1+\lambda\bigl(\|P_\tau\|_q^{q-3}
                                           +\rho^{q-3}\bigr),
 \qquad M_\lambda\rho=o(1).
\end{equation}
The nonlocal bound follows from the HLS inequality and $p>3$.
For the local bound, we apply H\"older's inequality to
$\lambda\int|\Phi|^{q-3}|h_1h_2h_3|$.
In fact, we have $\|P_\tau\|_q=O(\delta_\lambda^{(6-q)/(2q)})$
and $\lambda=O(\delta_\lambda^{-(4-q)/2})$. The exponent of $\delta_\lambda$
in $\lambda\|P_\tau\|_q^{q-3}\rho$ is
$r+5/2-9/q>0$: it equals $q-9/q$ for $q\le7/2$
and $7/2-9/q$ otherwise. Also
$\lambda\rho^{q-2}\to0$, as proved in Lemma
\ref{lem:transition-reduction}.

We claim that, uniformly in the chart,
\begin{align}\label{eq:third-weighted-chart}
 \|H_{sy}(s,\theta,y)\|+\|H_{ssy}(s,\theta,y)\|&\le C\rho,
       &\|H_{syy}(s,\theta,y)\|&\le C,\notag\\
 |H_{sss}(s,\theta,y)-e_{sss}(s,\theta)
                       -d_{sss}(s,\theta)[y]|&\le C\rho^2.
\end{align}
With $P_{v,k}(x)=|x|^{v-k}(\operatorname{sgn}x)^k$ and
$P_{v,k}(0)=0$, the scalar estimate for $v>3$, $A>0$,
$|b_i|\le C_0 A$ and $k=1,2,3$ is
\begin{equation}\label{eq:third-weighted-power}
 \left|\left[P_{v,k}(A+h)-A^{v-k}
                -(v-k)A^{v-k-1}h\right]\prod_{i=1}^k b_i\right|
       \le C(A+|h|)^{v-2}|h|^2.
\end{equation}
Taylor's formula proves this when $|h|\le A/2$; otherwise
$A\le2|h|$ bounds all three terms. This proof also gives
\[
 |[P_{v,3}(A+h)-A^{v-3}]b_1b_2|
                    \le C(A+|h|)^{v-2}|h|.
\]
Use $A=P_\tau$ and the relative bounds for its first three
scale derivatives. The local remainders with at least one
profile derivative are controlled by
$C\lambda(\|P_\tau\|_q+\rho)^{q-2}$ times the appropriate
linear or quadratic power of $\|y\|$. This coefficient is bounded
and tends to zero. Terms with three chart increments are bounded
by $CM_\lambda\|y\|^3$, hence by $C\rho^2$.
In $H_{syy}$ the contribution containing a chart increment is
bounded by $CM_\lambda\rho$; the contribution containing
$\partial_sP_\tau$ has the preceding weighted bound.
In $H_{ssy}-d_{ss}$, two chart increments cost at most
$CM_\lambda\rho^2=O(\rho)$.
For the nonlocal term, apply \eqref{eq:third-weighted-power}
to each factor of its first three scale derivatives and pair
them using the bilinear HLS inequality in $L^{6/(3+\alpha)}$.
H\"older's inequality, with $6p/(3+\alpha)\le6$, then gives
uniform bounds for the resulting coefficients. The quadratic
part of the energy is estimated directly.
Together with \eqref{eq:third-chart-residual}, these computations
prove \eqref{eq:third-weighted-chart}. This proves the claim.

\emph{Stationary differentiation.}
Since $H_y=0$ and $H_{yy}$ is uniformly invertible,
$y_s=-H_{yy}^{-1}H_{ys}=O(\rho)$. For
$J(s,\theta)=H(s,\theta,y(s,\theta))$ we have
\[
 J_{ss}=H_{ss}+2H_{sy}[y_s]+H_{yy}[y_s,y_s].
\]
On differentiating, the coefficient of $2y_{ss}$ is
$H_{sy}+H_{yy}y_s=0$. We thus obtain
\[
 J_{sss}=H_{sss}+3H_{ssy}[y_s]
             +3H_{syy}[y_s,y_s]+H_{yyy}[y_s,y_s,y_s].
\]
Equations \eqref{eq:third-chart-residual}--
\eqref{eq:third-weighted-chart} imply
$|J_{sss}-e_{sss}|\le C\rho^2$. The bounds through order two
were proved in Lemma \ref{lem:transition-reduction}.
Since $t$ ranges in $I\Subset(0,\infty)$, this proves
\eqref{eq:third-scale-correction}.
The trial estimates \eqref{eq:local-integral-quantified} and
\eqref{eq:projection-uniform-mixed} hold through three
logarithmic derivatives. Thus the trial error after subtraction of
the leading expansion is $O_{C^3(I)}(\delta_\lambda^{q-2}+\delta_\lambda^2\ell^2)=o_{C^3(I)}(\delta_\lambda)$.
Finally $\mathcal F_\lambda=J_s/(2\pi b^2\delta_\lambda)$, whence
\[
 \partial_t^2\mathcal F_\lambda
       =\frac{J_{sss}-J_{ss}}{2\pi b^2\delta_\lambda t^2}.
\]
Since $\rho^2=o(\delta_\lambda)$, substitution of the leading trial
energy gives \eqref{eq:actual-strict-concavity-limit}.
\end{proof}

The next lemma estimates the derivative with respect to the rescaled exponent.

\begin{lemma}
\label{lem:transition-exponent-derivative}
Fix $\lambda$ sufficiently large. Then $\mathcal F_\lambda$ is $C^2$
on $I\times J$, and, uniformly there,
\begin{equation}\label{eq:transition-exponent-derivative}
 \partial_\theta\mathcal F_\lambda(t,\theta)=-s_*+o(1).
\end{equation}
\end{lemma}

\begin{proof}
The derivative in $\theta$ is taken at fixed $\lambda$, hence
at fixed $\delta_\lambda$. Since $\min J>0$, for each such $\lambda$,
$p=\pc-\delta_\lambda\theta$ stays strictly below $\pc$ and strictly
above three. We can therefore bound the logarithmic factors from
$p$ differentiation by comparing the resulting powers with slightly
larger and smaller subcritical powers. This gives joint $C^3$
regularity of $H$ in $(s,\theta,y)$. Since $H_{yy}$ is invertible,
the implicit function theorem applied to $H_y=0$ gives a $C^2$
correction. Stationarity gives $J_s=H_s$ and $J_\theta=H_\theta$
along this correction, so both first derivatives of $J$ are $C^2$.
Thus $J$ is $C^3$.

We claim that the scaled exponent derivatives of the nonlocal
functional through order three in $u$ are uniformly bounded on bounded
$H^1$ sets. Fix $a>0$ small enough that $p-a>3$ throughout the
parameter set. For $0<z\le1$, absorb $|\log z|$ into $z^{-a}$.
For $z\ge1$ and $0\le k\le3$,
\[
 \delta_\lambda z^{p-k}\log z
   \le \frac{2\delta_\lambda}{e(\pc-p)}z^{p+(\pc-p)/2-k}
   \le C_J z^{p+(\pc-p)/2-k}.
\]
Here $C_J$ may depend on $1/\min J$. All resulting powers, including $p-a$,
lie between three and $\pc$. The HLS and H\"older inequalities
therefore bound each differentiated factor and its product
with the other factor. This proves the claim.

In particular
$H_{\theta yy}$ and $H_{s\theta yy}$ are uniformly bounded on
$\|y\|\le C\rho$. The latter uses one profile or chart scale
derivative and at most three $u$ derivatives of the scaled
exponent derivative. The local term is independent of $p$, so its exponent derivative vanishes.

We claim that at $y=0$,
\begin{equation}\label{eq:mixed-residual-bound}
 \|d_\theta\|+\|d_{s\theta}\|\le C\delta_\lambda\ell.
\end{equation}
In rescaled variables we have
$0<\sqrt\tau P_\tau(\tau y)\le B(y)$ and
\[
 z^v|\log z|\le C B(y)^v(1+|\log B(y)|)
       \quad(0<z\le B(y)),
\]
uniformly for the positive exponents in question. Choose
$m=p-\sigma>\max\{3,2+\alpha\}$ as in the proof of
\eqref{eq:projection-uniform-mixed}. The factors $B^p(1+|\log B|)$
and $B^{p-1}(1+|\log B|)$ are bounded by $CB^m$ and $CB^{m-1}$,
respectively. Since
\[
 (I_\alpha*B^m)B^{m-1}\lesssim (1+|y|)^{\alpha-m-2}
 \quad\text{and}\quad m>2+\alpha,
\]
this majorant belongs to $L^{6/5}$. The exponent derivative of
$\tau^\eta$ costs at most $|\log\tau|$ before multiplication by
$\delta_\lambda$. A scale derivative preserves the bounds by the relative
estimates at \eqref{eq:projection-basic-bounds}. Pairing with
$L_s$ and its first derivative gives a bound
$C\delta_\lambda\tau^\eta(1+|\log\tau|)$, proving \eqref{eq:mixed-residual-bound}. This proves the claim.

The boundedness of $H_{\theta yy}$, stationarity and the inverse
bound give $\|y_\theta\|\le C(\delta_\lambda\ell+\rho)=O(\rho)$.
Taylor expansion of $H_{s\theta}$ at $y=0$ now yields
\[
 |H_{s\theta}(s,\theta,y)-e_{s\theta}(s,\theta)|
          \le C\delta_\lambda\ell\rho+C\rho^2\le C\rho^2.
\]
Together with $H_{sy}=O(\rho)$, the exact identity
$J_{s\theta}=H_{s\theta}+H_{sy}[y_\theta]$ proves
\begin{equation}\label{eq:mixed-correction-bound}
 |J_{s\theta}-e_{s\theta}|\le C\rho^2=o(\delta_\lambda).
\end{equation}

For $e_{s\theta}$, differentiate the nonlocal energy
$-D_p(P_\tau)/(2p)$.
Use \eqref{eq:projection-uniform-mixed}, with
$c(p)=b\int W_p$, $c(\pc)=4\pi b^2$ and $|c'(p)|\le C$.
The leading energy term is $-\tau^\eta D_p(B)/(2p)$.
After one $s$ derivative and one $\theta$ derivative it equals
\[
 -\partial_\theta\left(\frac{\eta\tau^\eta D_p(B)}{2p}\right)
       =-\frac{\delta_\lambda D_*}{2\pc}+O(\delta_\lambda^2\ell^2).
\]
The projection correction $\tau^{1+\eta}c(p)$ contributes
$O(\delta_\lambda\tau\ell)$, and the remainder contributes
$O(\delta_\lambda\tau^2\ell)$ by the displayed mixed estimate.
Thus $e_{s\theta}=-2\pi b^2\delta_\lambda s_*+o(\delta_\lambda)$.
Equation \eqref{eq:mixed-correction-bound} and
$\mathcal F_\lambda=J_s/(2\pi b^2\delta_\lambda)$ complete the proof.
\end{proof}

\subsubsection{Identification for bounded coefficients}

For $\lambda$ in a fixed compact subset of $(0,\infty)$, we now
identify every family with diverging maxima.

\begin{corollary}
\label{cor:fixed-high-exhaustion}
Under the hypotheses of Theorem \ref{thm:fixed-coefficient-AB},
put $\eta_n=\pc-p_n$. Then $\eta_n>0$ eventually and
\begin{equation}\label{eq:fixed-high-universal-rate}
 \frac{k_n}{\eta_n}\longrightarrow\frac{s_*}{b^2},\qquad
 H_n\sqrt{\eta_n}\longrightarrow\frac b{\sqrt{s_*}},\qquad
 \norm{U_n-P_{b^2k_n}}_{H^1}\longrightarrow0.
\end{equation}
For $\lambda\in K$ and all sufficiently small $\eta=\pc-p>0$
there is a centered concentrating solution $B_{\lambda,p}$ with
scale $\tau\simeq s_*\eta$ uniformly in $\lambda$. This solution has
Morse index one and is nondegenerate modulo translations. Moreover,
$U_n=B_{\lambda_n,p_n}$ for all sufficiently large $n$.
\end{corollary}
\begin{proof}
By \eqref{eq:fixed-coefficient-AB}, $z_n(r)\le C/(1+r)$, so we
may apply Proposition~\ref{prop:q-above-three-outer}.
In particular, \eqref{eq:q-above-three-outer-limit} gives
\begin{equation}\label{eq:fixed-high-mass-limit}
 k_n\norm{z_n}_2^2\longrightarrow 2\pi b^4.
\end{equation}
By \eqref{eq:nonlocal-peak-normalization} and the $L^q$ convergence
in Theorem~\ref{thm:fixed-coefficient-AB},
\[
 \frac{\beta_n}{k_n}\norm{z_n}_q^q
 =\lambda_n k_n^{1-a_{p_n}(q-2)}\norm{z_n}_q^q
 \le C_K k_n^{1-a_{p_n}(q-2)}\longrightarrow0 ,
\]
since $\lambda_n\in K$, $k_n\to0$ and
$1-a_{p_n}(q-2)\to(4-q)/2>0$. Dividing
\eqref{eq:nonlocal-normalized-balance} by $k_n$ and using
$D_{p_n}(z_n)\to D_*$, we obtain
\[
 \frac{\eta_n}{k_n}\longrightarrow
          \frac{4\pi\pc b^4}{D_*}=\frac{b^2}{s_*}>0.
\]
In particular $\eta_n>0$ eventually and $b^2k_n/\eta_n\to s_*$.
Since $a_{p_n}-1/2=\eta_n/[2(p_n-1)]$,
\[
 \sqrt{k_n}U_n(0)=k_n^{1/2-a_{p_n}}
 =\exp\left(\frac{\eta_n|\log k_n|}{2(p_n-1)}\right)\to1.
\]
Using $W=B_{b^2}$ and \eqref{eq:projection-basic-bounds}, we obtain
\[
 \norm{\nabla(U_n-P_{b^2k_n})}_2
 \le k_n^{1/2-a_{p_n}}\norm{\nabla(z_n-W)}_2
    +|k_n^{1/2-a_{p_n}}-1|\norm{\nabla W}_2+O(\sqrt{k_n})\to0.
\]
Moreover,
\[
 \norm{U_n}_2^2
       =k_n^{2-2a_{p_n}}(k_n\norm{z_n}_2^2)=O(k_n),\qquad
 \norm{P_{b^2k_n}}_2^2=O(k_n).
\]
This proves the last assertion in
\eqref{eq:fixed-high-universal-rate}.

For the construction we use the reduction of
Lemmas~\ref{lem:transverse}--\ref{lem:C2-correction} and Theorem~\ref{thm:C2-reduction}.
For $\lambda\in K$, let $\tau=\eta s$ and $J=[s_*/2,2s_*]$. We use the amplitude and
transverse coordinates from the proof of
Lemma~\ref{lem:transition-reduction}, with reference scale
$\eta$. The gap in Proposition~\ref{prop:HLS-gap} and
\eqref{eq:projection-basic-bounds} give an invertible block of index
one. In fact, since $\tau^\eta\to1$, the rescaled nonlocal block
converges as in that proof. The local Hessian has form norm at most
$C_K\norm{P_\tau}_q^{q-2}=o(1)$.

Uniformly for $s\in J$, the residual and its first two $s$ derivatives
are $O_K(\eta(1+|\log\eta|))$ in $H^{-1}$. For the nonlocal term
use the profile and exponent comparisons in the proof of
Lemma~\ref{lem:transition-reduction} with $\tau=\eta s$.
For the local term use
$\norm{P_\tau^{q-1}}_{6/5}\lesssim\tau^{(q-1)/2}
+\tau^{(6-q)/2}(1+|\log\tau|)$, obtained by splitting at radii
$\tau$ and one. Both powers exceed one, and relative differentiation
preserves the bound. Thus the contraction and stationary differentiation
in the proof of Lemma~\ref{lem:transition-reduction} give an energy
correction $O_{C^2(J)}(\eta^2(1+|\log\eta|)^2)$. Since
$\lambda\int P_{\eta s}^q=O_{C^2(J)}(\eta^{(6-q)/2})=o_{C^2(J)}(\eta)$,
\eqref{eq:projection-uniform-mixed} and the norm expansion preceding
it yield
\[
 j_{\lambda,p}(\eta s)=C_{\eta,p}
  +2\pi b^2\eta(s-s_*\log s)+o_{C^2(J)}(\eta),\qquad
 C_{\eta,p}=\frac{D_*}{2}-\frac{\eta^\eta D_p(B)}{2p}.
\]
Since $1-s_*/s$ changes sign at $s_*$ and $s_*/s^2>0$ on $J$,
the reduced derivative is strictly increasing and has a unique zero
with $1-s_*/s=o(1)$, hence $s\to s_*$. Testing with the negative part
as in Lemma~\ref{lem:transition-reduction} gives a positive solution.
By local $L^6$ convergence to $B$ after rescaling,
$0<c\le\sqrt{\eta s}\,\norm{B_{\lambda,p}}_\infty$, so $\norm{B_{\lambda,p}}_\infty\to\infty$.

For the given sequence, \eqref{eq:fixed-high-universal-rate} and
Lemma~\ref{lem:uniform-modulation} yield a scale $\eta_ns_n$ with
$s_n\to s_*$ and coordinates $y_1=o(1)$. Let $y_0$ be the correction
at this scale. Write $H_n$ for the action in these coordinates and
$y(r)=y_0+r(y_1-y_0)$. The local Hessian is bounded along the
segment by $C_K(\norm{P_{\eta_ns_n}}_q+o(1))^{q-2}=o(1)$.
By the HLS inequality the nonlocal Hessian varies by $o(1)$. Thus
\[
 A_n:=\int_0^1(H_n)_{yy}(s_n,y(r))\dd r
     =(H_n)_{yy}(s_n,0)+o(1),\qquad \norm{A_n^{-1}}\le C .
\]
Since $A_n(y_1-y_0)=(H_n)_y(s_n,y_1)-(H_n)_y(s_n,y_0)=0$,
we have $y_1=y_0$. Uniqueness of the critical scale identifies
the solution. The positive reduced curvature and the invertible
block of index one give radial index one and trivial radial kernel.
Remark~\ref{rem:angular-comparison} gives the full index and kernel.
\end{proof}

\subsection{Reduction on the logarithmic scale}
\label{subsec:cubic-count}

At $q=3$ we use $d_\lambda=(4b^2\lambda^2\ell_\lambda^2)^{-1}$.
To differentiate the reduced action three times, we replace
$|u|^3$ by $u^3$ in the local term and set
\[
 \widetilde E(u)=\frac12\norm u_{H^1}^2-\frac1{2p}D_p(u)
 -\frac{\lambda}{3}\int u^3,\qquad
 \widetilde E^{(j)}(u)=E_{p,\lambda}^{(j)}(u)
 \quad(u>0,\ j=0,1,2).
\]

We use two reference scales, $a=d_\lambda$ and, when
$0<\eta=o(d_\lambda)$, $a=\eta$. For either scale the coefficient of
the cubic term is determined by $\chi_a=b\lambda\sqrt a\log(1/a)$.

\begin{lemma}\label{lem:cubic-reduction}
Let $q=3$, $0<a\le d_\lambda$, $\tau=at$ and $\eta=a\vartheta$.
Fix a compact interval $I\Subset(0,\infty)$ and $C>0$.
If $t\in I$, $0\le\vartheta\le C$ and $\lambda$ is sufficiently
large, then the amplitude and transverse equations for $\widetilde E$
have a unique solution in $\norm y\le C_0a(1+|\log a|+\lambda)$
for a sufficiently large fixed $C_0$. In the coordinates of
Lemma~\ref{lem:transition-reduction}
the reduced action $j_{\lambda,p}$ of $\widetilde E$ satisfies
\begin{equation}\label{eq:cubic-reduced-energy}
 \frac{j_{\lambda,p}(at)-C_{a,p}}{2\pi b^2 a}
 =t-s_*\vartheta\log t-\frac23\chi_a t^{3/2}
   +O_{C^3(I)}(\ell_\lambda^{-1}),
\end{equation}
where $C_{a,p}=D_*/2-a^\eta D_p(B)/(2p)$. The reduced equation
$\mathcal F_a(t,\vartheta)=0$, with
\[
 \mathcal F_a(t,\vartheta)=\frac{t}{2\pi b^2a}\frac{\dd}{\dd t}
                              j_{\lambda,p}(at),
\]
has the expansion
\begin{equation}\label{eq:cubic-scalar}
 \mathcal F_a=t-\chi_a t^{3/2}-s_*\vartheta+O_{C^2(I)}(\ell_\lambda^{-1}),
 \qquad \partial_\vartheta\mathcal F_a=-s_*+o(1).
\end{equation}
The first estimate is uniform for $0\le\vartheta\le C$, the second
for $\vartheta$ in compact subintervals of $(0,C]$.
For $a=d_\lambda$, with $\ell_\lambda$, $\mathcal L_\lambda$ and $\mathcal A_\alpha$ as in
Theorem~\ref{thm:exact-count-main}, the following sharper expansion holds uniformly
for $t\in I$ and $0\le\vartheta\le C$,
\[
 \mathcal F_{d_\lambda}(t,\vartheta)
 =t-\left(1+\frac{2\mathcal L_\lambda+\mathcal A_\alpha}{2\ell_\lambda}\right)t^{3/2}
    -s_*\vartheta+\frac{t^{3/2}}{2\ell_\lambda}\log\frac{9t}{4}
    +O(\ell_\lambda^{-2}) .
\]

For fixed $a,\lambda,p$, distinct roots in $I$ give distinct positive
solutions up to translation. Conversely, let $U_n$ be additional
solutions with $\lambda_n\to\infty$. If $0<a\le d_{\lambda_n}$,
$\eta_n\lesssim a$ and $b^2k_n\sim a$, where $a$ may depend on $n$,
then there exist
$I\Subset(0,\infty)$ and $C>0$ independent of $n$ such that, for
all large $n$, the centered solution $U_n$ is the corrected profile
at a root satisfying
\[
 \mathcal F_a(t,\eta_n/a)=0,\qquad t\in\operatorname{int}I,\quad
 0\le\eta_n/a\le C,\qquad at\simeq b^2k_n.
\]
\end{lemma}

\begin{proof}
\noindent \textit{Step 1. We estimate the cubic term and its scale derivatives
uniformly for $0<a\le d_\lambda$.}
Put $\rho_a=a(1+|\log a|+\lambda)$.
The monotonicity of
$\sqrt a(1+|\log a|)$ near zero gives
\[
 \lambda\sqrt a\le\lambda\sqrt{d_\lambda}=\frac{1}{2b\ell_\lambda},
 \qquad \sqrt a(1+|\log a|)\lesssim\sqrt{d_\lambda}\ell_\lambda\lesssim\lambda^{-1}.
\]
Since $\lambda\rho_a=(\lambda\sqrt a)(\rho_a/\sqrt a)$ and
$\rho_a/\sqrt a=\sqrt a(1+|\log a|)+\lambda\sqrt a$, it follows that
\begin{equation}\label{eq:cubic-budget}
 \chi_a\lesssim1,\qquad
 \frac{\rho_a}{\sqrt a}\lesssim\frac1\lambda+\frac1{\ell_\lambda}\lesssim \ell_\lambda^{-1},
 \qquad \lambda\rho_a+\frac{\rho_a^2}{a}\lesssim \ell_\lambda^{-2}.
\end{equation}
Since $\tau=at\sim a$, \eqref{eq:power-bound} with exponents $3$
and $12/5$ yields
\begin{align*}
 \lambda\norm{P_\tau}_3
 &\lesssim\lambda\sqrt a(1+|\log a|)^{1/3}
 \lesssim\lambda\sqrt{d_\lambda}\ell_\lambda^{1/3}\lesssim \ell_\lambda^{-2/3},\\
 \max_{0\le j\le3}\norm{D_\tau^j(P_\tau^2)}_{6/5}
 &\lesssim\norm{P_\tau}_{12/5}^2\lesssim a .
\end{align*}
The second line uses $|D_\tau^jP_\tau|\lesssim P_\tau$ at fixed $x$.

\noindent \textit{Step 2. We solve the amplitude and transverse equations by
a contraction argument.}
Put $s=\log t$. With $L_s$ as in Lemma \ref{lem:transition-reduction},
write
\[
 \Phi(s,y)=P_{at}+L_sy,\quad
 H(s,\vartheta,y)=\widetilde E(\Phi(s,y)),\quad
 e(s,\vartheta)=H(s,\vartheta,0).
\]
The nonlocal residual estimate in the proof of
Lemma~\ref{lem:transition-reduction} applies with $\tau=at$.
In fact, $0\le\eta\le Ca$ and $|1-\tau^\eta|\le\eta|\log\tau|$.
Together with Step~1 it gives
\[
 \max_{0\le j\le3}\norm{\partial_s^j H_y(s,\vartheta,0)}
 \lesssim\tau+\eta(1+|\log\tau|)+\lambda\tau\lesssim\rho_a .
\]
For $u=\Phi(s,y)$, $\norm y\le C_0\rho_a$, the cubic part of the
Hessian satisfies
\[
 2\lambda\left|\int u h^2\right|
 \le 2\lambda\norm u_3\norm h_3^2
 \lesssim (\ell_\lambda^{-2/3}+\lambda C_0\rho_a)\norm h_{H^1}^2 .
\]
Thus the gap argument of Lemma \ref{lem:transition-reduction}
gives, for $A=H_{yy}(s,\vartheta,0)$,
\[
 \norm{A^{-1}}\lesssim1,\qquad \ind A=1,\qquad
 \sup_{\norm y\le C_0\rho_a}\norm{H_{yy}(s,\vartheta,y)-A}
 \lesssim C_0(1+\lambda)\rho_a=o(1).
\]
For $\mathcal K(y)=y-A^{-1}H_y(s,\vartheta,y)$ it follows that
\[
 \norm{\mathcal K(0)}\le C_0\rho_a/2,\qquad
 \sup_{\norm y\le C_0\rho_a}\norm{\mathcal K'(y)}\le1/2
\]
for $C_0$ large and then $\lambda$ large. Thus
$\norm{\mathcal K(y)}\le(C_0\rho_a+\norm y)/2\le C_0\rho_a$ on the ball.
The contraction mapping theorem gives a unique fixed point $y=y(s,\vartheta)$,
equivalently $H_y=0$.
On overlapping charts the correction belongs to the same space
$\Span\{P_\tau\}\oplus X_\tau$. The coordinate changes and their
inverses are uniformly bounded. Both corrections thus lie in a
common ball of radius $C_1\rho_a$, where the same contraction
estimate holds after increasing $\lambda$. They coincide, so the
reduced action is independent of the chart.

\noindent \textit{Step 3. We estimate the effect of the correction on the
action and its first three derivatives with respect to $t$.}
For $h=L_sy$ the cubic remainder is
\[
 -\frac\lambda3\int\{(P_\tau+h)^3-P_\tau^3-3P_\tau^2h\}
      =-\lambda\int P_\tau h^2-\frac\lambda3\int h^3 .
\]
At fixed $y$, each of its first three $s$ derivatives is bounded by
$C\lambda(\norm{P_\tau}_3+\norm y)\norm y^2$, since
$\norm{\partial_s^j h}_{H^1}\lesssim\norm y$ for $j\le3$.
One or two $y$ derivatives remove one or two powers of $\norm y$.
For the nonlocal part one uses the weighted power estimate
\eqref{eq:third-weighted-power} with $v=p$. In particular, if
$0\le j\le3$ and $r_\alpha=6/(3+\alpha)$, then
\[
 \norm{|u|^{p-j}h_1\cdots h_j}_{r_\alpha}
 \le\norm u_{pr_\alpha}^{p-j}\prod_{i=1}^j\norm{h_i}_{pr_\alpha},
 \qquad 2<pr_\alpha\le6 .
\]
Thus the nonlocal bounds in the proof of \eqref{eq:third-weighted-chart}
hold here including at $p=\pc$. The cubic polynomial above supplies
all local terms. We obtain
\begin{align*}
 \max_{0\le j\le3}
 \bigl|\partial_s^j H(s,\vartheta,y)-\partial_s^j e(s,\vartheta)\bigr|
 &\lesssim \rho_a\norm y+\norm y^2\lesssim\rho_a^2,\\
 \norm{H_{sy}}+\norm{H_{ssy}}&\lesssim\rho_a,\qquad
 \norm{H_{syy}}\lesssim1,\qquad \norm{H_{yyy}}\lesssim1+\lambda .
\end{align*}
Since $p>3$ and the local term is a polynomial, the chart energy
is $C^3$ in $(s,y)$ for fixed $p,\lambda$, including $p=\pc$.
Thus $y$ is $C^2$ in $s$ by the implicit function theorem and
$y_s=-H_{yy}^{-1}H_{ys}=O(\rho_a)$. Differentiating
$H_y=0$ gives $H_{ys}+H_{yy}y_s=0$, so the terms containing
$y_{ss}$ cancel. For
$J(s,\vartheta)=j_{\lambda,p}(ae^s)=H(s,\vartheta,y(s,\vartheta))$,
\[
 J_s =H_s,\quad J_{ss}=H_{ss}+H_{sy}[y_s], \quad J_{sss} =H_{sss}+3H_{ssy}[y_s]+3H_{syy}[y_s,y_s]
 +H_{yyy}[y_s,y_s,y_s].
\]
Since $(1+\lambda)\rho_a^3\lesssim\rho_a^2$ and $\partial_s=t\partial_t$,
\begin{equation}\label{eq:cubic-correction-size}
 \norm{j_{\lambda,p}(at)-\widetilde E(P_{at})}_{C^3(I)}
 \lesssim \rho_a^2\lesssim a\ell_\lambda^{-2}.
\end{equation}

\noindent \textit{Step 4. We derive the expansion of the reduced action and
the estimates for $\mathcal F_a$ and $\partial_\vartheta\mathcal F_a$.}
Using \eqref{eq:projection-uniform-mixed} and the expansion of
$\norm{P_\tau}_{H^1}^2$ preceding it, we obtain, through three
$t$ derivatives,
\begin{align*}
 \tfrac12\norm{P_\tau}_{H^1}^2-\tfrac1{2p}D_p(P_\tau)-C_{a,p}
 &=-2\pi b^2\tau+\tau^{1+\eta}c(p)
   -\frac{a^\eta D_p(B)}{2p}(t^\eta-1)+O(a^2)\\
 &=2\pi b^2 a(t-s_*\vartheta\log t)+O(a^2(1+|\log a|)^2).
\end{align*}
Here $c(p)=4\pi b^2+O(\eta)$, $t^\eta=1+\eta\log t+O_{C^3(I)}(\eta^2)$
and $D_*/(2\pc)=2\pi b^2s_*$. By Lemma \ref{lem:sq-projected-tail},
\[
 \begin{aligned}
 -\frac{\lambda}{6\pi b^2a}\norm{P_{at}}_3^3
 &=-\frac23 b\lambda\sqrt a\,t^{3/2}\bigl(\log(1/a)-\log t\bigr)
       +O_{C^3(I)}(\lambda\sqrt a)\\
 &=-\frac23\chi_a t^{3/2}+O_{C^3(I)}(\ell_\lambda^{-1}).
 \end{aligned}
\]
Combining these formulas with \eqref{eq:cubic-correction-size}
proves \eqref{eq:cubic-reduced-energy}. Applying $t\partial_t$ gives
the first expansion in \eqref{eq:cubic-scalar}.

For the exponent derivative fix $0<\vartheta_1\le\vartheta\le\vartheta_2$.
At fixed $a,\lambda$ we have $\partial_\vartheta=-a\partial_p$.
For $z\ge1$ and $0\le j\le3$,
\[
 a z^{p-j}\log z
 \le \frac{2}{\exp(1)\vartheta_1}z^{(p+\pc)/2-j}.
\]
On $(0,1)$ a fixed loss in the power suffices since $p$ stays above
three. Thus the proof of Lemma~\ref{lem:transition-exponent-derivative}
applies with $\delta$ replaced by $a$, giving
\[
 \norm{H_{y\vartheta}(s,\vartheta,0)}
 +\norm{H_{sy\vartheta}(s,\vartheta,0)}
 \lesssim a(1+|\log a|),\qquad
 \norm{H_{yy\vartheta}}+\norm{H_{syy\vartheta}}\lesssim1 .
\]
The cubic term is independent of $p$. By Taylor's formula,
\[
 |H_{s\vartheta}(s,\vartheta,y)-e_{s\vartheta}(s,\vartheta)|
 \lesssim a(1+|\log a|)\norm y+\norm y^2=O(\rho_a^2).
\]
Similarly $\norm{H_{y\vartheta}(s,\vartheta,y)}\lesssim\rho_a$. Hence
\[
 y_\vartheta=-H_{yy}^{-1}H_{y\vartheta}=O(\rho_a),\qquad
 J_{s\vartheta}-e_{s\vartheta}
 =H_{s\vartheta}-e_{s\vartheta}+H_{sy}[y_\vartheta]=O(\rho_a^2).
\]
Differentiating \eqref{eq:projection-uniform-mixed} at fixed $a,\lambda$ gives
\[
 e_{s\vartheta}
 =-\partial_\vartheta\left(\frac{\eta\tau^\eta D_p(B)}{2p}\right)
      +O(a^2(1+|\log a|))
 =-\frac{aD_*}{2\pc}+o(a).
\]
Thus $\partial_\vartheta\mathcal F_a=J_{s\vartheta}/(2\pi b^2a)=-s_*+o(1)$.
On these positive $\vartheta$ intervals $3<p<\pc$, so $H$ is
jointly $C^3$ and the implicit function theorem gives $y\in C^2$.
The identity $J_s=H_s$ yields joint $C^2$ regularity of $\mathcal F_a$.
At $\vartheta=0$ the scale estimates follow from Steps~1--3 and
the trial expansion with $p=\pc$ fixed.

\noindent \textit{Step 5. We compute the constant in the cubic integral
and refine the scale equation at $a=d_\lambda$.}
For $D_\tau=\tau\partial_\tau$ put
\[
 \mathcal I(\tau)=\frac{\norm{P_\tau}_3^3}{4\pi b^3\tau^{3/2}} .
\]
We claim that
\[
 \mathcal I(\tau)=\log(1/\tau)+\log(2/3)-1-\gamma_E+O(\tau),
 \qquad D_\tau \mathcal I(\tau)=-1+O(\tau).
\]
Use $a_\tau=B_\tau/\sqrt\tau$, $v_\tau=P_\tau/\sqrt\tau$ and
$h_\tau=a_\tau-v_\tau$ as in the proof of Lemma~\ref{lem:second-local-tail}.
These profiles are independent of $q$. In radial coordinates,
\[
 \mathcal I(\tau)=\int_0^1\frac{r^2\dd r}{(r^2+\tau^2)^{3/2}}
 +\frac1{b^3}\int_0^\infty r^2
       \bigl(v_\tau^3-\mathbf1_{\{r<1\}}a_\tau^3\bigr)\dd r .
\]
The first integral equals
\[
 \log\frac{1+\sqrt{1+\tau^2}}{\tau}-\frac1{\sqrt{1+\tau^2}}
 =\log(1/\tau)+\log2-1+O(\tau^2).
\]
Applying $D_\tau$ to this integral gives $-(1+\tau^2)^{-3/2}$.

For the second integral let $a_0=b/r$, $v_0=be^{-r}/r$ and
$h_0=a_0-v_0=4\pi bH$, where $H=G_0-G_1$.
The formula $4\pi H(x)=\int_0^1 e^{-s|x|}\dd s$ shows that $H$ is
Lipschitz. Recall that $f_1(y)=3b(1+|y|^2)^{-5/2}$ and
$\mathcal A=-3-y\cdot\nabla$. Since $\int f_1=4\pi b$ and
$\int\mathcal A f_1=0$, the representation preceding
\eqref{eq:outer-profile-limits} gives
\begin{align*}
 h_\tau(x)-h_0(x)&=\int [H(x-\tau y)-H(x)]f_1(y)\dd y,\\
 D_\tau h_\tau(x)&=\int [H(x-\tau y)-H(x)]\mathcal A f_1(y)\dd y .
\end{align*}
By the Lipschitz bound and the finite first moments,
\[
 \norm{h_\tau-h_0}_\infty+\norm{D_\tau h_\tau}_\infty
 \le C\tau\int |y|(f_1+|\mathcal A f_1|)\dd y\le C\tau.
\]
Since $a_\tau=b/\sqrt{r^2+\tau^2}$,
\[
 |a_\tau-a_0|+|D_\tau a_\tau|
 =\frac{b\tau^2}{r\sqrt{r^2+\tau^2}(r+\sqrt{r^2+\tau^2})}
  +\frac{b\tau^2}{(r^2+\tau^2)^{3/2}}
 \le C\min\{r^{-1},\tau^2r^{-3}\}.
\]

For $0<r<1$ use
$v_\tau^3-a_\tau^3=-3a_\tau^2h_\tau+3a_\tau h_\tau^2-h_\tau^3$.
Since $0\le h_\tau,h_0\le b$ and $a_\tau\le a_0$, terms containing
$h_\tau-h_0$ or $D_\tau h_\tau$ are bounded by $C\tau r^{-2}$.
Those containing $a_\tau-a_0$ or $D_\tau a_\tau$ are bounded by
$Cr^{-1}\min\{r^{-1},\tau^2r^{-3}\}$. Thus
\[
 r^2\bigl(|v_\tau^3-a_\tau^3-v_0^3+a_0^3|
            +|D_\tau(v_\tau^3-a_\tau^3)|\bigr)
 \le C\bigl(\tau+\min\{1,\tau^2/r^2\}\bigr).
\]
Splitting the integral at $r=\tau$ gives an $O(\tau)$ bound.
For $r\ge1$, $|v_\tau-v_0|+|D_\tau v_\tau|\le C\tau$, and
$\int_1^\infty r^2 v_\tau^2\dd r\le M(P_\tau)/(4\pi\tau)\le C$
by \eqref{eq:mass-leading}. Consequently
\[
 \int_1^\infty r^2\bigl(|v_\tau^3-v_0^3|+|D_\tau(v_\tau^3)|\bigr)\dd r
 \le C\tau\int_1^\infty r^2(v_\tau^2+v_0^2)\dd r\le C\tau .
\]
Differentiation under the integral for each $\tau>0$ follows from
the relative derivative bounds \eqref{eq:outer-profile-derivatives}
and the decay estimate of Lemma~\ref{lem:projection}, locally uniformly
in $\tau$. The second integral, including the factor $b^{-3}$, therefore
has derivative $O(\tau)$ with respect to $\log\tau$ and differs by $O(\tau)$ from
\[
 \int_0^\infty\frac{e^{-3r}-\mathbf1_{\{r<1\}}}{r}\dd r
 =\lim_{s\downarrow0}\left(3^{-s}\Gamma(s)-\frac1s\right)
 =-\gamma_E-\log3 .
\]
Here the subtraction cancels the singularity at zero, so the dominated
convergence theorem applies to the difference multiplied by $r^s$ for
$0<s<1$. This proves the claim.

Now take $a=d_\lambda$. Since $b\lambda\sqrt a=1/(2\ell_\lambda)$,
\eqref{eq:cubic-correction-size} and the first expansion in Step~4 give
\[
 \frac{j_{\lambda,p}(at)-C_{a,p}}{2\pi b^2a}
 =t-s_*\vartheta\log t-\frac{t^{3/2}}{3\ell_\lambda}\mathcal I(at)
    +O_{C^1(I)}(\ell_\lambda^{-2}).
\]
In fact, after division by $2\pi b^2a$, the error in Step~4 is
$O(a(1+|\log a|)^2)=O(\lambda^{-2})$, while the correction
in \eqref{eq:cubic-correction-size} is $O(\ell_\lambda^{-2})$, both in $C^1(I)$.
Applying $t\partial_t$ and using the two estimates just proved, we get
\begin{align*}
 \mathcal F_{d_\lambda}(t,\vartheta)
 &=t-s_*\vartheta-\frac{t^{3/2}}{2\ell_\lambda}
       \left(\mathcal I(at)+\frac23 t\partial_t \mathcal I(at)\right)+O(\ell_\lambda^{-2}),\\
 \mathcal I(at)+\frac23 t\partial_t \mathcal I(at)
 &=2\ell_\lambda+2\mathcal L_\lambda+2\log(2b)-\log t+\log(2/3)-\gamma_E-\frac53+O(a)\\
 &=2\ell_\lambda+2\mathcal L_\lambda+\mathcal A_\alpha-\log(9t/4)+O(a).
\end{align*}
This proves the refined expansion uniformly on the stated parameter set.

\noindent \textit{Step 6. We identify the roots with the positive
solution classes at the prescribed scale.}
At a root, $H_y=0$ and $H_s=2\pi b^2a\mathcal F_a=0$.
The coordinate inverse and radial symmetry give
\[
 -\Delta u+u=(I_\alpha*|u|^p)|u|^{p-2}u+\lambda u^2,\qquad
 u=P_\tau+L_sy .
\]
For $u^-=\max\{-u,0\}$ we have
$\ip{P_\tau}{u^-}_{H^1}=\int f_\tau u^-\ge0$. Hence
\begin{align*}
 \norm{u^-}_{H^1}^2
 &=-\ip{u}{u^-}_{H^1}\le\norm{L_sy}_{H^1}\norm{u^-}_{H^1},\\
 \norm{u^-}_{H^1}^2+\lambda\int (u^-)^3
 &=\int(I_\alpha*|u|^p)(u^-)^p\lesssim\norm{u^-}_{H^1}^p .
\end{align*}
The second line follows by testing with $-u^-$ and applying HLS.
If $u^-\ne0$, division by $\norm{u^-}_{H^1}^2$ gives
$1\le C\norm{u^-}_{H^1}^{p-2}\le C'\rho_a^{p-2}\to0$ since $p>3$,
a contradiction. Thus $u\ge0$. Since $\norm{P_\tau}_{H^1}$ stays
bounded away from zero and $\norm{L_sy}_{H^1}=o(1)$, $u\not\equiv0$.
Hence $G_1>0$ gives $u>0$.

By Lemma \ref{lem:uniform-modulation}, a centered profile of this
form cannot occur at two distinct roots. Conversely, center $U_n$
and choose $0<m<M$ and $C>0$ so that the associated scale $a$ satisfies
\[
 m\le b^2k_n/a\le M,\qquad 0\le\eta_n/a\le C
\]
for all large $n$. Theorems \ref{thm:small-q-main} and
\ref{thm:critical-global-bubble} give
$\norm{U_n-P_{b^2k_n}}_{H^1}\to0$.
By Lemma \ref{lem:uniform-modulation},
\[
 U_n=c_nP_{\tau_n}+w_n,\quad w_n\in X_{\tau_n},\quad
 |c_n-1|+|\log(\tau_n/(b^2k_n))|+\norm{w_n}_{H^1}=o(1).
\]
Take $I=[m/2,2M]$. Then $t_n=\tau_n/a\in\operatorname{int}I$
eventually. In a chart at $s_n=\log t_n$ set
$y_1=(c_n-1,T_{s_n}^{-1}w_n)=o(1)$, so that
$U_n=P_{\tau_n}+L_{s_n}y_1$. Let $y_0$ be the correction constructed
at $(t_n,\eta_n/a)$ and $y_\sigma=(1-\sigma)y_0+\sigma y_1$.
Both endpoints satisfy
$H_y=0$. The nonlocal Hessian varies by $o(1)$ by HLS.
For the cubic term, write $u_i=\Phi(s_n,y_i)$. Step~1 and
\eqref{eq:cubic-budget} give $\lambda_n\norm{u_0}_3\lesssim \ell_{\lambda_n}^{-2/3}$.
Since $u_1=U_n$, the form estimate
\eqref{eq:critical-local-form-small} applies at the other endpoint.
By linearity in the profile, for $0\le\sigma\le1$,
\[
 2\lambda_n\left|\int\Phi(s_n,y_\sigma)h^2\right|
 \le C\bigl(\ell_{\lambda_n}^{-2/3}+\epsilon_n\bigr)\norm h_{H^1}^2 .
\]
Consequently
\[
 0=H_y(y_1)-H_y(y_0)
  =\left(\int_0^1H_{yy}(y_\sigma)\dd\sigma\right)(y_1-y_0)
  =(A+o(1))(y_1-y_0)
\]
in the fixed chart, with the error in operator norm. Uniform
invertibility gives $y_1=y_0$. Since $U_n$ is a solution, $H_s=0$
as well. Thus $\mathcal F_{a}(t_n,\eta_n/a)=0$.
\end{proof}

\subsection{Reduction at prescribed height}\label{sec:invert}
\label{sec:green}
Let $2<q<3$. We use $k,h,t$ from
\eqref{eq:nonlocal-peak-normalization} and \eqref{eq:scales}, and the
family $y_t$ of Proposition~\ref{prop:outer}. The limiting relation
$\eta/k=e_0(t)+o(1)$ in Lemma~\ref{lem:limit} is necessary for
concentration. To count solutions we need a converse with uniqueness.
We prescribe the height in the inner problem by imposing $z(0)=1$.
The inner limit satisfies $\lim_{r\to\infty}rW(r)=b^2$, which fixes
the exterior boundary value $y_t(0)=b^2$. The
linearized equations are then considered with zero variation at
the origin on both scales. The first condition removes the dilation
mode. For the second, invertibility follows from
Lemma~\ref{lem:pos} and Proposition~\ref{prop:outer}.

Choose a nonnegative smooth radial function $\chi\not\equiv0$ supported
in a small ball about zero such that
\begin{equation}\label{eq:pair}
 \int_{\R^3}\chi Z_W\dd x\ne0,\qquad
 Z_W(r)=\tfrac12 W(r)+rW'(r).
\end{equation}
This is possible since $Z_W(0)=1/2$. For the moment let $k,t,e$ be
independent and put
\begin{equation}\label{eq:box}
 0<k<k_0,\qquad t\in J=[0,T],\qquad |e|\le M_0,\qquad
 p=\pc-ke,\qquad M_0>1+\max_J|e_0|.
\end{equation}
The auxiliary equation allows $e<0$, corresponding to $p>\pc$.
In this range we work directly with exponentially decaying profiles
and the integral equation below. We solve for $z$ and a real number
$\sigma$ in
\begin{equation}\label{eq:aux}
 -\Delta z+k^2z=F_p(z)+t k^{4-q}z^{q-1}+\sigma\chi,\qquad z(0)=1 .
\end{equation}

Set
\[
 \mu(r)=\frac{r}{1+r},\qquad
 w(r)=(1+r)e^{kr}z(r),\qquad Z_k[w](r)=\frac{e^{-kr}w(r)}{1+r}.
\]
Here $w\in X$ and we work on open sets $0<m_0< w<m_1$
with bounds uniform in \eqref{eq:box}.
Writing $r z(r)=\mu(r)e^{-kr}w(r)$ in the radial Green formula gives
\begin{equation}\label{eq:system}
 w=\cA_{k,p}(w)+t\cB_k(w)+\sigma\cC_k,\qquad w(0)=1,
\end{equation}
where, with $\Phi$ as in \eqref{eq:Phi},
\begin{align}
 K_k(r,l)&=k^{-1}\Phi(kr,kl),\qquad K_0(r,l)=\min(r,l),\notag\\
 \cA_{k,p}(w)(r)
 &=\int_0^\infty \frac{K_k(r,l)}{\mu(r)}
               \,l e^{kl} F_p(Z_k[w])(l)\dd l,\label{eq:Aop}\\
 \cC_k(r)&=\int_0^\infty\frac{K_k(r,l)}{\mu(r)}
                          \,l e^{kl}\chi(l)\dd l,\notag\\
 \cB_k(w)(r)&=\frac1{\mu(r)}
   \int_0^\infty \Phi(kr,S) S^{2-q}e^{-(q-2)S}
            \mu(S/k)^{q-1}w(S/k)^{q-1}\dd S .\label{eq:Bop}
\end{align}
At $r=0$ all quotients are understood by continuity.
In \eqref{eq:Bop} the change of variable $S=kl$ cancels the
coefficient $k^{4-q}$ exactly. Conversely a solution of
\eqref{eq:system} with positive lower bound gives a regular positive
$H^1$ solution of \eqref{eq:aux} by the Green formula. At the origin
the equation for $rz$ gives $(rz)''=O(r)$ and hence $z'(0)=0$.

Let $w_*(r)=(1+r)W(r)$. The approximate solution is
\begin{equation}\label{eq:approx}
 \wapp(r)=w_*(r)+v_t(kr)-b^2 .
\end{equation}
Since $w_*(\infty)=b^2$ and $v_t(0)=b^2$, one has $\wapp(0)=1$.
It has a uniform positive lower bound for $0\le t\le\tc$ by
\eqref{eq:B}. This persists on $J$ after decreasing $T$.
We choose $m_0,m_1$ so that a fixed uniform neighborhood of
\eqref{eq:approx} lies in the indicated set.
We estimate the two integral operators near $\wapp$.
Write $\Eul=k\partial_k$. The notation $o_2(1)$ means convergence to
zero uniformly in $t,e$ together with all derivatives of order at most
two in $\Eul,\partial_t,\partial_e$, in the norm of the space indicated.
The variables held fixed in $\Eul$ are $r,t,e$ unless stated otherwise.

\begin{lemma}\label{lem:ops}
For fixed $k>0$, the maps $\cA_{k,p}$ and $\cB_k$ are smooth on
the indicated positive neighborhood in $X$, and their derivatives
with respect to $w$ are compact operators on $X$.
Their derivatives through order three in $\Eul,\partial_t,\partial_e$
and $w$ are uniformly bounded on the above neighborhood, including
mixed derivatives. As $k\downarrow0$,
\begin{equation}\label{eq:err}
 \cA_{k,p}(\wapp)=w_*+o_2(1),\qquad
 \cB_k(\wapp)=\cB(v_t)(k\,\cdot)+o_2(1)
 \quad\text{in }X .
\end{equation}
\end{lemma}
\begin{proof}
\textit{Step 1. For $0\le j\le3$, the explicit kernel gives}
\begin{equation}\label{eq:Ker}
 |\Eul^j K_k(r,l)|\le C_j\min(r,l),\qquad
 \frac{|\Eul^j K_k(r,l)|}{\mu(r)}\le C_j(1+l).
\end{equation}
To see uniform convergence for fixed $l>0$, write
$H(x)=(1-e^{-2x})/(2x)$, $H(0)=1$. By \eqref{eq:Phi},
\[
 \frac{K_k(r,l)}{\mu(r)}=
 \begin{cases}
  (1+r)H(kr)e^{-2k(l-r)},&0<r\le l,\\
  l(1+1/r)H(kl),&r\ge l.
 \end{cases}
\]
For $r\le l$ both $kr$ and $k(l-r)$ lie in $[0,kl]$.
For $r\ge l$ the factor $l(1+1/r)$ is at most $1+l$.
Smoothness of $H$ at zero therefore gives
\[
 \left\|\frac{K_k(\cdot,l)-K_0(\cdot,l)}{\mu}\right\|_X
 +\sum_{j=1}^3\left\|\frac{\Eul^j K_k(\cdot,l)}{\mu}\right\|_X
 \longrightarrow0 .
\]
Since $\chi$ has compact support, the same estimates hold for $\cC_k$.

Choose $\max(3,1+\alpha)<p_0<\inf p$ in \eqref{eq:box}, decreasing $k_0$ as needed.
We claim that for $\norm{\xi_i}_X\le1$ and $i+j+m\le3$,
\begin{equation}\label{eq:hartbound}
 \left|\Eul^i\partial_e^j D_w^m
  \big[e^{kl}F_p(Z_k[w])(l)\big][\xi_1,\ldots,\xi_m]\right|
 \le C(1+l)^{-(p_0+2-\alpha)} .
\end{equation}
Inside the convolution, each derivative of $Z_k[w](x)^p$
is bounded by a constant times
\[
 (1+|x|)^{-p} e^{-pk|x|}
       (1+k|x|+\log(1+|x|))^3
 \le C(1+|x|)^{-p_0}.
\]
Derivatives in $w$ use $|\xi_i/w|\le m_0^{-1}$. Outside the
convolution the exponential is $e^{-(p-2)kl}$ and the corresponding
bound is $C(1+l)^{1-p_0}$. Applying the potential estimate in
\eqref{eq:source} gives \eqref{eq:hartbound}. This proves the claim.

Since $p_0+2-\alpha>3$, the product with $l(1+l)$ is integrable.
At each fixed radius,
$\wapp\to w_*$ with all positive order parameter derivatives tending
to zero through order two by \eqref{eq:Bder}. Newton's formula gives
$\cA_{0,\pc}(w_*)=w_*$. Thus the dominated convergence theorem, first in the potential
and then in \eqref{eq:Aop}, gives the first limit in \eqref{eq:err}.

\textit{Step 2. To differentiate \eqref{eq:Bop} for a fixed $w\in X$, first
use $S=kl$ and integrate in $l$.} The resulting integrand is
\[
 k^{3-q}\frac{\Phi(kr,kl)}{\mu(r)}
      l^{2-q} e^{-(q-2)kl}\mu(l)^{q-1}w(l)^{q-1}.
\]
For $0\le j\le3$ one has
\[
 |(R\partial_R+S\partial_S)^j\Phi(R,S)|
 \le C_j\min(R,S,1),\qquad
 \frac{\min(kr,S,1)}{\mu(r)}\le1+k .
\]
Since simultaneous dilation preserves the ordering of $R$ and $S$,
\eqref{eq:Phi} gives the first inequality on each side of $R=S$.
After differentiation and return to $S$, an integrable bound is
$C(1+S)^3 S^{2-q}e^{-(q-2)S}$. In particular spatial derivatives of $w$
are never required. These majorants also justify continuity of the
derivatives for fixed positive $k$. Compactness of both $w$ derivatives
follows by equicontinuity on $[0,\infty]$ using the dominated convergence theorem
in the kernel variable, with \eqref{eq:Ker}--\eqref{eq:hartbound}
for the Hartree term.

\textit{Step 3. For the special input \eqref{eq:approx}, put}
\[
 g_k(S)=S^{2-q}e^{-(q-2)S}
  \{\mu(S/k)[w_*(S/k)+v_t(S)-b^2]\}^{q-1},\qquad
 g(S)=S^{2-q}e^{-(q-2)S}v_t(S)^{q-1}.
\]
At fixed $S>0$ the difference $g_k-g$ and all its derivatives
through order two in $\Eul,\partial_t$ tend to zero uniformly in $t$.
Since the Euler derivatives of $\mu$ relative to $\mu$ are bounded
and $w_*$ is smooth with bounded Euler derivatives, the differences
and their derivatives are bounded by $C S^{2-q}e^{-(q-2)S}$.
Thus they tend to zero in the norm
\[
 \int_0^\infty (1+S^2)|f(S)|\dd S+\sup_{S>0}S^2|f(S)|.
\]
For the supremum use uniform convergence on compact subintervals
and the same majorant at the two ends.
For $J_f(R)=\int_0^\infty\Phi(R,S)f(S)\dd S$ one has
\[
 J_f'(R)=\int_R^\infty e^{-2(S-R)} f(S)\dd S,\qquad
 J_f''(R)=2J_f'(R)-f(R).
\]
In particular, writing $D_R=R\partial_R$,
\[
 \norm{D_R J_f}_\infty\le\int_0^\infty S|f(S)|\dd S,\quad
 \norm{D_R^2 J_f}_\infty
 \le\int_0^\infty(S+2S^2)|f(S)|\dd S
 +\sup_{R>0}R^2|f(R)|.
\]
Thus $D_R^j J_{g_k-g}\to0$ uniformly for $0\le j\le2$, also
after the parameter derivatives of total order at most $2-j$.
The term $-f(R)$ accounts for the change of formula at $R=S$.
Since $J_{g_k}(0)=0$ and both $J_{g_k}'$ and $Rg_k(R)$ are bounded,
$J_{g_k}/R$ and its first two Euler derivatives are uniformly bounded.
The same estimates hold after the needed
parameter derivatives. Now
\[
 \cB_k(\wapp)(r)=(1+k/R)J_{g_k}(R),\qquad R=kr.
\]
Here $\Eul$ at fixed $r$ acts as $\Eul$ at fixed $R$ plus
$R\partial_R$. This proves the second limit in \eqref{eq:err}.
\end{proof}

By \eqref{eq:B}, \eqref{eq:approx} and Lemma~\ref{lem:ops}, the
residual of \eqref{eq:system} at $(\wapp,0)$ is $o_2(1)$ in $X\times\R$.
The extra unknown $\sigma$ in \eqref{eq:aux} removes the obstruction
from dilations of the critical bubble. The next estimate is uniform
as the inner and outer radii separate.

\begin{lemma}\label{lem:inverse}
For all sufficiently small $k$ the map on $X\times\R$ defined by
\[
 (\xi,\zeta)\longmapsto
 \left(\xi-\cA_{k,p}'(\wapp)\xi-t\cB_k'(\wapp)\xi-\zeta\cC_k,\ \xi(0)\right)
\]
is invertible with uniformly bounded inverse for the parameters
in \eqref{eq:box}.
\end{lemma}
\begin{proof}
For each $k>0$ the map is a compact perturbation of the identity
by Lemma~\ref{lem:ops}. If the uniform lower bound fails, take
$k_n\to0$, $t_n\to t\in J$, and
$\norm{\xi_n}_X+|\zeta_n|=1$ with images tending to zero and
$\zeta_n\to\zeta$. Denote the two derivatives by $\cA_n',\cB_n'$.

\textit{Step 1. On bounded intervals of $r$ one has
$|\cB_n'\xi_n(r)|\le C k_n(1+r)$ by $\Phi(kr,S)\le kr$.}
The family $\cA_n'\xi_n$ is relatively compact in $X$. In fact, in
\eqref{eq:Aop} replacing $K_{k_n}$ by $K_0$ costs $o(1)$ in $X$ by
\eqref{eq:Ker} and \eqref{eq:hartbound}. With the fixed kernel the
outputs are equicontinuous on $[0,\infty]$ by the integrable bound.
Thus a subsequence of $\xi_n$ converges locally uniformly to a
bounded continuous function $\xi$ with $\xi(0)=0$.
The derivative of the nonlocal source is
\[
 F_p'(z)\phi=(p-1)(I_\alpha*z^p)z^{p-2}\phi
                 +p z^{p-1}(I_\alpha*(z^{p-1}\phi)).
\]
Put $\phi_n=Z_{k_n}[\xi_n]$ and $\phi(r)=\xi(r)/(1+r)$.
The profiles $Z_{k_n}[\wapp_n]$ and $\phi_n$ converge locally
uniformly to $W$ and $\phi$, respectively. Both are bounded in
absolute value by $C/(1+r)$. The inputs to the two convolutions
above are therefore bounded by $C(1+r)^{-p_0}$. Splitting each
integral at a large radius gives local convergence of the potentials.
By \eqref{eq:Ker} and \eqref{eq:hartbound}, the limit of
$\cA_n'\xi_n$ in $X$ is the function
\[
 r\longmapsto\int_0^\infty
 \frac{\min(r,l)}{\mu(r)}\,l\big(F_{\pc}'(W)\phi\big)(l)\dd l .
\]
In fact, the integrable majorant is $Cl(1+l)^{-(p_0+1-\alpha)}$,
independent of $r$. Since $\cC_{k_n}\to\cC_0$ in $X$ and the local
term tends to zero on bounded intervals, the limiting equation
at every finite $r$ is
\[
 \xi(r)=\int_0^\infty\frac{\min(r,l)}{\mu(r)}\,l
       \big(F_{\pc}'(W)\phi+\zeta\chi\big)(l)\dd l .
\]
The right side has a finite limit as $r\to\infty$, so $\xi\in X$.
Dividing by $1+r$ gives Newton's representation of
\[
 -\Delta\phi-F_{\pc}'(W)\phi=\zeta\chi .
\]
The source is bounded and decays as in \eqref{eq:hartbound}, so
$\phi\in D^{1,2}$. In fact, the radial Newton formula gives
$|\phi'(r)|\lesssim\min(r,r^{-2})$ and $\phi(r)=O(r^{-1})$ at infinity.
Pairing with $Z_W$ gives
\[
 \zeta\int\chi Z_W
 =\int\nabla\phi\cdot\nabla Z_W-\int (F_{\pc}'(W)\phi)Z_W=0
\]
by symmetry and the differentiated dilation identity. Since
$\int\chi Z_W\ne0$ by \eqref{eq:pair}, we have $\zeta=0$.
Thus $\phi$ belongs to the radial kernel, which is $\Span\{Z_W\}$
by Proposition~\ref{prop:HLS-gap} after dilation
(see also Li, Liu, Tang and Xu~\cite[Theorem~1.4]{LLTX}).
Since $\phi(0)=\xi(0)=0$ and $Z_W(0)=1/2$,
the coefficient of $Z_W$ vanishes. Hence $\phi=\xi=0$, and we obtain
\begin{equation}\label{eq:innerzero}
 \norm{\cA_n'\xi_n}_X+|\zeta_n|\longrightarrow0.
\end{equation}

\textit{Step 2. We exclude a nonzero limit on the exterior scale.}
By the first component of the linearized equation, \eqref{eq:innerzero}
and the uniform bound on $\cC_{k_n}$,
\[
 \xi_n-t_n\cB_n'\xi_n
 =\cA_n'\xi_n+\zeta_n\cC_{k_n}+o_X(1)=o_X(1).
\]
On compact subintervals of $0<R<\infty$ the functions
$(\cB_n'\xi_n)(R/k_n)$ are equicontinuous by \eqref{eq:Bop}, since
$\mu(R/k_n)^{-1}=1+k_n/R$ there. Along a subsequence
$\xi_n(R/k_n)\to v(R)$ locally uniformly. For each $S>0$,
$\wapp_n(S/k_n)\to v_t(S)$. The dominated convergence theorem gives
\[
 v(R)=t(q-1)\int_0^\infty\Phi(R,S)S^{2-q}e^{-(q-2)S}v_t(S)^{q-2} v(S)\dd S .
\]
The right side extends continuously to $[0,\infty]$ with value zero
at zero. Thus $v\in X$ and $(I-t\cB'(v_t))v=0$.
Since $I-t\cB'(v_t)$ is invertible on $J$ by the continuation in
Proposition~\ref{prop:outer}, $v=0$. Thus $\xi_n(S/k_n)\to0$ for $S>0$.
Since $\norm{\xi_n}_X\le1$ and $2<q<3$, the dominated convergence theorem gives
\[
 \norm{\cB_n'\xi_n}_X\le C\int_0^\infty S^{2-q}e^{-(q-2)S}
                                 |\xi_n(S/k_n)|\dd S\longrightarrow0 .
\]
Since $(t_n)$ is bounded, we get
$1=\norm{\xi_n}_X+|\zeta_n|\le |t_n|\norm{\cB_n'\xi_n}_X+o(1)\to0$,
a contradiction. Thus the maps are uniformly bounded below.
Since their Fredholm index is zero, they are also onto.
\end{proof}

\begin{proposition}\label{prop:forced}
There are $k_0,\epsilon>0$ such that for \eqref{eq:box} the system
\eqref{eq:system} has exactly one solution with
$\norm{w-\wapp}_X+|\sigma|<\epsilon$. It satisfies
\begin{equation}\label{eq:correct}
 w=\wapp+o_2(1),\qquad \sigma=o_2(1).
\end{equation}
If $\lambda_n\to\infty$, $3\le p_n\le\pc$ and $U_n$ are centered
positive solutions distinct from $G_{\lambda_n,p_n}$, then, for all
large $n$, their normalized profiles are represented by this family
with $(k,t,e)=(k_n,t_n,\eta_n/k_n)$ and $\sigma=0$.
\end{proposition}
\begin{proof}
Write $\mathcal F$ for the left sides minus the right sides of
\eqref{eq:system}, including the evaluation at zero. Let
$\mathcal H(x)=\mathcal F((\wapp,0)+x)$ for $x\in X\times\R$ and
$L=D_x\mathcal H(0)$. By Lemmas~\ref{lem:ops} and~\ref{lem:inverse},
$\mathcal H(0)=o_2(1)$ and $\norm{L^{-1}}\le C$. On a fixed ball
where the profile remains in $(m_0,m_1)$, the second derivative
in $x$ is uniformly bounded, say by $C_1$. Reduce the radius
$\epsilon$ so that $CC_1\epsilon\le1/2$. For $k$ small,
\[
 \norm{L^{-1}\mathcal H(0)}<\epsilon/2,\qquad
 \sup_{\norm x\le\epsilon}\norm{I-L^{-1}\mathcal H_x(x)}
 \le CC_1\epsilon\le1/2 .
\]
For $\norm x\le\epsilon$, the map $x\mapsto x-L^{-1}\mathcal H(x)$
has Lipschitz constant at most $1/2$ and image in the same ball.
At its unique fixed point,
$\norm x\le2\norm{L^{-1}\mathcal H(0)}=o(1)$ and
$\norm{\mathcal H_x(x)^{-1}}\le2\norm{L^{-1}}\le2C$.
For fixed $k>0$ use the implicit function theorem in $(\log k,t,e)$.
At the ends of $J$ we use the continuation in Proposition~\ref{prop:outer}.
For $D_i,D_j$ among
$\Eul,\partial_t,\partial_e$, differentiation at the zero gives
\[
 \mathcal H_x D_i x=-\mathcal H_i,\qquad
 \mathcal H_x D_iD_j x
 =-\mathcal H_{ij}-\mathcal H_{ix}D_jx-\mathcal H_{jx}D_ix
 -\mathcal H_{xx}[D_ix,D_jx].
\]
The subscripts on $\mathcal H$ denote partial derivatives at fixed
$x$. By \eqref{eq:Bder}, the derivatives of $\wapp$ up to order two
are uniformly bounded in $X$. By the chain rule and Lemma~\ref{lem:ops},
$\mathcal H_{ix}$ and $\mathcal H_{ijx}$ are uniformly bounded.
The latter involves at most two parameter derivatives of $\wapp$.
Consequently,
\[
 \norm{\mathcal H_i(x)}+\norm{\mathcal H_{ij}(x)}
 \le \norm{\mathcal H_i(0)}+\norm{\mathcal H_{ij}(0)}+C\norm x=o(1).
\]
The two identities above now give first $D_ix=o(1)$ and then
$D_iD_jx=o(1)$, proving \eqref{eq:correct}.

For the converse, Theorem~\ref{thm:small-q-main} and
Proposition~\ref{prop:window} give $k_n\to0$ and bounded sequences
$t_n,e_n=\eta_n/k_n$. From any subsequence extract one with
$t_n\to t$, $e_n\to e$. By Lemma~\ref{lem:limit} and
Proposition~\ref{prop:outer}, after further extraction,
\[
 0\le t\le\tc<T,\qquad e=e_0(t),\qquad
 y_n\to y_t\quad\text{locally uniformly on }(0,\infty).
\]
Since $M_0>1+\max_J|e_0|$, these parameters lie in \eqref{eq:box}
for all large $n$ along the subsequence.
Let $w_n(r)=(1+r)e^{k_n r}z_n(r)$. Initially \eqref{eq:sharp} only
bounds this by $C_\gamma e^{(1-\gamma)k_n r}$. Fix $p_0$ as in
Lemma~\ref{lem:ops} and choose $\gamma<1$ so close to one that
$(q-1)\gamma>1$ and $(p_0-1)\gamma>1$. Then \eqref{eq:sharp} and the
potential estimate used in \eqref{eq:source} give
\[
 e^{k_n l} F_{p_n}(z_n)(l)
 \le C(1+l)^{-(p_0+2-\alpha)}
           e^{-((p_0-1)\gamma-1)k_n l}.
\]
Put
$F_n(l)=e^{k_nl}F_{p_n}(z_n)(l)$ and $F_*(l)=F_{\pc}(W)(l)$.
By \eqref{eq:Aop} and the Newton representation for $W$,
\begin{align*}
 \norm{\cA_{k_n,p_n}(w_n)-w_*}_X
 &\le C\int_0^\infty l(1+l)|F_n(l)-F_*(l)|\dd l\\
 &\quad+\int_0^\infty lF_*(l)
    \left\|\frac{K_{k_n}(\cdot,l)-K_0(\cdot,l)}{\mu}\right\|_X\dd l
 \longrightarrow0 .
\end{align*}
Here the left side denotes the integral in \eqref{eq:Aop}, which
is defined even before we know that $w_n\in X$.
Since $p_0>1+\alpha$, both integrands have the integrable majorant
$Cl(1+l)^{\alpha-p_0-1}$. The limit follows from local
convergence of the sources and the kernel convergence in
Lemma~\ref{lem:ops}.
For the local integral use
\[
 \mu(S/k_n) w_n(S/k_n)=e^S y_n(S)\ \longrightarrow\ v_t(S)
 \qquad(S>0).
\]
Set
\[
 g_n(S)=S^{2-q}e^{-(q-2)S}\big(e^S y_n(S)\big)^{q-1},
 \qquad g(S)=S^{2-q}e^{-(q-2)S}v_t(S)^{q-1}.
\]
Since $g_n(S)\le CS^{2-q}e^{-((q-1)\gamma-1)S}$ and $2-q>-1$,
$g_n\to g$ in $L^1(0,\infty)$. For $R=k_n r>0$ one has
$1/\mu(r)=1+k_n/R$ and $\Phi(R,S)\le\min(R,1)$.
The Green integrals extend continuously to $r=0$ and $r=\infty$
by the dominated convergence theorem, so the representation gives $w_n\in X$.
In particular, \eqref{eq:Bop} gives the estimate on the entire
half-line
\[
 \norm{\cB_{k_n}(w_n)-\cB(v_t)(k_n\,\cdot)}_X
 \le (1+k_n)\norm{g_n-g}_{L^1(0,\infty)}
        +k_n\norm g_{L^1(0,\infty)}\longrightarrow0 .
\]
The radial Green formula with $\sigma=0$ and \eqref{eq:B} therefore
give
\[
 \norm{w_n-w_*-v_{t_n}(k_n\,\cdot)+b^2}_X
 \le o(1)+|t_n-t|\norm{\cB(v_t)}_X+\norm{v_t-v_{t_n}}_X\to0 .
\]
Every subsequence has a further subsequence with these properties.
Thus the whole sequence eventually lies in \eqref{eq:box} and in the
fixed uniqueness ball, proving the converse.
\end{proof}

It remains to determine when the auxiliary source vanishes.
For the solution $z=Z_k[w]$ obtained in Proposition~\ref{prop:forced}
we introduce the rescaled profile
\[
 \widehat y_k(R)=e^{-R}\mu(R/k)w(R/k),\qquad R>0.
\]
The dependence of $\widehat y_k$ on $t$ and $e$ is implicit.

\begin{lemma}\label{lem:scalar}
For all sufficiently small $k$ and $t\in J$, there is a unique
$e=\mathcal E(k,t)$ in \eqref{eq:box} such that $\sigma=0$. Moreover
\begin{equation}\label{eq:E}
 \mathcal E(k,t)=e_0(t)+o_2(1)
\end{equation}
with derivatives in $\Eul,\partial_t$.
\end{lemma}
\begin{proof}
Pair \eqref{eq:aux} with $Z_z=z/2+r z'$. For
$z_\ell(x)=\ell^{1/2}z(\ell x)$ the scaling laws are
\[
 \norm{\nabla z_\ell}_2^2=\norm{\nabla z}_2^2,\qquad
 \norm{z_\ell}_m^m=\ell^{m/2-3}\norm z_m^m\quad(m=2,q),\qquad
 D_p(z_\ell)=\ell^{-\eta}D_p(z).
\]
Since $\partial_\ell z_\ell|_{\ell=1}=Z_z$, differentiation gives
\[
 \int\nabla z\cdot\nabla Z_z =0,\quad \int zZ_z =-\norm z_2^2, \qquad \int F_p(z)Z_z
 =-\frac{\eta}{2p}D_p(z),\quad \int z^{q-1}Z_z =-c_q\norm z_q^q .
\]
Substitution yields
\begin{equation}\label{eq:forcedP}
 \sigma\int_{\R^3}\chi Z_z\dd x
 =-k^2\norm z_2^2+\frac{\eta}{2p}D_p(z)+c_q t k^{4-q}\norm z_q^q .
\end{equation}
For each fixed $k>0$ the Green formula gives exponential decay
of $z$ and its radial derivative. This justifies both the test and
differentiation under the integral even when $e<0$. Integration
by parts against $\chi$ and local convergence to $W$ show that
the integral on the left tends uniformly to the nonzero value
in \eqref{eq:pair}. Hence $\sigma=0$ if and only if
\begin{equation}\label{eq:R}
 e=\cR(k,t,e):=\frac{8\pi p}{D_p(z)}
 \int_0^\infty \big(\widehat y_k(R)^2-c_q tR^{2-q}\widehat y_k(R)^q\big)\dd R .
\end{equation}

At fixed $r$, \eqref{eq:correct}
and \eqref{eq:Bder} give $z(r)\to W(r)$ and convergence to zero of
all its positive order parameter derivatives through order two.
The same holds for $z^p$ with limit $W^{\pc}$, using the estimates
inside the convolution in Lemma~\ref{lem:ops}. Each differentiated
integrand of $D_p(z)=\int (I_\alpha*z^p)z^p$ is bounded by
$C(1+r)^{\alpha-3-p_0}$, which is integrable in $\R^3$.
Consequently $D_p(z)=D_*+o_2(1)$.
For $m=2,q$ write
\[
 I_m(k,w)
 =\int_0^\infty R^{2-m}e^{-mR}
 \{\mu(R/k)w(R/k)\}^{m}\dd R
 =k^{3-m}\int_0^\infty r^{2-m}e^{-mkr}\{\mu(r)w(r)\}^{m}\dd r .
\]
The second formula bounds all derivatives through order three in
$\Eul,w$ uniformly on the positive neighborhood, by integration of
$C R^{2-m}(1+R)^3e^{-mR}$. Thus \eqref{eq:correct} implies
$I_m(k,w)-I_m(k,\wapp)=o_2(1)$. In the first formula with input
$\wapp$ one can differentiate at fixed $R$. The argument of Step~3
of Lemma~\ref{lem:ops} gives
\[
 I_m(k,\wapp)=\int_0^\infty R^{2-m}y_t(R)^m\dd R+o_2(1).
\]
This avoids differentiating $w-\wapp$ at a moving spatial point.
By \eqref{eq:slopemass},
\[
 \cR(k,t,e)=-\frac1{s_*}y_t'(0)+o_2(1)=e_0(t)+o_2(1).
\]
Thus $\sup|\cR|<M_0$ and $\sup|\partial_e\cR|\le1/2$ for small $k$.
The contraction principle gives a unique fixed point $e=\mathcal E(k,t)$.
For $D_i,D_j\in\{\Eul,\partial_t\}$, evaluating the partial
derivatives of $\cR$ at this fixed point gives
\[
 (1-\cR_e)D_i\mathcal E =\cR_i, \qquad (1-\cR_e)D_iD_j\mathcal E =\cR_{ij}+\cR_{ie}D_j\mathcal
 E+\cR_{je}D_i\mathcal E +\cR_{ee}D_i\mathcal E\,D_j\mathcal E .
\]
Since $1-\cR_e\ge1/2$, $\cR_{ie},\cR_{ee}=o(1)$ and $\cR=e_0+o_2(1)$,
\[
 D_i\mathcal E=\frac{\cR_i}{1-\cR_e}=D_i e_0+o(1),\qquad
 D_iD_j\mathcal E=\frac{\cR_{ij}+o(1)}{1-\cR_e}=D_iD_j e_0+o(1)
\]
uniformly. This proves \eqref{eq:E}.
\end{proof}

\section{Classification of positive solutions}\label{sec:classification}
\label{sec:exact-count}
Fix $2<q<4$. For centered solutions $U_n\ne G_{\lambda_n,p_n}$ with
$\lambda_n\to\infty$, Lemma~\ref{lem:fixed-gap-uniqueness} excludes
every subsequence with $p_n\le\pc-\varepsilon$ for fixed $\varepsilon>0$.
By Proposition~\ref{prop:all-bounded-peaks-small}, no subsequence of
$U_n(0)$ is bounded. Thus $p_n\to\pc$ and $U_n(0)\to\infty$.
For $2<q<3$, Lemma~\ref{lem:inverse} gives the uniform inverse bound
used in Proposition~\ref{prop:forced}, and the derivative estimates in
Lemma~\ref{lem:graph} exclude additional turning points near $t=0$.

\subsection{The two solutions at the critical exponent}
\label{subsec:critical-classification}

We fix $p=\pc$. Lemma~\ref{lem:critical-regular-centering} allows
us to center each solution at its maximum. Write
$G^c_\lambda=G_{\lambda,\pc}$ for the small solution of
Proposition~\ref{prop:all-bounded-peaks-small}. If
$\lambda_n\to\infty$ and $U_n\ne G^c_{\lambda_n}$ are centered
positive solutions, then
\[
 H_n=U_n(0)\to\infty,\qquad k_n=H_n^{-2}\to0 .
\]
In fact, any bounded subsequence of maxima would give
$U_n=G^c_{\lambda_n}$ on a further subsequence by
\eqref{eq:all-bounded-peaks-small}.

For $3\le q<4$ we use a common normalization. Put
\[
 a_\lambda=
 \begin{cases}
  \delta_\lambda,&3<q<4,\\
  d_\lambda=(4b^2\lambda^2\ell_\lambda^2)^{-1},&q=3,
 \end{cases}
\]
where $\delta_\lambda$ is given by \eqref{eq:delta-classification}.

\begin{lemma}\label{lem:critical-branch-absorption}
Let $0<\alpha<3$ and $3\le q<4$. Then for all sufficiently large
$\lambda$ there is a centered positive solution $S^c_\lambda$
distinct from $G^c_\lambda$ such that
\[
 S^c_\lambda=P_\tau+o_{H^1}(1),\quad \tau\simeq a_\lambda,\qquad
 E(S^c_\lambda)\to c_*,\qquad
 \ind(S^c_\lambda)=2,\qquad \nu_{\rad}(S^c_\lambda)=0 .
\]
If $\lambda_n\to\infty$ and $U_n$ are centered positive solutions
at $p=\pc$ with $U_n(0)\to\infty$, then $U_n=S^c_{\lambda_n}$ for
all sufficiently large $n$.
\end{lemma}

\begin{proof}
\noindent \textit{Step 1. We determine the scale of an arbitrary concentrating
sequence.} By Theorem~\ref{thm:critical-global-bubble},
\[
 \norm{U_n-P_{b^2k_n}}_{H^1}\to0 .
\]
For $3<q<4$, \eqref{eq:critical-scale-selection} gives
$b^2k_n/a_{\lambda_n}\to1$. At $q=3$ put $\tau_n^0=b^2k_n$.
Since $\eta_n=0$, Proposition~\ref{prop:cubic-scale-bound} gives
\[
 \tau_n^0\lesssim d_{\lambda_n},\qquad
 b\lambda_n\sqrt{\tau_n^0}\log(1/\tau_n^0)=1+o(1).
\]
Put $r_n=\tau_n^0/d_{\lambda_n}$. Since
$\log(1/\tau_n^0)=2\ell_{\lambda_n}+2\mathcal L_{\lambda_n}+2\log(2b)+\log(1/r_n)$,
we get
\[
 1+o(1)=\sqrt{r_n}\left(1+\frac{\mathcal L_{\lambda_n}+\log(2b)}{\ell_{\lambda_n}}\right)
           +\frac{\sqrt{r_n}\log(1/r_n)}{2\ell_{\lambda_n}}.
\]
Since $0<r_n\le C$ and $\sup_{0<r\le C}\sqrt r\,|\log r|<\infty$,
we obtain $\sqrt{r_n}=1+o(1)$. Thus in both cases
\begin{equation}\label{eq:critical-selected-scale}
 \frac{b^2k_n}{a_{\lambda_n}}\longrightarrow1 .
\end{equation}

\noindent \textit{Step 2. We construct the solution at this scale.} Fix
$I=[1-\varepsilon,1+\varepsilon]$ with $0<\varepsilon<1/2$ and write
$J_\lambda(t)=j_{\lambda,\pc}(a_\lambda t)$. At $q=3$ we use the
reduced action of $\widetilde E$ in Lemma~\ref{lem:cubic-reduction}.
For $3\le q<4$, we have
\begin{equation}\label{eq:critical-common-action}
 \frac{J_\lambda(t)-c_*}{2\pi b^2 a_\lambda}
     =t-\frac{2t^{(6-q)/2}}{6-q}+o_{C^2(I)}(1).
\end{equation}
In fact, for $3<q<4$, setting $\theta=0$ in \eqref{eq:transition-reduced-energy}
gives this expansion with $C_{\lambda,\pc}=D_*/2-D_*/(2\pc)=c_*$.
For $q=3$, we apply \eqref{eq:cubic-reduced-energy} with $a=d_\lambda$
and $\vartheta=0$, using
\[
 C_{d_\lambda,\pc}=c_*,\qquad
 \chi_{d_\lambda}=1+\frac{\mathcal L_\lambda+\log(2b)}{\ell_\lambda}
 \longrightarrow1 .
\]
Consequently, uniformly on $I$,
\[
 \frac{J_\lambda'(t)}{2\pi b^2 a_\lambda}=1-t^{(4-q)/2}+o(1),
 \qquad
 \frac{J_\lambda''(t)}{2\pi b^2 a_\lambda}
       =-\frac{4-q}2 t^{-(q-2)/2}+o(1).
\]
Since $q<4$, for large $\lambda$ we have
\[
 J_\lambda'(1-\varepsilon)>0>J_\lambda'(1+\varepsilon),
 \qquad \max_I J_\lambda''<0 .
\]
There is precisely one critical point $t_\lambda^c$ in $I$,
and $t_\lambda^c\to1$. By Lemma~\ref{lem:transition-reduction}
or Lemma~\ref{lem:cubic-reduction}, the correction at this scale
is unique and the critical point gives a positive solution
\[
 S_\lambda^c=P_{a_\lambda t_\lambda^c}+o_{H^1}(1).
\]
In the cubic case positivity ensures that the modified and original
actions agree, together with their first two derivatives.
By \eqref{eq:critical-common-action},
$E_{\pc,\lambda}(S_\lambda^c)\to c_*>0$, while
$E_{\pc,\lambda}(G_\lambda^c)\to0$ by
Proposition~\ref{prop:all-bounded-peaks-small}. Thus the two
solutions are distinct.

\noindent \textit{Step 3. We identify every concentrating solution.}
In the notation of Step~1, Lemma~\ref{lem:uniform-modulation}
gives a scale $\tau_n$ with $\tau_n/(b^2k_n)\to1$. Therefore
\[
 t_n=\frac{\tau_n}{a_{\lambda_n}}
     =\frac{\tau_n}{b^2k_n}\frac{b^2k_n}{a_{\lambda_n}}\to1 .
\]
In particular $t_n\in\operatorname{int}I$ for large $n$.
The identification assertion of Lemma~\ref{lem:transition-reduction}
at $\eta=0$, or of Lemma~\ref{lem:cubic-reduction} with
$a=d_{\lambda_n}$, now applies. In the coordinates $(t,y)$,
let $y_1$ represent $U_n$ at $t_n$ and let $y_0$ be the constructed
correction. Writing $\mathcal H$ for the action in these coordinates,
the identity used in both lemmas is
\[
 0=\mathcal H_y(t_n,y_1)-\mathcal H_y(t_n,y_0)
  =\left(\int_0^1\mathcal H_{yy}(t_n,y_0+r(y_1-y_0))\dd r\right)
       (y_1-y_0).
\]
Since the averaged operator is invertible by the two lemmas,
$y_1=y_0$ even with the $o(1)$ initial error in Step~1.
Thus $J_{\lambda_n}'(t_n)=0$, so Step~2 gives
$t_n=t_{\lambda_n}^c$ and $U_n=S^c_{\lambda_n}$.

\noindent \textit{Step 4. We compute the radial index.} At the critical
point the block $\mathcal H_{yy}$ is invertible with index one,
by the inversion estimates of Lemmas~\ref{lem:transition-reduction}
and~\ref{lem:cubic-reduction}. Differentiating the equation
$\mathcal H_y(t,y(t))=0$ gives
$y'=-\mathcal H_{yy}^{-1}\mathcal H_{yt}$. For a variation $(r,h)$
in the scale and the remaining coordinates, we obtain
\[
 \mathcal H''[(r,h),(r,h)]
   =\mathcal H_{yy}[h-r y',h-r y']+J_\lambda''(t_\lambda^c)r^2 .
\]
Since $J_\lambda''(t_\lambda^c)=-2\pi b^2a_\lambda((4-q)/2+o(1))<0$
and the coordinate change is invertible,
$\ind_{\rad}(S_\lambda^c)=1+1=2$ and the radial kernel is trivial.
Remark~\ref{rem:angular-comparison} gives the full index.
\end{proof}

We can now count all critical solutions for $3\le q<4$.

\begin{theorem}\label{thm:critical-exact-two}
Fix $0<\alpha<3$ and $3\le q<4$. Then for every sufficiently large
$\lambda$, equation \eqref{eq:problem} at $p=\pc$ has exactly two
positive solutions $G_\lambda^c,S_\lambda^c$ up to translation.
Their Morse indices are one and two, respectively. Both are
nondegenerate modulo translations.
Moreover, as $\lambda\to\infty$,
\begin{equation}\label{eq:critical-peak-classification}
 \norm{G^c_\lambda}_\infty\simeq Q(0)\lambda^{-1/(q-2)},\qquad
 \norm{S^c_\lambda}_\infty\simeq b/\sqrt{a_\lambda}.
\end{equation}
\end{theorem}
\begin{proof}
The small and concentrating solutions are distinct by
Proposition~\ref{prop:all-bounded-peaks-small} and
Lemma~\ref{lem:critical-branch-absorption}. If a third class existed
for arbitrarily large $\lambda$, we could choose $\lambda_n\to\infty$
and centered solutions $U_n\notin\{G^c_{\lambda_n},S^c_{\lambda_n}\}$.
Put $H_n=U_n(0)$. After extraction there are two possibilities,
\[
 \begin{array}{rcll}
  \sup_n H_n<\infty&\Longrightarrow&
     U_n=G^c_{\lambda_n}&\text{by \eqref{eq:all-bounded-peaks-small}},\\[2pt]
  H_n\to\infty&\Longrightarrow&
     U_n=S^c_{\lambda_n}&\text{by Lemma~\ref{lem:critical-branch-absorption}},
 \end{array}
\]
for all large $n$. Thus $U_n\in\{G^c_{\lambda_n},S^c_{\lambda_n}\}$,
a contradiction. The two results above and
Remark~\ref{rem:angular-comparison} give the indices and kernels.

For the first peak, Sobolev embedding gives
\[
 \big|\lambda^{1/(q-2)}\norm{G^c_\lambda}_\infty-Q(0)\big|
 \le C\norm{\lambda^{1/(q-2)}G^c_\lambda-Q}_{H^2}\to0.
\]
For the second, the bounded-peak alternative excludes any bounded
subsequence of maxima. Thus $k=\norm{S^c_\lambda}_\infty^{-2}\to0$
and \eqref{eq:critical-selected-scale} gives
\[
 \frac{\sqrt{a_\lambda}}b\norm{S^c_\lambda}_\infty
 =\left(\frac{b^2k}{a_\lambda}\right)^{-1/2}\longrightarrow1 .
\]
This proves \eqref{eq:critical-peak-classification}.
\end{proof}

For $2<q<3$ we use the parameter $t=\lambda(kH)^{q-2}$ from
\eqref{eq:scales}.

\begin{theorem}\label{th:endpoint}
Let $0<\alpha<3$ and $2<q<3$. If $\lambda$ is sufficiently large,
then \eqref{eq:problem} at $p=\pc$ has exactly two positive solutions
$G_\lambda^c,S_\lambda^c$ up to translation. As $\lambda\to\infty$,
\begin{align}
 \norm{G_\lambda^c}_\infty&=O(\lambda^{-1/(q-2)}),&
 E(G_\lambda^c)&\longrightarrow0,\notag\\
 \lambda^{-1/(q-2)}\norm{S_\lambda^c}_\infty
 &\longrightarrow \tc^{-1/(q-2)},&
 E(S_\lambda^c)&\longrightarrow c_* .
 \label{eq:critlimits}
\end{align}
For the centered solution $S_\lambda^c$,
$\lambda^{1/(q-2)}R S_\lambda^c(R)\to\tc^{1/(q-2)}y_{\tc}(R)$
locally uniformly on $(0,\infty)$. Moreover, for $m=2,q$,
\begin{equation}\label{eq:critmass}
 \lim_{\lambda\to\infty}\lambda^{m/(q-2)}\norm{S_\lambda^c}_m^m
 =4\pi\tc^{m/(q-2)}\int_0^\infty R^{2-m}y_{\tc}(R)^m\dd R .
\end{equation}
\end{theorem}

\begin{proof}
The small solution $G_\lambda^c=G_{\lambda,\pc}$ is given by
Proposition~\ref{prop:all-bounded-peaks-small}. The existence of a second solution also
follows from Ma~\cite[Theorem~1.1]{Ma}.

\noindent \textit{Step 1. We locate the parameter of every concentrating
solution.} Since $a_{\pc}=1/2$, \eqref{eq:scales} gives
$h=\sqrt k$ and $t=\lambda k^{(q-2)/2}$. Let $\lambda_n\to\infty$ and
let $U_n$ be centered solutions distinct from $G^c_{\lambda_n}$.
Then $k_n\to0$, and Proposition~\ref{prop:window} gives $0<t_n\le C$.
If $t_n\to t$ along a subsequence, then $\eta_n/k_n=0$ and
Lemma~\ref{lem:limit} gives
\[
 0=-\frac1{s_*}y_t'(0).
\]
By Proposition~\ref{prop:outer} the only admissible parameter
with $y_t'(0)=0$ is $\tc$. Every convergent subsequence has this
limit. Hence
\begin{equation}\label{eq:critheight}
 t_n\longrightarrow\tc,\qquad
 k_n=(t_n/\lambda_n)^{2/(q-2)},\qquad U_n(0)=(\lambda_n/t_n)^{1/(q-2)}.
\end{equation}

\noindent \textit{Step 2. We prove existence and uniqueness of the scalar root.}
By \eqref{eq:defe} and \eqref{eq:strict}, $e_0(\tc)=0$ and
$e_0'(\tc)<0$. Choose $I=[t_1,t_2]\subset(0,T)$ with
$t_1<\tc<t_2$ so small that
\[
 e_0(t_1)>0>e_0(t_2),\qquad \max_I e_0'<0 .
\]
Here we use the smooth continuation of $e_0$ past $\tc$.
At criticality $e=0$, so by Lemma~\ref{lem:scalar} the auxiliary
source vanishes precisely when
\[
 f_\lambda(t):=\mathcal E((t/\lambda)^{2/(q-2)},t)=0 .
\]
In fact, \eqref{eq:R} is then equivalent to
$\cR((t/\lambda)^{2/(q-2)},t,0)=0$. Since $k=(t/\lambda)^{2/(q-2)}$
tends to zero uniformly on $I$ and $k'(t)=2k/((q-2)t)$,
\eqref{eq:E} yields
\[
 f_\lambda(t)=e_0(t)+o(1),\quad
 f_\lambda'(t)=\partial_t\mathcal E(k,t)
 +\frac{2}{(q-2)t}\Eul\mathcal E(k,t)=e_0'(t)+o(1)
 \quad\text{uniformly on }I .
\]
Put $c=-\max_I e_0'/2>0$. For large $\lambda$,
$f_\lambda(t_1)>0>f_\lambda(t_2)$ and $\max_I f_\lambda'\le-c$.
Thus the unique zero $t_\lambda^c\in I$ satisfies
\[
 |t_\lambda^c-\tc|\le c^{-1}|f_\lambda(\tc)|
 \le c^{-1}\norm{f_\lambda-e_0}_{L^\infty(I)}\to0 .
\]

\noindent \textit{Step 3. We pass from the scalar root to the original equation.}
Put $k=(t_\lambda^c/\lambda)^{2/(q-2)}$. At $(k,t_\lambda^c,0)$,
Proposition~\ref{prop:forced} gives a unique corrected profile in
the neighborhood of \eqref{eq:approx}, and Step~2 gives $\sigma=0$.
The profile $z=Z_k[w]$ is positive since $w$ is bounded away from
zero in this neighborhood. By \eqref{eq:aux},
\[
 S_\lambda^c(x)=k^{-1/2}z(x/k),\qquad
 S_\lambda^c(0)=k^{-1/2}=(\lambda/t_\lambda^c)^{1/(q-2)}
\]
defines a positive $H^1$ solution at $p=\pc$. Its height tends to
infinity, while $\norm{G_\lambda^c}_\infty\to0$.

Conversely, suppose there were a sequence of third solutions.
Step~1 gives $t_n\in I$ eventually. Proposition~\ref{prop:forced}
places the profiles in the uniqueness neighborhood, so
\[
 \sigma=0\ \Longrightarrow\ f_{\lambda_n}(t_n)=0\
 \Longrightarrow\ t_n=t_{\lambda_n}^c\
 \Longrightarrow\ k_n=(t_{\lambda_n}^c/\lambda_n)^{2/(q-2)}.
\]
Since $k_n,t_n$ and $e_n=0$ agree with those of $S^c_{\lambda_n}$,
uniqueness of the corrected profile and inverse scaling give
$U_n=S^c_{\lambda_n}$, contradicting the choice of a third solution.

\noindent \textit{Step 4. We compute the exterior limit and the masses.}
For $U=S_\lambda^c$ and $t=t_\lambda^c$ we have
\[
 \lambda^{1/(q-2)}R U(R)=t^{1/(q-2)}(R/k)z(R/k).
\]
By Lemma~\ref{lem:limit} and uniqueness in
Proposition~\ref{prop:outer}, the right side tends to
$\tc^{1/(q-2)}y_{\tc}(R)$ locally uniformly for $R>0$.
For $m=2,q$, \eqref{eq:sharp} with $\gamma=1/2$ gives
\[
 0\le R^{2-m}\bigl(\lambda^{1/(q-2)}R U(R)\bigr)^m
 \le C R^{2-m}e^{-mR/2}.
\]
Since $m<3$, the power $R^{2-m}$ is integrable at zero, and the
exponential factor ensures integrability at infinity. Thus the dominated
convergence theorem gives
\[
 \lambda^{m/(q-2)}\norm{S_\lambda^c}_m^m
 =4\pi\int_0^\infty R^{2-m}\big(\lambda^{1/(q-2)}R U(R)\big)^m\dd R
 \longrightarrow 4\pi\tc^{m/(q-2)}\int_0^\infty R^{2-m}y_{\tc}^m\dd R .
\]
This proves \eqref{eq:critmass}. The height and action limits in
\eqref{eq:critlimits} follow from \eqref{eq:critheight},
Proposition~\ref{prop:window} and Proposition~\ref{prop:all-bounded-peaks-small}.
\end{proof}

When $2<q<3$,
we determine the index and kernel of $S_\lambda^c$ by following
the larger-scale branch to its critical endpoint.

\subsection{Simple roots and the transition to a double root}
\label{subsec:root-count}
For $3<q<4$ we use $t_f,\Theta_*$ and $H_\lambda$
from \eqref{eq:transition-constants} and \eqref{eq:transition-leading-gap}.
The following theorem shows that the leading scale $H_\lambda$ separates
the one-class and three-class regions up to a fixed relative margin.

\begin{theorem}
\label{thm:asymptotic-transition}
Fix $0<\alpha<3$, $3<q<4$, and a relative margin $\zeta\in(0,1)$.
Then, for all sufficiently large $\lambda$, the following hold.
\begin{enumerate}
\item If
\[
 3\le p\le\pc-(1+\zeta)H_\lambda,
\]
then there is exactly one positive solution modulo translations.
It is the small branch, is nondegenerate modulo translations and has
full Morse index one.
\item If
\[
 \pc-(1-\zeta)H_\lambda\le p<\pc,
\]
then there are exactly three positive solutions up to translation.
They are a small state and two concentrating states, with
strictly increasing actions and full Morse indices $(1,1,2)$.
All three are nondegenerate modulo translations.
\end{enumerate}
The coefficient threshold may depend on $\alpha,q$ and $\zeta$.
\end{theorem}

\begin{proof}
Put $\eta_n=\pc-p_n$ and $\theta_n=\eta_n/\delta_{\lambda_n}$.

\textit{Step 1. We extract the limiting scale equation along high-peak sequences.}
Let $\lambda_n\to\infty$, $p_n<\pc$, $p_n\to\pc$ and let $U_n$ be
centered solutions with $U_n(0)\to\infty$. With $k_n$ as in
\eqref{eq:nonlocal-peak-normalization}, put $r_n=b^2k_n/\delta_{\lambda_n}$.
By \eqref{eq:joint-transition-balance},
\[
 1=s_*\frac{\theta_n}{r_n}+r_n^{(4-q)/2}+o(1),\qquad
 \norm{U_n-P_{b^2k_n}}_{H^1}\to0 .
\]
Both leading terms are nonnegative, so $\theta_n/r_n=O(1)$ and
$r_n=O(1)$. By Lemma~\ref{lem:uniform-modulation} the modulation scale
$\widehat\tau_n$ satisfies
\[
 t_n:=\frac{\widehat\tau_n}{\delta_{\lambda_n}},\qquad
 \frac{t_n}{r_n}=\frac{\widehat\tau_n}{b^2k_n}\longrightarrow1 .
\]
Even if $r_n\to0$, the preceding bounds give
\[
 \frac{\theta_n}{t_n}-\frac{\theta_n}{r_n}
 =\frac{\theta_n}{r_n}\left(\frac{r_n}{t_n}-1\right)=o(1),\qquad
 t_n^{(4-q)/2}-r_n^{(4-q)/2}
 =r_n^{(4-q)/2}\left[\left(\frac{t_n}{r_n}\right)^{(4-q)/2}-1\right]=o(1).
\]
Thus the equation in the modulation variable is
\begin{equation}\label{eq:transition-root-equation}
 1=s_*\theta_n/t_n+t_n^{(4-q)/2}+o(1).
\end{equation}
Since $\theta_n/t_n=O(1)$ and $t_n=O(1)$, we may assume
$(\theta_n,t_n)\to(\theta,t)$ along a subsequence. If $\theta>0$,
then $t>0$, and \eqref{eq:transition-root-equation} yields
\begin{equation}\label{eq:transition-star}
 t-t^{(6-q)/2}=s_*\theta .
\end{equation}

\textit{Step 2. We analyse the root structure of \eqref{eq:transition-star}.}
Let $\Phi(t)=t-t^{(6-q)/2}$ on $(0,\infty)$. Then
\[
 \Phi'(t)=1-\tfrac{6-q}2 t^{(4-q)/2},\qquad
 \Phi''(t)=-\frac{(6-q)(4-q)}4 t^{-(q-2)/2}<0,
\]
so $\Phi$ is strictly concave, increases on $(0,t_f)$ and decreases on $(t_f,\infty)$, with
\[
 t_f=\Bigl(\frac{2}{6-q}\Bigr)^{2/(4-q)} .
\]
Its unique maximum is
\[
 \Phi(t_f)=t_f(1-t_f^{(4-q)/2})
 =t_f\Bigl(1-\frac2{6-q}\Bigr)
 =\frac{(4-q)t_f}{6-q}=s_*\Theta_* .
\]
Extending $\Phi$ continuously to zero gives $\Phi(0)=\Phi(1)=0$. Since $\Phi$ is strictly concave and $\Phi(t)<0$ for $t>1$,
\eqref{eq:transition-star} gives
\[
 \begin{array}{ll}
 0<\theta<\Theta_*:&0<t_-<t_f<t_+<1,\quad \Phi'(t_-)>0>\Phi'(t_+),\\
 \theta=\Theta_*:&t=t_f,\quad\Phi'(t_f)=0,\quad\Phi''(t_f)<0,\\
 \theta>\Theta_*:&\text{no positive root}.
 \end{array}
\]

\textit{Step 3. We prove uniqueness in the region $\theta\ge(1+\zeta)\Theta_*$.}
Suppose $U_n\ne G_{\lambda_n,p_n}$ are centered solutions with
$\lambda_n\to\infty$ and $\theta_n\ge(1+\zeta)\Theta_*$.
Lemma~\ref{lem:fixed-gap-uniqueness} forces $p_n\to\pc$, and
Proposition~\ref{prop:all-bounded-peaks-small} forces $U_n(0)\to\infty$.
By Step~1, after extraction, $t_n\to t>0$ and $\theta_n\to\theta$.
But \eqref{eq:transition-star} and Step~2 give
\[
 s_*(1+\zeta)\Theta_*\le s_*\theta
 =t-t^{(6-q)/2}\le\Phi(t_f)=s_*\Theta_* ,
\]
a contradiction since $\zeta>0$ and $s_*\Theta_*>0$.
Hence the only class is $G=G_{\lambda,p}$,
with $\ind(G)=1$ and $\ker L_G=\Span\{\partial_iG:1\le i\le3\}$
by Proposition~\ref{prop:all-bounded-peaks-small}.

\textit{Step 4. We establish the three-class region $0<\theta\le(1-\zeta)\Theta_*$.}
First take $\theta_n\to\theta\in(0,(1-\zeta)\Theta_*]$, so $0<\theta<\Theta_*$. By Step 2 the limit equation has two simple roots
\[
 t_-<t_f<t_+ .
\]
By Lemma~\ref{lem:transition-reduction} there is exactly one corrected
solution near each root. Write their scales as
$\delta_{\lambda_n}t_{\pm,n}$ with $t_{\pm,n}\to t_\pm$, and put
$J_n(t)=j_{\lambda_n,p_n}(\delta_{\lambda_n}t)$. At the two roots,
\[
 \frac{J_n''(t_{\pm,n})}{2\pi b^2\delta_{\lambda_n}}
 \longrightarrow\frac{\Phi'(t_\pm)}{t_\pm},\qquad
 \Phi'(t_-)>0>\Phi'(t_+).
\]
The remaining block is invertible of index one. Thus the radial
indices are $1,2$, respectively, and both radial nullities vanish.
By \eqref{eq:transition-reduced-energy},
\[
 \frac{J_n(t_{+,n})-J_n(t_{-,n})}{2\pi b^2\delta_{\lambda_n}} \longrightarrow
 \left[t-\frac{2t^{(6-q)/2}}{6-q}-s_*\theta\log t\right]_{t_-}^{t_+}
 =\int_{t_-}^{t_+}\frac{\Phi(t)-s_*\theta}{t}\dd t>0 .
\]
Both critical values tend to $c_*>0$, whereas the small state's
action tends to zero. Every further high peak would have a limiting
scale in $\{t_-,t_+\}$ by \eqref{eq:transition-root-equation}.
The uniqueness assertion of Lemma~\ref{lem:transition-reduction}
then identifies it with one of the two constructed solutions.

\textit{Step 5. We treat the endpoint $\theta_n\to0$.}
Pass to a subsequence on which $t_n$ converges. Then
\eqref{eq:transition-root-equation} gives
\[
 \begin{aligned}
 t_n\to0&\quad\Longrightarrow\quad
   \frac{\widehat\tau_n}{\eta_n}=\frac{s_*}{1-t_n^{(4-q)/2}+o(1)}\to s_*,\\
 \liminf_n t_n>0&\quad\Longrightarrow\quad
   t_n^{(4-q)/2}=1-s_*\theta_n/t_n+o(1)\to1 .
 \end{aligned}
\]
Lemma~\ref{lem:transition-reduction} constructs and identifies the
solution near $\delta_{\lambda_n}$. For the first scale,
\[
 \lambda_n\eta_n^{(4-q)/2}
 =\lambda_n\delta_{\lambda_n}^{(4-q)/2}\theta_n^{(4-q)/2}
 =\frac{4\pi b^2}{(6-q)d_q}\theta_n^{(4-q)/2}\to0 .
\]
Write
$\tau=\eta_n s$ on a fixed compact interval containing $s_*$ in
its interior. Since $\lambda_n\le C\eta_n^{-(4-q)/2}$, the proof of
Lemma~\ref{lem:transition-reduction} applies with reference scale
$\eta_n$ in place of $\delta_{\lambda_n}$.
In particular the residual is bounded with two logarithmic
derivatives by $C\eta_n^{r_q}(1+|\log\eta_n|)$, where
$r_q=\min\{q-5/2,1\}>1/2$. Since $2r_q>1$, the quadratic energy
correction is $O_{C^2}(\eta_n^{2r_q}(1+|\log\eta_n|)^2)=o_{C^2}(\eta_n)$.
The trial local term is $O_{C^2}(\eta_n\lambda_n\eta_n^{(4-q)/2})
=o_{C^2}(\eta_n)$ by the preceding limit.
Expanding $s^{\eta_n}$ gives
\[
 j_{\lambda_n,p_n}(\eta_n s)
 =C_n(\eta_n)+2\pi b^2\eta_n(s-s_*\log s)+o_{C^2(s)}(\eta_n),\quad
 C_n(r)=\tfrac12D_*-\frac{D_{p_n}(B)}{2p_n}r^{\eta_n}.
\]
After division by $2\pi b^2\eta_n$, the first two $s$ derivatives
converge uniformly to $1-s_*/s$ and $s_*/s^2$, respectively.
Thus the first derivative is strictly increasing and has opposite signs
at the endpoints. Its unique zero tends to $s_*$, so the critical scale
is $\eta_n(s_*+o(1))$ and has positive curvature.
For any solution at this scale, \eqref{eq:critical-local-form-small}
gives the same form bound as before. Thus the averaged Hessian in
Lemma~\ref{lem:transition-reduction} is invertible, so the solution
coincides with the constructed state.

\textit{Step 6. We compare the actions and conclude.}
Suppose $\theta_n\to0$ and $\eta_n>0$.
Since $\theta_n=\eta_n/\delta_{\lambda_n}\to0$ and
$\theta_n|\log\theta_n|\to0$, the mean value theorem gives
\[
 |C_n(\eta_n)-C_n(\delta_{\lambda_n})|
 \le C\eta_n|\log(\eta_n/\delta_{\lambda_n})|=o(\delta_{\lambda_n}).
\]
Denote the two modulation scales by $\tau_{-,n}$ and $\tau_{+,n}$.
By Step~5, $\tau_{-,n}/\eta_n\to s_*$ and $\tau_{+,n}/\delta_{\lambda_n}\to1$.
Using \eqref{eq:transition-reduced-energy} and $\eta_n=o(\delta_{\lambda_n})$,
we find
\begin{align*}
 j_{\lambda_n,p_n}(\tau_{+,n})-j_{\lambda_n,p_n}(\tau_{-,n})
 &=C_n(\delta_{\lambda_n})-C_n(\eta_n)
 +2\pi b^2\delta_{\lambda_n}\Bigl(1-\frac{2}{6-q}\Bigr)+o(\delta_{\lambda_n})\\
 &=2\pi b^2\frac{4-q}{6-q}\delta_{\lambda_n}+o(\delta_{\lambda_n})>0 .
\end{align*}
The two concentrating states have radial indices one and two by
the signs of their reduced curvatures, and both actions tend to $c_*$.
The small solution has index one and action tending to zero.
Remark~\ref{rem:angular-comparison} gives the full indices and
kernels for the concentrating states.
For uniformity, suppose the count or a spectral conclusion fails
along a sequence. Step~3 rules out $\theta_n\ge(1+\zeta)\Theta_*$
along a subsequence. Hence, after extraction,
$\theta_n\to\theta\in[0,(1-\zeta)\Theta_*]$.
Step~4 if $\theta>0$ and Step~5 if $\theta=0$ give the asserted count
and spectra for all large $n$, a contradiction.
\end{proof}

Near the maximum the simple-root argument no longer applies.
The following lemma gives the count for both scale equations,
including the logarithmic one.

\begin{lemma}\label{lem:maximum-count}
Let $I=[t_1,t_2]$, $J=[\theta_1,\theta_2]$ and
$F\in C^2(I\times J)$. Suppose that
\[
 \begin{gathered}
 F(t_1,\theta),\,F(t_2,\theta)<0,\qquad
 F_t(t_1,\theta)>0>F_t(t_2,\theta)\quad(\theta\in J),\\
 F_{tt}<0,\qquad F_\theta<0\quad\text{on }I\times J .
 \end{gathered}
\]
Put $M(\theta)=\max_{t\in I}F(t,\theta)$. If
$M(\theta_1)>0>M(\theta_2)$, then $M$ has a unique zero
$\theta_f\in\operatorname{int}J$ and
\begin{equation}\label{eq:maximum-count}
 \#\{t\in I:F(t,\theta)=0\}=
 \begin{cases}
  2,&\theta<\theta_f,\\
  1,&\theta=\theta_f,\\
  0,&\theta>\theta_f
 \end{cases}
 \qquad(\theta\in J).
\end{equation}
The two roots are simple and the single root $\bar t$ is double.
Let $\theta=\theta(t)$ solve $F(t,\theta(t))=0$ near $(\bar t,\theta_f)$.
If $p(t)=\pc-a\theta(t)$ with $a>0$, then
\begin{equation}\label{eq:maximum-curvature}
 p'(\bar t)=0,\qquad
 p''(\bar t)=a\,\frac{F_{tt}(\bar t,\theta_f)}
                         {F_\theta(\bar t,\theta_f)}>0 .
\end{equation}
\end{lemma}
\begin{proof}
Since $F_{tt}<0$ and $F_t(t_1,\theta)>0>F_t(t_2,\theta)$,
$F_t(m(\theta),\theta)=0$ defines the unique interior maximizer.
By the implicit function theorem, $m\in C^1(J)$ and
\[
 m'=-\frac{F_{t\theta}}{F_{tt}},\qquad
 M'=F_t m'+F_\theta=F_\theta<0
 \quad\text{at }(m(\theta),\theta).
\]
Since $M(\theta_1)>0>M(\theta_2)$ and $M'<0$, $M$ has a unique zero
$\theta_f$. For $\theta<\theta_f$, $F$ increases from a negative value to
$M(\theta)>0$ and then decreases to a negative value. Thus there is one
simple zero on each side of $m(\theta)$. At $\theta_f$ the sole zero
$\bar t=m(\theta_f)$ is double since $F_t=0$ and $F_{tt}<0$ there.
For $\theta>\theta_f$, $F\le M(\theta)<0$.

Since $F_\theta<0$, we may solve $F(t,\theta(t))=0$ locally. Then
\[
 F_t+F_\theta\theta'=0,\qquad
 F_{tt}+2F_{t\theta}\theta'+F_{\theta\theta}(\theta')^2+F_\theta\theta''=0 .
\]
At $(\bar t,\theta_f)$, $F_t=0$, so
$\theta'(\bar t)=0$ and $\theta''(\bar t)=-F_{tt}/F_\theta<0$.
Since $p=\pc-a\theta$, we obtain \eqref{eq:maximum-curvature}.
For $\widehat F(t,p)=F(t,(\pc-p)/a)$, we have $\widehat F_p=-F_\theta/a>0$
and $\widehat F_{tt}=F_{tt}<0$ at $(\bar t,\pc-a\theta_f)$.
\end{proof}

\subsection{The sharp multiplicity threshold}
\label{sec:count}

For $3<q<4$, Lemmas~\ref{lem:third-scale-correction}
and~\ref{lem:transition-exponent-derivative} give the regularity
and derivative bounds needed in Lemma~\ref{lem:maximum-count}.

\begin{theorem}
\label{thm:exact-fold}
Fix $0<\alpha<3$ and $3<q<4$. Then, for every sufficiently large
$\lambda$ there is a unique turning exponent $p_f(\lambda)\in(3,\pc)$
such that
\begin{equation}\label{eq:exact-fold-count}
 \#\mathcal T_{\lambda,p}=
 \begin{cases}
 1,&3\le p<p_f(\lambda),\\
 2,&p=p_f(\lambda),\\
 3,&p_f(\lambda)<p<\pc.
 \end{cases}
\end{equation}
The distance $\eta_f=\pc-p_f(\lambda)$ satisfies
\begin{equation}\label{eq:exact-fold-asymptotic}
 \eta_f=\widehat H_\lambda+o(\delta_\lambda^{q-2}),
\end{equation}
where, in terms of the coefficients in \eqref{eq:main-threshold-C}
and \eqref{eq:main-threshold-D},
\begin{equation}\label{eq:two-term-lambda-form}
 \widehat H_\lambda=C_{\alpha,q}\lambda^{-2/(4-q)}
       +D_{\alpha,q}\lambda^{-2(q-2)/(4-q)},\qquad D_{\alpha,q}>0.
\end{equation}
At $p_f$ the concentrating class has radial nullity one and full
Morse index one. Its full kernel is the direct sum of that radial
kernel and the three translation modes. The small class is
nondegenerate modulo translations and has index one. Away from
$p_f$, all classes are nondegenerate modulo translations; in the
three-class range their strictly increasing actions correspond to
indices $(1,1,2)$.
\end{theorem}

\begin{proof}
\textit{Step 1. We locate the quadratic turning point of the reduced equation.}
Put $f(t)=t-t^{(6-q)/2}$. Choose a compact interval $I=[t_1,t_2]$
with $0<t_1<t_f<t_2$ so small that
$f''(t)<-3a_f/4$ there, where $a_f=-f''(t_f)>0$.
Fix a compact interval $J\Subset(0,\infty)$ containing $\Theta_*$
in its interior such that
\[
 \max\{f(t_1),f(t_2)\}<s_*\min J.
\]
For a concentrating sequence with $\theta_n\in J$, put
$r_n=b^2k_n/\delta_{\lambda_n}$. By \eqref{eq:joint-transition-balance},
\[
 1=s_*\theta_n/r_n+r_n^{(4-q)/2}+o(1),\qquad
 \frac{s_*\min J}{1+o(1)}\le r_n\le (1+o(1))^{2/(4-q)} .
\]
Along a subsequence $r_n\to r>0$ and $\theta_n\to\theta_0\in J$.
Since $f$ increases up to $t_f$ and decreases thereafter,
\[
 f(r)=s_*\theta_0\ge s_*\min J>\max\{f(t_1),f(t_2)\}
 \quad\Longrightarrow\quad t_1<r<t_2 .
\]
By Lemma~\ref{lem:uniform-modulation}, the modulation scale satisfies
$\widehat\tau_n/(b^2k_n)\to1$. Thus
$t_n=\widehat\tau_n/\delta_{\lambda_n}\to r\in\operatorname{int} I$.
Lemma~\ref{lem:transition-reduction} identifies the solution with the
corrected family even at a multiple root. Proposition~\ref{prop:all-bounded-peaks-small}
accounts for every bounded peak.
By \eqref{eq:second-order-scale-equation} the normalized scale derivative is
\begin{equation}\label{eq:fold-reduced-form}
 \mathcal F_\lambda(t,\theta)=f(t)-s_*\theta+\kappa_q\epsilon_\lambda t^{q/2}
   +r_\lambda(t,\theta),\qquad
 f(t)=t-t^{(6-q)/2},\qquad \epsilon_\lambda=\delta_\lambda^{q-3},
\end{equation}
with $f'(t_f)=0$ and $f''(t_f)=-a_f<0$, where
$a_f=\frac{(6-q)(4-q)}4 t_f^{-(q-2)/2}$.
Since $\max\{f(t_1),f(t_2)\}<s_*\min J$ and $f'(t_1)>0>f'(t_2)$,
for large $\lambda$ we get $\mathcal F_\lambda(t_i,\theta)<0$ $(i=1,2)$
and $\partial_t\mathcal F_\lambda(t_1,\theta)>0>
\partial_t\mathcal F_\lambda(t_2,\theta)$ uniformly on $J$. Lemmas
\ref{lem:third-scale-correction} and
\ref{lem:transition-exponent-derivative} give constants $a,c>0$ with
\begin{equation}\label{eq:fold-two-signs}
 \partial_t^2\mathcal F_\lambda\le-a<0,
 \qquad \partial_\theta\mathcal F_\lambda\le-c<0
                        \quad\hbox{on }I\times J,
\end{equation}
namely $a=a_f/2$ and $c=s_*/2$ for large $\lambda$.
Set $M_\lambda(\theta)=\max_I\mathcal F_\lambda(\cdot,\theta)$ and
denote its maximizer by $m_\lambda(\theta)$. Since
$\mathcal F_\lambda(t,\theta)=f(t)-s_*\theta+O(\epsilon_\lambda)$
uniformly on $I\times J$ and $\max_I f=f(t_f)=s_*\Theta_*$, we have
\[
 M_\lambda(\theta)=s_*(\Theta_*-\theta)+O(\epsilon_\lambda).
\]
Its values at the lower and upper endpoints of $J$ have opposite
signs, positive and negative, respectively.
Lemma~\ref{lem:maximum-count} gives the unique zero $\theta_f$
of $M_\lambda$ and the count \eqref{eq:maximum-count}. When
$\theta<\theta_f$ write $t_-(\theta)<m_\lambda(\theta)<t_+(\theta)$
for the two roots. At $t_\lambda=m_\lambda(\theta_f)$ set
$p_f(\lambda)=\pc-\delta_\lambda\theta_f$. By
\eqref{eq:maximum-curvature} with $a=\delta_\lambda$, $p(t)$ has a
nondegenerate minimum at $t_\lambda$. Since the coordinate map is
locally invertible, the scale parametrizes the solution curve there.

\textit{Step 2. We compute the two-term location of the threshold.}
At the double root, $\mathcal F_\lambda=\partial_t\mathcal F_\lambda=0$.
By \eqref{eq:second-order-scale-equation}, $f'(t_\lambda)=O(\epsilon_\lambda)$.
Since $f'(t_f)=0$ and $\min_I(-f'')>0$,
\[
 |t_\lambda-t_f|\le\frac{|f'(t_\lambda)-f'(t_f)|}{\min_I(-f'')}
 =O(\epsilon_\lambda).
\]
Taylor's formula now gives
\[
 0=\partial_t\mathcal F_\lambda(t_\lambda,\theta_f)
  =-a_f(t_\lambda-t_f)
   +\tfrac q2\kappa_q\epsilon_\lambda t_\lambda^{(q-2)/2}
   +o(\epsilon_\lambda),
\]
and $t_\lambda\to t_f$, so
\begin{equation}\label{eq:exact-fold-scale}
 t_\lambda=t_f+
       \frac{\tfrac q2\kappa_q t_f^{(q-2)/2}}{a_f}\epsilon_\lambda
                +o(\epsilon_\lambda).
\end{equation}
Since $f'(t_f)=0$,
\[
 f(t_\lambda)=s_*\Theta_*-\tfrac12a_f(t_\lambda-t_f)^2
                 +O(\epsilon_\lambda^3)
              =s_*\Theta_*+O(\epsilon_\lambda^2).
\]
Substitution into the zero equation gives
\[
 0=\mathcal F_\lambda(t_\lambda,\theta_f)
  =s_*(\Theta_*-\theta_f)+\kappa_qt_f^{q/2}\epsilon_\lambda
   +o(\epsilon_\lambda),
\]
the quadratic term being $O(\epsilon_\lambda^2)$ and
$r_\lambda(t_\lambda,\theta_f)=o(\epsilon_\lambda)$. Hence
$\theta_f=\Theta_*+\kappa_qt_f^{q/2}\epsilon_\lambda/s_*
+o(\epsilon_\lambda)$. Multiplication by $\delta_\lambda$, together with
$\delta_\lambda\epsilon_\lambda=\delta_\lambda^{q-2}$, yields
\[
 \pc-p_f(\lambda)=\delta_\lambda\Theta_*
   +\frac{\kappa_qt_f^{q/2}}{s_*}\delta_\lambda^{q-2}
   +o(\delta_\lambda^{q-2}),
\]
which is \eqref{eq:exact-fold-asymptotic}. In fact, by
\eqref{eq:transition-leading-gap} and \eqref{eq:corrected-transition-gap},
\[
 \widehat H_\lambda=H_\lambda+K_{\alpha,q}\delta_\lambda^{q-2},
 \qquad K_{\alpha,q}=\frac{\kappa_qt_f^{q/2}}{s_*}>0 .
\]
Since $\lambda(6-q)d_q\delta_\lambda^{(4-q)/2}=4\pi b^2$, we have
\[
 K_{\alpha,q}\delta_\lambda^{q-2}
 =D_{\alpha,q}\lambda^{-2(q-2)/(4-q)},\qquad
 D_{\alpha,q}=K_{\alpha,q}
       \left(\frac{4\pi b^2}{(6-q)d_q}\right)^{2(q-2)/(4-q)}.
\]
This gives \eqref{eq:two-term-lambda-form}. The explicit coefficients
are evaluated in the proof of Theorem~\ref{thm:exact-count-main}.

\textit{Step 3. We establish the global count and the spectral conclusions.}
For $\theta\in J$, Lemma \ref{lem:transition-reduction} gives a
one-to-one correspondence between scalar roots and concentrating
classes. Since their actions tend to $c_*>0$ and
$E_{p,\lambda}(G_{\lambda,p})\to0$, the small branch gives one more class.
Theorem \ref{thm:asymptotic-transition} covers the complement of
$J$ with fixed relative margins, including $\eta/\delta_\lambda\to0$
and exponents separated from $\pc$. It gives the one-class and
three-class counts and nondegeneracy there. Together these regions cover $3\le p<\pc$ and give
\eqref{eq:exact-fold-count} and uniqueness of the turning exponent.

For the spectra fix $p$ with $\theta=(\pc-p)/\delta_\lambda\in J$
and write $j(\tau)=j_{\lambda,p}(\tau)$ and $t=\tau/\delta_\lambda$.
Differentiation at fixed $p$ gives
\begin{equation}\label{eq:fold-action-derivatives}
 j'(\tau)=\frac{2\pi b^2}{t}\mathcal F_\lambda(t,\theta),\qquad
 j''(\tau)=\frac{2\pi b^2}{\delta_\lambda t}
 \left(\partial_t\mathcal F_\lambda(t,\theta)
 -\frac{\mathcal F_\lambda(t,\theta)}{t}\right).
\end{equation}
At a root the last term vanishes. In coordinates $(\tau,y)$ the
stationarity equation gives $y_\tau=-H_{yy}^{-1}H_{y\tau}$.
Completing the square in the second variation at a critical point yields
\[
 H''[(a,h),(a,h)]
    =H_{yy}[h-a y_\tau,h-a y_\tau]+j''(\tau)a^2 .
\]
Here $H$ is written in the variable $\tau$ instead of $\log t$.
The first block is invertible of index one. By
\eqref{eq:fold-action-derivatives}, at a root we have
\[
 \ind_{\rad}(U)=1+\mathbf1_{\{\partial_t\mathcal F_\lambda<0\}},
 \qquad
 \nu_{\rad}(U)=\mathbf1_{\{\partial_t\mathcal F_\lambda=0\}} .
\]
At the double root the radial kernel is the image of
$\Span\{(1,y_\tau)\}$ under the coordinate differential.
At the two simple roots,
$\partial_t\mathcal F_\lambda(t_-,\theta)>0>
\partial_t\mathcal F_\lambda(t_+,\theta)$, so the radial indices
are one and two. Remark~\ref{rem:angular-comparison} gives the full
indices and kernels.
Finally $\mathcal F_\lambda>0$ on $(t_-(\theta),t_+(\theta))$, so $j'>0$
there by \eqref{eq:fold-action-derivatives} and
\[
 j(\delta_\lambda t_+)-j(\delta_\lambda t_-)
 =\int_{\delta_\lambda t_-}^{\delta_\lambda t_+}
    \frac{2\pi b^2}{t}\mathcal F_\lambda(t,\theta)\dd\tau>0,
\]
which strictly orders the two actions, the smaller one carrying index one.
\end{proof}

\subsubsection{The logarithmic correction}

For $q=3$, Lemma~\ref{lem:cubic-reduction} gives the corresponding
$C^2$ scale equation near the maximum with $a=d_\lambda$.

\begin{theorem}\label{thm:cubic-count}
Let $0<\alpha<3$ and $q=3$. For all sufficiently large $\lambda$
the count, action ordering and spectral conclusions of
Theorem~\ref{thm:exact-count-main}\textup{(i)--(ii)} hold.
The two concentrating branches meet quadratically. With $\ell_\lambda=\log\lambda$, $\mathcal L_\lambda=\log\ell_\lambda$
and $\mathcal A_\alpha=\log(6b^2)-\gamma_E-5/3$, we have
\begin{equation}\label{eq:cubic-gap}
 \pc-p_f(\lambda)=\frac{4d_\lambda}{27s_*}
 \left(1-\frac{2\mathcal L_\lambda+\mathcal A_\alpha}{\ell_\lambda}
       +\frac{(3\mathcal L_\lambda+3\mathcal A_\alpha-2)\mathcal L_\lambda}{\ell_\lambda^2}+O(\ell_\lambda^{-2})\right).
\end{equation}
\end{theorem}

\begin{proof}
Put
\[
 \theta=\frac{\eta}{d_\lambda},\quad
 f(t)=t-t^{3/2},\quad t_0=\frac49,\quad
 \theta_0=\frac{f(t_0)}{s_*}=\frac4{27s_*}.
\]
Theorem~\ref{thm:critical-exact-two} proves the assertions at
$p=\pc$. For $3\le p<\pc$, Proposition~\ref{prop:all-bounded-peaks-small}
gives the small solution.

\noindent \textit{Step 1. We locate the possible concentration scales of all
solutions other than $G_{\lambda,p}$.}
For any sequence of such solutions as $\lambda\to\infty$,
Proposition \ref{prop:cubic-scale-bound} gives
\begin{equation}\label{eq:cubic-all-peaks}
 r:=\frac{b^2 k}{d_\lambda}\lesssim1,\qquad
 1=s_*\frac{\theta}{r}+\sqrt r+o(1),\qquad
 s_*\theta=f(r)+o(1).
\end{equation}
In particular $\theta\le\theta_0+o(1)$. If $\liminf\theta>0$,
then $r\sim1$. By Lemma \ref{lem:cubic-reduction} the modulated scale
satisfies $t=\tau/d_\lambda\simeq r$. Thus
\[
 \theta\to\bar\theta>0,\quad t\to\bar t
 \quad\Longrightarrow\quad f(\bar t)=s_*\bar\theta .
\]

\noindent \textit{Step 2. We count the solutions for $\theta$ near $\theta_0$
and derive the expansion of $p_f(\lambda)$.}
Choose $I=[t_1,t_2]\Subset(0,\infty)$ and $J=[\theta_1,\theta_2]$ with
\[
 t_1<t_0<t_2,\qquad
 0<\theta_1<\theta_0<\theta_2,\qquad
 \max\{f(t_1),f(t_2)\}<s_*\theta_1 .
\]
Since $f'(t)=1-3\sqrt t/2$, every limiting root for $\theta\in J$
lies in the interior of $I$. This inclusion is uniform for the
modulated scales. Otherwise choose $t_n\notin I$ and extract
$\theta_n\to\bar\theta\in J$, $r_n\to\bar r>0$ by \eqref{eq:cubic-all-peaks}.
Since $f(\bar r)=s_*\bar\theta$ and $t_n/r_n\to1$ by
Lemma~\ref{lem:cubic-reduction}, we get $t_n\to\bar r\in\operatorname{int} I$,
a contradiction. The same lemma identifies the solution at each scale.
Conversely, distinct
roots give distinct solutions by Lemma~\ref{lem:uniform-modulation}.
Their actions tend to $c_*>0$ by \eqref{eq:cubic-reduced-energy},
whereas $E_{p,\lambda}(G_{\lambda,p})\to0$. Thus, for large $\lambda$,
\[
 \#\mathcal T_{\lambda,p}
 =1+\#\{t\in I:\mathcal F_{d_\lambda}(t,\theta)=0\}
 \qquad(\theta\in J).
\]
Write $F(t,\theta)=\mathcal F_{d_\lambda}(t,\theta)$. By
\eqref{eq:cubic-scalar},
\[
 \chi_{d_\lambda} =1+\frac{\mathcal L_\lambda+\log(2b)}{\ell_\lambda}, \qquad F(t,\theta)
 =t-\chi_{d_\lambda}t^{3/2}-s_*\theta +O_{C^2(I)}(\ell_\lambda^{-1}).
\]
Uniformly for $\theta\in J$,
\begin{align*}
 F(t_1,\theta),\,F(t_2,\theta)&<0,\qquad
 F_t(t_1,\theta)>0>F_t(t_2,\theta),\\
 F_{tt}(t,\theta)&=-\frac{3\chi_{d_\lambda}}{4\sqrt t}+O(\ell_\lambda^{-1})<0,
 \qquad F_\theta(t,\theta)=-s_*+o(1)<0 .
\end{align*}

We next evaluate $M_\lambda(\theta)=\max_{t\in I}F(t,\theta)$
uniformly for $\theta\in J$. Put
\[
 \chi=1+\frac{2\mathcal L_\lambda+\mathcal A_\alpha}{2\ell_\lambda},\qquad
 g(t)=t-\chi t^{3/2},\qquad
 \bar t=\frac{t_0}{\chi^2}.
\]
The refined expansion in Lemma~\ref{lem:cubic-reduction} gives
\[
 F(t,\theta)=g(t)-s_*\theta+
             \frac{t^{3/2}}{2\ell_\lambda}\log(t/t_0)+O(\ell_\lambda^{-2}).
\]
The maximum of $g$ is attained at $\bar t$, which belongs to the
interior of $I$ for large $\lambda$. Since
$g''(t)=-3\chi/(4\sqrt t)$ is bounded above by a negative constant
on $I$ and $t^{3/2}\log(t/t_0)$ has bounded derivative there,
\[
 F(t,\theta)-F(\bar t,\theta)
 \le -c(t-\bar t)^2+\frac{C}{\ell_\lambda}|t-\bar t|+\frac{C}{\ell_\lambda^2}
 \le\frac{C'}{\ell_\lambda^2}.
\]
Taking $t=\bar t$ for the lower bound, we obtain
\begin{align*}
 M_\lambda(\theta)
 &=g(\bar t)-s_*\theta+\frac{\bar t^{3/2}}{2\ell_\lambda}\log(\bar t/t_0)
     +O(\ell_\lambda^{-2})\\
 &=\frac4{27}\left(\chi^{-2}-\frac{2\log\chi}{\ell_\lambda\chi^3}\right)
     -s_*\theta+O(\ell_\lambda^{-2}).
\end{align*}
Since $\chi\to1$ and $\theta_1<4/(27s_*)<\theta_2$, we have
$M_\lambda(\theta_1)>0>M_\lambda(\theta_2)$ for all large $\lambda$.
Lemma~\ref{lem:maximum-count} now gives a unique zero $\theta_f$
of $M_\lambda$ and the count \eqref{eq:maximum-count}. Taking
$a=d_\lambda$ in \eqref{eq:maximum-curvature} shows that
$p_f(\lambda)=\pc-d_\lambda\theta_f$ is a quadratic turning point.
At $\theta=\theta_f$ the preceding formula yields
\[
 \frac{27s_*(\pc-p_f(\lambda))}{4d_\lambda}
 =\chi^{-2}-\frac{2\log\chi}{\ell_\lambda\chi^3}+O(\ell_\lambda^{-2}).
\]
By Taylor's formula,
\begin{align*}
 \chi^{-2}
 &=1-\frac{2\mathcal L_\lambda+\mathcal A_\alpha}{\ell_\lambda}
   +\frac{3(2\mathcal L_\lambda+\mathcal A_\alpha)^2}{4\ell_\lambda^2}
   +O\left(\frac{\mathcal L_\lambda^3}{\ell_\lambda^3}\right),\\
 \frac{2\log\chi}{\ell_\lambda\chi^3}
 &=\frac{2\mathcal L_\lambda+\mathcal A_\alpha}{\ell_\lambda^2}
   +O\left(\frac{\mathcal L_\lambda^2}{\ell_\lambda^3}\right).
\end{align*}
Since $\mathcal L_\lambda^3=o(\ell_\lambda)$, substitution gives \eqref{eq:cubic-gap}.

\noindent \textit{Step 3. We complete the subcritical count outside $J$.}
For $\theta\ge\theta_2$, \eqref{eq:cubic-uniqueness-side} gives
$\#\mathcal T_{\lambda,p}=1$. For $0<\theta\le\theta_1$,
pass to a subsequence with $\theta\to\bar\theta\in[0,\theta_1]$.
If $\bar\theta>0$, then
\[
 f(t)=s_*\bar\theta
 \quad\Longleftrightarrow\quad t\in\{\bar t_-,\bar t_+\},\qquad
 0<\bar t_-<t_0<\bar t_+<1,\qquad f'(\bar t_-)>0>f'(\bar t_+).
\]
On compact positive $t$-intervals, $F(\cdot,\theta)\to f-s_*\bar\theta$
in $C^1$. Each simple root therefore yields exactly one nearby root.
Localization excludes all other scales.

If $\bar\theta=0$, \eqref{eq:cubic-all-peaks} gives, after extraction,
\[
 \begin{cases}
  r\to1,&\liminf r>0,\\
  \eta>0\ \text{eventually},\quad b^2k/\eta=r/\theta\to s_*,&r\to0 .
 \end{cases}
\]
The first scale gives one solution since $f(1)=0$ and $f'(1)=-1/2$.

For the second scale take $a=\eta$
and $x=\tau/\eta$. Then $\vartheta=1$ and
\[
 \chi_\eta=\sqrt\theta\,\chi_{d_\lambda}
             +\frac{\sqrt\theta\log(1/\theta)}{2\ell_\lambda}\to0,\qquad
 \mathcal F_\eta(x,1)\longrightarrow x-s_*
 \quad\text{in }C^1_{\rm loc}(0,\infty).
\]
Thus there is exactly one root near $s_*$. The two scales satisfy
\[
 \tau_-\simeq s_*\eta,\qquad \tau_+\simeq d_\lambda,\qquad
 \tau_-/\tau_+\to0 .
\]
Lemma~\ref{lem:cubic-reduction} identifies every additional solution
at one of these scales. Since $\tau_-/\tau_+\to0$, the uniqueness
of the modulation in Lemma~\ref{lem:uniform-modulation} excludes
counting the same solution twice.

\noindent \textit{Step 4. We compare the actions of the three solutions.}
When two concentrating states coexist, let $\tau_-<\tau_+$ be
their scales. If $\tau_\pm\sim d_\lambda$, put $t_\pm=\tau_\pm/d_\lambda$.
Then $F>0$ on $(t_-,t_+)$ and
\[
 j_{\lambda,p}(\tau_+)-j_{\lambda,p}(\tau_-)
 =2\pi b^2d_\lambda\int_{t_-}^{t_+}\frac{F(t,\theta)}t\dd t>0.
\]
If $0<\eta=o(d_\lambda)$, then
\begin{gather*}
 |C_{\eta,p}-C_{d_\lambda,p}|
 \lesssim \eta|\log(\eta/d_\lambda)|=o(d_\lambda),\\
 j_{\lambda,p}(\tau_-)=C_{\eta,p}+O(\eta),\qquad
 j_{\lambda,p}(\tau_+)=C_{d_\lambda,p}+2\pi b^2d_\lambda(1-2/3+o(1)).
\end{gather*}
Thus $j_{\lambda,p}(\tau_+)-j_{\lambda,p}(\tau_-)\simeq2\pi b^2d_\lambda/3$.
Since $E_{p,\lambda}(G_{\lambda,p})\to0$ and
$j_{\lambda,p}(\tau_\pm)\to c_*>0$, in both cases the three classes
are distinct and
\[
 E_{p,\lambda}(G_{\lambda,p})<E_{p,\lambda}(B_{\lambda,p})
                             <E_{p,\lambda}(T_{\lambda,p}).
\]

\noindent \textit{Step 5. We determine the Morse index and the kernel of the
linearized operator at each solution.}
At a root $t$ the two Hessians agree. By \eqref{eq:cubic-scalar}
and the block decomposition in Theorem \ref{thm:exact-fold},
\[
 j_{\lambda,p}''(at)=\frac{2\pi b^2}{at}\partial_t\mathcal F_a(t,\vartheta),
 \qquad
 (\ind_{\rad}(U),\nu_{\rad}(U))=
 \begin{cases}
 (1,0),&\partial_t\mathcal F_a>0,\\
 (1,1),&\partial_t\mathcal F_a=0,\\
 (2,0),&\partial_t\mathcal F_a<0 .
 \end{cases}
\]
By \eqref{eq:cubic-all-peaks}, every concentrating state satisfies
$p>3$ for large $\lambda$.
Remark~\ref{rem:angular-comparison} gives
\[
 \ind(U)=\ind_{\rad}(U),\qquad
 \ker L_U=\ker(L_U|_{L^2_{\rad}})\oplus\Span\{\partial_iU:1\le i\le3\}.
\]
Proposition~\ref{prop:all-bounded-peaks-small} gives the assertions
for $G_{\lambda,p}$.
Every sequence of parameters admits a subsequence covered by
one of the preceding cases. This proves the conclusions uniformly
for $3\le p\le\pc$.
\end{proof}

\subsubsection{The maximum of the curve at prescribed height}
For $2<q<3$ we use the correction $\mathcal E(k,t)$
of Lemma~\ref{lem:scalar} and the interval $J=[0,T]$ in
\eqref{eq:box}.
We now let $p$ vary below $\pc$ and trace the curve of concentrating
solutions at fixed $\lambda$. Define
\begin{equation}\label{eq:lambdamap}
 p(k,t)=\pc-k\mathcal E(k,t),\qquad
 \Lambda(k,t)=t k^{-(q-2)(1-a_{p(k,t)})}.
\end{equation}
For $t>0$ and $\mathcal E(k,t)\ge0$ these parameters give solutions
with $\lambda=\Lambda(k,t)$. The continuation to $\mathcal E<0$
will be used only to locate the zero at the end of the curve.

\begin{lemma}\label{lem:graph}
For each sufficiently large $\lambda$ and $0<t\le T$ the equation
$\Lambda(k,t)=\lambda$ has exactly one root $k=k_\lambda(t)$ in
$(0,k_0)$. It is strictly increasing in $t$. Put
\[
 \theta_\lambda(t)=\lambda^{2/(q-2)} k_\lambda(t)\mathcal E(k_\lambda(t),t),
 \qquad \theta(t)=t^{2/(q-2)}e_0(t).
\]
Then
\begin{equation}\label{eq:graph}
 \max_{0\le j\le2}\ \sup_{0<t\le T}
 \left|(t\partial_t)^j\big(t^{-2/(q-2)}\theta_\lambda(t)-e_0(t)\big)\right|
 \longrightarrow0 .
\end{equation}
\end{lemma}
\begin{proof}
Let $x=\log k$ and $u=\log t$. Since
$a_p-1/2=(\pc-p)/(2(p-1))$, the parameter equation reads
\begin{equation}\label{eq:log}
 u-\log\lambda=\frac{q-2}{2} x+g(x,u),\qquad
 g=-\frac{(q-2)k\mathcal E(k,t)}{2(p(k,t)-1)}x .
\end{equation}
Lemma~\ref{lem:scalar} yields
$|\partial_x^i\partial_u^j g|\le C k(1+|\log k|)$ for $i+j\le2$.
For $k_0$ small, $(q-2)/2+g_x\ge(q-2)/4>0$.
The right side of \eqref{eq:log} tends to $-\infty$ as $x\to-\infty$
and is bounded below at $\log k_0$ uniformly in $u\le\log T$.
Thus for large $\lambda$ there is a unique solution, with
\[
 k_\lambda(t)=(t/\lambda)^{2/(q-2)}e^{-2g(x,u)/(q-2)}
 \le C(T/\lambda)^{2/(q-2)}\to0.
\]
Implicit differentiation gives
\[
 x'=\frac{1-g_u}{(q-2)/2+g_x}=\frac2{q-2}+o(1),\qquad
 x''=-\frac{g_{uu}+2g_{xu}x'+g_{xx}(x')^2}{(q-2)/2+g_x}=o(1).
\]
In particular $k_\lambda'(t)=k_\lambda(t)x'/t>0$. Put
$\widetilde g_\lambda(u)=g(x(u),u)$. Then
\[
 \widetilde g_\lambda'=g_x x'+g_u=o(1),\qquad
 \widetilde g_\lambda''=g_{xx}(x')^2+2g_{xu}x'+g_{uu}+g_x x''=o(1)
\]
uniformly for $u\le\log T$. By \eqref{eq:log},
\[
 k_\lambda(t)(\lambda/t)^{2/(q-2)}=e^{-2\widetilde g_\lambda(u)/(q-2)},\qquad
 t^{-2/(q-2)}\theta_\lambda(t)
 =e^{-2\widetilde g_\lambda(u)/(q-2)}\mathcal E(e^{x(u)},e^u).
\]
Along the curve $D_t=\partial_u=x'\Eul+t\partial_t$ on functions
of $(k,t)$. Since $x',x''$ and $t$ are bounded, \eqref{eq:E} and
the product rule give \eqref{eq:graph}.
\end{proof}

For $p<\pc$ the slope $y_t'(0)$ determines the exponent gap.
The following result identifies the only turning point.
\begin{theorem}\label{th:main}
Let $0<\alpha<3$ and $2<q<3$. For every sufficiently large
$\lambda$ and $3\le p<\pc$, the positive solutions of
\eqref{eq:problem} other than $G_{\lambda,p}$, up to translation,
are in one-to-one correspondence with the roots of
\begin{equation}\label{eq:root}
 \theta_\lambda(t)=\lambda^{2/(q-2)}(\pc-p),\qquad 0<t\le T .
\end{equation}
The function $\theta_\lambda$ in Lemma~\ref{lem:graph} has a unique
critical point $t_\lambda$, a nondegenerate maximum. In particular,
\[
  \pf(\lambda)=\pc-\lambda^{-2/(q-2)}\theta_\lambda(t_\lambda)
\]
gives the unique threshold in \eqref{eq:count}. The two concentrating
branches meet quadratically there, and
$\lambda^{2/(q-2)}(\pc-\pf(\lambda))\to C_{\alpha,q}$.
\end{theorem}

\begin{proof}
\textit{Step 1. We establish the correspondence between roots and solutions.}
For a root $t$ of \eqref{eq:root}, write $k=k_\lambda(t)$. Then
\[
 e=\frac{\pc-p}{k}=\mathcal E(k,t)\ge0,\qquad
 p(k,t)=p,\qquad \Lambda(k,t)=\lambda .
\]
Lemma~\ref{lem:scalar} gives $\sigma=0$. The corresponding positive
radial solution attains its maximum at zero, with height
$k_\lambda(t)^{-a_p}\ge(\sup_{0<u\le T} k_\lambda(u))^{-1/2}\to\infty$.
At fixed $p$, $t_1<t_2$ gives
$k_\lambda(t_1)^{-a_p}>k_\lambda(t_2)^{-a_p}$ by Lemma~\ref{lem:graph}.
Since translation preserves the maximum, distinct roots give distinct
classes. Conversely, any sequence of additional centered solutions with
$\lambda_n\to\infty$ satisfies $p_n\to\pc$ and $U_n(0)\to\infty$ as
shown at the start of this section. Thus Proposition~\ref{prop:forced}
and Lemma~\ref{lem:scalar} give, for all large $n$,
\[
 e_n=\mathcal E(k_n,t_n),\qquad
 \Lambda(k_n,t_n)=\lambda_n
 \ \Longrightarrow\ k_n=k_{\lambda_n}(t_n),\qquad
 \theta_{\lambda_n}(t_n)=\lambda_n^{2/(q-2)}(\pc-p_n).
\]
By uniqueness of the corrected profile, $U_n$ is the solution
constructed from $t_n$. Thus a sequence of classes missed by the
construction cannot exist.

\textit{Step 2. We prove uniqueness and nondegeneracy of the maximum.}
With $D_t=t\partial_t$, set
\[
 g_0(t)=\frac{2}{q-2}e_0(t)+t e_0'(t),\qquad
 g_\lambda(t)=t^{-2/(q-2)} D_t\theta_\lambda(t).
\]
By \eqref{eq:strict},
\[
 g_0(0)>0,\qquad g_0(\tc)<0,\qquad
 g_0'(t)=\frac q{q-2}e_0'(t)+t e_0''(t)<0.
\]
Thus $g_0$ has a unique zero $\tf\in(0,\tc)$.
Let $w_\lambda(t)=t^{-2/(q-2)}\theta_\lambda(t)$. By \eqref{eq:graph},
\[
 g_\lambda=\frac2{q-2}w_\lambda+D_t w_\lambda\to g_0,\qquad
 D_tg_\lambda=\frac2{q-2}D_tw_\lambda+D_t^2w_\lambda\to D_tg_0
\]
uniformly on $(0,T]$. Choose $\varepsilon\in(0,\tf)$. For large
$\lambda$,
\[
 \inf_{0<t\le\varepsilon}g_\lambda(t)\ge\tfrac12g_0(\varepsilon)>0,\qquad
 \max_{[\varepsilon,T]}g_\lambda'
 \le\tfrac12\max_{[\varepsilon,T]}g_0'<0,\qquad g_\lambda(\tc)<0 .
\]
Hence $g_\lambda$ has a unique zero $t_\lambda$. Since
$g_0(t_\lambda)=o(1)$ and $g_0$ vanishes only at $\tf$, we get
$t_\lambda\to\tf$. Differentiating
$\theta_\lambda'=t^{(4-q)/(q-2)}g_\lambda$ at this zero gives
$\theta_\lambda''(t_\lambda)=t_\lambda^{(4-q)/(q-2)}g_\lambda'(t_\lambda)<0$.

\textit{Step 3. The curve $\theta_\lambda$ starts at zero as $t\downarrow0$,
increases to its unique maximum, then decreases to a negative value
at $T$.} Its zero on the decreasing interval is exactly the critical
solution of Theorem~\ref{th:endpoint}. Since $k,\lambda>0$,
the endpoint $t=0$ gives no solution. Setting
\[
 \pf(\lambda)=\pc-\lambda^{-2/(q-2)}\theta_\lambda(t_\lambda)
\]
and adding the small solution to the root count yields
\[
 \#\mathcal T_{\lambda,p}
 =1+\#\{t\in(0,T]:\theta_\lambda(t)=\lambda^{2/(q-2)}\eta\}
 =1+\begin{cases}
  0,&\lambda^{2/(q-2)}\eta>\theta_\lambda(t_\lambda),\\
  1,&\lambda^{2/(q-2)}\eta=\theta_\lambda(t_\lambda),\\
  2,&0<\lambda^{2/(q-2)}\eta<\theta_\lambda(t_\lambda).
 \end{cases}
\]
This is \eqref{eq:count}. By \eqref{eq:graph},
$\theta_\lambda(t_\lambda)\to\theta(\tf)=C_{\alpha,q}>0$.
Solving \eqref{eq:root} for $p$ gives
$p(t)=\pc-\lambda^{-2/(q-2)}\theta_\lambda(t)$.
Since $\theta_\lambda'(t_\lambda)=0$ and
$\theta_\lambda''(t_\lambda)<0$, differentiation yields
\[
 p'(t_\lambda)=0,\qquad
 p''(t_\lambda)=-\lambda^{-2/(q-2)}\theta_\lambda''(t_\lambda)>0.
\]
For $H(t)=k_\lambda(t)^{-a_{p(t)}}$, the term containing
$p'(t_\lambda)$ vanishes, so
\[
 \frac{H'(t_\lambda)}{H(t_\lambda)}
 =-a_{p_f(\lambda)}\frac{k_\lambda'(t_\lambda)}{k_\lambda(t_\lambda)}<0,
 \qquad
 \left.\frac{\mathrm d^2p}{\mathrm d H^2}\right|_{H=H(t_\lambda)}
 =\frac{p''(t_\lambda)}{H'(t_\lambda)^2}>0 .
\]
Since $H'(t_\lambda)\ne0$, the height is a local parameter.
Thus $\dd p/\dd H=0$ and $\dd^2p/\dd H^2>0$ at $H(t_\lambda)$
give quadratic contact.
\end{proof}

We next determine the correction to the maximum in
Theorem~\ref{th:main}. For $2<q<3$ it comes from the difference
between the $q$-th powers of the normalized bubble and its
algebraic tail.

\begin{proposition}\label{prop:low-q-second-term}
Let $0<\alpha<3$ and $2<q<3$. If $\tf$ is the maximizer in
\eqref{eq:defe}, then, as $\lambda\to\infty$,
\[
 \pc-\pf(\lambda)
 =C_{\alpha,q}\lambda^{-2/(q-2)}
 +D_{\alpha,q}\lambda^{-2(4-q)/(q-2)}
 +o\big(\lambda^{-2(4-q)/(q-2)}\big),
\]
where
\[
 D_{\alpha,q}=\frac{8\pc(6-q)b^4\,\Gamma((q-1)/2)}
 {3\sqrt\pi\,q(3-q)\Gamma(q/2)}\,\tf^{(6-q)/(q-2)}>0.
\]
\end{proposition}
\begin{proof}
We use the notation of Section~\ref{sec:invert}. Let $I\Subset(0,\tc)$
be a compact interval with $\tf$ in its interior.
All estimates below are uniform for $t\in I$ and $|e|\le M_0$ as in \eqref{eq:box},
unless $e$ has already been set equal to $\mathcal E(k,t)$. Put $p=\pc-ke$.
For $w$ from Proposition~\ref{prop:forced} and $\nu=2,q$, write
\[
 I_\nu(k,w)=\int_0^\infty R^{2-\nu}e^{-\nu R}
                 \{\mu(R/k)w(R/k)\}^{\nu}\dd R,\qquad
 \mu(r)=\frac r{1+r}.
\]
By Lemma~\ref{lem:scalar}, the choice $e=\mathcal E(k,t)$ removes the forcing in \eqref{eq:aux}.
The scalar equation \eqref{eq:R} then reads
\begin{equation}\label{eq:low-q-mass}
 \mathcal E(k,t)=\frac{8\pi p}{D_p(z)}
        \big(I_2(k,w)-c_q t I_q(k,w)\big),\qquad
 z(r)=\frac{e^{-kr}w(r)}{1+r}.
\end{equation}
The minus sign in front of $I_q$ determines the sign of the
correction to the threshold.

\noindent\textit{Step 1. An order-$k$ estimate for the Hartree term.}
Write $\langle r\rangle=1+r$ and equip $X=C([0,\infty])$ with the uniform norm. By \eqref{eq:W} and \eqref{eq:approx},
\[
 W(r)=\frac{b^2}{\sqrt{b^4+r^2}},\quad w_*(r)=\langle r\rangle W(r),\quad
 v_t(R)=e^R y_t(R),\quad \wapp(r)=w_*(r)+v_t(kr)-b^2.
\]
By \eqref{eq:Phi}--\eqref{eq:B}, with
$\Phi(R,S)=\tfrac12(1-e^{-2\min(R,S)})e^{-2(S-R)_+}$, we have
\[
 v_t(R)=b^2+t\int_0^\infty\Phi(R,S) S^{2-q}e^{-(q-2)S}v_t(S)^{q-1}\dd S.
\]
Since $0\le\Phi\le\min(R,S,1)$ and $v_t$ is uniformly bounded, we
have $0\le v_t(R)-b^2\le C\min(R,1)$. In particular $\wapp(0)=1$ and
$\wapp$ is bounded above and away from zero.

Let $\max(3,2+\alpha)<p_0<\pc$. For small $k$ we have $p\ge p_0$.
For $r=|x|$ the two bounds we need in $\R^3$ are
\begin{equation}\label{eq:low-q-riesz}
 (I_\alpha*\langle\cdot\rangle^{-p_0})(x)\le C\langle r\rangle^{\alpha-3},\qquad
 (I_\alpha*\langle\cdot\rangle^{1-p_0})(x)\le C\langle r\rangle^{\alpha-2}.
\end{equation}
Here $\langle x\rangle=1+|x|$. For $r\le1$, both integrals are bounded by
local integrability of the kernel and $p_0>1+\alpha$.
For $r>1$, split the first integral into $|y|<r/2$,
$r/2\le |y|\le2r$ and $|y|>2r$. The first part is bounded by
$Cr^{\alpha-3}\int_{\R^3}\langle y\rangle^{-p_0}\dd y$. The other two are bounded
by $Cr^{\alpha-p_0}$, by integrating the kernel on $|x-y|\le3r$
and using $|x-y|\ge |y|/2$ on the last region. For the second integral
use $\langle y\rangle\le 2\langle r\rangle$ on $|y|\le2r$. Its remaining tail is
$O(r^{\alpha+1-p_0})=O(r^{\alpha-2})$.

Let $u$ satisfy $\|u-\wapp\|_X\le C_0 k$ for a fixed $C_0$, and put
$Z=e^{-kr}u/\langle r\rangle$. Since $|u-w_*|\le C k\langle r\rangle$, we obtain
\begin{align}
 |Z^p-W^{\pc}|&\le C k\langle r\rangle^{1-p_0},\label{eq:low-q-power1}\\
 |e^{kr}Z^{p-1}-W^{\pc-1}|&\le C k\langle r\rangle^{2-p_0}.\label{eq:low-q-power2}
\end{align}
In fact, we can write the two powers on the left as
$e^{-pkr}\langle r\rangle^{-p}u^p$ and $e^{-(p-2)kr}\langle r\rangle^{1-p}u^{p-1}$
before subtraction. Replacing the exponentials by one costs a factor
$Ckr$. Replacing $u$ by $w_*$ costs $Ck\langle r\rangle$, and changing $p$ to
$\pc$ costs at most $Ck(1+\log\langle r\rangle)$ by the mean value theorem.
In each case the remaining power of $\langle r\rangle$ is bounded by
$\langle r\rangle^{-p_0}$ or $\langle r\rangle^{1-p_0}$, respectively.
With $V_Z=I_\alpha*Z^p$, $V_W=I_\alpha*W^{\pc}$, we get
$|V_Z|+|V_W|\le C\langle r\rangle^{\alpha-3}$ and
$|V_Z-V_W|\le Ck\langle r\rangle^{\alpha-2}$ by \eqref{eq:low-q-riesz}--\eqref{eq:low-q-power1}.
For $F_p(Z)=V_Z Z^{p-1}$ we write
\begin{align*}
 e^{kr}F_p(Z)-F_{\pc}(W)
 &=(V_Z-V_W)e^{kr}Z^{p-1}
    +V_W(e^{kr}Z^{p-1}-W^{\pc-1}),\\
 V_Z Z^p-V_W W^{\pc}
 &=(V_Z-V_W)Z^p+V_W(Z^p-W^{\pc}).
\end{align*}
Inserting \eqref{eq:low-q-power1} and \eqref{eq:low-q-power2} gives
\begin{align}
 |e^{kr}F_p(Z)-F_{\pc}(W)|&\le Ck\langle r\rangle^{\alpha-1-p_0},\label{eq:low-q-source}\\
 |V_Z Z^p-V_W W^{\pc}|&\le Ck\langle r\rangle^{\alpha-2-p_0}.\label{eq:low-q-energy}
\end{align}
Both right sides are integrable in $\R^3$ since $p_0>2+\alpha$.
In particular $D_p(Z)=D_*+O(k)$.

\noindent\textit{Step 2. The error of the corrected profile.}
We prove the quantitative bounds
\begin{equation}\label{eq:low-q-rate}
 \|w-\wapp\|_X+|\sigma|\le Ck,\qquad D_p(z)=D_*+O(k)
\end{equation}
for the family of Proposition~\ref{prop:forced}.
For $Z_k[u](r)=e^{-kr}u(r)/(1+r)$ the operator in \eqref{eq:Aop} is
\[
 \cA_{k,p}(u)(r)=\int_0^\infty
 \frac{K_k(r,l)}{\mu(r)}\,l e^{kl}F_p(Z_k[u])(l)\dd l ,
 \qquad K_k(r,l)=\Phi(kr,kl)/k.
\]
Put $K_0(r,l)=\min(r,l)$. The explicit formula for $\Phi$ gives
\[
 0\le K_k\le K_0,\qquad
 0\le K_0-K_k\le Ckl\,K_0,\qquad
 \frac{K_0(r,l)}{\mu(r)}\le 1+l .
\]
In fact, the ratio $K_k/K_0$ is the product of
$(1-e^{-2u})/(2u)$ with $u=k\min(r,l)$ and $e^{-2k(l-r)_+}$.
Each factor differs from one by at most $Ckl$. At $r=0$ we use
continuity. Since $\cA_{0,\pc}(w_*)=w_*$, \eqref{eq:low-q-source} at $u=\wapp$
and $F_{\pc}(W)\le C\langle l\rangle^{\alpha-2-p_0}$ imply
\[
 \|\cA_{k,p}(\wapp)-w_*\|_X \le Ck\int_0^\infty l(1+l)\langle l\rangle^{\alpha-1-p_0}\dd l
 +Ck\int_0^\infty l^2(1+l)\langle l\rangle^{\alpha-2-p_0}\dd l \le Ck .
\]
Both integrands are $O(l^{1+\alpha-p_0})$ at infinity.

For \eqref{eq:Bop}, put $R=kr$ and $U_k(S)=\mu(S/k)\wapp(S/k)$. Directly,
\begin{equation}\label{eq:low-q-matching}
 U_k(S)-v_t(S)=d(S/k)-\frac{v_t(S)-b^2}{1+S/k},\qquad
 d(r)=rW(r)-b^2 .
\end{equation}
Here $|d(r)|\le C(1+r)^{-2}$ and the last quotient is bounded by
$Ck$. Define
\[
 J(f)(R)=\int_0^\infty \Phi(R,S) S^{2-q}e^{-(q-2)S} f(S)^{q-1}\dd S .
\]
Then $\cB_k(\wapp)(r)=(1+k/R)J(U_k)(R)$ and
$v_t(R)-b^2=tJ(v_t)(R)$. We have $|J(U_k)(R)|\le CR$.
By \eqref{eq:low-q-matching} and the Lipschitz bound for $x^{q-1}$ on bounded
nonnegative intervals,
\begin{align*}
 \norm{J(U_k)-J(v_t)}_X
 &\le C\int_0^\infty \min(S,1)S^{2-q}e^{-(q-2)S}
              \big((1+S/k)^{-2}+k\big)\dd S\\
 &\le Ck\int_0^\infty S^{2-q}e^{-(q-2)S}\dd S\le Ck .
\end{align*}
The last step uses $S(1+S/k)^{-2}\le k$ and $2<q<3$.
Since $|J(U_k)(R)|\le CR$, we get
\[
 \|\cB_k(\wapp)-J(v_t)(k\,\cdot)\|_X
 \le \|J(U_k)-J(v_t)\|_X+k\sup_{R>0}\frac{|J(U_k)(R)|}{R}\le Ck .
\]

For $x=(w-\wapp,\sigma)$ denote the left sides minus the right sides
of \eqref{eq:system} by $\mathcal H(x)$, including the condition at zero. Then
\[
 \mathcal H(0)=\big(w_*-\cA_{k,p}(\wapp)
        +t[J(v_t)(k\,\cdot)-\cB_k(\wapp)],\,0\big)=O_{X\times\R}(k).
\]
By Lemma~\ref{lem:inverse}, $L=\mathcal H'(0)$ satisfies $\|L^{-1}\|\le C$.
The map $x\mapsto x-L^{-1}\mathcal H(x)$ has Lipschitz constant at
most $1/2$ on the ball of Proposition~\ref{prop:forced}. Comparing its fixed point
with its value at zero gives $\|x\|\le\|x\|/2+C\|\mathcal H(0)\|$.
This proves the first bound in \eqref{eq:low-q-rate}. Applying \eqref{eq:low-q-energy}
with $u=w$ proves the second.

\noindent\textit{Step 3. The finite difference of the two power integrals.}
Write
\[
 M(t)=\int_0^\infty y_t(R)^2\dd R,\qquad
 Q(t)=\int_0^\infty R^{2-q}y_t(R)^q\dd R.
\]
We claim that
\begin{equation}\label{eq:low-q-moments}
 I_2(k,w)=M(t)+O(k),\qquad
 I_q(k,w)=Q(t)-B_{\alpha,q}k^{3-q}+O(k),
\end{equation}
where
\begin{equation}\label{eq:low-q-Bdef}
 B_{\alpha,q}=\int_0^\infty r^{2-q}
 \big[b^{2q}-(rW(r))^q\big]\dd r>0 .
\end{equation}
Since $0<rW(r)=b^2r/\sqrt{b^4+r^2}<b^2$ and
$b^2-rW(r)=O(r^{-2})$ at infinity, the integrand is positive,
$O(r^{2-q})$ at zero and $O(r^{-q})$ at infinity.
Thus $q<3$ gives integrability at zero and $q>2$ gives a finite
first moment at infinity.

By \eqref{eq:low-q-rate}, replacing $w$ by $\wapp$ in $I_\nu$ costs at most
$Ck\int_0^\infty R^{2-\nu}e^{-\nu R}\dd R=O(k)$ for $\nu=2,q$.
For the remaining difference with $\nu=2$, \eqref{eq:low-q-matching} gives
\[
 |I_2(k,\wapp)-M(t)|
 \le C\int_0^\infty e^{-2R}\big((1+R/k)^{-2}+k\big)\dd R\le Ck .
\]
For $\nu=q$, \eqref{eq:low-q-matching} gives
$U_k(R)=v_t(R)+d(R/k)+O(k)$. The four arguments below are nonnegative
and uniformly bounded. Integrating the second derivative of $x^q$
over the two increments, we obtain
\begin{align*}
 &\big|(v_t(R)+d(R/k))^q-v_t(R)^q-(b^2+d(R/k))^q+b^{2q}\big|\\
 &\quad=q(q-1)\left|\int_{b^2}^{v_t(R)}\int_0^{d(R/k)}
                        (x+y)^{q-2}\dd y\dd x\right|\\
 &\quad\le C|v_t(R)-b^2|\,|d(R/k)|\le CR(1+R/k)^{-2}\le Ck .
\end{align*}
Here we used $|v_t(R)-b^2|\le CR$ and $|d(r)|\le C(1+r)^{-2}$.
Consequently
\[
 U_k(R)^q-v_t(R)^q
 =\big((R/k)W(R/k)\big)^q-b^{2q}+O(k)
\]
uniformly for $R\ge0$. Integrating against $R^{2-q}e^{-qR}$ and
setting $R=kr$ yields
\[
 I_q(k,w)-Q(t)
 =-k^{3-q}\int_0^\infty e^{-qkr}r^{2-q}
        \big[b^{2q}-(rW(r))^q\big]\dd r+O(k).
\]
Since $0\le 1-e^{-qkr}\le qkr$, the finite first moment in \eqref{eq:low-q-Bdef}
bounds the cost of dropping the exponential by $O(k^{4-q})$.
This proves the claim.

Finally, put $r=b^2x$ in \eqref{eq:low-q-Bdef}. Since $3-q>0$
and the bracket below is $O(x^{-2})$ at infinity, the boundary terms
vanish upon integration by parts.
The beta integral gives
\begin{align}
 \frac{B_{\alpha,q}}{b^6}
 &=\int_0^\infty x^{2-q}\left[1-
       \frac{x^q}{(1+x^2)^{q/2}}\right]\dd x \notag\\
 &=\frac{q}{3-q}\int_0^\infty\frac{x^2}{(1+x^2)^{1+q/2}}\dd x
 =\frac{\sqrt{\pi}\,\Gamma((q-1)/2)}{2(3-q)\Gamma(q/2)}.\label{eq:low-q-Bvalue}
\end{align}

\noindent\textit{Step 4. The second term in the threshold expansion.}
The half-line identity \eqref{eq:slopemass} gives
\[
 \frac{8\pi\pc}{D_*}\big(M(t)-c_q tQ(t)\big)
 =-\frac1{s_*} y_t'(0)=e_0(t).
\]
Using $p=\pc+O(k)$, \eqref{eq:low-q-rate} and \eqref{eq:low-q-moments} in \eqref{eq:low-q-mass}, we obtain
\begin{equation}\label{eq:low-q-escalar}
 \mathcal E(k,t)=e_0(t)+\frac{8\pi\pc c_q B_{\alpha,q}}{D_*}\,t k^{3-q}+O(k).
\end{equation}
In fact, the deficit in $I_q$ contributes to $I_2-c_qtI_q$ the term
$-c_qt(-B_{\alpha,q}k^{3-q})=c_qtB_{\alpha,q}k^{3-q}>0$ for $t>0$.

For fixed $\lambda$, let $k=k_\lambda(t)$ be the solution in Lemma~\ref{lem:graph}.
Equation \eqref{eq:log} reads
\[
 \log(t/\lambda)=\frac{q-2}{2}\log k
 -\frac{(q-2)k\mathcal E(k,t)}{2(p-1)}\log k .
\]
Since $k\to0$ uniformly on $I$ and $\mathcal E$ is bounded,
\[
 \log\frac{k}{(t/\lambda)^{2/(q-2)}}
 =\frac{k\mathcal E(k,t)}{p-1}\log k=O(k|\log k|)=o(1).
\]
Thus $k\simeq(t/\lambda)^{2/(q-2)}$. Substituting this bound yields
\[
 k_\lambda(t)=(t/\lambda)^{2/(q-2)}
 \big(1+O(\lambda^{-2/(q-2)}\log\lambda)\big).
\]
Put $\varepsilon_\lambda=\lambda^{-2(3-q)/(q-2)}$. Since
$\lambda^{-2/(q-2)}\log\lambda/\varepsilon_\lambda=\lambda^{-2}\log\lambda\to0$,
\eqref{eq:low-q-escalar} gives, uniformly on $I$,
\begin{align}
 \theta_\lambda(t)
 &=\lambda^{2/(q-2)} k_\lambda(t)\mathcal E(k_\lambda(t),t)
   =\theta(t)+\varepsilon_\lambda H(t)+o(\varepsilon_\lambda),\label{eq:low-q-curve}\\
 H(t)&=\frac{8\pi\pc c_q B_{\alpha,q}}{D_*}\,
                     t^{(6-q)/(q-2)}.\notag
\end{align}
Theorem~\ref{th:main} and its proof give $t_\lambda\to\tf$ and
$\lambda^{2/(q-2)}(\pc-p_f(\lambda))=\theta_\lambda(t_\lambda)
=\max_{0<t\le T}\theta_\lambda(t)$. In particular $t_\lambda\in I$
for large $\lambda$. Evaluating \eqref{eq:low-q-curve} at $\tf$ and $t_\lambda$
and using $\theta(t_\lambda)\le\theta(\tf)$, we find
\[
 C_{\alpha,q}+\varepsilon_\lambda H(\tf)+o(\varepsilon_\lambda) =\theta_\lambda(\tf)\le
 \theta_\lambda(t_\lambda) \le C_{\alpha,q}+\varepsilon_\lambda H(t_\lambda)+o(\varepsilon_\lambda).
\]
Hence
\[
 0\le\frac{\theta_\lambda(t_\lambda)-\theta_\lambda(\tf)}{\varepsilon_\lambda}
 \le H(t_\lambda)-H(\tf)+o(1)\to0
\]
by continuity of $H$. Thus
\[
 \pc-\pf(\lambda)=C_{\alpha,q}\lambda^{-2/(q-2)}
 +H(\tf)\lambda^{-2(4-q)/(q-2)}+o\big(\lambda^{-2(4-q)/(q-2)}\big).
\]
Using $1+2(4-q)/(q-2)=(6-q)/(q-2)$, $c_q=(6-q)/(2q)$,
$D_*=3\pi^2b^2/4$ and \eqref{eq:low-q-Bvalue}, we obtain
\[
 H(\tf)=\frac{8\pi\pc c_q B_{\alpha,q}}{D_*}
         \tf^{(6-q)/(q-2)}
 =\frac{8\pc(6-q)b^4\,\Gamma((q-1)/2)}
        {3\sqrt\pi\,q(3-q)\Gamma(q/2)}\,
   \tf^{(6-q)/(q-2)}>0 .
\]
This gives the stated coefficient.
\end{proof}

\subsection{Action ordering, Morse indices and kernels}\label{sec:spectral}
For $3\le p\le\pc$ we have $2<6p/(3+\alpha)\le6$.
Thus \eqref{eq:HLS-bilinear} and \eqref{eq:power-products} apply.
They give $E_{p,\lambda}\in C^2(H^1,\R)$ also for the original
action, by using absolute values in the powers. At a positive solution
its Hessian is \eqref{eq:linearization-intro}. We use the angular
comparison in Remark~\ref{rem:angular-comparison}, proved using
Lemma~\ref{lem:angular-kernels} and Theorem~\ref{thm:angular-spectrum}.
Thus the full index equals the radial one and the nonradial kernel consists
of the three translation modes. Theorems~\ref{thm:critical-exact-two},
\ref{thm:exact-fold} and~\ref{thm:cubic-count} give the radial indices
for $3\le q<4$. For $2<q<3$ we use the spectral gap at $W$ and
Hardy's inequality to determine the index of the smaller-scale branch.

\begin{theorem}\label{th:ind}
Fix $0<\alpha<3$ and $2<q<3$. For every sufficiently large
$\lambda$, the following assertions hold.
\begin{enumerate}
\item At $p=\pc$, the indices of $G_\lambda^c,S_\lambda^c$ are $1,2$,
respectively. Both are nondegenerate modulo translations.
\item If $\pf(\lambda)<p<\pc$, let $G=G_{\lambda,p}$ be the small
solution and let $B=B_{\lambda,p}$, $T=T_{\lambda,p}$ be the
concentrating solutions in order of increasing scale. Then
\[
 E(G)<E(B)<E(T),\qquad (\ind(G),\ind(B),\ind(T))=(1,1,2).
\]
All three are nondegenerate modulo translations.
\item At $p=\pf(\lambda)$ the concentrating solution has index
one and radial nullity one. For $3\le p\le\pf(\lambda)$ the small
solution has index one and is nondegenerate modulo translations.
\end{enumerate}
\end{theorem}

\begin{proof}

\textit{Step 1. We vary the prescribed height at fixed $\lambda,p$.}
Set $x=\log k$, $t=\lambda k^{(q-2)(1-a_p)}$ and $e=\eta/k$. Define
\[
 U(x,p)(r)=k^{-a_p}z(r/k),\qquad
 \chi_k(r)=k^{-a_p-2}\chi(r/k).
\]
Here $z$ is the corrected profile from Proposition~\ref{prop:forced}.
We write $\sigma(x,p)$ for its source coefficient after the same
substitution. On this family
\begin{equation}\label{eq:physical}
 (-\Delta+1)U-F_p(U)-\lambda U^{q-1}=\sigma\chi_k,\quad
 U(0)=k^{-a_p},\qquad (\partial_xU)(0)=-a_p k^{-a_p}.
\end{equation}
Here $U(0)$ denotes the value at the spatial origin. For $p\le\pc$
the first equation reads $E_{p,\lambda}'(U)=\sigma\chi_k$.
We use the differential equation itself on the auxiliary extension
$p>\pc$. Choose $\chi$ in \eqref{eq:pair} supported where $Z_W>0$.

To differentiate \eqref{eq:physical} in the original coordinates,
put $\rho(r)=(1+r)e^r$ and use the space of radial $u$ with
$\rho u\in X$, equipped with the norm $\norm{\rho u}_X$.
For fixed $k>0$ we have
$0<\min\{1,k\}\le(1+r)/(1+r/k)\le\max\{1,k\}$.
Thus scaling from $w$ to $u$ is an isomorphism onto this space.
Write \eqref{eq:physical}
using $(-\Delta+1)^{-1}$ and the boundary equation
$k^{a_p}U(0)=1$. The derivative in $(U,\sigma)$ is conjugate, at
fixed parameters, to the derivative of \eqref{eq:system} at the
corrected solution. It is invertible by Lemma~\ref{lem:inverse} and
\eqref{eq:correct}. The integral equation in original coordinates
is $C^2$ near each such point by the estimates of Lemma~\ref{lem:ops}
at fixed positive scale. In fact, $\rho U$ has a positive lower bound
locally in the parameters, and the derivatives of $\chi_k$ have
common compact support locally in $k$. The implicit function theorem
gives a $C^2$ family. Continuity of dilations of each element of $X$
in the uniform norm identifies it with our family.
In particular, locally in $(x,p)$ we have
\[
 c\rho^{-1}\le U\le C\rho^{-1},\qquad
 |U_x|+|U_p|+|U_{xx}|+|U_{xp}|+|U_{pp}|\le C\rho^{-1}.
\]
Since $q-3<0$, the lower bound gives $U^{q-3}\le C\rho^{3-q}$.
Thus for $i,j\in\{x,p\}$,
\[
 U^{q-3}|U_i U_j|\le C\rho^{3-q}\rho^{-2}=C\rho^{1-q}\in L^2(\R^3),\qquad
 U^{q-3}|U_i|\le C\rho^{3-q}\rho^{-1}=C\rho^{2-q}.
\]
In the Hartree term, differentiation in $p$ introduces at most
two factors of $\log U$, with $|\log U|\le C(1+r)$. The exponential
bounds and the splitting of $I_\alpha$ at radius one give $C^2$
dependence of $F_p(U)$ in $L^2$. Applying $(-\Delta+1)^{-1}$ in
\eqref{eq:physical} now gives $C^2$ dependence of $U$ in $H^2$.

With $U_x=\partial_xU$ at fixed $p$, define
$J(x,p)=\int_{\R^3}\chi_k U_x\dd\xi$. By changing variables,
\begin{equation}\label{eq:Jneg}
 \begin{aligned}
 k^{2a_p-1}J(x,p)
 &=\int_{\R^3}\chi\bigl[(D_k+(q-2)(1-a_p)t\partial_t-e\partial_e)z
       -a_p z-\xi\cdot\nabla z\bigr]\dd\xi\\
 &\longrightarrow-\int_{\R^3}\chi Z_W\dd\xi<0 .
 \end{aligned}
\end{equation}
In the first term the derivatives are those in \eqref{eq:box}.
They tend to zero locally by \eqref{eq:correct} and \eqref{eq:approx}.
For the gradient term one can integrate by parts against $\chi$.
This proves the sign uniformly throughout the indicated parameter set.

\textit{Step 2. We determine the sign of the source between the two roots.}
Since $\int\chi Z_z>0$, \eqref{eq:forcedP} yields
\begin{equation}\label{eq:sigma}
 \sigma(x,p)=\frac{k D_p(z)}{2p\int\chi Z_z}\big(e-\cR(k,t,e)\big).
\end{equation}
Since $\partial_p t=-(q-2)t a_p'\log k$, $\cR_e=o(1)$ and $\cR_t=O(1)$,
we have $k\cR_t\,\partial_p t=O(k|\log k|)=o(1)$.
Thus at each zero of $\sigma$, differentiation at fixed $x$ gives
\[
 \sigma_p=\frac{D_p(z)}{2p\int\chi Z_z}
 \left[-(1-\cR_e)-k\cR_t\,\partial_p t\right]<0
\]
for all large $\lambda$.
By Lemma~\ref{lem:graph} the zero set is a graph $p=P(x)$.
It has a strict quadratic minimum at $x_f=\log k_\lambda(t_\lambda)$.
Consequently
\begin{equation}\label{eq:signd}
 \sigma_x=-\sigma_p P'(x)\quad\text{at a zero},\qquad
 \sigma_{xx}(x_f,\pf)=-\sigma_p P''(x_f)>0 .
\end{equation}
At a fixed $\pf<p<\pc$ let $x_1<x_2$ denote the two roots.
For $x_1\le x\le x_2$, $t$ increases and $e$ decreases, so that
all parameters stay in \eqref{eq:box}. The source is negative
on $(x_1,x_2)$ by \eqref{eq:signd} and the exact count. Hence
\[
 E_{p,\lambda}(T_{\lambda,p})-E_{p,\lambda}(B_{\lambda,p})
          =\int_{x_1}^{x_2}\sigma(x,p)J(x,p)\dd x>0 .
\]
The remaining strict inequality follows from Proposition~\ref{prop:window}
and the vanishing action of the small solution.

\textit{Step 3. We compute the radial nullity.}
We claim that every radial $H^1$ kernel element $\phi$ belongs to
the weighted space of Step~1. Since $U$ is bounded and decays
exponentially, $U^{p-1}\phi\in L^1\cap L^2$. In the convolution
$I_\alpha*(U^{p-1}\phi)$ the kernel on the unit ball belongs to $L^1$
and the remainder is bounded. Hence multiplication by $U^{p-1}$
after convolution yields an $L^2$ function.
Thus $\phi\in H^2\subset L^\infty$ and the convolution is bounded.
The exterior equation for $\phi$ has local potential
$(p-1)V_U U^{p-2}+(q-1)\lambda U^{q-2}=o(1)$ and forcing
$O(e^{-(p-1)r})$. Comparing $\pm\phi$ with $C_\gamma e^{-\gamma r}$
on a sufficiently large exterior region gives $|\phi|\le C_\gamma
e^{-\gamma r}$ for every $0<\gamma<1$. Taking $\gamma>3-q$ shows
that the right side of $(-\Delta+1)\phi$ decays faster than $e^{-r}$.
The radial Green formula then gives $(1+r)e^r\phi\in X$. This proves the claim.

At a zero of $\sigma$, differentiation at fixed $p$ gives
\[
 L_U U_x=\sigma_x\chi_k,\qquad U_x(0)=-a_pk^{-a_p}\ne0 .
\]
For a radial kernel vector $\phi$ put $c=\phi(0)/U_x(0)$. Then
\[
 (\phi-cU_x)(0)=0,\qquad
 L_U(\phi-cU_x)+c\sigma_x\chi_k=0.
\]
By invertibility of the system with prescribed central value in
Step~1, $\phi-cU_x=0$ and $c\sigma_x=0$. By \eqref{eq:signd},
\[
 \ker(L_U|_{L^2_{\rad}})=
 \begin{cases}
   \Span\{U_x\},&x=x_f,\\
   \{0\},&x\ne x_f,
 \end{cases}
\]
including the critical endpoint in the second case.

\textit{Step 4. We compute the change in the index.} Differentiate
\eqref{eq:physical} twice in $x$ at fixed $p=\pf$, then pair
with $U_x$ at $x_f$. Since both
$\sigma$ and $\sigma_x$ vanish there and $L_U U_x=0$, we obtain
\begin{equation}\label{eq:cross}
 \left.\frac{\dd}{\dd x}\right|_{x=x_f}
 \left\langle L_{U(x,P(x))}\psi,\psi\right\rangle
       =\sigma_{xx}(x_f,\pf)J(x_f,\pf)<0,\qquad
 \psi=U_x(x_f,\pf).
\end{equation}
Since $P'(x_f)=0$, the exponent derivative contributes zero.
We claim that the forms are $C^1$ compact perturbations of the
$H^1_{\rm rad}$ inner product. By Step~1, the local coefficients
and their derivatives are bounded and vanish at infinity.
For the integral term truncate both exterior factors
$U^{p-1}$ to a large ball and apply the compact local embedding into
$L^2$ and Young's inequality for the locally integrable kernel.
By splitting the kernel at radius one as above and using the exponential
bounds, we see that the truncation errors tend to zero in form norm.
Since $|\log U|=O(1+r)$ locally in the parameters, the same argument
applies to the differentiated factors. This proves the claim.

Let $A(x)$ represent this form on $H^1_{\rad}$ along $p=P(x)$.
In the orthogonal splitting $\Span\{e_1\}\oplus e_1^\perp$,
$e_1=\psi/\norm\psi_{H^1}$, write
\[
 A(x)=\begin{pmatrix}a(x)&b(x)^*\\ b(x)&C(x)\end{pmatrix},\qquad
 S(x)=a(x)-\langle C(x)^{-1}b(x),b(x)\rangle_{H^1}.
\]
At $x_f$, Step~3 gives $a(x_f)=0$, $b(x_f)=0$ and invertibility
of $C(x_f)$. Hence $C(x)$ remains invertible with constant index
near $x_f$. By \eqref{eq:cross},
\[
 S'(x_f)=a'(x_f)
 =\frac{\sigma_{xx}(x_f,\pf)J(x_f,\pf)}{\norm\psi_{H^1}^2}<0,\qquad
 \ind A(x)=\ind C(x)+\mathbf1_{\{S(x)<0\}} .
\]
In fact, for $v\perp e_1$, completing the square gives
\[
 \langle A(x)(se_1+v),se_1+v\rangle
 =s^2 S(x)+\langle C(x)(v+sC(x)^{-1}b(x)),v+sC(x)^{-1}b(x)\rangle .
\]
Since $S(x_f)=0$ and $S'(x_f)<0$, $S$ is positive just to the left
and negative just to the right of $x_f$. Thus the radial index at $x_f$
equals the index on the smaller-scale side and increases by one across
$x_f$. By Step~3 the kernel is trivial on each open branch, so the
index is constant there.

\textit{Step 5. We determine the index on the smaller-scale branch.}
Fix $0<t_0<\tf$, to be chosen small independently of $\lambda$.
Set $k=k_\lambda(t_0)$ and $p=p(k,t_0)$ as in
\eqref{eq:lambdamap}. Since $t_\lambda\to\tf$, the corresponding
solution $U$ lies on the smaller-scale branch for all large
$\lambda$. For $\phi(\xi)=k^{-a_p}v(\xi/k)$ with
$v\in H^1_{\rm rad}(\R^3)$, scaling gives
\begin{equation}\label{eq:form-scaled}
 \mathcal Q_k[v]:=k^{2a_p-1}\langle L_U\phi,\phi\rangle
 =\norm{\nabla v}_2^2+k^2\norm v_2^2-\int (F_p'(z)v)v
 -(q-1)t_0 k^{4-q}\int z^{q-2} v^2 .
\end{equation}
Write $\ell(v)=\int\chi v$ and define
\[
 \mathcal Q_*[v]=\norm{\nabla v}_2^2-\int (F_{\pc}'(W)v)v,\qquad
 \mathcal V=\left\{v\in D^{1,2}_{\rm rad}(\R^3):
   \ell(v)=0,\ \int\nabla v\cdot\nabla W=0\right\}.
\]
We claim that for some $c_0>0$,
\begin{equation}\label{eq:gap-chi}
 \mathcal Q_*[v]\ge c_0\norm{\nabla v}_2^2
 \qquad(v\in\mathcal V).
\end{equation}
By dilation invariance of $\norm{\nabla W}_2$, $Z_W$ is orthogonal
to $W$ in the gradient inner product. Decompose
$v=v_\perp+b_0 Z_W$ in $D^{1,2}_{\rm rad}$ with $v_\perp$ orthogonal
to both $W$ and $Z_W$. By \eqref{eq:pair} and the Sobolev inequality,
\[
 |b_0|=\frac{|\ell(v_\perp)|}{|\ell(Z_W)|}
       \le C\norm{\nabla v_\perp}_2 .
\]
Since $Z_W$ lies in the kernel, the spectral gap of
Proposition~\ref{prop:HLS-gap}, rescaled from $B$ to $W$, gives
$\mathcal Q_*[v]=\mathcal Q_*[v_\perp]\ge c\norm{\nabla v_\perp}_2^2$.
Since $\norm{\nabla v}_2\le\norm{\nabla v_\perp}_2+|b_0|\norm{\nabla Z_W}_2
\le C\norm{\nabla v_\perp}_2$, we obtain \eqref{eq:gap-chi}. This proves the claim.

For
$\max(3,1+\alpha)<p_0<\pc$ and all sufficiently large $\lambda$,
\eqref{eq:sharp} and the potential bound in the proof of
Lemma~\ref{lem:limit} give
\[
 (I_\alpha*z^p)z^{p-2}\le C(1+r)^{-(p_0+1-\alpha)},\qquad
 z^{p-1}\le C(1+r)^{-(p_0-1)}.
\]
Since $p_0+1-\alpha>2$ and $2(p_0-1)>2+\alpha$, local convergence
and the dominated convergence theorem yield
\[
 (I_\alpha*z^p)z^{p-2}\longrightarrow
 (I_\alpha*W^{\pc})W^{\pc-2} \quad \text{in }L^{3/2},\qquad
 z^{p-1}\longrightarrow W^{\pc-1} \quad \text{in }L^{6/(2+\alpha)} .
\]
Using $\norm{fv}_{6/(3+\alpha)}\le\norm f_{6/(2+\alpha)}\norm v_6$
in the Hardy--Littlewood--Sobolev inequality and then applying the
Sobolev inequality, we obtain
\[
 \left|\int\big[(F_p'(z)-F_{\pc}'(W))v\big]v\right|
          \le o(1)\norm{\nabla v}_2^2 .
\]
By \eqref{eq:approx} and \eqref{eq:correct}, $z(r)\le C/r$ with
$C$ independent of $t_0$. H\"older's and Hardy's inequalities give
\[
 k^{4-q}\int z^{q-2} v^2
 \le C\left(\int\frac{v^2}{r^2}\right)^{(q-2)/2}
 \big(k^2\norm v_2^2\big)^{(4-q)/2}
 \le C_1\big(\norm{\nabla v}_2^2+k^2\norm v_2^2\big).
\]
Choose $(q-1)C_1t_0<\min(c_0,1)/4$ and then take $\lambda$ large.
By \eqref{eq:form-scaled} and \eqref{eq:gap-chi}, for
$v\in\mathcal V\cap H^1_{\rm rad}$ we get
$\mathcal Q_k[v]\ge\tfrac12\min(c_0,1)(\norm{\nabla v}_2^2+k^2\norm v_2^2)$.

In the original variables, $\int\chi_k\phi=k^{1-2a_p}\ell(v)$.
Thus on the hyperplane
\[
 \mathcal M_k=\left\{\phi\in H^1_{\rm rad}(\R^3):
                    \int\chi_k\phi=0\right\}
\]
the form of $L_U$ has index at most one, since one further linear
condition suffices for positivity. On the smaller-scale branch,
$P'(x)<0$ and hence $\sigma_x<0$ by \eqref{eq:signd}. By
\eqref{eq:Jneg} and Step~3,
\[
 \langle L_U U_x,U_x\rangle=\sigma_x J(x,p)>0,\qquad
 \langle L_U U_x,\phi\rangle=0\quad(\phi\in\mathcal M_k).
\]
Since $J(x,p)=\int\chi_k U_x\ne0$, for each radial $h\in H^1$,
\[
 h-\frac{\int\chi_k h}{J(x,p)}U_x\in\mathcal M_k,\qquad
 H^1_{\rad}=\mathcal M_k\oplus\Span\{U_x\}.
\]
Thus the radial index is at most one. Testing with $U$ gives
\[
 \langle L_U U,U\rangle
 =-(2p-2)D_p(U)-(q-2)\lambda\norm U_q^q<0 ,
\]
so the radial index is one. By Steps~3 and~4 it remains one up to
and including the turning point and equals two on the larger-scale
branch through $S_\lambda^c$. The assertions for the small solution
and the nonradial sectors follow from Proposition~\ref{prop:all-bounded-peaks-small}
and Remark~\ref{rem:angular-comparison}.
\end{proof}

\begin{proof}[Proof of Theorem~\ref{thm:exact-count-main}]
At criticality, Section~\ref{subsec:critical-classification}
gives exactly two classes. For $3\le q<4$ the indices and kernels
at criticality are given by Theorem~\ref{thm:critical-exact-two}.
For $3<q<4$, Theorem~\ref{thm:exact-fold} gives the subcritical count, the
ordering of the actions, and the change of the radial index at
the unique turning point. The small branch at $p=3$ is covered by
Proposition~\ref{prop:all-bounded-peaks-small} and
Lemma~\ref{lem:fixed-gap-uniqueness}.

At $q=3$ the count and the spectral assertions follow from
Theorem~\ref{thm:cubic-count}. Substituting
$d_\lambda=(4b^2\lambda^2\ell_\lambda^2)^{-1}$ in
\eqref{eq:cubic-gap} gives \eqref{eq:cubic-intro}.

For $2<q<3$, Theorems~\ref{th:endpoint} and~\ref{th:main}
give the critical and subcritical counts. The strict inequalities
in \eqref{eq:strict} imply uniqueness of the maximum as proved in
Section~\ref{sec:count}. Equations~\eqref{eq:graph} and~\eqref{eq:defe}
give the leading coefficient, and Proposition~\ref{prop:low-q-second-term}
gives the two-term expansion \eqref{eq:pf}. Theorem~\ref{th:ind} and
Remark~\ref{rem:angular-comparison} give the action ordering, indices
and kernels.

It remains to evaluate the two coefficients in
\eqref{eq:threshold-asymp} for $3<q<4$. We start from the scale law
\[
 \lambda(6-q)d_q\delta_\lambda^{(4-q)/2}=4\pi b^2.
\]
It gives
\[
 \delta_\lambda
 =\Bigl(\frac{4\pi b^2}{(6-q)d_q}\Bigr)^{2/(4-q)}
   \lambda^{-2/(4-q)},
\]
and hence, by \eqref{eq:transition-leading-gap},
\[
 H_\lambda=\Theta_*\delta_\lambda
 =C_{\alpha,q}\lambda^{-2/(4-q)},\qquad
 C_{\alpha,q}=\Theta_*
   \Bigl(\frac{4\pi b^2}{(6-q)d_q}\Bigr)^{2/(4-q)}.
\]
Insert the explicit values of $d_q$ and $b$ from
\eqref{eq:dq-formula} and \eqref{eq:constants}. Then
\[
 \frac{4\pi b^2}{(6-q)d_q}
 =\frac{4q}{6-q}\frac{\Gamma(q/2)}{\sqrt\pi\,\Gamma((q-3)/2)}
  \left[\frac{\Gamma((3-\alpha)/2)}
  {3\,2^\alpha\Gamma((3+\alpha)/2)}\right]^{(q-2)/(2(2+\alpha))}.
\]
On the other hand,
\[
 s_*=\frac{3\pi}{16\pc},\qquad
 \Theta_*=\frac{(4-q)t_f}{(6-q)s_*},\qquad
 t_f=\Bigl(\frac2{6-q}\Bigr)^{2/(4-q)},
\]
so that
\[
 \Theta_*
 =\frac{16\pc(4-q)}{3\pi(6-q)}
   \Bigl(\frac2{6-q}\Bigr)^{2/(4-q)}.
\]
Substituting these identities into the formula for $C_{\alpha,q}$ gives
\[
 C_{\alpha,q}
 =\frac{16\pc(4-q)}{3\pi(6-q)}
 \left[\frac{8q\,\Gamma(q/2)}
 {(6-q)^2\sqrt\pi\,\Gamma((q-3)/2)}\right]^{2/(4-q)}
 \left[\frac{\Gamma((3-\alpha)/2)}
 {3\,2^\alpha\Gamma((3+\alpha)/2)}\right]^{\frac{q-2}{(2+\alpha)(4-q)}},
\]
which is \eqref{eq:main-threshold-C}.

For the second coefficient we use
\eqref{eq:second-order-constants},
\eqref{eq:corrected-transition-gap} and
\eqref{eq:two-term-lambda-form}. Since
$\widehat H_\lambda=H_\lambda+K_{\alpha,q}\delta_\lambda^{q-2}$
with $K_{\alpha,q}=\kappa_qt_f^{q/2}/s_*$, the identity
$t_f^{q/2}=2^{q/(4-q)}(6-q)^{-q/(4-q)}$ and the scale law give
\[
 K_{\alpha,q}\delta_\lambda^{q-2}
 =\frac{2\kappa_q}{4-q}
   \Bigl[\frac{(6-q)s_*}{4-q}\Bigr]^{q-3}
   C_{\alpha,q}^{q-2}\lambda^{-2(q-2)/(4-q)}.
\]
Thus
\[
 D_{\alpha,q}=\frac{2\kappa_q}{4-q}
   \Bigl[\frac{(6-q)s_*}{4-q}\Bigr]^{q-3}C_{\alpha,q}^{q-2}.
\]
The definition of $\kappa_q$ and the beta-integral value of $d_q$
first give
\[
 \kappa_q
 =-\frac{4q^{q-2}\Gamma(3-q)\Gamma(q/2)}
 {(6-q)\sqrt\pi\,\Gamma((q-3)/2)}
 =\frac{2q^{q-2}\Gamma(4-q)\Gamma(q/2)}
 {(6-q)\sqrt\pi\,\Gamma((q-1)/2)},
\]
where the gamma-function identity
$-\Gamma(3-q)/\Gamma((q-3)/2)
 =\Gamma(4-q)/(2\Gamma((q-1)/2))$, valid for $3<q<4$, was used in
the second equality. Since
$(6-q)s_*/(4-q)=3\pi(6-q)/(16\pc(4-q))$, substitution yields
\[
 D_{\alpha,q}
 =\frac{4q^{q-2}\Gamma(4-q)\Gamma(q/2)}
 {(6-q)(4-q)\sqrt\pi\,\Gamma((q-1)/2)}
 \left[\frac{3\pi(6-q)}{16\pc(4-q)}\right]^{q-3}
 C_{\alpha,q}^{q-2},
\]
which is \eqref{eq:main-threshold-D}. Since all gamma factors in
this final expression are positive for $3<q<4$, and
$C_{\alpha,q}>0$, we obtain $D_{\alpha,q}>0$.

Finally, insert \eqref{eq:two-term-lambda-form} into the fold location
\eqref{eq:exact-fold-asymptotic}:
\[
 \pc-p_f(\lambda)=\widehat H_\lambda+o(\delta_\lambda^{q-2})
 =C_{\alpha,q}\lambda^{-2/(4-q)}
 +D_{\alpha,q}\lambda^{-2(q-2)/(4-q)}
 +o\bigl(\lambda^{-2(q-2)/(4-q)}\bigr).
\]
Because $\delta_\lambda$ is a fixed positive multiple of
$\lambda^{-2/(4-q)}$ by \eqref{eq:transition-leading-gap}, the
remainder $o(\delta_\lambda^{q-2})$ is exactly
$o(\lambda^{-2(q-2)/(4-q)})$. Taking the maximum of the finitely many
lower bounds on $\lambda$ gives a common $\Lambda(\alpha,q)$.

\end{proof}

\section{Action gaps, variational characterization and prescribed mass}
\label{sec:identification}

\subsection{Location of the threshold and splitting of the branches}
\label{subsec:splitting}
In this subsection let $3<q<4$ and use the notation of
Theorem~\ref{thm:exact-fold}.
The threshold expansion gives the following bounds for the one- and
three-solution regions.

\begin{corollary}\label{thm:polynomial-transition-strip}
Fix $0<\alpha<3$. There exist $K>0$ and $w_\lambda>0$ with
$w_\lambda=o(\delta_\lambda^{q-2})$ such that, for all sufficiently
large $\lambda$ and $3\le p<\pc$,
\begin{equation}\label{eq:localization-both}
 \#\mathcal T_{\lambda,p}=
 \begin{cases}
  1,&\eta\ge H_\lambda+K\lambda^{-2(q-2)/(4-q)}
          \ \text{or}\ \eta\ge\widehat H_\lambda+w_\lambda,\\
  3,&\eta\le H_\lambda-K\lambda^{-2(q-2)/(4-q)}
          \ \text{or}\ \eta\le\widehat H_\lambda-w_\lambda.
 \end{cases}
\end{equation}
In both ranges all solutions are nondegenerate modulo translations.
Their indices in order of increasing action are $1$ and $(1,1,2)$,
respectively.
\end{corollary}
\begin{proof}
Set $\eta_f=\pc-p_f(\lambda)$. By \eqref{eq:exact-fold-asymptotic}
and \eqref{eq:two-term-lambda-form},
\[
 \eta_f-H_\lambda
 = D_{\alpha,q}\lambda^{-2(q-2)/(4-q)}(1+o(1)).
\]
Thus any fixed $K>D_{\alpha,q}$ gives the first bound for large
$\lambda$. For the second, put
$\epsilon_\lambda=\delta_\lambda^{q-3}$ and
$R_\lambda=\sup_{\theta\in J}\norm{r_\lambda(\cdot,\theta)}_{C^1(I)}$.
Since $t_\lambda-t_f=O(\epsilon_\lambda)$, Taylor's formula at $t_f$
and $\mathcal F_\lambda(t_\lambda,\theta_f)=0$ yield
\[
 \left|s_*(\theta_f-\Theta_*)-\kappa_q t_f^{q/2}\epsilon_\lambda\right|
 \le C\epsilon_\lambda^2+R_\lambda .
\]
We may take
\[
 w_\lambda=\delta_\lambda
 \left(\frac{2}{s_*}(C\epsilon_\lambda^2+R_\lambda)+\epsilon_\lambda^2\right).
\]
In fact, $|\eta_f-\widehat H_\lambda|<w_\lambda$ and
$R_\lambda=o(\epsilon_\lambda)$ by \eqref{eq:second-order-scale-remainder}.
The conclusion follows from \eqref{eq:exact-fold-count} and the
spectral assertions of Theorem~\ref{thm:exact-fold}.
\end{proof}

\begin{remark}\label{rem:threshold-displacement}
Since $K_{\alpha,q}>0$, for each fixed $0<c<K_{\alpha,q}$ the
choice $\eta=H_\lambda+c\delta_\lambda^{q-2}$ gives exactly three
solutions up to translation for all large $\lambda$. Thus an
interval centered at $H_\lambda$ and containing $\eta_f$ must have
width at least of order $\delta_\lambda^{q-2}$.
\end{remark}

On the leading transition curve, the second-order term separates two
concentrating states and determines their action difference.

\begin{corollary}
\label{cor:leading-curve-three}
If $\lambda$ is sufficiently large and $p=\pc-H_\lambda$, then
\eqref{eq:problem} has exactly three positive solutions up to translation.
The two concentrating solutions $U_\pm$ have scales
\begin{equation}\label{eq:leading-curve-scale-splitting}
 \tau_\pm=\delta_\lambda\left\{
 t_f\pm L_f\delta_\lambda^{(q-3)/2}
                  +o(\delta_\lambda^{(q-3)/2})\right\},
\end{equation}
where $L_f=2\sqrt{s_*K_{\alpha,q}t_f/(4-q)}$.
Their Morse indices are one for $U_-$ and two for $U_+$, and
\begin{equation}\label{eq:leading-curve-action-gap}
 E(U_+)-E(U_-)=\frac{8\pi b^2s_* K_{\alpha,q}L_f}{3t_f}\,
       \delta_\lambda^{(3q-7)/2}(1+o(1))>0.
\end{equation}
\end{corollary}

\begin{proof}
By \eqref{eq:exact-fold-asymptotic},
$\eta_f-H_\lambda=K_{\alpha,q}\delta_\lambda^{q-2}(1+o(1))>0$.
The count and spectra follow from Theorem~\ref{thm:exact-fold}.
Use $\epsilon_\lambda=\delta_\lambda^{q-3}$ as in \eqref{eq:fold-reduced-form}. Since $\tfrac{6-q}2 t_f^{(4-q)/2}=1$,
\[
 a_f=\frac{(6-q)(4-q)}4 t_f^{-(q-2)/2}=\frac{4-q}{2t_f},
 \qquad L_f^2=\frac{2s_* K_{\alpha,q}}{a_f}
              =\frac{2\kappa_qt_f^{q/2}}{a_f}
\]
by \eqref{eq:corrected-transition-gap}.
At $\theta=\Theta_*$, Taylor expansion of
\eqref{eq:second-order-scale-equation} at $t_f$ gives, for
$x=t-t_f$,
\[
 \mathcal F_\lambda(t_f+x,\Theta_*)
   =-\tfrac12a_fx^2+\kappa_qt_f^{q/2}\epsilon_\lambda
           +O(|x|^3+\epsilon_\lambda|x|)+o(\epsilon_\lambda).
\]
The two roots $t_-<t_+$ tend to $t_f$, the unique maximizer of
$t-t^{(6-q)/2}$. They straddle $t_f$ since
$\mathcal F_\lambda(t_f,\Theta_*)=\kappa_q t_f^{q/2}\epsilon_\lambda+o(\epsilon_\lambda)>0$
and the values at the endpoints of $I$ are negative.
For $x_\pm=t_\pm-t_f$, the expansion gives
\[
 \tfrac12 a_f x_\pm^2
   =\kappa_q t_f^{q/2}\epsilon_\lambda+o(\epsilon_\lambda)+o(x_\pm^2).
\]
Absorb the last term and divide by $\epsilon_\lambda$. Then
$y_\pm=x_\pm/\sqrt{\epsilon_\lambda}\to\pm L_f$, proving
\eqref{eq:leading-curve-scale-splitting}. In particular
$t_\pm=t_f+\sqrt{\epsilon_\lambda}\,y_\pm$.
Integrate the identity
\[
 \frac{\dd}{\dd t}j_{\lambda,p}(\delta_\lambda t)
   =2\pi b^2\delta_\lambda\mathcal F_\lambda(t,\Theta_*)/t
\]
from $t_-$ to $t_+$. On this interval $t\to t_f$, so
$1/t=1/t_f+o(1)$ uniformly. Substituting $x=\sqrt{\epsilon_\lambda}\,y$ gives
$\dd t=\dd x=\sqrt{\epsilon_\lambda}\,\dd y$, while the expansion above yields
$\mathcal F_\lambda=\epsilon_\lambda(\kappa_qt_f^{q/2}-\tfrac12a_fy^2)+o(\epsilon_\lambda)$.
Hence the integral carries the factor
$\delta_\lambda\cdot\sqrt{\epsilon_\lambda}\cdot\epsilon_\lambda
 =\delta_\lambda\epsilon_\lambda^{3/2}$, and after division the limit is
\[
 \frac{2\pi b^2}{t_f}
    \int_{-L_f}^{L_f}
       (\kappa_qt_f^{q/2}-\tfrac12a_fy^2)\dd y .
\]
Since $a_fL_f^2=2\kappa_qt_f^{q/2}$, we have
\[
 \int_{-L_f}^{L_f}(\kappa_qt_f^{q/2}-\tfrac12a_fy^2)\dd y
 =2\kappa_qt_f^{q/2} L_f-\frac{a_fL_f^3}{3}
 =\frac43\kappa_qt_f^{q/2} L_f .
\]
Thus the limit equals
\[
 \frac{2\pi b^2}{t_f}\frac43\kappa_qt_f^{q/2} L_f
 =\frac{8\pi b^2}{3t_f}\kappa_qt_f^{q/2}L_f
 =\frac{8\pi b^2s_*K_{\alpha,q}L_f}{3t_f}.
\]
Since $\delta_\lambda\epsilon_\lambda^{3/2}
=\delta_\lambda^{1+3(q-3)/2}=\delta_\lambda^{(3q-7)/2}$,
we obtain \eqref{eq:leading-curve-action-gap}.
\end{proof}

Near the exact threshold, the two concentrating branches satisfy the following
scale and action laws.

\begin{corollary}
\label{cor:exact-fold-splitting}
Let $\lambda$ be sufficiently large and put
\[
 A_\lambda=-\partial_t^2\mathcal F_\lambda(t_\lambda,\theta_f)>0,
 \qquad B_\lambda=-\partial_\theta\mathcal F_\lambda(t_\lambda,\theta_f)>0.
\]
Let $h=(p-p_f(\lambda))/\delta_\lambda>0$. As $h\downarrow0$,
the scales $\tau_\pm$ and actions of the two concentrating solutions
$U_\pm$ satisfy
\begin{align}
 \frac{\tau_\pm}{\delta_\lambda}&=t_\lambda\pm\sqrt{2B_\lambda/A_\lambda}\,h^{1/2}
                                     +o(h^{1/2}),\label{eq:fold-square-root}\\
 E(U_+)-E(U_-)
  &=\frac{8\pi b^2\delta_\lambda}{3t_\lambda}
       B_\lambda\sqrt{2B_\lambda/A_\lambda}\,h^{3/2}
                                      (1+o(1)).\label{eq:fold-action-gap}
\end{align}
These expansions hold both for fixed sufficiently large $\lambda$
and as $\lambda\to\infty$ and $h\downarrow0$ simultaneously.
In the joint limit,
\[
 \frac{\tau_\pm/\delta_\lambda-t_\lambda}{\sqrt h}
 \longrightarrow\pm\sqrt{\frac{2s_*}{a_f}},\qquad
 \frac{E(U_+)-E(U_-)}{\delta_\lambda h^{3/2}}
 \longrightarrow\frac{8\pi b^2s_*}{3t_f}\sqrt{\frac{2s_*}{a_f}},
 \qquad a_f=\frac{4-q}{2t_f}.
\]
\end{corollary}

\begin{proof}
Set $F(x,h)=\mathcal F_\lambda(t_\lambda+x,\theta_f-h)$, where
$\theta_f=(\pc-p_f(\lambda))/\delta_\lambda$. At the double root
$F(0,0)=F_x(0,0)=0$. Integrating first in $x$ at $h=0$ and then in
$h$ at fixed $x$ gives
\[
 F(x,h)=x^2\int_0^1(1-r)F_{xx}(rx,0)\dd r
          +h\int_0^1 F_h(x,rh)\dd r .
\]
For fixed $\lambda$, continuity of both derivatives yields
\[
 F(x,h)=-\bigl(\tfrac12 A_\lambda+o(1)\bigr)x^2
           +\bigl(B_\lambda+o(1)\bigr)h
 \qquad\text{as }(x,h)\to(0,0).
\]
The same expansion holds along any sequence $\lambda\to\infty$,
$x\to0$ and $h\downarrow0$. In fact, $t_\lambda\to t_f$ and
\eqref{eq:actual-strict-concavity-limit} and
\eqref{eq:transition-exponent-derivative} give, uniformly in $0\le r\le1$,
\[
 F_{xx}(rx,0)\to-\frac{(6-q)(4-q)}4t_f^{-(q-2)/2}=-a_f,\qquad
 F_h(x,rh)\to s_* .
\]
Here $t_f^{(4-q)/2}=2/(6-q)$. In particular $A_\lambda\to a_f>0$
and $B_\lambda\to s_*>0$.

\emph{Root locations.}
By \eqref{eq:fold-two-signs}, $F(0,h)>0$ for $h>0$ small. On a fixed
neighborhood of the double root, $F_{xx}\le-a<0$ and $F_h$ is uniformly
bounded. Thus $F(\pm\varepsilon,h)\le-a\varepsilon^2/2+Ch<0$
for every sufficiently small fixed $\varepsilon>0$ and all sufficiently
small $h$. Strict concavity gives exactly two roots $x_-<0<x_+$ there.
Since $\varepsilon$ is arbitrary, $x_\pm\to0$ in both limits. Hence
\[
 \bigl(\tfrac12 A_\lambda+o(1)\bigr)x_\pm^2
   =\bigl(B_\lambda+o(1)\bigr)h,\qquad
 \frac{x_\pm}{\sqrt h}=\pm\sqrt{2B_\lambda/A_\lambda}+o(1).
\]
As $\tau_\pm/\delta_\lambda=t_\lambda+x_\pm$, this proves
\eqref{eq:fold-square-root}.

\emph{Action gap.}
By \eqref{eq:fold-action-derivatives}, changing variables $x=\sqrt h\,z$ gives
\begin{align*}
 E(U_+)-E(U_-)
 &=2\pi b^2\delta_\lambda\int_{x_-}^{x_+}
          \frac{F(x,h)}{t_\lambda+x}\dd x\\
 &=2\pi b^2\delta_\lambda h^{3/2}
   \int_{x_-/\sqrt h}^{x_+/\sqrt h}
     \frac{F(\sqrt h\,z,h)}{h(t_\lambda+\sqrt h\,z)}\dd z .
\end{align*}
Put $r_\lambda=\sqrt{2B_\lambda/A_\lambda}$. Since $r_\lambda$ stays
bounded and $t_\lambda$ stays bounded away from zero, the integral
expansion above gives, uniformly for $|z|\le2r_\lambda$,
\[
 \frac{F(\sqrt h\,z,h)}{h(t_\lambda+\sqrt h\,z)}
 =\frac{B_\lambda-\tfrac12 A_\lambda z^2}{t_\lambda}+o(1).
\]
Since the integrand is uniformly bounded, replacing $x_\pm/\sqrt h$
by $\pm r_\lambda$ costs at most
\[
 C\left(\left|x_+/\sqrt h-r_\lambda\right|
       +\left|x_-/\sqrt h+r_\lambda\right|\right)=o(1).
\]
The integrated remainder is $O(r_\lambda)o(1)=o(1)$. Hence
\begin{align*}
 \frac{E(U_+)-E(U_-)}{\delta_\lambda h^{3/2}}
 &=\frac{2\pi b^2}{t_\lambda}
       \int_{-r_\lambda}^{r_\lambda}(B_\lambda-\tfrac12 A_\lambda z^2)\dd z+o(1)\\
 &=\frac{2\pi b^2}{t_\lambda}
       \left(2B_\lambda r_\lambda-\tfrac13 A_\lambda r_\lambda^3\right)+o(1)
 =\frac{8\pi b^2 B_\lambda r_\lambda}{3t_\lambda}+o(1).
\end{align*}
This proves \eqref{eq:fold-action-gap}. In the joint limit,
$t_\lambda\to t_f$, $A_\lambda\to a_f$ and $B_\lambda\to s_*$, so
$r_\lambda\to\sqrt{2s_*/a_f}$.
\end{proof}

The following observation describes a simple radial eigenvalue crossing
along a differentiable family of solutions.

\begin{lemma}
\label{lem:radial-crossing}
Let $t\mapsto(\lambda(t),p(t),U(t))$ be a $C^1$ family of centered
positive solutions with $3<p(t)<\pc$. Assume that the radial operators
$L_t$ have common domain $H^2_{\rad}$ and depend $C^1$ on $t$ in
$\mathcal L(H^2_{\rad},L^2_{\rad})$. Suppose $L_{t_0}$ has an isolated
simple zero eigenvalue with normalized real eigenfunction $\phi$,
\begin{equation}\label{eq:zero-eigenpair}
 L_{t_0}\phi=0,\qquad \norm{\phi}_{L^2}=1,
\end{equation}
and let $\mu(t)$ denote the continuation of this eigenvalue near $t_0$.
Then
\begin{equation}\label{eq:radial-crossing}
 \mu'(t_0)=\ip{\dot L_{t_0}\phi}{\phi}_{L^2},
\end{equation}
so that $\mu(t)=\mu'(t_0)(t-t_0)+o(|t-t_0|)$. If $\mu'(t_0)\neq0$, then
the radial Morse index jumps by one across $t_0$,
\begin{equation}\label{eq:index-jump}
 \lim_{\varepsilon\downarrow0}
 \big[\ind_{\rad}(U(t_0+\varepsilon))-\ind_{\rad}(U(t_0-\varepsilon))\big]
 =-\operatorname{sgn}\mu'(t_0),
\end{equation}
and the full index changes by the same amount.
\end{lemma}

\begin{proof}
For $\psi\in H^2_{\rad}$ and $\mu\in\R$ set
\[
 \Phi(t,\psi,\mu)=\bigl(L_t\psi-\mu\psi,\tfrac12(\norm{\psi}_2^2-1)\bigr).
\]
By \eqref{eq:zero-eigenpair}, $\Phi(t_0,\phi,0)=0$ and
\[
 D_{(\psi,\mu)}\Phi(t_0,\phi,0)[h,\nu]
   =\bigl(L_{t_0}h-\nu\phi,\ip{h}{\phi}_{L^2}\bigr).
\]
Given $(f,c)\in L^2_{\rad}\times\R$, the unique preimage is
\[
 \nu=-\ip{f}{\phi}_{L^2},\qquad
 h=c\phi+(L_{t_0}|_{\phi^\perp})^{-1}
              \bigl(f-\ip{f}{\phi}_{L^2}\phi\bigr),
\]
since zero is simple and isolated. The implicit function theorem gives
a $C^1$ eigenpair $(\phi(t),\mu(t))$ through $(\phi,0)$. Differentiation yields
\[
 \dot L_{t_0}\phi+L_{t_0}\dot\phi(t_0)=\mu'(t_0)\phi,\qquad
 \ip{L_{t_0}\dot\phi(t_0)}{\phi}_{L^2}
 =\ip{\dot\phi(t_0)}{L_{t_0}\phi}_{L^2}=0,
\]
which proves \eqref{eq:radial-crossing}. The remaining radial spectrum
stays separated from zero near $t_0$. Write
$i_\pm=\lim_{t\to t_0^\pm}\ind_{\rad}(U(t))$. If $\mu'(t_0)\ne0$, then
\[
 \mu(t)=\mu'(t_0)(t-t_0)+o(|t-t_0|),\qquad
 i_\pm=\ind_{\rad}(U(t_0))+\mathbf1_{\{\pm\mu'(t_0)<0\}}.
\]
Subtracting gives \eqref{eq:index-jump}. By
Remark~\ref{rem:angular-comparison}, the full index has the same jump.
\end{proof}

At the turning point of Theorem \ref{thm:exact-fold} one can
compute the crossing directly in the form domain. Fix $\lambda$.
Let $\mathcal U(t,\theta)$ be the corrected profile, set
$U(t)=\mathcal U(t,\theta(t))$ along the zero set and put
$w(t)=\partial_t\mathcal U(t,\theta(t))$, where the partial derivative
holds $\theta$ fixed. Write $Q_t=E_{p(t),\lambda}''(U(t))$ on $H^1_{\rad}$.
Since the full first variation vanishes on this curve,
\[
 Q_t[w(t),w(t)]=\frac{2\pi b^2\delta_\lambda}{t}
             \partial_t\mathcal F_\lambda(t,\theta(t)).
\]
At $t=t_\lambda$ the vector $w_f=w(t_\lambda)=U'(t_\lambda)$
spans the radial kernel. Differentiating along the curve, using
$\theta'(t_\lambda)=0$ and $Q_{t_\lambda}[w_f,\cdot]=0$, gives
\[
 \dot Q_{t_\lambda}[w_f,w_f]
  =\frac{2\pi b^2\delta_\lambda}{t_\lambda}
     \partial_t^2\mathcal F_\lambda(t_\lambda,\theta_f)<0.
\]
The forms are $C^1$ by Lemma \ref{lem:transition-exponent-derivative}
and are compact perturbations of the $H^1$ inner product as in
the proof of Lemma~\ref{lem:PS} for $p<\pc$. Thus the weak eigenvalue
equation $Q_t[\phi,h]=\mu\int\phi h$ for all $h\in H^1_{\rad}$,
together with $\norm\phi_2=1$, has a local $C^1$ eigenpair.
In fact, the linearization in $(\phi,\mu)$ is invertible since the
range of $Q_{t_\lambda}$ is the annihilator of $w_f$ and the
normalization fixes the kernel component. Differentiating gives
$\mu'(t_\lambda)=\dot Q_{t_\lambda}[w_f,w_f]/\norm{w_f}_2^2<0$.
The radial index therefore increases from one to two.

\subsection{The mountain pass throughout the three-solution region}\label{subsec:mountain-pass-all}
The variational construction used a small upper bound on
$\lambda A_q(\eta)$. To obtain \eqref{eq:minimax-intro} for every
$p_f(\lambda)<p<\pc$, we use the exact count and the full spectra.
We write $E^+$ and $\N^+$ for the truncated action and its constraint
as in \eqref{eq:plus-functional} and \eqref{eq:Nehari}.

\begin{proof}[Proof of Remark~\ref{rem:characterization}]
For every $p_f(\lambda)<p<\pc$, Lemma~\ref{lem:ground}
gives a positive radial minimizer
for the truncated problem. Remark~\ref{rem:nehari-comparison} gives
the same least action on $\N_{\rad}$. By
Theorem~\ref{thm:exact-count-main}\textup{(ii)}, the strict ordering
$E(G)<E(B)<E(T)$ identifies this minimizer with $G$. The three
centered states $G,B,T$ have full indices
$1,1,2$ and are radially nondegenerate. Remark~\ref{rem:angular-comparison}
gives the same radial indices. At a positive critical point $u$,
\[
 (E^+)''(u)[u,u]=-(2p-2)D_p(u)-(q-2)\lambda\norm u_q^q<0.
\]
Write $H_u=(E^+)''(u)$. Since $T_u\N^+=\{h\in H^1_{\rad}:H_u[u,h]=0\}$,
every $h\in H^1_{\rad}$ admits the decomposition
\[
 h=c_hu+(h-c_hu)\in\Span\{u\}\oplus T_u\N^+,\qquad
 c_h=\frac{H_u[u,h]}{H_u[u,u]} .
\]
The two summands are $H_u$-orthogonal, so for $u\in\{G,B,T\}$,
\[
 \ind(H_u|_{T_u\N^+})=\ind_{\rad}(u)-1
  =\begin{cases}0,&u=G,B,\\1,&u=T,\end{cases}
 \qquad \ker(H_u|_{T_u\N^+})=\ker(H_u|_{H^1_{\rad}})=\{0\}.
\]
By the compact radial embeddings at $q$ and $6p/(3+\alpha)$ and the
HLS inequality, the radial Hessian is the identity plus a compact
operator. Thus for $u=G,B$ there exists $c_u>0$ such that
\[
 H_u[h,h]\ge c_u\norm{h}_{H^1}^2\qquad(h\in T_u\N^+).
\]

The fiber and compactness arguments of
Lemmas~\ref{lem:fiber} and~\ref{lem:PS} apply on the full interval
$3\le p<\pc$. In fact, $2<6p/(3+\alpha)<6$ and $2<q<4$, so the
compact embeddings used there hold at every such $p$. Let $t(v)$
be the unique positive projection factor from Lemma~\ref{lem:fiber}.
For $v_s=(1-s)G+sB$ we have $(v_s)_+\ne0$ and
\[
 \gamma_0(s)=t(v_s)v_s\in\N^+,\qquad
 \gamma_0(0)=G,\qquad \gamma_0(1)=B .
\]
Taylor's formula in a local chart at $B$ and the preceding coercivity
estimate give $c>0$ and $0<r<\norm{G-B}_{H^1}$ such that
\[
 E^+(u)-E^+(B)\ge c\norm{u-B}_{H^1}^2
 \qquad(u\in\N^+,\ \norm{u-B}_{H^1}\le r).
\]
Let $\Gamma$ be the family of continuous paths in $\N^+$ from $G$ to $B$.
Since $\gamma_0\in\Gamma$ and every such path meets the sphere of radius
$r$ about $B$, we obtain
\[
 \inf_{\gamma\in\Gamma}\max_{s\in[0,1]} E^+(\gamma(s))
 \ge\inf_{\substack{u\in\N^+\\\norm{u-B}_{H^1}=r}} E^+(u)
 \ge E^+(B)+cr^2>E^+(B)>E^+(G).
\]
The deformation in the proof of Theorem~\ref{thm:fixed-coefficient},
with the preceding strict gap in place of \eqref{eq:mp-gap}, produces
a Palais--Smale sequence at this level. Lemma~\ref{lem:PS} gives a
positive critical point. The count and action ordering identify it with $T$.

The two maps in Remark~\ref{rem:nehari-comparison} preserve the
endpoints and identify the minimax levels for $E^+$ and $E_{p,\lambda}$.
The Hessians and tangent spaces agree at $G$ and $B$, giving the
same strict minima on the original manifold.
\end{proof}

\begin{remark}\label{rem:variational-identification}
Let $2<q<4$ and $\lambda$ be sufficiently large.
In the range of Theorem~\ref{thm:main} there are at least
three positive solutions up to translation. By
Theorem~\ref{thm:exact-count-main} this
forces $p_f(\lambda)<p<\pc$. The strict ordering of the actions
identifies the three centered solutions of Theorem~\ref{thm:main} with
$G_{\lambda,p},B_{\lambda,p},T_{\lambda,p}$, respectively. In particular,
\[
 \ind(T_{\lambda,p})=2,\qquad
 \ker L_{T_{\lambda,p}}=\Span\{\partial_iT_{\lambda,p}:1\le i\le3\}.
\]
For $3<q<4$, let $\delta_\lambda$ be as in
\eqref{eq:delta-classification}. Since
$\delta_\lambda^2=o(\lambda^{-2/(4-q)})$, the range
$0<\eta=\pc-p\le\delta_\lambda^2$ lies in the preceding one.
The solution $s_{\eta,\lambda}$ of Theorem~\ref{thm:second-scale-state}
has index two. As only one of the three solutions has this index,
$s_{\eta,\lambda}=T_{\lambda,p}$ after centering.
\end{remark}

\subsection{Bounds and asymptotics for the action gap}

\label{subsec:low-three}

For $\pf(\lambda)<p<\pc$, let $\Delta E=E(T_{\lambda,p})-E(B_{\lambda,p})$.
We bound $\Delta E$ by comparing paths on the Nehari manifold with
the energy on the boundary of the concentrating tube.

\begin{theorem}\label{thm:low-three}
Let $0<\alpha<3$ and $2<q<3$. If $c_{\alpha,q}>0$ is sufficiently
small and
\begin{equation}\label{eq:low-three-range}
 \lambda\ge\Lambda,\qquad
 0<\eta=\pc-p\le c_{\alpha,q}\lambda^{-2/(q-2)},
\end{equation}
with $\Lambda$ sufficiently large, then
\begin{equation}\label{eq:low-action-gap}
 c\eta\le\Delta E\le C\lambda^{-2/(q-2)}.
\end{equation}
Moreover, as $\lambda\to\infty$ in \eqref{eq:low-three-range}, each
$U\in\{B_{\lambda,p},T_{\lambda,p}\}$ satisfies
\begin{equation}\label{eq:low-single-bubbles}
 E(U)\to c_*,\qquad \norm{U-P_{b^2k}}_{H^1}\to0,\qquad k=U(0)^{-1/a_p}.
\end{equation}
\end{theorem}

\begin{proof}
\noindent \textit{Step 1. We locate the two minima.}
By Remark~\ref{rem:variational-identification} we may work with the three
states constructed under \eqref{eq:window}. Write
$G=G_{\lambda,p}$, $B_0=B_{\lambda,p}$ and $T_0=T_{\lambda,p}$.
Put
\[
 J=[s_*/2,2s_*],\quad \tau=\eta s,\quad P=P_\tau,\qquad
 \kappa=\lambda\eta^{(q-2)/2}.
\]
Choose $\kappa_0>0$ small and $\Lambda$ large so that
$\kappa\le\kappa_0$ and $\lambda\ge\Lambda$ imply both \eqref{eq:window}
and \eqref{eq:uniform-smallness}. This is possible since
$\eta\le\kappa_0^{2/(q-2)}\lambda^{-2/(q-2)}$.
By Theorem~\ref{thm:main} and \eqref{eq:mountain-level}, $G$ is
the ground state and $T_0$ realizes the mountain-pass level between
$G$ and $B_0$ on $\N^+$. Their identification with the three states
in order of increasing action also gives $E(G)\to0$ by
Proposition~\ref{prop:all-bounded-peaks-small}.
For the concentrating minimum we use the coordinates
in \eqref{eq:chart} and \eqref{eq:joint-tube},
\[
 \Psi(s,v)=t(P+v)(P+v),\qquad v\in X_{\eta s},\quad
 F(s,v)=E^+(\Psi(s,v))=\max_{r>0}E^+(r(P+v)).
\]
Here $t$ is the projection factor in Lemma~\ref{lem:fiber}.
The point $B_0$ belongs to $\Omega_\eta(\sqrt\eta)$, with
$s\in\operatorname{int}J$ and $\norm v_{H^1}<\sqrt\eta$.
On its closure, \eqref{eq:power-bound} and the Sobolev inequality give
$\norm{P+v}_q\le C(\sqrt\tau+\norm v_{H^1})\le C'\sqrt\eta$.
Since $\tau^\eta\to1$ uniformly on $J$,
the projection estimates and the HLS inequality yield
\[
 \norm{P+v}_{H^1}^2=D_*+o(1),\qquad
 D_p((P+v)_+)=D_*+o(1),\qquad
 \lambda\norm{(P+v)_+}_q^q\le C\kappa\eta .
\]
The fiber equation implies $t(P+v)=1+o(1)$ and $F(s,v)=c_*+o(1)$
uniformly. In particular $G\notin\overline{\Omega_\eta(\sqrt\eta)}$,
$E(B_0)\to c_*$ and $D_p(B_0)\to D_*$.

\noindent \textit{Step 2. We prove the uniform lower bound.}
Since $\lambda A_q(\eta)=\kappa$, Step~1 gives
\eqref{eq:uniform-smallness}. By Proposition~\ref{prop:joint-reduction},
$B_0$ is the unique critical point in $\Omega_\eta(\sqrt\eta)$.
For any continuous path $\gamma$ in $\N^+$ from $G$ to $B_0$ we have
\[
 \gamma(0)\notin\overline{\Omega_\eta(\sqrt\eta)},\qquad
 \gamma(1)\in\Omega_\eta(\sqrt\eta).
\]
Thus $\gamma$ meets $\partial_{\N^+}\Omega_\eta(\sqrt\eta)$.
Taking the infimum over these paths in \eqref{eq:mountain-level}
and applying \eqref{eq:uniform-barrier}, we obtain
\begin{equation}\label{eq:low-action-lower}
 E(T_0)=\inf_\gamma\max_{0\le r\le1}E^+(\gamma(r))
 \ge\inf_{\partial_{\N^+}\Omega_\eta(\sqrt\eta)} E^+
 \ge E(B_0)+d_0\eta .
\end{equation}

\noindent \textit{Step 3. We bound the mountain-pass level from above.}
Put $g=\lambda^{1/(q-2)}G$. By
Proposition~\ref{prop:all-bounded-peaks-small}, $g\to Q$ in $H^2$.
Write $B_0=t(P+v)(P+v)$ as in Step~1. Since
$(-\Delta+1)P=f_\tau$ and $\norm{f_\tau}_1=4\pi b\sqrt\tau$,
\[
 |\ip{g}{B_0}_{H^1}|
 \le t(P+v)\bigl(\norm g_\infty\norm{f_\tau}_1+
                     \norm g_{H^1}\norm v_{H^1}\bigr)\le C\sqrt\eta .
\]
Project the segment from $g$ to $B_0$ onto $\N^+$ along positive
rays. Since $t(g)g=G$ and $t(B_0)=1$, this path joins $G$ to
$B_0$. Every point on it has the form $v=xg+yB_0$ with
$x,y\ge0$. Positivity, $\norm g_q\ge c$ and
$D_p(B_0)\to D_*>0$ give
\[
 0<E(v)\le C(x^2+y^2)-c(\lambda x^q+y^{2p}).
\]
If $x\ge y$, then $c\lambda x^{q-2}<2C$. If $y\ge x$, then
$cy^{2p-2}<2C$. Since $\lambda\ge1$, $q>2$ and $p\ge3$, both
$x$ and $y$ are uniformly bounded. Keeping the full action of $yB_0$
and using $(xg+yB_0)^q\ge x^qg^q+y^qB_0^q$ gives
\[
 \begin{aligned}
 E(v)&\le E(yB_0)+Cx^2+Cxy\sqrt\eta-c\lambda x^q\\
     &\le E(B_0)+C\eta+
             \sup_{r\ge0}(C r^2-c\lambda r^q)
      \le E(B_0)+C\lambda^{-2/(q-2)} .
 \end{aligned}
\]
Here $E(yB_0)\le E(B_0)$ by the fiber maximum and
$Cxy\sqrt\eta\le C'(x^2+\eta)$ since $y$ is bounded. The last
inequality follows by scaling $r=\lambda^{-1/(q-2)}z$ and using
\eqref{eq:low-three-range}. Taking
$c_{\alpha,q}=\kappa_0^{2/(q-2)}$ and increasing $\Lambda$ if
necessary, we obtain \eqref{eq:low-action-gap} from this estimate and
\eqref{eq:low-action-lower}. Since $E(B_0)\to c_*$, the two bounds give
$E(B_0)<E(T_0)\le E(B_0)+C\lambda^{-2/(q-2)}\to c_*$.
Thus \eqref{eq:small-q-action-rigidity} gives \eqref{eq:low-single-bubbles}.
\end{proof}

For $\eta=o(\lambda^{-2/(q-2)})$ the bounds in \eqref{eq:low-action-gap}
have different orders. We now determine the order and limiting coefficient of the gap.

\begin{corollary}\label{cor:low-gap-limit}
Fix $0<\alpha<3$, $2<q<3$ and $0<c_0<C_{\alpha,q}$. If $\lambda$
is sufficiently large and $0<\lambda^{2/(q-2)}\eta\le c_0$, then
\begin{equation}\label{eq:low-gap-order}
 c\le\lambda^{2/(q-2)}\Delta E\le C,
\end{equation}
where $c,C>0$ depend only on $\alpha,q,c_0$.
If, in addition, $\lambda^{2/(q-2)}\eta\to\ell\in[0,c_0]$ as $\lambda\to\infty$, then
\begin{equation}\label{eq:low-gap-limit}
 \lim_{\lambda\to\infty}\lambda^{2/(q-2)}\Delta E
 =\frac{D_*}{\pc(q-2)}\int_0^{\tc}
   \big(t^{2/(q-2)}e_0(t)-\ell\big)_+\,\frac{\dd t}{t}.
\end{equation}
Here $x_+=\max\{x,0\}$. In particular, for $\ell=0$ the limit is
\[
 \frac{D_*}{\pc(q-2)}\int_0^{\tc}t^{(4-q)/(q-2)}e_0(t)\dd t>0.
\]
\end{corollary}

\begin{proof}
\textit{Step 1. We join the two concentrating solutions at fixed $p$ and $\lambda$.}
Recall from Lemma~\ref{lem:graph} that $\theta(t)=t^{2/(q-2)}e_0(t)$.
By \eqref{eq:graph} and Theorem~\ref{th:main},
$\max_{0<t\le T}\theta_\lambda(t)\to\theta(\tf)=C_{\alpha,q}>c_0$.
Hence \eqref{eq:root} has two roots $t_-<t_+$ for all sufficiently
large $\lambda$ and $0<\lambda^{2/(q-2)}\eta\le c_0$. Since $k_\lambda(t)$ is
strictly increasing, the two roots correspond to $B_{\lambda,p}$ and
$T_{\lambda,p}$, respectively, by Theorem~\ref{th:ind}.

Between these endpoints we use the family with source in
\eqref{eq:physical}. With $a_p$ as in \eqref{eq:nonlocal-peak-normalization}, write
\[
 x=\log k,\qquad t=\lambda k^{(q-2)(1-a_p)},\qquad
 e=\frac\eta k .
\]
Along this path $p$ is constant, whereas $p$ may vary along the
solution curve of Lemma~\ref{lem:graph}. We have
\[
 k=(t/\lambda)^{1/((q-2)(1-a_p))},\qquad
 \dd x=\frac1{(q-2)(1-a_p)}\,\frac{\dd t}{t}.
\]
Since $a_p-\tfrac12=\eta/(2(p-1))$, we also have
\[
 0\le \frac1{(q-2)(1-a_p)}-\frac2{q-2}
    =\frac{\eta}{(q-2)(p-1)(1-a_p)}=O(\eta).
\]
As $t$ increases from $t_-$ to $t_+$, $k$ increases and $e$ decreases.
Since both endpoints satisfy \eqref{eq:box}, so does every point on
the path. Hence Proposition~\ref{prop:forced} applies throughout.

\textit{Step 2. We compute the action derivative along this path.}
By \eqref{eq:physical} and \eqref{eq:sigma}, with $J(x,p)=\int\chi_k U_x$
as in \eqref{eq:Jneg}, we have
\[
 \frac{\dd}{\dd x}E_{p,\lambda}(U(x,p)) =\sigma J(x,p)=k A_\lambda(t)\big(\cR(k,t,e)-e\big), \qquad
 A_\lambda(t) =-\frac{D_p(z)}{2p}\,\frac{J(x,p)}{\int\chi Z_z}.
\]
The proof of Lemma~\ref{lem:scalar} gives, uniformly in \eqref{eq:box}
as $k\downarrow0$,
\[
 \int\chi Z_z=\int\chi Z_W+o(1),\qquad D_p(z)=D_*+o(1),\qquad
 \cR(k,t,e)=e_0(t)+o(1).
\]
These estimates hold for the corrected profiles before imposing
$\sigma=0$. In addition, \eqref{eq:Jneg} gives
$k^{2a_p-1}J(x,p)=-\int\chi Z_W+o(1)$, where $\int\chi Z_W>0$.
Since $0<k\le(T/\lambda)^{2/(q-2)}$ and $0<\eta=ke\le M_0k$, we have uniformly on $[t_-,t_+]$
\[
 \big|(2a_p-1)\log k\big|\le C k|\log k|=o(1),\qquad
 A_\lambda(t)=\frac{D_*}{2\pc}+o(1).
\]
Integrating in $x$ and using $ke=\eta$, we obtain
\begin{equation}\label{eq:low-gap-integral}
 \lambda^{2/(q-2)}\Delta E
 =\int_{t_-}^{t_+}\frac{A_\lambda(t)}{(q-2)(1-a_p)}
   \lambda^{2/(q-2)}\big(k\,\cR(k,t,e)-\eta\big)\,\frac{\dd t}{t}.
\end{equation}

\textit{Step 3. We estimate the integral and pass to the limit.}
By Step~2 of the proof of Theorem~\ref{th:ind}, $\sigma<0$ between
the two roots. Thus \eqref{eq:sigma} gives $\cR(k,t,e)>e$ there.
The identity $\lambda^{2/(q-2)} k=t^{2/(q-2)} k^{2a_p-1}$ and the preceding estimates
give
\[
 0 \le\lambda^{2/(q-2)}\big(k\,\cR(k,t,e)-\eta\big)\le C t^{2/(q-2)}, \quad \lambda^{2/(q-2)}
 k\,\cR(k,t,e) =t^{2/(q-2)}\big(e_0(t)+o(1)\big)
\]
uniformly on $[t_-,t_+]$. Hence the integrand in
\eqref{eq:low-gap-integral} is bounded by $Ct^{(4-q)/(q-2)}$ with respect
to Lebesgue measure, which proves the upper bound in \eqref{eq:low-gap-order}.

Choose $0<u<\tf<v<\tc$ and $d>0$ such that
$\theta(t)\ge c_0+2d$ on $[u,v]$. By \eqref{eq:graph},
$\theta_\lambda(t)>c_0$ there for all large $\lambda$, so
$[u,v]\subset(t_-,t_+)$ for every $0<\lambda^{2/(q-2)}\eta\le c_0$.
On this fixed interval $\lambda^{2/(q-2)}(k\,\cR(k,t,e)-\eta)\ge d$.
Since the integrand is nonnegative on the remaining intervals,
\[
 \lambda^{2/(q-2)}\Delta E\ge\frac{D_*}{2\pc(q-2)}\,d\log(v/u)>0 .
\]
This proves \eqref{eq:low-gap-order}. The restriction $c_0<C_{\alpha,q}$
keeps $[u,v]$ between the two roots. At $p=\pf(\lambda)$ the two
concentrating solutions coalesce and their action gap vanishes.

Finally, suppose $\lambda^{2/(q-2)}\eta\to\ell\in[0,c_0]$. Extend the integrand
in \eqref{eq:low-gap-integral} by zero to $(0,T]$. By \eqref{eq:graph},
$\theta_\lambda\to\theta$ uniformly on $[0,T]$ if we set
$\theta_\lambda(0)=0$. Theorem~\ref{th:main} gives
\[
 (t_-,t_+)=\{t\in(0,T]:\theta_\lambda(t)>\lambda^{2/(q-2)}\eta\}.
\]
Since $\theta$ increases strictly up to $\tf$ and decreases strictly
thereafter, $\#\{t:\theta(t)=\ell\}\le2$. Thus
\[
 \mathbf 1_{(t_-,t_+)}(t)\longrightarrow
 \mathbf 1_{\{\theta>\ell\}}(t)\qquad\text{for a.e. }t\in(0,T].
\]
Hence the extended integrand tends almost everywhere to
\[
 \frac{D_*}{\pc(q-2)}\,\frac{(\theta(t)-\ell)_+}{t}.
\]
Since $e_0(\tc)=0$ and $e_0'<0$ by \eqref{eq:strict}, this limit
vanishes for $t\ge\tc$. The bound $Ct^{(4-q)/(q-2)}\in L^1(0,T)$ gives
\eqref{eq:low-gap-limit} by the dominated convergence theorem. For $\ell=0$,
we have $e_0(t)>0$ on $[0,\tc)$ and $2/(q-2)-1=(4-q)/(q-2)$, which gives
the last assertion.
\end{proof}

We next determine how fast the action gap vanishes as the two
concentrating solutions approach each other.

\begin{theorem}\label{thm:gap-near-threshold}
Fix $0<\alpha<3$ and $2<q\le3$. For $\pf(\lambda)<p<\pc$ the
following asymptotics hold as $\lambda\to\infty$ and $h\to0^+$
simultaneously.
\begin{enumerate}[label=\textup{(\roman*)}]
\item If $2<q<3$, put $h=\lambda^{2/(q-2)}(p-\pf(\lambda))$. Then
\begin{equation}\label{eq:low-gap-fold}
 \Delta E=K_f\lambda^{-2/(q-2)}h^{3/2}(1+o(1)),\qquad
 K_f=\frac{4D_*}{3\pc(q-2)\tf}\sqrt{\frac{2}{-\theta''(\tf)}} .
\end{equation}
Here $\theta(t)=t^{2/(q-2)}e_0(t)$ as in Lemma~\ref{lem:graph}.
In particular, on the curve $p=\pc-C_{\alpha,q}\lambda^{-2/(q-2)}$
of Corollary~\ref{cor:leading-order-count},
\begin{equation}\label{eq:low-leading-gap}
 \Delta E=K_f D_{\alpha,q}^{3/2}
             \lambda^{-(11-3q)/(q-2)}(1+o(1)).
\end{equation}
\item If $q=3$, put $h=(p-\pf(\lambda))/d_\lambda$, with $d_\lambda$
as in Proposition~\ref{prop:cubic-scale-bound}. Then
\begin{equation}\label{eq:cubic-gap-fold}
 \Delta E=8\pi b^2s_*^{3/2}d_\lambda h^{3/2}(1+o(1)).
\end{equation}
In particular, for $\alpha=\alpha_c$ on the curve of Corollary~\ref{cor:cubic-corrected-count},
\[
 \Delta E=\frac{16\pi}{27}\frac{\mathcal L_\lambda^3}{\lambda^2\ell_\lambda^5}(1+o(1)).
\]
\end{enumerate}
\end{theorem}

\begin{proof}
\textit{Step 1. For $2<q<3$ we estimate the relative error in the action integral.}
Let $t_\lambda$ be the maximizer in Theorem~\ref{th:main}.
For $0<\lambda^{2/(q-2)}\eta<\theta_\lambda(t_\lambda)$ let
$t_-<t_+$ be the two roots of \eqref{eq:root}. We claim that
\begin{equation}\label{eq:relative-gap-integral}
 \lambda^{2/(q-2)}\Delta E
 =\left(\frac{D_*}{\pc(q-2)}+o(1)\right)
   \int_{t_-}^{t_+}\big(\theta_\lambda(t)-\lambda^{2/(q-2)}\eta\big)\frac{\dd t}{t}
\end{equation}
uniformly on this entire interval of levels.
Steps~1 and~2 of the proof of Corollary~\ref{cor:low-gap-limit}
use only the existence of the two roots and the bounds in \eqref{eq:box}.
By Theorems~\ref{th:main} and~\ref{th:ind}, these hold between the
roots throughout the three-solution range. Since
$\theta_\lambda(t_\lambda)\to C_{\alpha,q}$, we have uniformly in this range
\[
 \eta=O(\lambda^{-2/(q-2)}),\qquad
 \frac{A_\lambda(t)}{(q-2)(1-a_p)}
 =\frac{D_*/(2\pc)+o(1)}{(q-2)(1/2+O(\eta))}
 =\frac{D_*}{\pc(q-2)}+o(1).
\]

To estimate the bracket in \eqref{eq:low-gap-integral}, fix $t\in[t_-,t_+]$.
For $\lambda^{2/(q-2)}\eta\le u\le\theta_\lambda(t)$ put
\[
 p_u=\pc-\lambda^{-2/(q-2)}u,\qquad
 k_u=(t/\lambda)^{1/((q-2)(1-a_{p_u}))},\qquad
 e_u=\frac{u}{\lambda^{2/(q-2)} k_u}.
\]
At $u=\lambda^{2/(q-2)}\eta$ these parameters coincide with those on the path
in \eqref{eq:low-gap-integral}. At $u=\theta_\lambda(t)$, the definitions
in Lemma~\ref{lem:graph} give
\[
 k_u=k_\lambda(t),\qquad
 e_u=\mathcal E(k_\lambda(t),t)=\cR(k_u,t,e_u).
\]
As $u$ increases, $a_{p_u}$ increases, so $k_u$ decreases
and $e_u$ increases. Both endpoints belong to \eqref{eq:box}, hence
the entire interval of parameters lies there.
Write $G(t,u)=\lambda^{2/(q-2)}k_u\cR(k_u,t,e_u)-u$.
Since $p_u\to\pc$ uniformly and $a_p=(2+\alpha)/(2(p-1))$, we have
\begin{align*}
 |\partial_u\log k_u|&=\lambda^{-2/(q-2)}\frac{a_{p_u}}{(p_u-1)(1-a_{p_u})}|\log k_u|
 \le C\lambda^{-2/(q-2)}|\log k_u|,\\
 \partial_u e_u&=\frac{1-u\,\partial_u\log k_u}{\lambda^{2/(q-2)}k_u}.
\end{align*}
Differentiating at fixed $t$, with $D_k=k\partial_k$, gives
\[
 \partial_uG=-1+(1-u\,\partial_u\log k_u)\partial_e\cR
       +\lambda^{2/(q-2)}(\partial_u k_u)(\cR+\Eul\cR),
\]
where the terms on the right are evaluated at $(k_u,t,e_u)$.
The estimates following \eqref{eq:R} give $\partial_e\cR=o(1)$ and
$|\cR|+|D_k\cR|\le C$. Since $0\le u=\lambda^{2/(q-2)} k_u e_u\le M_0\lambda^{2/(q-2)} k_u$,
\[
 |u\,\partial_u\log k_u|+\lambda^{2/(q-2)}|\partial_u k_u|\le C k_u|\log k_u|=o(1)
 \quad\big(0<k_u\le (T/\lambda)^{2/(q-2)}\big).
\]
Therefore $\partial_u G=-1+o(1)$ uniformly, even as $t_-\to0$.
Using $G(t,\theta_\lambda(t))=0$, we obtain
\[
 \lambda^{2/(q-2)}\big(k\cR(k,t,e)-\eta\big)
 =-\int_{\lambda^{2/(q-2)}\eta}^{\theta_\lambda(t)}\partial_uG(t,u)\dd u
 =(1+o(1))\big(\theta_\lambda(t)-\lambda^{2/(q-2)}\eta\big).
\]
The last difference is nonnegative throughout $[t_-,t_+]$.
Substitution in \eqref{eq:low-gap-integral} proves
\eqref{eq:relative-gap-integral}. This proves the claim.

\textit{Step 2. We expand at the maximum of $\theta_\lambda$.}
Now $h=\theta_\lambda(t_\lambda)-\lambda^{2/(q-2)}\eta\to0^+$. By \eqref{eq:graph},
$\theta_\lambda\to\theta$ uniformly on $[0,T]$ and in $C^2$ on a
fixed neighborhood of $\tf>0$. Since $\theta$ has a unique maximum,
$t_\lambda,t_-,t_+\to\tf$. Since $\theta''(\tf)<0$, we have
$-\theta_\lambda''\ge|\theta''(\tf)|/2$ between the roots for large $\lambda$.
Since $\theta_\lambda'(t_\lambda)=0$,
\[
 h=\theta_\lambda(t_\lambda)-\theta_\lambda(t_\pm)
 \ge \tfrac14|\theta''(\tf)|(t_\pm-t_\lambda)^2 .
\]
Hence $|t_\pm-t_\lambda|/\sqrt h\le2/\sqrt{|\theta''(\tf)|}$.
For bounded $y$, Taylor's formula gives uniformly
\[
 \frac{\theta_\lambda(t_\lambda+\sqrt h\,y)-\lambda^{2/(q-2)}\eta}{h}
 =1+y^2\int_0^1(1-r)\theta_\lambda''(t_\lambda+r\sqrt h\,y)\dd r
 =1+\frac{\theta''(\tf)}{2}y^2+o(1).
\]
Taking $y=(t_\pm-t_\lambda)/\sqrt h$ makes the left side zero.
Since $t_-<t_\lambda<t_+$, we get
$(t_\pm-t_\lambda)/\sqrt h\to\pm\sqrt{2/|\theta''(\tf)|}$.
Setting $t=t_\lambda+\sqrt h\,y$ gives
\[
 \frac{1}{h^{3/2}}\int_{t_-}^{t_+} \big(\theta_\lambda(t)-\lambda^{2/(q-2)}\eta\big)\frac{\dd t}{t}
 \longrightarrow\frac1{\tf}\int_{-\sqrt{2/|\theta''(\tf)|}}^{\sqrt{2/|\theta''(\tf)|}}\left(1+\frac{\theta''(\tf)}2
 y^2\right)\dd y =\frac4{3\tf}\sqrt{\frac2{|\theta''(\tf)|}}.
\]
Combining this limit with \eqref{eq:relative-gap-integral} proves
\eqref{eq:low-gap-fold}. On $p=\pc-C_{\alpha,q}\lambda^{-2/(q-2)}$,
Proposition~\ref{prop:low-q-second-term} gives
\[
 h=\lambda^{2/(q-2)}(\pc-\pf(\lambda))-C_{\alpha,q}
   =D_{\alpha,q}\lambda^{-2(3-q)/(q-2)}(1+o(1))>0 .
\]
Since $2/(q-2)+3(3-q)/(q-2)=(11-3q)/(q-2)$, we obtain \eqref{eq:low-leading-gap}.

\textit{Step 3. We use the logarithmic scale for $q=3$.}
Let $F(t,\theta)=\mathcal F_{d_\lambda}(t,\theta)$,
$\theta_f=(\pc-\pf(\lambda))/d_\lambda$ and $\theta=\theta_f-h$.
By Theorem~\ref{thm:cubic-count} and its proof, the double root
$t_\lambda$ at $\theta_f$ satisfies
\[
 F(t_\lambda,\theta_f)=F_t(t_\lambda,\theta_f)=0,\qquad
 t_\lambda\to t_0=\frac49,\qquad \theta_f\to\frac4{27s_*}.
\]
The two roots $t_-<t_+$ at $\theta_f-h$ tend to $t_0$ by
\eqref{eq:cubic-scalar} and the unique maximum of $t-t^{3/2}$.
In a fixed neighborhood of $(t_0,4/(27s_*))$, \eqref{eq:cubic-scalar}
gives $F_\theta=-s_*+o(1)$ and $F_{tt}=-3/(4\sqrt t)+o(1)$ uniformly.
Thus $F(t_\lambda,\theta_f-h)>0$ and $t_-<t_\lambda<t_+$.
For $x\to0$ we have
\[
 \begin{aligned}
 F(t_\lambda+x,\theta_f-h)
 &=x^2\int_0^1(1-r)F_{tt}(t_\lambda+rx,\theta_f)\dd r
 -h\int_0^1F_\theta(t_\lambda+x,\theta_f-rh)\dd r\\
 &=-\big(\tfrac9{16}+o(1)\big)x^2+\big(s_*+o(1)\big)h .
 \end{aligned}
\]
Taking $x=t_\pm-t_\lambda$ yields
$(t_\pm-t_\lambda)/\sqrt h\to\pm 4\sqrt{s_*}/3$.
For bounded $y$ it follows that
$h^{-1}F(t_\lambda+\sqrt h\,y,\theta_f-h)\to s_*-9y^2/16$ uniformly.
By Step~4 in the proof of Theorem~\ref{thm:cubic-count},
\[
 \frac{\Delta E}{d_\lambda h^{3/2}} =\frac{2\pi b^2}{h^{3/2}}\int_{t_-}^{t_+} F(t,\theta_f-h)\frac{\dd
 t}{t} \longrightarrow\frac{2\pi b^2}{t_0}
 \int_{-4\sqrt{s_*}/3}^{4\sqrt{s_*}/3}\left(s_*-\frac9{16}y^2\right)\dd y =8\pi b^2s_*^{3/2}.
\]
This proves \eqref{eq:cubic-gap-fold}. On the curve of Corollary~\ref{cor:cubic-corrected-count}
with $\alpha=\alpha_c$, we have $\mathcal A_{\alpha_c}=0$. Hence \eqref{eq:cubic-intro} gives
\[
 h=\frac{p-\pf(\lambda)}{d_\lambda}
   =\frac{4}{9s_*}\left(\frac{\mathcal L_\lambda}{\ell_\lambda}\right)^2(1+o(1))\to0^+ .
\]
Substituting into \eqref{eq:cubic-gap-fold} gives
\[
 \Delta E=\frac{8\pi b^2s_*^{3/2}}{4b^2\lambda^2\ell_\lambda^2}
 \left(\frac{4}{9s_*}\right)^{3/2}
 \left(\frac{\mathcal L_\lambda}{\ell_\lambda}\right)^3(1+o(1))
 =\frac{16\pi}{27}\frac{\mathcal L_\lambda^3}{\lambda^2\ell_\lambda^5}(1+o(1)).
\]
\end{proof}

At $p=p_f(\lambda)$ the two concentrating branches meet at a solution
of radial index one. We determine its variational character on $\N_{\rad}$.

\begin{proposition}\label{prop:threshold-nehari}
Let $0<\alpha<3$, $2<q<4$ and $\lambda$ be sufficiently large.
If $p=p_f(\lambda)$, then the centered concentrating solution $U_f$
is neither a local minimum nor a local maximum of $E_{p,\lambda}$
on $\N_{\rad}$. The same holds for $E^+$ on $\N^+$.
\end{proposition}

\begin{proof}
Fix $\lambda$ and $p=p_f(\lambda)$. Write $E=E_{p,\lambda}$ and
$N(u)=E'(u)[u]$. We construct a radial curve $V(z)$ through $U_f$
such that, as $z\to0$,
\[
 N(V(z))=O(z^2),\qquad E(V(z))-E(U_f)=c z^3+o(|z|^3),\qquad c\ne0 .
\]
We claim that projection onto $\N_{\rad}$ preserves the cubic term.
Since $U_f\in\N_{\rad}$, we have
\[
 \left.\frac{\dd}{\dd a}N(aU_f)\right|_{a=1}
 =-(2p-2)D_p(U_f)-(q-2)\lambda\norm{U_f}_q^q<0 .
\]
By the implicit function theorem there is a unique $a(z)$ near one
with $N(a(z)V(z))=0$. The derivative in $a$ stays bounded away
from zero, so $|a(z)-1|\le C|N(V(z))|=O(z^2)$. Taylor's formula gives
\[
 E(a(z)V(z))-E(V(z))
 =(a(z)-1)N(V(z))+O((a(z)-1)^2)=O(z^4).
\] This proves the claim.

\textit{Case 1. $2<q<3$.}
In \eqref{eq:physical} take $x=x_f+z$, $k=e^x$ and $V(z)=U(x,p)$.
By \eqref{eq:sigma} and \eqref{eq:signd},
$\sigma(x_f,p)=\sigma_x(x_f,p)=0$ and $\sigma_{xx}(x_f,p)>0$.
Since $k$ stays near $e^{x_f}>0$,
\[
 N(V(z))=\sigma(x,p)\int\chi_k V(z)=O(z^2),\qquad
 \frac{\dd}{\dd z}E(V(z))=\sigma(x,p)J(x,p).
\]
Integration and \eqref{eq:Jneg} give
\[
 E(V(z))-E(U_f)=\tfrac16\sigma_{xx}(x_f,p)J(x_f,p)z^3+o(|z|^3),
 \qquad J(x_f,p)<0 .
\]

\textit{Case 2. $3\le q<4$.}
Take $r=d_\lambda$ for $q=3$ and $r=\delta_\lambda$ for $3<q<4$.
Let $t_\lambda$ be the double root at $\theta_f=(\pc-p)/r$.
With $t=t_\lambda+z$, let $V(z)$ be the corrected profile at scale
$rt$ in Lemma~\ref{lem:cubic-reduction} or Lemma~\ref{lem:transition-reduction},
respectively. Write $F(t)=\mathcal F_{d_\lambda}(t,\theta_f)$ for $q=3$
and $F(t)=\mathcal F_\lambda(t,\theta_f)$ for $q>3$.
By \eqref{eq:cubic-scalar}, \eqref{eq:fold-two-signs} and the double
root conditions in Theorems~\ref{thm:cubic-count} and~\ref{thm:exact-fold},
\[
 F(t_\lambda)=F'(t_\lambda)=0,\qquad F''(t_\lambda)<0,\qquad
 \frac{\dd}{\dd t}j_{\lambda,p}(rt)=\frac{2\pi b^2r}{t}F(t).
\]
Integrating at fixed $p$ yields
\[
 j_{\lambda,p}(rt)-j_{\lambda,p}(rt_\lambda)
 =\frac{\pi b^2r}{3t_\lambda}F''(t_\lambda)z^3+o(|z|^3).
\]
In the coordinates $V(z)=P_{rt}+L_s y$, $s=\log t$, we have
$V(z)=L_s((1,0)+y)$. Testing $H_y=0$ against $(1,0)+y$ therefore
gives stationarity in the direction $V(z)$. For $q>3$ this gives $N(V(z))=0$ and
$j_{\lambda,p}(rt)=E(V(z))$.

For $q=3$ the same argument gives $\widetilde E'(V(z))[V(z)]=0$
and $j_{\lambda,p}(rt)=\widetilde E(V(z))$. Since the curve is $C^1$
in $H^1$, $V(z)=U_f+zV'(0)+o_{L^3}(|z|)$. As $U_f>0$ almost everywhere,
\[
 0\le\frac{(U_f+zV'(0))_-}{|z|}\le |V'(0)|,\qquad
 \frac{(U_f+zV'(0))_-}{|z|}\longrightarrow0\quad\text{a.e.}
\]
The dominated convergence theorem and the Lipschitz continuity of the negative
part in $L^3$ give $\norm{V(z)_-}_3=o(|z|)$. Hence
\[
 E(V(z))-\widetilde E(V(z))=-\frac{2\lambda}{3}\int V(z)_-^3=o(|z|^3),
 \qquad N(V(z))=-2\lambda\int V(z)_-^3=o(|z|^3).
\]
Since the projection changes the action by $O(z^4)$, in both cases
$E(a(z)V(z))-E(U_f)=cz^3+o(|z|^3)$ with $c<0$. Thus the difference
is positive for small $z<0$ and negative for small $z>0$.
By Remark~\ref{rem:nehari-comparison},
\[
 |a(z)V(z)|\in\N^+,\qquad |a(z)V(z)|\to U_f\ \text{in }H^1,\qquad
 E^+(|a(z)V(z)|)=E(a(z)V(z)).
\]
Since $E^+(U_f)=E(U_f)$, the same change of sign holds on $\N^+$.
\end{proof}

\subsection{Prescribed mass, frequency and the constrained Morse index}\label{subsec:sq-scaling}
Throughout this subsection $H^1=H^1(\R^3;\R)$, $0<\alpha<3$,
$2<q<4$ and $3\le p\le\pc$.
For $\mu,\omega>0$ consider
\begin{equation}\label{eq:sq-problem-omega}
 -\Delta v+\omega v=(I_\alpha*|v|^p)|v|^{p-2}v+\mu |v|^{q-2}v,
 \qquad v\in H^1,\quad v>0 .
\end{equation}
On $\mathcal S_\rho=\{v\in H^1:M(v)=\rho\}$ we use
$J_{p,\mu}=E_{p,\mu}-M/2$. The action at frequency $\omega$ is
\[
 S_{\omega,\mu}(v)=J_{p,\mu}(v)+\frac{\omega}{2}M(v),\qquad
 S_{\omega,\mu}'(v)=J_{p,\mu}'(v)+\omega v .
\]

With $a_p$ as in \eqref{eq:nonlocal-peak-normalization}, put
\[
 \gamma_p=1-\frac{q-2}{2}a_p,\qquad
 \delta_p=\frac32-a_p .
\]
Since $1/2\le a_p<5/4$, we have $\delta_p>1/4$.
If $2<q<10/3$, then $\gamma_p>1/6$.

\begin{proposition}\label{prop:sq-scaling}
Let $s=\omega^{-1/2}$ and $\mu=\lambda\omega^{\gamma_p}$.
Then $T_su(x)=s^{-a_p}u(x/s)$ induces a bijection between
the positive solution classes of \eqref{eq:problem} and
\eqref{eq:sq-problem-omega} modulo translations. Moreover,
\begin{equation}\label{eq:sq-mass-omega}
 M(T_su)=\omega^{-\delta_p}M(u),\qquad
 S_{\omega,\mu}(T_su)=s^{1-2a_p}E_{p,\lambda}(u).
\end{equation}
The full and radial Morse indices and kernel dimensions are preserved.
\end{proposition}

\begin{proof}
By the homogeneity of $I_\alpha$,
\[
 (I_\alpha*|T_su|^p)(x)=s^{\alpha-pa_p}
 (I_\alpha*|u|^p)(x/s),\quad
 D_p(T_su)=s^{3+\alpha-2pa_p}D_p(u)
 =s^{1-2a_p}D_p(u).
\]
Also $\norm{T_su}_r^r=s^{3-ra_p}\norm u_r^r$. Since
$\omega=s^{-2}$ and $\mu=\lambda s^{-2\gamma_p}$,
\[
 \norm{\nabla T_su}_2^2+\omega M(T_su)
 =s^{1-2a_p}\norm u_{H^1}^2,\quad
 \mu\norm{T_su}_q^q=\lambda s^{3-qa_p-2\gamma_p}\norm u_q^q
 =\lambda s^{1-2a_p}\norm u_q^q .
\]
This proves \eqref{eq:sq-mass-omega}. Differentiating, we obtain
\[
 S_{\omega,\mu}'(T_su)[T_sh]=s^{1-2a_p}E_{p,\lambda}'(u)[h],\qquad
 S_{\omega,\mu}''(T_su)[T_sh,T_sk]=s^{1-2a_p}E_{p,\lambda}''(u)[h,k].
\]
The positive factor preserves the index and nullity on both $H^1$
and $H^1_{\rad}$. The bijection follows from
$T_s^{-1}=T_{1/s}$ and $T_s(u(\cdot-y))=(T_su)(\cdot-sy)$.
\end{proof}

When $\mu=1$ we have $\lambda=\omega^{-\gamma_p}$. For $2<q<10/3$
this gives $\omega=\lambda^{-1/\gamma_p}$, so low frequencies
correspond to large $\lambda$. To estimate the frequency at small
mass, consider the mass-preserving dilation $v_t(x)=t^{3/2}v(tx)$.

\begin{proposition}\label{prop:sq-mass-frequency}
Let $2<q<10/3$ and $\mu>0$. If $v$ solves \eqref{eq:sq-problem-omega},
$\rho=M(v)$ and $\phi(t)=J_{p,\mu}(v_t)$, then
\begin{align}
 \phi''(1)\ge0 &\quad\Longrightarrow\quad
 \omega\le C\rho^{2(q-2)/(10-3q)},\label{eq:sq-frequency-min}\\
 \phi''(1)\le0,\quad p<\pc &\quad\Longrightarrow\quad
 \omega\ge c\rho^{-2(p-1)/(3p-5-\alpha)}.\label{eq:sq-frequency-max}
\end{align}
Here $C$ depends only on $\alpha,q,\mu$, while $c$ may also depend on $p$.
In particular, the frequency of a constrained local minimum tends
to zero as $\rho\downarrow0$.
\end{proposition}

\begin{proof}
Put $a=3(p-1)-\alpha>2$ and $d=3(q-2)/2\in(0,2)$.
The Nehari and Poho\v zaev identities are
\[
 \norm{\nabla v}_2^2+\omega\rho =D_p(v)+\mu\norm v_q^q, \qquad \norm{\nabla v}_2^2+3\omega\rho
 =\frac{3+\alpha}{p}D_p(v)+\frac{6\mu}{q}\norm v_q^q .
\]
Solving for $\norm{\nabla v}_2^2$ and $\omega\rho$ gives
\begin{equation}\label{eq:sq-pohozaev}
 \norm{\nabla v}_2^2=\frac{a}{2p}D_p(v)+\frac{\mu d}{q}\norm v_q^q,\qquad
 \omega\rho=\frac{\eta}{2p}D_p(v)+\frac{\mu(6-q)}{2q}\norm v_q^q .
\end{equation}
Since $M(v_t)=\rho$ and $D_p(v_t)=t^aD_p(v)$,
\begin{align*}
 \phi(t)&=\frac{t^2}{2}\norm{\nabla v}_2^2-\frac{t^a}{2p}D_p(v)
                             -\frac{\mu t^d}{q}\norm v_q^q,\\
 \phi'(1)&=0,\qquad
 \phi''(1)=-\frac{a(a-2)}{2p}D_p(v)+\frac{\mu d(2-d)}q\norm v_q^q .
\end{align*}

Since $a\ge6-\alpha>3$, $p\le\pc$ and $0<d<2$,
\[
 \phi''(1)\ge0\quad\Longrightarrow\quad
 D_p(v)\le \frac{2p\mu d(2-d)}{q a(a-2)}\norm v_q^q
 \le C(\alpha,q,\mu)\norm v_q^q .
\]
Thus the Nehari identity and the Gagliardo--Nirenberg inequality give, uniformly for $3\le p\le\pc$,
\[
 \norm{\nabla v}_2^2+\omega\rho\lesssim\norm v_q^q
 \lesssim \norm{\nabla v}_2^d\rho^{(q-d)/2}
 \le (\norm{\nabla v}_2^2+\omega\rho)^{d/2}\rho^{(q-d)/2}.
\]
Since $d<2$,
\[
 \omega\rho\le \norm{\nabla v}_2^2+\omega\rho\lesssim\rho^{(q-d)/(2-d)},
 \qquad \omega\lesssim\rho^{(q-2)/(2-d)} .
\]
Since $(q-2)/(2-d)=2(q-2)/(10-3q)$, this proves
\eqref{eq:sq-frequency-min}, in particular for a local minimum on $\mathcal S_\rho$.

If $\phi''(1)\le0$, then $\norm v_q^q\lesssim D_p(v)$ and $\norm{\nabla v}_2^2\lesssim D_p(v)$.
The HLS and Gagliardo--Nirenberg inequalities give
\[
 \norm{\nabla v}_2^2 \lesssim D_p(v)\lesssim\norm v_{6p/(3+\alpha)}^{2p} \lesssim \norm{\nabla
 v}_2^a\rho^{\eta/2}, \qquad \norm{\nabla v}_2^{2(a-2)} \gtrsim\rho^{-\eta}.
\]
For fixed $p<\pc$ we have $\eta>0$. Hence
\[
 \omega\rho\ge\frac{\eta}{2p}D_p(v)\gtrsim \norm{\nabla v}_2^2
              \gtrsim\rho^{-\eta/(a-2)}.
\]
Dividing by $\rho$ and using
$1+\eta/(a-2)=2(p-1)/(3p-5-\alpha)$ gives \eqref{eq:sq-frequency-max}.
\end{proof}

\begin{remark}
For $2<q<10/3$ and fixed $p<\pc$, scaling a prescribed-mass solution
with unit local coefficient back to \eqref{eq:problem} requires
$\omega=\lambda^{-1/\gamma_p}$. As $\rho\downarrow0$,
Propositions~\ref{prop:sq-scaling} and~\ref{prop:sq-mass-frequency} give
$\omega\le C\rho^{2(q-2)/(10-3q)}$ at a constrained local minimum and
$\omega\ge c\rho^{-2(p-1)/(3p-5-\alpha)}$ when the second derivative
of $J_{p,1}(v_t)$ at $t=1$ is nonpositive.
Consequently, counting solutions at fixed mass does not determine
the count at fixed $\lambda$.
\end{remark}

We now apply the change of frequency to the small branch for
$2<q<10/3$ and $\mu=1$. Let $W(\xi,p)$ be as in the proof of
Proposition~\ref{prop:all-bounded-peaks-small}. By Proposition~\ref{prop:sq-scaling},
\[
 \begin{aligned}
 \xi&=\lambda^{-(2p-2)/(q-2)}=\omega^\beta,\qquad
 \beta=\frac{(2p-2)\gamma_p}{q-2}=\frac{2p-2}{q-2}-\frac{2+\alpha}{2}>0,\\
 v_\omega(x)&=(T_{\omega^{-1/2}}G_{\lambda,p})(x)
    =\omega^{1/(q-2)}W(\omega^\beta,p)(\sqrt\omega x).
 \end{aligned}
\]
Since $2/(q-2)-3/2=(10-3q)/(2(q-2))>0$, we have
\begin{align*}
 \rho(\omega)&=M(v_\omega)=\omega^{(10-3q)/(2(q-2))} M(W(\xi,p)),\\
 \rho'(\omega)&=\omega^{(14-5q)/(2(q-2))}
 \left(\frac{10-3q}{2(q-2)}M(W(\xi,p))+2\beta\xi\int W(\xi,p)\partial_\xi W(\xi,p)\right).
\end{align*}
The implicit function theorem in the proof of
Proposition~\ref{prop:all-bounded-peaks-small} gives a $C^1$ map
$(\xi,p)\mapsto W(\xi,p)$ on a neighborhood of $\{0\}\times[3,\pc]$.
By compactness and $W(0,p)=Q$, for all small $\xi\ge0$ we have
\[
 \sup_{3\le p\le\pc}\norm{\partial_\xi W(\xi,p)}_{H^2}\le C,\qquad
 \sup_{3\le p\le\pc}\norm{W(\xi,p)-Q}_{H^2}\le C\xi .
\]
Since $0<4/(q-2)-(2+\alpha)/2\le\beta\le(2\pc-2)/(q-2)$,
we have $0<\omega^\beta\le\omega^{4/(q-2)-(2+\alpha)/2}\to0$
as $\omega\downarrow0$. Hence, uniformly for $3\le p\le\pc$,
\begin{equation}\label{eq:sq-small-mass}
 \begin{aligned}
 \rho(\omega)&=\omega^{(10-3q)/(2(q-2))}\bigl(M(Q)+O(\omega^\beta)\bigr),\\
 \rho'(\omega)&=\omega^{(14-5q)/(2(q-2))}\left(\frac{10-3q}{2(q-2)}M(Q)+O(\omega^\beta)\right)>0 .
 \end{aligned}
\end{equation}
Choose $\omega_0>0$ so small that $\rho'(\omega)>0$ for
$0<\omega\le\omega_0$ and all $p\in[3,\pc]$. Reducing $\omega_0$
if necessary, we have
\[
 \rho(\omega_0)\ge\tfrac12 M(Q)\,\omega_0^{(10-3q)/(2(q-2))}>0
 \qquad(3\le p\le\pc).
\]
Thus the low-frequency segment covers a common interval of small
positive masses exactly once for each $p$.

\begin{proposition}\label{prop:sq-indices}
Let $\omega\mapsto v_\omega$ be a $C^1$ family in $H^1$ of solutions
of \eqref{eq:sq-problem-omega} at fixed $p,\mu$, and let
$\rho(\omega)=M(v_\omega)$. If $\rho'(\omega)\ne0$, then restricting
the quadratic form $S_{\omega,\mu}''(v_\omega)$ to the tangent space
of $\mathcal S_{\rho(\omega)}$ at $v_\omega$ preserves its kernel.
Its Morse index decreases by one if $\rho'(\omega)>0$ and remains
unchanged if $\rho'(\omega)<0$.
\end{proposition}

\begin{proof}
Write $L_\omega=S_{\omega,\mu}''(v_\omega)$ and
$Y_\omega=T_{v_\omega}\mathcal S_{\rho(\omega)}=\{h\in H^1:\int v_\omega h=0\}$.
We prove that
\[
 \ind L_\omega=\ind(L_\omega|_{Y_\omega})
                +\mathbf1_{\{\rho'(\omega)>0\}},\qquad
 \ker(L_\omega|_{Y_\omega})=\ker L_\omega,
\]
where the restrictions are understood in the sense of bilinear forms.
Differentiating $J_{p,\mu}'(v_\omega)+\omega v_\omega=0$ yields
\[
 L_\omega[\dot v_\omega,h]=-\int v_\omega h,\qquad
 L_\omega[\dot v_\omega,\dot v_\omega]=-\tfrac12\rho'(\omega)\ne0 .
\]
For every $h\in H^1$ write
\[
 c_h=\frac{2\int v_\omega h}{\rho'(\omega)},\qquad
 h_0=h-c_h\dot v_\omega\in Y_\omega .
\]
Then $L_\omega[\dot v_\omega,h_0]=0$, so
\[
 H^1=Y_\omega\oplus\Span\{\dot v_\omega\},\qquad
 L_\omega[h,h]=L_\omega[h_0,h_0]-\tfrac12\rho'(\omega)c_h^2 .
\]
Since $L_\omega[\dot v_\omega,\dot v_\omega]=-\rho'(\omega)/2$,
the last summand contributes $\mathbf1_{\{\rho'(\omega)>0\}}$ to the index.
For the kernels, if $h\in\ker L_\omega$, then
\[
 \int v_\omega h=-L_\omega[\dot v_\omega,h]=0,\qquad
 h\in\ker(L_\omega|_{Y_\omega}).
\]
Conversely, for $h\in\ker(L_\omega|_{Y_\omega})$ and any
$g=g_0+c_g\dot v_\omega$ with $g_0\in Y_\omega$, we have
\[
 L_\omega[h,g]=L_\omega[h,g_0]-c_g\int v_\omega h=0 .
\]
In fact, $g_0\in Y_\omega$ gives $L_\omega[h,g_0]=0$ by the restricted
kernel condition, and $h\in Y_\omega$ gives $\int v_\omega h=0$.
Thus $h\in\ker L_\omega$.
\end{proof}

Return to the small branch with $2<q<10/3$ and $\mu=1$, and retain
$L_\omega$ and $Y_\omega$ from the preceding proof.
Since $\gamma_p>1/6$, $\lambda=\omega^{-\gamma_p}\to\infty$
uniformly in $p$ as $\omega\downarrow0$. By the uniform invertibility
of the radial linearization at $W(\omega^\beta,p)$ in the proof of
Proposition~\ref{prop:all-bounded-peaks-small}, we may decrease
$\omega_0$ independently of $p$ so that the radial linearization at
$v_\omega$ is invertible from $H^2_{\rad}$ to $L^2_{\rad}$ for
$0<\omega\le\omega_0$. Continuity of dilation in $H^2$ identifies
$v_\omega$ locally with the $C^1$ branch given by the implicit function
theorem. By \eqref{eq:sq-small-mass} and Propositions
\ref{prop:all-bounded-peaks-small}, \ref{prop:sq-scaling}
and \ref{prop:sq-indices},
\[
 \ind(L_\omega|_{Y_\omega})=1-1=0,\qquad
 \ker(L_\omega|_{Y_\omega})=\Span\{\partial_i v_\omega:1\le i\le3\}.
\]

Fix $p$ and $0<\omega\le\omega_0$ and write $v=v_\omega$.
We claim that for some $c_{p,\omega}>0$,
\[
 L_\omega[h,h]\ge c_{p,\omega}\norm h_{H^1}^2
 \quad\text{if}\quad h\in Y_\omega,\qquad
 \int h\,\partial_i v=0\quad(1\le i\le3).
\]
If $h_n\rightharpoonup0$ in $H^1$, then
\[
 \norm{v^{p-1}h_n}_{6/(3+\alpha)}
 \le\norm{v^{p-1}}_{6/\alpha}\norm{h_n}_{L^2(B_R)}
   +\norm{v^{p-1}}_{L^{6/\alpha}(\R^3\setminus B_R)}\norm{h_n}_2 .
\]
Letting $n\to\infty$ and then $R\to\infty$ gives convergence to zero.
By the Hardy--Littlewood--Sobolev inequality the integral term is
compact. The multiplication terms are compact by local compactness
and decay. Thus $L_\omega$ is a compact form perturbation of
$-\Delta+\omega$. If coercivity failed, there would be a sequence
$h_n$ in the indicated subspace with $\norm{h_n}_{H^1}=1$ and
$L_\omega[h_n,h_n]\to0$. Passing to a subsequence, let
$h_n\rightharpoonup h$ in $H^1$. Weak lower semicontinuity of the
positive part and compactness of the perturbation give
$0\le L_\omega[h,h]\le0$. For $g\in Y_\omega$ and $s\in\R$,
\[
 0\le L_\omega[h+sg,h+sg]=2sL_\omega[h,g]+s^2L_\omega[g,g].
\]
Letting $s\to0$ from both sides gives $L_\omega[h,g]=0$.
Thus $h$ belongs to the restricted kernel. Since $h$ is orthogonal
to all translation modes, $h=0$. By compactness of the perturbation,
$\norm{\nabla h_n}_2^2+\omega\norm{h_n}_2^2=L_\omega[h_n,h_n]+o(1)\to0$.
Since $\omega>0$, we get $1=\norm{h_n}_{H^1}\to0$, a contradiction. This proves the claim.

For $u\in\mathcal S_\rho$ near $v$, choose a translation so that
$h=u(\cdot+y)-v$ satisfies $\int h\,\partial_i v=0$ for $1\le i\le3$.
In fact, the derivative in $y$ of the three orthogonality conditions
at $(u,y)=(v,0)$ is
\[
 \left(\int \partial_j v\,\partial_i v\right)_{i,j=1}^3
 =\tfrac13\norm{\nabla v}_2^2 I_3
\]
by radial symmetry. The implicit function theorem gives $y=y(u)\to0$
as $u\to v$ in $H^1$. As $M(v+h)=M(v)=\rho$,
\[
 2\int vh=-M(h),\qquad h_0=h+\frac{M(h)}{2\rho}v\in Y_\omega,
 \qquad \norm{h-h_0}_{H^1}\lesssim\norm h_{H^1}^2 .
\]
Since $\int v\,\partial_i v=0$, we also have $\int h_0\,\partial_i v=0$.
Thus the coercivity estimate applies to $h_0$. Since
$\norm{h_0}_{H^1}=\norm h_{H^1}+O(\norm h_{H^1}^2)$ and
$S_{\omega,1}'(v)=0$, Taylor's formula gives
\[
 J_{p,1}(u)-J_{p,1}(v)
 =S_{\omega,1}(v+h)-S_{\omega,1}(v)
 =\tfrac12 L_\omega[h_0,h_0]+o(\norm h_{H^1}^2)
 \ge \tfrac14 c_{p,\omega}\norm h_{H^1}^2
\]
for small $\norm h_{H^1}$. Thus $v$ is a strict local minimum
up to translation. We now classify all real local minimizers.

\begin{theorem}\label{thm:sq-minimum-unique}
Fix $0<\alpha<3$ and $\mu=1$. Consider $\mathcal S_\rho$ in
$H^1(\R^3;\R)$.
\begin{enumerate}[label=\textup{(\roman*)}]
\item If $2<q<10/3$, then there exists $\rho_0=\rho_0(\alpha,q)>0$
such that for every $3\le p\le\pc$ and $0<\rho<\rho_0$ the local
minimizers of $J_{p,1}$ on $\mathcal S_\rho$ are precisely
\[
 \pm v_\omega(\cdot-y),\qquad y\in\R^3,
\]
where $v_\omega$ is the positive radial solution on the low-frequency
branch with $M(v_\omega)=\rho$. Each minimizer is strict modulo
translations. Uniformly for $3\le p\le\pc$, its frequency satisfies
\[
 \omega\simeq\left(\frac{\rho}{M(Q)}\right)^{2(q-2)/(10-3q)}
 \qquad\text{as }\rho\downarrow0 .
\]
\item If $10/3\le q<4$, then for every $3\le p\le\pc$ and every
$\rho>0$ the functional $J_{p,1}$ has no local minimizer on $\mathcal S_\rho$.
\end{enumerate}
\end{theorem}
\begin{proof}
\textit{(i) Existence and frequency on the small branch.}
Let $2<q<10/3$. By \eqref{eq:sq-small-mass} and the common lower
bound for $\rho(\omega_0)$, each sufficiently small mass determines
a unique $\omega\in(0,\omega_0)$ on the small branch for every
$p\in[3,\pc]$. By the preceding coercivity estimate and the evenness
of $J_{p,1}$, both $v_\omega$ and $-v_\omega$ are strict local
minimizers modulo translations.
Since $\rho/\omega^{(10-3q)/(2(q-2))}\to M(Q)>0$ uniformly in $p$
and $\beta$ is bounded above and away from zero, we have
$\omega^\beta=O(\rho^{2\beta(q-2)/(10-3q)})$ uniformly. Hence
\[
 \omega=\left(\frac{\rho}{M(Q)+O(\omega^\beta)}\right)^{2(q-2)/(10-3q)}
 =\left(\frac{\rho}{M(Q)}\right)^{2(q-2)/(10-3q)}\bigl(1+O(\rho^{2\beta(q-2)/(10-3q)})\bigr).
\]

\textit{Exclusion of sign-changing minimizers.}
Let $v$ be any real local minimizer on $\mathcal S_\rho$.
The Lagrange multiplier rule gives $\omega\in\R$ with
\[
 -\Delta v+\omega v=(I_\alpha*|v|^p)|v|^{p-2}v+|v|^{q-2}v .
\]
Since $v_t\to v$ in $H^1$ as $t\to1$ and $M(v_t)=\rho$,
$\phi(t)=J_{p,1}(v_t)$ satisfies $\phi'(1)=0$ and $\phi''(1)\ge0$.
Subtracting $\phi'(1)=0$ from the identity obtained by testing
the equation with $v$ gives
\[
 \omega\rho=\frac{\eta}{2p}D_p(v)+\frac{6-q}{2q}\norm v_q^q>0 .
\]
For $h\in H^1$ with $\int vh=0$ the curve
$u(s)=\sqrt{\rho/M(v+sh)}\,(v+sh)$ lies in $\mathcal S_\rho$
and $u'(0)=h$. Since $S_{\omega,1}'(v)=0$,
\[
 S_{\omega,1}''(v)[h,h]
 =\left.\frac{\dd^2}{\dd s^2}J_{p,1}(u(s))\right|_{s=0}\ge0 .
\]

Suppose that both $v_+=\max\{v,0\}$ and $v_-=\max\{-v,0\}$ are nonzero. Set
\[
 h=M(v_-)\,v_++M(v_+)\,v_- .
\]
Then $h\ne0$ and $\int vh=M(v_-)M(v_+)-M(v_+)M(v_-)=0$.
Testing the equation with $M(v_-)^2 v_+-M(v_+)^2 v_-$ and using
$\nabla v_+\cdot\nabla v_-=0$ almost everywhere, we obtain
\[
 \norm{\nabla h}_2^2+\omega\norm h_2^2
 =\int\bigl((I_\alpha*|v|^p)|v|^{p-2}+|v|^{q-2}\bigr)h^2 .
\]
Put $f=|v|^{p-2}vh$. Differentiating the action twice and substituting
this identity gives
\begin{align*}
 S_{\omega,1}''(v)[h,h]
 &=-(p-2)\int(I_\alpha*|v|^p)|v|^{p-2}h^2\\
 &\quad-(q-2)\int |v|^{q-2}h^2-p\int (I_\alpha*f)f .
\end{align*}
By H\"older's inequality,
$\norm f_{6/(3+\alpha)}\le\norm v_{6p/(3+\alpha)}^{p-1}
\norm h_{6p/(3+\alpha)}<\infty$.
To determine the sign of the last term, we use the Riesz semigroup
identity $I_{\alpha/2}*I_{\alpha/2}=I_\alpha$.
By the Hardy--Littlewood--Sobolev inequality,
$\int(I_\alpha*|f|)|f|\le C\norm f_{6/(3+\alpha)}^2<\infty$.
Thus Fubini's theorem and the symmetry of $I_{\alpha/2}$ give
\[
 \int(I_\alpha*f)f=\int |I_{\alpha/2}*f|^2\ge0 .
\]
Since $\int vh=0$ and $\int |v|^{q-2}h^2>0$, local minimality and
the preceding estimates give $0\le S_{\omega,1}''(v)[h,h]<0$, a contradiction.
After changing the sign of $v$ if necessary, we have $v\ge0$.
Since $\omega>0$, the resolvent $(-\Delta+\omega)^{-1}$ has the
strictly positive kernel $e^{-\sqrt\omega |x|}/(4\pi|x|)$.
The right-hand side of the equation is nonnegative and nonzero,
so $v>0$ almost everywhere.

\textit{Identification of the minimizer uniformly in $p$.}
By \eqref{eq:sq-frequency-min} and $\gamma_p>1/6$, uniformly for
$p\in[3,\pc]$ as $\rho\downarrow0$,
\[
 0<\omega\lesssim\rho^{2(q-2)/(10-3q)}\to0,\qquad
 \lambda=\omega^{-\gamma_p}\to\infty .
\]
Since $3(p-1)-\alpha>2>3(q-2)/2$, the formula for $\phi''(1)$
in the proof of Proposition~\ref{prop:sq-mass-frequency} and
\eqref{eq:sq-pohozaev} give
\[
 D_p(v)\le\frac{3p(q-2)(10-3q)}{2q(3p-3-\alpha)(3p-5-\alpha)}\norm v_q^q,\qquad
 \omega\rho\ge\frac{6-q}{2q}\norm v_q^q .
\]
Since $3p-5-\alpha\ge4-\alpha>1$, these estimates imply
$\norm{\nabla v}_2^2+\omega\rho=D_p(v)+\norm v_q^q\le C\omega\rho$
with $C$ independent of $p$.
By Proposition~\ref{prop:sq-scaling}, $U=T_{\sqrt\omega}v$ solves
\eqref{eq:problem}, and
\[
 \norm U_{H^1}^2=\omega^{1/2-a_p}(\norm{\nabla v}_2^2+\omega\rho)
 \le C\omega^{\delta_p}\rho\longrightarrow0 .
\]
Since $\delta_p>1/4$, the convergence is uniform in $p$. Suppose that
for some $\rho_n\downarrow0$ and $p_n\in[3,\pc]$ the corresponding
$U_n$ are not translates of $G_{\lambda_n,p_n}$. Passing to a
subsequence, let $p_n\to\bar p\in[3,\pc]$. If $\bar p<\pc$, then
$p_n\in[3,(\bar p+\pc)/2]\Subset(2,\pc)$ eventually. By
Lemma~\ref{lem:fixed-gap-uniqueness}, $U_n$ is then a translate of
$G_{\lambda_n,p_n}$ for large $n$, a contradiction.

It remains to consider $\bar p=\pc$. For $p_n<\pc$ the regularity
argument in the proof of Lemma~\ref{lem:fixed-gap-uniqueness} gives
boundedness and exponential decay for each $U_n$.
Lemma~\ref{lem:critical-regular-centering} therefore allows us to
center all $U_n$ at their maxima, including those with $p_n=\pc$.
Since $\lambda_n\to\infty$ and $U_n\ne G_{\lambda_n,p_n}$,
Proposition~\ref{prop:all-bounded-peaks-small} rules out bounded
subsequences of maxima. Hence $U_n(0)\to\infty$.
By \eqref{eq:nonlocal-peak-normalization},
\[
 k_n=U_n(0)^{-1/a_{p_n}}\longrightarrow0,\qquad
 z_n(y)=k_n^{a_{p_n}}U_n(k_n y).
\]
Corollary~\ref{cor:unconditional-local-bubble} gives $z_n\to W=B_{b^2}$
in $C^1_{\rm loc}$. On the other hand, $a_{p_n}\ge1/2$ and $k_n<1$
for large $n$. Changing variables, we obtain
\[
 \norm{\nabla z_n}_2^2=k_n^{2a_{p_n}-1}\norm{\nabla U_n}_2^2
 \le\norm{\nabla U_n}_2^2\longrightarrow0 .
\]
By local $C^1$ convergence, $0<\int_{B_1}|\nabla W|^2
=\lim_n\int_{B_1}|\nabla z_n|^2\le\lim_n\norm{\nabla z_n}_2^2=0$,
a contradiction.
Thus, for all $p\in[3,\pc]$ and all sufficiently small masses,
up to translation and the choice of sign,
\[
 U=G_{\lambda,p},\qquad v=T_{\omega^{-1/2}}G_{\lambda,p}=v_\omega,
 \qquad M(v_\omega)=\rho .
\]
The uniform frequency bound places $\omega$ in $(0,\omega_0)$ after
decreasing the mass bound independently of $p$. Strict monotonicity
in \eqref{eq:sq-small-mass} proves \textup{(i)}.

\textit{(ii) Nonexistence for $10/3\le q<4$.}
If $v$ were a local minimizer on $\mathcal S_\rho$, then
$\phi(t)=J_{p,1}(v_t)$ would satisfy $\phi'(1)=0$ and $\phi''(1)\ge0$.
By scaling,
\[
 \phi(t)=\tfrac12t^2\norm{\nabla v}_2^2
 -\frac{t^{3p-3-\alpha}}{2p}D_p(v)
 -\frac{t^{3(q-2)/2}}{q}\norm v_q^q .
\]
Since $\phi'(1)=0$,
\[
 \norm{\nabla v}_2^2=\frac{3p-3-\alpha}{2p}D_p(v)
 +\frac{3(q-2)}{2q}\norm v_q^q .
\]
As $3p-5-\alpha>0$, $D_p(v)>0$ and $10-3q\le0$, substitution gives
\[
 \phi''(1)=-\frac{(3p-3-\alpha)(3p-5-\alpha)}{2p}D_p(v)
           +\frac{3(q-2)(10-3q)}{4q}\norm v_q^q<0 .
\]
Thus $0\le\phi''(1)<0$, a contradiction. This proves \textup{(ii)}.
\end{proof}

\appendix
\section{Optimal algebraic decay of radial solutions}\label{sec:optimal-decay}

In this appendix all function spaces and integrals are taken over
$\R^N$ unless otherwise indicated. For $0<\alpha<N$, let
\[
 I_\alpha(x)=\frac{\Gamma((N-\alpha)/2)}
 {2^\alpha\pi^{N/2}\Gamma(\alpha/2)}\,|x|^{\alpha-N}.
\]
The following proposition, which should be useful in other related
contexts, gives the optimal uniform algebraic decay estimate for
normalized radial solutions.

\begin{proposition}\label{prop:algebraic-decay}
Let $N\ge3$, $2<q<2N/(N-2)$, $k_n>0$, $k_n\to0$ and $\beta_n\ge0$.
Suppose that $z_n\in H^1(\R^N)\cap C(\R^N)$ are positive radially
decreasing solutions of
\[
 -\Delta z_n+k_n^2z_n=f_n+g_n\quad\text{in }\R^N,\qquad z_n(0)=1,
\]
where $f_n,g_n$ are nonnegative radial functions and
$g_n\le\beta_n z_n^{q-1}$. For $a_n>0$ and $p_n>1$, assume
\[
 \lim_{R\to\infty}\limsup_{n\to\infty}\sup_{r\ge R}r^{a_n}z_n(r)=0,
 \qquad \beta_n\int_0^{1/k_n}r z_n(r)^{q-2}\dd r\to0.
\]
Assume further that one of the following conditions holds for some $C>0$ independent of $n$.
\begin{enumerate}[label=\textup{(\roman*)},ref=(\roman*)]
\item\label{alt:decay-pointwise}
The sequences $p_n$ and $a_n$ lie in compact subintervals of
$(2,\infty)$ and $(0,N-2)$, respectively, and
\[
 r^2 f_n(r)\le C\bigl(r^{a_n}z_n(r)\bigr)^{p_n-2}z_n(r)\qquad(r>0).
\]
\item\label{alt:decay-riesz}
We have $p_n\to p>1$ and, for some $0<\alpha<N$,
\[
 f_n\le C(I_\alpha*z_n^{p_n})z_n^{p_n-1},\qquad
 a_n=\frac{2+\alpha}{2(p_n-1)}\to a,
\]
where
\[
 \begin{cases}
 0<a<N-2, & 0<\alpha\le2,\\[4pt]
 \displaystyle\frac{\alpha-2}{2}<a<\frac{(N-2)(\alpha+2)}{2\alpha},
     & 2<\alpha\le N-2,\\[7pt]
 \displaystyle\frac{\alpha-2}{2}<a<N-1-\frac{\alpha}{2},
     & \max\{2,N-2\}<\alpha<N.
 \end{cases}
\]
In particular, the above condition on $a$ holds for $p=(N+\alpha)/(N-2)$.
For $1<p\le2$, it is equivalent to $(N-2)(p-1)>\max\{\alpha,1+\alpha/2\}$.
\end{enumerate}
Then there exist $c,C>0$ independent of $n$ such that, for all large $n$,
\begin{equation}\label{eq:uniform-algebraic-decay}
 z_n(r)\le\frac{C}{(1+r)^{N-2}}\quad(r\ge0),\qquad
 z_n(r)\ge\frac{c}{r^{N-2}}\quad(1\le r\le k_n^{-1}).
\end{equation}
Moreover, $g_n\to0$ in $L^1$, and if $f_n\to f$ in $L^1_{\rm loc}$,
then $f_n\to f$ in $L^1$.

The integral condition may be omitted if
$\limsup_n a_n(q-2)<2$ and $\beta_n=O(k_n^{2-a_n(q-2)})$.
For $2<q<2+2/(N-2)$, it is equivalent to
$\beta_n k_n^{-2}z_n(k_n^{-1})^{q-2}\to0$.
\end{proposition}

\begin{proof}
The tail condition and $z_n\le1$ give $r^{a_n}z_n(r)\le C$ for all
$r>0$ and all large $n$. Set
\[
 S_n=\norm{f_n}_1+\norm{g_n}_1,\quad
 M_n=\sup_{r>0}r^{N-2}z_n(r),\quad
 \theta_n=\beta_n\int_0^{1/k_n}r z_n(r)^{q-2}\dd r.
\]
Assume first that $S_n<\infty$.
The fundamental solution of $-\Delta+k^2$ satisfies
\[
 G_k(x)=\int_0^\infty\frac{e^{-k^2t-|x|^2/(4t)}}{(4\pi t)^{N/2}}\dd t
 \le G_0(x)=\frac{|x|^{2-N}}{(N-2)\omega_{N-1}},\qquad
 \norm{G_k}_1=k^{-2}\quad(k>0),
\]
where $\omega_{N-1}=|\mathbb S^{N-1}|$. By $z_n=G_{k_n}*(f_n+g_n)$
and Newton's formula,
\begin{equation}\label{eq:appendix-newton-mass}
 (N-2)\omega_{N-1} M_n\le S_n,\qquad k_n^2\norm{z_n}_1=S_n .
\end{equation}
By monotonicity,
\[
 \theta_n\ge\beta_n z_n(k_n^{-1})^{q-2}\int_0^{1/k_n}r\dd r
 =\tfrac12\beta_n k_n^{-2}z_n(k_n^{-1})^{q-2}.
\]
Since $r^{N-1}z_n(r)\le r M_n$, we have
\begin{equation}\label{eq:appendix-local-mass}
 \int_{|x|<k_n^{-1}}g_n\le\omega_{N-1}M_n\theta_n,\qquad
 \int_{|x|\ge k_n^{-1}}g_n
 \le\beta_n z_n(k_n^{-1})^{q-2}\norm{z_n}_1\le2\theta_n S_n .
\end{equation}

For $\phi(r)=r^{2-N}e^{-k_nr}$ we have
$(-\Delta+k_n^2)\phi=-(N-3)k_n\phi/r\le0$. Since $f_n+g_n\ge0$,
exterior comparison gives
\begin{equation}\label{eq:appendix-exterior-comparison}
 r^{N-2}z_n(r)\ge s^{N-2}z_n(s)e^{-k_n(r-s)}\qquad(0<s\le r).
\end{equation}

\noindent Case~\textup{\ref{alt:decay-pointwise}}.
Here $f_n/z_n\le Cr^{-2}$. Since $z_n$ is decreasing and belongs
to $L^2$, for fixed large $n$ we get $g_n/z_n\to0$ at infinity. Exterior
comparison with $-\Delta+k_n^2/2$ gives exponential decay, so $S_n<\infty$.
Put $\nu=\inf_n a_n(p_n-2)>0$. On $(0,1]$ we have $r^2f_n(r)\le Cr^\nu$,
and thus $\int_{B_R}f_n\le C_R$ for each fixed $R\ge1$.
For any $0<\varepsilon<1$, choose $R\ge1$ so that for all large $n$,
\[
 r^{a_n}z_n(r)\le\min\{\varepsilon,M_nr^{a_n+2-N}\}\qquad(r\ge R).
\]
Putting $s=r^{N-2-a_n}$ and splitting at $M_n/\varepsilon$, we obtain
\begin{align*}
 \int_{|x|\ge R}f_n
 &\le C\int_R^\infty r^{N-3-a_n}
       \min\{\varepsilon,M_nr^{a_n+2-N}\}^{p_n-1}\dd r\\
 &\le\frac{C}{N-2-a_n}\left(\int_0^{M_n/\varepsilon}\varepsilon^{p_n-1}\dd s
       +M_n^{p_n-1}\int_{M_n/\varepsilon}^\infty s^{1-p_n}\dd s\right)\\
 &=\frac{C M_n\varepsilon^{p_n-2}}{N-2-a_n}
   \left(1+\frac1{p_n-2}\right)\le C'\varepsilon^{p_n-2}M_n.
\end{align*}
Combining this with \eqref{eq:appendix-newton-mass} and
\eqref{eq:appendix-local-mass}, we obtain
\[
 S_n\le C_R+C\bigl(\varepsilon^{p_n-2}+\theta_n\bigr)S_n,
\]
where $C$ is independent of $\varepsilon,R,n$. Since $\inf_n p_n>2$
and $\theta_n\to0$, choose $\varepsilon$ small and then $R$ as above.
For large $n$, $C(\varepsilon^{p_n-2}+\theta_n)\le1/2$, so
$(N-2)\omega_{N-1}M_n\le S_n\le2C_R$.
Fix one such $\varepsilon$ and $R$. Then $M_n\le C$ for all large $n$.
Using this fixed bound in the tail estimate for arbitrary
$\varepsilon\in(0,1)$ gives
$\limsup_n\int_{|x|\ge R(\varepsilon)}f_n\le C\varepsilon^{\inf_n p_n-2}$.
Since $\inf_n p_n>2$, letting $\varepsilon\downarrow0$ gives
$\lim_{R\to\infty}\limsup_n\int_{|x|\ge R}f_n=0$.

\noindent Case~\textup{\ref{alt:decay-riesz}}.
The stated range of $a$ is equivalent to $0<a<N-2$,
$\alpha<ap<N$ and $(N-2)(p-1)>\alpha$. In fact, $ap=a+1+\alpha/2$ and
\[
 \begin{gathered}
 \alpha<ap<N\iff \frac{\alpha-2}{2}<a<N-1-\frac{\alpha}{2},\\
 (N-2)(p-1)>\alpha\iff a<\frac{(N-2)(\alpha+2)}{2\alpha}.
 \end{gathered}
\]
For $\alpha\le2$ both intervals contain $(0,N-2)$. For $\alpha>2$
both upper bounds are less than $N-2$, and their difference is
$(\alpha-2)(N-2-\alpha)/(2\alpha)$.

At the critical exponent, $a=(N-2)/2$, $ap=(N+\alpha)/2$ and
$(N-2)(p-1)=2+\alpha$. For $1<p\le2$, the stated bound on $p$ is equivalent
to $a<N-2$ and $(N-2)(p-1)>\alpha$. It also gives $\alpha<ap<N$, since
\[
 2(N-2-a)>\frac{\max\{0,\alpha-2\}}{p-1}\ge\alpha-2,\qquad
 2+\alpha\le ap=a+1+\alpha/2<N.
\]

For $1<p_n\le2$, $\varepsilon^{p_n-2}$ no longer tends to zero.
Fix $n$ sufficiently large. Radial monotonicity gives
$z_n(r)\le C_n(1+r)^{-N/2}$ since
$|B_r|z_n(r)^2\le\norm{z_n}_2^2$ and $z_n\le1$.
Since $(N-2)(p-1)>\alpha$ and $p_n\to p$, we have $N(p_n-1)>\alpha$.
Thus there exists $\eta>0$ such that, for $N/2\le\sigma\le N$,
\[
 \min\{p_n\sigma,N\}-\alpha+(p_n-1)\sigma
 \ge\sigma+2\eta.
\]
In fact, subtracting $\sigma$ from the left side gives
$\min\{2(p_n-1)\sigma,N+(p_n-2)\sigma\}-\alpha
\ge\min\{N(p_n-1),N\}-\alpha>0$.
If $z_n(r)=O(r^{-\sigma})$ at infinity,
choose $b\in(\alpha,\min\{p_n\sigma,N\})$ sufficiently close to its upper
endpoint. Since $z_n^{p_n}\le C_n|\cdot|^{-b}$, homogeneity gives
\[
 I_\alpha*z_n^{p_n}\le C_n r^{\alpha-b},\qquad
 f_n(r)\le C_n r^{-\sigma-\eta}\quad(r\ge1).
\]
For large $r$, $g_n\le k_n^2z_n/2$ and
$(-\Delta+k_n^2/2)r^{-\sigma-\eta}\ge(k_n^2/4)r^{-\sigma-\eta}$.
Exterior comparison with a sufficiently large multiple of this power yields
$z_n(r)=O(r^{-\sigma-\eta})$. Iteration gives a decay exponent greater
than $N$ for $z_n$ and $f_n$, hence also for $g_n$.
Since $z_n\le1$ and $Np_n/2>\alpha$, the potential is locally bounded.
Thus $S_n<\infty$, and \eqref{eq:appendix-newton-mass} and \eqref{eq:appendix-local-mass}
apply.

We claim that $M_n$ is uniformly bounded. Suppose $M_n\to\infty$
along a subsequence and set
\[
 L_n=M_n^{1/(N-2-a_n)},\qquad w_n(x)=L_n^{a_n}z_n(L_nx).
\]
Since $a<N-2$, $L_n\to\infty$ and
$\sup_{r>0}r^{N-2}w_n(r)=L_n^{a_n+2-N}M_n=1$.
For fixed $r>0$, $L_nr\to\infty$, so the tail condition gives
$r^{a_n}w_n(r)=(L_nr)^{a_n}z_n(L_nr)\to0$. Hence
\[
 w_n(r)\to0\quad(r>0),\qquad
 w_n(r)\le C\min\{r^{-a_n},r^{2-N}\}.
\]
By homogeneity and $2a_n(p_n-1)=2+\alpha$,
\begin{equation}\label{eq:riesz-decay-rescaling}
 \frac{\norm{f_n}_1}{M_n}
 \le C\int_{\R^N}(I_\alpha*w_n^{p_n})w_n^{p_n-1},
 \qquad L_n^{N+\alpha-a_n(2p_n-1)}=L_n^{N-2-a_n}=M_n .
\end{equation}
To bound the integrand, choose $b$ such that
\[
 \max\{ap,N+\alpha-(N-2)(p-1)\}<b<\min\{(N-2)p,N\}.
\]
In fact, since $a<N-2$ and $ap<N$, we have $ap<\min\{(N-2)p,N\}$.
Since $(N-2)(p-1)>\alpha$ and $2(N-2)(p-1)>2a(p-1)=2+\alpha$,
we also have $N+\alpha-(N-2)(p-1)<\min\{N,(N-2)p\}$.
For large $n$, $a_np_n<b<(N-2)p_n$. Comparison with the two powers
$|x|^{-a_np_n}$ and $|x|^{-b}$ yields
\[
 (I_\alpha*w_n^{p_n})(r)\le C\min\{r^{\alpha-a_np_n},r^{\alpha-b}\}.
\]
Here we used $I_\alpha*|\cdot|^{-\gamma}=C_{\alpha,\gamma,N}
|\cdot|^{\alpha-\gamma}$, with the constant bounded for $\gamma$ in
compact subintervals of $(\alpha,N)$. Thus for some $\xi>0$,
\[
 (I_\alpha*w_n^{p_n})w_n^{p_n-1}
 \le \begin{cases}
 C r^{-2-a_n}\le C r^{-N+\xi},&0<r\le1,\\
 C r^{\alpha-b-(N-2)(p_n-1)}\le C r^{-N-\xi},&r>1.
 \end{cases}
\]
The integrand tends to zero for every $r>0$. The dominated convergence theorem
in \eqref{eq:riesz-decay-rescaling} gives $\norm{f_n}_1=o(M_n)$.
On the other hand, \eqref{eq:appendix-newton-mass} and
\eqref{eq:appendix-local-mass} give
\[
 (N-2)\omega_{N-1}M_n\le S_n
 \le\norm{f_n}_1+C\theta_n S_n,
\]
so $(1-C\theta_n)S_n\le\norm{f_n}_1=o(M_n)$. Since $\theta_n\to0$,
we get $0<(N-2)\omega_{N-1}\le S_n/M_n\to0$, a contradiction.
This proves the claim.

Now $z_n(r)\le C\min\{r^{-a_n},r^{2-N}\}$. The same majorant gives
\[
 \norm{f_n}_1\le C,\qquad
 \int_{|x|\ge R}f_n\le C\int_R^\infty r^{-1-\xi}\dd r
 =\frac C\xi R^{-\xi}\to0\quad(R\to\infty)
\]
uniformly for large $n$. Since $\theta_n\to0$, $S_n\le2\norm{f_n}_1\le C$.
Also, $z_n(r)\le C(1+r)^{-a_n}$ and $a_np_n\to ap>\alpha$ give
$\sup_{B_1}(I_\alpha*z_n^{p_n})\le C$ by splitting at $|y|=2$.
Hence $r^2 f_n(r)\le Cr^2$ on $(0,1]$.

In both cases $S_n\le C$. By \eqref{eq:appendix-newton-mass}
and \eqref{eq:appendix-local-mass},
\[
 z_n(r)\le\min\{1,M_nr^{2-N}\}\le C(1+r)^{2-N},\qquad
 \norm{g_n}_1\le(\omega_{N-1}M_n+2S_n)\theta_n\to0 .
\]
If $f_n\to f$ in $L^1_{\rm loc}$, then
$\int_{|x|>R}f\le\liminf_n\int_{|x|>R}f_n$ by first integrating on
bounded annuli. Thus $\limsup_n\norm{f_n-f}_1\le
2\limsup_n\int_{|x|>R}f_n\to0$ as $R\to\infty$.

For the lower bound, we have shown in both cases that
$r^2 f_n(r)\le Cr^\nu$ on $(0,1]$ for some $\nu>0$ independent of $n$.
Integrating the radial equation twice, we obtain
\[
 \begin{aligned}
  1-z_n(t)&=\frac{1}{N-2}\int_0^t r\left(1-\left(\frac rt\right)^{N-2}\right)
              (f_n+g_n-k_n^2z_n)(r)\dd r\\
          &\le Ct^\nu+\frac{\theta_n}{N-2}\quad(0<t\le1).
 \end{aligned}
\]
Fix $t\in(0,1)$ with $Ct^\nu<1/4$. Since $\theta_n\to0$,
$z_n(t)\ge1/2$ for large $n$. By \eqref{eq:appendix-exterior-comparison},
\[
 r^{N-2}z_n(r)\ge t^{N-2}z_n(t)e^{-k_n(r-t)}
 \ge t^{N-2}/(2e)\qquad(1\le r\le k_n^{-1}).
\]
If $z_n(r)\le C r^{2-N-\varepsilon}$ uniformly for $r\ge1$
and some $\varepsilon>0$, taking $r=k_n^{-1}$ gives
$0<t^{N-2}/(2e)\le Ck_n^\varepsilon\to0$, a contradiction.
Thus the power $N-2$ is optimal.

It remains to verify the two criteria for $\theta_n\to0$ without
assuming the integral condition. By the tail condition, for each
$\varepsilon>0$ there is $R\ge1$ such that $r^{a_n}z_n(r)\le\varepsilon$
for $r\ge R$ and all large $n$.
If $\limsup_n a_n(q-2)<2$ and $\beta_n=O(k_n^{2-a_n(q-2)})$, then
$\beta_n\to0$ and the tail condition gives
\[
 \theta_n\le \frac{\beta_n R^2}{2}
 +\frac{\beta_n k_n^{a_n(q-2)-2}}{2-a_n(q-2)}\,\varepsilon^{q-2}.
\]
Thus $0\le\limsup_n\theta_n\le C\varepsilon^{q-2}\to0$ as $\varepsilon\downarrow0$.
For $0<s\le k_n^{-1}$, monotonicity and
\eqref{eq:appendix-exterior-comparison} give
\[
 z_n(k_n^{-1})\le z_n(s)\le e(k_ns)^{2-N}z_n(k_n^{-1}).
\]
Since $\int_0^1 r^{1-(N-2)(q-2)}\dd r=1/[2-(N-2)(q-2)]$
for $(N-2)(q-2)<2$, integration gives
\[
 \frac12\beta_n k_n^{-2}z_n(k_n^{-1})^{q-2}
 \le\theta_n\le\frac{e^{q-2}}{2-(N-2)(q-2)}
 \,\beta_n k_n^{-2}z_n(k_n^{-1})^{q-2}.\qedhere
\]
\end{proof}

\medskip
\noindent\textbf{Data availability.} No datasets were generated or analyzed in this study.

\smallskip
\noindent\textbf{Use of artificial intelligence.}
The main ideas of this paper, in particular the strategy for classifying
positive solutions when $2<q\le3$, originated with the author.
The author used OpenAI's ChatGPT and Codex to help develop and check
mathematical arguments, draft and revise proofs, organize the references,
and prepare the \LaTeX{} manuscript. The author has personally
verified the entire manuscript and takes full responsibility for its contents.

\phantomsection

\end{document}